\def\DiskWithAppendices{1}
\documentclass[11pt]{article}
\usepackage[a4paper,margin=1in]{geometry}
\usepackage{amsmath,amssymb,amsthm,mathtools,bm}
\usepackage{microtype}
\usepackage{enumitem}
\usepackage{color}
\definecolor{journal}{rgb}{0.03,0.20,0.36}
\usepackage[colorlinks=true,linkcolor=blue,citecolor=blue,urlcolor=blue,bookmarksnumbered=true]{hyperref}
\hypersetup{hypertexnames=false}
\newtheorem{theorem}{Theorem}[section]
\newtheorem{proposition}[theorem]{Proposition}
\newtheorem{lemma}[theorem]{Lemma}
\newtheorem{corollary}[theorem]{Corollary}

\newtheorem{remark}[theorem]{Remark}

\newcommand{\R}{\mathbb R}
\newcommand{\C}{\mathbb C}
\newcommand{\N}{\mathbb N}
\newcommand{\Z}{\mathbb Z}
\newcommand{\T}{\mathbb T}
\newcommand{\D}{D}
\newcommand{\X}{X}
\newcommand{\Y}{Y}
\newcommand{\eps}{\varepsilon}
\newcommand{\ip}[2]{\left\langle #1,#2\right\rangle}
\newcommand{\norm}[1]{\left\lVert #1\right\rVert}
\newcommand{\abs}[1]{\left\lvert #1\right\rvert}
\newcommand{\Bnorm}[3]{B_{#1,#2}(#3)}
\newcommand{\dd}{\,\mathrm d}
\newcommand{\supp}{\operatorname{supp}}
\newcommand{\Lip}{\operatorname{Lip}}
\newcommand{\Id}{\operatorname{Id}}
\newcommand{\diag}{\operatorname{diag}}
\newcommand{\Span}{\operatorname{span}}
\newcommand{\dist}{\operatorname{dist}}
\newcommand{\mes}{\operatorname{meas}}
\newcommand{\spec}{\operatorname{spec}}
\newcommand{\diam}{\operatorname{diam}}

\usepackage{graphicx}
\usepackage{mathrsfs}
\newsavebox{\proofmathbox}
\newlength{\proofmathwidth}
\newcommand{\fitmath}[2][0pt]{\begingroup
\setlength{\proofmathwidth}{\dimexpr\linewidth-#1\relax}
\sbox{\proofmathbox}{$\displaystyle #2$}%
\ifdim\wd\proofmathbox>\proofmathwidth
\resizebox{\proofmathwidth}{!}{\usebox{\proofmathbox}}%
\else\usebox{\proofmathbox}\fi\endgroup}
\hypersetup{pdftitle={Quasi-periodic response solutions for the cubic Klein-Gordon equation on the disk},pdfauthor={Yingdu Dong},bookmarksdepth=2}
\numberwithin{equation}{section}
\makeatletter
\renewcommand*\l@section[2]{%
  \ifnum\c@tocdepth>\z@
    \addvspace{.34em}%
    \@dottedtocline{1}{0em}{2.15em}{#1}{#2}%
  \fi}
\makeatother
\ifdefined\DiskWithAppendices
  \newcommand{\DiskRef}[2]{\ref{#1}}
  \newcommand{\DiskEqRef}[2]{\eqref{#1}}
\else
  \newcommand{\DiskRef}[2]{#2}
  \newcommand{\DiskEqRef}[2]{\textup{(#2)}}
\fi

\title{Quasi-periodic response solutions for the cubic\\
Klein--Gordon equation on the disk}
\author{Yingdu Dong\thanks{School of Mathematical Sciences, Fudan University,
220 Handan Road, Shanghai 200433, China.
E-mail address: \href{mailto:202131130009@mail.bnu.edu.cn}{\texttt{202131130009@mail.bnu.edu.cn}}.}}
\date{}
\begin{document}
\maketitle

\begin{abstract}
We study the transverse vibrations of a circular membrane on a
nonlinear elastic foundation. The displacement satisfies the cubic
Klein--Gordon equation on the unit disk with Dirichlet boundary
conditions and a quasi-periodic force with two basic frequencies.
For a sufficiently smooth force of small amplitude, we construct
small quasi-periodic solutions with the prescribed frequencies.
The set of admissible frequency vectors has asymptotically full
measure as the amplitude tends to zero. The solution profiles
depend Lipschitz continuously on the frequency vector. We allow
nonradial forcing, so both the order of the Bessel function and
the index of its zero may grow along a chain of nearly resonant
modes. We bound the length of such chains and use this bound in
a multiscale analysis of the linearized equation.
\end{abstract}



\section{Introduction}\label{sec:intro}

We study quasi-periodic solutions of the forced nonlinear wave equation
\begin{equation}\label{eq:physical}
 \begin{cases}
 u_{tt}-\Delta u+u+u^3=\eps f(\omega t,x),& x\in D,\ t\in\R,\\
 u(t,x)=0,&x\in\partial D,
 \end{cases}
\end{equation}
where $D=\{x\in\R^2:|x|_2<1\}$, $\omega=(\omega_1,\omega_2)\in\R^2$,
$\eps$ is a small real parameter and $f$ is a real function on
$\T^2\times D$, $\T=\R/2\pi\Z$. A solution of \eqref{eq:physical}
of the form
\[
 u(t,x)=U(\omega t,x),\qquad U(\varphi+2\pi k,x)=U(\varphi,x),
 \quad k\in\Z^2,
\]
is called a response solution. Thus each temporal frequency is an
integer combination of $\omega_1$ and $\omega_2$. We shall find a set of admissible
frequencies of asymptotically full measure in a bounded region of
the frequency plane.

A physical realization of \eqref{eq:physical} is a circular membrane
stretched over a rigid ring and supported by an elastic foundation.
Let $w(\tau,y)$ denote the transverse displacement at a point $y$ of
the membrane, whose radius is $R$. Assume that the mass per unit area
$\sigma$ and the tension $\mathcal T$ are constant. For small slopes
the transverse force per unit area due to the tension is
$\mathcal T\Delta_y w$. Suppose that each point of the foundation
exerts a local restoring force $-aw-bw^3$, with $a,b>0$. Thus the
stiffness increases with the magnitude of the displacement. Neglecting
damping and writing $P$ for the applied pressure, we obtain
\[
 \sigma w_{\tau\tau}-\mathcal T\Delta_y w+aw+bw^3=P(\tau,y),
 \qquad |y|<R,\qquad w|_{|y|=R}=0.
\]
In particular the cubic term describes the local response of the
foundation, while the tension couples neighboring points of the membrane.

With $x=y/R$, $t=(\mathcal T/\sigma)^{1/2}\tau/R$ and
$w=(\mathcal T/(bR^2))^{1/2}u$, the coefficient of $u^3$ becomes
one and the coefficient of $u$ is $aR^2/\mathcal T$. We consider
the case $aR^2/\mathcal T=1$ and take the rescaled pressure to be
$\eps f(\omega t,x)$. In these variables the kinetic energy, the
energy due to tension and the energy stored in the foundation give
\begin{equation}\label{eq:physical-energy}
 \mathcal E(t)=\frac12\int_D \bigl(u_t^2+|\nabla u|_2^2+u^2\bigr)\dd x
                  +\frac14\int_Du^4\dd x .
\end{equation}
In the absence of damping a free oscillation can persist alongside
the forced motion. A response solution singles out a motion whose
temporal frequencies are generated by the forcing alone. The
difficulty is that a combination of the two driving frequencies
may be close to a natural frequency of a mode on which the applied
pressure has zero projection.

\begin{figure}[htbp]
 \centering
 \includegraphics[width=.95\linewidth]{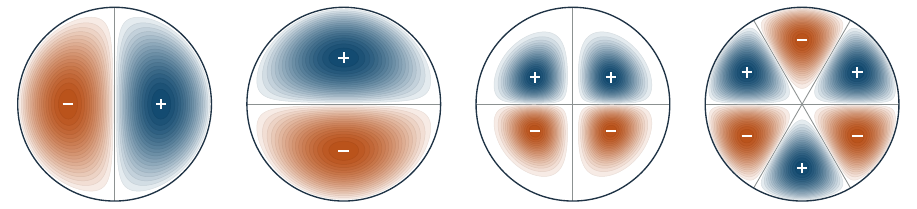}\par
 \noindent\hbox to\linewidth{\hss
 \hbox to .2375\linewidth{\hss$p$\hss}%
 \hbox to .2375\linewidth{\hss$q_*$\hss}%
 \hbox to .2375\linewidth{\hss$p^2q_*$\hss}%
 \hbox to .2375\linewidth{\hss$w$\hss}\hss}
 \caption{The two modes in \eqref{eq:load}, the cubic product $p^2q_*$
 and the mode $w$ in \eqref{eq:coupling}. Each function is divided
 by its maximum modulus.}
 \label{fig:mix}
\end{figure}

To see how this occurs, recall the normal modes of a circular
membrane with a fixed rim \cite[Section~10.7.2]{BowerMembrane}.
In polar coordinates $(s,\theta)$ the two modes
\[
 J_m(j_{m,r}s)\cos m\theta,\qquad J_m(j_{m,r}s)\sin m\theta,
 \qquad m,r\ge1,
\]
have the same Dirichlet eigenvalue $j_{m,r}^2$, where $j_{m,r}$ is
the $r$th positive zero of $J_m$. The linear part of the foundation
shifts their squared natural frequency to $1+j_{m,r}^2$.
Take $m=r=1$ and drive the two modes at different frequencies.
Their nodal diameters are perpendicular (Figure~\ref{fig:mix}).
The corresponding pressure profile is
\begin{equation}\label{eq:load}
 f(\varphi,x)=p(x)\cos\varphi_1+q_*(x)\cos\varphi_2,\qquad
 \begin{cases}
 p(x)=J_1(j_{1,1}s)\cos\theta,\\
 q_*(x)=J_1(j_{1,1}s)\sin\theta .
 \end{cases}
\end{equation}
Put $\mu^2=1+j_{1,1}^2$. For $\omega_i^2\ne\mu^2$, $i=1,2$, the
linear equation has the particular solution
\[
 \frac{\eps p(x)}{\mu^2-\omega_1^2}\cos\omega_1t+
 \frac{\eps q_*(x)}{\mu^2-\omega_2^2}\cos\omega_2t .
\]
The cube of this linear response contains the term
\[
 \frac{3\eps^3p^2q_*}
 {4(\mu^2-\omega_1^2)^2(\mu^2-\omega_2^2)}
 \cos\bigl((2\omega_1-\omega_2)t\bigr) .
\]
Since $4\cos^2\theta\sin\theta=\sin\theta+\sin3\theta$, the projection
of $p^2q_*$ onto the mode $w=J_3(j_{3,1}s)\sin3\theta$ satisfies
\begin{equation}\label{eq:coupling}
 (p^2q_*,w)_{L^2(D)}
 =\frac{\pi}{4}\int_0^1 J_1(j_{1,1}s)^3J_3(j_{3,1}s)s\dd s>0.
\end{equation}
Both Bessel functions in the integrand are positive for $0<s<1$.
Thus the first nonlinear correction involves the divisor
$1+j_{3,1}^2-(2\omega_1-\omega_2)^2$. For instance, on the line
$\omega_2=2\omega_1-\sqrt{1+j_{3,1}^2}$ in the frequency plane,
this divisor vanishes even as the two linear divisors grow without
bound when $\omega_1\to+\infty$. The cubic interaction therefore
couples the two driven modes to a mode with three nodal diameters.

Much of the work on periodic solutions of nonlinear wave equations
on balls concerns radially symmetric solutions. On a ball of radius
$a$ in $\R^d$ the radial Dirichlet eigenvalues form a single sequence
$j_{(d-2)/2,r}^2/a^2$. The small divisors then depend on how closely
the corresponding eigenfrequencies approach integer multiples of the
forcing frequency. Ben-Naoum and Mawhin
\cite{BenNaoumMawhin1993} considered rational ratios of the radius
to the period. Berkovits and Mawhin \cite{BerkovitsMawhin2001}
obtained conditions on irrational ratios which prevent accumulation
of the spectrum at zero. Wei and Ji \cite{WeiJi2019} proved the
existence of multiple periodic solutions by a saddle point reduction.
More recently, Wei, Ji and Li \cite{WeiJiLi2025} proved the existence
of radial response solutions for periodically forced wave equations
on balls of arbitrary dimension. They combined a Lyapunov--Schmidt
reduction with a differentiable Nash--Moser iteration and obtained
a set of forcing frequencies of large measure.

A different reduction on the disk arises in the study of rotating waves.
Let $R_\theta$ denote the rotation through the angle $\theta$. For
an autonomous equation the substitution $u(t,x)=v(R_{\beta t}x)$
leads to the operator $-\Delta+\beta^2\partial_\theta^2$. K\"ubler
and Weth \cite{KueblerWeth2025} studied the elliptic and degenerate
elliptic cases on balls. For $\beta>1$, K\"ubler \cite{Kuebler2023}
found angular velocities for which the spectrum on the disk has
finite multiplicities and no finite accumulation point and applied
this property to the existence of ground states. Further spectral
estimates and applications to symmetry breaking were obtained in
\cite{KueblerSpectral}. For nonlinear wave equations on spheres,
Dong and Li \cite{DongLi2026} obtained rotating waves for a set of
angular velocities of positive measure.

In the rotating wave problem the temporal frequency of the $\ell$th
angular mode is $\beta\ell$. For equation \eqref{eq:physical}, the
Fourier indices in time and in the angular variable are independent.
Moreover, if $\eps\ne0$ and $f$ is nonradial, a radial profile cannot
satisfy the equation, since each term on the left hand side would
then be radial. The small divisors in our problem are of the form
\begin{equation}\label{eq:intro-divisors}
 1+j_{|\ell|,r}^2-(\omega\cdot k)^2,\qquad
 k\in\Z^2,\quad \ell\in\Z,\quad r\ge1.
\end{equation}
In particular, even on a fixed bounded set of external frequencies,
both indices of the Bessel zeros can be arbitrarily large.

For quasi-periodically forced wave equations on the torus,
Berti and Bolle \cite{BB12} developed a multiscale method for
estimating the inverse of the linearized operator in Sobolev spaces.
See also \cite{BB10} for the nonlinear Schr\"odinger equation. One of
the main ingredients is a separation property of the singular sites.
On the torus the spatial part of the unperturbed eigenvalue is
quadratic in the Fourier indices. On the disk one has, for fixed
$\nu$, the asymptotic formula
\[
 j_{\nu,r}=\pi\left(r+\frac{\nu}{2}-\frac14\right)+O_\nu(r^{-1}),
 \qquad r\longrightarrow\infty ,
\]
see \cite[Section~10.21]{DLMFBessel}. The dependence of the error
on $\nu$ prevents a direct application of this formula to
\eqref{eq:intro-divisors}. In particular the region $r\ll\nu$ has to
be considered separately. This is the main difficulty in extending
the separation argument to the disk.

We now state our main result. Let $I=[\alpha_-,\alpha_+]$ be a
nondegenerate bounded interval and let
\begin{equation}\label{eq:chart}
 \Omega=\{\rho(1,\alpha):1\le\rho\le2,\ \alpha\in I\}.
\end{equation}
Write $A=1-\Delta_D$, where $\Delta_D$ denotes the Dirichlet
Laplacian, and endow $E=H^2(D)\cap H^1_0(D)$ with the norm
$\|v\|_E=\|Av\|_{L^2(D)}$. We seek solutions of
\begin{equation}\label{eq:profile}
 (\omega\cdot\partial_\varphi)^2U+AU+U^3=\eps f(\varphi,x),
 \qquad (\varphi,x)\in\T^2\times D.
\end{equation}
In order to describe the regularity with respect to the phase and
the angular variable, put
\begin{equation}\label{eq:B}
 \mathcal Lv(\varphi,\theta,x)=v(\varphi,R_\theta x),\qquad
 B_{s,m}(v)=\|\mathcal Lv\|_{H^s(\T^3;H^m(D))}.
\end{equation}
Denote by $X_s$ and $Y_s$ the spaces of real functions with finite
norms
\begin{equation}\label{eq:lift-norms}
 \|v\|_s=\|\mathcal Lv\|_{H^s(\T^3;E)},\qquad
 |v|_s=\|\mathcal Lv\|_{H^s(\T^3;L^2(D))},
\end{equation}
respectively. All tori are endowed with normalized Haar measure.
For a map $U:K\to X_s$, $K\subset\Omega$, we write
\[
 [U]_{X_s,K}=\sup_{\omega\in K}\|U(\omega)\|_s+
 \sup_{\substack{\omega,\omega'\in K\\\omega\ne\omega'}}
 \frac{\|U(\omega)-U(\omega')\|_s}{|\omega-\omega'|_\infty}.
\]
We use the same notation for other Banach spaces. The second
supremum is taken to be zero when $K$ consists of one point.

\begin{theorem}\label{thm:main}
There exist integers $S>Q>3$ with the following property.
For every real $f$ satisfying $B_{S,8}(f)<\infty$ and all
sufficiently small $|\eps|$ there exist a compact set
$K_\eps\subset\Omega$ of positive measure and a Lipschitz map
$U_\eps:K_\eps\to X_Q$ such that for each $\omega\in K_\eps$,
$U_\eps(\omega)$ solves \eqref{eq:profile} in $Y_{Q-2}$ with zero
Dirichlet trace at every phase. Moreover,
\begin{equation}\label{eq:zero-limit}
 \lim_{\eps\to0}\frac{\mes K_\eps}{\mes\Omega}=1,\qquad
 \lim_{\eps\to0}[U_\eps]_{X_Q,K_\eps}=0 .
\end{equation}
For every $\varphi_0\in\T^2$ the function
\[
 u(t,x)=U_\eps(\omega)(\varphi_0+\omega t,x)
\]
belongs to $C_b^2(\R;E)$ and satisfies \eqref{eq:physical} in $L^2(D)$
for every $t\in\R$, with $f(\omega t,x)$ replaced by
$f(\varphi_0+\omega t,x)$. In particular
$\sup_{t\in\R}\|u(t)\|_E\le C_{\rm eval}[U_\eps]_{X_Q,K_\eps}$,
where $C_{\rm eval}$ depends only on $Q$ and $D$.
\end{theorem}

\begin{remark}\label{rem:scope}
More precisely, given $a,b>0$, there is $\eps_0=\eps_0(a,b,f,I)>0$
such that for every real $\eps$ with $|\eps|\le\eps_0$ the solution
and the frequency set can be chosen to satisfy
\begin{equation}\label{eq:conclusion-budgets}
 [U_\eps]_{X_Q,K_\eps}\le a,\qquad
 \mes(\Omega\setminus K_\eps)\le b .
\end{equation}
At $\eps=0$ one can take $K_0=\Omega$ and $U_0=0$. The
Lipschitz estimate compares profiles at the same phase. For a common
initial phase, the difference of the two phase vectors before
reduction modulo $2\pi$ is $t(\omega-\omega')$. The sets $K_\eps$
may depend on $\eps$. We make no assertion about the uniqueness
or stability of the solutions.
\end{remark}

\begin{remark}
We fix $S$ and $Q$ throughout the proof as in
\DiskEqRef{eq:indices}{X.1}. The difference $S-Q$ accounts for the loss
of derivatives in the inversion and the iteration. We have made no
attempt to minimize this loss. The assumption on $f$ concerns ordinary
spatial derivatives and imposes no boundary condition on $f$.
We use its continuous $H^8(D)$-valued representative.
\end{remark}

\begin{corollary}\label{cor:independent}
For $\eps\ne0$ the sets $K_\eps$ in Theorem~\ref{thm:main} may be
chosen so that $\omega\cdot k\ne0$ for all $\omega\in K_\eps$ and
$0\ne k\in\Z^2$.
\end{corollary}
\begin{proof}
The union of the lines $\omega\cdot k=0$, $k\ne0$, has zero measure.
By inner regularity, after deleting this union we may pass to a compact
subset of $K_\eps$ at a loss of measure less than
$\min\{|\eps|,\mes(K_\eps)/2\}$. The profile norm cannot
increase under restriction and the additional loss tends to zero.
This proves \eqref{eq:zero-limit} for the smaller sets.
For \eqref{eq:conclusion-budgets} apply the theorem first with
$b/2$ and take the additional loss less than $b/2$.
\end{proof}

We now describe how we compare Bessel zeros when the angular
order and the radial index both grow. For this purpose we use the
homogeneous function $X=X(\nu,t)$ determined by
\[
  \sqrt{X^2-\nu^2}-\nu\arccos(\nu/X)=t .
\]
The uniform asymptotic expansion of Bessel zeros
\cite{Dunster2024coeff,Dunster2025residual} leads to the estimate
\[
 \left|j_{\nu,r}^2-X^2\left(\nu,\pi(r-\tfrac14)\right)\right|
 \le C(1+\nu/r)^{4/3}.
\]
The right hand side is unbounded when $\nu/r\to\infty$.
We first use the spacing of the exact zeros to exclude a neighborhood
of the turning point for any pair of distinct nearby singular sites.
In the remaining region two independent steps of a chain give two
relations involving the same derivative of $X$. After excluding a set of frequencies of small measure, we
show that each consecutive string of large sites lies on an affine
lattice line in the coordinates $(k,|\ell|,r)$. The curvature of $X$ along this line then gives a bound on the
number of sites.

A further difficulty arises in the iteration. If we truncate only
the Fourier series in $\varphi$, the linearized operator still acts
on infinitely many spatial modes. For fixed $k$ and $\ell$ there
is at most one singular radial mode. Eliminating the regular modes
gives a finite Schur complement, to which the multiscale estimate
applies. At successive steps the potential $3U^2$ varies. To avoid
repeating the exclusion of frequencies at the same scale, we compare
the spectral distances of the two operators on a fixed subspace.
This comparison requires only a bound on the difference of the
potentials in $L^\infty$.

Section~\ref{sec:mechanism} contains the preliminaries.
In Section~\ref{sec:geometry} we prove the separation property.
Section~\ref{sec:inverse} is devoted to the estimates for the inverse
of the linearized operator. In Section~\ref{sec:proof} we construct
the response solutions and prove Theorem~\ref{thm:main}. The proofs
of the auxiliary estimates and the choice of parameters are given
in the appendices.

\section{Preliminaries}\label{sec:mechanism}\label{sec:preliminaries}

\subsection{The Fourier--Bessel expansion}
Throughout the paper $\N=\{1,2,\ldots\}$. For $z=(k,\ell,r)$ we write
\[
 \mathcal Z=\Z^2\times\Z\times\N,\qquad
 \mu_z^2=\mu_{\ell,r}^2=1+j_{|\ell|,r}^2,\quad
 \langle k,\ell\rangle=(1+|k|_2^2+\ell^2)^{1/2}.
\]
Let $e_{\ell,r}(s,\theta)=c_{\ell,r}J_{|\ell|}(j_{|\ell|,r}s)e^{i\ell\theta}$,
where $c_{\ell,r}>0$ is chosen so that $\|e_{\ell,r}\|_{L^2(D)}=1$.
Then $\{e_{\ell,r}\}$ forms an orthonormal basis of $L^2(D;\C)$ and
$Ae_{\ell,r}=\mu_{\ell,r}^2e_{\ell,r}$. We recall the spectral
decomposition of $A$ in Appendix~\DiskRef{app:complete}{W}. For
\[
 v(\varphi,x)=\sum_{z\in\mathcal Z}v_ze^{ik\cdot\varphi}e_{\ell,r}(x),
 \qquad v_{-k,-\ell,r}=\overline{v_{k,\ell,r}},
\]
it follows from $e_{\ell,r}(R_\theta x)=e^{i\ell\theta}e_{\ell,r}(x)$ that
\begin{align}
 \|v\|_s^2&=\sum_{z\in\mathcal Z}\langle k,\ell\rangle^{2s}
                      \mu_z^4|v_z|^2,\label{eq:X}\\
 |v|_s^2&=\sum_{z\in\mathcal Z}\langle k,\ell\rangle^{2s}
                      |v_z|^2.\label{eq:Y}
\end{align}
In particular $A:X_s\to Y_s$ is an isometry. In \eqref{eq:B} we use
the rotation invariant norm on $H^m(D)$ obtained by summing the
squared $L^2$ norms of the ordered Cartesian derivatives through
order $m$.

We denote by $P_N$ the orthogonal projection onto $|k|_\infty\le N$.
The following estimates will be used repeatedly.

\begin{lemma}\label{lem:lift}\label{lem:products}
For $s\ge2$ and $p\ge0$ we have
\begin{align}
 \|(\Id-P_N)v\|_s&\le(1+N^2)^{-p/2}\|v\|_{s+p},\label{eq:smoothing}\\
 \|uv\|_s&\le C_s(\|u\|_s\|v\|_2+\|v\|_s\|u\|_2).\label{eq:product}
\end{align}
The same estimates hold for $B_{s,m}$, $m=2,4,6$. Moreover,
\[
 \|v\|_{L^\infty(\T^2\times D)}\le C_{\rm emb}\|v\|_2,\qquad
 |(\omega\cdot\partial_\varphi)^2v|_{s-2}\le|\omega|_2^2\|v\|_s.
\]
\end{lemma}

\begin{proof}
Both the first and the last estimates follow from the Fourier weights.
Since $H^2(D)$ is an algebra and the product of two functions of
zero trace has zero trace, elliptic regularity implies
$\|uv\|_E\le C\|u\|_E\|v\|_E$. Write $i=(k,\ell)$. By
$\mathcal L(uv)=(\mathcal Lu)(\mathcal Lv)$ and
$\langle i\rangle^s\le C_s(\langle i-j\rangle^s+\langle j\rangle^s)$,
Young's inequality for convolution bounds $\|uv\|_s$ by
\[
 C_s\left(\|u\|_s\sum_j\|(\mathcal Lv)_j\|_E
              +\|v\|_s\sum_j\|(\mathcal Lu)_j\|_E\right).
\]
Now apply Cauchy--Schwarz and use $\sum_{j\in\Z^3}\langle j\rangle^{-4}<\infty$.
The same argument applies to $H^m(D)$ in place of $E$. The uniform
estimate follows by absolute convergence and $E\subset L^\infty(D)$.
\end{proof}

Observe that $\|P_Nv\|_{s+p}\le C(N)\|v\|_s$ fails for every $p>0$.
Indeed the quotient of the two norms for a real eigenfunction with
$k=0$ and angular order $\ell$ equals $(1+\ell^2)^{p/2}$. This fact
will be relevant in estimating the multiplication operator in the
linearized equation.

\subsection{The linear equation}
Let $A_{\rm chart}=\max(|\alpha_-|,|\alpha_+|)$, $B=1+A_{\rm chart}$,
$B_c=\max(1,A_{\rm chart})$ and $A_\Omega=\mes\Omega=3|I|/2$.
Fix $W\ge 2\sqrt{1+A_{\rm chart}^2}$ and
$\Omega_0\ge\max(W,2B_c)$. In particular $|\omega|_2\le W$ and
$|\omega\cdot k|\le2B|k|_\infty$ on $\Omega$.

We first consider the case of a constant potential $c\ge0$. Put
\[
 d_z^c(\omega)=\mu_z^2+c-(\omega\cdot k)^2,\qquad
 \langle k\rangle=(1+|k|_2^2)^{1/2}.
\]
\begin{lemma}\label{lem:diagonal}
Let $0<\gamma\le1$, $\tau>4$ and $L=\tau+2$. There exists a compact
set $G\subset\Omega$ with $\mes(\Omega\setminus G)\le C\gamma$
such that, for every $\omega\in G$, the equation
\[
 ((\omega\cdot\partial_\varphi)^2+A+c)v=g
\]
has a unique solution $v\in X_s$ for $g\in Y_{s+L}$, $s\ge0$. For
$g$ independent of $\omega$ one has
\[
 \sup_{\omega\in G}\|v\|_s\le C\gamma^{-1}|g|_{s+L},\qquad
 \Lip_G(v;X_s)\le C\gamma^{-2}|g|_{s+2L},
\]
provided the respective right hand sides are finite.
\end{lemma}
\begin{proof}
Take the intersection of the sets
$|d_z^c(\omega)|\ge\gamma\langle k\rangle^{-\tau}$ over $z$.
For $|k|_\infty=K\ge1$ a violation implies $j_{|\ell|,r}<2BK$.
Comparison of $D$ with its circumscribed square bounds the number
of such spatial labels by $CK^2$. For fixed $\alpha$ the derivative
of $\rho^{-2}d_z^c(\rho,\rho\alpha)$ is
$-2(\mu_z^2+c)\rho^{-3}\le-1/4$. Hence the length of the excluded
set of $\rho$ is at most $8\gamma\langle k\rangle^{-\tau}$.
There are $8K$ choices of $k$ and the Jacobian of the transformation
$(\rho,\alpha)\mapsto\omega$ is $\rho$. Summation gives an upper
bound $C\gamma\sum_{K\ge1}K^{3-\tau}$.

For the norm estimates use $v_z=g_z/d_z^c$ and
\[
 \frac{\mu_z^2}{|d_z^c|}\le 1+\frac{(\omega\cdot k)^2}{|d_z^c|}
 \le C\gamma^{-1}\langle k\rangle^{\tau+2}.
\]
The difference of the two reciprocals contains the additional
factor $|d_z^c(\omega')-d_z^c(\omega)|/|d_z^c(\omega')|$, which is
bounded by $C\gamma^{-1}\langle k\rangle^{\tau+2}|\omega-\omega'|_\infty$.
This proves the lemma. For explicit constants and a direct estimate
using the radial zeros, see Appendix~\DiskRef{app:linear}{V}.
\end{proof}

\subsection{Multiplication operators}
For a nonconstant potential the corresponding matrix is no longer
diagonal. The following estimate explains the role of the spatial
boundary condition. Denote by $T(w)$ the matrix of multiplication
by $w$ in the above basis. We use the maximum of its absolute row
and column sums, with weights
\begin{equation}\label{eq:matrix-weight}
 (1+|k-k'|_2+|\ell-\ell'|)^s(1+|r-r'|)^{1/2}
                 (\mu_z/\mu_{z'})^\sigma,\qquad \sigma=0,2,
\end{equation}
and denote the maximum over both values of $\sigma$ by $|T(w)|_s$.

\begin{lemma}\label{lem:boundary}
Let $s$ be a nonnegative integer. If $w=\partial_\nu w=0$
on $\partial D$, where $\nu$ is the outer unit normal, then
\begin{equation}\label{eq:main-moment}
 |T(w)|_s\le C_s B_{s+4,6}(w).
\end{equation}
\end{lemma}
\begin{proof}
For a Fourier coefficient $w_{k-k'}$ in time let $a=(\ell,r)$,
$b=(\ell',r')$ and $\lambda_a=j_{|\ell|,r}^2$. Green's formula gives
\[
 (\lambda_a-\lambda_b)(w_{k-k'}e_b,e_a)
 =\bigl(-(\Delta w_{k-k'})e_b-2\nabla w_{k-k'}\cdot\nabla e_b,e_a\bigr).
\]
The function in the first argument on the right has zero trace.
Indeed $e_b$ vanishes on the boundary, as do the normal and tangential
derivatives of $w_{k-k'}$. Applying Green's formula once more, and
interchanging $a,b$ for the adjoint, gives a bound by
\[
 C\|w_{k-k'}\|_{C^4(\overline D)}
 \min\left(1,\frac{1+\min(\lambda_a,\lambda_b)}
                         {(\lambda_a-\lambda_b)^2}\right)
\]
with the minimum interpreted as one for equal eigenvalues.
To retain decay in $\ell-\ell'$ one applies this estimate to the
angular Fourier component of the multiplier of order $\ell-\ell'$.
By interlacing, radial summation with the weights in
\eqref{eq:matrix-weight} costs at most a factor
$C(1+|\ell-\ell'|)^{1/2}$ in addition to the weight of order $s$
(see Appendix~\DiskRef{app:fact14}{N}). For $h=(k-k',\ell-\ell')$ we have
\[
 \sum_{h\in\Z^3}\langle h\rangle^{s+1/2}
       \|(\mathcal Lw)_h\|_{C^4(\overline D)}
 \le C\left(\sum_{h\in\Z^3}\langle h\rangle^{-7}\right)^{1/2}
          B_{s+4,6}(w),
\]
by $H^6(D)\subset C^4(\overline D)$. This proves
\eqref{eq:main-moment}. See Appendix~\DiskRef{app:fact06}{F} for the
corresponding estimates for differences of solutions.
\end{proof}

In our application $w=3v^2$, where $v$ satisfies the Dirichlet
condition. Thus $\partial_\nu w=6v\partial_\nu v=0$ on $\partial D$.
This cancellation involves the solution and places no boundary
condition on the external force.

\section{Separation of the singular sites}\label{sec:geometry}

Let $\omega\in[-\Omega_0,\Omega_0]^2$, $\vartheta\in\R$ and
$0<\Theta\le1$. A site $z=(k,\ell,r)\in\mathcal Z$ is singular if
\begin{equation}\label{eq:chain-singular}
  \bigl|\mu_z^2-(\omega\cdot k+\vartheta)^2\bigr|\le\Theta .
\end{equation}
For an integer $\Gamma\ge2$, a $\Gamma$-chain is a sequence of
distinct singular sites $z_1,\ldots,z_N$ such that
\[
 |k_{i+1}-k_i|_\infty\le\Gamma,\qquad
 |\ell_{i+1}-\ell_i|\le\Gamma,\qquad 1\le i<N.
\]
In particular, there is no restriction on $r_{i+1}-r_i$.

\begin{theorem}\label{thm:chain}
For any $0<\gamma\le1$ there exist a closed set
$\mathcal G_\gamma\subset[-\Omega_0,\Omega_0]^2$ and positive integers
$\mathfrak R_\Gamma$, $\Gamma\ge2$, satisfying
\[
 \mes\bigl([-\Omega_0,\Omega_0]^2\setminus\mathcal G_\gamma\bigr)
    \le C\gamma,\qquad
 \mathfrak R_\Gamma\le C\gamma^{-12}\Gamma^{92}.
\]
For every $\omega\in\mathcal G_\gamma$ and every integer $\Gamma\ge2$,
\begin{equation}\label{eq:chain-affine}
 |\omega\cdot h-a|\ge\gamma\Gamma^{-6},\qquad
 (h,a)\in\Z^2\times\Z,\quad 0<\max\{|h|_\infty,|a|\}\le\Gamma .
\end{equation}
In particular $|\omega\cdot h|\ge(\gamma/64)|h|_\infty^{-6}$ for
all $0\ne h\in\Z^2$.

For such $\omega$ and $\Gamma$, let $\vartheta\in\R$, $0<\Theta\le1$
and $K\ge1$. Suppose that a
$\Gamma$-chain satisfies
\[
 \#\{i:(\ell_i,r_i)=(\ell,r)\}\le K
 \qquad (\ell,r)\in\Z\times\N,\quad |\ell|+r<\mathfrak R_\Gamma .
\]
Then
\begin{equation}\label{eq:chain-length}
 N\le C\gamma^{-31}\Gamma^{234}K .
\end{equation}
The constant $C$ depends only on $\Omega_0$.
\end{theorem}

Put $\nu=|\ell|$, $R=\nu+r$ and $\tau=\omega\cdot k+\vartheta$.
For $\nu\ge0$, $t>0$, denote by $X=X(\nu,t)>\nu$ the solution of
\[
 \sqrt{X^2-\nu^2}-\nu\arccos(\nu/X)=t .
\]
Set $X(\nu,0)=\nu$ and $b_r=\pi(r-\tfrac14)$.

\begin{lemma}\label{lem:chain-zeros}
For all integers $\nu\ge0$ and $r\ge1$,
\begin{equation}\label{eq:chain-zeros}
 |j_{\nu,r}^2-X(\nu,b_r)^2|\le C_{\rm aff}(1+\nu/r)^{4/3}.
\end{equation}
Suppose that \eqref{eq:chain-affine} holds and $N\ge2$. Then
\begin{equation}\label{eq:chain-cone}
 \nu_i\le M_\Gamma r_i,\quad |r_{i+1}-r_i|\le G_\Gamma ,
 \quad 1+M_\Gamma\le C\gamma^{-3/2}\Gamma^{11},\quad G_\Gamma\le C\Gamma ,
\end{equation}
where $M_\Gamma,G_\Gamma$ are given by (S2) in
Appendix~\DiskRef{app:fact11}{K} with $\Omega=\Omega_0$.
\end{lemma}

\begin{proof}
Let $a_r$ be the $r$th negative zero of $\operatorname{Ai}$ and
$q_r=\tfrac23|a_r|^{3/2}$. Then $q_r-b_r=O(r^{-1})$
\cite{DLMFAiry,DLMF-Ch9-AiZeros}. For $\nu\ge1$ the expansion in
Appendix~\DiskRef{app:fact15}{O} gives
$|j_{\nu,r}-\mathcal J_{\nu,r}|\le C R^{-5}$, where $\mathcal J_{\nu,r}$
includes the first two corrections to $X(\nu,q_r)$. The estimates
of these coefficients in Appendix~\DiskRef{app:fact19}{S} give
$j_{\nu,r}=X(\nu,q_r)+O(R^{-1})$, uniformly in both indices.
For $t$ between $q_r$ and $b_r$ we have $X\asymp R$ and
$X^2-\nu^2\asymp R^{4/3}r^{2/3}$ by Appendix~\DiskRef{app:fact20}{T}.
Hence
\[
 |X(\nu,q_r)^2-X(\nu,b_r)^2|
 \le |q_r-b_r|\sup_t\frac{2X^2}{\sqrt{X^2-\nu^2}}
 \le C(R/r)^{4/3}.
\]
This proves \eqref{eq:chain-zeros} for $\nu\ge1$. For $\nu=0$ use
$j_{0,r}=b_r+O(r^{-1})$.

Let $z,z'$ be consecutive sites in either order. By interlacing
and the radial gap estimate in Appendix~\DiskRef{app:fact07}{G},
\[
 |r'-r|\le\Gamma+\frac{\sqrt5}{2\pi}(2\sqrt2\,\Omega_0\Gamma+2).
\]
To estimate $\nu/r$, put $m=\min(\nu,\nu')$. If $m\ge8(r+1)$ and
$r'\ne r$, the adjacent radial gap and the angular increment
estimates of Appendix~\DiskRef{app:fact21}{U} imply
\[
 c\bigl(m/(r+1)\bigr)^{1/3}-C\Gamma
 \le|\mu_{z'}-\mu_z|\le2\Omega_0\Gamma+2/m .
\]
Indeed, for $r'>r$ one first replaces $r'$ by $r+1$ at order
$\nu'$ and compares the two orders at $r$. For $r'<r$ one compares
the orders at $r-1$. The upper bound follows from
\eqref{eq:chain-singular}. Thus $r'=r$ if
$m\ge C_{\rm iso}\Gamma^3(r+1)$. In this case $\tau,\tau'$ have
the same sign $\sigma$ and $\ell,\ell'$ have the same sign. Since
$z'\ne z$, applying \eqref{eq:chain-affine} and the angular increment
estimate at $r$ gives
\[
 \gamma\Gamma^{-6}
 \le|\omega\cdot(k'-k)-\sigma(\nu'-\nu)|
 \le\frac{8+\pi^2}{2}\Gamma(r/m)^{2/3}
       +\frac{\Gamma}{2m^2}+\frac2m .
\]
For $\nu\ge M_\Gamma r$ we have $m\ge\nu-\Gamma$ and each term
on the right is at most $\gamma\Gamma^{-6}/4$. Every site has a
neighbor, which proves \eqref{eq:chain-cone}.
\end{proof}

Write $u=1+M_\Gamma$, $s_*=3/(4u)$ and $G=G_\Gamma$.
For $v=(h,a,b)\in\Z^2\times\Z^2$ put
\[
 f_v(\theta)=a\theta+\pi b-(\omega\cdot h)\sin\theta,\qquad
 \epsilon_\Gamma=\gamma^6\Gamma^{-46},\qquad
 \kappa_\Gamma=\gamma\Gamma^{-5}.
\]

\begin{lemma}\label{lem:chain-directions}
For $0<\gamma\le1$ there is a closed subset $\mathcal G_\gamma$ of
$[-\Omega_0,\Omega_0]^2$ with complementary measure at most $C\gamma$
on which \eqref{eq:chain-affine} and the following inequalities hold
for every $\Gamma\ge2$. For linearly independent
$v,w\in\Z^4$ of maximum norm at most $G$,
\begin{equation}\label{eq:chain-pair}
 \max\{|f_v(\theta)|,|f_w(\theta)|\}\ge2\epsilon_\Gamma,
 \qquad s_*\le\theta\le\pi/2 .
\end{equation}
For every primitive $v=(h,a,b)$ with $0<|v|_\infty\le G$,
\begin{equation}\label{eq:chain-direction}
 \bigl||\omega\cdot h|-X(|a|,\pi|b|)\bigr|\ge\kappa_\Gamma .
\end{equation}
\end{lemma}

\begin{proof}
Intersect the closed conditions over all $\Gamma$. For fixed $\Gamma$
the strips excluded by \eqref{eq:chain-affine} have total area
$O(\gamma\Gamma^{-3})$. Those excluded by \eqref{eq:chain-direction}
have total area $O(G^3\kappa_\Gamma)$, since the condition is automatic
for $h=0$ and $\sum_{0<|h|_\infty\le G}|h|_\infty^{-1}=8G$.

Fix an independent pair $v=(h,a,b)$, $w=(h',a',b')$. We estimate the measure
of the set where \eqref{eq:chain-pair} fails for some $\theta$.
When $8G\epsilon_\Gamma\ge1$, the area of the whole square is
$O(G^3s_*^{-3}\epsilon_\Gamma)$. We can therefore assume
$8G\epsilon_\Gamma<1$. If $h,h'$ are independent, the matrix $D$ with rows
$h,h'$ has $|\det D|\ge1$. Hence $\omega$ lies within
$CG\epsilon_\Gamma/s_*$ of the curve
\[
 \frac1{\sin\theta}D^{-1}
 \binom{a\theta+\pi b}{a'\theta+\pi b'},\qquad
 s_*\le\theta\le\pi/2 .
\]
Its length is at most $CG^2s_*^{-2}$, so the measure is bounded by
$CG^3s_*^{-3}\epsilon_\Gamma$. If the rank is one, assume $h_j\ne0$.
Then $h'_jf_v-h_jf_w=A\theta+\pi B'$ with integers $A,B'$ not both
zero. Since $|A\theta+\pi B'|\le4G\epsilon_\Gamma$, we have $A\ne0$
and the admissible angles lie in an interval of length at most
$8G\epsilon_\Gamma$. Substitution in $f_v$ gives a strip of width
$O(G^2s_*^{-2}\epsilon_\Gamma)$. If $h=h'=0$, the inequality
$\pi|ab'-a'b|\le4G\epsilon_\Gamma$ is impossible.
Summing over the pairs as in Appendix~\DiskRef{app:fact18}{R}, we obtain
\[
 \mes\bigl([-\Omega_0,\Omega_0]^2\setminus\mathcal G_\gamma\bigr)
 \le C\sum_{\Gamma\ge2}
 \bigl(\gamma\Gamma^{-3}+G^3\kappa_\Gamma+
          G^{11}s_*^{-3}\epsilon_\Gamma\bigr)
 \le C\gamma\sum_{\Gamma\ge2}\Gamma^{-2}.
\]
\end{proof}

\begin{proof}[Proof of Theorem~\ref{thm:chain}]
Let $\mathcal G_\gamma$ be given by Lemma~\ref{lem:chain-directions}.
Taking $a=0$ and $\Gamma=\max(2,|h|_\infty)$ in \eqref{eq:chain-affine}
gives the asserted bound for $|\omega\cdot h|$. Fix $\omega\in\mathcal G_\gamma$
and a chain with $N\ge2$. Put
$Q_\Gamma=2+C_{\rm aff}u^{4/3}$ and
$F_\Gamma=4Q_\Gamma+(1+\pi)^2G^2s_*^{-4}$. Take
\begin{equation}\label{eq:chain-radius}
 \mathfrak R_\Gamma=
 \left\lceil 8(Q_\Gamma+1+\Omega_0 G)+2F_\Gamma/\epsilon_\Gamma
 \right\rceil\le C\gamma^{-12}\Gamma^{92}.
\end{equation}
Consider a maximal consecutive subsequence with $R_i\ge\mathfrak R_\Gamma$.

\medskip
\noindent\textit{Collinearity.}
Write $t=b_r$, $\theta=\arccos(\nu/X)$, $s=\sin\theta$,
$c=\cos\theta$ and $H=s-\theta c$. Differentiating
$(\nu,t)=X(c,H)$ we obtain
\begin{equation}\label{eq:chain-curvature}
 \nabla X=\frac{(\theta,1)}s,\qquad
 D^2X=-\frac{(H,-c)^{\mathsf T}(H,-c)}{Xs^4}.
\end{equation}
Along any segment joining two of the points $(\nu_i,r_i)$ we have
$R/2\le X\le\pi R$ and $s\ge H=t/X\ge s_*$ by
\eqref{eq:chain-cone}. At each site, \eqref{eq:chain-zeros} gives
\begin{equation}\label{eq:chain-error}
 \bigl||\tau|-X\bigr|\le Q_\Gamma/X\le2Q_\Gamma/R.
\end{equation}
Consequently $|\tau|\ge R/4>\Omega_0G$. Since
$|\Delta\tau|\le2\Omega_0G$, all the $\tau$ have the same sign
$\sigma$. For each step from a fixed site to either neighbor in
the subsequence, Taylor's formula and \eqref{eq:chain-curvature} give
\[
 |f_v(\theta)|\le
 \frac{4Q_\Gamma+(1+\pi)^2G^2s_*^{-4}}{\mathfrak R_\Gamma}
 \le\epsilon_\Gamma/2,\qquad v=(\sigma\Delta k,\Delta\nu,\Delta r).
\]
Both steps use the angle of the fixed site. By \eqref{eq:chain-pair}
their nonzero directions are parallel.

Project the subsequence by $(k,\ell,r)\mapsto(k,|\ell|,r)$ and
suppress consecutive repetitions. The angle and the time sign are
unchanged at a repeated point. Thus either the image is a singleton
or it lies on $p_0+\Z v$ with $v=(h,a,b)$ primitive and
$0<|v|_\infty\le G$. In the latter case denote by $J$ the set of
integers $q$ such that $p_0+qv$ belongs to the image. In increasing order the
elements of $J$ have gaps at most $G$, since no step could cross a
larger gap.

\medskip
\noindent\textit{Number of points on a line.}
For $a=b=0$ we have $|\omega\cdot h|\ge\kappa_\Gamma$ by
\eqref{eq:chain-direction}. The two intervals allowed for $\tau$
by \eqref{eq:chain-singular} have length at most $2\Theta$ each,
so $\#J\le2+4\Theta/\kappa_\Gamma$.
Otherwise, on the convex hull of $J$ put
$g(q)=X(\nu(q),b_{r(q)})-\sigma\tau(q)$, $d=X'$ and
$e=Ha-c\pi b$. Here $b_r=\pi(r-\tfrac14)$ also for real $r\ge1$.
By \eqref{eq:chain-curvature},
\[
 g'=d-\sigma\omega\cdot h,\qquad
 -g''=\frac{e^2}{Xs^4},\qquad
 a=cd+e/s,\quad \pi b=Hd-\theta e/s .
\]
In particular $\bigl|X(|a|,\pi|b|)-|d|\bigr|\le Cu^2|e|$.
Indeed, compare with $X(c|d|,H|d|)=|d|$ using $X_\nu\le\pi/2$.
At fixed first coordinate $c|d|$, concavity bounds the increase in
$X$ by $1/s$ times the increase of the second coordinate. For a decrease of at most $H|d|/2$,
$X_t\le2/H$ along the segment, and a larger decrease changes $X$
by at most $|d|$. If $d=0$, use $X\le3(\nu+t)$.
If $|g'|\le\kappa_\Gamma/2$, then \eqref{eq:chain-direction} gives
$Cu^2|e|\ge\kappa_\Gamma/2$. Hence
\begin{equation}\label{eq:chain-bend}
 |g'|\le\kappa_\Gamma/2\quad\Longrightarrow\quad
 -g''\ge\lambda/R,\qquad \lambda=c_1\kappa_\Gamma^2u^{-4}
\end{equation}
for some absolute $c_1>0$.

Set $B_\Gamma=2(2+C_{\rm aff}u^2)$ and $T=1+8B_\Gamma/\sqrt\lambda$.
For $q\in J$ we have $|g(q)|\le B_\Gamma/R(q)$ by
\eqref{eq:chain-error}. Restrict first to
$R(q)\ge R_c=8B_\Gamma/\kappa_\Gamma+8G(T+G)$.
Since $R$ is affine and $g'$ is nonincreasing, the restrictions
$g'>\kappa_\Gamma/2$, $|g'|\le\kappa_\Gamma/2$ and
$g'<-\kappa_\Gamma/2$ give intervals. Each of the two outer
intervals contains at most one element of $J$ by the mean value
theorem. If the points of $J$ in the middle interval have diameter
at least $2(T+G)$, choose three of them $q_0<q_1<q_2$ with both
gaps in $[T,T+G]$. This is possible by taking $q_0$ minimal and
each successive point the first at distance at least $T$.
Since $|R'|\le2G$, we have $R_0/2\le R(q)\le2R_0$ on $[q_0,q_2]$,
where $R_0=R(q_0)$. By \eqref{eq:chain-bend} the function
$g(q)+\lambda q^2/(4R_0)$ is concave. Denoting by $P$ the affine
interpolant of $g$ at $q_0,q_2$, we obtain
\[
 \frac{4B_\Gamma}{R_0}\ge g(q_1)-P(q_1)
 \ge\frac{\lambda(q_1-q_0)(q_2-q_1)}{4R_0}
 \ge\frac{\lambda T^2}{4R_0},
\]
contrary to the choice of $T$. For $R(q)<R_c$ one of the two
spatial coordinates varies with nonzero integer slope, giving at
most $R_c+1$ points. Since $T\le Cu^4/\kappa_\Gamma$, we obtain
\[
 \#J\le R_c+2(T+G)+4\le C\gamma^{-7}\Gamma^{50}.
\]

Each projected point has at most two preimages. The number of
sites with $R_i<\mathfrak R_\Gamma$ is at most $3K\mathfrak R_\Gamma^2$
by hypothesis. Deleting them leaves at most
$3K\mathfrak R_\Gamma^2+1$ consecutive subsequences. It follows from
\eqref{eq:chain-radius} that
\[
 N\le C(1+K\mathfrak R_\Gamma^2)\gamma^{-7}\Gamma^{50}
 \le C K\gamma^{-31}\Gamma^{234}.\qedhere
\]
\end{proof}

\section{Estimates for the inverse of the linearized operator}
\label{sec:inverse}\label{sec:linear-estimates}

For a real function $V$ we consider the operator
\begin{equation}\label{eq:cut-operator}
 H_{N,V}(\omega)=A+(\omega\cdot\partial_\varphi)^2+3P_NM_{V^2}P_N
 \quad\text{on }P_NY_0,\qquad D(H_{N,V})=P_NX_0,
\end{equation}
where $M_{V^2}$ denotes the multiplication operator by $V^2$.
For fixed $N$ and bounded $V$ the last two operators are bounded
and self-adjoint on $P_NY_0$. In particular $H_{N,V}$ has compact
resolvent. In estimating its inverse we shall also consider the
translated operators obtained by replacing $\omega\cdot k$ by
$\omega\cdot k+\vartheta$ in the diagonal part. All matrices in
this section are taken on the complexification of the corresponding
spaces.

\subsection{A measure estimate}
Let $V:\Omega\to L^\infty(\T^2\times D)$ be Lipschitz and put
\[
 M_0=\sup_{\omega\in\Omega}\|V(\omega)\|_\infty,\quad
 M_1=\sup_{\alpha\in I}\Lip_{[1,2]}(V(\rho,\rho\alpha);L^\infty).
\]
In particular $M_1\le B_c\Lip_\Omega(V;L^\infty)$.

\begin{lemma}\label{lem:flow}
Suppose $6M_0M_1\le1/2$. Then, for $0<h\le1$,
\[
 \mes\{\omega\in\Omega:\dist(0,\spec H_{N,V}(\omega))<h\}
 \le C hN^4.
\]
The set on the left is relatively open in $\Omega$.
\end{lemma}

\begin{proof}
Fix $\alpha$ and write $\omega=\rho(1,\alpha)$. We prove the
monotonicity estimate also for the translated operator with
$\vartheta=\rho\xi$, $\xi$ fixed. Let $\mathcal I$ be any fixed
subset of the coordinates $|k|_\infty\le N$. On a unit vector $v$
in the form domain of the compression to $\mathcal I$, the quadratic
form of the operator divided by $\rho^2$ is
\[
 q_\rho(v)=\rho^{-2}\bigl(p+W_\rho(v)\bigr)
  -\sum_{z\in\mathcal I}(k_1+\alpha k_2+\xi)^2|v_z|^2,
 \qquad
 p=\sum_{z\in\mathcal I}\mu_z^2|v_z|^2,\quad
 W_\rho(v)=3\|V(\omega)v\|_{L^2}^2.
\]
Since $p\ge1$, $W_\rho(v)\ge0$ and $\Lip_\rho W_\rho(v)\le6M_0M_1$,
for $1\le s<t\le2$ one has
\[
 q_t(v)-q_s(v)
 \le\frac{t-s}{t^2}\left(6M_0M_1-\frac{t+s}{s^2}
                  (p+W_s(v))\right)\le-\frac18(t-s).
\]
By the min--max principle \cite{MN11compactminmax} the ordered
eigenvalues satisfy the same estimate, with multiplicities.
For each eigenvalue, the set of $\rho$ for which it lies in
$(-h,h)$ is therefore an interval of length at most $16h$, possibly empty.

For $\xi=0$ an eigenvalue entering this interval is less than $h$
at $\rho=2$. Dropping the nonnegative potential at this endpoint
reduces the count to the number of labels with $|k|_\infty\le N$
and $\mu_z^2\le4(B^2N^2+h)$. As in Lemma~\ref{lem:diagonal}, this
number is at most $CN^4$. An eigenvalue of $H_{N,V}$ of modulus less
than $h$ gives one of modulus less than $h$ after division by
$\rho^2$. Integrating over $\alpha$ proves the assertion. Finally
the difference of the unscaled operators at two frequencies is a
bounded perturbation of norm tending to zero with the distance
between the frequencies. This proves the openness.
\end{proof}

\subsection{Reduction to a finite matrix}
For $\Theta=1$, let $\mathcal S$ be the singular sites of
\eqref{eq:chain-singular} with $|k|_\infty\le N$ and $\mathcal R$
their complement in this time interval. Write
$D_\vartheta=\diag\{\mu_z^2-(\omega\cdot k+\vartheta)^2\}$
and $T=3P_NM_{V^2}P_N$. Subscripts $\mathrm s,\mathrm r$ refer
to the corresponding blocks.

\begin{lemma}\label{lem:schur}
The projection $z\mapsto(k,\ell)$ is one-to-one on $\mathcal S$
and its image is finite. If $|T|_0<1$, the operator
$G_{\rm r}=(D_{\vartheta,\rm r}+T_{\rm rr})^{-1}$ exists. The
invertibility of $D_\vartheta+T$ is equivalent to that of
\begin{equation}\label{eq:eliminate}
 \mathcal F=D_{\vartheta,\rm s}+T_{\rm ss}-T_{\rm sr}G_{\rm r}T_{\rm rs}.
\end{equation}
\end{lemma}

\begin{proof}
For $z\in\mathcal S$ one has
$|\ell|\le j_{|\ell|,r}\le|\omega\cdot k+\vartheta|$.
The first inequality follows from the angular part of the Dirichlet
integral. At fixed $(k,\ell)$ the squared zeros of the singular
modes belong to an interval of length two. The spacing
$j_{\nu,r+1}-j_{\nu,r}\ge2\pi/\sqrt5$ excludes two distinct zeros
in this interval. This proves the first assertion.

The regular inverse is given by the Neumann series since
$\|D_{\vartheta,\rm r}^{-1}\|\le1$ and $\|T\|_{L^2\to L^2}\le |T|_0$.
For $y=G_{\rm r}b$ one has $D_{\vartheta,\rm r}y=b-T_{\rm rr}y\in\ell^2$,
so that $y$ belongs to the required graph domain. Solving the
regular part of $(D_\vartheta+T)x=b$ gives
\begin{equation}\label{eq:schur-solve}
 x_{\rm r}=G_{\rm r}(b_{\rm r}-T_{\rm rs}x_{\rm s}),\qquad
 \mathcal F x_{\rm s}=b_{\rm s}-T_{\rm sr}G_{\rm r}b_{\rm r}.
\end{equation}
These identities prove both implications.
\end{proof}

For a matrix $C$ on a finite subset of $\Z^3$ we use the norm
\[
 \mathfrak D_t(C)^2=K_{\rm norm}\sum_{h\in\Z^3}
     \max(1,|h|_\infty)^{2t}\sup_{i-j=h}|C_{ij}|^2,
\]
where an empty supremum is zero and $K_{\rm norm}$ is fixed as in
Appendix~\DiskRef{app:fact08}{H}. The use of three indices is justified
by Lemma~\ref{lem:schur}. In fact interlacing and the radial spacing
give, for $z,z'\in\mathcal S$,
\[
 |r-r'|\le|\ell-\ell'|+\frac{\sqrt5}{2\pi}
              \bigl(\sqrt2\Omega_0|k-k'|_2+2\bigr).
\]
Since $|\mu_z-|\omega\cdot k+\vartheta||\le1$ on $\mathcal S$,
the ratio $\mu_z/\mu_{z'}$ is also bounded by
$C(1+|k-k'|_2)$. Thus the additional weights in
\eqref{eq:matrix-weight} can be estimated in terms of the three
remaining indices.

\subsection{The inverse estimate}
We shall apply the multiscale argument to a sequence of potentials.
Let $2\le N_b\le N_0$ be integers, and put
\begin{equation}\label{eq:scales}
 N_{j+1}=N_j^2,\quad R_j=\lceil2BN_j\rceil,\quad
 p(l)=\min\{j\ge0:l\le R_{j+1}\}.
\end{equation}
Set $\mathcal B_0=[N_b,R_1]\cap\Z$ and
$\mathcal B_n=(R_n,R_{n+1}]\cap\Z$ for $n\ge1$. In particular,
$p(l)=n$ for $l\in\mathcal B_n$. We use the exponents
\[
 \chi=4C_1+4,\quad \tau_c=6\chi+1,\quad
 \tau'=3\tau_c+12,\quad \tau_X=\tau'+14,\quad q=Q-8.
\]
Here $C_1$ is the exponent in the diameter bound in Step~3 below.
We use the value fixed in \DiskEqRef{eq:indices}{X.1}.

\begin{proposition}\label{prop:inverse}
Fix $0<\gamma\le1$. For $N_b\ge N_*(\gamma)$ and $N_0\ge N_b$ the
following holds. Let $V_0,\ldots,V_n$ be real functions on $\Omega$,
Lipschitz with values in $L^\infty(\T^2\times D)$, independent of
$\vartheta$. For each $V_j$ suppose that $6M_0M_1\le1/2$ and that,
with $T_j=T(3V_j^2)$,
\begin{align}
 \sup_\Omega|T_j|_q&\le1,\qquad
 \sup_\Omega|T_j|_0\le\tfrac14 N_b^{-\chi\tau_c},\label{eq:cap-main}\\
 \sup_\Omega\|3V_m^2-3V_j^2\|_\infty&\le R_{j+1}^{-\tau_c},
                       \qquad 0\le j\le m\le n.\label{eq:diff-main}
\end{align}
For each $l\in\mathcal B_j$ there is a compact set $E_l\subset\Omega$
depending on $V_j$ alone among these functions, with
$\mes(\Omega\setminus E_l)\le l^{-2}$.

Let $K_n$ be a compact subset of $\Omega\cap\mathcal G_\gamma$
contained in every $E_l$ with $p(l)<n$ and $l\ge N_b$.
Suppose $V_n=u_n$ on $K_n$, where $u_n=P_{N_n}u_n$ solves
\begin{equation}\label{eq:cut-main}
 Au_n+(\omega\cdot\partial_\varphi)^2u_n+P_{N_n}u_n^3=\eps P_{N_n}f .
\end{equation}
Assume $\sup_{K_n}\|u_n\|_2+|\eps|B_{2,8}(f)\le2$,
$F=B_{S,8}(f)<\infty$ and $L_n=\sup_\Omega\|V_n\|_S<\infty$.
Put $N=N_{n+1}$ and
\begin{equation}\label{eq:main-selection}
 \begin{split}
 J_n&=\{\omega\in\Omega:\dist(0,\spec H_{N,V_n}(\omega))
                                      \ge2N^{-\tau_c}\},\\
 K_{n+1}&=K_n\cap J_n\cap\bigcap_{l\in\mathcal B_n}E_l .
 \end{split}
\end{equation}
Then $K_{n+1}$ is compact and
\begin{equation}\label{eq:main-loss}
 \mes(K_n\setminus K_{n+1})
 \le\sum_{l\in\mathcal B_n}l^{-2}+C_GN^{4-\tau_c}.
\end{equation}
For $\omega\in K_{n+1}$ the operator $G=H_{N,V_n}^{-1}A$ is a
two-sided inverse of $A^{-1}H_{N,V_n}$ on $P_NX_2$ and $P_NX_S$.
Moreover
\begin{equation}\label{eq:main-inv}
 \begin{aligned}
 \|Gg\|_2&\le A_I N^{\tau_X}\|g\|_2,\\
 \|Gg\|_S&\le A_IN^{\tau_X}\bigl(\|g\|_S+
             2N^{(S-2)/4}(1+L_n+|\eps|F)\|g\|_2\bigr).
 \end{aligned}
\end{equation}
The constants $C_G,A_I$ are independent of $\gamma,N_b,N_0,n$ and
the $V_j$.
\end{proposition}

\begin{proof}
We give the argument, referring to Appendices~\DiskRef{app:fact02}{B}
and~\DiskRef{app:fact03}{C} for the multiscale induction and the estimates
of the regular blocks, respectively.

\smallskip\noindent\textit{Step 1. Local restrictions.}
For nested rectangles $\Lambda\subset\Lambda'$ in the $(k,\ell)$
lattice, retain the singular coordinates above $\Lambda$ and the
regular coordinates above $\Lambda'$. This distinction is needed
because restriction of $\mathcal F$ to $\Lambda$ and elimination after
restriction to $\Lambda$ give different matrices. At a singular site
$i$, intersect these rectangles with the cubes of radii $l$ and $2l$
about $i$, respectively. Write $\mathcal F_l$ for the Schur complement of
the restricted operator, and $J$ for its singular indices. In the
Neumann expansion of $\mathcal F[J,J]-\mathcal F_l$ each path must reach a discarded
regular site and return to $J$. The total displacement is at least
$2l$. The weighted sum of these paths is estimated in
Appendix~\DiskRef{app:fact16}{P}.

For clarity we specify the induction hypothesis. At radius
$N_b\le M\le R_{n+1}$ we consider all potentials $3V_m^2$ with
$p(M)\le m\le n$, all shifts, and all the pairs of rectangles
in \DiskEqRef{eq:hybrid-domain}{X.14} with $\Lambda$ contained in a cube of
radius $M$ for which
\[
 \omega\in\Omega\cap\mathcal G_\gamma\cap\bigcap_{N_b\le a<M}E_a,
 \qquad \|H_{\mathcal A}(T_m)^{-1}\|_{L^2\to L^2}<M^{\tau_c}.
\]
Here $H_{\mathcal A}$ denotes the compression to the singular and
regular coordinates just described. We prove \DiskEqRef{eq:hybrid-Schur-low}{X.17}
and \DiskEqRef{eq:hybrid-Schur-high}{X.18} simultaneously.
When $M>N_b^\chi$ take $l=\lceil M^{1/\chi}\rceil<M$.
In particular $\omega\in E_l$ and $p(l)\le m$. If the inverse of the restricted
operator in $L^2$ has norm less than $l^{\tau_c}$, the inductive
upper bound for $\mathfrak D_t(\mathcal F_l^{-1})$ is
$\tfrac38 l^{\tau'+t/4}$ for $2\le t\le s_1$,
where $s_1$ is given in \DiskEqRef{eq:indices}{X.1}. The preceding comparison
at the same potential gives
\[
 \mathfrak D_t((\mathcal F[J,J])^{-1})
 <\tfrac12 l^{\tau'+t/4}
\]
by (30) of Appendix~\DiskRef{app:fact02}{B}. Hence at a site without such
a local inverse the restricted operator has spectral distance at most
$l^{-\tau_c}$ from zero.

\smallskip\noindent\textit{Step 2. Exclusion of frequencies.}
Let the current potential be $3V_m^2$ and $j=p(l)\le m$. The singular
set is independent of the potential. We use the comparison on a
fixed subspace proved in Appendix~\DiskRef{app:fact09}{I}. By \eqref{eq:diff-main} the
change in the spectral distance on the same subspace is at most
$R_{j+1}^{-\tau_c}\le l^{-\tau_c}$. It suffices, therefore, to
estimate the set of shifts for which the spectral distance at
$3V_j^2$ is at most $2l^{-\tau_c}$.

Translation of the time index by $k_0$ changes the shift to
$\vartheta+\omega\cdot k_0$ and leaves the multiplication matrix
unchanged. For $|\ell|+r<L_l=\mathfrak R_{l^2}$ the translated shift
belongs to a bounded interval. The choice of the singular coordinates
changes only on the planes
\[
 \omega\cdot k+\vartheta=\pm\sqrt{\mu_z^2-1},\qquad
 \omega\cdot k+\vartheta=\pm\sqrt{\mu_z^2+1}.
\]
Only finitely many such planes meet the bounded parameter region
after translation. On every cell, including its equality faces,
the coordinate projections are fixed. We take all these projections
and apply the rescaled estimate of Lemma~\ref{lem:flow} for each
projection on the whole enlarged interval of shifts. The regular
radial indices above the outer rectangle are retained without
truncation.

More precisely, $E_l$ is defined by \DiskEqRef{eq:reference-rule}{X.28} and
\DiskEqRef{eq:reference-normalization}{X.43} with $\zeta_l=l^{-2}$ and $V=V_j$.
The open spectral sublevel set there uses $4l^{-\tau_c}$. Its section
length is lower semicontinuous in $\omega$. The volume estimate and
the interval covering in Appendices~\DiskRef{app:fact17}{Q} and~\DiskRef{app:fact10}{J}
give $\mes(\Omega\setminus E_l)\le l^{-2}$. On $E_l$ the shifts
at level $2l^{-\tau_c}$ are covered by intervals of length at most
$l^{-\tau_c-1}/(8B)$. Distinct centers in a cube of radius $M\le l^\chi$
give shifts separated by at least
$(\gamma/64)6^{-6}l^{-6\chi}$ by Theorem~\ref{thm:chain}.
For $N_b$ sufficiently large each interval contains at most one
such shift. For each fixed spatial label with $|\ell|+r<L_l$,
let $K_l$ be the bound on the number of visits obtained by counting
the projections and intervals in (33) of Appendix~\DiskRef{app:fact02}{B}.
Since $L_l\le C\gamma^{-12}l^{184}$, we have
\[
 K_l\le 1+C(2l+1)^{22}(L_l+2l+1)^{11}l^2
           \le C\gamma^{-132}l^{\nu_*},
 \qquad \nu_*=22+11\cdot184+2 .
\]

\smallskip\noindent\textit{Step 3. Separation and inversion.}
Connect two sites failing the local estimate if their distance in
the base lattice is less than $l^2$. A simple path in a connected
component satisfies Theorem~\ref{thm:chain} with $\Gamma=l^2$ and
$K=K_l$. Thus each component has diameter at most
\[
 Cl^2\gamma^{-31}l^{2\cdot234}K_l
 \le C\gamma^{-163}l^{2+2\cdot234+\nu_*}\le l^{C_1}.
\]
The last inequality holds for $l\ge N_b$ since
$C_1>2+2\cdot234+\nu_*$ and $N_b$ is chosen after $\gamma$.
Different components are separated by at least $l^2$. This verifies
the separation hypothesis in the multiscale lemma of Berti and
Bolle \cite{BB12,BB10}. The remaining hypotheses are the coefficient
bound and the $L^2$ inverse bound for the larger operator.
Appendix~\DiskRef{app:fact08}{H} gives the precise matrix estimate.
The induction starts with a Neumann series for
$N_b\le M\le N_b^\chi$ by \eqref{eq:cap-main}. Since $l<M$,
the exclusions at the smaller scales are already available.
The induction over all integer radii, with the rounding of $l$
and the simultaneous choice of $m$, is carried out in
Appendix~\DiskRef{app:fact02}{B}. The corresponding argument for a
fixed potential is given in Appendix~\DiskRef{app:fact12}{L}.

Apply this result at zero shift with $M=R_{n+1}$. By
Lemma~\ref{lem:flow}, $\mes(\Omega\setminus J_n)\le C_GN^{4-\tau_c}$.
Summing the bounds for the sets $\Omega\setminus E_l$ over
$l\in\mathcal B_n$ gives \eqref{eq:main-loss}.
For the iteration we may use the explicit constant in
Appendix~\DiskRef{app:parameters}{X}, since there
$6B_cM_0\Lip_\Omega(V_n;L^\infty)\le1/2$ and
\DiskEqRef{eq:root-spectral-loss}{X.22} applies.
Since every singular site satisfies $|\ell|\le2BN$, the inner
rectangle $|k|_\infty\le N$, $|\ell|\le M$ contains all singular
sites. The outer rectangle $|k|_\infty\le N$, $\ell\in\Z$ gives the
whole operator \eqref{eq:cut-operator}. On $K_{n+1}$ its $L^2$
inverse has norm at most $N^{\tau_c}/2<M^{\tau_c}$. With
$p(M)=n$, the estimates \DiskEqRef{eq:hybrid-Schur-low}{X.17} and
\DiskEqRef{eq:hybrid-Schur-high}{X.18} yield
\begin{align*}
 \mathfrak D_4(\mathcal F^{-1})&\le\tfrac38 M^{\tau'+1},\\
 \mathfrak D_{S-2}(\mathcal F^{-1})&\le C M^{\tau'}
                \bigl(M^{(S-2)/4}+|T_n|_S\bigr).
\end{align*}
To estimate $|T_n|_S$, recall that at each $\omega\in K_{n+1}$
$V_n=u_n$ solves \eqref{eq:cut-main} at cutoff $N_n$. Four
applications of the ordinary elliptic estimate give, by
Appendix~\DiskRef{app:fact04}{D},
\[
 |T_n|_S\le C N_n^8(\|u_n\|_S+|\eps|F)
             \le C N^4(L_n+|\eps|F).
\]

To use \eqref{eq:schur-solve} in $Y_s$, Cauchy--Schwarz in the
three displacement indices costs two orders in $\mathfrak D$.
Since the diameter of the singular set is at most $2M$,
\[
 \mathfrak D_{S+2}(\mathcal F^{-1})\le(2M)^4\mathfrak D_{S-2}(\mathcal F^{-1}).
\]
The equation $Ax=b-(\omega\cdot\partial_\varphi)^2x-Tx$ recovers
the graph norm. Applying \DiskEqRef{eq:reconstruction-low}{X.19} and
\DiskEqRef{eq:reconstruction-high}{X.20} with $b=Ag$ and $M\le(2B+1)N$
proves \eqref{eq:main-inv}. The identities in \eqref{eq:schur-solve}
give both inverse identities on the indicated spaces.
\end{proof}

\section{Proof of Theorem~\ref{thm:main}}\label{sec:proof}\label{sec:construction}

Let $N_{n+1}=N_n^2$ as in \eqref{eq:scales}. We shall construct
solutions $u_n$ of \eqref{eq:cut-main} on decreasing compact sets
$K_n$. In order to apply Proposition~\ref{prop:inverse} at the next
step, we need to define the potential on all of $\Omega$. For this
purpose we extend the differences $u_{n+1}-u_n$ separately.

\begin{lemma}\label{inp:common-extension}
Let $K$ be a nonempty compact subset of $\R^2$. There is a linear
extension $\mathcal E_K$ of Lipschitz functions on $K$ with values in a
Banach space $Z$ such that
\begin{equation}\label{eq:extension}
 \sup_{\R^2}\|\mathcal E_Kh\|_Z\le\sup_K\|h\|_Z,\qquad
 \Lip_{\R^2}(\mathcal E_Kh;Z)\le C_E\Lip_K(h;Z).
\end{equation}
The constant $C_E$ is absolute. The same extension works for all the spaces
$X_s$ and $B_{s,m}$.
\end{lemma}

Indeed, outside $K$ one takes a partition of unity subordinate to
a Whitney covering of $\R^2\setminus K$ and assigns to each cube the
value of $h$ at a nearest point of $K$ to its center. The coefficients
of this convex combination are independent of $Z$. In particular the
extension preserves reality, the zero boundary condition and the
support in the time frequencies. We use the value of $C_E$ given
in Appendix~\DiskRef{app:fact05}{E}.

\subsection{Estimates for the correction}
Put $F=B_{S,8}(f)$ and
\[
 \begin{gathered}
 \alpha_s=\tfrac12(S-s)-2\tau_X-2,\qquad
 \beta_s=\alpha_s-\tau_X-4,\qquad p_*=S-2,\\
 B_h=2\tau_X+4,\qquad D_h=3\tau_X+10,\qquad
 \zeta=S-Q-D_h.
 \end{gathered}
\]
It follows from the choice of $S$ and $Q$ that $p_*\ge20\tau_X+100$,
$\alpha_2>\tau_c$, $\beta_Q>0$ and $\zeta>0$.

\begin{lemma}\label{lem:correction}
Suppose that $f$ is real, $|\eps|F\le1$ and the hypotheses of
Proposition~\ref{prop:inverse} hold. Let $M=N_n$, $N=M^2$,
$K'=K_{n+1}\ne\varnothing$, and suppose $[u_n]_{X_Q,K_n}\le1$ and
\begin{equation}\label{eq:high-induction}
 [V_n]_{X_2,\Omega}\le1,\qquad
 L_n\le M^{B_h},\qquad \Lip_\Omega(V_n;X_S)\le M^{D_h}.
\end{equation}
For $N_0$ sufficiently large there is a real solution $u_{n+1}$
of \eqref{eq:cut-main} with $n$ replaced by $n+1$ on $K'$. The
difference $h=u_{n+1}-u_n$ satisfies
\begin{align}
 \sup_{K'}\|h\|_s&\le K N^{-\alpha_s},\qquad
 \Lip_{K'}(h;X_s)\le K N^{-\beta_s},\quad 2\le s\le S,
                                    \label{eq:h-bounds}\\
 [h]_{B_{Q-4,6},K'}&\le C\bigl([h]_{X_Q,K'}+M^{-\zeta}\bigr).
                                    \label{eq:h-ordinary}
\end{align}
The constants $K,C$ are independent of $n$ and $K'$.
\end{lemma}

\begin{proof}
Write $u=u_n(\omega)$ and $P=P_N$. Since $V_n=u$ on $K'$, the
equation for $u+h$ is equivalent to
\begin{equation}\label{eq:fixed-map}
 \begin{aligned}
 h&=-G(r+R_u(h)),\\
 r&=-A^{-1}Q_{n+1},\qquad Q_{n+1}=(P-P_M)(\eps f-u^3),\\
 R_u(h)&=A^{-1}P(3uh^2+h^3).
 \end{aligned}
\end{equation}
Here $G$ is the inverse in \eqref{eq:main-inv}. The occurrence of
$P-P_M$ in the expression for $r$ is a consequence of the equation
at $M$. By Lemma~\ref{lem:products},
\[
 \|r\|_2\le CM^{-p_*}(1+L_n),\qquad \|r\|_S\le C(1+L_n).
\]
Let $\kappa=A_IN^{\tau_X}$ and
$\Lambda=2N^{p_*/4}(1+L_n+|\eps|F)$. Since $L_n\le N^{\tau_X+2}$,
we have
\[
 d=2\kappa\sup_{K'}\|r\|_2\le CN^{-\alpha_2}.
\]
On the closed ball $\|h\|_2\le d$ of $PX_2$ the right hand side of
\eqref{eq:fixed-map} has Lipschitz constant at most
$C\kappa(\|u\|_2+d)d\le1/4$ and maps the ball into itself.
Starting with $h^{(0)}=0$, the successive approximations satisfy
\[
 \|h^{(i+1)}\|_S
 \le C\kappa\bigl(\|r\|_S+\Lambda\|r\|_2+(L_n+\Lambda)d^2\bigr)
                           +\tfrac14\|h^{(i)}\|_S .
\]
In deriving this inequality we have used the second estimate in
\eqref{eq:main-inv} and absorbed the term with coefficient
$C\kappa(\|u\|_2+d)d$. The first term is bounded by $CN^{2\tau_X+2}$.
The iterates converge in $X_2$. Passing to the limit coefficient by
coefficient and using Fatou's lemma gives $\|h\|_S\le CN^{2\tau_X+2}$.
The solution is real since all the operators in \eqref{eq:fixed-map}
preserve real functions.

Let primes denote the quantities at another frequency in $K'$ and
write $L=A^{-1}H_{N,V_n}$. Subtracting the two equations before
applying the inverse gives
\[
 h-h'=-G\{r-r'+(L-L')h'+R_u(h)-R_{u'}(h')\}.
\]
Put $\delta=|\omega-\omega'|_\infty$ and
$D_s=\|h-h'\|_s/\delta$. The force cancels in $r-r'$.
The difference of the two time multipliers is bounded on $PX_s$
by $4\sqrt2 WN^2\delta$. Hence, by \eqref{eq:product},
\[
 D_2\le C\kappa\{M^{-p_*}(1+M^{D_h})+N^2d+d^2\}+\tfrac14D_2
       \le CN^{-\beta_2}+\tfrac14D_2 .
\]
In $X_S$ the contribution of the time multipliers is bounded by $CN^2\|h'\|_S$ before applying $G$. The remaining terms
are estimated by the same product inequality, giving
\[
 \begin{aligned}
 D_S\le{}&\tfrac14D_S+C\kappa\bigl(1+M^{D_h}
 +N^2\sup_{K'}\|h\|_S+(L_n+\sup_{K'}\|h\|_S)D_2\\
 &\hspace{37mm}+\Lambda(M^{-p_*}(1+M^{D_h})+N^2d+dD_2)\bigr).
 \end{aligned}
\]
It follows that $D_S\le CN^{3\tau_X+6}$. Interpolating both the
norms and the difference quotients between $2$ and $S$ proves
\eqref{eq:h-bounds}.

It remains to prove \eqref{eq:h-ordinary}. By the hypothesis at
index $Q$ and \eqref{eq:h-bounds},
$[u_{n+1}]_{X_Q,K'}\le1+2KN^{-\beta_Q}\le2$.
The support of $Q_{n+1}$ in $|k|_\infty>M$ gives
\[
 [Q_{n+1}]_{B_{Q-2,4},K'}
 \le M^{-(S-Q)}[\eps f-u^3]_{B_{S-2,4},K'}
 \le CM^{-(S-Q)}(1+M^{D_h}).
\]
The last inequality follows from the ordinary product estimate and
(5.14) in Appendix~\DiskRef{app:fact01}{A} applied to $u$. This is the
two-frequency version of \DiskEqRef{eq:source-tail}{X.7}. In the equation
\[
 Ah=-(\omega\cdot\partial_\varphi)^2h-P_N((u+h)^3-u^3)+Q_{n+1},
\]
we estimate first two and then four ordinary derivatives of the
right hand side. At each step the time derivative requires two additional
derivatives in the phase variables. Using (5.16)--(5.18) of
Appendix~\DiskRef{app:fact01}{A}, we obtain
\[
 [h]_{B_{Q-4,6},K'}\le C_O\bigl([h]_{X_Q,K'}+
                            [Q_{n+1}]_{B_{Q-2,4},K'}\bigr).
\]
This proves \eqref{eq:h-ordinary}.
\end{proof}

\subsection{Construction of the solutions}
\begin{proof}[Proof of Theorem~\ref{thm:main}]
We prove \eqref{eq:conclusion-budgets} for any given $a,b>0$.
Fix $C_I\ge\max(2,A_I)$, then the constants $C,K$ in
Proposition~\DiskRef{inp:history-construction}{X.7}, the constants $C_T,C_O$
in the ordinary derivative estimates, and $D_q,D_0$ in
\DiskEqRef{eq:ordinary-smallness}{X.35}. Write $\widehat b=\min\{b,A_\Omega/2\}$.
Choose $\gamma>0$ so small
that Theorem~\ref{thm:chain} gives
$\mes(\Omega\setminus\mathcal G_\gamma)\le\widehat b/16$ and then
choose $N_b\ge\max(2,N_*(\gamma))$ such that
$1/(N_b-1)\le\widehat b/16$. Put $e_4=|\eps|B_{S-2,4}(f)$.

\smallskip\noindent\textit{Step 1. The initial solution.}
Take $0<\eta\le1$ small and $N_0\ge N_b$ large, in this order.
The precise inequalities are \DiskEqRef{eq:P1}{P1}, \DiskEqRef{eq:iteration-initial-scale}{X.25} and \DiskEqRef{eq:P2}{P2}.
In particular $t_0=\eta/(4C_E)$ satisfies $(1+C_E)t_0\le a/4$.
At the fixed cutoff $N_0$, Lemma~\ref{lem:flow} with zero potential
allows us to choose $g_0>0$ so that the compact set
\[
 K_0=\{\omega\in\Omega\cap\mathcal G_\gamma:
          \dist(0,\spec H_{N_0,0}(\omega))\ge g_0\}
\]
has complementary measure at most $\widehat b/8$ in $\Omega$.
On $K_0$ the multipliers of $H_{N_0,0}^{-1}A$ have moduli bounded by
$1+2W^2N_0^2/g_0$. They depend Lipschitz continuously on $\omega$,
with a uniform bound at this fixed cutoff. Thus for $|\eps|$
sufficiently small the map
\[
 v\longmapsto H_{N_0,0}^{-1}P_{N_0}(\eps f-v^3)
\]
is a contraction on a small ball of $P_{N_0}X_S$. Its fixed point
$u_0=h_0$ satisfies
\[
 \sup_{K_0}\|h_0\|_S\le t_0,\qquad
 \Lip_{K_0}(h_0;X_S)\le t_0,\qquad
 [h_0]_{B_{Q-4,6},K_0}\le C_O(2t_0+e_4).
\]
For the last two estimates subtract the equations at two frequencies
and apply the elliptic estimates as in Lemma~\ref{lem:correction}.
We use the choice \DiskEqRef{eq:P3}{P3}--\DiskEqRef{eq:P4}{P4} throughout the proof.

\smallskip\noindent\textit{Step 2. The induction.}
Assume that $u_i$ has been constructed on $K_i$ for $0\le i\le n$
and that $h_i=u_i-u_{i-1}$ satisfies \eqref{eq:h-bounds} and
\eqref{eq:h-ordinary} for $1\le i\le n$. Define
\begin{equation}\label{eq:sum-extensions}
 V_j=\sum_{i=0}^j\mathcal E_{K_i}h_i,\qquad 0\le j\le n .
\end{equation}
Since $K_j\subset K_i$ for $i\le j$, $V_j=u_j$ on $K_j$. In
estimating the sum we incur the constant $C_E$ only once.
Indeed, using $\sum_{i\ge1}N_i^{-t}\le N_0^{-2t}/(1-N_0^{-t})$
for $t>0$, we obtain
\[
 \max\{\sup_\Omega\|V_j\|_2,\Lip_\Omega(V_j;X_2)\}
 \le C_E\biggl(t_0+K\sum_{i\ge1}N_i^{-\beta_2}\biggr)\le\eta/2 .
\]
At $s=S$ the powers of $N_i$ on the right of \eqref{eq:h-bounds} are
$B_h-2$ and $D_h-4$, respectively. For example, for $j\ge1$,
\[
 \sup_\Omega\|V_j\|_S\le t_0+K\sum_{i=1}^j N_i^{B_h-2}
 \le t_0+2KN_j^{B_h-2}\le N_j^{B_h}.
\]
Here $N_j\ge N_0^2$ and we used \DiskEqRef{eq:iteration-initial-scale}{X.25}.
The same summation with $C_E K$ and $D_h-4$ bounds the Lipschitz
seminorm by $N_j^{D_h}$. This verifies \eqref{eq:high-induction}.

We verify the remaining assumptions of Proposition~\ref{prop:inverse}.
First $6M_0M_1\le\frac32B_c C_{\rm emb}^2\eta^2\le1/2$. For
$j\le m\le n$,
\[
 \sup_\Omega\|3V_m^2-3V_j^2\|_\infty
 \le3C_{\rm emb}^2\eta K\sum_{i=j+1}^mN_i^{-\alpha_2}
 \le R_{j+1}^{-\tau_c}.
\]
Here we used $\alpha_2>\tau_c$ and \DiskEqRef{eq:P2}{P2}.
We also have
$\sup_{K_n}\|u_n\|_2+|\eps|B_{2,8}(f)\le\eta/2+1\le2$ and
\[
 [u_j]_{X_Q,K_j}\le2t_0+2K\sum_{i=1}^jN_i^{-\beta_Q}\le A_*,
 \qquad R_*=A_*+e_4\le1,
\]
where $A_*$ is defined in \DiskEqRef{eq:ordinary-budgets}{X.33}.
In particular the hypothesis at index $Q$ in Lemma~\ref{lem:correction}
holds. Keeping the dependence on $R_*$ in the estimate of the source
as in \DiskEqRef{eq:ordinary-source-bounds}{X.34} gives
\[
 [Q_i]_{B_{Q-2,4},K_i}
 \le C_T(e_4+2R_*^2)N_{i-1}^{-\zeta},\qquad 1\le i\le j.
\]
Since $q+4=Q-4$, summing the estimates for the ordinary derivatives
of the corrections gives
\[
 \sup_\Omega B_{q+4,6}(V_j)
 \le C_O\biggl(A_*+e_4+
    C_T(e_4+2R_*^2)\sum_{i=1}^j N_{i-1}^{-\zeta}\biggr)
 \le\mathcal C .
\]
Since $V_j$ vanishes on the boundary, both $3V_j^2$ and its normal
derivative vanish there. Lemma~\ref{lem:boundary}, the product
estimate in $B_{q+4,6}$ and \DiskEqRef{eq:ordinary-smallness}{X.35} give
\eqref{eq:cap-main}. This use of \eqref{eq:sum-extensions} is
important. The equation for $u_j$ gives the ordinary derivative
bounds on $K_j$ only.

We now take $K_{n+1}$ as in \eqref{eq:main-selection}. Since the
blocks $\mathcal B_i$ are disjoint, \eqref{eq:main-loss} yields
\[
 \mes(\Omega\setminus K_{n+1})\le
 \widehat b/8+\frac{1}{N_b-1}
     +C_G\sum_{i\ge1}N_i^{4-\tau_c}<\widehat b/2 .
\]
In particular $K_{n+1}$ is nonempty. Lemma~\ref{lem:correction}
gives $u_{n+1}$ and the estimates for $h_{n+1}$. The source estimate just used applies also
at $i=n+1$ since it involves only $u_n$. This completes the induction. All the smallness conditions used above are collected
and verified in Appendix~\DiskRef{app:parameters}{X}.

\smallskip\noindent\textit{Step 3. Convergence.}
Let $K_\eps=\bigcap_{n\ge0}K_n$. This is compact and the preceding
measure estimate persists in the limit. Since $\alpha_Q>\beta_Q>0$,
the series $\sum_{i\ge0}h_i$ converges on $K_\eps$ to a real function
$U_\eps$ satisfying
\[
 [U_\eps]_{X_Q,K_\eps}
 \le(1+C_E)\biggl(t_0+K\sum_{i\ge1}N_i^{-\beta_Q}\biggr)\le a/2 .
\]
By \eqref{eq:product}, $u_n^3\to U_\eps^3$ in $X_Q$. For any
$k\in\Z^2$, the $k$th coefficient of $P_{N_n}u_n^3$ equals that
of $u_n^3$ for all sufficiently large $n$. Passing to the limit in
\eqref{eq:cut-main} gives \eqref{eq:profile} in $Y_{Q-2}$.

Rotation invariance and Sobolev embedding give
$X_Q\subset H^Q(\T^2;E)\subset C^2(\T^2;E)$ and
$Y_{Q-2}\subset C(\T^2;L^2(D))$. Thus the equation holds at every
phase. Evaluating along $\varphi_0+\omega t$ proves the assertions
about $u(t,x)$ and the boundary condition.

Finally set $a_j=2^{-j}$, $b_j=2^{-j}\min(1,A_\Omega/4)$ and
choose a strictly decreasing sequence $d_j\downarrow0$ with
$0<d_j\le\eps_0(a_j,b_j,f,I)$. For $d_{j+1}<|\eps|\le d_j$ take
the solution constructed with $a_j,b_j$. At $\eps=0$ take the zero
solution on $\Omega$. This proves \eqref{eq:zero-limit}.
\end{proof}

\begin{remark}
For the membrane described in the introduction, taking the inner
product of \eqref{eq:physical} with $u_t$ gives
\begin{equation}\label{eq:work}
 \frac{d}{dt}\mathcal E(t)=\eps\int_D f(\varphi_0+\omega t,x)
                                              u_t(t,x)\dd x .
\end{equation}
Indeed $u_t$ has zero trace and $E\subset L^\infty(D)$ allows
differentiation of the quartic term. The boundedness of $u$ and $u_t$ in $E$ implies that
$\mathcal E(t)$ remains bounded for all time. The external pressure
can therefore do work over a finite interval, but its mean power
along a response solution tends to zero. Indeed,
\[
 \frac{\eps}{T}\int_0^T\!\!\int_D f(\varphi_0+\omega t,x)u_t(t,x)
                    \dd x\dd t
 =\frac{\mathcal E(T)-\mathcal E(0)}{T}\longrightarrow0
 \qquad(T\to\infty).
\]
\end{remark}

\bigskip
\noindent\textbf{Use of artificial intelligence and formal verification.}
The author designed the overall proof strategy. Pharos, ChatGPT and
Codex developed many of the detailed arguments throughout the paper,
including the estimates for Bessel zeros, the separation of nearly
resonant modes, the multiscale estimates for the inverse of the
linearized operator, and the convergence of the nonlinear iteration.
These tools also helped write the formal proofs checked by Lean,
draft and revise the manuscript, and check references. The author
subsequently checked the statements and proofs of the technical
lemmas on Bessel zeros by hand.

\clearpage
\begingroup
\small
\phantomsection

\endgroup

\ifdefined\DiskWithAppendices
\ifdefined\DiskWithAppendices
\else
\documentclass[11pt]{article}
\usepackage[a4paper,margin=1in]{geometry}
\usepackage{amsmath,amssymb,amsthm,mathtools,bm}
\usepackage{microtype}
\usepackage{enumitem}
\usepackage{color}
\definecolor{journal}{rgb}{0.03,0.20,0.36}
\usepackage[colorlinks=true,linkcolor=blue,citecolor=blue,urlcolor=blue,bookmarksnumbered=true]{hyperref}
\hypersetup{hypertexnames=false}
\newtheorem{theorem}{Theorem}[section]
\newtheorem{proposition}[theorem]{Proposition}
\newtheorem{lemma}[theorem]{Lemma}
\newtheorem{corollary}[theorem]{Corollary}

\newtheorem{remark}[theorem]{Remark}
\newtheorem{definition}[theorem]{Definition}
\newcommand{\R}{\mathbb R}
\newcommand{\C}{\mathbb C}
\newcommand{\N}{\mathbb N}
\newcommand{\Z}{\mathbb Z}
\newcommand{\T}{\mathbb T}
\newcommand{\D}{D}
\newcommand{\X}{X}
\newcommand{\Y}{Y}
\newcommand{\eps}{\varepsilon}
\newcommand{\ip}[2]{\left\langle #1,#2\right\rangle}
\newcommand{\norm}[1]{\left\lVert #1\right\rVert}
\newcommand{\abs}[1]{\left\lvert #1\right\rvert}
\newcommand{\Bnorm}[3]{B_{#1,#2}(#3)}
\newcommand{\dd}{\,\mathrm d}
\newcommand{\supp}{\operatorname{supp}}
\newcommand{\Lip}{\operatorname{Lip}}
\newcommand{\Id}{\operatorname{Id}}
\newcommand{\diag}{\operatorname{diag}}
\newcommand{\Span}{\operatorname{span}}
\newcommand{\dist}{\operatorname{dist}}
\newcommand{\mes}{\operatorname{meas}}
\newcommand{\spec}{\operatorname{spec}}
\newcommand{\diam}{\operatorname{diam}}

\usepackage{graphicx}
\usepackage{mathrsfs}
\setcounter{tocdepth}{1}
\setlength{\emergencystretch}{2em}
\newsavebox{\proofmathbox}
\newlength{\proofmathwidth}
\newcommand{\fitmath}[2][0pt]{\begingroup
\setlength{\proofmathwidth}{\dimexpr\linewidth-#1\relax}
\sbox{\proofmathbox}{$\displaystyle #2$}%
\ifdim\wd\proofmathbox>\proofmathwidth
\resizebox{\proofmathwidth}{!}{\usebox{\proofmathbox}}%
\else\usebox{\proofmathbox}\fi\endgroup}
\hypersetup{pdftitle={Appendices to Quasi-periodic response solutions for the cubic Klein-Gordon equation on the disk},pdfauthor={Yingdu Dong},bookmarksdepth=2}
\numberwithin{equation}{section}
\makeatletter
\renewcommand*\l@section[2]{%
  \ifnum\c@tocdepth>\z@
    \addvspace{.34em}%
    \@dottedtocline{1}{0em}{2.15em}{#1}{#2}%
  \fi}
\makeatother
\pagestyle{plain}
\setlength{\parindent}{1.4em}
\raggedbottom
\newcommand{\DiskRef}[2]{#2}
\newcommand{\DiskEqRef}[2]{\textup{(#2)}}
\begin{document}
\setcounter{page}{20}
\begin{center}
  {\large\bfseries Appendices to\par}
  \smallskip
  {\large Quasi-periodic response solutions for the cubic\\
   Klein--Gordon equation on the disk\par}
  \smallskip
  Yingdu Dong
\end{center}
\renewcommand{\contentsname}{Contents of the appendices}
\fi
\ifdefined\DiskWithAppendices\clearpage\fi
\phantomsection\label{sec:contents}
\pdfbookmark[1]{Contents}{fullcontents}
\tableofcontents
\medskip
\noindent\textit{Equations in Appendices A--U are numbered separately
within each appendix.}
\clearpage
\appendix

\section{Nonlinear corrections and passage to the limit}\label{app:fact01}
We prove the estimates for the successive Galerkin approximations. The
linear hypothesis is a tame estimate at the preceding approximation.
We apply the inverse at one frequency to the difference of two
equations. This gives the Lipschitz estimate for the correction
without any regularity assumption on the inverse as a function of
the frequency.

\phantomsection\addcontentsline{toc}{subsection}{Statement}
\subsubsection*{1. The Galerkin equations and the inverse hypothesis}
Let \(D=\{x\in\mathbb R^2:|x|_2<1\}\)\allowbreak{}, \(A=1-\Delta_D\)\allowbreak{}, and \(E=H^2(D)\cap H_0^1(D)\)\allowbreak{}, with norm \(\|Av\|_{L^2(D)}\)\allowbreak{}. Let \(e_{\ell,r}\)\allowbreak{}, \(\ell\in\mathbb Z,r\ge1\)\allowbreak{}, be the normalized Dirichlet Fourier--Bessel basis, and put \(\mu_{\ell,r}=(1+j_{|\ell|,r}^2)^{1/2}\)\allowbreak{}, where \(j_{m,r}\)\allowbreak{} is the \(r\)\allowbreak{}-th positive zero of \(J_m\)\allowbreak{}. All torus measures are normalized. For real functions of \((\varphi,x)\in\mathbb T^2\times D\)\allowbreak{}, set

\begin{equation*}
\fitmath[0pt]{\begin{gathered}
\|v\|_s^2=\sum_{k\in\mathbb Z^2,\ell\in\mathbb Z,r\ge1} (1+|k|_2^2+\ell^2)^s\mu_{\ell,r}^4|v_{k,\ell,r}|^2, \\
 |g|_s^2=\sum_{k,\ell,r}(1+|k|_2^2+\ell^2)^s|g_{k,\ell,r}|^2.
\end{gathered}}
\end{equation*}
For each real \(s\ge0\)\allowbreak{}, the corresponding real Hilbert spaces are \(X_s,Y_s\)\allowbreak{}. Write \(\mathbb N=\{1,2,\ldots\}\)\allowbreak{}, \(\mathcal Z=\mathbb Z^2\times\mathbb Z\times\mathbb N\)\allowbreak{}, and, for \(z=(k,\ell,r)\in\mathcal Z\)\allowbreak{}, set \(\mu_z=\mu_{\ell,r}\)\allowbreak{}. For any coordinate subset \(I\subset\mathcal Z\)\allowbreak{}, \(P_I\)\allowbreak{} denotes its orthogonal coordinate projection in the Fourier--Bessel coefficient representation. For a bounded scalar function \(w\)\allowbreak{}, \(M_w\)\allowbreak{} denotes multiplication by \(w\)\allowbreak{}. The time projector \(P_N\)\allowbreak{} retains exactly \(|k|_\infty\le N\)\allowbreak{}, all angular signs, and every radial index. Write \(\mathcal E_N=P_NX_2\)\allowbreak{}. Every Lipschitz seminorm below compares arbitrary pairs using \(|\omega-\omega'|_\infty\)\allowbreak{}; disconnected sets cause no change. The seminorm is zero on a singleton.

Fix a compact parameter region \(\mathcal O\subset\{\omega:|\omega|_2\le W\}\)\allowbreak{}, \(W<\infty\)\allowbreak{}, numbers

\begin{equation*}
\fitmath[0pt]{\tau\ge1,\quad 0\le\delta\le\tfrac14,\quad C_I\ge1,\quad 0<\eta\le1,\quad 4\le Q<S<\infty,}
\end{equation*}
and assume, with \(p=S-2\)\allowbreak{},

\begin{equation*}
\fitmath[50pt]{p\ge20\tau+100,\qquad S>Q+6\tau+12.}
\tag{1.1}
\end{equation*}
Define

\begin{equation*}
\fitmath[50pt]{B=2\tau+4,\quad D_h=3\tau+10,\quad \alpha_s=\frac{S-s}{2}-2\tau-2,\quad \beta_s=\frac{S-s}{2}-3\tau-6.}
\tag{1.2}
\end{equation*}
In particular \(\beta_Q>0\)\allowbreak{}, \(\alpha_s=\beta_s+\tau+4\)\allowbreak{}, and \(\alpha_2-\tau>0\)\allowbreak{}. Let real \(f\in Y_S\)\allowbreak{} and \(\varepsilon\in\mathbb R\)\allowbreak{} be fixed, and write \(e=|\varepsilon||f|_S\)\allowbreak{}. There is no boundary condition on \(f\)\allowbreak{}, nor any higher spectral-domain requirement. Define

\begin{equation*}
\fitmath[50pt]{F_\omega(v)=v+A^{-1}(\omega\cdot\partial_\varphi)^2v +A^{-1}v^3-\varepsilon A^{-1}f.}
\tag{1.3}
\end{equation*}
There is a constant \(C\ge1\)\allowbreak{}, depending only on \(S,W,C_I\)\allowbreak{} and the disk, chosen in the proof to dominate the finitely many endpoint product constants and numeric factors. It is fixed before choosing the starting scale. Put

\begin{equation*}
\fitmath[50pt]{C_E=22464,\qquad K=2^{16}C^{20},\qquad T(a)=\frac{N_0^{-2a}}{1-N_0^{-a}}\quad(a>0).}
\tag{1.4}
\end{equation*}
Choose an integer \(N_0\ge2\)\allowbreak{} satisfying

\begin{equation*}
\fitmath[50pt]{K N_0^{-2(\alpha_2-\tau)}\le\tfrac14, \qquad C_E K N_0^{-4}\le\tfrac14, \qquad C_E K T(\beta_2)\le\tfrac\eta4.}
\tag{1.5}
\end{equation*}
Such a finite choice exists. Set \(N_n=N_0^{2^n}\)\allowbreak{}.

\textbf{Initial assumptions.} Fix a compact set \(K_0\subset\mathcal O\)\allowbreak{} of positive area and a number \(g_0>0\)\allowbreak{} such that

\begin{equation*}
\fitmath[50pt]{|\mu_{\ell,r}^2-(\omega\cdot k)^2|\ge g_0 \quad(\omega\in K_0,\ |k|_\infty\le N_0, \ell\in\mathbb Z,r\ge1).}
\tag{1.6}
\end{equation*}
Put

\begin{equation*}
\fitmath[0pt]{\kappa_0=1+2W^2N_0^2/g_0,\quad T_0=4\sqrt2 WN_0^2,\quad t_0=\eta/(4C_E),}
\end{equation*}
and require the explicit smallness condition

\begin{equation*}
\fitmath[50pt]{e\le\min\left\{1,\ \frac1{4\sqrt C\,\kappa_0^{3/2}}, \frac{t_0}{6\kappa_0^2(1+T_0)}\right\}.}
\tag{1.7}
\end{equation*}
\textbf{Assumption \(O\) (frequency selection and tame inverse).} Let nonnegative numbers \(m_n\)\allowbreak{}, \(n\ge1\)\allowbreak{}, be given with

\begin{equation*}
\fitmath[50pt]{\sum_{n\ge1}m_n<|K_0|.}
\tag{1.8}
\end{equation*}
For each \(n\ge0\)\allowbreak{}, write \(M=N_n\)\allowbreak{}, \(N=N_{n+1}=M^2\)\allowbreak{}. For every real map \(V:\mathcal O\to P_MX_S\)\allowbreak{} and compact \(K'\subset\mathcal O\)\allowbreak{} satisfying

\begin{equation*}
\fitmath[50pt]{\sup_{\mathcal O}\|V\|_2\le\eta,\quad \operatorname{Lip}_{\mathcal O}(V;X_2)\le\eta,\quad \sup_{\mathcal O}\|V\|_S\le M^B,\quad \operatorname{Lip}_{\mathcal O}(V;X_S)\le M^{D_h},}
\tag{1.9}
\end{equation*}
and \(P_MF_\omega(V(\omega))=0\)\allowbreak{} on \(K'\)\allowbreak{}, the inverse hypothesis provides a closed subset \(K''\subset K'\)\allowbreak{} with

\begin{equation*}
\fitmath[50pt]{|K'\setminus K''|\le m_{n+1}.}
\tag{1.10}
\end{equation*}
At each \(\omega\in K''\)\allowbreak{}, let

\begin{equation*}
\fitmath[0pt]{H_{N,V}(\omega)=A+(\omega\cdot\partial_\varphi)^2 +3P_N M_{V(\omega)^2}P_N}
\end{equation*}
on \(P_NL^2(\mathbb T^2;E)\)\allowbreak{}, as an operator on \(P_NL^2\)\allowbreak{}. This operator is required to be invertible there. Its preconditioned inverse

\begin{equation*}
\fitmath[0pt]{G_{N,V}(\omega)=H_{N,V}(\omega)^{-1}A}
\end{equation*}
is required to preserve \(\mathcal E_N\)\allowbreak{}, with

\begin{equation*}
\fitmath[50pt]{\|G_{N,V}(\omega)g\|_2\le\kappa\|g\|_2, \qquad \|G_{N,V}(\omega)g\|_S \le\kappa(\|g\|_S+\Lambda\|g\|_2),}
\tag{1.11}
\end{equation*}
the latter including membership in \(P_NX_S\)\allowbreak{} for every \(g\in P_NX_S\)\allowbreak{}, where

\begin{equation*}
\fitmath[50pt]{1\le\kappa\le C_I N^\tau,\qquad 0\le\Lambda\le C_I N^{\delta p} (1+\sup_{\mathcal O}\|V\|_S+e).}
\tag{1.12}
\end{equation*}
The hypothesis concerns \(V\) and \(K'\) at the old cutoff.
We require no Lipschitz estimate on the inverse. In (1.12) one
may replace \(e\) by a prescribed \(e_{\rm inv}\) satisfying
\(e\le e_{\rm inv}\le1\). If a stronger norm of the forcing enters
the inverse estimate, the corresponding bound on \(e_{\rm inv}\)
is an additional hypothesis.

\textbf{Conclusion.} There exist nested nonempty compact sets \(K_n\subset K_0\)\allowbreak{}, real exact time-Galerkin families \(u_n:K_n\to P_{N_n}X_S\)\allowbreak{}, and corrections

\begin{equation*}
\fitmath[0pt]{h_0=u_0,\qquad h_n=u_n-u_{n-1}|_{K_n}\quad(n\ge1),}
\end{equation*}
satisfying

\begin{equation*}
\fitmath[50pt]{Au_n+(\omega\cdot\partial_\varphi)^2u_n+P_{N_n}(u_n^3) =\varepsilon P_{N_n}f.}
\tag{1.13}
\end{equation*}
The initial correction has separate \(X_S\)\allowbreak{} supremum and Lipschitz bounds at most \(t_0\)\allowbreak{}. For every \(n\ge1\)\allowbreak{} and \(2\le s\le S\)\allowbreak{},

\begin{equation*}
\fitmath[50pt]{\sup_{K_n}\|h_n\|_s\le K N_n^{-\alpha_s},\qquad \operatorname{Lip}_{K_n}(h_n;X_s)\le K N_n^{-\beta_s}.}
\tag{1.14}
\end{equation*}
For each \(K_n\)\allowbreak{} choose the single extension \(E_{K_n}\)\allowbreak{} of \hyperref[app:fact05]{Appendix~E}, and define on \(\mathbb R^2\)\allowbreak{}

\begin{equation*}
\fitmath[50pt]{V_n=\sum_{j=0}^n E_{K_j}h_j.}
\tag{1.15}
\end{equation*}
This is one extension family for all the displayed norms. It preserves reality, the Dirichlet trace, and the cutoff \(P_{N_n}\)\allowbreak{}. It agrees with \(u_n\)\allowbreak{} on \(K_n\)\allowbreak{}, and satisfies (1.9), in fact with both low bounds at most \(\eta/2\)\allowbreak{}, on all of \(\mathbb R^2\)\allowbreak{}. Its increments have the supremum bounds in (1.14) and the Lipschitz bounds multiplied by \(C_E\)\allowbreak{}. This factor is applied once to each increment; an earlier extension is not extended again.

For every \(2\le s\le Q\)\allowbreak{}, \(V_n\)\allowbreak{} converges uniformly in \(X_s\)\allowbreak{}, with a common limit \(V_\infty\)\allowbreak{} and

\begin{equation*}
\fitmath[50pt]{\sup\|V_\infty\|_s\le t_0+K T(\alpha_s),\qquad \operatorname{Lip}(V_\infty;X_s) \le C_E(t_0+K T(\beta_s)).}
\tag{1.16}
\end{equation*}
The analogous tail bounds replace \(N_0\)\allowbreak{} by \(N_n\)\allowbreak{} in \(T\)\allowbreak{}, since the omitted terms start with \(N_{n+1}=N_n^2\)\allowbreak{}. The compact set

\begin{equation*}
\fitmath[50pt]{K_\infty=\bigcap_{n\ge0}K_n \quad\hbox{satisfies}\quad |K_\infty|\ge |K_0|-\sum_{n\ge1}m_n>0.}
\tag{1.17}
\end{equation*}
For every \(\omega\in K_\infty\)\allowbreak{}, \(u_\infty(\omega)=V_\infty(\omega)\)\allowbreak{} is a real zero-Dirichlet solution of the original equation

\begin{equation*}
\fitmath[50pt]{Au_\infty+(\omega\cdot\partial_\varphi)^2u_\infty +u_\infty^3=\varepsilon f}
\tag{1.18}
\end{equation*}
in \(Y_{Q-2}\), hence also in distributions. The equation is
required only on \(K_\infty\), and the convergence in (1.16)
is for \(s\le Q\).

For instance, one can take \(m_n=\Gamma N_n^{-\sigma}\) if
\(\sigma>0\), \(\Gamma T(\sigma)<|K_0|\), and the exclusions in
\(O\) satisfy this bound.

\subsubsection*{5. Ordinary Sobolev estimates for the corrections}

Let an integer \(q\ge0\)\allowbreak{} be fixed, put \(J=q+8\)\allowbreak{}, and suppose \(J\le Q\)\allowbreak{}. Let \(R_\theta\)\allowbreak{} be planar rotation. For \(a\ge0\)\allowbreak{} and spatial orders \(r=2,4,6\)\allowbreak{}, define

\begin{equation*}
\fitmath[0pt]{B_{a,r}(v)=\|v(\varphi,R_\theta x)\|_{H^a(\mathbb T^3;H^r(D))}.}
\end{equation*}
The ordinary spatial norm is the sum in quadrature of the \(L^2\)\allowbreak{} norms of all ordered Cartesian derivative tensors through order \(r\)\allowbreak{}, as in \hyperref[app:fact06]{Appendix~F}. Its rotation invariance is used below. Assume additionally

\begin{equation*}
\fitmath[50pt]{f\in B_{S-2,4},\qquad e_4=|\varepsilon|B_{S-2,4}(f)<\infty.}
\tag{5.1}
\end{equation*}
The membership is required even at \(\varepsilon=0\)\allowbreak{}. In combination with the main statement the precise forcing space is \(Y_S\cap B_{S-2,4}\)\allowbreak{}. No boundary trace or power of the Dirichlet Laplacian is imposed on \(f\)\allowbreak{}.

For a family \(v\)\allowbreak{} on a compact parameter set \(K\)\allowbreak{}, write \([v]_{Z,K}=\sup_K\|v\|_Z+\operatorname{Lip}_K(v;Z)\)\allowbreak{}. Set the following explicit scalar bounds:

\begin{equation*}
\fitmath[0pt]{a_0=2t_0,\quad a_n=2K N_n^{-\beta_J}\ (n\ge1),\quad A_*=2t_0+2K T(\beta_J),\quad R_*=A_*+e_4,}
\end{equation*}

\begin{equation*}
\fitmath[50pt]{\zeta=S-J-D_h>0.}
\tag{5.2}
\end{equation*}
The positivity follows from \(S>J+6\tau+12\)\allowbreak{} and \(D_h=3\tau+10\)\allowbreak{}. There are finite constants \(C_T,C_O\)\allowbreak{}, depending only on \(S,q,R_*,W\)\allowbreak{} and the disk, such that the \textbf{actual sources}

\begin{equation*}
\fitmath[50pt]{Q_n=(P_{N_n}-P_{N_{n-1}})(\varepsilon f-u_{n-1}^3) \quad\hbox{on }K_n\quad(n\ge1)}
\tag{5.3}
\end{equation*}
satisfy

\begin{equation*}
\fitmath[50pt]{[h_n]_{X_J,K_n}\le a_n,\qquad [Q_n]_{B_{J-2,4},K_n}\le b_n :=C_T(e_4+2R_*^2)N_{n-1}^{-\zeta}.}
\tag{5.4}
\end{equation*}
In particular

\begin{equation*}
\fitmath[50pt]{\sum_{n\ge0}a_n\le A_*,\qquad \sum_{n\ge1}b_n\le B_*:=C_T(e_4+2R_*^2) \frac{N_0^{-\zeta}}{1-N_0^{-\zeta}}.}
\tag{5.5}
\end{equation*}
The corrections themselves have ordinary spatial regularity, with

\begin{equation*}
\fitmath[50pt]{[h_0]_{B_{J-4,6},K_0}\le c_0:=C_O(a_0+e_4),\qquad [h_n]_{B_{J-4,6},K_n}\le c_n:=C_O(a_n+b_n)\quad(n\ge1).}
\tag{5.6}
\end{equation*}
Thus \(C_*:=\sum_{n\ge0}c_n\le C_O(A_*+e_4+B_*)<\infty\)\allowbreak{}. The \textbf{same} extensions (1.15), with the same coefficients, satisfy

\begin{equation*}
\fitmath[50pt]{\sup_{\mathbb R^2} B_{q+4,6}(V_n)\le C_*,\qquad \operatorname{Lip}_{\mathbb R^2}(V_n;B_{q+4,6})\le C_E C_*,}
\tag{5.7}
\end{equation*}
and their ordinary increments have respective bounds \(c_n,C_Ec_n\)\allowbreak{}. Therefore they converge uniformly also in \(B_{q+4,6}\)\allowbreak{}, to the same \(V_\infty\)\allowbreak{}.

Here is the resulting multiplier information in the notation used below. Fix \(0\le\gamma_r<1\)\allowbreak{}. For a multiplication matrix \(T(V)\)\allowbreak{} in the time Fourier--Bessel basis, let \(|T(V)|_{q,\gamma_r}\)\allowbreak{} be the maximum of its absolute weighted row and column sums over both \(\sigma=0,2\)\allowbreak{}, with weight

\begin{equation*}
\fitmath[0pt]{(1+|k-k'|_2+|\ell-\ell'|)^q(1+|r-r'|)^{\gamma_r} (\mu_{\ell,r}/\mu_{\ell',r'})^\sigma.}
\end{equation*}
There is \(C_{q,\gamma_r}<\infty\)\allowbreak{}, depending only on the indicated orders and the disk, such that on all of \(\mathbb R^2\)\allowbreak{}

\begin{equation*}
\fitmath[50pt]{[T(3V_n^2)]_{|\cdot|_{q,\gamma_r}} \le C_{q,\gamma_r}(1+C_E)^2 C_*^2,}
\tag{5.8}
\end{equation*}

\begin{equation*}
\fitmath[50pt]{[T(3V_n^2-3V_{n-1}^2)]_{|\cdot|_{q,\gamma_r}} \le C_{q,\gamma_r}(1+C_E)^2 C_*c_n \quad(n\ge1).}
\tag{5.9}
\end{equation*}
Here the brackets denote the sum of the supremum and the Lipschitz
seminorm. The estimates also hold after any common time compression.
The smallness of the moments of order \(q\) follows from the bound
on \(C_*\). The moment of order \(S\) and the tame inverse estimate
will be obtained separately.

\subsubsection*{6. Initial spectral selection}
The initial gap set in the standard chart is obtained as follows. Suppose \(\mathcal O=\{(\rho,\rho\alpha):1\le\rho\le2,\ \alpha\in I\}\)\allowbreak{}, with a finite interval \(I=[\alpha_-,\alpha_+]\)\allowbreak{} of positive length. Put \(A_c=\max(|\alpha_-|,|\alpha_+|)\)\allowbreak{}, \(W_c=1+A_c\)\allowbreak{}, and take the Euclidean bound \(W\ge2\sqrt{1+A_c^2}\)\allowbreak{} in the main statement. Apply part 2 of \hyperref[app:fact05]{Appendix~E} with background identically zero and cutoff \(N_0\)\allowbreak{}. For any \(g_0>0\)\allowbreak{}, the set \(K_0=\{\omega\in\mathcal O:\operatorname{dist}(0,\sigma(H_{N_0,0}(\omega)))\ge g_0\}\)\allowbreak{} is compact and satisfies (1.6), and its complementary area is at most

\begin{equation*}
\fitmath[50pt]{L_0=\min\left\{\tfrac32|I|, \frac{256}{\pi^2}|I|g_0(2N_0+1)^2(N_0^2W_c^2+g_0)\right\}.}
\tag{6.1}
\end{equation*}
Thus \(L_0+\sum_{n\ge1}m_n<\tfrac32|I|\) suffices for the
initial area condition.

Put \(B_c=\max(1,A_c)\), and let \(C_{\rm emb}\) denote the norm
of the embedding \(X_2\hookrightarrow L^\infty(\mathbb T^2\times D)\).
By (4.4) the spectral flow parameter of Appendix~\ref{app:fact05}
is bounded by \(\tfrac32 B_c C_{\rm emb}^2\eta^2\).

\subsubsection*{7. Selection of the frequency sets at successive steps}
In the application it suffices to require the inverse estimate for
the approximations already constructed. We give the corresponding
hypothesis \(O_H\), keeping the sets of frequencies selected at the
previous steps.

\subsubsection*{The scales and smallness assumptions}
Use the standard chart of Section 6. Fix a chain exponent \(\tau_c>4\)\allowbreak{}, a number \(c_\Omega\ge2\)\allowbreak{}, a fixed integer \(N_b\ge2\)\allowbreak{}, an exponent \(\chi\ge1\)\allowbreak{}, a moment cap \(E_{\rm cap}>0\)\allowbreak{}, and \(0<\kappa_{\min}<1\)\allowbreak{}. In the intended disk specialization \(c_\Omega=2(1+\max(|\alpha_-|,|\alpha_+|))\)\allowbreak{}; the construction below uses only the stated lower bound on \(c_\Omega\)\allowbreak{}. The inverse-growth exponent remains \(\tau\)\allowbreak{} from Section 1 and is not identified with \(\tau_c\)\allowbreak{} or with the exponent of a Schur estimate before reconstruction.

Choose an integer \(q\ge0\)\allowbreak{}, with \(J=q+8\le Q\)\allowbreak{}, large enough for any stated technical moment in the reconstruction theorem; for example a theorem requiring order \(S_{\rm mom}\)\allowbreak{} requires \(q\ge\lceil S_{\rm mom}\rceil\)\allowbreak{}. Assume (5.1). In addition to (1.1), require

\begin{equation*}
\fitmath[50pt]{\alpha_2=\frac{S-2}{2}-2\tau-2>\tau_c.}
\tag{7.1}
\end{equation*}
Set

\begin{equation*}
\fitmath[0pt]{R_n=\lceil c_\Omega N_n\rceil,\qquad M_b=N_b^\chi, \qquad p(a)=\min\{j\ge0:a\le R_{j+1}\}\quad(a\ge N_b),}
\end{equation*}

\begin{equation*}
\fitmath[50pt]{\mathcal B_0=\{a\in\mathbb Z:N_b\le a\le R_1\},\quad \mathcal B_n=\{a\in\mathbb Z:R_n<a\le R_{n+1}\}\quad(n\ge1).}
\tag{7.2}
\end{equation*}
Require \(N_0\ge N_b\)\allowbreak{}, so these blocks partition every integer \(a\ge N_b\)\allowbreak{}, with \(p(a)=n\)\allowbreak{} on \(\mathcal B_n\)\allowbreak{}. In particular the endpoint \(a=R_{n+1}\)\allowbreak{} belongs to the block with reference index \(n\)\allowbreak{}.

Use the embedding constant \(C_{\rm emb}\)\allowbreak{} from Section 6, and impose

\begin{equation*}
\fitmath[50pt]{\frac32 B_c C_{\rm emb}^2\eta^2\le1-\kappa_{\min}, \qquad 6 C_{\rm emb}^2\eta K(c_\Omega+1)^{\tau_c} N_0^{-2(\alpha_2-\tau_c)}\le1.}
\tag{7.3}
\end{equation*}
Let \(\mathcal C=C_O(A_*+e_4+B_*)\)\allowbreak{} be the explicit scalar upper bound for \(C_*\)\allowbreak{} from Section 5. Impose the ordinary invariant bounds

\begin{equation*}
\fitmath[50pt]{C_{q,\gamma_r}(1+C_E)^2\mathcal C^2\le E_{\rm cap}, \qquad C_{0,\gamma_r}(1+C_E)^2\mathcal C^2\le M_b^{-\tau_c}/4.}
\tag{7.4}
\end{equation*}
The constant in the second inequality may be enlarged to account for the monotone inclusion \(B_{q+4,6}\subset B_{4,6}\)\allowbreak{}. These are stated numerical smallness requirements, not consequences of \(\eta\le1\)\allowbreak{} alone.

Fix a closed arithmetic set \(\mathcal D\subset\mathcal O\)\allowbreak{} with a given area loss \(|\mathcal O\setminus\mathcal D|\le m_{\rm ar}\)\allowbreak{}. Require \(K_0\subset\mathcal D\)\allowbreak{}. It can be obtained by intersecting \(\mathcal D\)\allowbreak{} with the initial linear good set of (6.1); use that intersection when checking (1.6)--(1.7).

\subsubsection*{The spectral test at a reference potential}
For each integer \(a\ge N_b\)\allowbreak{}, fix a finite family \(\mathcal I_a\)\allowbreak{} of actual coordinate compression sets with bounded time indices, including every template required by the intended local reference-counting estimate. A member can retain infinite regular radial tails; no spatial cutoff is inserted. Its operator has domain \(\{v:\sum_{z\in I}\mu_z^4|v_z|^2<\infty\}\)\allowbreak{} in \(\ell^2(I)\)\allowbreak{}. Also fix a finite shift half-window \(W_a>0\)\allowbreak{}, a positive constant \(D_a\)\allowbreak{}, and \(\zeta_a=\zeta_*a^{-2}\)\allowbreak{}, \(\zeta_*>0\)\allowbreak{}. These data, including the common lower bound for the radial spectral flow \(\kappa_{\min}\)\allowbreak{} used to choose \(D_a\)\allowbreak{}, are independent of the history length and of later families. The intended all-integer specialization uses the actual nested-hybrid template family and its spectral constant; their required enumeration and normalization are part of the independent inverse hypothesis, not given by this nonlinear proof.

For a specified whole-chart function family \(V\)\allowbreak{}, define

\begin{equation*}
\fitmath[0pt]{H_I[V](\omega,\theta) =\operatorname{diag}\{\mu_z^2-(\omega\cdot k+\theta)^2\}_{z\in I} +P_I M_{3V(\omega)^2}P_I ,}
\end{equation*}

\begin{equation*}
\fitmath[0pt]{d_a[V](\omega,\theta)=\min_{I\in\mathcal I_a} \operatorname{dist}(0,\sigma(H_I[V](\omega,\theta))),}
\end{equation*}

\begin{equation*}
\fitmath[0pt]{g_a[V](\omega) =\left|\{\theta\in[-W_a,W_a]: d_a[V](\omega,\theta)<4a^{-\tau_c}\}\right|,}
\end{equation*}

\begin{equation*}
\fitmath[50pt]{\mathcal R_a[V] =\{\omega\in\mathcal O: g_a[V](\omega)\le 2a^{-\tau_c}D_a/\zeta_a\}.}
\tag{7.5}
\end{equation*}
We take the distance to the empty spectrum to be \(+\infty\)
and \(g_a=0\) for an empty family. For the threshold \(2a^{-\tau_c}\)
we use the larger section at \(4a^{-\tau_c}\). A cover at
\(a^{-\tau_c}\) need not suffice. For each reference function \(V\),
hypothesis \(O_H\) requires \(\mathcal R_a[V]\) to be compact and
its complement in \(\mathcal O\) to have area at most \(\zeta_a\).
The same set is used at all subsequent steps.

\subsubsection*{The approximations through step \(n\)}
We call a history through step \(n\) admissible if it satisfies the following conditions.

(i) For \(0\le i\le n\) we have compact sets \(K_i\), solutions \(u_i\), corrections \(h_i\), and extensions \(V_i=\sum_{j\le i}E_{K_j}h_j\). We require (1.13), \(h_0=u_0\), \(h_i=u_i-u_{i-1}|_{K_i}\) for \(i\ge1\), the bounds (1.14) and the extension estimates of Section~4.

(ii) The sources \(Q_i\) defined by (5.3) for \(1\le i\le n\) satisfy (5.4)--(5.7) with the fixed bounds \(a_i,b_i,c_i,\mathcal C\). Since we use the same extensions in the ordinary Sobolev norms, (7.4) gives both moment bounds throughout the chart for each \(V_i\).

(iii) For the differences of the potentials we require

\begin{equation*}
\fitmath[50pt]{\sup_{\mathcal O}\|3V_m^2-3V_j^2\|_\infty \le R_{j+1}^{-\tau_c}\qquad(0\le j\le m\le n)}
\tag{7.6}
\end{equation*}
By (7.3) and the low norm estimates, the lower bound for the radial spectral flow is at least \(\kappa_{\min}\) on the whole chart.

(iv) We have fixed the sets \(E_a=\mathcal R_a[V_{p(a)}]\), \(N_b\le a\le R_n\), and the sets \(J_0,\ldots,J_{n-1}\) defined below. Both families are empty for \(n=0\). For each \(a\) the reference potential, threshold, family of projections and numbers \(D_a,\zeta_a\) are fixed. The set \(E_a\) is compact, satisfies (7.5) and has complement of area at most \(\zeta_a\). We require

\begin{equation*}
\fitmath[50pt]{K_n=K_0\cap\bigcap_{a=N_b}^{R_n}E_a\cap \bigcap_{i=0}^{n-1}J_i\quad(n\ge1).}
\tag{7.7}
\end{equation*}
At \(n=0\)\allowbreak{} both intersections are empty.

An admissible history includes no \(u_{n+1},h_{n+1}\)\allowbreak{}, no anticipated ordinary norm of such a correction, and no reference depending on it. The finite prefix bounds in this definition are checked conclusions of the induction, not assumptions supplying an infinite sequence.

\subsubsection*{The inverse hypothesis \(O_H\)}
For every admissible finite history, the inverse hypothesis guarantees just the following next-stage operations.

\begin{itemize}[leftmargin=*]
\item It constructs and records \(E_a=\mathcal R_a[V_n]\)\allowbreak{} for the new finite block \(a\in\mathcal B_n\)\allowbreak{}, proving compactness and \(|\mathcal O\setminus E_a|\le\zeta_a\)\allowbreak{}. All older entries are preserved exactly.
\item It uses the actual current full-root operator \(H_{N_{n+1},V_n}\)\allowbreak{} and sets
\end{itemize}

\begin{equation*}
\fitmath[50pt]{J_n=\{\omega\in\mathcal O: \operatorname{dist}(0,\sigma(H_{N_{n+1},V_n}(\omega))) \ge2N_{n+1}^{-\tau_c}\},}
\tag{7.8}
\end{equation*}

\begin{equation*}
\fitmath[50pt]{K_{n+1}=K_n\cap J_n\cap\bigcap_{a\in\mathcal B_n}E_a.}
\tag{7.9}
\end{equation*}
\begin{itemize}[leftmargin=*]
\item On this particular \(K_{n+1}\)\allowbreak{}, using the recorded family of reference sets and the current background, it supplies the actual preconditioned inverse \(H_{N_{n+1},V_n}^{-1}A\)\allowbreak{} with exactly (1.11)--(1.12), including the claimed \(X_2\)\allowbreak{} action, high \(X_S\)\allowbreak{} preservation, and fixed constants \(C_I,\tau,\delta\)\allowbreak{}. The permitted prescribed forcing bound \(e_{\rm inv}\le1\)\allowbreak{} is as in Section 1.
\end{itemize}
The last condition is required only for the current Galerkin
operator and the finite sequence specified above.

The root selection in the second bullet can already be justified from the proposition in \hyperref[app:fact05]{Appendix~E} under the derived low bounds. Specifically, (7.3) gives its radial-flow lower margin \(\kappa_{\min}\)\allowbreak{}, and its exact area formula implies

\begin{equation*}
\fitmath[50pt]{|\mathcal O\setminus J_n|\le C_G N_{n+1}^{4-\tau_c}, \qquad C_G=\frac{4608}{\pi^2} \frac{|I|(W_c^2+1)}{\kappa_{\min}}.}
\tag{7.10}
\end{equation*}
Indeed \(\delta_n=2N_{n+1}^{-\tau_c}\le1\)\allowbreak{}; \((2N+1)^2\le9N^2\)\allowbreak{} and \(N^2W_c^2+\delta_n\le N^2(W_c^2+1)\)\allowbreak{} in its exact formula give (7.10). Closedness follows from the same spectral continuity statement. On \(J_n\)\allowbreak{}, the actual \(L^2\)\allowbreak{} inverse norm is at most \(\frac12N_{n+1}^{\tau_c}<N_{n+1}^{\tau_c}\)\allowbreak{}, which preserves the strict premise used in the intended local-to-root theorem. This is only an \(L^2\)\allowbreak{} estimate; the last bullet of \(O_H\)\allowbreak{} remains separate.

Replace (1.8) by the sufficient measure condition

\begin{equation*}
\fitmath[50pt]{\frac{\zeta_*}{N_b-1} +C_GT(\tau_c-4)<|K_0|.}
\tag{7.11}
\end{equation*}
A scalar condition including initialization is \(L_0+m_{\rm ar}+\zeta_* /(N_b-1)+C_GT(\tau_c-4)<|\mathcal O|\)\allowbreak{}. No exclusion not named in (7.7)--(7.9) is hidden in this sum.

To retain the literal notation of conclusions (1.13)--(1.18), define in this variant, for every integer \(n\ge0\)\allowbreak{},

\begin{equation*}
\fitmath[50pt]{m_{n+1}=\sum_{a\in\mathcal B_n}\zeta_a +C_G N_{n+1}^{4-\tau_c}.}
\tag{7.11a}
\end{equation*}
This is a predetermined numerical schedule, not a further inverse hypothesis. The disjoint blocks and (4.3) give \(\sum_{n\ge1}m_n\le\zeta_* /(N_b-1)+C_GT(\tau_c-4)\)\allowbreak{}. Thus (7.11) implies (1.8) for this schedule, and (7.9)--(7.10) imply \(|K_n\setminus K_{n+1}|\le m_{n+1}\)\allowbreak{}.

\subsubsection*{Conclusion under \(O_H\)}
Under \(O_H\) we obtain (1.13)--(1.18) and (5.4)--(5.9).
Each reference set occurs once in the measure estimate, and

\begin{equation*}
\fitmath[50pt]{|K_\infty|\ge |K_0|-\frac{\zeta_*}{N_b-1} -C_GT(\tau_c-4)>0.}
\tag{7.12}
\end{equation*}

\subsection*{Proof}\phantomsection\addcontentsline{toc}{subsection}{Proof}
We first argue under \(O\), using Appendices~\ref{app:fact06},
\ref{app:fact05} and~\ref{app:fact07} for the nonlinear estimates,
the extension and the graph domain. In Step~7 we explain the
modification for \(O_H\).

\subsubsection*{2. The equation for a single correction}
The domain identification is the order-two statement of \hyperref[app:fact07]{Appendix~G}, using \(A=1-\Delta_D\)\allowbreak{} here. \hyperref[app:fact06]{Appendix~F} supplies

\begin{equation*}
\fitmath[50pt]{\|vw\|_s\le C_s(\|v\|_s\|w\|_2+\|v\|_2\|w\|_s), \qquad s\ge2.}
\tag{2.1}
\end{equation*}
Only the endpoints \(2,S\)\allowbreak{} are needed for the correction. The coefficient definitions give the isometry \(A:X_s\to Y_s\)\allowbreak{} and its inverse, and \(\|A^{-1}\|_{X_s\to X_s}\le1\)\allowbreak{}. The projectors commute with these maps, have norm at most one, and satisfy

\begin{equation*}
\fitmath[50pt]{\|(P_N-P_M)v\|_s\le M^{-t}\|v\|_{s+t},\quad \|(\omega\cdot\partial)^2P_Nv\|_s\le2W^2N^2\|P_Nv\|_s}
\tag{2.2}
\end{equation*}
for \(M\ge1,t\ge0\)\allowbreak{}. For the first inequality, each retained band coefficient has joint weight at least \(M\)\allowbreak{}; squaring and summing proves the claim. These inequalities do not assert that a time projector improves angular regularity.

Temporarily fix a compact set \(K\)\allowbreak{}, a cutoff \(N\)\allowbreak{}, a background \(u:K\to P_NX_S\)\allowbreak{}, and its residual \(r=P_NF_\omega(u)\)\allowbreak{}. Use bounds

\begin{equation*}
\fitmath[0pt]{\sup\|u\|_2\le U,\ \sup\|u\|_S\le U_S,\quad \operatorname{Lip}_2u\le a,\ \operatorname{Lip}_Su\le a_S,}
\end{equation*}

\begin{equation*}
\fitmath[0pt]{\sup\|r\|_2\le r_0,\ \sup\|r\|_S\le r_S,\quad \operatorname{Lip}_2r\le b_0,\ \operatorname{Lip}_Sr\le b_S.}
\end{equation*}
Let \(L=D(P_NF)(u)\)\allowbreak{}. Explicitly,

\begin{equation*}
\fitmath[0pt]{Lg=g+A^{-1}(\omega\cdot\partial)^2g+3P_NA^{-1}(u^2g) =A^{-1}H_{N,u}g .}
\end{equation*}
This is a bounded map on \(\mathcal E_N\)\allowbreak{}, by (2.1)--(2.2). Its inverse there is precisely the assumed \(G=H_{N,u}^{-1}A\)\allowbreak{}: the inclusion \(\mathcal E_N\subset P_NL^2(\mathbb T^2;E)\)\allowbreak{}, the preservation required by (1.11), and the original operator's inverse identities give \(GL=LG=\mathrm{Id}\)\allowbreak{} on \(\mathcal E_N\)\allowbreak{}. This establishes the preconditioned identities on the actual domain; an \(L^2\)\allowbreak{} bound has not been promoted to an \(X_2\)\allowbreak{} bound. The exact remainder is

\begin{equation*}
\fitmath[50pt]{R_u(h)=P_NA^{-1}(3uh^2+h^3),\qquad P_NF(u+h)=r+Lh+R_u(h).}
\tag{2.3}
\end{equation*}
For \(\|h\|_2,\|h'\|_2\le\rho\)\allowbreak{}, the product estimate and the factorizations \(h^2-h'^2=(h-h')(h+h')\)\allowbreak{}, \(h^3-h'^3=(h-h')(h^2+hh'+h'^2)\)\allowbreak{} give

\begin{equation*}
\fitmath[50pt]{\|R_u(h)\|_2\le C(U+\rho)\rho^2, \quad \|R_u(h)\|_S\le C[(U+\rho)\rho\|h\|_S+U_S\rho^2],}
\tag{2.4}
\end{equation*}

\begin{equation*}
\fitmath[50pt]{\|R_u(h)-R_u(h')\|_2 \le C(U+\rho)\rho\|h-h'\|_2,}
\tag{2.5}
\end{equation*}

\begin{equation*}
\fitmath[50pt]{\|R_u(h')-R_{u'}(h')\|_2\le C\rho^2\|u-u'\|_2.}
\tag{2.6}
\end{equation*}
When both high correction norms are at most \(H\)\allowbreak{}, the same factorization gives

\begin{equation*}
\fitmath[50pt]{\|R_u(h)-R_u(h')\|_S\le C[(U+\rho)\rho\|h-h'\|_S +((U+\rho)H+U_S\rho)\|h-h'\|_2],}
\tag{2.7}
\end{equation*}

\begin{equation*}
\fitmath[50pt]{\|R_u(h')-R_{u'}(h')\|_S \le C[\rho^2\|u-u'\|_S+\rho H\|u-u'\|_2].}
\tag{2.8}
\end{equation*}
For example the high norm of \(u(h-h')(h+h')\)\allowbreak{} falls on one of its three factors, giving respectively \(U_S\rho\|h-h'\|_2\)\allowbreak{}, \(U\rho\|h-h'\|_S\)\allowbreak{}, and \(UH\|h-h'\|_2\)\allowbreak{}. The three analogous allocations in the cubic difference give the remaining terms. Thus the constants in (2.4)--(2.8) require only the fixed endpoint product bounds.

Set

\begin{equation*}
\fitmath[50pt]{\rho=2\kappa r_0,\qquad q=C\kappa(U+\rho)\rho, \qquad q\le\tfrac14.}
\tag{2.9}
\end{equation*}
The map \(h\mapsto-G(r+R_u(h))\)\allowbreak{} preserves the closed \(X_2\)\allowbreak{}-ball of radius \(\rho\)\allowbreak{} in \(\mathcal E_N\)\allowbreak{} and contracts distances by at most \(q\)\allowbreak{}. This space is complete because \(P_N\)\allowbreak{} is a bounded projector on \(X_2\)\allowbreak{}. Starting at zero, the successive differences decrease geometrically, so the Picard sequence has a unique fixed point in this ball. Reality follows from uniqueness and commutation with complex conjugation of the original real operator. It solves the exact equation.

Every Picard iterate belongs to \(X_S\)\allowbreak{} by the assumed preservation in (1.11). With

\begin{equation*}
\fitmath[50pt]{H=2\kappa[r_S+\Lambda r_0+CU_S\rho^2 +C\Lambda(U+\rho)\rho^2],}
\tag{2.10}
\end{equation*}
(2.4) gives \(\|h^{(j+1)}\|_S\le H/2+q\|h^{(j)}\|_S\)\allowbreak{}. Thus every iterate has high norm at most \(H\)\allowbreak{}. Low convergence implies convergence of each Fourier--Bessel coefficient. Applying Fatou to the nonnegative weighted coefficient squares proves that the fixed point itself belongs to \(X_S\)\allowbreak{} with norm at most \(H\)\allowbreak{}. This is the high-membership step; finite time support is not used as a substitute for it.

Here is the full parameter estimate, needed without assuming any regularity of \(G\)\allowbreak{}. Set

\begin{equation*}
\fitmath[50pt]{T_N=4\sqrt2 WN^2,\quad D_0=T_N+CUa,\quad \ell=2\kappa[b_0+D_0\rho+C\rho^2a],}
\tag{2.11}
\end{equation*}

\begin{equation*}
\fitmath[50pt]{T_S=T_NH+C[UaH+(U_Sa+Ua_S)\rho],}
\tag{2.12}
\end{equation*}

\begin{equation*}
\fitmath[0pt]{Z_0=b_0+D_0\rho+C[(U+\rho)\rho\ell+\rho^2a],}
\end{equation*}

\begin{equation*}
\fitmath[50pt]{Z_S=b_S+T_S+C[((U+\rho)H+U_S\rho)\ell +\rho^2a_S+\rho Ha].}
\tag{2.13}
\end{equation*}
Then

\begin{equation*}
\fitmath[50pt]{\operatorname{Lip}_2h\le\ell,\qquad \operatorname{Lip}_Sh\le2\kappa(Z_S+\Lambda Z_0).}
\tag{2.14}
\end{equation*}
To prove this, take any two parameters in \(K\)\allowbreak{}, put \(d=|\omega-\omega'|_\infty\)\allowbreak{}, and use primes for values at the second parameter. The time multiplier difference is bounded in every \(X_s\)\allowbreak{} by \(T_Nd\)\allowbreak{}, since \(|(\omega\cdot k)^2-(\omega'\cdot k)^2|\le4\sqrt2 WN^2d\)\allowbreak{}. Factoring \(u^2-u'^2\)\allowbreak{} in the multiplication term gives

\begin{equation*}
\fitmath[50pt]{\|(L-L')z\|_2\le D_0d\|z\|_2,\qquad \|(L-L')h'\|_S\le T_Sd.}
\tag{2.15}
\end{equation*}
The latter three product terms place the high norm on \(h'\)\allowbreak{}, on \(u-u'\)\allowbreak{}, and on \(u+u'\)\allowbreak{}, respectively. Subtract the two correction equations to obtain the exact identity

\begin{equation*}
\fitmath[50pt]{h-h'=-G(\omega)[r-r'+(L-L')h' +R_u(h)-R_u(h')+R_u(h')-R_{u'}(h')].}
\tag{2.16}
\end{equation*}
The low estimate (1.11), (2.5)--(2.6), and (2.15) leave \(q\|h-h'\|_2\)\allowbreak{} on the right. Absorb it using \((1-q)^{-1}\le2\)\allowbreak{}; this gives (2.11). The bracket in (2.16) now has low norm at most \(Z_0d\)\allowbreak{}, and high norm at most \(Z_Sd+C(U+\rho)\rho\|h-h'\|_S\)\allowbreak{}, by (2.7)--(2.8). Apply (1.11) and absorb the latter term to get (2.14). Only the inverse at \(\omega\)\allowbreak{} has been used. No path in \(K\)\allowbreak{} and no differentiability there is needed.

If \(r_0=0\)\allowbreak{}, the correction is zero; the statements above follow with this choice. Otherwise this establishes all the displayed bounds for a constructed correction.

\subsubsection*{3. Estimates of the residual and the correction}
Suppose \(u=P_Mu\)\allowbreak{} solves \(P_MF_\omega(u)=0\)\allowbreak{} and \(N=M^2\)\allowbreak{}. Then the two linear terms have support in \(P_M\)\allowbreak{}, so

\begin{equation*}
\fitmath[50pt]{r=(P_N-P_M)A^{-1}(u^3-\varepsilon f).}
\tag{3.1}
\end{equation*}
In the parameter difference of this formula the forcing cancels. Factoring the difference of cubes and using (2.1)--(2.2) proves

\begin{equation*}
\fitmath[0pt]{r_0\le C M^{-p}(U^2U_S+e),\quad r_S\le C(U^2U_S+e),}
\end{equation*}

\begin{equation*}
\fitmath[50pt]{b_0\le C M^{-p}(U^2a_S+UU_Sa),\quad b_S\le C(U^2a_S+UU_Sa).}
\tag{3.2}
\end{equation*}
All constants can be enlarged once into the fixed \(C\)\allowbreak{} in the statement. Under the old admissible bounds and \(e\le1\)\allowbreak{}, put

\begin{equation*}
\fitmath[50pt]{b=B/2=\tau+2,\quad d=D_h/2=3\tau/2+5, \quad R=2\tau+2-p/2,\quad E_L=3\tau+6-p/2, \quad H_e=2\tau+2.}
\tag{3.3}
\end{equation*}
Here \(R=-\alpha_2\)\allowbreak{}, \(E_L=-\beta_2\)\allowbreak{}. The hypotheses of Section 2 obey

\begin{equation*}
\fitmath[0pt]{U,a\le1,\ U_S\le N^b,\ a_S\le N^d,\quad \kappa\le C N^\tau,\ \Lambda\le C N^{\delta p+b},}
\end{equation*}

\begin{equation*}
\fitmath[50pt]{r_0\le C N^{b-p/2},\ r_S\le C N^b,\quad b_0\le C N^{d-p/2},\ b_S\le C N^d.}
\tag{3.4}
\end{equation*}
To obtain these with the same \(C\)\allowbreak{}, first include the fixed numeric factors in its choice; for example \(1+U_S+e\le3N^b\)\allowbreak{}. Consequently \(\rho\le2C^2N^R\)\allowbreak{}. The first condition in (1.5), and \(N\ge N_0^2\)\allowbreak{}, imply both \(\rho\le1\)\allowbreak{} and \(q\le1/4\)\allowbreak{}: indeed

\begin{equation*}
\fitmath[50pt]{q\le4C^4 N^{\tau+R}\le K N_0^{2(\tau+R)}\le1/4.}
\tag{3.5}
\end{equation*}
The four exponents in (2.10), after its outside \(\kappa\)\allowbreak{}, are

\begin{equation*}
\fitmath[50pt]{2\tau+2,\quad 3\tau+4-(1/2-\delta)p,\quad 6\tau+6-p,\quad6\tau+6-(1-\delta)p.}
\tag{3.6}
\end{equation*}
All are at most \(H_e\)\allowbreak{}: for the second use \((1/2-\delta)p\ge p/4\ge5\tau+25\)\allowbreak{}; for the third use \(p\ge20\tau+100\)\allowbreak{}; for the fourth use \((1-\delta)p\ge3p/4\ge15\tau+75\)\allowbreak{}. The constants in these four terms sum to at most \(28C^7\)\allowbreak{}, so

\begin{equation*}
\fitmath[50pt]{H\le32C^7N^{H_e}.}
\tag{3.7}
\end{equation*}
Since \(D_0\le2CN^2\)\allowbreak{}, the three exponents in (2.11) are

\begin{equation*}
\fitmath[0pt]{5\tau/2+5-p/2,\quad3\tau+4-p/2,\quad5\tau+4-p,}
\end{equation*}
each at most \(E_L\)\allowbreak{}. The respective constant sum is at most \(18C^6\)\allowbreak{}, and hence

\begin{equation*}
\fitmath[50pt]{\ell\le20C^6N^{E_L}.}
\tag{3.8}
\end{equation*}
Every term of \(Z_0\)\allowbreak{} has exponent at most \(z=2\tau+6-p/2\)\allowbreak{}. The four exponents are \(d-p/2,R+2,R+E_L,2R\)\allowbreak{}, and (1.1) proves this comparison term by term. Their constants sum to at most \(100C^9\)\allowbreak{}. Therefore

\begin{equation*}
\fitmath[50pt]{\kappa\Lambda Z_0\le100C^{11} N^{4\tau+8-(1/2-\delta)p};}
\tag{3.9}
\end{equation*}
the exponent is at most \(-\tau-17\)\allowbreak{}.

For completeness, every remaining high-Lipschitz term after the outside \(\kappa\)\allowbreak{} has the following exponent:

\begin{center}\begin{tabular}{ll}\hline
Term & Exponent\\\hline
\(\kappa b_S\)\allowbreak{} & \(5\tau/2+5\)\allowbreak{}\\
\(\kappa T_NH\)\allowbreak{} & \(3\tau+4\)\allowbreak{}\\
\(\kappa UaH\)\allowbreak{} & \(3\tau+2\)\allowbreak{}\\
\(\kappa U_Sa\rho\)\allowbreak{} & \(4\tau+4-p/2\)\allowbreak{}\\
\(\kappa Ua_S\rho\)\allowbreak{} & \(9\tau/2+7-p/2\)\allowbreak{}\\
\(\kappa(U+\rho)H\ell\)\allowbreak{} & \(6\tau+8-p/2\)\allowbreak{}\\
\(\kappa U_S\rho\ell\)\allowbreak{} & \(7\tau+10-p\)\allowbreak{}\\
\(\kappa\rho^2a_S\)\allowbreak{} & \(13\tau/2+9-p\)\allowbreak{}\\
\(\kappa\rho Ha\)\allowbreak{} & \(5\tau+4-p/2\)\allowbreak{}\\
\hline\end{tabular}\end{center}
The first three are at most \(3\tau+6\)\allowbreak{}. Every other row is smaller by (1.1); for example the largest half-\(p\)\allowbreak{} row is at most \(-4\tau-42\)\allowbreak{}, and the full-\(p\)\allowbreak{} rows are negative as well. The coefficients in \(Z_S\)\allowbreak{}, using (3.7)--(3.8), sum to at most \(1500C^{14}\)\allowbreak{}. Including the outside factor \(2\kappa\)\allowbreak{} and (3.9) gives

\begin{equation*}
\fitmath[50pt]{2\kappa(Z_S+\Lambda Z_0) \le3200C^{15}N^{3\tau+6}.}
\tag{3.10}
\end{equation*}
The deliberately larger \(K=2^{16}C^{20}\)\allowbreak{} dominates all these constants. We have proved, for the actual correction,

\begin{equation*}
\fitmath[50pt]{\sup\|h\|_2\le K N^{-\alpha_2},\quad \sup\|h\|_S\le K N^{B-2},\quad \operatorname{Lip}_2h\le K N^{-\beta_2},\quad \operatorname{Lip}_Sh\le K N^{D_h-4}.}
\tag{3.11}
\end{equation*}
Weighted coefficient H\"older gives \(\|v\|_s\le\|v\|_2^{1-\theta}\|v\|_S^\theta\)\allowbreak{}, \(\theta=(s-2)/p\)\allowbreak{}. Apply it to each correction and to each difference divided by its parameter distance. The exponents interpolate exactly to \(-\alpha_s,-\beta_s\)\allowbreak{} in (1.2), proving (1.14) without any intermediate-order inverse assumption.

\subsubsection*{4. Construction and convergence of the approximations}
At background zero and cutoff \(N_0\)\allowbreak{}, the diagonal inverse multiplier is

\begin{equation*}
\fitmath[0pt]{\frac{\mu^2}{\mu^2-(\omega\cdot k)^2} =1+\frac{(\omega\cdot k)^2}{\mu^2-(\omega\cdot k)^2}.}
\end{equation*}
(1.6) bounds its absolute value by \(\kappa_0\)\allowbreak{} on every \(X_s\)\allowbreak{}. Coefficientwise inversion also maps the original \(L^2\)\allowbreak{} source to the actual graph domain because \(AH^{-1}\)\allowbreak{} has this bound. Thus Section 2 applies with \(\Lambda=0\)\allowbreak{}, \(U=U_S=a=a_S=0\)\allowbreak{}, \(r_s\le |\varepsilon||f|_s\)\allowbreak{}, and \(b_0=b_S=0\)\allowbreak{}. Its quantities are

\begin{equation*}
\fitmath[0pt]{\rho_0=2\kappa_0|\varepsilon||f|_2,\quad H_0=2\kappa_0e,\quad q_0\le4C\kappa_0^3e^2,}
\end{equation*}

\begin{equation*}
\fitmath[50pt]{\ell_0=4\kappa_0^2T_0|\varepsilon||f|_2,\quad \operatorname{Lip}_S h_0 \le4\kappa_0^2T_0e(1+2q_0).}
\tag{4.1}
\end{equation*}
The final term follows by substituting \(U=a=0\)\allowbreak{} in (2.13): the nonlinear term divided by \(4\kappa_0^2T_0e\)\allowbreak{} is at most \(2q_0\)\allowbreak{}. If that denominator vanishes, both terms vanish. Condition (1.7) gives \(q_0\le1/4\)\allowbreak{}, \(H_0\le t_0\)\allowbreak{}, and \(\operatorname{Lip}_S h_0\le t_0\)\allowbreak{}. This constructs \(u_0=h_0\)\allowbreak{}, not just its bound.

Apply the common extension theorem, \hyperref[app:fact05]{Appendix~E}, to \(X_2,X_Q,X_S\)\allowbreak{}. These spaces embed compatibly in distributions. The real subspace, the time range, and zero trace are closed constraints in their intersection. The extension is defined by convex combinations with coefficients depending on the closed set alone. Set \(V_0=E_{K_0}h_0\)\allowbreak{}. Its low bounds are at most \(\eta/4\)\allowbreak{}, and its high bounds are at most one, hence below \(N_0^B,N_0^{D_h}\)\allowbreak{}.

Assume \(K_n,u_n,V_n\)\allowbreak{} have been constructed with (1.9) and agree on \(K_n\)\allowbreak{}. Apply O to \(V_n|_{\mathcal O},K_n\)\allowbreak{}, obtaining \(K_{n+1}\)\allowbreak{}. By (1.8) and the measure losses already incurred,

\begin{equation*}
\fitmath[50pt]{|K_{n+1}|\ge |K_0|-\sum_{j=1}^{n+1}m_j>0.}
\tag{4.2}
\end{equation*}
Thus the next set is nonempty and compact before any correction is sought. Restrict the already constructed \(u_n\)\allowbreak{} to it. Its old equation gives (3.1); its known high and low bounds give (3.4). The inverse hypothesis provides the actual inverse. Section 2 therefore constructs the correction \(h_{n+1}\)\allowbreak{}, and Section 3 proves (3.11). Put \(u_{n+1}=u_n+h_{n+1}\)\allowbreak{} on \(K_{n+1}\)\allowbreak{}, extend this correction once, and add it to \(V_n\)\allowbreak{}. Nestedness ensures \(V_{n+1}=u_{n+1}\)\allowbreak{} on \(K_{n+1}\)\allowbreak{}.

For the high supremum, with \(N=N_{n+1}\)\allowbreak{},

\begin{equation*}
\fitmath[0pt]{\sup\|V_{n+1}\|_S\le N^{B/2}+K N^{B-2}\le N^B,}
\end{equation*}
since \(N^{-B/2}+KN^{-2}\le N_0^{-B}+KN_0^{-4}<1\)\allowbreak{}. For the high Lipschitz bound,

\begin{equation*}
\fitmath[0pt]{\operatorname{Lip}_S V_{n+1} \le N^{D_h/2}+C_EK N^{D_h-4}\le N^{D_h},}
\end{equation*}
since \(N^{-D_h/2}+C_EKN^{-4}\le N_0^{-D_h}+C_EKN_0^{-8}<1\)\allowbreak{}. Both comparisons follow from \(N_0\ge2\)\allowbreak{}, \(B\ge6,D_h\ge13\)\allowbreak{}, and (1.5).

For every \(a>0\)\allowbreak{}, \(2^j\ge j+1\)\allowbreak{} for \(j\ge1\)\allowbreak{} implies

\begin{equation*}
\fitmath[50pt]{\sum_{j\ge1}N_j^{-a}\le T(a).}
\tag{4.3}
\end{equation*}
Also \(T(\alpha_2)\le T(\beta_2)\)\allowbreak{}. Therefore the accumulated low supremum and Lipschitz bounds are at most

\begin{equation*}
\fitmath[50pt]{t_0+KT(\alpha_2)\le\eta/2,\qquad C_Et_0+C_EKT(\beta_2)\le\eta/2.}
\tag{4.4}
\end{equation*}
This closes the induction uniformly. It also proves the asserted extension bounds: a previous \(V_n\)\allowbreak{} is never extended a second time. Convexity preserves each increment's supremum, and the single Lipschitz factor \(C_E\)\allowbreak{} is used only on that increment.

For \(s\le Q\)\allowbreak{}, \(\alpha_s,\beta_s>0\)\allowbreak{}. Equations (1.14), (4.3), and completeness give uniform \(X_s\)\allowbreak{} convergence and (1.16), including the tail estimates. The limits agree because all embeddings into distributions are injective. Uniform limits retain the pairwise Lipschitz bounds, reality, and the zero trace. Continuity of area for decreasing compact sets gives (1.17) from (4.2).

Finally fix \(\omega\in K_\infty\)\allowbreak{}. On this set \(u_n=V_n\to V_\infty=u_\infty\)\allowbreak{} in \(X_Q\)\allowbreak{}. The operator \((\omega\cdot\partial)^2\)\allowbreak{} maps \(X_Q\)\allowbreak{} continuously to \(X_{Q-2}\)\allowbreak{}, hence to \(Y_{Q-2}\)\allowbreak{}; \(A\)\allowbreak{} maps \(X_{Q-2}\)\allowbreak{} isometrically to \(Y_{Q-2}\)\allowbreak{}. The cubic map is continuous on \(X_Q\)\allowbreak{} by (2.1). Time projectors converge strongly on every \(Y_s\)\allowbreak{} and \(X_s\)\allowbreak{}, by convergence of the defining nonnegative coefficient sums. It follows that \(P_{N_n}u_n^3\to u_\infty^3\)\allowbreak{} and \(P_{N_n}f\to f\)\allowbreak{} in \(Y_{Q-2}\)\allowbreak{}. Passing to the limit in (1.13) proves (1.18).

This finishes the conditional construction itself. The construction proceeds from the initial data.

\subsubsection*{5. Proof of the ordinary Sobolev estimates}
\textbf{Family products.} If a product estimate has the form (2.1), it holds with every norm replaced by its bracket norm, after increasing its fixed constant. For the supremum use it pointwise. For a pair expand \(vw-v'w'=(v-v')w+v'(w-w')\)\allowbreak{}, apply the estimate twice, divide by the parameter distance, and bound each factor by its bracket norm. Factoring a cubic difference as \(h(u^2+uv+v^2)\)\allowbreak{} therefore gives, for \(h=u-v\)\allowbreak{},

\begin{equation*}
\fitmath[50pt]{[u^3-v^3]_{Z_a} \le C_a(P_2^2[h]_{Z_a}+P_2P_a[h]_{Z_2}),\qquad P_b=[u]_{Z_b}+[v]_{Z_b},}
\tag{5.10}
\end{equation*}
where \(Z_b=X_b\)\allowbreak{}, or \(Z_b=B_{b,r}\)\allowbreak{} for fixed \(r=2,4,6\)\allowbreak{}. These ordinary product estimates are the algebra assertions in \hyperref[app:fact06]{Appendix~F}. Also direct coefficient multiplication, followed by the same two-point split, gives

\begin{equation*}
\fitmath[50pt]{[ (\omega\cdot\partial)^2 v ]_{Z_a} \le (W^2+2\sqrt2 W)[v]_{Z_{a+2}}.}
\tag{5.11}
\end{equation*}
The time projectors are contractions on all these norms and on their bracket norms, because they remove the corresponding Fourier coefficients of the rotational lift.

\textbf{Ordinary elliptic estimate, including membership.} For \(m=0,2,4\)\allowbreak{},

\begin{equation*}
\fitmath[50pt]{\|A^{-1}g\|_{H^{m+2}(D)}\le C_m\|g\|_{H^m(D)}.}
\tag{5.12}
\end{equation*}
Here is an internal proof so no unstated higher spectral-domain assumption is needed. At \(m=0\)\allowbreak{}, the order-two domain identity gives equivalence of the \(H^2\)\allowbreak{} and graph norms: the identity between these two Banach realizations has closed graph, while \(\|Av\|_2\le C\|v\|_{H^2}\)\allowbreak{}; the closed graph theorem supplies the reverse bound. The positive diagonal spectral formula for \(A^{-1}\)\allowbreak{} then proves (5.12).

For \(g\in H^m(D)\)\allowbreak{}, let \(v=A^{-1}g\)\allowbreak{}. Rotations commute with \(A^{-1}\)\allowbreak{}. Difference quotients for the rotation group, using the just proved bounded map \(L^2\to H^2\)\allowbreak{}, show \(\Omega^jv=A^{-1}\Omega^jg\in H^2\)\allowbreak{} for \(0\le j\le m\)\allowbreak{}, where \(\Omega=x_1\partial_2-x_2\partial_1\)\allowbreak{}. The \(L^2\)\allowbreak{} norm of each \(\Omega^jg\)\allowbreak{} is bounded by \(C_m\|g\|_{H^m}\)\allowbreak{}. On the annulus \(1/2<r<1\)\allowbreak{}, these estimates control every \(\partial_r^a\partial_\theta^b v\)\allowbreak{} with \(a\le2\)\allowbreak{}, \(a+b\le m+2\)\allowbreak{}: choose \(j=\max(0,a+b-2)\le\min(m,b)\)\allowbreak{}, and use the remaining derivative of order \(a+b-j\le2\)\allowbreak{} on \(\Omega^jv\)\allowbreak{}.

In distributions on this annulus the equation is

\begin{equation*}
\fitmath[0pt]{v_{rr}=v-r^{-1}v_r-r^{-2}v_{\theta\theta}-g.}
\end{equation*}
For \(a\ge3\)\allowbreak{}, apply \(\partial_r^{a-2}\partial_\theta^b\)\allowbreak{}, with \(a+b\le m+2\)\allowbreak{}. Every derivative of \(g\)\allowbreak{} on the right has order at most \(m\)\allowbreak{}. Every derivative of \(v\)\allowbreak{} has fewer than \(a\)\allowbreak{} radial derivatives and total order at most \(m+2\)\allowbreak{}; the coefficient derivatives are bounded on the annulus. Induction on \(a\)\allowbreak{} therefore proves all the remaining derivatives and their bounds there. To cover the interior, choose a smooth cutoff \(\chi\)\allowbreak{} supported in \(r<3/4\)\allowbreak{}, equal to one for \(r\le2/3\)\allowbreak{}. The zero extension of \(\chi v\)\allowbreak{} obeys on \(\mathbb R^2\)\allowbreak{}

\begin{equation*}
\fitmath[0pt]{(1-\Delta)(\chi v)=\chi g-2\nabla\chi\cdot\nabla v-(\Delta\chi)v.}
\end{equation*}
The right side belongs to \(H^m(\mathbb R^2)\)\allowbreak{}; its commutator terms lie in the already controlled annulus. The Fourier multiplier \((1+|\xi|_2^2)^{-1}\)\allowbreak{} proves the remaining interior \(H^{m+2}\)\allowbreak{} estimate. This establishes (5.12) and its membership claim without any boundary condition on \(g\)\allowbreak{}.

Apply (5.12) to each torus coefficient of the rotational lift; commutation with rotation identifies this with the lift of \(A^{-1}g\)\allowbreak{}. It follows that

\begin{equation*}
\fitmath[50pt]{[A^{-1}g]_{B_{a,m+2}}\le C_m[g]_{B_{a,m}}.}
\tag{5.13}
\end{equation*}
The same estimate applies to every pairwise difference because \(A^{-1}\)\allowbreak{} is a fixed linear operator. Thus membership is obtained before each ordinary norm is estimated.

\textbf{One exact family.} The graph norm is equivalent to \(B_{a,2}\)\allowbreak{} on the zero-Dirichlet subspace, by the order-two equivalence just used on each lift coefficient. If \(u\)\allowbreak{} solves the actual time-Galerkin equation on a compact set and \([u]_{X_6}+|\varepsilon|B_{4,4}(f)\le R_*\)\allowbreak{}, apply (5.13) with \(m=2\)\allowbreak{} to that equation. The product estimate and (5.11) give

\begin{equation*}
\fitmath[50pt]{[u]_{B_{b,4}} \le C_{b,R_*,W}([u]_{X_{b+2}}+|\varepsilon|B_{b,4}(f)) \quad(b\ge2).}
\tag{5.14}
\end{equation*}
The time term is bounded using \(X_{b+2}\)\allowbreak{}; the cubic term is bounded using \([u]_{X_2}^2[u]_{X_b}\)\allowbreak{}; the forcing has the displayed finite norm. In particular \([u]_{B_{2,4}}\le C_{R_*,W}R_*\)\allowbreak{}. Apply (5.13) with \(m=4\)\allowbreak{}, then (5.14) at \(b=a+2,a,2\)\allowbreak{}, and the ordinary cubic estimate. This gives

\begin{equation*}
\fitmath[50pt]{[u]_{B_{a,6}} \le C_{a,R_*,W}([u]_{X_{a+4}} +|\varepsilon|B_{a+2,4}(f)), \quad(a\ge2),}
\tag{5.15}
\end{equation*}
whenever the right side is finite. Both formulas include full pairwise parameter regularity, via (5.10)--(5.13), rather than a path derivative.

For the constructed sequence, \(u_n=\sum_{j\le n}h_j|_{K_n}\)\allowbreak{}, so (1.14) gives \([u_n]_{X_J,K_n}\le A_*\)\allowbreak{}. The necessary low bounds for (5.14)--(5.15) are therefore at most \(R_*\)\allowbreak{}, uniformly in \(n\)\allowbreak{}.

\textbf{Actual source decay.} Put \(M=N_{n-1}\)\allowbreak{}. A coefficient in the band \(P_{N_n}-P_M\)\allowbreak{} has joint weight at least \(M\)\allowbreak{}, so

\begin{equation*}
\fitmath[0pt]{[Q_n]_{B_{J-2,4}} \le M^{-(S-J)}[\varepsilon f-u_{n-1}^3]_{B_{S-2,4}}.}
\end{equation*}
The ordinary product bound and (5.14) imply that its last bracket is at most

\begin{equation*}
\fitmath[0pt]{C_T(e_4+R_*^2[u_{n-1}]_{X_S}).}
\end{equation*}
Since the already proved extension bounds give \([u_{n-1}]_{X_S,K_n}\le M^B+M^{D_h}\le2M^{D_h}\)\allowbreak{}, this is at most \(C_T(e_4+2R_*^2)M^{D_h}\)\allowbreak{}. This proves the second inequality in (5.4). It retains the real old-cutoff source; the frequency change of the time operator has not been substituted for it. The source is finite because (5.14) applies at \(b=S-2\)\allowbreak{}, with precisely \(u_{n-1}\in X_S\)\allowbreak{} and (5.1). The bound (5.5) follows from \(2^j\ge j+1\)\allowbreak{} for \(j\ge0\)\allowbreak{}.

\textbf{Ordinary increments.} For \(u=u_n\)\allowbreak{}, \(v=u_{n-1}|_{K_n}\)\allowbreak{}, and \(h=u-v\)\allowbreak{}, subtraction of the two exact equations gives

\begin{equation*}
\fitmath[50pt]{Ah=-(\omega\cdot\partial)^2h-P_{N_n}(u^3-v^3)+Q_n.}
\tag{5.16}
\end{equation*}
For \(2\le b\le J-2\)\allowbreak{}, apply the \(m=2\)\allowbreak{} version of (5.13), (5.10) in \(X\)\allowbreak{}, and the uniform background \(X_J\)\allowbreak{} bounds. This proves

\begin{equation*}
\fitmath[50pt]{[h]_{B_{b,4}} \le C_{b,R_*,W}([h]_{X_{b+2}}+[Q_n]_{B_{b,2}}).}
\tag{5.17}
\end{equation*}
Indeed the extra product \(P_b[h]_{X_2}\)\allowbreak{} from (5.10) is bounded by \(2A_*[h]_{X_{b+2}}\)\allowbreak{} and is absorbed in the constant. Formula (5.14) gives uniformly bounded background \(B_{J-4,4}\)\allowbreak{} and \(B_{2,4}\)\allowbreak{} bracket norms. Apply (5.13) at \(m=4\)\allowbreak{} to (5.16), with index \(a=J-4\)\allowbreak{}. Its time term uses (5.17) at \(b=J-2\)\allowbreak{}; its cubic difference uses (5.10) in ordinary order four, followed by (5.17) at \(b=J-4,2\)\allowbreak{}. Each source norm is bounded by \([Q_n]_{B_{J-2,4}}\)\allowbreak{}. Thus

\begin{equation*}
\fitmath[50pt]{[h_n]_{B_{J-4,6}} \le C_O([h_n]_{X_J}+[Q_n]_{B_{J-2,4}}),}
\tag{5.18}
\end{equation*}
as asserted. For \(h_0=u_0\)\allowbreak{}, use (5.15) directly with \(a=J-4\)\allowbreak{}. This proves (5.6) for the actual constructed increments.

\textbf{The same extension and multiplier bounds.} The ordinary lift space \(B_{q+4,6}\)\allowbreak{} is Banach: a Cauchy sequence of lifts converges in \(H^{q+4}(\mathbb T^3;H^6(D))\)\allowbreak{}, and rotation covariance passes to the limit, so it is the lift of the underlying \(L^2\)\allowbreak{} limit. It and \(X_S\)\allowbreak{} embed compatibly in distributions. The extension theorem \hyperref[app:fact05]{Appendix~E} uses coefficients determined by \(K_n\)\allowbreak{} alone; those already chosen in (1.15) consequently act on the intersection with this ordinary space. Applying its norm estimates to (5.6) gives (5.7) for the very same \(V_n\)\allowbreak{}, not a second independently extended sequence. This can also be performed stage by stage: ordinary membership of \(h_0\)\allowbreak{} is proved before the first application of the inverse hypothesis, and (5.18) after each subsequent correction. There is no appeal to a PDE at an outside parameter.

Since \(q+4\ge4>3/2\)\allowbreak{}, the lift is continuous in the torus variables with values in \(H^6(D)\)\allowbreak{}. The ordinary spatial Sobolev embedding \(H^6(D)\subset C^4(\overline D)\)\allowbreak{} supplies the boundary representatives used here. The zero trace of each \(V_n\)\allowbreak{} implies \(3V_n^2=\partial_\nu(3V_n^2)=0\)\allowbreak{} on the boundary; differences of these potentials satisfy the same two conditions. The estimate in \hyperref[app:fact06]{Appendix~F} is

\begin{equation*}
\fitmath[50pt]{|T(P)|_{q,\gamma_r}\le C_{q,\gamma_r}B_{q+4,6}(P) \quad\hbox{if }P=\partial_\nu P=0.}
\tag{5.19}
\end{equation*}
Apply it to the square, to every parameter difference of squares, and to the factorization \(V_n^2-V_{n-1}^2=(E_{K_n}h_n)(V_n+V_{n-1})\)\allowbreak{}. The family product estimate, (5.6)--(5.7), and the factor \(1+C_E\)\allowbreak{} converting separate extension bounds into bracket bounds prove (5.8)--(5.9). Removing time rows and columns can only reduce their nonnegative weighted sums.

\subsubsection*{6. Measure of the initial set}
For \(\mathcal O,A_c,W_c\) as in Step~6 of the statement,
Appendix~\ref{app:fact05} at zero potential and cutoff \(N_0\)
gives (1.6). The complementary area is bounded by
\begin{equation*}
\fitmath[50pt]{L_0=\min\left\{\tfrac32|I|, \frac{256}{\pi^2}|I|g_0(2N_0+1)^2(N_0^2W_c^2+g_0)\right\}.}
\tag{6.1}
\end{equation*}
In the subsequent steps the Cauchy--Schwarz inequality on the
lifted torus, together with \(\sum_{b\in\mathbb Z^3}(1+|b|_2^2)^{-2}<\infty\)
and \(E\hookrightarrow L^\infty(D)\), gives the embedding constant
\(C_{\rm emb}\). Thus (4.4) bounds both the supremum and the
frequency Lipschitz seminorm by \(C_{\rm emb}\eta/2\).
Substitution in the spectral flow condition gives the stated
bound \(\tfrac32 B_c C_{\rm emb}^2\eta^2\). This argument
uses the low norm only.

\subsubsection*{7. Induction under hypothesis \(O_H\)}
We use the correction and convergence estimates of Steps~2--4.
It remains to check the hypotheses for the next application of
\(O_H\).

The initial gap gives \(u_0=h_0\) and \(V_0\) by Step~4.
Applying Step~5 to this solution and using (5.1), we obtain (7.4)
with the bounds \(\mathcal C,A_*\). In (7.6) the only difference
is zero, and no reference set has yet been selected.

Suppose that the construction has reached step \(n\).
For the new block \(p(a)=n\), so both the sets \(E_a\) and the
spectral gap at the new cutoff are determined by \(V_n\).
By (7.11), \(K_{n+1}\) has positive area. Hypothesis \(O_H\)
gives the inverse on this set. Steps~2--4 give \(h_{n+1}\),
its estimates and its extension. We now apply (5.14)--(5.18)
to the equations for \(u_n\) and \(u_{n+1}\) on \(K_{n+1}\).
The same extension coefficients give the ordinary Sobolev bounds
on the whole chart.

It remains to verify the finite triangular condition without assuming future tails. By (4.4) and the \(X_2\)\allowbreak{} embedding, each completed \(V_i\)\allowbreak{} has supremum at most \(C_{\rm emb}\eta/2\)\allowbreak{}; the new extended increment has supremum at most \(C_{\rm emb}K N_{i+1}^{-\alpha_2}\)\allowbreak{}. Therefore for every completed step

\begin{equation*}
\fitmath[50pt]{\Delta_i:=\sup_{\mathcal O}\|3V_{i+1}^2-3V_i^2\|_\infty \le3 C_{\rm emb}^2\eta K N_{i+1}^{-\alpha_2} \le\tfrac12R_{i+1}^{-\tau_c}.}
\tag{7.13}
\end{equation*}
The last inequality follows from \(R_{i+1}\le(c_\Omega+1)N_{i+1}\)\allowbreak{}, \(N_{i+1}\ge N_0^2\)\allowbreak{}, and (7.3). This is a bound on a constructed increment, with no future function in the conclusion. For \(i\ge0\)\allowbreak{}, \(N_{i+1}\ge4\)\allowbreak{} implies \(R_{i+2}\ge2R_{i+1}\)\allowbreak{}: writing \(x=c_\Omega N_{i+1}\ge8\)\allowbreak{}, one has \(\lceil N_{i+1}x\rceil\ge4x\ge2(x+1)\ge2\lceil x\rceil\)\allowbreak{}. Consequently, for any completed pair \(j\le m\)\allowbreak{},

\begin{equation*}
\fitmath[50pt]{\sum_{i=j}^{m-1}\Delta_i \le \frac{R_{j+1}^{-\tau_c}}{2(1-2^{-\tau_c})} \le R_{j+1}^{-\tau_c}.}
\tag{7.14}
\end{equation*}
The triangle inequality proves (7.6) at the new finite horizon. In particular it introduces the \textbf{right endpoint} \(R_{j+1}\)\allowbreak{} of every block, not merely its left endpoint. There is no future-tail hypothesis in the induction.

We can therefore apply \(O_H\) at the next step, keeping all
previous reference sets unchanged. The blocks in (7.2) partition
the integers \(a\ge N_b\). Hence the total loss from these sets is
at most \(\zeta_*\sum_{a=N_b}^\infty a^{-2}\le\zeta_* /(N_b-1)\).
The remaining losses are bounded by \(C_GT(\tau_c-4)\). This proves
(7.12), and the passage to the limit is the same as in Step~4.

\subsubsection*{Choice of the parameters}
The sufficient finite regularity conditions can be recorded together as

\begin{equation*}
\fitmath[50pt]{S-2\ge20\tau+100,\qquad S>Q+6\tau+12,\qquad Q\ge q+8,\qquad S>2\tau_c+4\tau+6.}
\tag{7.15}
\end{equation*}
Here \(\tau\)\allowbreak{} must be the final exponent for the \textbf{actual preconditioned full-root inverse}, after domain recovery and every fixed cutoff loss. The scalar construction does not determine it from a Schur norm.

Fix first the indices, the chart, the spectral and arithmetic
parameters, \(\kappa_{\min}\) and the moment bound. Reserve the
corresponding losses in (7.11) and choose \(N_b\) to meet the
initial spectral conditions. This fixes \(M_b^{-\tau_c}/4\) in
(7.4). Take \(\eta\) and the initial bound small enough for (7.3)
and for the initial term in \(\mathcal C\). Next take \(N_0\ge N_b\)
large enough for (1.5), (7.3), the remaining terms of \(A_*,B_*\)
that decrease with \(N_0\), and the measure estimate at the time
cutoffs. With \(N_0\) fixed, choose \(g_0>0\) to meet the prescribed
bound on \(L_0\). This fixes \(\kappa_0\). Finally choose
\(|\varepsilon|\) small enough for (1.7) and the bounds on
\(e_{\rm inv}\) and \(e_4\). The polynomial estimates for
\(C_O,C_T\) are uniform for \(R_*\le1\), so these constants may be
fixed before the choice of \(N_0\).

\subsubsection*{8. The angular range at a fixed time cutoff}
We now identify the precise angular radius needed to apply the reconstruction estimate at zero artificial shift.

Let \(I=[\alpha_-,\alpha_+]\)\allowbreak{}, \(B_{\rm chart}=1+\max(|\alpha_-|,|\alpha_+|)\)\allowbreak{}, and \(\omega=\rho(1,\alpha)\)\allowbreak{} with \(1\le\rho\le2,\alpha\in I\)\allowbreak{}. Fix an integer \(N\ge1\)\allowbreak{}, set the artificial shift equal to zero, and define

\begin{equation*}
\fitmath[0pt]{d_{k,\ell,r}=1+j_{|\ell|,r}^2-(\omega\cdot k)^2,\quad \mathcal S=\{(k,\ell,r):|d_{k,\ell,r}|\le1\},\quad \mathcal R=\mathcal S^c,\quad L_N=\lceil2B_{\rm chart}N\rceil .}
\end{equation*}
Consider the full root index set \(\mathcal Z_N=\{k:|k|_\infty\le N\}\times\mathbb Z\times\mathbb N\)\allowbreak{}. Its singular coordinates all satisfy \(|\ell|\le L_N\)\allowbreak{}. To see this without an asymptotic spectral estimate, an angular-sector eigenfunction \(\psi(r,\theta)=v(r)e^{i\ell\theta}\)\allowbreak{} with eigenvalue \(j_{|\ell|,r_0}^2\)\allowbreak{} has the Dirichlet energy identity

\begin{equation*}
\fitmath[0pt]{j_{|\ell|,r_0}^2\|\psi\|_{L^2(D)}^2 =\int_D\bigl(|\partial_r\psi|^2+r^{-2}|\partial_\theta\psi|^2\bigr) \ge \ell^2\|\psi\|_{L^2(D)}^2 .}
\end{equation*}
Here \(r_0\)\allowbreak{} is the radial eigenfunction label, and \(r\)\allowbreak{} in the integral is the polar coordinate. The inequality uses \(r\le1\)\allowbreak{} and \(\partial_\theta\psi=i\ell\psi\)\allowbreak{}. Thus \(|\ell|\le j_{|\ell|,r_0}\)\allowbreak{}. At a singular site, the upper half of \(|d|\le1\)\allowbreak{} gives exactly

\begin{equation*}
\fitmath[0pt]{j_{|\ell|,r_0}^2\le(\omega\cdot k)^2 .}
\end{equation*}
There is no additional \(+1\)\allowbreak{} term. At the time cutoff, \(|\omega\cdot k|\le2(1+|\alpha|)N\le2B_{\rm chart}N\)\allowbreak{}. This proves the claim, including the equality faces of the singular split.

In the three base coordinates \((k_1,k_2,\ell)\)\allowbreak{}, set

\begin{equation*}
\fitmath[0pt]{B_{\rm in}=\{k:|k|_\infty\le N\}\times[-L_N,L_N],\qquad B_{\rm out}=\{k:|k|_\infty\le N\}\times\mathbb Z .}
\end{equation*}
Then \(B_{\rm in}\)\allowbreak{} lies in the maximum-norm cube of radius \(L_N\)\allowbreak{} about zero, and the actual hybrid coordinate set is precisely

\begin{equation*}
\fitmath[50pt]{(\mathcal S\cap(B_{\rm in}\times\mathbb N)) \ \cup\ (\mathcal R\cap(B_{\rm out}\times\mathbb N)) =\mathcal Z_N .}
\tag{8.1}
\end{equation*}
Every singular coordinate is in the inner box by the proved bound; every regular coordinate is in the outer box by its definition. Conversely both pieces have the required time cutoff. This proves equality of coordinate sets, not merely containment of an auxiliary compression. The domain is consequently the full graph domain \(\{v\in\ell^2(\mathcal Z_N):\sum_z\mu_z^4|v_z|^2<\infty\}\)\allowbreak{}; all angular and radial modes of the original root remain present.

For the history-dependent application choose \(c_\Omega=2B_{\rm chart}\)\allowbreak{} in (7.2). At the next root \(N=N_{n+1}\)\allowbreak{}, equation (8.1) identifies it with an allowed hybrid having \textbf{exactly} radius \(L_N=R_{n+1}\)\allowbreak{}. Therefore a reconstruction theorem stated for arbitrary hybrids with inner box in a radius-\(L\)\allowbreak{} cube and this permitted outer box can be instantiated with \(L=R_{n+1}\)\allowbreak{}. All reference sets through this endpoint have already been selected. No reference at an integer larger than \(R_{n+1}\)\allowbreak{} is used. For any fixed power \(a\ge0\)\allowbreak{},

\begin{equation*}
\fitmath[50pt]{R_{n+1}^a\le(2B_{\rm chart}+1)^aN_{n+1}^a,}
\tag{8.2}
\end{equation*}
so this radius conversion changes a finite constant, not a cutoff exponent.

The larger radius \(\lceil(1+\sqrt2 W)N\rceil\) used for a fixed
potential could require reference sets beyond the last selected
scale. We therefore apply the reconstruction estimate at (8.1).
Here the shift is zero, as required for the stated radius.

This proves the construction under \(O_H\). In the application to
Theorem~\DiskRef{thm:main}{1.1}, the estimate at the radius in (8.1) follows
from Appendices~\ref{app:fact02} and~\ref{app:fact03}.

\section{Multiscale estimates for a sequence of potentials}\label{app:fact02}
In the iteration the potential changes with the approximate solution.
To estimate the measure of the excluded frequencies we compare the
spectral distances for two potentials on the same set of coordinates.
This allows us to make a single exclusion at each integer scale.

\phantomsection\addcontentsline{toc}{subsection}{Statement}
We fix a finite sequence of potentials on the whole frequency region.
The estimates below are uniform in the length of this sequence.
At each scale we assume a bound for the \(L^2\) inverse of the
operator under consideration.

\subsubsection*{1. Notation and choice of the exponents}
Let \(D\) be the open unit disk with Dirichlet boundary condition.
Equip \(\mathbb T^2=(\mathbb R/(2\pi\mathbb Z))^2\) with normalized
Haar measure. Use the orthonormal complex basis formed by the time
Fourier modes and the Dirichlet Fourier--Bessel modes, indexed by
\(z=(k,\ell,n)\in\mathbb Z^2\times\mathbb Z\times\mathbb N\),
where \(\mathbb N=\{1,2,\ldots\}\).
If \(j_{\nu,n}\) is the \(n\)-th positive zero of \(J_\nu\), put

\begin{equation*}
\fitmath[0pt]{\begin{gathered}
\mu _{z}=(1+j_{|\ell |,n}^{2})^{1/2}, b_{z}=(k,\ell),\\
\rho _{b}(z,z')=|k-k'|_{2}+|\ell -\ell '|.
\end{gathered}}
\end{equation*}
Both angular signs and every radial index are retained. Fix real \(a<b\)\allowbreak{}, put \(B=1+\max (|a|,|b|)\)\allowbreak{}, and define

\begin{equation*}
\fitmath[0pt]{\Omega =\{\varrho (1,\alpha):1\le \varrho \le 2, a\le \alpha \le b\}.}
\end{equation*}
Fix \(0\le\beta<1\). For a matrix \(C\) between coordinate
subspaces and \(u\ge0\), let \(|C|_u\) be the maximum, over
\(\sigma\in\{0,2\}\), of its absolute row and column sums with weight

\begin{equation*}
\fitmath[0pt]{(1+\rho _{b}(z,z'))^{u} (1+|n-n'|)^{\beta} (\mu _{z}/\mu _{z'})^{\sigma}.}
\end{equation*}
We extend entries by zero when computing norms. For a finite
matrix \(C\) on a subset of \(\mathbb Z^3\) set

\begin{equation*}
\fitmath[0pt]{\begin{gathered}
a_{C}(h)=\sup _{i-j=h}|C_{ij}|,\\
D_{t}(C)=[K_{0} \sum _{h \in  \mathbb Z^{3}}a_{C}(h)^{2} \max (1,|h|_{\infty})^{2t}]^{1/2}.
\end{gathered}}
\end{equation*}
An empty supremum of nonnegative numbers is zero. Empty spaces have their unique inverse of norm zero. Distances to empty sets are \(\infty\)\allowbreak{}; the diameter of an empty set is zero.

We take the following exponents.

\begin{equation*}
\fitmath[0pt]{\begin{gathered}
s_{0}=r=2, \delta =1/4, C_{1}=2520, \chi =4C_{1}+4,\\
\tau =6\chi +1, \tau '=3\tau +12, \kappa _{BB}=\tau '+5,\\
s_{1}=3\kappa _{BB}+\chi (\tau +3)+2C_{1}+1,\\
p_{\mathrm{buf}}=\tau '+2, S_{\mathrm{mom}}=s_{1}+r+p_{\mathrm{buf}}, v_{\ast}=s_{1}+r.
\end{gathered}}
\end{equation*}
Choose a finite real \(S_{\mathrm{out}}\ge s_{1}\)\allowbreak{} before all normalizations and thresholds. Use the normalization \(K_{0}\)\allowbreak{} permitted by \hyperref[app:fact08]{Appendix~H} with upper regularity index \(S_{\ast}=S_{\mathrm{out}}\)\allowbreak{}, enlarged if necessary so that

\begin{equation*}
\fitmath[0pt]{\begin{gathered}
\sqrt{K_{0}}\ge 2^{1+\max (s_{1}-1,0)} M_{\mathrm{lattice}}(s_{0}),\\
M_{\mathrm{lattice}}(v)=[\sum _{h \in  \mathbb Z^{3}}\max (1,|h|_{\infty})^{-2v}]^{1/2}, v>3/2.
\end{gathered}}
\end{equation*}
Fix \(\Omega _{0}\ge 1\)\allowbreak{} with \(\Omega\)\allowbreak{} contained in \([-\Omega _{0},\Omega _{0}]^{2}\)\allowbreak{}, \(0<\gamma ,\zeta _{\ast}\le 1\)\allowbreak{}, \(0<\kappa _{0}\le 1\)\allowbreak{} and \(E\ge 1\)\allowbreak{}. Let \(G_{\gamma}\)\allowbreak{} and \(R_{\Gamma}\)\allowbreak{} be the closed frequency set for the chain estimate and integer low-radius threshold of \hyperref[app:fact11]{Appendix~K} with parameter \(\Omega _{0}\)\allowbreak{}, \(\gamma\)\allowbreak{} and singular threshold one. Choose its fixed constant \(C_{\ast}\ge 1\)\allowbreak{} so that

\begin{equation*}
\fitmath[0pt]{\begin{gathered}
|[-\Omega _{0},\Omega _{0}]^{2} \setminus  G_{\gamma}|\le C_{\ast} \gamma ,\\
R_{\Gamma}\le C_{\ast} \gamma ^{-12} \Gamma ^{92},
\end{gathered}}
\end{equation*}
and every such chain has length at most
\(C_{\ast}\gamma^{-31}\Gamma^{234}K\) if the multiplicity at
each spatial label with \(|\ell|+n<R_\Gamma\) is at most \(K\ge1\).
The radii \(R_\Gamma\) in this estimate differ from the stage radii
\(R_j^{\mathrm{stage}}\) below.

For \(u\ge 0\)\allowbreak{} and \(0\le q<1\)\allowbreak{} define the numerical series

\begin{equation*}
\fitmath[0pt]{\begin{gathered}
\Phi _{u}(q)=\sum _{d\ge 1}d^{\max (u,1)}q^{d-1},\\
\Psi _{u}(q)=\sum _{d\ge 2}d^{\max (u,1)}q^{d-1}.
\end{gathered}}
\end{equation*}
Their values at \(q=0\)\allowbreak{} are given by the convergent series. Put

\begin{equation*}
\fitmath[50pt]{C_{br}=\sqrt{K_{0}}M_{\mathrm{lattice}}(r).}
\tag{1}
\end{equation*}
There is a finite integer \(N_{\ast}\ge 2\)\allowbreak{} depending only on the displayed fixed data, including \(S_{\mathrm{out}}\)\allowbreak{}, but not on the length or values of a potential prefix or on the cutoff schedule, with the properties below. The proof gives simultaneous sufficient lower bounds for \(N_{\ast}\)\allowbreak{}.

\subsubsection*{2. The scales and the hypotheses on the potentials}
Choose integers \(N_{b}\ge N_{\ast}\)\allowbreak{} and \(Q_{0}\ge N_{b}\)\allowbreak{}, set \(M_{b}=N_{b}^{\chi}\)\allowbreak{}, fix \(c_{\Omega}=2B\)\allowbreak{}, and define for every integer \(j\ge 0\)\allowbreak{}

\begin{equation*}
\fitmath[0pt]{Q_{j+1}=Q_{j}^{2}, R_{j}^{\mathrm{stage}}=\lceil c_{\Omega} Q_{j} \rceil.}
\end{equation*}
For each integer \(q\ge N_{b}\)\allowbreak{} let

\begin{equation*}
\fitmath[50pt]{p(q)=\min \{j\ge 0:q\le R_{j+1}^{\mathrm{stage}}\}.}
\tag{2}
\end{equation*}
Thus \(p(q)=0\)\allowbreak{} for \(N_{b}\le q\le R_{1}^{\mathrm{stage}}\)\allowbreak{}, and \(p(q)=j\)\allowbreak{} for \(R_{j}^{\mathrm{stage}}<q\le R_{j+1}^{\mathrm{stage}}\)\allowbreak{} when \(j\ge 1\)\allowbreak{}. In particular \(q=R_{j}^{\mathrm{stage}}\)\allowbreak{} belongs to the preceding block for \(j\ge 1\)\allowbreak{}. The function p is fixed by the schedule, is nondecreasing, and does not depend on a potential.

Fix an integer \(H\ge0\) and real families \(U_0,\ldots,U_H:\Omega\to L^\infty(\mathbb T^2\times D)\), independent of every shift \(\theta\)\allowbreak{}. Write \(u_{m}(\varrho ,\alpha)=U_{m}(\varrho (1,\alpha))\)\allowbreak{}. For each \(0\le m\le H\)\allowbreak{} assume finite constants \(M_{U,m},M_{\mathrm{rad},m},M_{\mathrm{ang},m}\ge 0\)\allowbreak{} with

\begin{equation*}
\fitmath[50pt]{\begin{gathered}
\| u_{m}(\varrho ,\alpha)\| _{\infty}\le M_{U,m},\\
\| u_{m}(\varrho ,\alpha)-u_{m}(\varrho ',\alpha)\| _{\infty}\\
\le M_{\mathrm{rad},m}|\varrho -\varrho '|,\\
\| u_{m}(\varrho ,\alpha)-u_{m}(\varrho ,\alpha ')\| _{\infty}\\
\le M_{\mathrm{ang},m}|\alpha -\alpha '|,\\
1-6M_{U,m}M_{\mathrm{rad},m}\ge \kappa _{0}.
\end{gathered}}
\tag{3}
\end{equation*}
Put \(V_{m}(\omega)=3U_{m}(\omega)^{2}\)\allowbreak{} as a real bounded scalar potential, and let \(T_{m}(\omega)\)\allowbreak{} be its full multiplication matrix. In addition to (3), assume that on the whole chart

\begin{equation*}
\fitmath[50pt]{\begin{gathered}
\max _{0\le m\le H} \sup _{\omega  \in  \Omega}|T_{m}(\omega)|_{S_{\mathrm{mom}}}\le E,\\
\max _{0\le m\le H} \sup _{\omega  \in  \Omega}|T_{m}(\omega)|_{0}\\
\le M_{b}^{-\tau}/4.
\end{gathered}}
\tag{4}
\end{equation*}
We assume that

\begin{equation*}
\fitmath[50pt]{\begin{gathered}
\sup _{\omega  \in  \Omega}\| V_{m}(\omega)-V_{j}(\omega)\| _{\infty}\\
\le (R_{j+1}^{\mathrm{stage}})^{-\tau}\\
\text{ for } \text{ all } 0\le j\le m\le H.
\end{gathered}}
\tag{5}
\end{equation*}
Equivalently, for every integer \(N_{b}\le q\le R_{H+1}^{\mathrm{stage}}\)\allowbreak{} and every \(p(q)\le m\le H\)\allowbreak{}, the same difference with \(j=p(q)\)\allowbreak{} is \(\le q^{-\tau}\)\allowbreak{}. For the forward implication use \(q\le R_{j+1}^{\mathrm{stage}}\)\allowbreak{}. Conversely take \(q=R_{j+1}^{\mathrm{stage}}\)\allowbreak{}, for which \(p(q)=j\)\allowbreak{}.

A sufficient, stronger finite-tail condition is obtained by putting

\begin{equation*}
\fitmath[0pt]{\begin{gathered}
\Delta _{h}^{\infty}=\sup _{\omega  \in  \Omega}\\
\| V_{h+1}(\omega)-V_{h}(\omega)\| _{\infty}, 0\le h<H,
\end{gathered}}
\end{equation*}
and requiring

\begin{equation*}
\fitmath[50pt]{\begin{gathered}
\sum _{h=j}^{m-1}\Delta _{h}^{\infty}\\
\le (R_{j+1}^{\mathrm{stage}})^{-\tau}, 0\le j\le m\le H.
\end{gathered}}
\tag{5a}
\end{equation*}
The sum is zero for \(j=m\). Only the potentials through \(H\)
enter (5a). We use (4) for each potential separately and require
no smallness of the differences in the high matrix norm.

All these estimates are required throughout \(\Omega\), including
at frequencies subsequently excluded.

\subsubsection*{3. Coordinate restrictions and the reference sets}
For fixed \(\omega\in\Omega\) and \(\theta\in\mathbb R\), put

\begin{equation*}
\fitmath[0pt]{d_{z}=\mu _{z}^{2}-(\omega  \cdot  k+\theta)^{2}, S=\{z:|d_{z}|\le 1\}, R=S^{c}.}
\end{equation*}
These coordinate sets do not depend on m. Let \(B_{\mathrm{in}}\)\allowbreak{} be a finite integer rectangle in the three base coordinates (\(k_{1}\)\allowbreak{},\(k_{2}\)\allowbreak{},\(\ell\)\allowbreak{}), or empty. Let \(B_{\mathrm{out}}\)\allowbreak{} contain \(B_{\mathrm{in}}\)\allowbreak{}; its time intervals are finite and its angular interval may be finite or infinite. Set

\begin{equation*}
\fitmath[0pt]{\begin{gathered}
A=(S \cap  (B_{\mathrm{in}} \times\mathbb N)) \cup  (R \cap  (B_{\mathrm{out}} \times\mathbb N)),\\
S_{A}=S \cap  (B_{\mathrm{in}} \times\mathbb N), R_{A}=R \cap  (B_{\mathrm{out}} \times\mathbb N),\\
H_{A}(T_{m})=\operatorname{diag}(d_{z})_{[A]}+T_{m}[A,A],\\
\operatorname{Dom}(H_{A}(T_{m}))=\{v \in  \ell ^{2}(A):\sum _{z \in  A}\mu _{z}^{4}|v_{z}|^{2}<\infty\}.
\end{gathered}}
\end{equation*}
Invertibility means bijectivity from this domain to \(\ell ^{2}(A)\)\allowbreak{}, with bounded inverse into \(\ell ^{2}(A)\)\allowbreak{}. Define the regular inverse and the Schur complement on \(A\) by

\begin{equation*}
\fitmath[0pt]{\begin{gathered}
G_{A}(T_{m})=(\operatorname{diag}(d_{z})_{[R_{A}]}+T_{m}[R_{A},R_{A}])^{-1},\\
W_{A}(T_{m})=T_{m}[S_{A},S_{A}]-T_{m}[S_{A},R_{A}]G_{A}(T_{m})T_{m}[R_{A},S_{A}],\\
F_{A}(T_{m})=\operatorname{diag}(d_{z})_{[S_{A}]}+W_{A}(T_{m}).
\end{gathered}}
\end{equation*}
The regular inverse exists under (4), and \(S_A\) has at most one
radial label per base point. Identify \(F_A(T_m)\) with its finite
matrix on \(E_A=b(S_A)\). Put
\(C_q(i)=\{b\in\mathbb Z^3:|b-i|_\infty\le q\}\).
Write \(A(q)\) for the class of these hybrids with \(B_{\mathrm{in}}\)
contained in some \(C_q(i_0)\). There is no further size bound on
\(B_{\mathrm{out}}\). When comparing potentials at a fixed parameter
point we use exactly the same \(A,S_A,R_A\) and principal set, even
if those sets vary with the parameters.

For each integer \(N_{b}\le q\le R_{H+1}^{\mathrm{stage}}\)\allowbreak{} define the compact reference set \(E_{q}\)\allowbreak{} using \(U_{p(q)}\)\allowbreak{} as follows. In the construction of \hyperref[app:fact10]{Appendix~J}, take

\begin{equation*}
\fitmath[0pt]{\begin{gathered}
n_{o}=2q, L_{q}=R_{q^{2}}, \Theta =1,\\
\delta _{q}=2q^{-\tau}, \zeta _{q}=\zeta _{\ast}q^{-2},\\
T_{q}^{\mathrm{shift}}=2\pi  L_{q}+2+2B n_{o},\\
S_{q}^{\mathrm{shift}}=T_{q}^{\mathrm{shift}}+1,\\
Q_{q}^{\mathrm{cov}}=B n_{o}+S_{q}^{\mathrm{shift}},\\
\Lambda _{q}=2(2B n_{o}+S_{q}^{\mathrm{shift}}).
\end{gathered}}
\end{equation*}
Put \(K_N=\{k\in\mathbb Z^2:|k|_\infty\le N\}\).
A sign cell fixes the signs in \(\{-1,0,1\}\) of the four affine functions
\[
 \omega\cdot k+\eta-\sigma\sqrt{\mu_z^2+\nu},
 \qquad \sigma,\nu\in\{-1,1\},
\]
for every \(z\in K_{n_o}\times\mathbb Z\times\mathbb N\) satisfying
\(\mu_z^2\le(2Bn_o+T_q^{\mathrm{shift}})^2+1\).
Include the six boundary planes of the chart and shift interval, delete
repeated planes and keep every nonempty cell in the closed parameter region.
To construct the finite family \(F_q\), take every such cell in
\(\Omega\times[-T_q^{\mathrm{shift}},T_q^{\mathrm{shift}}]\),
including all equality faces. For each integer angular center
\(|c|\le L_q+n_o\), take every pair of finite nested rectangles in
\(K_{n_o}\times[c-n_o,c+n_o]\). Retain the singular coordinates in
the inner rectangle and all regular coordinates in the outer rectangle.
Keep each distinct coordinate set once. This fixes \(F_q\) independently
of \(U\). A nonempty outer rectangle gives infinite regular radial tails,
with the graph domains specified above. Evaluate each fixed template
throughout \([-S_q^{\mathrm{shift}},S_q^{\mathrm{shift}}]\), even
outside the cell used to define it.

Put \(f_{q}=\#F_{q}\)\allowbreak{} and use the fixed common lower bound \(\kappa _{0}\)\allowbreak{} to define

\begin{equation*}
\fitmath[50pt]{\begin{gathered}
D_{q}^{\mathrm{cov}}=(2048/\pi ^{2}) f_{q}(b-a)S_{q}^{\mathrm{shift}}(2n_{o}+1)^{2}\\
[(Q_{q}^{\mathrm{cov}})^{2}+2]/\kappa _{0},\\
d_{q}(\omega ,\eta)=\min _{I \in  F_{q}}\operatorname{dist}(0,\operatorname{spec} H_{I}(T_{p(q)};\omega ,\eta)),\\
g_{q}(\omega)=|\{\eta  \in  [-S_{q}^{\mathrm{shift}},S_{q}^{\mathrm{shift}}]:d_{q}(\omega ,\eta)<2\delta _{q}\}|,\\
E_{q}=\{\omega  \in  \Omega :g_{q}(\omega)\le \delta _{q} D_{q}^{\mathrm{cov}}/\zeta _{q}\}.
\end{gathered}}
\tag{6}
\end{equation*}
Empty-template gaps are \(+\infty\). The family contains nonempty templates, so its minimum has the usual continuous finite meaning; the empty-family convention, if used, sets \(g_{q}=0\)\allowbreak{} and \(E_{q}=\Omega\)\allowbreak{}. Since \(q\ge N_{b}\ge 2\)\allowbreak{} and \(\tau >1\)\allowbreak{}, \(0<\delta _{q}\le 1\)\allowbreak{}. This is a newly constructed reference cover at spectral threshold \(2q^{-\tau}\); its open widened section in (6) uses \(2\delta _{q}=4q^{-\tau}\)\allowbreak{}. The proof applies the family theorem with an adjusted measure parameter to obtain precisely this definition using \(\kappa _{0}\)\allowbreak{}. In particular \(E_{q}\)\allowbreak{} is compact and \(\lvert\Omega\setminus E_q\rvert\le\zeta_\ast q^{-2}\). A cover known only at threshold \(q^{-\tau}\)\allowbreak{} cannot be reused in place of this construction.

For integers \(l<R_{H+1}^{\mathrm{stage}}\)\allowbreak{} define

\begin{equation*}
\fitmath[0pt]{\begin{gathered}
G_{l}=\Omega  \cap  G_{\gamma}, l<N_{b},\\
G_{l}=\Omega  \cap  G_{\gamma} \cap  \bigcap _{q=N_{b}}^{l} E_{q},\\
l\ge N_{b},
\end{gathered}}
\end{equation*}
and also define \(G_{R_{H+1}^{\mathrm{stage}}}\)\allowbreak{} by the same intersection. These sets depend only on reference families with index at most \(p(l)\)\allowbreak{} when \(l\ge N_{b}\)\allowbreak{}. They are independent of \(\theta\)\allowbreak{}, parent rectangles, window centers and current m. No exceptional set is included again when its reference spectral cover counts bad sites for a later potential.

\subsubsection*{4. Estimates for the inverse Schur matrices}
For every integer \(N_{b}\le M\le R_{H+1}^{\mathrm{stage}}\)\allowbreak{}, every integer \(p(M)\le m\le H\)\allowbreak{}, every \(\omega\)\allowbreak{} in \(G_{M-1}\)\allowbreak{}, every \(\theta\)\allowbreak{} in \(\mathbb R\), and every A in \(A(M)\)\allowbreak{}, one has

\begin{equation*}
\fitmath[50pt]{\begin{gathered}
H_A(T_m)\text{ is invertible and }\|H_A(T_m)^{-1}\|_{L^2\to L^2}<M^{\tau}\\
\Longrightarrow  D_{t}(F_{A}(T_{m})^{-1})\le (3/8)M^{\tau '+\delta \cdot t}\\
\text{ for } \text{ all } \text{ real } s_{0}\le t\le s_{1}.
\end{gathered}}
\tag{7}
\end{equation*}
Call this complete implication \(P(M,m)\)\allowbreak{}. For \(N_{b}\le M\le M_{b}\)\allowbreak{} in the stated range, (7) holds on all \(\Omega\)\allowbreak{}, independently of all \(E_{q}\)\allowbreak{} and even without (5). Equality of the \(L^{2}\)\allowbreak{} inverse norm with \(M^{\tau}\)\allowbreak{} is excluded from the good premise.

For every integer \(N_{b}\le q\le R_{H+1}^{\mathrm{stage}}\)\allowbreak{}, every \(p(q)\le m\le H\)\allowbreak{}, every \(\omega\)\allowbreak{} in \(G_{q-1}\)\allowbreak{}, every \(\theta\)\allowbreak{} in \(\mathbb R\), any parent A with finite \(B_{\mathrm{in}}\)\allowbreak{} of unrestricted size, and any i in \(E_{A}\)\allowbreak{}, define

\begin{equation*}
\fitmath[0pt]{\begin{gathered}
J=S_{A} \cap  (C_{q}(i) \times\mathbb N),\\
I=(S \cap  ((B_{\mathrm{in}} \cap  C_{q}(i)) \times\mathbb N))\\
\cup  (R \cap  ((B_{\mathrm{out}} \cap  C_{2q}(i)) \times\mathbb N)).
\end{gathered}}
\end{equation*}
If \(H_I(T_m)\) has inverse norm less than \(q^\tau\), then
the principal matrix \(F_A(T_m)[J,J]\) is invertible and

\begin{equation*}
\fitmath[50pt]{\begin{gathered}
D_{t}((F_{A}(T_{m})[J,J])^{-1})\\
\le (420/841)q^{\tau '+\delta \cdot t}<(1/2)q^{\tau '+\delta \cdot t}\\
\text{ for } \text{ all } s_{0}\le t\le s_{1}.
\end{gathered}}
\tag{8}
\end{equation*}
The set \(b(J)\) contains \(i\), has diameter at most \(2q\),
and satisfies \(\operatorname{dist}(i,E_A\setminus b(J))>q\).
By (8) this makes \(i\) locally good in the sense of
\hyperref[app:fact08]{Appendix~H}. Both the induction and the
comparison use the same potential \(T_m\).

A site \(i\) is locally good at scale \(q\) if some \(J'\subset E_A\)
contains \(i\), has diameter at most \(4q\), satisfies
\(\operatorname{dist}(i,E_A\setminus J')\ge q/2\), and has
\(D_t((F_A(T_m)[J',J'])^{-1})\le q^{\tau'+\delta t}\)
for every \(t\in[s_0,s_1]\).
Let \(B_{A,m,q}^{no}\) be the set of sites failing this condition. Then

\begin{equation*}
\fitmath[50pt]{\begin{gathered}
i \in  B_{A,m,q}^{no}\\
\Longrightarrow  \operatorname{dist}(0,\operatorname{spec} H_{I}(T_{m}))\le q^{-\tau}\\
\Longrightarrow  \operatorname{dist}(0,\operatorname{spec} H_{I}(T_{p(q)}))\le 2q^{-\tau}=\delta _{q}.
\end{gathered}}
\tag{9}
\end{equation*}
The canonical child here is nonempty because it contains the site. The second conclusion equivalently says the reference child fails to be invertible with inverse norm strictly \(<(1/2)q^{\tau}\)\allowbreak{}; equality counts as bad. The first conclusion equivalently uses the current threshold \(q^{\tau}\)\allowbreak{}. Both operators use exactly the same coordinates, true diagonal split and graph domain at the comparison point. The enlarged spectral threshold is included in the reference-set construction (6).

For every q,m as above, every \(\omega\)\allowbreak{} in \(G_{q}\)\allowbreak{}, every \(\theta\)\allowbreak{} in \(\mathbb R\) and every A in \(A(q^{\chi})\)\allowbreak{}, the number of sites of \(B_{A,m,q}^{no}\)\allowbreak{} for any fixed spatial label (\(\ell\)\allowbreak{},n) with \(|\ell |+n<R_{q^{2}}\)\allowbreak{} is at most

\begin{equation*}
\fitmath[50pt]{C_{K} \gamma ^{-132}\zeta _{\ast}^{-1}q^{2048},}
\tag{10}
\end{equation*}
where \(C_{K}\)\allowbreak{} depends only on the chart, \(\kappa _{0}\)\allowbreak{}, \(\Omega _{0}\)\allowbreak{} and the fixed spectral constant. The whole set \(B_{A,m,q}^{no}\)\allowbreak{}, including high-radius sites, has a partition with component diameter \(\le q^{C_{1}}\)\allowbreak{} and mutual distance \(\ge q^{2}\)\allowbreak{}. The BB-bad set is a subset of this set and inherits such a partition. No preservation of a diagonal-good alternative across potentials is required.

There is also a higher-order conclusion with the same moment cap E and the same supremum-norm assumption (5). Under the full quantifiers and \(L^{2}\)\allowbreak{} premise of (7), if \(M>M_{b}\)\allowbreak{} then

\begin{equation*}
\fitmath[50pt]{\begin{gathered}
D_{t}(F_{A}(T_{m})^{-1})\\
\le (3/10)M^{\tau '}[M^{\delta \cdot t}+D_{t}(W_{A}(T_{m})^{\mathrm{circ}})]\\
\text{ for } \text{ all } s_{0}\le t\le S_{\mathrm{out}},
\end{gathered}}
\tag{11}
\end{equation*}
where the superscript circ deletes diagonal entries. This finite matrix norm is defined without a uniform high coefficient cap. For \(e_{m,u}(\omega)=|T_{m}(\omega)|_{u}\)\allowbreak{}, whenever the displayed moment is finite,

\begin{equation*}
\fitmath[50pt]{\begin{gathered}
D_{t}(W_{A}(T_{m})^{\mathrm{circ}})\le C_{br} C_{t+r}e_{m,t+r}(\omega),\\
C_{u}=1+3^{\max (u-1,0)}[3+\Phi _{u}(1/2)].
\end{gathered}}
\tag{12}
\end{equation*}
With the fixed constant

\begin{equation*}
\fitmath[0pt]{C_{\mathrm{out}}=1+C_{br}[4/3+(16/9)\Phi _{S_{\mathrm{out}}+r}(1/3)+C_{S_{\mathrm{out}}+r}],}
\end{equation*}
for every M in (7), including its finite base band,

\begin{equation*}
\fitmath[50pt]{\begin{gathered}
D_{t}(F_{A}(T_{m})^{-1})\\
\le C_{\mathrm{out}} M^{\tau '}[M^{\delta \cdot t}+e_{m,t+r}(\omega)]
\end{gathered}}
\tag{13}
\end{equation*}
for \(s_{0}\le t\le S_{\mathrm{out}}\)\allowbreak{} whenever \(e_{m,t+r}(\omega)<\infty\)\allowbreak{}. The high moment in (13) is a coefficient in the estimate, not a new uniform cap or a high-index increment bound; no such difference bound is assumed. Only the low technical interval [\(s_{0}\)\allowbreak{},\(s_{1}\)\allowbreak{}] is propagated through the reference induction.

\subsubsection*{5. Measure estimates and the sequence of time cutoffs}
The compact prefix set \(K_{H}^{\mathrm{ref}}=G_{R_{H+1}^{\mathrm{stage}}}\)\allowbreak{} satisfies

\begin{equation*}
\fitmath[50pt]{\begin{gathered}
|\Omega  \setminus  K_{H}^{\mathrm{ref}}|\\
\le C_{\ast}\gamma +\zeta _{\ast} \sum _{q=N_{b}}^{R_{H+1}^{\mathrm{stage}}}q^{-2}\\
\le C_{\ast}\gamma +\zeta _{\ast} /(N_{b}-1).
\end{gathered}}
\tag{14}
\end{equation*}
It has positive area if the last expression is less than 3(b-a)/2. At stage \(j=0\)\allowbreak{} the integers \(N_{b}\le q\le R_{1}^{\mathrm{stage}}\)\allowbreak{} use only \(U_{0}\)\allowbreak{}. At stage \(1\le j\le H\)\allowbreak{} the new integers \(R_{j}^{\mathrm{stage}}<q\le R_{j+1}^{\mathrm{stage}}\)\allowbreak{} use only \(U_{j}\)\allowbreak{}. Changing the prefix length does not alter an already constructed \(E_{q}\)\allowbreak{} when the earlier \(U_{j}\)\allowbreak{} are unchanged. Extending a prefix by one potential requires checking (3)--(5) for that extension and constructing only the new block of \(E_{q}\)\allowbreak{}. This is a conditional extension rule, not an existence assertion for a suitable next potential.

For \(\theta=0\) and any integer \(Q\ge1\), the complete root on
\(K_Q\times\mathbb Z\times\mathbb N\) is an admissible hybrid in
\(A(\lceil c_\Omega Q\rceil)\). Indeed, its singular angular labels
satisfy \(|\ell|\le c_\Omega Q\). Its outer angular rectangle is
infinite, so every spatial coordinate is retained. At stage \(j\le H\),
the assertion \(P(R_{j+1}^{\mathrm{stage}},j)\) therefore applies to
the root cutoff \(Q_{j+1}\) with potential \(T_j\) on
\(G_{R_{j+1}^{\mathrm{stage}}-1}\) whenever the \(L^2\) inverse norm
is strictly below \((R_{j+1}^{\mathrm{stage}})^\tau\). The stronger
bound \(<Q_{j+1}^\tau\) suffices. The same assertion holds at the root
cutoff \(Q_j\) with \(T_j\). At the next root, the high coefficient
bound (13) is at most

\begin{equation*}
\fitmath[50pt]{\begin{gathered}
C_{\mathrm{root}} Q_{j+1}^{\tau '}\\
[Q_{j+1}^{\delta \cdot t}+e_{j,t+r}(\omega)],\\
C_{\mathrm{root}}=C_{\mathrm{out}}(c_{\Omega}+1)^{\tau '+\delta \cdot S_{\mathrm{out}}}.
\end{gathered}}
\tag{15}
\end{equation*}
The estimate is for the inverse of the Schur matrix. We recover
the full inverse in Appendix~\ref{app:fact03}. The radius in this
paragraph applies at \(\theta=0\). For arbitrary shifts, (7)--(13)
hold whenever the indicated restriction belongs to \(A(M)\).

If an entire sequence \(U_{m}\)\allowbreak{} is given with (3)--(4) for every m and

\begin{equation*}
\fitmath[50pt]{\begin{gathered}
\sum _{h=j}^{\infty} \Delta _{h}^{\infty}\\
\le (R_{j+1}^{\mathrm{stage}})^{-\tau}, j\ge 0,
\end{gathered}}
\tag{16}
\end{equation*}
then all finite-prefix conclusions hold coherently. More generally, it is enough that the direct bound (5) hold for every finite pair \(j\le m\)\allowbreak{}. There are common \(E_{q}\)\allowbreak{} for every integer \(q\ge N_{b}\)\allowbreak{} and a compact intersection \(K_{\infty}^{\mathrm{ref}}\)\allowbreak{} with the same area bound as (14). On it (7)--(13) hold for every integer \(M\ge N_{b}\)\allowbreak{} and every \(m\ge p(M)\)\allowbreak{}. No assertion about a limit potential or limiting response is added.

A fully causal sufficient per-increment rule for (5a), and for (16) when the entire sequence exists, is

\begin{equation*}
\fitmath[50pt]{\Delta _{h}^{\infty} \le (1/2)(R_{h+1}^{\mathrm{stage}})^{-\tau}.}
\tag{17}
\end{equation*}
The right hand side depends only on the cutoffs. Hence (17) implies
(5a) for every finite sequence satisfying (17). The estimates
(3)--(4) are still required separately.

For a completed whole-chart function increment \(h_{j+1}=U_{j+1}-U_{j}\)\allowbreak{}, put \(A_{j}=\sup _{\Omega}\| U_{j}\| _{\infty}\)\allowbreak{} and \(d_{j}=\sup _{\Omega}\| h_{j+1}\| _{\infty}\)\allowbreak{}. The directly checkable condition

\begin{equation*}
\fitmath[50pt]{3(2A_{j}+d_{j})d_{j}\le (1/2)(R_{j+1}^{\mathrm{stage}})^{-\tau}}
\tag{17a}
\end{equation*}
implies (17). This is only a sufficient estimate for the potential difference in the supremum norm; the independent bounds (3)--(4) still have to be established for the actual given function families.

\subsection*{Proof}\phantomsection\addcontentsline{toc}{subsection}{Proof}

\subsubsection*{1. Domains and Schur complements of the restricted operators}
Fix a finite prefix, a frequency, a shift and an admissible parent \(A\).
There are only finitely many retained time indices, so
\(c_A=\max_{k\ \mathrm{retained}}|\omega\cdot k+\theta|^2\) is finite.
The identity \(\mu_z^2=d_z+(\omega\cdot k+\theta)^2\) implies that
the maximal diagonal domain in \(\ell^2(A)\) is exactly

\begin{equation*}
\fitmath[0pt]{\{v:\sum _{z \in  A}\mu _{z}^{4}|v_{z}|^{2}<\infty\}.}
\end{equation*}
Indeed each of \(\lvert d_z\rvert\) and \(\mu _{z}^{2}\)\allowbreak{} is bounded by the other plus \(c_{A}\)\allowbreak{}. The diagonal operator is self-adjoint there and is bounded below. The bounded self-adjoint compression \(T_m[A,A]\) preserves this domain and self-adjointness. This identifies the domain pointwise; no bound uniform in \(\theta\)\allowbreak{} or in the parent location is needed for that identity.

Write \(\epsilon _{m,u}=\sup _{\Omega} |T_{m}|_{u}\)\allowbreak{}. Condition (4) implies \(\epsilon _{m,0}\le 1/2\)\allowbreak{}. On \(R_{A}\)\allowbreak{}, \(|d_{z}|>1\)\allowbreak{}. The regular Neumann series

\begin{equation*}
\fitmath[0pt]{\begin{gathered}
G_{A}(T_{m})=\sum _{d\ge 0}(-\operatorname{diag}(d_{z})_{[R_{A}]}^{-1}T_{m}[R_{A},R_{A}])^{d}\\
\operatorname{diag}(d_{z})_{[R_{A}]}^{-1}
\end{gathered}}
\end{equation*}
converges in the low weighted row and column norm, with norm at most
\((1-\epsilon_{m,0})^{-1}\). If \(v\) is the series applied to \(f\), then
\[
 v=\operatorname{diag}(d_z)_{[R_A]}^{-1}
       \bigl(f-T_m[R_A,R_A]v\bigr).
\]
Hence \(\operatorname{diag}(d_z)v\in\ell^2\), which places \(v\) in the
regular domain. These domain assertions also follow from part (C) of
\hyperref[app:fact10]{Appendix~J} with this \(A\) and threshold one.

By \hyperref[app:fact07]{Appendix~G}, b is one-to-one on \(S_{A}\)\allowbreak{}. Since \(B_{\mathrm{in}}\)\allowbreak{} is finite, \(S_{A}\)\allowbreak{} and \(E_{A}=b(S_{A})\)\allowbreak{} are finite. In the order \(R_{A}\)\allowbreak{},\(S_{A}\)\allowbreak{} the factorization

\begin{equation*}
\fitmath[50pt]{\begin{gathered}
H_{A}(T_{m})=[1 0; T_{SR} G_{A} 1]\\
\operatorname{diag}(\operatorname{diag}(d_{z})_{[R_{A}]}+T_{RR},F_{A}(T_{m}))\\
[1 G_{A} T_{RS}; 0 1]
\end{gathered}}
\tag{18}
\end{equation*}
holds on the specified domain. Here all T blocks are blocks of \(T_{m}\)\allowbreak{} relative to this A. The left factor and its inverse are bounded on \(\ell ^{2}(A)\)\allowbreak{}. The right factor and its inverse preserve the domain, because \(G_{A} T_{RS}\)\allowbreak{} maps the finite singular space into the regular domain. Multiplication on that domain proves (18). Consequently

\begin{equation*}
\fitmath[50pt]{\begin{gathered}
H_{A}(T_{m}) \mathrm{invertible} \Longleftrightarrow  F_{A}(T_{m}) \mathrm{invertible},\\
F_{A}(T_{m})^{-1}=(H_{A}(T_{m})^{-1})[S_{A},S_{A}],\\
\| F_{A}(T_{m})^{-1}\| \le \| H_{A}(T_{m})^{-1}\| .
\end{gathered}}
\tag{19}
\end{equation*}
The identity also holds in dimension zero. It concerns the Schur
complement formed on the given coordinate set. A principal submatrix
of an invertible matrix can be singular.

After identification by b, the unweighted-in-radius base row and column norm \(P_{u}\)\allowbreak{} of a singular matrix C is at most \(|C|_{u}\)\allowbreak{}: choose \(\sigma =0\)\allowbreak{} and discard the radial factor, which is at least one. The norm bridge (1) of \hyperref[app:fact08]{Appendix~H} therefore gives

\begin{equation*}
\fitmath[50pt]{D_{t}(C)\le C_{br} |C|_{t+r}.}
\tag{20}
\end{equation*}
All constants are independent of locations and actual cardinalities.

\subsubsection*{2. Uniform estimates for the interaction matrix}
In this section every coefficient is bounded only by \(\epsilon _{0}\le 1/2\)\allowbreak{} and \(\epsilon _{S_{\mathrm{mom}}}\le E\)\allowbreak{}. Put

\begin{equation*}
\fitmath[50pt]{\begin{gathered}
W_{\ast}=E+3^{\max (v_{\ast}-1,0)}[2E+1+E \Phi _{v_{\ast}}(1/2)],\\
H_{\ast}=C_{br} W_{\ast},\\
B_{\mathrm{buf}}=C_{br} 2^{-p_{\mathrm{buf}}}E \Psi _{S_{\mathrm{mom}}}(1/2),\\
C_{\mathrm{base}}=C_{br}[4/3+(16/9)E \Phi _{v_{\ast}}(1/3)].
\end{gathered}}
\tag{21}
\end{equation*}
These constants are fixed before \(N_{b}\)\allowbreak{} and before testing the actual low smallness in (4). On any actual ambient the single-high-factor regular estimate from \hyperref[app:fact07]{Appendix~G}, also expressed in (8)--(9) of \hyperref[app:fact08]{Appendix~H}, gives

\begin{equation*}
\fitmath[50pt]{\begin{gathered}
|G_{A}(T_{m})|_{u}\le 1+\epsilon _{m,u}\Phi _{u}(\epsilon _{m,0}),\\
|W_{A}(T_{m})|_{u}\\
\le \epsilon _{m,u}+3^{\max (u-1,0)}\\
[2\epsilon _{m,u}\epsilon _{m,0}/(1-\epsilon _{m,0}) +\epsilon _{m,0}^{2}(1+\epsilon _{m,u}\Phi _{u}(\epsilon _{m,0}))].
\end{gathered}}
\tag{22}
\end{equation*}
The same estimate on arbitrary ambients can be read directly from the regular series: put the weight of order u on one of the d interaction edges, use submultiplicativity of the radial weight, and telescope the \(\mu\)\allowbreak{} ratios. The resulting row and column sum is at most \(d^{\max (u,1)} \epsilon _{m,u} \epsilon _{m,0}^{d-1}\)\allowbreak{}. There is no cardinality factor and no second high coefficient factor. The three-factor product estimate for the self-energy puts the high weight on each factor in turn, giving exactly (22).

For \(0\le u\le v_{\ast}\)\allowbreak{}, the right side in (22) is \(\le W_{\ast}\)\allowbreak{}. Thus (20) yields

\begin{equation*}
\fitmath[50pt]{D_{t}(W_{A}(T_{m})^{\mathrm{circ}})\le H_{\ast} \text{ for } s_{0}\le t\le s_{1}}
\tag{23}
\end{equation*}
for all m in the prefix, every ambient, frequency and shift. Fix \(\Upsilon =H_{\ast}\)\allowbreak{} in the finite-matrix theorem of \hyperref[app:fact08]{Appendix~H}. Its thresholds \(\Theta _{BB}\)\allowbreak{} and \(N_{BB}\)\allowbreak{} depend only on the displayed data and \(S_{\ast}=S_{\mathrm{out}}\)\allowbreak{}. They are fixed before choosing \(N_{b}\)\allowbreak{}.

All exponent hypotheses of that proposition hold. Indeed

\begin{equation*}
\fitmath[0pt]{\begin{gathered}
\tau '>2\tau +4,\\
\chi \cdot \delta =C_{1}+1>C_{1},\\
s_{1}>3(\tau '+5)+\chi (\tau +3)+2C_{1}.
\end{gathered}}
\end{equation*}
The remaining inequality is \(\chi (6\chi +10)>3(18\chi +20+5C_{1})\)\allowbreak{}. Substituting \(C_{1}=(\chi -4)/4\)\allowbreak{} makes the difference \(6\chi^2-(191/4)\chi-45\), which is positive for \(\chi \ge 12\)\allowbreak{}. Our \(\chi =10084\)\allowbreak{} satisfies this. The only high index in its hypothesis \(H^{1}\)\allowbreak{} is \(s_{1}\)\allowbreak{}; \(S_{\mathrm{out}}\)\allowbreak{} is a regularity index fixed in its constants.

\subsubsection*{3. The initial range of scales}
Fix \(N_{b}\le M\le M_{b}\)\allowbreak{} and any m in the given prefix. Suppose \(H_{A}(T_{m})\)\allowbreak{} is invertible and \(\| H_{A}(T_{m})^{-1}\| <M^{\tau}\)\allowbreak{}. Put \(\Delta =M^{-\tau}\)\allowbreak{}. Every coordinate vector \(e_{z}\)\allowbreak{} is in its domain, and

\begin{equation*}
\fitmath[0pt]{\begin{gathered}
\| H_{A}(T_{m})e_{z}\| \ge \Delta ,\\
\| H_{A}(T_{m})e_{z}\| \le |d_{z}|+\| T_{m}[A,A]e_{z}\|\\
\le |d_{z}|+\epsilon _{m,0}.
\end{gathered}}
\end{equation*}
The last bound follows because the weighted zero moment dominates the unweighted Schur bound. By (4), \(\epsilon _{m,0}\le M_{b}^{-\tau}/4\le \Delta /4\)\allowbreak{}. Therefore

\begin{equation*}
\fitmath[50pt]{\begin{gathered}
|d_{z}|\ge 3\Delta /4=:a_{M},\\
\epsilon _{m,0}/a_{M}\le 1/3.
\end{gathered}}
\tag{24}
\end{equation*}
The full diagonal Neumann inverse converges. It has the specified domain because \(v=\operatorname{diag}(d_{z})^{-1}(f-T_{m}[A,A]v)\)\allowbreak{} implies \(\operatorname{diag}(d_{z})v\) is in \(\ell ^{2}(A)\)\allowbreak{}. To estimate its moment of order \(u\), assign the high base weight in a path with \(d\ge 1\)\allowbreak{} interaction edges by

\begin{equation*}
\fitmath[0pt]{\begin{gathered}
(1+\sum _{a=1}^{d} h_{a})^{u}\\
\le d^{\max (u-1,0)} \sum _{a=1}^{d}(1+h_{a})^{u}, h_{a}\ge 0.
\end{gathered}}
\end{equation*}
The radial weights are submultiplicative, and spectral ratios telescope. There are d+1 diagonal inverse factors, each bounded by \(a_{M}^{-1}\)\allowbreak{}. Both row and column sums are thus bounded by

\begin{equation*}
\fitmath[0pt]{a_{M}^{-d-1}d^{\max (u,1)}\epsilon _{m,u}\epsilon _{m,0}^{d-1}.}
\end{equation*}
Summing the absolutely convergent majorants, including the diagonal term with no interactions, gives

\begin{equation*}
\fitmath[50pt]{\begin{gathered}
|H_{A}(T_{m})^{-1}|_{u}\\
\le a_{M}^{-1}+a_{M}^{-2}\epsilon _{m,u}\\
\Phi _{u}(\epsilon _{m,0}/a_{M}).
\end{gathered}}
\tag{25}
\end{equation*}
Restrict its actual singular corner using (19), apply (20), and take \(u=t+r\le v_{\ast}\)\allowbreak{}. For t in [\(s_{0}\)\allowbreak{},\(s_{1}\)\allowbreak{}],

\begin{equation*}
\fitmath[50pt]{D_{t}(F_{A}(T_{m})^{-1})\le C_{\mathrm{base}} M^{2\tau}.}
\tag{26}
\end{equation*}
Since \(\tau '-2\tau +\delta \cdot s_{0}=\tau +25/2>0\)\allowbreak{}, the condition

\begin{equation*}
\fitmath[50pt]{N_{b}^{\tau '-2\tau +\delta \cdot s_{0}}\ge (8/3)C_{\mathrm{base}}}
\tag{27}
\end{equation*}
implies the bound (7) for every integer in the whole band, all m, all \(\theta\)\allowbreak{} and all \(\Omega\)\allowbreak{}. This uses no \(E_{q}\)\allowbreak{} and no tail hypothesis. It also avoids a support-diameter factor \(M^{t}\)\allowbreak{}. The stronger base smallness \(M_b^{-\tau}/4\) in (4) is what makes (24) valid at the upper end of the band; \(N_b^{-\tau}/4\) alone does not give this proof.

\subsubsection*{4. Local inversion in a larger rectangle}
Fix \(q\ge N_b\), \(p(q)\le m\le H\), and suppose \(P(q,m)\)
holds. For \(\omega\in G_{q-1}\), arbitrary \(\theta\) and any
\(A\) with finite singular set, form \(I,J\) as in the statement
at \(i\in E_A\). The rectangles remain nested, since
\(B_{\mathrm{in}}\subset B_{\mathrm{out}}\) and
\(C_q(i)\subset C_{2q}(i)\). Thus \(I\in A(q)\) has singular set
\(J\), regular set \(R_A\cap(C_{2q}(i)\times\mathbb N)\), and
coefficient matrix \(T_m[I,I]\).

The set \(b(J)\) contains \(i\) and has diameter at most \(2q\).
Points in \(E_A\setminus b(J)\) have distance greater than \(q\)
from \(i\). If \(z\in J\), \(y\in R_A\) and \(b_y\notin C_{2q}(i)\),
then \(\rho_b(z,y)>q\) by the triangle inequality. Only omitted
regular sites belonging to \(A\) enter this estimate. It therefore
holds also for thin rectangles and when the outer rectangle has
been cut off by the boundary of the larger set.

If the current child \(H_{I}(T_{m})\)\allowbreak{} is invertible with norm \(<q^{\tau}\)\allowbreak{}, \(P(q,m)\)\allowbreak{} gives \(a_{t}=(3/8)q^{\tau '+\delta \cdot t}\)\allowbreak{} as inverse bounds for \(F_{I}(T_{m})\)\allowbreak{}. Use the relative comparison (8) of \hyperref[app:fact10]{Appendix~J} with the actual parent A, its regular set \(R_{A}\)\allowbreak{}, the clipped outer rectangle and J. Together with (20) it gives

\begin{equation*}
\fitmath[50pt]{\begin{gathered}
D_{t}(F_{A}(T_{m})[J,J]-F_{I}(T_{m}))\\
\le C_{br}(1+2q)^{-p_{\mathrm{buf}}}\epsilon _{m,t+r+p_{\mathrm{buf}}}\\
\Psi _{t+r+p_{\mathrm{buf}}}(\epsilon _{m,0})\\
\le B_{\mathrm{buf}} q^{-p_{\mathrm{buf}}}, s_{0}\le t\le s_{1}.
\end{gathered}}
\tag{28}
\end{equation*}
Both sides use the same current potential. Choose \(N_{b}\)\allowbreak{} so that

\begin{equation*}
\fitmath[50pt]{B_{\mathrm{buf}} N_{b}^{-(p_{\mathrm{buf}}-\tau '-\delta \cdot s_{0})}\le 1/4.}
\tag{29}
\end{equation*}
The exponent is \(p_{\mathrm{buf}}-\tau '-\delta \cdot s_{0}=3/2>0\)\allowbreak{}. With \(e=B_{\mathrm{buf}} q^{-p_{\mathrm{buf}}}\)\allowbreak{}, one has \(a_{s_{0}}e\le 3/32\)\allowbreak{} and

\begin{equation*}
\fitmath[0pt]{\begin{gathered}
a_{s_{0}}^{2} e/q^{\tau '+\delta \cdot t}\\
\le (9/64)B_{\mathrm{buf}} q^{\tau '+\delta \cdot s_{0}-p_{\mathrm{buf}}}\\
q^{\delta \cdot (s_{0}-t)}\le 9/256.
\end{gathered}}
\end{equation*}
The exact inverse perturbation formula (15) of \hyperref[app:fact08]{Appendix~H}, in the fixed normalization, therefore yields

\begin{equation*}
\fitmath[50pt]{\begin{gathered}
D_{t}((F_{A}(T_{m})[J,J])^{-1})\\
\le [(3/8+9/256)/(1-3/32)^{2}]q^{\tau '+\delta \cdot t}\\
=(420/841)q^{\tau '+\delta \cdot t}<(1/2)q^{\tau '+\delta \cdot t}.
\end{gathered}}
\tag{30}
\end{equation*}
This gives (8) at scale \(q\) with the required geometry, although
the outer rectangle has radius \(2q\).

\subsubsection*{5. Comparison with the reference spectrum}
Keep \(q,m,\omega,\theta,A\) and the rectangle \(I\) of Section~4 fixed. If the local estimate fails at \(i\), Section~4 implies that \(H_I(T_m)\) is either singular or has inverse norm at least \(q^\tau\).

The child \(I\) is nonempty because it contains the true singular site
over \(i\). It has finitely many time indices and a fixed \(\mu^4\) domain.
By \hyperref[app:fact10]{Appendix~J}, its operator is self-adjoint and
bounded below, with compact resolvent. The distance
\(g_m=\operatorname{dist}(0,\operatorname{spec}H_I(T_m))\) vanishes
if the operator is noninvertible. Otherwise
\(g_m=\|H_I(T_m)^{-1}\|^{-1}\). Consequently

\begin{equation*}
\fitmath[50pt]{i \in  B_{A,m,q}^{no} \Longrightarrow  g_{m}\le h_{q}^{\mathrm{gap}}, h_{q}^{\mathrm{gap}}=q^{-\tau}.}
\tag{31a}
\end{equation*}
Set \(j=p(q)\)\allowbreak{}. At the fixed parameter point, the true S/R split, parent rectangles and canonical child coordinates do not depend on the potential. Choose a common ambient time cutoff containing I, and apply (S13) of \hyperref[app:fact09]{Appendix~I} to the same coordinate set I with the real scalar potentials \(V_{m}\)\allowbreak{} and \(V_{j}\)\allowbreak{}. Their diagonal operators and graph domains coincide. Compression of the bounded potential difference has operator norm at most its physical \(L^{\infty}\)\allowbreak{} norm. The spectral-distance estimate and (5) give

\begin{equation*}
\fitmath[50pt]{\begin{gathered}
g_{j}\le g_{m}+\| V_{m}(\omega)-V_{j}(\omega)\| _{\infty}\\
\le q^{-\tau}+(R_{j+1}^{\mathrm{stage}})^{-\tau}\\
\le 2q^{-\tau}=\delta _{q}.
\end{gathered}}
\tag{31b}
\end{equation*}
The last inequality uses \(q\le R_{p(q)+1}^{\mathrm{stage}}\)\allowbreak{}. If either spectral gap vanishes the same estimate still applies. Nonstrict endpoints are retained: inverse norm equal to \(q^{\tau}\)\allowbreak{} is current bad, and reference gap equal to \(\delta _{q}\)\allowbreak{} is also bad. The empty-space exception in (S13) is not needed here because I contains the site.

Equations (31a)--(31b) prove exactly (9). The reference inverse threshold is \(\delta _{q}^{-1}=(1/2)q^{\tau}\)\allowbreak{}. It is not \(q^{\tau}\)\allowbreak{}. We will use a reference cover actually built at \(\delta _{q}\)\allowbreak{} and whose open widened section has level \(2\delta _{q}=4q^{-\tau}\)\allowbreak{}.

This step needs no norm \(|T_{m}-T_{j}|_{u}\)\allowbreak{} with \(u>0\)\allowbreak{} and no preservation of a reference high inverse. Its only induction hypothesis was \(P(q,m)\)\allowbreak{}, at the same current potential and a smaller integer scale. The reference \(U_{j}\)\allowbreak{} is used only for the spectral section excluded once. No previously selected narrow cover is asserted to cover the enlarged reference section.

\subsubsection*{6. Measure estimate at a fixed scale}
At any q available in the prefix, \(j=p(q)\le H\)\allowbreak{}. Apply part (D) of \hyperref[app:fact10]{Appendix~J} with \(N=n_{o}=2q\)\allowbreak{}, \(R=L_{q}=R_{q^{2}}\)\allowbreak{}, \(\delta =2q^{-\tau}\)\allowbreak{}, \(\Theta =1\)\allowbreak{} and reference \(U_{j}\)\allowbreak{}. The separate chart hypotheses (3) hold on all \(\Omega\)\allowbreak{} with \(\kappa _{j}=1-6M_{U,j}M_{\mathrm{rad},j}\ge \kappa _{0}\)\allowbreak{}. Let \(D_{\mathrm{actual}}\)\allowbreak{} be the proposition's cover constant using this \(\kappa _{j}\)\allowbreak{}. Formula (6) instead uses the fixed bound \(\kappa _{0}\)\allowbreak{}, so

\begin{equation*}
\fitmath[0pt]{D_{\mathrm{actual}}=(\kappa _{0}/\kappa _{j})D_{q}^{\mathrm{cov}}.}
\end{equation*}
Use in that proposition the positive measure parameter \(\zeta _{\mathrm{actual}}=\zeta _{q} \kappa _{0}/\kappa _{j}\le \zeta _{q}\)\allowbreak{}. Then \(D_{\mathrm{actual}}/\zeta_{\mathrm{actual}}=D_q^{\mathrm{cov}}/\zeta_q\). Consequently its compact \(G_{\zeta _{\mathrm{actual}}}\)\allowbreak{} is exactly \(E_{q}\)\allowbreak{} of (6), its complementary area is \(\le \zeta _{\mathrm{actual}}\le \zeta _{q}\)\allowbreak{}, and its covering number is \(\lfloor 2D_{q}^{\mathrm{cov}} \Lambda _{q}/\zeta _{q} \rfloor\)\allowbreak{}. This choice makes \(E_{q}\)\allowbreak{} depend only on the frozen \(U_{j}\)\allowbreak{} and the fixed data, even if a later prefix uses different numerical bounds for the Lipschitz constants for \(U_{j}\)\allowbreak{}. Since \(q\ge 2\)\allowbreak{} and \(\tau >1\)\allowbreak{}, \(\delta =2q^{-\tau}\le 1\)\allowbreak{}. The reference operator must be evaluated on each fixed template over the entire enlarged shift interval, as stipulated in the statement and the proposition. Restricting a template to its defining sign cell would not supply that spectral-section theorem.

Consider a canonical child which (31b) makes reference-bad at threshold \(\delta _{q}\)\allowbreak{}, based at \(z=(k,\ell ,n)\)\allowbreak{} with \(|\ell |+n\le L_{q}\)\allowbreak{}. Choose associated time center \(k_{0}=k\)\allowbreak{} and angular center \(c=\ell\)\allowbreak{}. Translate time by -\(k_{0}\)\allowbreak{}. The inner rectangle is contained in the radius-q box and its outer rectangle in the radius-2q box \(Q_{c}\)\allowbreak{}. The clipped rectangles are nested and \(|c|\le L_{q}\)\allowbreak{}. The actual singular pattern is transformed by the exact identity (7) of \hyperref[app:fact10]{Appendix~J}: it replaces \(\theta\) by \(\theta+\omega\cdot k_0\) and preserves the actual graph domain and the multiplication coefficient. Its effective-shift bound (14) places that shift in [-\(T_{q}^{\mathrm{shift}}\)\allowbreak{},\(T_{q}^{\mathrm{shift}}\)\allowbreak{}]. There is no angular translation of \(U_{j}\)\allowbreak{}. Thus the canonical child is one of the actual hybrids in the union counted by part (D) of that proposition.

The family theorem uses reference spectral level \(\delta _{q}\)\allowbreak{} and its widened level \(2\delta _{q}=4q^{-\tau}\)\allowbreak{}. It supplies this newly constructed cover; a cover at level \(q^{-\tau}\)\allowbreak{} is never invoked. Its multiplicity constant is independent of \(\delta _{q}\)\allowbreak{}.

This count already includes all nested pairs and all nearby associated centers. There is no union bound over parents, later m, time centers or \(\theta\)\allowbreak{}. Each of those choices gives a member of the same covered union at the one reference \(U_{j}\)\allowbreak{}.

For explicit constants put

\begin{equation*}
\fitmath[50pt]{\begin{gathered}
c_{A}=2\pi +2+4B, c_{P}=1+(16/\pi ^{2})c_{A}^{2},\\
c_{S}=2\pi +3+2B, c_{Q}=B+c_{S}, c_{\Lambda}=2(2B+c_{S}),\\
C_{\mathrm{cnt}}=(131072\cdot 175616/\pi ^{2})c_{P}^{3} c_{S} c_{\Lambda}(c_{Q}^{2}+2)\\
(b-a)/\kappa _{0},\\
C_{K}=1+C_{\mathrm{cnt}} 3^{22}(C_{\ast}+3)^{11}, C_{d}=C_{\ast}C_{K}.
\end{gathered}}
\tag{32}
\end{equation*}
Part (E), equation (16), of the proposition bounds the spatial-label multiplicity in any translated time window by

\begin{equation*}
\fitmath[50pt]{\begin{gathered}
K_{q}=\max (1,K_{\mathrm{hyb}})\\
\le 1+C_{\mathrm{cnt}}(2q+1)^{22}(L_{q}+2q+1)^{11} \zeta _{\ast}^{-1}q^{2}\\
\le C_{K} \gamma ^{-132}\zeta _{\ast}^{-1}q^{2048}.
\end{gathered}}
\tag{33}
\end{equation*}
Here its factor 1/(\(\kappa _{j} \zeta _{\mathrm{actual}}\)\allowbreak{}) equals 1/(\(\kappa _{0} \zeta _{q}\)\allowbreak{}), which is exactly the coefficient used in (32).

Here \(L_{q}\le C_{\ast}\gamma ^{-12}q^{184}\)\allowbreak{}, \(2q+1\le 3q\)\allowbreak{} and \(L_{q}+2q+1\le (C_{\ast}+3)\gamma ^{-12}q^{184}\)\allowbreak{}. The exponent is \(22+11\cdot 184+2=2048\)\allowbreak{}. The count has no dependence on the enlarged spectral threshold \(2q^{-\tau}\) or the time-window radius once its strict arithmetic separation is satisfied.

\subsubsection*{7. Separation of the bad sites}
The definition of \(G_{\gamma}\)\allowbreak{} in \hyperref[app:fact11]{Appendix~K} supplies, by taking affine integer label \(a=0\)\allowbreak{} and \(\Gamma =\max (2,|v|_{\infty})\)\allowbreak{},

\begin{equation*}
\fitmath[50pt]{\begin{gathered}
|\omega  \cdot  v|\ge \gamma _{d} |v|_{\infty}^{-6},\\
\gamma _{d}=\gamma /64, v \in  \mathbb Z^{2} \setminus  \{0\}.
\end{gathered}}
\tag{34}
\end{equation*}
Indeed its \(\eta _{\Gamma}\)\allowbreak{} lower bound is \(\gamma \Gamma ^{-6}\)\allowbreak{}; for \(|v|_{\infty}=1\)\allowbreak{} the factor 64 suffices, and for larger v it only weakens that bound.

For A in \(A(q^{\chi})\)\allowbreak{}, the singular time window lies inside a translate of \(K_{L}\)\allowbreak{} with \(L=q^{\chi}\)\allowbreak{}, regardless of how large the outer regular rectangle is. The reference intervals have length \(h_{q}=2q^{-\tau}/(2\Lambda _{q})\)\allowbreak{}, and \(\Lambda _{q}\ge 8Bq\)\allowbreak{}. Since \(L+n_{o}\le 3q^{\chi}\)\allowbreak{}, (34) gives

\begin{equation*}
\fitmath[0pt]{\begin{gathered}
h_{q}\le q^{-\tau -1}/(8B),\\
\min _{0<|v|_{\infty}\le 2(L+n_{o})}|\omega  \cdot  v|\\
\ge \gamma _{d} 6^{-6}q^{-6\chi}.
\end{gathered}}
\end{equation*}
Because \(\tau =6\chi +1\)\allowbreak{}, the sufficient condition

\begin{equation*}
\fitmath[50pt]{N_{b}^{2}>6^{6}/(8B \gamma _{d})}
\tag{35}
\end{equation*}
makes the required separation strictly greater than \(h_{q}\)\allowbreak{} at every \(q\ge N_{b}\)\allowbreak{}. The same \(G_{\gamma}\)\allowbreak{} ensures this for all q; no new arithmetic exceptional set is removed per integer or per potential.

Assume \(P(q,m)\)\allowbreak{} has been proved for the current m, with \(p(q)\le m\le H\)\allowbreak{}. Sections 4--6 now show, on \(G_{q}\)\allowbreak{}, that its set of sites without a local inverse estimate \(B_{A,m,q}^{no}\)\allowbreak{} satisfies (33) at all spatial labels of radius \(<R_{q^{2}}\)\allowbreak{}. If these \(P(q,m)\)\allowbreak{} hold simultaneously for all such m, the same one reference cover supplies these counts simultaneously. Every point of this set is a true singular disk site; \(S_{A}\)\allowbreak{} is independent of the potential index m. Connect two distinct points of this finite set when their base maximum-norm distance is \(<q^{2}\)\allowbreak{}. Different connected components have distance \(\ge q^{2}\)\allowbreak{}.

Between any two sites of one component choose a simple path. The unique radial labels lift it to a sequence of distinct true singular disk sites with successive time and angular steps \(\le q^{2}\)\allowbreak{}. At each spatial label of radius \(<R_{q^{2}}\)\allowbreak{} the path multiplicity is at most \(K_{q}\)\allowbreak{}. Thus (S5)--(S7) of \hyperref[app:fact11]{Appendix~K} apply with \(\Gamma =q^{2}\)\allowbreak{} and threshold one. Its number of sites is at most \(C_{\ast} \gamma ^{-31} q^{468} K_{q}\)\allowbreak{}. Multiplying by the maximum step \(q^{2}\)\allowbreak{} bounds the distance between the endpoints by

\begin{equation*}
\fitmath[50pt]{C_{d} \gamma ^{-163}\zeta _{\ast}^{-1}q^{2518}.}
\tag{36}
\end{equation*}
Choose

\begin{equation*}
\fitmath[50pt]{N_{b}^{2}\ge C_{d} \gamma ^{-163}\zeta _{\ast}^{-1}.}
\tag{37}
\end{equation*}
Then every component has diameter \(\le q^{2520}=q^{C_{1}}\)\allowbreak{}. The proof uses simple paths between chosen endpoints, not a claim that a component has a Hamiltonian path. No high-radius multiplicity estimate is needed.

A site with the indicated local inverse is good regardless of its
diagonal entry. The bad sites of \(F_A(T_m)\) therefore form a
subset of \(B_{A,m,q}^{no}\). Intersecting the components with this
subset and omitting empty intersections preserves the diameter and
separation estimates. This proves (H3) at the current potential.

\subsubsection*{8. Choice of the initial scale and rounding of the induction scales}
All constants used so far depend only on the fixed data. Choose an integer \(N_{b}\ge \max (2,N_{BB})\)\allowbreak{} so that (27), (29), (35), (37) and

\begin{equation*}
\fitmath[50pt]{\begin{gathered}
H_{\ast} N_{b}^{-\delta \cdot s_{0}}\le 1/4,\\
(1+1/N_{b})^{[\chi \cdot (\tau '+\delta \cdot S_{\mathrm{out}})]}\le 6/5
\end{gathered}}
\tag{38}
\end{equation*}
hold. Every power margin is positive, and every condition is eventually true as \(N_{b}\)\allowbreak{} increases. For the last condition it suffices to take \(N_{b}\ge \chi \cdot (\tau '+\delta \cdot S_{\mathrm{out}})/\log (6/5)\)\allowbreak{}, by \(\log (1+x)\le x\)\allowbreak{}. One may therefore choose a fixed \(N_{\ast}\)\allowbreak{} so that these bounds hold for every integer \(N_{b}\ge N_{\ast}\)\allowbreak{}. This choice precedes (4); no inequality defining \(N_{\ast}\)\allowbreak{} contains the actual small coefficient norm.

For any integer \(M>M_{b}\)\allowbreak{} put

\begin{equation*}
\fitmath[0pt]{n=\lceil M^{1/\chi} \rceil, M'=n^{\chi}.}
\end{equation*}
Then \(n\ge N_{b}+1\)\allowbreak{}, \(M\le M'\)\allowbreak{}, and

\begin{equation*}
\fitmath[50pt]{\begin{gathered}
1\le M'/M\le (1+M^{-1/\chi})^{\chi}\le (1+1/N_{b})^{\chi},\\
(M'/M)^{\tau '+\delta \cdot t}\le 6/5, s_{0}\le t\le S_{\mathrm{out}}.
\end{gathered}}
\tag{39}
\end{equation*}
For \(M\ge 3\)\allowbreak{} and \(\chi \ge 2\)\allowbreak{} one has \(M^{1/\chi}\le \sqrt{M}\le M-1\)\allowbreak{}: the last inequality follows from \((M-1)^{2}\ge M\)\allowbreak{}. Taking ceilings gives \(n\le M-1\)\allowbreak{}. Consequently \(n<M\)\allowbreak{} and \(p(n)\le p(M)\)\allowbreak{}, including all perfect power and block-endpoint cases. No claim uniform over an unbounded regularity index t is made; \(S_{\mathrm{out}}\)\allowbreak{} was fixed at the outset.

\subsubsection*{9. Induction on the scale}
Fix H and a prefix satisfying the assumptions. Define \(P(M,m)\)\allowbreak{} exactly as (7), for all \(N_{b}\le M\le R_{H+1}^{\mathrm{stage}}\)\allowbreak{} and \(p(M)\le m\le H\)\allowbreak{}. Section 3 proves all of them in the finite base band, on all \(\Omega\)\allowbreak{}. If the prefix horizon is within the band there is no later step.

Let \(M>M_{b}\)\allowbreak{} be in range. Assume \(P(q,m')\)\allowbreak{} has been proved whenever \(N_{b}\le q<M\)\allowbreak{} and \(p(q)\le m'\le H\)\allowbreak{}. Fix m with \(p(M)\le m\le H\)\allowbreak{}, \(\omega\)\allowbreak{} in \(G_{M-1}\)\allowbreak{}, any \(\theta\)\allowbreak{} and A in \(A(M)\)\allowbreak{} satisfying the \(L^{2}\)\allowbreak{} premise. Set \(n=\lceil M^{1/\chi} \rceil\)\allowbreak{}, \(M'=n^{\chi}\)\allowbreak{} and \(j=p(n)\)\allowbreak{}. Section 8 gives

\begin{equation*}
\fitmath[50pt]{\begin{gathered}
N_{b}\le n<M, j=p(n)\le p(M)\le m\le H,\\
G_{M-1} \subset  G_{n} \subset  G_{n-1}.
\end{gathered}}
\tag{40}
\end{equation*}
The induction hypothesis gives \(P(n,m)\) on \(G_{n-1}\) for the same potential \(T_m\). By (31a) the failure of the local estimate at a site implies that the spectral gap on the corresponding rectangle is at most \(n^{-\tau}\). On this same rectangle, Section~5 and (5) bound the spectral gap for the reference potential associated with \(U_j\) by \(2n^{-\tau}\).

The reference exclusion \(E_{n}\)\allowbreak{} was built at exactly that threshold from \(U_{j}\)\allowbreak{}. It is included in \(G_{M-1}\)\allowbreak{}, since \(n\le M-1\)\allowbreak{}. Sections 6--7 therefore give (H3) for the current \(F_{A}(T_{m})\)\allowbreak{}, with the one reference cover and its doubled-width arithmetic check. The parent lies in \(A(n^{\chi})\)\allowbreak{} because \(M\le M'\)\allowbreak{}. We have not required a reference high inverse, and no assertion \(P(M,m)\)\allowbreak{} has been used in its own proof.

\(H^{1}\)\allowbreak{} of \hyperref[app:fact08]{Appendix~H} is (23), with the fixed \(\Upsilon =H_{\ast}\)\allowbreak{}. \(H^{2}\)\allowbreak{} follows from (19): \(\| F_{A}(T_{m})^{-1}\| <M^{\tau}\le (M')^{\tau}\)\allowbreak{}. The singular lattice has diameter \(\le 2M\le 2M'\le 4M'\)\allowbreak{}, its local-good definition is the exact one used above, and its actual BB-bad set has the partition of section 7. Apply that theorem at the exact pair n and \(M'=n^{\chi}\)\allowbreak{}. For \(s_{0}\le t\le s_{1}\)\allowbreak{} it gives

\begin{equation*}
\fitmath[50pt]{\begin{gathered}
D_{t}(F_{A}(T_{m})^{-1})\\
\le (1/4)(M')^{\tau '}[(M')^{\delta \cdot t}+D_{t}(W_{A}(T_{m})^{\mathrm{circ}})]\\
\le (1/4)(M')^{\tau '+\delta \cdot t}[1+H_{\ast}(M')^{-\delta \cdot t}]\\
\le (1/4)\cdot (6/5)\cdot (5/4)M^{\tau '+\delta \cdot t}\\
=(3/8)M^{\tau '+\delta \cdot t}.
\end{gathered}}
\tag{41}
\end{equation*}
The ratio 6/5 is (39) and the interaction factor 5/4 follows from (38), \(M'\ge N_{b}\)\allowbreak{} and \(t\ge s_{0}\)\allowbreak{}. This proves \(P(M,m)\)\allowbreak{} for every admissible m simultaneously. It is induction in M, not induction in m; m is fixed when invoking \(P(n,m)\)\allowbreak{}, and \(n<M\)\allowbreak{}.

After completing it, \(P(q,m)\)\allowbreak{} is available for every q,m in the prefix triangle. Sections 4--5 now yield (8)--(9) for arbitrary finite-singular parents on \(G_{q-1}\)\allowbreak{}; adding \(E_{q}\)\allowbreak{} gives (10) and the partition for all \(A(q^{\chi})\)\allowbreak{} on \(G_{q}\)\allowbreak{}. The same compact \(E_{q}\)\allowbreak{} works for every \(m\ge p(q)\)\allowbreak{}, with no extra exclusion per pair (q,m).

\subsubsection*{10. Estimates at higher orders}
The theorem application in section 9 was made with upper index \(S_{\ast}=S_{\mathrm{out}}\)\allowbreak{}. Its \(H^{1}\)\allowbreak{} and its local-good hypotheses still stop at \(s_{1}\)\allowbreak{}. Therefore the same application also gives, for \(s_{0}\le t\le S_{\mathrm{out}}\)\allowbreak{},

\begin{equation*}
\fitmath[0pt]{\begin{gathered}
D_{t}(F_{A}(T_{m})^{-1})\\
\le (1/4)(M')^{\tau '}[(M')^{\delta \cdot t}+D_{t}(W_{A}(T_{m})^{\mathrm{circ}})].
\end{gathered}}
\end{equation*}
Use (39) on its first term and \((M'/M)^{\tau '}\le 6/5\)\allowbreak{} on its second. This proves (11). The high norm of \(W_{A}\)\allowbreak{} is finite because its singular index set is finite; it has not been absorbed into \(H_{\ast}\)\allowbreak{}. No local certificate at \(t>s_{1}\)\allowbreak{} has been invoked.

For a pointwise coefficient expression, let \(e_{u}=|T_{m}(\omega)|_{u}\)\allowbreak{} be finite. Formula (22) is valid with pointwise moments. Since \(e_{0}\le 1/2\)\allowbreak{} and \(e_{u}\ge e_{0}\)\allowbreak{}, its right side is at most

\begin{equation*}
\fitmath[0pt]{\begin{gathered}
e_{u}\{1+3^{\max (u-1,0)}[2e_{0}/(1-e_{0})+e_{0}+e_{0}^{2} \Phi _{u}(e_{0})]\}\\
\le C_{u} e_{u}.
\end{gathered}}
\end{equation*}
The term \(e_{0}^{2}\)\allowbreak{} is bounded by \(e_{0} e_{u}\)\allowbreak{} without dividing by \(e_{u}\)\allowbreak{}, so this also holds when \(e_{u}=0\)\allowbreak{}. Applying (20) with \(u=t+r\)\allowbreak{} proves (12), with one high coefficient factor.

For the finite base band, apply the path estimate (25) pointwise at \(u=t+r\)\allowbreak{} whenever this moment is finite. It yields

\begin{equation*}
\fitmath[50pt]{\begin{gathered}
D_{t}(F_{A}(T_{m})^{-1})\\
\le C_{br}[(4/3)M^{\tau}+(16/9)M^{2\tau}e_{m,t+r}(\omega) \Phi _{t+r}(1/3)].
\end{gathered}}
\tag{42}
\end{equation*}
Because \(\tau '>2\tau\)\allowbreak{} and \(M\ge 1\)\allowbreak{}, (42) is bounded by (13) with the stated \(C_{\mathrm{out}}\)\allowbreak{}. For \(M>M_{b}\)\allowbreak{}, combine (11) and (12), and use that \(\Phi _{u}\)\allowbreak{} and \(C_{u}\)\allowbreak{} are nondecreasing in u. The same \(C_{\mathrm{out}}\)\allowbreak{} dominates both coefficients. Thus (13) holds on the whole integer range. No uniform moment above \(S_{\mathrm{mom}}\)\allowbreak{} and no positive-index matrix moment of a potential difference was used.

\subsubsection*{11. Summation of the excluded measures}
The sequence \(R_{j}^{\mathrm{stage}}\)\allowbreak{} is strictly increasing and unbounded because \(c_{\Omega}\ge 2\)\allowbreak{} and \(Q_{j+1}=Q_{j}^{2}\)\allowbreak{} with \(Q_{0}\ge 2\)\allowbreak{}. Hence (2) defines a nondecreasing integer function. For \(q\le R_{H+1}^{\mathrm{stage}}\)\allowbreak{} it satisfies \(p(q)\le H\)\allowbreak{}. When proving \(P(M,m)\)\allowbreak{}, every \(q\le M-1\)\allowbreak{} has \(p(q)\le p(M)\le m\)\allowbreak{}. Thus every \(E_{q}\)\allowbreak{} in its required layer is a function of already given \(U_{0}\)\allowbreak{},...,\(U_{m}\)\allowbreak{}. In particular the proof at M uses only \(P(n,m)\)\allowbreak{} at the smaller integer n and the difference in the supremum norm between current \(V_{m}\)\allowbreak{} and reference \(V_{p(n)}\)\allowbreak{}, with \(p(n)\le m\)\allowbreak{}. This checks causality at the potential level as well as at the integer-scale level.

When extending the prefix from \(H-1\) to \(H\) for \(H\ge1\), all old integers \(q\le R_{H}^{\mathrm{stage}}\)\allowbreak{} retain the identical reference and the identical definition (6). Only \(R_{H}^{\mathrm{stage}}<q\le R_{H+1}^{\mathrm{stage}}\)\allowbreak{} is added, using \(U_{H}\)\allowbreak{}. A new prefix must be checked against (3)--(5); this proof does not infer those properties from previous validity alone. For \(H=0\)\allowbreak{}, all q in the initial block use \(U_{0}\)\allowbreak{}, and all sums in (5) are zero. This handles the initial endpoint without \(U_{-1}\)\allowbreak{}.

Each \(E_{q}\)\allowbreak{} is compact and the common \(G_{\gamma}\)\allowbreak{} is closed. The finite prefix intersections are compact. Countable subadditivity, or the finite union bound for a prefix, gives (14), since

\begin{equation*}
\fitmath[0pt]{\begin{gathered}
\sum _{q=N_{b}}^{\infty} q^{-2}\\
\le \int _{N_{b}-1}^{\infty} x^{-2}dx=1/(N_{b}-1).
\end{gathered}}
\end{equation*}
Each \(q\) occurs once in the sum, independently of the number of
later potentials, shifts and rectangles for which its estimate is
used. The loss for the \(L^2\) gap at each time cutoff and any
further restrictions on the solution set are estimated separately.

\subsubsection*{12. The operator at a time cutoff}
For a disk eigenfunction in angular sector \(\ell\)\allowbreak{}, its polar Dirichlet energy identity is

\begin{equation*}
\fitmath[0pt]{\begin{gathered}
j_{|\ell |,n}^{2} \| \psi _{\ell ,n}\| _{2}^{2}\\
=\int _{D} (|\partial _{r} \psi |^{2}+r^{-2}|\partial _{\mathrm{angle}} \psi |^{2})\\
\ge \ell ^{2} \| \psi _{\ell ,n}\| _{2}^{2}.
\end{gathered}}
\end{equation*}
The last step uses \(r\le1\) and
\(\partial_{\mathrm{angle}}\psi=i\ell\psi\).
This proves \(|\ell|\le j_{|\ell|,n}\), including \(\ell=0\),
without additional spectral asymptotics. At a singular root site with
\(\theta=0\) and \(|k|_\infty\le Q\), the inequality \(d_z\le1\)
gives \(j_{|\ell|,n}^2\le|\omega\cdot k|^2\). On the chart,
\(|\omega\cdot k|\le2BQ=c_\Omega Q\), so all singular angular
labels lie in \([-\lceil c_\Omega Q\rceil,\lceil c_\Omega Q\rceil]\).

Take
\[
 B_{\mathrm{in}}=K_Q\times[-\lceil c_\Omega Q\rceil,\lceil c_\Omega Q\rceil],
 \qquad B_{\mathrm{out}}=K_Q\times\mathbb Z .
\]
The hybrid includes every singular and regular coordinate of
\(K_Q\times\mathbb Z\times\mathbb N\), hence equals the complete
time-cutoff space. Since \(c_\Omega\ge1\), the rectangle
\(B_{\mathrm{in}}\) lies in \(C_{\lceil c_\Omega Q\rceil}(0)\).
The operator retains the full spatial \(\mu^4\) domain. This proves
the claimed root membership.

At the next root \(Q=Q_{j+1}\)\allowbreak{}, its scale is \(R_{j+1}^{\mathrm{stage}}\)\allowbreak{} and \(p(R_{j+1}^{\mathrm{stage}})=j\)\allowbreak{}, so current \(T_{j}\)\allowbreak{} is an allowable potential in (7). The relevant prefix includes only \(U_{0}\)\allowbreak{},...,\(U_{j}\)\allowbreak{} and the reference exclusions already built by stage j. At \(Q_{j}\)\allowbreak{} the same claim follows from \(p(R_{j}^{\mathrm{stage}})\le j\)\allowbreak{} (for \(j=0\)\allowbreak{} it is zero). The root \(L^{2}\)\allowbreak{} premise \(<Q^{\tau}\)\allowbreak{} implies \(<(R^{\mathrm{stage}})^{\tau}\)\allowbreak{} since \(R^{\mathrm{stage}}\ge Q\)\allowbreak{}. Finally \(R^{\mathrm{stage}}\le c_{\Omega} Q+1\le (c_{\Omega}+1)Q\)\allowbreak{}, which converts (13) to (15) uniformly over \(s_{0}\le t\le S_{\mathrm{out}}\)\allowbreak{}. This conversion costs a fixed constant and preserves the slope \(\delta\)\allowbreak{}; it does not replace Q by \(Q^{\chi}\)\allowbreak{}.

For arbitrary \(\theta\)\allowbreak{} a singular angular radius can grow with \(\theta\)\allowbreak{}. That is why only this root-radius statement fixes \(\theta =0\)\allowbreak{}. All the local and all-integer implications were proved for arbitrary \(\theta\)\allowbreak{} on the declared parent class, with no such root shortcut.

\subsubsection*{13. Infinite sequences and a sufficient condition on the increments}
If an infinite sequence satisfying (16) is given, the triangle inequality makes every finite prefix satisfy (5). The same is true if (5) is given directly for all finite pairs, without an infinite sum. Every already defined \(E_{q}\)\allowbreak{} remains unchanged on later prefixes. Their common compact intersection satisfies (14) by the countable sum. Given M and \(m\ge p(M)\)\allowbreak{}, choose \(H\ge m\)\allowbreak{}. Then \(M\le R_{p(M)+1}^{\mathrm{stage}}\le R_{H+1}^{\mathrm{stage}}\)\allowbreak{}, and the finite-prefix theorem applies. This proves the infinite corollary; that corollary has not been used to justify the finite-prefix proof.

For the sufficient schedule (17), \(Q_{h+1}\ge Q_{1}\ge 4\)\allowbreak{}. With \(x=c_{\Omega} Q_{h+1}\ge 8\)\allowbreak{} one has

\begin{equation*}
\fitmath[0pt]{\begin{gathered}
R_{h+2}^{\mathrm{stage}}=\lceil Q_{h+1}x \rceil\ge 4x\\
\ge 2(x+1)\ge 2\lceil x \rceil=2R_{h+1}^{\mathrm{stage}}.
\end{gathered}}
\end{equation*}
Because \(\tau >1\)\allowbreak{}, for any finite \(m\ge j\)\allowbreak{},

\begin{equation*}
\fitmath[0pt]{\begin{gathered}
\sum _{h=j}^{m-1}(R_{h+1}^{\mathrm{stage}})^{-\tau}\\
\le (R_{j+1}^{\mathrm{stage}})^{-\tau}/(1-2^{-\tau})\\
\le 2(R_{j+1}^{\mathrm{stage}})^{-\tau}.
\end{gathered}}
\end{equation*}
Multiplying by 1/2 proves (5a) from (17), and the triangle inequality gives (5). The same convergent majorant proves (16) if the entire sequence actually exists. The endpoints of each stage block are fixed from \(Q_{0}\)\allowbreak{} before solving anything. Testing (17) on one completed increment uses only that increment and its known endpoint; it does not require an infinite future sequence. The independent whole-chart moment and chart bounds are not consequences of this scalar increment rule.

For (17a), the identity \(V_{j+1}-V_j=3(2U_jh_{j+1}+h_{j+1}^2)\) gives \(\Delta _{j}^{\infty}\le 3(2A_{j}+d_{j})d_{j}\)\allowbreak{} by the supremum norm product inequality, pointwise and then uniformly on \(\Omega\)\allowbreak{}. Thus (17a) implies the stated per-increment rule. This calculation requires no equation at points outside the actual solution set.

This completes the induction. The local inverse estimates always
refer to the current potential. The comparison with the earlier
potential uses only (5), whereas the moment bound (4) is required
for each potential separately. In Section~\DiskRef{sec:construction}{5}
we apply this result to the extensions of the Galerkin solutions.

\section{Reconstruction of the inverse on the graph domain}\label{app:fact03}
We recover the inverse of the time-truncated operator from the
inverse of its Schur complement. We first estimate the solution in
\(Y_s\) and then use the equation to estimate its graph norm.

\phantomsection\addcontentsline{toc}{subsection}{Statement}
\subsubsection*{I. Reconstruction from the Schur complement}
Let \(D=\{x\in\mathbb R^2:|x|_2<1\}\)\allowbreak{}, let \(A=1-\Delta_D\)\allowbreak{} on \(E=H^2(D)\cap H_0^1(D)\)\allowbreak{}, and equip \(E\)\allowbreak{} with the norm \(\|v\|_E=\|Av\|_{L^2(D)}\)\allowbreak{}. The time torus \(\mathbb T^2\)\allowbreak{} has normalized Haar measure. In its time Fourier and normalized complex Dirichlet Fourier--Bessel basis, write

\begin{equation*}
\fitmath[0pt]{z=(k,\ell,n)\in\mathbb Z^2\times\mathbb Z\times\mathbb N,\quad b_z=(k,\ell),\quad \mu_z=(1+j_{|\ell|,n}^2)^{1/2},\quad w(b)=(1+|b|_2^2)^{1/2}.}
\end{equation*}
Here \(\mathbb N=\{1,2,\ldots\}\)\allowbreak{} and \(j_{\nu,n}\)\allowbreak{} is the \(n\)\allowbreak{}-th positive zero of \(J_\nu\)\allowbreak{}. For real \(s\ge0\)\allowbreak{}, define Hilbert norms

\begin{equation*}
\fitmath[50pt]{Y_s(v)^2=\sum_z w(b_z)^{2s}|v_z|^2,\qquad X_s(v)^2=\sum_z w(b_z)^{2s}\mu_z^4|v_z|^2.}
\tag{1}
\end{equation*}
The same symbols denote the corresponding spaces. These are joint time and rotation norms: \(X_s\)\allowbreak{} is isometric to the rotational-lift image in \(H^s(\mathbb T^3;E)\)\allowbreak{}, by \hyperref[app:fact06]{Appendix~F}.

Fix an integer \(N\ge1\)\allowbreak{}, put \(\mathcal K_N=\{k:|k|_\infty\le N\}\)\allowbreak{} and \(\mathcal Z_N=\mathcal K_N\times\mathbb Z\times\mathbb N\)\allowbreak{}, and let \(\Pi_N\)\allowbreak{} be the time projection onto \(\mathcal K_N\)\allowbreak{}. Write \(Y_s^{(N)}=\Pi_NY_s\)\allowbreak{} and \(X_s^{(N)}=\Pi_NX_s\)\allowbreak{}. Neither angular nor radial coordinates are truncated.

Fix \(W\ge1\)\allowbreak{}, \(|\omega|_2\le W\)\allowbreak{}, and a real \(U\in L^\infty(\mathbb T^2\times D)\)\allowbreak{}. On \(Y_0^{(N)}\)\allowbreak{}, put

\begin{equation*}
\fitmath[50pt]{K_N=(\omega\cdot\partial_\varphi)^2,\quad T_N=3\Pi_N M_{U^2}\Pi_N,\quad H_N=A+K_N+T_N,\qquad \operatorname{Dom}(H_N)=X_0^{(N)}.}
\tag{2}
\end{equation*}
Thus \(K_N\)\allowbreak{} has multiplier \(-(\omega\cdot k)^2\)\allowbreak{}. Equation (2) is the actual graph-domain operator, equivalently with domain \(\Pi_NL^2(\mathbb T^2;E)\)\allowbreak{}. This assertion is at artificial shift zero.

Here are all the matrix norms used in the hypotheses. For \(\rho(z,z')=|k-k'|_2+|\ell-\ell'|\)\allowbreak{}, \(0\le\beta<1\)\allowbreak{}, and a matrix \(C\)\allowbreak{} between declared subsets of \(\mathcal Z_N\)\allowbreak{}, let \(|C|_s\)\allowbreak{} be the maximum, over \(\sigma\in\{0,2\}\)\allowbreak{}, of its absolute row and column sums with weight

\begin{equation*}
\fitmath[50pt]{(1+\rho(z,z'))^s(1+|n-n'|)^\beta(\mu_z/\mu_{z'})^\sigma .}
\tag{3}
\end{equation*}
The row and column suprema run over the declared coordinate sets. Zero extension is used only for computing norms. Fix nonnegative bounds \(e_0,e_2,e_S\)\allowbreak{} such that

\begin{equation*}
\fitmath[50pt]{|T_N|_j\le e_j\quad(j=0,2,S),\qquad e_0\le q_*<1,\quad e_2\le E_2<\infty,\quad e_S<\infty,}
\tag{4}
\end{equation*}
where \(q_*\)\allowbreak{} and \(E_2\)\allowbreak{} are fixed independently of \(N\)\allowbreak{} and of \(e_S\)\allowbreak{}. Here and below \(S\)\allowbreak{} is a fixed finite real number with \(S\ge4\)\allowbreak{}. The bounds may in particular be full multiplication-matrix moments before time compression.

Set

\begin{equation*}
\fitmath[0pt]{d_z=\mu_z^2-(\omega\cdot k)^2,\quad \mathcal S_N=\{z\in\mathcal Z_N:|d_z|\le1\},\quad \mathcal R_N=\mathcal Z_N\setminus\mathcal S_N.}
\end{equation*}
Let \(P_{\rm s},P_{\rm r}\)\allowbreak{} be the coordinate projections. For any two such sets, \(T_{IJ}\)\allowbreak{} is the corresponding rectangular compression of \(T_N\)\allowbreak{}. By \hyperref[app:fact07]{Appendix~G} the regular inverse exists on its actual graph domain, and the actual root Schur matrix is

\begin{equation*}
\fitmath[50pt]{\begin{gathered}
G_{\rm r}=(\operatorname{diag}(d)_{\mathcal R_N}+T_{\rm rr})^{-1}, \\
 F_N=\operatorname{diag}(d)_{\mathcal S_N} +T_{\rm ss}-T_{\rm sr}G_{\rm r}T_{\rm rs}.
\end{gathered}}
\tag{5}
\end{equation*}
The set \(\mathcal S_N\)\allowbreak{} is finite, and its projection to the base \(E_N=b(\mathcal S_N)\subset\mathbb Z^3\)\allowbreak{} is one-to-one. Identify \(F_N\)\allowbreak{} with that scalar matrix on \(E_N\)\allowbreak{}.

For a scalar matrix \(C\)\allowbreak{} on finite subsets of \(\mathbb Z^3\)\allowbreak{}, fix \(K_0>0\)\allowbreak{} and define

\begin{equation*}
\fitmath[50pt]{a_C(h)=\sup_{i-j=h}|C_{ij}|,\qquad D_t(C)^2=K_0\sum_{h\in\mathbb Z^3} \max(1,|h|_\infty)^{2t}a_C(h)^2 ,}
\tag{6}
\end{equation*}
with an empty supremum zero. Suppose there is an integer \(M\)\allowbreak{} and fixed constants \(c\ge1\)\allowbreak{}, \(C_Q\ge1\)\allowbreak{}, \(\tau'\ge0\)\allowbreak{}, \(0\le\delta<1/2\)\allowbreak{}, with

\begin{equation*}
\fitmath[50pt]{N\le M\le cN,\quad \operatorname{diam}_\infty E_N\le2M,}
\tag{7}
\end{equation*}
such that \(F_N\)\allowbreak{} is invertible and its own inverse \(Q_N=F_N^{-1}\)\allowbreak{} satisfies

\begin{equation*}
\fitmath[50pt]{\begin{aligned}
 D_4(Q_N)&\le C_QM^{\tau'+1},\\
 D_{S-2}(Q_N)&\le C_QM^{\tau'}
                      [M^{\delta(S-2)}+e_S].
 \end{aligned}}
\tag{8}
\end{equation*}
In the empty singular case \(F_N\)\allowbreak{} and \(Q_N\)\allowbreak{} are the unique maps on the zero-dimensional space, their norms are zero, and (8) is automatic.

Then \(H_N\)\allowbreak{} is invertible on its specified \(L^2\)\allowbreak{} domain. Put

\begin{equation*}
\fitmath[50pt]{R_N=H_N^{-1},\qquad \mathcal L_N=A^{-1}H_N,\qquad \mathcal G_N=R_N A .}
\tag{9}
\end{equation*}
For \(s=2,S\)\allowbreak{}, \(H_N:X_s^{(N)}\longrightarrow Y_s^{(N)}\)\allowbreak{} and \(R_N:Y_s^{(N)}\longrightarrow X_s^{(N)}\)\allowbreak{} are bounded inverse maps. The expressions \(\mathcal L_N\)\allowbreak{} and \(\mathcal G_N\)\allowbreak{} in (9) are bounded mutually inverse maps on \(X_s^{(N)}\)\allowbreak{}:

\begin{equation*}
\fitmath[50pt]{\mathcal L_N\mathcal G_N=I=\mathcal G_N\mathcal L_N \quad\hbox{on }X_s^{(N)},\qquad s=2,S.}
\tag{10}
\end{equation*}
The right factor \(A\)\allowbreak{} in \(\mathcal G_N\)\allowbreak{} acts from \(X_s^{(N)}\)\allowbreak{} to \(Y_s^{(N)}\)\allowbreak{}, where it is an isometric isomorphism.

There are constants \(C,C_S<\infty\)\allowbreak{}, independent of \(N,M,e_S\)\allowbreak{} and of \(U\)\allowbreak{} apart from (4), such that

\begin{equation*}
\fitmath[50pt]{X_2(\mathcal G_Ng)\le C N^{\tau'+3}X_2(g),}
\tag{11}
\end{equation*}
and

\begin{equation*}
\fitmath[50pt]{\begin{aligned}
 X_S(\mathcal G_Ng)\le {}&
 C_S N^{\tau'+3}X_S(g)\\
 &+C_S N^{\tau'+6}
       [N^{\delta(S-2)}+1+e_S]X_2(g).                  
 \end{aligned}}
\tag{12}
\end{equation*}
The analogous estimates for \(R_N f\)\allowbreak{} replace \(X_j(g)\)\allowbreak{} on the right by \(Y_j(f)\)\allowbreak{}. The constant \(C\)\allowbreak{} depends only on \(W,q_*,E_2,C_Q,c,K_0,\tau'\)\allowbreak{} and the fixed norm conventions; \(C_S\)\allowbreak{} may also depend on \(S,\delta,\beta\)\allowbreak{}. Thus precisely one high coefficient bound occurs, and the right-hand side and the solution are measured at the same index \(S\)\allowbreak{}. The constants can be taken uniformly when all these fixed data have fixed common bounds, \(K_0\)\allowbreak{} stays bounded away from zero, and \(q_*\)\allowbreak{} stays bounded away from one.

\subsubsection*{II. Verification of (8) for a fixed potential}
For clarity, the data required for this corollary are specified here; they are independent assumptions, not conclusions of reconstruction.

Fix \(a<b\)\allowbreak{}, set \(B=1+\max(|a|,|b|)\)\allowbreak{}, and let

\begin{equation*}
\fitmath[0pt]{\Omega=\{\varrho(1,\alpha):1\le\varrho\le2,\ a\le\alpha\le b\}.}
\end{equation*}
Fix one real map \(U:\Omega\to L^\infty(\mathbb T^2\times D)\)\allowbreak{}, independent of all integer scales and artificial shifts. In chart coordinates \(u(\varrho,\alpha)=U(\varrho(1,\alpha))\)\allowbreak{}, assume

\begin{equation*}
\fitmath[50pt]{\begin{gathered}
 \|u(\varrho,\alpha)\|_\infty\le M_U,\quad
 \|u(\varrho,\alpha)-u(\varrho',\alpha)\|_\infty
                                      \le M_r|\varrho-\varrho'|,\\
 \|u(\varrho,\alpha)-u(\varrho,\alpha')\|_\infty
                                      \le M_a|\alpha-\alpha'|,\qquad
 1-6M_U M_r\ge\kappa_0>0 .
 \end{gathered}}
\tag{13}
\end{equation*}
Here \(M_U,M_r,M_a\)\allowbreak{} are finite nonnegative constants. Let \(T(\omega)\)\allowbreak{} be the full multiplication matrix of \(3U(\omega)^2\)\allowbreak{}, define its norms by (3) on the full time lattice, and write \(\epsilon_j=\sup_{\omega\in\Omega}|T(\omega)|_j\)\allowbreak{}.

Use exactly the fixed exponents of \hyperref[app:fact12]{Appendix~L}:

\begin{equation*}
\fitmath[50pt]{\begin{gathered}
 s_0=r=2,\quad\delta=\tfrac14,\quad C_1=2520,\quad
 \chi=4C_1+4,\quad\tau=6\chi+1,\quad\tau'=3\tau+12,\\
 \kappa_{\rm BB}=\tau'+5,\quad
 s_1=3\kappa_{\rm BB}+\chi(\tau+3)+2C_1+1,\quad
 p=\tau'+2,\quad S_{\rm mom}=s_1+r+p .
 \end{gathered}}
\tag{14}
\end{equation*}
Choose a finite \(S_{\rm out}\ge\max(s_1,S-2)\)\allowbreak{} before fixing the normalization and scale thresholds. Fix the allowed normalization \(K_0\)\allowbreak{} of that proposition for this \(S_{\rm out}\)\allowbreak{}. Fix \(\Omega_0\ge1\)\allowbreak{} with \(\Omega\subset[-\Omega_0,\Omega_0]^2\)\allowbreak{}, \(0<\gamma,\zeta_*\le1\)\allowbreak{}, and \(E_{\rm mom}\ge1\)\allowbreak{}. Choose an integer \(N_b\ge N_*\)\allowbreak{}, where \(N_*\)\allowbreak{} is the threshold given by that proposition for these fixed data. Require, after this choice,

\begin{equation*}
\fitmath[50pt]{\epsilon_{S_{\rm mom}}\le E_{\rm mom},\qquad \epsilon_0\le N_b^{-\chi\tau}/4 .}
\tag{15}
\end{equation*}
Take the closed set \(G_\gamma\)\allowbreak{} and the compact sets \(\mathcal E_m\subset\Omega\)\allowbreak{}, \(m\ge N_b\)\allowbreak{}, given by that proposition for this same \(U\)\allowbreak{}. Define

\begin{equation*}
\fitmath[50pt]{G_j^{\rm freq}=\Omega\cap G_\gamma \cap\bigcap_{m=N_b}^j\mathcal E_m ,}
\tag{16}
\end{equation*}
with an empty intersection when \(j<N_b\)\allowbreak{}, and \(G_\infty^{\rm freq}=\bigcap_{j\ge N_b}G_j^{\rm freq}\)\allowbreak{}. Their verified area bound is

\begin{equation*}
\fitmath[50pt]{|\Omega\setminus G_\infty^{\rm freq}| \le C_*\gamma+\zeta_* /(N_b-1).}
\tag{17}
\end{equation*}
Here \(C_*\)\allowbreak{} is the fixed chart/spectral constant of that proposition.

Choose \(W\ge\max(1,\sup_{\omega\in\Omega}|\omega|_2)\)\allowbreak{}, and, for any integer \(N\ge1\)\allowbreak{}, put

\begin{equation*}
\fitmath[50pt]{c_\Omega=2B,\qquad M=\lceil2BN\rceil .}
\tag{18}
\end{equation*}
Suppose \(M\ge N_b\)\allowbreak{}, \(\omega\in G_{M-1}^{\rm freq}\)\allowbreak{}, and the actual operator (2) is invertible with the stated strict bound

\begin{equation*}
\fitmath[50pt]{\|H_N(\omega)^{-1}\|_{L^2\to L^2}<M^\tau.}
\tag{19}
\end{equation*}
Assume also the single pointwise high moment \(e_S=|T(\omega)|_S<\infty\)\allowbreak{}. Then (8) holds, and all of Part I follows, with bounds \(e_j=|T(\omega)|_j\)\allowbreak{}, \(q_*=1/4\)\allowbreak{}, \(E_2=E_{\rm mom}\)\allowbreak{}, and \(c=c_\Omega+1\)\allowbreak{}. The constants are uniform in \(N\)\allowbreak{} and \(\omega\)\allowbreak{} under the fixed data above and independent of the value of \(e_S\)\allowbreak{}.

In particular, a strict bound \(<N^\tau\)\allowbreak{} implies (19), but using the frequency layer \(G_{N-1}^{\rm freq}\)\allowbreak{} instead of \(G_{M-1}^{\rm freq}\)\allowbreak{} is not justified by this corollary. On \(G_\infty^{\rm freq}\)\allowbreak{} the implication holds at every such integer \(N\)\allowbreak{}, whenever (19) and the displayed pointwise moment hold. The uniform technical cap in (15) is still required only at \(S_{\rm mom}\)\allowbreak{}, even when \(S>S_{\rm mom}\)\allowbreak{}.

\subsubsection*{III. A coefficient estimate at the highest order}
Under Part I or Part II, suppose in addition that \(U\in X_S\)\allowbreak{} and there are fixed \(C_{\rm tr},R<\infty\)\allowbreak{}, a scalar \(\varepsilon\in\mathbb R\)\allowbreak{}, a nonnegative finite forcing quantity \(F_S\)\allowbreak{}, and \(0\le L\le R\)\allowbreak{}, such that the high-order bound in (8) can be chosen to obey

\begin{equation*}
\fitmath[50pt]{e_S\le C_{\rm tr}N^8 L[X_S(U)+|\varepsilon|F_S].}
\tag{20}
\end{equation*}
This is an independent pointwise hypothesis; it is not inferred here from the Galerkin equation. Then (11) remains unchanged and

\begin{equation*}
\fitmath[50pt]{\begin{aligned}
 X_S(\mathcal G_Ng)\le {}&
 C_S N^{\tau'+3}X_S(g)\\
 &+C_S N^{\tau'+14}
       [N^{\delta(S-2)}+1+X_S(U)+|\varepsilon|F_S]X_2(g).
 \end{aligned}}
\tag{21}
\end{equation*}
The constants may now also depend on \(C_{\rm tr},R\)\allowbreak{}. Equivalently, after enlargement one may use the common tame parameters

\begin{equation*}
\fitmath[50pt]{\kappa_N=C_SN^{\tau'+14},\qquad \Lambda_{N,S}=C_S[N^{\delta(S-2)}+1+X_S(U)+|\varepsilon|F_S],}
\tag{22}
\end{equation*}
so that \(X_2(\mathcal G_Ng)\le\kappa_NX_2(g)\)\allowbreak{} and \(X_S(\mathcal G_Ng)\le\kappa_N[X_S(g)+\Lambda_{N,S}X_2(g)]\)\allowbreak{}. The sharper low estimate (11) is retained before making this final optional enlargement.

\subsubsection*{IV. Potentials given by a Galerkin solution}
Under the hypotheses of Part II other than its pointwise assumption \(e_S<\infty\)\allowbreak{}, let \(S\ge4\)\allowbreak{} now be an integer. At the frequency \(\omega\)\allowbreak{} in that part, put \(u=U(\omega)\)\allowbreak{}. Suppose an integer \(1\le M_{\rm old}\le N\)\allowbreak{}, a real scalar \(\varepsilon\)\allowbreak{}, and a real forcing \(f\)\allowbreak{} satisfy

\begin{equation*}
\fitmath[50pt]{\begin{gathered}
u=\Pi_{M_{\rm old}}u,\\
 Au=-(\omega\cdot\partial_\varphi)^2u -\Pi_{M_{\rm old}}(u^3)+\varepsilon\Pi_{M_{\rm old}}f \quad\hbox{in distributions}.
\end{gathered}}
\tag{41}
\end{equation*}
The operator \(A\)\allowbreak{} and the values of \(u\)\allowbreak{} have the Dirichlet domain specified in Part I. For \(a=2,S\)\allowbreak{}, define

\begin{equation*}
\fitmath[0pt]{B_{a,8}(f)=\|f(\varphi,R_\theta x)\|_{H^a(\mathbb T^3;H^8(D))}, \qquad F_a=B_{a,8}(f),}
\end{equation*}
where \(R_\theta\)\allowbreak{} is planar rotation and the square of the ordinary \(H^8(D)\)\allowbreak{} norm is the sum of the squared \(L^2\)\allowbreak{} norms of all ordered Cartesian derivative tensors of orders zero through eight. This is the norm convention of \hyperref[app:fact04]{Appendix~D}. Require \(F_S<\infty\)\allowbreak{}, including when \(\varepsilon=0\)\allowbreak{}, and

\begin{equation*}
\fitmath[50pt]{X_S(u)<\infty,\qquad L_u=X_2(u)+|\varepsilon|F_2\le R_{\rm low}<\infty,}
\tag{42}
\end{equation*}
with \(R_{\rm low}\)\allowbreak{} fixed. There is no boundary condition on \(f\)\allowbreak{}.

Then the pointwise high-moment premise of Part II is given by \hyperref[app:fact04]{Appendix~D}, and

\begin{equation*}
\fitmath[50pt]{|T(\omega)|_S \le C_{S,\beta,R_{\rm low},W} M_{\rm old}^8 L_u[X_S(u)+|\varepsilon|B_{S,8}(f)] \le C_{S,\beta,R_{\rm low},W} N^8 L_u[X_S(u)+|\varepsilon|B_{S,8}(f)] .}
\tag{43}
\end{equation*}
Accordingly (21) and (22) hold with \(U=u\)\allowbreak{} and \(F_S=B_{S,8}(f)\)\allowbreak{}; in particular a common choice is

\begin{equation*}
\fitmath[50pt]{\kappa_N=C_SN^{\tau'+14},\qquad \Lambda_{N,S}=C_S[N^{(S-2)/4}+1+X_S(u)+|\varepsilon|B_{S,8}(f)].}
\tag{44}
\end{equation*}
The exact low bound remains (11). The constants have the dependencies of Part II together with \(S,R_{\rm low},W,\beta\)\allowbreak{}, and are independent of \(N,M_{\rm old}\)\allowbreak{} and the displayed high norms. The coefficient estimate uses precisely the equation at \(M_{\rm old}\)\allowbreak{}, while the inverse acts on the larger time space \(\Pi_N\)\allowbreak{}. The uniform assumptions (13)--(15), the frequency membership in \(G_{M-1}^{\rm freq}\)\allowbreak{}, and the actual current gap (19) remain in force.

For a family obtained by extending solutions, we require (15)
on the whole chart. The Galerkin equation need hold only on
the set where the solution was constructed.

\subsection*{Proof}\phantomsection\addcontentsline{toc}{subsection}{Proof}

We first combine the norm estimates of \hyperref[app:fact08]{Appendix~H}
with the factorization of \hyperref[app:fact07]{Appendix~G} and
the graph norm of \hyperref[app:fact06]{Appendix~F}. We then apply
\hyperref[app:fact12]{Appendix~L} at a fixed potential and
\hyperref[app:fact04]{Appendix~D} at the preceding cutoff.

\subsubsection*{1. Matrix moments and the joint Sobolev norms}
For a matrix \(C\)\allowbreak{} between any indicated coordinate subsets, define

\begin{equation*}
\fitmath[50pt]{P_s(C)=\max\{\sup_z\sum_{z'}(1+\rho(z,z'))^s|C_{zz'}|, \sup_{z'}\sum_z(1+\rho(z,z'))^s|C_{zz'}|\}.}
\tag{23}
\end{equation*}
In particular \(P_s(C)\le |C|_s\)\allowbreak{}, because the \(\sigma=0\)\allowbreak{} part of (3) has the additional radial weight \((1+|n-n'|)^\beta\ge1\)\allowbreak{}. On singular coordinates, the one-to-one base identification makes (23) exactly the scalar \(P_s\)\allowbreak{} norm of \hyperref[app:fact08]{Appendix~H}. All these norms are monotone under removing entries.

Here are the product estimates needed also on the infinite regular set. For composable matrices with finite displayed moments,

\begin{equation*}
\fitmath[50pt]{P_0(C_1\cdots C_m)\le\prod_{j=1}^mP_0(C_j),}
\tag{24}
\end{equation*}
and, for \(s\ge0\)\allowbreak{},

\begin{equation*}
\fitmath[50pt]{P_s(C_1\cdots C_m) \le m^{\max(s-1,0)} \sum_{j=1}^mP_s(C_j)\prod_{h\ne j}P_0(C_h).}
\tag{25}
\end{equation*}
For each intermediate-index path, the triangle inequality gives \(1+\rho(z_0,z_m)\le\sum_{j=1}^m(1+\rho(z_{j-1},z_j))\)\allowbreak{}. Raising to \(s\)\allowbreak{} and using the finite-sum power inequality gives the sum of the \(m\)\allowbreak{} weighted paths on the right of (25). For each choice of the weighted edge, summing the absolute paths successively in rows gives the product of row bounds, and summing in the reverse order gives the product of column bounds. The same argument with no weight gives (24), with constant one. Tonelli applies to these nonnegative sums; the displayed finite bounds prove convergence. This argument neither uses nor introduces a finite radial truncation.

For \(s\ge0\)\allowbreak{}, the Euclidean triangle inequality gives

\begin{equation*}
\fitmath[0pt]{w(b_z)\le w(b_{z'})+\rho(z,z'),\qquad w(b_z)^s\le c_s[w(b_{z'})^s+(1+\rho(z,z'))^s], \quad c_s=2^{\max(s-1,0)} .}
\end{equation*}
The value \(c_0=1\)\allowbreak{} is also valid. For a finite coefficient vector \(f\)\allowbreak{}, apply this estimate entrywise to \(Cf\)\allowbreak{}. The two resulting absolute matrices have row and column bounds \(P_0(C)\)\allowbreak{} and \(P_s(C)\)\allowbreak{}. For completeness, if a nonnegative matrix \(B\)\allowbreak{} has row bound \(r\)\allowbreak{} and column bound \(c\)\allowbreak{}, then

\begin{equation*}
\fitmath[0pt]{\sum_z\left|\sum_{z'}B_{zz'}v_{z'}\right|^2 \le r\sum_{z,z'}B_{zz'}|v_{z'}|^2 \le rc\sum_{z'}|v_{z'}|^2.}
\end{equation*}
Thus its \(L^2\)\allowbreak{} operator norm is at most \(\sqrt{rc}\)\allowbreak{}. It follows that

\begin{equation*}
\fitmath[50pt]{Y_s(Cf)\le c_s[P_0(C)Y_s(f)+P_s(C)Y_0(f)] .}
\tag{26}
\end{equation*}
Finite coefficient vectors are dense in \(Y_s\)\allowbreak{}. Inequality (26) therefore extends to that space, with the same matrix operator as on \(Y_0\)\allowbreak{}, since convergence in \(Y_s\)\allowbreak{} implies convergence in \(Y_0\)\allowbreak{}. This proves the needed joint time/rotation action estimate on full radial fibres.

\subsubsection*{2. An estimate using the diameter of the singular set}
Write

\begin{equation*}
\fitmath[0pt]{\mathfrak m_2=\left(\sum_{h\in\mathbb Z^3} \max(1,|h|_\infty)^{-4}\right)^{1/2}<\infty.}
\end{equation*}
The bridge (1) of \hyperref[app:fact08]{Appendix~H}, with its \(r=2\)\allowbreak{}, states

\begin{equation*}
\fitmath[50pt]{P_s(Q_N)\le(2+\sqrt2)^s K_0^{-1/2}\mathfrak m_2 D_{s+2}(Q_N),\qquad s\ge0.}
\tag{27}
\end{equation*}
The same \(K_0\)\allowbreak{} is used in (6) and (27). Every nonzero \(a_{Q_N}(h)\)\allowbreak{} has \(|h|_\infty\le2M\)\allowbreak{}. Since \(M\ge1\)\allowbreak{}, the defining weighted sums give exactly

\begin{equation*}
\fitmath[50pt]{D_{S+2}(Q_N)\le(2M)^4D_{S-2}(Q_N).}
\tag{28}
\end{equation*}
This is a finite displacement-support comparison, not a request for a high inverse theorem at index \(S+2\)\allowbreak{}. Combining (8), (27), and (28) gives

\begin{equation*}
\fitmath[50pt]{\begin{aligned}
 P_2(Q_N)&\le C M^{\tau'+1},\\
 P_S(Q_N)&\le C_S M^{\tau'+4}
                           [M^{\delta(S-2)}+e_S],\\
 P_0(Q_N)&\le P_2(Q_N).
 \end{aligned}}
\tag{29}
\end{equation*}
These are unweighted spatial moments, with no factor \((\mu_z/\mu_{z'})^2\)\allowbreak{}. That factor is unnecessary for their action on the spaces \(Y_s\)\allowbreak{}. The graph weight will be recovered from the actual operator equation in Section 4.

\subsubsection*{3. The inverse on \(Y_2\) and \(Y_S\)}
The inverse and estimates in \hyperref[app:fact07]{Appendix~G} apply to (2). Indeed \(T_N\)\allowbreak{} is bounded self-adjoint on \(Y_0^{(N)}\)\allowbreak{}, its low moment is less than one, the singular threshold is one, and the diagonal is realized on its maximal domain. Because the time set is finite, \(K_N\)\allowbreak{} is bounded on \(Y_0^{(N)}\)\allowbreak{}, and this maximal domain is precisely \(X_0^{(N)}\)\allowbreak{}. The proposition supplies the regular inverse on that domain and, for \(j=2,S\)\allowbreak{},

\begin{equation*}
\fitmath[50pt]{\begin{aligned}
 P_0(G_{\rm r})&\le(1-q_*)^{-1},\\
 P_j(G_{\rm r})&\le1+e_j\Phi_j(q_*),\qquad
 \Phi_j(q)=\sum_{m=1}^{\infty}m^{\max(j,1)}q^{m-1}.
 \end{aligned}}
\tag{30}
\end{equation*}
The series at \(q=0\)\allowbreak{} has value one. These bounds follow from (4) in that proposition, monotonicity in the actual low norm, and \(P_j\le|\cdot|_j\)\allowbreak{}. In particular the low and order-two bounds are fixed constants, and \(P_S(G_{\rm r})\le C_S(1+e_S)\)\allowbreak{}.

Let \(\pi_{\rm s},\pi_{\rm r}\)\allowbreak{} be restriction to the singular and regular coordinates, and \(\iota_{\rm s},\iota_{\rm r}\)\allowbreak{} the respective inclusions in \(Y_0^{(N)}\)\allowbreak{}. They have every \(P_j\)\allowbreak{} norm at most one. Define the actual rectangular maps

\begin{equation*}
\fitmath[0pt]{B_{\rm L}=\iota_{\rm s}-\iota_{\rm r}G_{\rm r}T_{\rm rs}, \qquad B_{\rm R}=\pi_{\rm s}-T_{\rm sr}G_{\rm r}\pi_{\rm r}.}
\end{equation*}
The exact domain-respecting block factorization in \hyperref[app:fact07]{Appendix~G} gives invertibility of \(H_N\)\allowbreak{} from that of \(F_N\)\allowbreak{} and gives

\begin{equation*}
\fitmath[50pt]{R_N=\iota_{\rm r}G_{\rm r}\pi_{\rm r} +B_{\rm L}Q_N B_{\rm R}.}
\tag{31}
\end{equation*}
In particular this is the inverse on \(L^2\)\allowbreak{} and its image lies in the actual domain \(X_0^{(N)}\)\allowbreak{}. The two rectangular factors retain all regular angular and radial coordinates.

By (24), (25), (30), and (4),

\begin{equation*}
\fitmath[0pt]{\begin{aligned}
 P_0(B_{\rm L})+P_0(B_{\rm R})
       +P_2(B_{\rm L})+P_2(B_{\rm R})&\le C,\\
 P_S(B_{\rm L})+P_S(B_{\rm R})&\le C_S(1+e_S).
 \end{aligned}}
\end{equation*}
For example the high product \(G_{\rm r}T_{\rm rs}\)\allowbreak{} is bounded by

\begin{equation*}
\fitmath[0pt]{c_S[P_S(G_{\rm r})P_0(T_{\rm rs}) +P_0(G_{\rm r})P_S(T_{\rm rs})] \le C_S[(1+e_S)e_0+e_S]\le C_S(1+e_S).}
\end{equation*}
There is only one high moment in this expression.

Apply (25) with \(m=3\)\allowbreak{} to the second term of (31), and use (29). At order two every factor other than \(Q_N\)\allowbreak{} has a fixed bound. At order \(S\)\allowbreak{}, the high weight either falls on \(Q_N\)\allowbreak{}, leaving fixed low norms of both rectangular factors, or on one rectangular factor, leaving the low bound \(P_0(Q_N)\le C M^{\tau'+1}\)\allowbreak{}. Consequently

\begin{equation*}
\fitmath[50pt]{\begin{aligned}
 P_2(R_N)&\le C M^{\tau'+1},\\
 P_0(R_N)&\le C M^{\tau'+1},\\
 P_S(R_N)&\le C_S M^{\tau'+4}
                       [M^{\delta(S-2)}+1+e_S].
 \end{aligned}}
\tag{32}
\end{equation*}
To see the last simplification explicitly, before enlargement its right side is bounded by a constant times

\begin{equation*}
\fitmath[0pt]{(1+e_S)+(1+e_S)M^{\tau'+1} +M^{\tau'+4}[M^{\delta(S-2)}+e_S].}
\end{equation*}
Since \(M\ge1,\tau'\ge0,\delta(S-2)\ge0\)\allowbreak{}, it is at most the last line of (32). In particular no product \(e_S^2\)\allowbreak{} has appeared.

Put \(\alpha=\tau'+1\)\allowbreak{}, \(\nu=\tau'+4\)\allowbreak{}, and

\begin{equation*}
\fitmath[0pt]{\mathfrak H_{N,S}=N^{\delta(S-2)}+1+e_S .}
\end{equation*}
Using \(N\le M\le cN\)\allowbreak{} in (32) and applying (26) gives

\begin{equation*}
\fitmath[50pt]{\begin{aligned}
 Y_2(R_Nf)&\le C N^\alpha Y_2(f),\\
 Y_S(R_Nf)&\le C_S N^\alpha Y_S(f)
                   +C_S N^\nu\mathfrak H_{N,S}Y_2(f).
 \end{aligned}}
\tag{33}
\end{equation*}
The coefficient of \(Y_S(f)\)\allowbreak{} uses \(P_0(R_N)\)\allowbreak{} in (32), not \(P_S(R_N)\)\allowbreak{}. Keeping it separate is necessary for the bound after a subsequent \(N^8\)\allowbreak{} estimate.

If the singular set is empty, \(Q_N=0\)\allowbreak{}, both maps through it are zero, and (31) consists only of the regular inverse. Bounds (32) and (33) still follow, since their right sides dominate (30). All identities thus include the empty case.

\subsubsection*{4. Recovery of the graph norm and the inverse identities}
The coefficient norms in (1) give an isometric bijection

\begin{equation*}
\fitmath[50pt]{A:X_s^{(N)}\longrightarrow Y_s^{(N)},\qquad X_s(v)=Y_s(Av),\quad s\ge0.}
\tag{34}
\end{equation*}
Its inverse is the coefficient multiplier \(\mu_z^{-2}\)\allowbreak{}. Each coefficient vector in its image has the order-two Dirichlet graph regularity, with no higher Dirichlet compatibility condition. This is also the physical graph space identified in \hyperref[app:fact07]{Appendix~G} and \hyperref[app:fact06]{Appendix~F}.

The time multiplier and (26) for \(T_N\)\allowbreak{} give

\begin{equation*}
\fitmath[50pt]{\begin{aligned}
 Y_j(K_Nv)&\le2W^2N^2Y_j(v)\quad(j=2,S),\\
 Y_2(T_Nv)&\le C e_2Y_2(v),\\
 Y_S(T_Nv)&\le c_S[e_0Y_S(v)+e_SY_0(v)].
 \end{aligned}}
\tag{35}
\end{equation*}
Indeed \(|\omega\cdot k|^2\le2W^2N^2\)\allowbreak{}; the other estimates use \(P_0(T_N)\le e_0\)\allowbreak{}, \(P_2(T_N)\le e_2\)\allowbreak{}, \(P_S(T_N)\le e_S\)\allowbreak{}, and \(P_0(T_N)\le P_2(T_N)\)\allowbreak{}. Thus \(T_N\)\allowbreak{} and \(K_N\)\allowbreak{} are bounded on \(Y_2,Y_S\)\allowbreak{}. Their addition does not change the maximal domain of \(A\)\allowbreak{} in either of those spaces, which by (34) is \(X_2,X_S\)\allowbreak{}, respectively.

Let \(f\in Y_j^{(N)}\)\allowbreak{}, \(j=2\)\allowbreak{} or \(S\)\allowbreak{}, and use the actual \(L^2\)\allowbreak{} inverse to define \(v=R_Nf\)\allowbreak{}. It already lies in \(X_0^{(N)}\)\allowbreak{}. Estimate (33) gives \(v\in Y_j^{(N)}\)\allowbreak{}. The equation of this same vector on the actual domain is

\begin{equation*}
\fitmath[50pt]{Av=f-K_Nv-T_Nv.}
\tag{36}
\end{equation*}
By (35) its right side belongs to \(Y_j^{(N)}\)\allowbreak{}. The coefficient equality (36) and (34) imply \(v\in X_j^{(N)}\)\allowbreak{}. This supplies graph regularity without treating \(A\)\allowbreak{} as bounded on \(X_j\)\allowbreak{}, and without a change in the high index.

At the low index, (33)--(36) imply

\begin{equation*}
\fitmath[50pt]{X_2(v)\le Y_2(f)+(2W^2N^2+C E_2) C N^\alpha Y_2(f) \le C N^{\alpha+2}Y_2(f).}
\tag{37}
\end{equation*}
At the high index, retain both terms in (33) and bound \(Y_0(v)\)\allowbreak{} by the separate low estimate \(Y_2(v)\)\allowbreak{}. Then

\begin{equation*}
\fitmath[50pt]{\begin{aligned}
 X_S(v)\le {}&
 Y_S(f)+(2W^2N^2+c_Se_0)
    [C_SN^\alpha Y_S(f)+C_SN^\nu\mathfrak H_{N,S}Y_2(f)]\\
 &+c_Se_S C N^\alpha Y_2(f)\\
 \le {}&C_SN^{\alpha+2}Y_S(f)
       +C_S[N^{\nu+2}\mathfrak H_{N,S}+e_SN^\alpha]Y_2(f)\\
 \le {}&C_SN^{\tau'+3}Y_S(f)
       +C_SN^{\tau'+6}\mathfrak H_{N,S}Y_2(f).
 \end{aligned}}
\tag{38}
\end{equation*}
The final inequality uses \(e_S\le\mathfrak H_{N,S}\)\allowbreak{}, \(\alpha\le\nu+2\)\allowbreak{}, and \(N\ge1\)\allowbreak{}. This proves the asserted estimates for \(R_N:Y_j^{(N)}\to X_j^{(N)}\)\allowbreak{}. Putting \(f=Ag\)\allowbreak{} in (37),(38) proves (11),(12), using \(Y_j(Ag)=X_j(g)\)\allowbreak{}.

For the operator statements, (34),(35) show directly that \(H_N:X_j^{(N)}\to Y_j^{(N)}\)\allowbreak{} is bounded. The identities \(H_NR_N=I\)\allowbreak{} on \(Y_0^{(N)}\)\allowbreak{} and \(R_NH_N=I\)\allowbreak{} on \(X_0^{(N)}\)\allowbreak{} are the actual inverse identities given by (31). They restrict, by the mapping properties just proved, to inverse identities between \(Y_j^{(N)}\)\allowbreak{} and \(X_j^{(N)}\)\allowbreak{}. In particular \(\mathcal L_N=A^{-1}H_N\)\allowbreak{} is bounded on \(X_j^{(N)}\)\allowbreak{}. For explicit bounds one can use

\begin{equation*}
\fitmath[0pt]{X_2(\mathcal L_Ng)\le C N^2X_2(g),\qquad X_S(\mathcal L_Ng)\le C_SN^2X_S(g)+C_Se_SX_2(g),}
\end{equation*}
because \(Y_j(g)\le X_j(g)\)\allowbreak{}. The map \(\mathcal G_N=R_NA\)\allowbreak{} is bounded there by (37),(38). Finally, for each \(g\in X_j^{(N)}\)\allowbreak{}, all factors in the following equalities have their stated domains:

\begin{equation*}
\fitmath[0pt]{\mathcal L_N\mathcal G_Ng =A^{-1}H_NR_NAg=A^{-1}Ag=g,\qquad \mathcal G_N\mathcal L_Ng =R_NAA^{-1}H_Ng=R_NH_Ng=g .}
\end{equation*}
This proves (10), with no formal application of an unbounded operator outside its domain.

\subsubsection*{5. Application of the fixed-potential estimate at radius \(M\)}
Assume the data of Part II. All hypotheses of the proposition in \hyperref[app:fact12]{Appendix~L} are then given for the single fixed family \(U\)\allowbreak{} on the whole chart, with its normalization fixed for \(S_{\rm out}\)\allowbreak{}. Its conclusions (D) and (I) give, for any hybrid in its class \(\mathcal A(M)\)\allowbreak{}, at frequency in \(G_{M-1}^{\rm freq}\)\allowbreak{}, under the strict current \(L^2\)\allowbreak{} inverse bound \(<M^\tau\)\allowbreak{},

\begin{equation*}
\fitmath[50pt]{D_4(F^{-1})\le(3/8)M^{\tau'+1},\qquad D_{S-2}(F^{-1})\le C_{\rm out}M^{\tau'} [M^{\delta(S-2)}+|T(\omega)|_S].}
\tag{39}
\end{equation*}
Here \(4\in[2,s_1]\)\allowbreak{} and \(S-2\in[2,S_{\rm out}]\)\allowbreak{}. The coefficient index in the second estimate is \((S-2)+r=S\)\allowbreak{}, because \(r=2\)\allowbreak{}. The estimate (I) includes the finite base band, so no exception at \(M\le N_b^\chi\)\allowbreak{} is needed.

We check that the root in (2) is exactly such a hybrid, including its infinite angular regular part. For a Dirichlet eigenfunction with angular label \(\ell\)\allowbreak{}, the polar energy identity gives

\begin{equation*}
\fitmath[0pt]{j_{|\ell|,n}^2\|e_{\ell,n}\|_2^2 =\int_D\bigl(|\partial_re_{\ell,n}|^2 +\ell^2r^{-2}|e_{\ell,n}|^2\bigr)\,dx \ge\ell^2\|e_{\ell,n}\|_2^2.}
\end{equation*}
Thus \(|\ell|\le j_{|\ell|,n}\)\allowbreak{}. A singular root coordinate obeys \(1+j_{|\ell|,n}^2-(\omega\cdot k)^2\le1\)\allowbreak{}, and hence, writing \(\omega=\varrho(1,\alpha)\)\allowbreak{} in the stated chart,

\begin{equation*}
\fitmath[50pt]{|\ell|\le j_{|\ell|,n}\le|\omega\cdot k| \le\varrho(1+|\alpha|)N \le2BN\le M.}
\tag{40}
\end{equation*}
The cancellation of the mass \(1\)\allowbreak{} against the singular threshold \(1\)\allowbreak{} is retained. This sharper chart radius is sufficient for the actual root; no larger frequency-prefix horizon is invoked. Set

\begin{equation*}
\fitmath[0pt]{B_{\rm in}=[-N,N]^2_{\mathbb Z}\times[-M,M]_{\mathbb Z}, \qquad B_{\rm out}=[-N,N]^2_{\mathbb Z}\times\mathbb Z.}
\end{equation*}
The first is contained in \(C_M(0)\)\allowbreak{}, the maximum-norm cube of radius \(M\)\allowbreak{}. The second has finite time intervals and the infinite angular interval explicitly permitted in \hyperref[app:fact12]{Appendix~L}. Let \(\mathcal S_{\rm full},\mathcal R_{\rm full}\)\allowbreak{} be its full-lattice singular and regular sets at shift zero. By (40),

\begin{equation*}
\fitmath[0pt]{[\mathcal S_{\rm full}\cap(B_{\rm in}\times\mathbb N)] \ \cup\ [\mathcal R_{\rm full}\cap(B_{\rm out}\times\mathbb N)] =\mathcal Z_N.}
\end{equation*}
Its singular set is exactly \(\mathcal S_N\)\allowbreak{}; its regular set is exactly \(\mathcal R_N\)\allowbreak{}. Its operator and own Schur complement are therefore \(H_N\)\allowbreak{} and \(F_N\)\allowbreak{}, on their actual domains, not finite angular approximations. This places the root in \(\mathcal A(M)\)\allowbreak{}. Also \(\operatorname{diam}_\infty E_N\le2M\)\allowbreak{}, and \(N\le M\le(c_\Omega+1)N\)\allowbreak{}.

Consequently (39) applies at the assumed frequency and gap, yielding (8) with \(C_Q=\max(1,C_{\rm out})\)\allowbreak{}. Compression decreases the coefficient norms, so the full moments \(e_j=|T(\omega)|_j\)\allowbreak{} are valid bounds in (4). By (15), \(e_0\le1/4\)\allowbreak{} and \(e_2\le E_{\rm mom}\)\allowbreak{}, since \(S_{\rm mom}\ge2\)\allowbreak{}. The constant \(C_{\rm out}\)\allowbreak{}, the comparison of matrix norms, and the comparison \(M/N\)\allowbreak{} depend only on the fixed data. This proves all applications in Part II.

This argument also explains the required frequency layer: the implication is evaluated at scale \(M\)\allowbreak{}, so its hypothesis is \(G_{M-1}^{\rm freq}\)\allowbreak{}. The nesting gives \(G_{M-1}^{\rm freq}\subset G_{N-1}^{\rm freq}\)\allowbreak{}, and knowing membership only in the larger set does not imply the needed membership. On \(G_\infty^{\rm freq}\)\allowbreak{} this distinction is resolved for all \(N\)\allowbreak{}. The area estimate (17) is exactly the bound (C); its role does not supply the separate gap (19).

\subsubsection*{6. Proof of the coefficient estimate}
Finally assume (20). Its substitution into (12) gives

\begin{equation*}
\fitmath[0pt]{N^{\tau'+6}\mathfrak H_{N,S} \le N^{\tau'+6}[N^{\delta(S-2)}+1] +C_{\rm tr}R N^{\tau'+14}[X_S(U)+|\varepsilon|F_S].}
\end{equation*}
Since \(N\ge1\)\allowbreak{}, this is bounded by a fixed constant times the high coefficient in (21). Estimate (11) has no \(e_S\)\allowbreak{} in its constant and is unchanged. Enlarge the prefactors only after this calculation to obtain (22).

In particular the term \(e_SY_0(R_Nf)\)\allowbreak{} in (35),(38) uses the \(N^{\tau'+1}\)\allowbreak{} low inverse estimate in (33), before any coefficient estimate. Multiplying it by a high coefficient that has already been enlarged by \(N^8\)\allowbreak{} would be a different and avoidable estimate. The present proof contains neither \(N^{16}\)\allowbreak{} from two applications of the estimate nor a product of two high norms of the right-hand side.

\subsubsection*{7. Use of the equation at the preceding cutoff}
In Part IV we apply \hyperref[app:fact04]{Appendix~D} at
\(M_{\rm old}\ge1\) with \(s=a=S\). Indeed, \(S\) is an integer
at least four, \(u\) satisfies (41), \(|\omega|_2\le W\), and
\(L_u\le R_{\rm low}\). The forcing norm \(F_S\) is finite also
when \(\varepsilon=0\).

Formula (3) there gives the first inequality in (43), both for
the full matrix of multiplication by \(3u^2\) and for its time
compression \(T_N\). The second follows from \(M_{\rm old}\le N\).
Thus (20) holds with \(L=L_u\), \(R=R_{\rm low}\), and a constant
independent of both cutoffs. Step~6 gives (44), the sharper estimates
and the two inverse identities.

We used (41) only at the selected frequency. The hypotheses
(13)--(15) on the extended family are unchanged.

In particular, for \(N=M_{\rm old}^2\) the factor
\(M_{\rm old}^8\) in (43) equals \(N^4\).

\section{An estimate of the multiplication matrix at the highest order}\label{app:fact04}
The estimate of Appendix~\ref{app:fact06} uses derivatives of the
solution above the order of the matrix norm. At the last order we
recover the required spatial derivatives from the Galerkin equation.
Each application of the Dirichlet estimate gains two spatial
derivatives at the expense of a factor \(N^2\).

\phantomsection\addcontentsline{toc}{subsection}{Statement}
Let \(D\) be the unit disk, \(A=1-\Delta_D\), and
\(E=D(A)=H^2(D)\cap H_0^1(D)\). In the complex Fourier--Bessel
basis \(e_{\ell,n}\), \(\ell\in\mathbb Z\), \(n\ge1\), write
\(\mu_{\ell,n}=(1+j_{|\ell|,n}^2)^{1/2}\). All functions considered
below are real. On \(\mathbb T^2\) we use normalized Haar measure and
denote by \(\Pi_N\) the projection onto \(|k|_\infty\le N\).
For \(a\ge0\) and an integer \(r\ge2\) put

\begin{equation*}
\fitmath[0pt]{X_a(w)^2=\sum_{k,\ell,n}(1+|k|_2^2+\ell^2)^a\mu_{\ell,n}^4 |w_{k,\ell,n}|^2,\qquad B_{a,r}(w)=\|\mathcal Lw\|_{H^a(\mathbb T^3;H^r(D))},}
\end{equation*}
where \(R_\theta\)\allowbreak{} is rotation through angle \(\theta\)\allowbreak{}, \(\mathcal Lw(\varphi,\theta,x)=w(\varphi,R_\theta x)\)\allowbreak{}, and the square of the ordinary spatial norm is the sum of the squared \(L^{2}\)\allowbreak{} norms of every ordered Cartesian derivative tensor of orders zero through r. This norm is rotation invariant and equivalent to the usual Sobolev norm. A torus coefficient with index b in Z3 has Sobolev weight \(\langle b\rangle^a=(1+|b|_2^2)^{a/2}\)\allowbreak{}. These are the same norm conventions as in \hyperref[app:fact06]{Appendix~F}, now allowing r up to 10.

For a fixed real \(f\) put \(F_a=B_{a,8}(f)\). We require these
norms to be finite whenever they occur, also at \(\epsilon=0\).
We impose no boundary condition on \(f\). Fix \(W,R\ge0\), an
integer \(N\ge1\) and \(\epsilon\in\mathbb R\). Constants may
depend on the Sobolev orders, \(R,W,\beta\) and the disk. They
are independent of \(N,\epsilon\), the solutions and the forcing
subject to the indicated bounds.

For a scalar potential V, let \(T(V)\)\allowbreak{} be its multiplication matrix in the time Fourier--Bessel basis. Fix \(0\le \beta <1\)\allowbreak{} and define \(|T|_{s,\beta}\)\allowbreak{} to be the maximum, over \(\sigma =0,2\)\allowbreak{}, of its weighted row and column sums with weight

\begin{equation*}
\fitmath[0pt]{(1+|k-k'|_2+|\ell-\ell'|)^s(1+|n-n'|)^\beta (\mu_{\ell,n}/\mu_{\ell',n'})^\sigma.}
\end{equation*}
Any time compression of this matrix is allowed in the conclusions.

\textbf{One solution.} Suppose \(|\omega|_2\le W\)\allowbreak{}, \(u=\Pi_Nu\)\allowbreak{} is E-valued, and

\begin{equation*}
\fitmath[50pt]{Au=-(\omega\cdot\partial_\varphi)^2u-\Pi_N(u^3) +\varepsilon\Pi_Nf}
\tag{1}
\end{equation*}
holds in distributions. Let \(a\ge 2\)\allowbreak{}, assume \(X_a(u)+F_a<\infty\)\allowbreak{}, and set

\begin{equation*}
\fitmath[0pt]{L_u=X_2(u)+|\varepsilon|F_2\le R,\qquad H_{u,a}=X_a(u)+|\varepsilon|F_a.}
\end{equation*}
For \(r=2,4,6,8,10\)\allowbreak{},

\begin{equation*}
\fitmath[50pt]{B_{a,r}(u)\le C_{a,r,R,W}N^{r-2}H_{u,a},\qquad B_{2,r}(u)\le C_{r,R,W}N^{r-2}L_u.}
\tag{2}
\end{equation*}
For every integer \(s\ge 0\)\allowbreak{}, with \(a=\max(s,2)\)\allowbreak{} and its indicated finite norms,

\begin{equation*}
\fitmath[50pt]{|T(3u^2)|_{s,\beta} \le C_{s,\beta,R,W}N^8 L_u H_{u,a}.}
\tag{3}
\end{equation*}
Thus the derivative index of the high solution norm is \(\max (s,2)\)\allowbreak{}, with a fixed cutoff power eight. This estimate assumes ordinary forcing regularity through \(H^{8}(D)\)\allowbreak{}. It is a different tradeoff from the cutoff-uniform loss-eight estimate of \hyperref[app:fact06]{Appendix~F}. In particular the factor \(N^{8}\)\allowbreak{} must not be ignored when using (3) at \(s=0\)\allowbreak{}.

\textbf{Two frequencies at the same cutoff.}
Let \(u,v\) satisfy (1) at \(\omega,\omega'\), respectively, with
the same \(N,\epsilon,f\) and \(|\omega|_2,|\omega'|_2\le W\).
Let \(a\ge2\), assume \(X_a(u)+X_a(v)+F_a<\infty\), and set

\begin{equation*}
\fitmath[0pt]{h=u-v,\quad \delta=|\omega-\omega'|_2,\quad L=X_2(u)+X_2(v)+|\varepsilon|F_2\le R,}
\end{equation*}

\begin{equation*}
\fitmath[0pt]{H_a=X_a(u)+X_a(v)+|\varepsilon|F_a,\quad d=X_2(h)+\delta L,\quad D_a=X_a(h)+\delta H_a.}
\end{equation*}
For \(r=2,4,6,8,10\)\allowbreak{},

\begin{equation*}
\fitmath[50pt]{B_{2,r}(h)\le C_{r,R,W}N^{r-2}d,\qquad B_{a,r}(h)\le C_{a,r,R,W}N^{r-2}(D_a+LH_a d).}
\tag{4}
\end{equation*}
Consequently, for every integer \(s\ge 0\)\allowbreak{} and \(a=\max(s,2)\)\allowbreak{},

\begin{equation*}
\fitmath[50pt]{|T(3u^2-3v^2)|_{s,\beta} \le C_{s,\beta,R,W}N^8(LD_a+H_a d).}
\tag{5}
\end{equation*}
These are genuine parameter-difference estimates, retaining the difference h.

For example, on any compact frequency set in the Euclidean W-ball, let \(u(\omega)\)\allowbreak{} be a family of exact solutions of (1) with

\begin{equation*}
\fitmath[0pt]{\sup X_2(u)+|\varepsilon|F_2\le R/2,\qquad \sup X_a(u)+|\varepsilon|F_a=H_a^*<\infty,}
\end{equation*}
and finite pairwise Euclidean Lipschitz constants \(l_{2}\)\allowbreak{},\(l_{a}\)\allowbreak{} in \(X_{2}\)\allowbreak{},\(X_{a}\)\allowbreak{}. Put \(L^*=\sup X_2(u)+|\varepsilon|F_2\)\allowbreak{}. Then (5) implies

\begin{equation*}
\fitmath[50pt]{\operatorname{Lip}(T(3u^2);|\cdot|_{s,\beta}) \le C_{s,\beta,R,W}N^8 (L^*l_a+H_a^*l_2+L^*H_a^*).}
\tag{6}
\end{equation*}
No connectedness or parameter differentiability is needed. Replacing Euclidean parameter distance by maximum distance changes the constant by at most \(\sqrt{2}\)\allowbreak{}.

\subsection*{Proof}\phantomsection\addcontentsline{toc}{subsection}{Proof}
\subsubsection*{1. A mixed product estimate}
We shall need an estimate in which the highest time and spatial
derivatives can fall on different factors. For \(a\ge2\) and integers
\(2\le r\le10\),

\begin{equation*}
\fitmath[50pt]{\begin{aligned}
 B_{a,r}(vw)\le C_{a,r}\big[&
 B_{a,r}(v)B_{2,2}(w)+B_{a,2}(v)B_{2,r}(w)\\
 &+B_{2,r}(v)B_{a,2}(w)+B_{2,2}(v)B_{a,r}(w)\big].        
\end{aligned}}
\tag{7}
\end{equation*}

A fixed extension operator from the disk to \(\mathbb R^{2}\)\allowbreak{} is bounded simultaneously on \(H^{m}\)\allowbreak{} for \(0\le m\le 10\)\allowbreak{}. To construct one, choose \(c_1,\ldots,c_{11}\)\allowbreak{} solving \(\sum_{j=1}^{11}c_j(-j)^q=1\)\allowbreak{} for \(0\le q\le 10\)\allowbreak{}. This is an invertible Vandermonde system. On \(1<r<1+1/44\)\allowbreak{} use a fixed smooth cutoff, equal to one near \(r=1\)\allowbreak{} and zero near \(r=1+1/44\)\allowbreak{}, times \(\sum_j c_j v(1-j(r-1),\theta)\)\allowbreak{}, keep v inside the disk, and set the extension to zero outside the enlarged disk. All reflected radii are at least 3/4. Matching the normal derivatives through order ten removes boundary \(\delta\)\allowbreak{} terms; bounded changes of variable in the annulus give the \(H^{m}\)\allowbreak{} bounds, first for smooth functions and then by density. Apply this fixed extension to each torus Fourier coefficient of a function on \(\mathbb T^3\times D\).

For \(b\in\mathbb Z^3\) and \(\xi\in\mathbb R^2\) use the
Fourier weight \(\langle b\rangle^a\langle\xi\rangle^r\).
The inequality
\(\langle b+b'\rangle^a\le C_a(\langle b\rangle^a+\langle b'\rangle^a)\)
and its spatial analogue give four terms in the convolution.
When both weights fall on the same factor, Young's inequality
\(L^2*L^1\to L^2\) and

\begin{equation*}
\fitmath[0pt]{\sum_{b\in\mathbb Z^3}\langle b\rangle^{-4}<\infty,\qquad \int_{\mathbb R^2}\langle\xi\rangle^{-4}\,d\xi<\infty}
\end{equation*}
give the first and fourth terms of (7). For the two remaining terms
we use \(L^1*L^2\to L^2\) in the spatial variable, followed by
\(\ell^2*\ell^1\to\ell^2\) in the torus indices. Thus

\begin{equation*}
\fitmath[0pt]{\|F*G\|_{\ell_b^2L_\xi^2} \le \|F\|_{\ell_b^2L_\xi^1}\|G\|_{\ell_b^1L_\xi^2}.}
\end{equation*}
Take \(F=\langle b\rangle^a\widehat v\)\allowbreak{} and \(G=\langle\xi\rangle^r\widehat w\)\allowbreak{}. Cauchy--Schwarz in \(\xi\)\allowbreak{} bounds the first mixed norm by \(B_{a,2}(v)\)\allowbreak{}, and Cauchy--Schwarz in b bounds the second by \(B_{2,r}(w)\)\allowbreak{}. The other crossed assignment is the same inequality with the factors interchanged. Restrict the product of the extensions to D. Approximation by Fourier polynomials proves (7) for all the stated functions. Applying this to the lifts proves exactly (7), since the lift preserves multiplication.

Recall that \(E=H^2(D)\cap H_0^1(D)\). The map \(v\mapsto
Av=v-\Delta v\) is bounded from this space with its \(H^2\) norm
into \(L^2(D)\). Conversely the identity from \(E\) with its graph
norm into \(H^2(D)\cap H_0^1(D)\) has closed graph, since convergence
in either space implies convergence in \(L^2(D)\). Thus
\(\|v\|_{H^2}\le C\|Av\|_2\). Applying both inequalities to each
Fourier coefficient of the lift gives \(B_{a,2}\asymp X_a\) with
constants independent of \(a\). Two applications of (7) give

\begin{equation*}
\fitmath[50pt]{B_{a,r}(u^3) \le C_{a,r}\bigl(X_2(u)^2B_{a,r}(u) +X_2(u)X_a(u)B_{2,r}(u)\bigr).}
\tag{8}
\end{equation*}
For example (7) first gives 
\begin{equation*}\fitmath{B_{a,r}(u^2)\le C[X_2(u)B_{a,r}(u)+X_a(u)B_{2,r}(u)]}\end{equation*}
, \(B_{2,r}(u^2)\le CX_2(u)B_{2,r}(u)\)\allowbreak{}, and the corresponding \(r=2\)\allowbreak{} estimates. Inserting these into (7) for \(u^{2}\)\allowbreak{} times u proves (8).

\subsubsection*{2. Four applications of the Dirichlet estimate}
We prove the ordinary Dirichlet estimate needed at the new orders here. We use only the domain identity and positivity of A from the preceding proposition, not a stronger assertion extracted from its proof. For every integer \(m\ge 0\)\allowbreak{},

\begin{equation*}
\fitmath[50pt]{\|A^{-1}g\|_{H^{m+2}(D)}\le C_m\|g\|_{H^m(D)} \quad\hbox{for every integer }m\ge0.}
\tag{9}
\end{equation*}
Let \(v=A^{-1}g\)\allowbreak{}. Positivity of A gives \(\|v\|_E=\|g\|_2\)\allowbreak{}, so the graph equivalence just proved gives (9) at \(m=0\)\allowbreak{}. The energy identity is \(\|v\|_2^2+\|\nabla v\|_2^2=\operatorname{Re}\langle g,v\rangle\)\allowbreak{}; in particular the zero-Dirichlet kernel is zero and \(\|v\|_2\le\|g\|_2\)\allowbreak{}.

Put \(\Omega=x_1\partial_2-x_2\partial_1\)\allowbreak{}. Rotations preserve the disk, its zero-Dirichlet domain, and A, so they commute with \(A^{-1}\)\allowbreak{}. If g belongs to \(H^{m}(D)\)\allowbreak{}, its rotation orbit has j strong \(L^{2}\)\allowbreak{} derivatives for \(0\le j\le m\)\allowbreak{}. This follows first by the chain rule for smooth functions, and then by smooth approximation in \(H^{m}\)\allowbreak{}; each \(\Omega^j\)\allowbreak{} is a differential operator of order j with bounded smooth coefficients. Apply the bounded map \(A^{-1}:L^{2}\to H^{2}\)\allowbreak{} to this orbit. It constructs the distributional derivatives

\begin{equation*}
\fitmath[50pt]{\Omega^jv=A^{-1}\Omega^jg,\qquad \|\Omega^jv\|_{H^2}\le C_m\|g\|_{H^m},\qquad 0\le j\le m.}
\tag{9a}
\end{equation*}
Thus no higher ordinary regularity of v has been assumed.

On the annulus \(1/2<r<1\)\allowbreak{}, Cartesian and polar derivative norms at each fixed order are equivalent, since the polar metric coefficients and their derivatives are bounded there. One may cover the angular circle by finitely many coordinate charts. The equation reads

\begin{equation*}
\fitmath[50pt]{v_{rr}=v-r^{-1}v_r-r^{-2}v_{\theta\theta}-g.}
\tag{9b}
\end{equation*}
Estimate (9a) controls \(\partial_r^p\partial_\theta^qv\)\allowbreak{} whenever \(p\le 2\)\allowbreak{} and \(p+q\le m+2\)\allowbreak{}: for \(q\le m\)\allowbreak{} take \(j=q\)\allowbreak{}, and for \(q=m+1\)\allowbreak{} or m+2 take \(j=m\)\allowbreak{} and use the remaining at most two derivatives in \(H^{2}\)\allowbreak{}. Now induct on the number \(p\ge 3\)\allowbreak{} of radial derivatives, keeping total order at most m+2. Apply \(\partial_r^{p-2}\partial_\theta^q\)\allowbreak{}, \(p+q\le m+2\)\allowbreak{}, to (9b) in distributions. The differentiated g has order \(p-2+q\le m\)\allowbreak{}. In every term containing v, the number of radial derivatives is less than p and total order is at most m+2; this includes the leading term with p-2 radial and q+2 angular derivatives. All derivatives of \(r^{-1}\)\allowbreak{} and \(r^{-2}\)\allowbreak{} are bounded on the annulus. The induction therefore produces each new derivative as an \(L^{2}\)\allowbreak{} function with bound \(C_{m}\)\allowbreak{} times \(\|g\|_{H^m}\)\allowbreak{}. It proves existence as well as the estimate.

Choose a smooth cutoff \(\zeta\) equal to one on \(r\le2/3\)
and zero on \(r\ge3/4\). Its derivatives are supported in the
preceding annulus. Extend \(w=\zeta v\) by zero to \(\mathbb R^2\).
In distributions on \(\mathbb R^2\),

\begin{equation*}
\fitmath[0pt]{(1-\Delta)w=\zeta g-2\nabla\zeta\cdot\nabla v-(\Delta\zeta)v=:G.}
\end{equation*}
The zero extension of \(\zeta g\) is \(H^{m}\)\allowbreak{} because its support stays away from the disk boundary. Each commutator term belongs to \(H^{m}\)\allowbreak{} with controlled norm by the annular derivatives through order m+1 already obtained. Hence \(\|G\|_{H^m(\mathbb R^2)}\le C_m\|g\|_{H^m(D)}\)\allowbreak{}. Fourier transformation gives \(\widehat w(\xi)=(1+|\xi|^2)^{-1}\widehat G(\xi)\)\allowbreak{}, and proves the \(H^{m+2}\)\allowbreak{} bound on the interior. Combine it with the annular bound to prove (9). This argument applies in particular at \(m=2,4,6,8\)\allowbreak{} and imposes no boundary trace on g.

The fixed bounded map \(A^{-1}:H^{m}(D)\to H^{m+2}(D)\)\allowbreak{} acts at every torus Fourier coefficient and therefore gives

\begin{equation*}
\fitmath[50pt]{\|A^{-1}G\|_{H^a(\mathbb T^3;H^{m+2})} \le C_m\|G\|_{H^a(\mathbb T^3;H^m)} \quad(a\ge0).}
\tag{9c}
\end{equation*}
Since \(A^{-1}\) commutes with rotations, (9c) applies to any
given distributional solution \(w\) with \(X_0(w)<\infty\) and
\(Aw=g\). Indeed, at each Fourier index \(b\) the lifted equation
gives \(Aw_b=g_b\), where \(w_b\in E\) and \(g_b\in L^2(D)\).
The energy identity applied to \(w_b-A^{-1}g_b\) gives
\(w_b=A^{-1}g_b\). This proves the regularity of \(w\) without
any assumption on higher powers of \(A\).

Because \(u=\Pi _{Nu}\)\allowbreak{},

\begin{equation*}
\fitmath[50pt]{B_{a,r}((\omega\cdot\partial_\varphi)^2u) \le2W^2N^2 B_{a,r}(u).}
\tag{10}
\end{equation*}
Time projection is contractive in all B norms. Equation (1), (8), and (9) imply, whenever the right side is available,

\begin{equation*}
\fitmath[50pt]{B_{a,r+2}(u)\le C_{a,r}\big[ 2W^2N^2B_{a,r}(u)+|\varepsilon|B_{a,r}(f) +X_2(u)^2B_{a,r}(u)+X_2(u)X_a(u)B_{2,r}(u)\big].}
\tag{11}
\end{equation*}
Start at \(r=2\)\allowbreak{} using \(B_{a,2}\asymp X_a\)\allowbreak{}. First perform the low-index induction \(a=2\)\allowbreak{}. If \(B_{2,r}(u)\le C N^{r-2}L_u\)\allowbreak{}, (11), \(L_u\le R\)\allowbreak{}, \(|\varepsilon|B_{2,r}(f)\le|\varepsilon|F_2\le L_u\)\allowbreak{}, and \(N\ge 1\)\allowbreak{} give \(B_{2,r+2}(u)\le C N^rL_u\)\allowbreak{}. This proves the low estimates through \(r=10\)\allowbreak{}. Each lift constructs the needed regularity from the preceding one, so none is assumed prematurely.

Now fix \(a\ge 2\)\allowbreak{}. Suppose \(B_{a,r}(u)\le C N^{r-2}H_{u,a}\)\allowbreak{}. The new low bound and \(X_a(u)\le H_{u,a}\)\allowbreak{} bound the last term of (11) by \(C N^{r-2}L_u^2H_{u,a}\)\allowbreak{}. The forcing term is at most \(H_{u,a}\)\allowbreak{} for \(r\le 8\)\allowbreak{}. The other two terms have bounds \(C N^rH_{u,a}\)\allowbreak{} and \(C_RN^{r-2}H_{u,a}\)\allowbreak{}. This proves the high induction and (2). Only the four fixed spatial orders 2,4,6,8 were used for the right sides, independently of a.

\subsubsection*{3. Angular derivatives and the matrix norm}
Suppose \(a\ge 2\)\allowbreak{} and V has time support \(|k|_{\infty}\le 2N\)\allowbreak{}. In its lifted Fourier series, the elementary weight inequality

\begin{equation*}
\fitmath[0pt]{(1+|k|_2^2+j^2)^2\le C(N^4+|j|^4)}
\end{equation*}
implies

\begin{equation*}
\fitmath[50pt]{B_{a+4,6}(V) \le C_a\bigl(N^4 B_{a,6}(V)+B_{a,10}(V)\bigr).}
\tag{12}
\end{equation*}
Indeed the \(j^{4}\)\allowbreak{} term is the \(H^{a}(\mathbb T^{3};H^{6}(D))\)\allowbreak{} norm of \(\partial_\theta^4\mathcal LV=\mathcal L(\Omega^4V)\)\allowbreak{}. The differential operator \(\Omega ^{4}\)\allowbreak{} has order four and bounded smooth Cartesian coefficients on the disk, so its \(H^{6}\)\allowbreak{} norm is bounded by the \(H^{10}\)\allowbreak{} norm. This proves (12) directly and makes no claim that time projection smooths angular modes.

Apply (7) to \(V=3u^{2}\)\allowbreak{} and use (2). For \(r=6,10\)\allowbreak{},

\begin{equation*}
\fitmath[0pt]{B_{a,r}(3u^2) \le C_{a,r,R,W}N^{r-2}L_uH_{u,a}.}
\end{equation*}
Its time support is at most 2N. Formula (12) gives \(B_{a+4,6}(3u^2)\le C N^8L_uH_{u,a}\)\allowbreak{}. For integer \(s\ge 0\)\allowbreak{} put \(a=\max (s,2)\)\allowbreak{}, so \(B_{s+4,6}\le B_{a+4,6}\)\allowbreak{}. The lifted \(H^{a}\)\allowbreak{} norm with \(a\ge 2\)\allowbreak{} embeds continuously into continuous torus functions with values in the ordinary \(H^{10}\)\allowbreak{} disk space, by Cauchy--Schwarz on \(\mathbb Z^{3}\)\allowbreak{}. Since u has zero Dirichlet trace, the square and its first normal derivative have zero boundary trace. Therefore the multiplier estimate (2) in the statement in \hyperref[app:fact06]{Appendix~F} applies and proves (3).

\subsubsection*{4. Differences at two frequencies}
Use the pair notation in the statement and put \(P_a=X_a(u)+X_a(v)\)\allowbreak{} and \(P_{a,r}=B_{a,r}(u)+B_{a,r}(v)\)\allowbreak{}. The single-solution argument, applied to both, gives

\begin{equation*}
\fitmath[50pt]{P_{2,r}\le C N^{r-2}L,\qquad P_{a,r}\le C N^{r-2}H_a.}
\tag{13}
\end{equation*}
Subtract the two equations:

\begin{equation*}
\fitmath[50pt]{Ah=-(\omega\cdot\partial)^2h-\Pi_N(u^3-v^3)+Q,\qquad Q=[(\omega'\cdot\partial)^2-(\omega\cdot\partial)^2]v.}
\tag{14}
\end{equation*}
The frequency-difference multiplier on the retained time indices is at most \(4WN^2\delta\)\allowbreak{}. Hence

\begin{equation*}
\fitmath[50pt]{B_{a,r}(Q)\le C_WN^2\delta B_{a,r}(v) \le C N^r\delta H_a,}
\tag{15}
\end{equation*}
and at \(a=2\)\allowbreak{} the last factor is L.

A precise difference version of (8), obtained by writing \(u^3-v^3=h(u^2+uv+v^2)\)\allowbreak{} and using (7), is

\begin{equation*}
\fitmath[50pt]{\begin{aligned}
 B_{a,r}(u^3-v^3)\le C_{a,r}\big[
 &L^2 B_{a,r}(h)+L P_a B_{2,r}(h)\\
 &+L P_{2,r}X_a(h)
       +(L P_{a,r}+P_aP_{2,r})X_2(h)\big].                
\end{aligned}}
\tag{16}
\end{equation*}
For verification of all placements of the high derivatives, the quadratic factor has \(B_{2,2}\le CL^2\)\allowbreak{}, \(B_{a,2}\le CLP_a\)\allowbreak{}, \(B_{2,r}\le CLP_{2,r}\)\allowbreak{}, and \(B_{a,r}\le C(LP_{a,r}+P_aP_{2,r})\)\allowbreak{}. The four terms of (7) for h times that quadratic factor give exactly (16).

At \(a=2\)\allowbreak{}, (13)--(16), the Dirichlet lift (9), and (10) prove inductively \(B_{2,r}(h)\le C N^{r-2}d\)\allowbreak{}. The base \(r=2\)\allowbreak{} follows from graph equivalence. At the step r to r+2 the first term costs \(N^{2}\)\allowbreak{}, the nonlinear terms are bounded by \(C_R[B_{2,r}(h)+N^{r-2}X_2(h)]\)\allowbreak{}, and the source is bounded by \(C N^r\delta L\)\allowbreak{}. This proves the asserted low induction with no replacement of \(X_{2}(h)\)\allowbreak{} by the sum of the backgrounds.

For the high induction assume \(B_{a,r}(h)\le C N^{r-2}(D_a+LH_a d)\)\allowbreak{}. In (16), use (13), the just-proved low bound, \(P_a\le H_a\)\allowbreak{}, \(X_a(h)\le D_a\)\allowbreak{}, and \(X_2(h)\le d\)\allowbreak{}. The result is bounded by \(C_RN^{r-2}(D_a+LH_a d)\)\allowbreak{}. The time term costs \(N^{2}\)\allowbreak{} and (15) is bounded by \(CN^rD_a\)\allowbreak{}. Applying (9) proves the induction at r+2. This gives (4) through order ten.

Finally apply (7) to \(3u^2-3v^2=3h(u+v)\)\allowbreak{}. Equations (4) and (13) yield

\begin{equation*}
\fitmath[0pt]{B_{a,r}(3u^2-3v^2) \le C N^{r-2}\bigl[LD_a+H_a d\bigr]\quad(r=6,10),}
\end{equation*}
since \(L^2\le R^2\)\allowbreak{} absorbs the extra coefficient in \(L^2H_ad\)\allowbreak{}. The time support is at most \(2N\). Both squares and their normal derivatives vanish on the boundary. Equation (12) and the multiplier estimate give (5). Divide (5) by \(\delta\)\allowbreak{} for arbitrary pairs in the frequency set and use the stated uniform norms to obtain (6).

There are four applications of the elliptic estimate, each with
loss at most \(N^2\). Thus the exponent eight is independent of
\(a\), although the constant multiplying \(N^8\) may depend on
\(a,\beta,R,W\) and the disk.

\section{Simultaneous Lipschitz extension and spectral selection}\label{app:fact05}
We extend each correction from its own closed set of frequencies.
The extension at a point is a convex combination of values at points
of this set. Since the coefficients are independent of the Banach
space, the same extension preserves all the required norm bounds
up to a fixed factor in the Lipschitz seminorm.

\phantomsection\addcontentsline{toc}{subsection}{Statement}
Lebesgue measure in the dimension of a set is denoted by \(|\cdot|\), and \(|\cdot|_\infty\) is the maximum norm on each finite-dimensional real parameter space. For a map \(g\) from a subset \(F\) of such a space into a Banach space \(Y\), write

\begin{equation*}
\fitmath[0pt]{\operatorname{Lip}_{F}(g;Y)=\sup _{x,y \in  F, x\ne y} \| g(x)-g(y)\| _{Y}/|x-y|_{\infty},}
\end{equation*}
with value zero when F has at most one point. All Lipschitz bounds below are pairwise bounds, including on disconnected sets.

\textbf{1. A common extension in several Banach spaces.}
Let \(m\ge1\) and \(s\ge0\) be integers. Let \(X_0,\ldots,X_s\)
be real or complex Banach spaces embedded continuously and injectively
in a Hausdorff topological vector space \(Z\) with compatible scalar
operations. Identify these spaces with their images in \(Z\) and put

\begin{equation*}
\fitmath[0pt]{\begin{gathered}
X=\bigcap _{q=0}^{s} X_{q}, \| v\| _{X}=\sum _{q=0}^{s} \| v\| _{X_{q}},\\
C_{m}=832\cdot 3^{m+1}.
\end{gathered}}
\end{equation*}
For every nonempty closed \(K\subset\mathbb R^m\) there exists
a linear extension operator \(E_K\) on \(X\)-valued functions on
\(K\). At each point of the complement, \(E_Kf\) is a finite
convex combination of values of \(f\) on \(K\). The points and
coefficients are independent of \(f\) and of the index \(q\).
If for each \(q\)

\begin{equation*}
\fitmath[0pt]{\begin{gathered}
\sup _{K} \| f\| _{X_{q}}\le M_{q}<\infty ,\\
\operatorname{Lip}_{K}(f;X_{q})\le L_{q}<\infty ,
\end{gathered}}
\end{equation*}
where \(M_{q}\)\allowbreak{},\(L_{q}\)\allowbreak{} are nonnegative real numbers, then

\begin{equation*}
\fitmath[50pt]{\begin{gathered}
\sup _{R^{m}} \| E_{K} f\| _{X_{q}}\le M_{q},\\
\operatorname{Lip}_{R^{m}}(E_{K} f;X_{q})\le C_{m} L_{q}.
\end{gathered}}
\tag{1}
\end{equation*}
The space \(X\) is Banach. If \(f(K)\) lies in a closed real
linear subspace of \(X\), then \(E_Kf\) also takes values in
that subspace. In particular we can preserve reality and zero
Dirichlet trace whenever the trace map is continuous on the chosen
space. A trace is not defined on \(L^\infty\) classes alone.

\textbf{2. The frequency region and spectral flow.} Let \(\alpha _{-}<\alpha _{+}\)\allowbreak{} be finite real numbers and set

\begin{equation*}
\fitmath[0pt]{\begin{gathered}
I=[\alpha _{-},\alpha _{+}], A=\max (|\alpha _{-}|,|\alpha _{+}|),\\
B=\max (1,A), W=1+A, P=[1,2]\times I,\\
\Psi (\rho ,\alpha)=(\rho ,\rho  \alpha),\\
O=\Psi (P)=\{\omega  \in  R^{2}:1\le \omega _{1}\le 2, \alpha _{-} \omega _{1}\le \omega _{2}\le \alpha _{+} \omega _{1}\}.
\end{gathered}}
\end{equation*}
This chart has inverse \(\Psi ^{-1}(\omega)=(\omega _{1},\omega _{2}/\omega _{1})\)\allowbreak{}, Jacobian determinant \(\rho\)\allowbreak{}, and \(|O|=(3/2)|I|\)\allowbreak{}. Its Lipschitz constants in the maximum norms are at most A+2 for \(\Psi\)\allowbreak{} and 1+A for \(\Psi ^{-1}\)\allowbreak{}. On each fixed-\(\alpha\)\allowbreak{} ray, its Lipschitz constant is at most B.

Let \(D=\{x\in\mathbb R^2:|x|_2<1\}\), where \(|\cdot|_2\) is the Euclidean norm, and let \(\mathbb T^2=(\mathbb R/(2\pi\mathbb Z))^2\)\allowbreak{} have normalized Haar measure. In the Banach setup of part 1 take \(X_0=L^\infty(\mathbb T^2\times D)\), with compatible realizations of all \(X_{q}\)\allowbreak{} as functions or distributions. Let \(V:O\to X\)\allowbreak{} be real valued. For each q assume separately finite nonnegative bounds

\begin{equation*}
\fitmath[0pt]{\sup _{O} \| V\| _{X_{q}}\le M_{q}, \operatorname{Lip}_{O}(V;X_{q})\le \ell _{q}.}
\end{equation*}
Put \(M=M_{0}\)\allowbreak{}, \(\ell =\ell _{0}\)\allowbreak{} and assume

\begin{equation*}
\fitmath[50pt]{\eta =6 B M \ell <1.}
\tag{2}
\end{equation*}
The single family \(U=V\)\allowbreak{} composed with \(\Psi\)\allowbreak{} has, for every q,

\begin{equation*}
\fitmath[50pt]{\begin{gathered}
\sup _{P} \| U\| _{X_{q}}\le M_{q},\\
\operatorname{Lip}_{P}(U;X_{q})\le (A+2)\ell _{q},\\
\sup _{\alpha  \in  I} \operatorname{Lip}_{[1,2]}(U(.,\alpha);X_{q})\le B \ell _{q}.
\end{gathered}}
\tag{3}
\end{equation*}
For instance, take a nonempty closed \(K\subset O\) and a real map
\(f:K\to X\) as in part 1. Then \(V=(E_Kf)|_O\) satisfies these
bounds with \(m=2\), \(C_2=22464\) and \(\ell_q=C_2L_q\).
It agrees with \(f\) on \(K\) and preserves the constraints in
part 1. The smallness condition becomes \(6BC_2M_0L_0<1\).

Let \(L\) be the nonnegative Dirichlet Laplacian on complex \(L^2(D)\),
defined by the quadratic form \(\int_D|\nabla v|^2\) on \(H_0^1(D)\).
Here \(H_0^1(D)\) is the closure of the smooth compactly supported
functions in the first-order Sobolev norm, and

\begin{equation*}
\fitmath[0pt]{D(L)=\{v \in  H_{0}^{1}(D):-\Delta  v \in  L^{2}(D) \text{ in the distributional sense}\}.}
\end{equation*}
For each integer \(N\ge0\), put
\(I_N=\{k\in\mathbb Z^2:|k|_\infty\le N\}\) and \(r_N=(2N+1)^2\).
Let \(\Pi_N\) be the orthogonal projection onto the time Fourier modes
\(\exp(ik\cdot\phi)\) with \(k\in I_N\). Define

\begin{equation*}
\fitmath[0pt]{\begin{gathered}
\mathcal{H}_{N}=\Pi _{N} L^{2}(\mathbb T^{2} \times  D),\\
V_{N}=\{\sum _{k \in  I_{N}} \exp (i k \cdot  \phi)v_{k}(x):v_{k} \in  H_{0}^{1}(D)\},\\
D_{N}=\{\sum _{k \in  I_{N}} \exp (i k \cdot  \phi)v_{k}(x):v_{k} \in  D(L)\}.
\end{gathered}}
\end{equation*}
For \(\omega\)\allowbreak{} in O define on \(D_{N}\)\allowbreak{}

\begin{equation*}
\fitmath[0pt]{\begin{gathered}
H_{N}(\omega)=\Pi _{N}[(\omega  \cdot  \partial _{\phi})^{2}+L+1 +3 M_{V(\omega)^{2}}]\Pi _{N},\\
A_{N}(\rho ,\alpha)=\rho ^{-2}H_{N}(\Psi (\rho ,\alpha)),\\
d_{N}(\omega)=\operatorname{dist}(0,\sigma (H_{N}(\omega))).
\end{gathered}}
\end{equation*}
Here \(M_{V(\omega)^2}\) multiplies by \(V(\omega)^2\).
We write \(\sigma(T)\) for the spectrum of \(T\) and
\(\operatorname{dist}(0,\sigma(T))=\inf_{\lambda\in\sigma(T)}|\lambda|\). The operators \(H_{N}\)\allowbreak{} and \(A_{N}\)\allowbreak{} are self-adjoint, bounded below, and have compact resolvent. Their common operator domain is \(D_{N}\)\allowbreak{} and their common form domain is \(V_{N}\)\allowbreak{}. If \(\lambda _{j}(\rho ,\alpha)\)\allowbreak{}, \(j\ge 1\)\allowbreak{}, are the eigenvalues of \(A_{N}\)\allowbreak{} in nondecreasing order with every multiplicity, then for each \(\alpha\)\allowbreak{} they are Lipschitz functions of \(\rho\)\allowbreak{} and

\begin{equation*}
\fitmath[50pt]{\begin{gathered}
\lambda _{j}(\rho _{2},\alpha)\le \lambda _{j}(\rho _{1},\alpha)\\
-((1-\eta)/4)(\rho _{2}-\rho _{1})\\
(1\le \rho _{1}<\rho _{2}\le 2).
\end{gathered}}
\tag{4}
\end{equation*}
The difference of two \(H_{N}\)\allowbreak{} operators has a bounded extension to \(\mathcal{H}_{N}\)\allowbreak{}, and

\begin{equation*}
\fitmath[50pt]{\begin{gathered}
\| H_{N}(\omega)-H_{N}(\omega ')\| _{\mathcal{H}_{N}\to \mathcal{H}_{N}}\\
\le L_{H} |\omega -\omega '|_{\infty},\\
|d_{N}(\omega)-d_{N}(\omega ')|\le L_{H} |\omega -\omega '|_{\infty},\\
L_{H}=6 M \ell +8N^{2} W.
\end{gathered}}
\tag{5}
\end{equation*}
In particular \(d_{N}\)\allowbreak{} and the function \(\operatorname{dist}(0,\sigma (A_{N}(\rho ,\alpha)))=\rho ^{-2}d_{N}(\Psi (\rho ,\alpha))\)\allowbreak{} are jointly continuous. For any real \(\delta >0\)\allowbreak{} define

\begin{equation*}
\fitmath[0pt]{\begin{gathered}
B_{H}=\{\omega  \in  O:d_{N}(\omega)\le \delta\},\\
B_{A}=\{(\rho ,\alpha) \in  P:\rho ^{-2}d_{N}(\Psi (\rho ,\alpha))\le \delta\},\\
\beta (N,\delta ,\eta)=\min ((3/2)|I|, (256/\pi ^{2})|I| \delta  (2N+1)^{2} (N^{2} W^{2}+\delta)/(1-\eta)).
\end{gathered}}
\end{equation*}
Both bad sets are closed in their compact ambient domains, and

\begin{equation*}
\fitmath[50pt]{\begin{gathered}
|B_{H}|\le \beta (N,\delta ,\eta),\\
|\Psi (B_{A})|\le \beta (N,\delta ,\eta).
\end{gathered}}
\tag{6}
\end{equation*}
The same bounds hold after intersecting either frequency bad set with any Lebesgue measurable subset of O. For \(N\ge 1\)\allowbreak{}, \(0<\gamma \le 1\)\allowbreak{}, \(\tau \ge 0\)\allowbreak{}, and \(\delta =\gamma N^{-\tau}\)\allowbreak{}, one also has

\begin{equation*}
\fitmath[50pt]{\begin{gathered}
|B_{H}|, |\Psi (B_{A})| \le  [C_{I}/(1-\eta)] \gamma  N^{4-\tau},\\
C_{I}=(2304/\pi ^{2})|I|(W^{2}+1).
\end{gathered}}
\tag{7}
\end{equation*}
On the closed good set \(G_N(\delta)=\{\omega\in O:d_N(\omega)\ge\delta\}\), including the level \(d_{N}=\delta\)\allowbreak{}, \(H_{N}\)\allowbreak{} has an inverse from \(\mathcal{H}_{N}\)\allowbreak{} into \(D_{N}\)\allowbreak{} and

\begin{equation*}
\fitmath[50pt]{\begin{gathered}
\| H_{N}(\omega)^{-1}\| _{\mathcal{H}_{N}\to \mathcal{H}_{N}}\le \delta ^{-1},\\
\| H_{N}(\omega)^{-1}-H_{N}(\omega ')^{-1}\| _{\mathcal{H}_{N}\to \mathcal{H}_{N}}\\
\le \delta ^{-2}L_{H} |\omega -\omega '|_{\infty}.
\end{gathered}}
\tag{8}
\end{equation*}
If \(r:G_{N}(\delta)\to \mathcal{H}_{N}\)\allowbreak{} has sup norm at most R and pairwise Lipschitz constant at most \(L_{r}\)\allowbreak{}, with R,\(L_{r}\)\allowbreak{} finite and nonnegative, then \(h(\omega)=-H_{N}(\omega)^{-1}r(\omega)\)\allowbreak{} satisfies

\begin{equation*}
\fitmath[50pt]{\begin{gathered}
\sup _{G_{N}}(\delta) \| h\| _{2}\le \delta ^{-1}R,\\
\operatorname{Lip}_{G_{N}}(\delta)(h;\mathcal{H}_{N})\le \delta ^{-1}L_{r}+\delta ^{-2}L_{H} R.
\end{gathered}}
\tag{9}
\end{equation*}
All spatial modes and multiplicities are retained, and real-valued data are mapped to real-valued functions. The inverse estimates (8)-(9) are \(L^{2}\)\allowbreak{} estimates; they do not assert an \(L^{\infty}\)\allowbreak{} or tame inverse.

\textbf{3. Extension from nested closed sets.} In the spaces and
coordinates of part 2 let \(K_0\supset K_1\supset\cdots\) be
nonempty closed subsets of \(O\). For \(n\ge0\) suppose that a real
map \(h_n:K_n\to X\) satisfies, for \(q=0,\ldots,s\),

\begin{equation*}
\fitmath[0pt]{\begin{gathered}
\sup _{K_{n}} \| h_{n}\| _{X_{q}}\le a_{n,q},\\
\operatorname{Lip}_{K_{n}}(h_{n};X_{q})\le l_{n,q},
\end{gathered}}
\end{equation*}
where \(a_{n,q}\)\allowbreak{},\(l_{n,q}\)\allowbreak{} are finite nonnegative real numbers. If constraints are imposed, suppose every \(h_{n}\)\allowbreak{} takes values in one fixed closed real linear subspace C of X as in part 1. Fix once the operator \(E_{K_{n}}\)\allowbreak{} for each set \(K_{n}\)\allowbreak{}, using the same coefficients for every norm. Define

\begin{equation*}
\fitmath[0pt]{\begin{gathered}
V_{n}=\sum _{j=0}^{n} E_{K_{j}}h_{j} \text{ on } R^{2},\\
u_{0}=h_{0} \text{ on } K_{0},\\
u_{n}=u_{n-1}|_{K_{n}}+h_{n} \text{ on } K_{n} \text{ for } n\ge 1,\\
A_{n,q}=\sum _{j=0}^{n} a_{j,q},\\
\Lambda _{n,q}=\sum _{j=0}^{n} l_{j,q}.
\end{gathered}}
\end{equation*}
Then \(V_{n}=u_{n}\)\allowbreak{} on \(K_{n}\)\allowbreak{}, and, for every q,

\begin{equation*}
\fitmath[50pt]{\begin{gathered}
\sup _{R^{2}}\| V_{n}\| _{X_{q}}\le A_{n,q},\\
\operatorname{Lip}_{R^{2}}(V_{n};X_{q})\le C_{2} \Lambda _{n,q},\\
\sup _{R^{2}}\| V_{n}-V_{n-1}\| _{X_{q}}\le a_{n,q} \text{ for } n\ge 1,\\
\operatorname{Lip}_{R^{2}}(V_{n}-V_{n-1};X_{q})\le C_{2} l_{n,q} \text{ for } n\ge 1.
\end{gathered}}
\tag{10}
\end{equation*}
For any q with \(A_{q}:=\sum _{j\ge 0}a_{j,q}<\infty\)\allowbreak{}, the sequence \(V_{n}\)\allowbreak{} converges uniformly on \(\mathbb R^{2}\)\allowbreak{} in \(X_{q}\)\allowbreak{}, with error at most \(\sum _{j>n}a_{j,q}\)\allowbreak{}. If also \(\Lambda _{q}:=\sum _{j\ge 0}l_{j,q}<\infty\)\allowbreak{}, the limit has sup bound \(A_{q}\)\allowbreak{} and Lipschitz bound \(C_{2} \Lambda _{q}\)\allowbreak{}. Limits for several q agree in Z. If every \(A_{q}\)\allowbreak{} is finite, the convergence holds in X and the closed constraints C persist. If only \(A_{0}\)\allowbreak{} is finite, only an \(L^{\infty}\)\allowbreak{}-valued limit and its reality are asserted, with no boundary trace unless additional convergence supplies that trace. On \(K_{\infty}=\bigcap _{n\ge 0}K_{n}\)\allowbreak{} the limit equals the limit of the original iterates \(u_{n}\)\allowbreak{} in each norm for which this convergence holds.

Suppose in particular that

\begin{equation*}
\fitmath[50pt]{\begin{gathered}
A_{0}=\sum _{j\ge 0}a_{j,0}<\infty ,\\
\Lambda _{0}=\sum _{j\ge 0}l_{j,0}<\infty ,\\
\eta _{\ast}=6 B C_{2} A_{0} \Lambda _{0}<1.
\end{gathered}}
\tag{11}
\end{equation*}
Then part 2 applies at every stage to \(V_n|_O\), with uniform low bounds \(M=A_{0}\)\allowbreak{}, \(\ell =C_{2} \Lambda _{0}\)\allowbreak{} and \(\eta =\eta _{\ast}\)\allowbreak{}. High-norm quantities \(A_{n,q}\)\allowbreak{},\(\Lambda _{n,q}\)\allowbreak{}, \(q>0\)\allowbreak{}, remain independent assumptions and may grow with n; (11) does not bound them.

More precisely, start with a compact \(K_{0}\)\allowbreak{} contained in \(O\) of positive area and the given \(h_{0}\)\allowbreak{}. For integers \(N_{n}\ge 1\)\allowbreak{} and real \(\delta _{n}>0\)\allowbreak{} let \(d_{n}\)\allowbreak{} be the continuous spectral distance of \(H_{N_{n}}\)\allowbreak{} formed with \(V_n|_O\). Select recursively

\begin{equation*}
\fitmath[50pt]{K_{n+1}=K_{n} \cap  \{\omega  \in  O:d_{n}(\omega)\ge \delta _{n}\},}
\tag{12}
\end{equation*}
and assume a correction \(h_{n+1}\)\allowbreak{} with its stipulated bounds is given whenever this set is nonempty. Set \(\beta _{n}=\beta (N_{n},\delta _{n},\eta _{\ast})\)\allowbreak{}. If \(\sum _{n\ge 0}\beta _{n}<|K_{0}|\)\allowbreak{}, every stage is well-defined on a nonempty compact set, and

\begin{equation*}
\fitmath[50pt]{|K_{0}\setminus K_{\infty}|\le \sum _{n\ge 0}\beta _{n}.}
\tag{13}
\end{equation*}
Only the strict spectral sublevel set is discarded in (12); points with \(d_{n}=\delta _{n}\)\allowbreak{} are retained and have the \(L^{2}\)\allowbreak{} inverse bound \(\delta _{n}^{-1}\)\allowbreak{}. For the concrete choices

\begin{equation*}
\fitmath[0pt]{\begin{gathered}
N_{n}=2^{n} N_{\mathrm{base}}, \delta _{n}=\gamma  N_{n}^{-\tau},\\
N_{\mathrm{base}} an \text{ integer } \ge 1, 0<\gamma \le 1, \tau >4,
\end{gathered}}
\end{equation*}
the loss in (13) is at most

\begin{equation*}
\fitmath[50pt]{[C_{I}/(1-\eta _{\ast})] \gamma  N_{\mathrm{base}}^{4-\tau}/(1-2^{4-\tau}).}
\tag{14}
\end{equation*}
If this quantity is smaller than \(|K_0|\), the intersection has
positive area. Any other exclusions must be added to this estimate.
We assume here the bounds on the corrections in every indicated
norm.

\subsection*{Proof}\phantomsection\addcontentsline{toc}{subsection}{Proof}

\subsubsection*{1. A covering of the complement of a closed set}
Let \(\varnothing\ne K\subset\mathbb R^m\) be closed, \(m\ge1\),
and write \(d(x)=\operatorname{dist}_\infty(x,K)\).
We may assume that \(\Omega=\mathbb R^m\setminus K\ne\varnothing\).
The distance function is 1-Lipschitz. For each \(h=2^j\),
\(j\in\mathbb Z\), choose the lattice centers

\begin{equation*}
\fitmath[0pt]{c \in  h \mathbb Z^{m} \text{ with } 4h \le  d(c) \le  12h.}
\end{equation*}
The resulting countable index set consists of pairs \(i=(h,c)\)\allowbreak{}. Put

\begin{equation*}
\fitmath[0pt]{w_{i}(x) = \max (0,1-|x-c|_{\infty}/h), S(x)=\sum _{i} w_{i}(x).}
\end{equation*}
Every \(w_{i}\)\allowbreak{} is globally 1/h-Lipschitz. Its support is contained in the closed cube \(|x-c|_{\infty}\le h\)\allowbreak{}, which is contained in \(\Omega\)\allowbreak{}: on that cube \(d(x)\ge d(c)-h\ge 3h\)\allowbreak{}. If \(w_{i}(x)>0\)\allowbreak{}, then

\begin{equation*}
\fitmath[50pt]{3h < d(x) < 13h.}
\tag{1.1}
\end{equation*}
For any x in \(\Omega\)\allowbreak{} choose the dyadic h with \(5h\le d(x)<10h\)\allowbreak{}, and a nearest lattice point c in h \(\mathbb Z^{m}\)\allowbreak{}, so \(|x-c|_{\infty}\le h/2\)\allowbreak{}. Then \(4.5h\le d(c)<10.5h\)\allowbreak{}; hence c is kept and \(w_{i}(x)\ge 1/2\)\allowbreak{}. Thus \(S(x)\ge 1/2\)\allowbreak{}.

At most three dyadic values of \(h\) satisfy \(d(x)/13<h<d(x)/3\).
Indeed, the ratio of the largest to the smallest of four distinct dyadic
scales is at least \(8\), whereas \(13/3<8\). At each scale, at most
\(3^m\) lattice centers satisfy \(|x-c|_\infty\le h\), since each
coordinate lies in an interval of length \(2h\) with lattice spacing
\(h\). Consequently at most

\begin{equation*}
\fitmath[0pt]{J_{m}=3^{m+1}}
\end{equation*}
weights are positive at any point. Local finiteness needs more than this pointwise assertion. Fix \(x_{0}\)\allowbreak{} in \(\Omega\)\allowbreak{} and consider \(|x-x_{0}|_{\infty}<d(x_{0})/4\)\allowbreak{}. Then \(3d(x_{0})/4<d(x)<5d(x_{0})/4\)\allowbreak{}. If a support meets this neighborhood, its scale lies in the fixed interval \([3d(x_0)/52,5d(x_0)/12]\), by (1.1), allowing weak inequalities on support boundaries. There are finitely many such dyadic scales. At each such scale its center lies in a bounded cube about \(x_{0}\)\allowbreak{}. There are finitely many lattice centers in that cube. Thus the entire family of supports is locally finite on \(\Omega\)\allowbreak{}.

For every index i choose once and for all \(a_{i}\)\allowbreak{} in K satisfying \(|a_{i}-c|_{\infty}=d(c)\)\allowbreak{}. Such a point exists: a minimizing sequence can be restricted to a bounded closed cube and a convergent subsequence has its limit in K. This countable collection of choices depends only on K. No nearest-point map depending on x is used in the construction. Set \(\theta _{i}=w_{i}/S\)\allowbreak{} on \(\Omega\)\allowbreak{}. These are nonnegative continuous locally Lipschitz functions, locally finitely supported, and \(\sum _{i} \theta _{i}=1\)\allowbreak{}. If \(\theta _{i}(x)>0\)\allowbreak{}, then

\begin{equation*}
\fitmath[50pt]{|a_{i}-x|_{\infty} \le  d(c)+h \le 13h \le (13/3)d(x).}
\tag{1.2}
\end{equation*}
For any vector-valued map f on K define

\begin{equation*}
\fitmath[50pt]{\begin{gathered}
(E_{K} f)(x)=f(x) \text{ if } x \in  K,\\
(E_{K} f)(x)=\sum _{i} \theta _{i}(x) f(a_{i}) \text{ if } x \in  \Omega .
\end{gathered}}
\tag{1.3}
\end{equation*}
Every sum in (1.3) is finite. With the fixed anchors, \(E_{K}\)\allowbreak{} is linear in f, reproduces constant maps, and uses precisely the same scalar convex coefficients for every target-space norm. Coverage, bounded overlap, local finiteness, and existence of the anchors have now been proved by the explicit Whitney covering construction.

\subsubsection*{2. Simultaneous Lipschitz estimates}
Let \(X_{0}\)\allowbreak{},...,\(X_{s}\)\allowbreak{}, where s is a nonnegative integer, be Banach spaces continuously and injectively included in one Hausdorff topological vector space Z. Use their common realization in Z to form \(X=\bigcap _{q=0}^{s} X_{q}\)\allowbreak{}, with norm \(\sum _{q} \| .\| _{X_{q}}\)\allowbreak{}. The same argument applies to real Banach spaces and to complex spaces viewed as real spaces. This intersection is complete: a Cauchy sequence converges in each \(X_{q}\)\allowbreak{}; continuity of the inclusions and uniqueness of a limit in Z identify all these limits. Let \(f:K\to X\)\allowbreak{}. For every q assume separately that

\begin{equation*}
\fitmath[0pt]{\begin{gathered}
\sup _{a \in  K} \| f(a)\| _{X_{q}} \le  M_{q} < \infty ,\\
\| f(a)-f(b)\| _{X_{q}} \le  L_{q} |a-b|_{\infty} (a,b \in  K).
\end{gathered}}
\end{equation*}
Set \(J_{m}=3^{m+1}\)\allowbreak{} and \(C_{m}=832 J_{m}\)\allowbreak{}. The fixed operator \(E_{K}\)\allowbreak{} of (1.3) satisfies, simultaneously for all q,

\begin{equation*}
\fitmath[50pt]{\begin{gathered}
\sup _{x \in  R^{m}} \| E_{K} f(x)\| _{X_{q}} \le  M_{q},\\
\| E_{K} f(x)-E_{K} f(y)\| _{X_{q}} \le  C_{m} L_{q} |x-y|_{\infty}.
\end{gathered}}
\tag{2.1}
\end{equation*}
In particular every norm sees the same vector \(E_{K} f(x)\)\allowbreak{}, the same anchors and the same convex coefficients. It is not a selection of separate extensions indexed by q. If \(K=\mathbb R^{m}\)\allowbreak{}, \(E_{K}\)\allowbreak{} is the identity and (2.1) holds. Hence suppose its complement is nonempty.

Fix q, write \(L=L_{q}\)\allowbreak{}, and set \(a=13/3\)\allowbreak{}. Positivity and \(\sum _{i} \theta _{i}=1\)\allowbreak{} give the sup bound. If x is outside K and y is in K, \(d(x)\le |x-y|_{\infty}\)\allowbreak{} and every active anchor satisfies

\begin{equation*}
\fitmath[0pt]{\begin{gathered}
|a_{i}-y|_{\infty} \le  a d(x)+|x-y|_{\infty}\\
\le  (16/3)|x-y|_{\infty}.
\end{gathered}}
\end{equation*}
A convex combination gives

\begin{equation*}
\fitmath[50pt]{\| E_{K} f(x)-f(y)\| _{X_{q}} \le  (16/3)L |x-y|_{\infty}.}
\tag{2.2}
\end{equation*}
This proves the Lipschitz estimate across K and continuity at every point of K, without a closest-point map varying with x. Both points in K are covered by the hypothesis.

Now let x,y be outside K, write \(r=|x-y|_{\infty}\)\allowbreak{}, and exchange their names if needed so that \(D=d(x)\le d(y)\)\allowbreak{}. Fix one b in K with \(|b-x|_{\infty}=D\)\allowbreak{} for this estimate only; b is not used to define \(E_{K}\)\allowbreak{}. If \(r\ge D/2\)\allowbreak{}, the anchor bounds at x and y and \(d(y)\le D+r\)\allowbreak{} give

\begin{equation*}
\fitmath[0pt]{\begin{gathered}
\| E_{K} f(x)-f(b)\| _{X_{q}} \le  (a+1)LD,\\
\| E_{K} f(y)-f(b)\| _{X_{q}} \le  L[a d(y)+r+D]\\
\le  (a+1)L(D+r).
\end{gathered}}
\end{equation*}
Their sum is at most (80/3)Lr.

It remains to consider \(r<D/2\)\allowbreak{}. The union of indices with a positive weight at x or y has at most 2\(J_{m}\)\allowbreak{} elements. Each such index has \(h>D/13\)\allowbreak{}, by (1.1) and \(d(y)\ge D\)\allowbreak{}. Consequently

\begin{equation*}
\fitmath[0pt]{T := \sum _{i} |w_{i}(x)-w_{i}(y)| \le  26 J_{m} r/D.}
\end{equation*}
Only that finite union contributes. Using \(S(x),S(y)\ge 1/2\)\allowbreak{} and \(|S(x)-S(y)|\le T\)\allowbreak{},

\begin{equation*}
\fitmath[50pt]{\begin{gathered}
\sum _{i} |\theta _{i}(x)-\theta _{i}(y)|\\
\le  T/S(x)+|S(x)-S(y)|/S(x)\\
\le 4T \le 104 J_{m} r/D.
\end{gathered}}
\tag{2.3}
\end{equation*}
For an index active at x, \(|a_{i}-b|_{\infty} \le (16/3)D\)\allowbreak{}. For one active at y, \(d(y)\le D+r<3D/2\)\allowbreak{} gives

\begin{equation*}
\fitmath[0pt]{|a_{i}-b|_{\infty} \le a d(y)+r+D \le 8D.}
\end{equation*}
Since \(\sum _{i}(\theta _{i}(x)-\theta _{i}(y))=0\)\allowbreak{}, subtract \(f(b)\)\allowbreak{} inside the finite sum. Equations (2.3) and the last anchor bound give

\begin{equation*}
\fitmath[0pt]{\begin{gathered}
\| E_{K} f(x)-E_{K} f(y)\| _{X_{q}}\\
\le  8LD (104 J_{m} r/D)=832 J_{m} Lr.
\end{gathered}}
\end{equation*}
This dominates the other cases and proves (2.1). No differentiation of a Banach-valued function is used.

Let C be any closed real linear subspace of X and suppose \(f(K)\)\allowbreak{} is contained in C. On K the conclusion is unchanged; off K every value is a finite real convex combination of values in C. Thus \(E_{K}\)\allowbreak{} f takes values in C. This includes simultaneous conditions \(T_{l} f=0\)\allowbreak{} for any given continuous real linear maps \(T_{l}:X\to Y_{l}\)\allowbreak{} into Hausdorff topological vector spaces, and fixed points of a continuous conjugation. A Dirichlet condition is included only when its trace operator is actually defined and continuous in the chosen X. No trace is assigned to an \(L^{\infty}\)\allowbreak{} equivalence class without such additional structure. If \(E_{K}\)\allowbreak{} is later applied to a convergent series in X, closedness of C preserves these constraints at its limit.

All the \(M_{q}\)\allowbreak{} and \(L_{q}\)\allowbreak{} are independent assumptions. No estimate of \(M_{q}\)\allowbreak{} or \(L_{q}\)\allowbreak{} for \(q>0\)\allowbreak{} is deduced from \(M_{0}\)\allowbreak{},\(L_{0}\)\allowbreak{}. For instance, take a fixed nonzero smooth compactly supported real function \(\psi\)\allowbreak{} on the disk and \(f_j(\omega)(\phi,x)=\psi(x)\sin(j\phi_1)\), constant in \(\omega\)\allowbreak{}. Its \(L^{\infty}\)\allowbreak{} bound is independent of j, all its parameter Lipschitz constants are zero, but the sup norm of its M-th \(\phi _{1}\)\allowbreak{} derivative is \(j^{M} \| \psi \| _{\infty}\)\allowbreak{}. This already prevents an implication from low amplitude to arbitrary ordinary high norms.

\subsubsection*{3. Extension on an interval}
For comparison only, on a nonempty closed subset K of [1,2], define an extension by linear interpolation between the two endpoints of each bounded component of \([1,2]\setminus K\), and by the nearest endpoint value on an exterior component. Its sup bound and Lipschitz bound in every given Banach norm are \(M_{q}\)\allowbreak{} and \(L_{q}\)\allowbreak{}, with constant one. Here is a proof of the global Lipschitz assertion. Within one bounded gap the slope norm is \(\| f(b)-f(a)\| /(b-a)\le L_{q}\)\allowbreak{}; within an exterior component it is zero. If \(x<y\)\allowbreak{} lie in different complement components, choose the last boundary point p of the component containing x and the first boundary point t of the component containing y; if x or y belongs to K, use \(p=x\)\allowbreak{} or \(t=y\)\allowbreak{}. Then \(x\le p\le t\le y\)\allowbreak{}, p,t are in K, and the three differences through p,t are bounded by \(L_{q}(p-x)\)\allowbreak{}, \(L_{q}(t-p)\)\allowbreak{}, \(L_{q}(y-t)\)\allowbreak{}, respectively. Their sum is \(L_{q}(y-x)\)\allowbreak{}. An exterior component contributes a constant segment and satisfies the same inequalities. This also proves continuity at gap endpoints. The scalar coefficients are again common to all norms.

Independent interpolation on the rays gives no transverse
Lipschitz estimate. There is a second difficulty when the set
shrinks. Assign the values \(0,1,0\) at the points of
\(K_0=\{1,3/2,2\}\), respectively, and restrict the same function
to \(K_1=\{1,2\}\). Its change on \(K_1\) is zero, yet the two
interpolants differ by one at \(3/2\). For this reason we extend
the increments in Step~6.

\subsubsection*{4. Coordinates in the frequency plane}
Choose real numbers \(\alpha _{-}<\alpha _{+}\)\allowbreak{}, let \(I=[\alpha _{-},\alpha _{+}]\)\allowbreak{}, and put

\begin{equation*}
\fitmath[0pt]{\begin{gathered}
A=\max (|\alpha _{-}|,|\alpha _{+}|), B=\max (1,A), W=1+A,\\
P=[1,2]\times I,\\
\omega _{\mathrm{bar}}(\alpha)=(1,\alpha),\\
\Psi (\rho ,\alpha)=\rho  \omega _{\mathrm{bar}}(\alpha)=(\rho ,\rho  \alpha),\\
O=\Psi (P)=\{\omega  \in  R^{2}: 1\le \omega _{1}\le 2, \alpha _{-} \omega _{1}\le \omega _{2}\le \alpha _{+} \omega _{1}\}.
\end{gathered}}
\end{equation*}
This is an explicit bounded frequency domain; no assertion about a frequency box outside O is made. The chart is one-to-one, has inverse \((\omega_1,\omega_2/\omega_1)\), and extends smoothly to an open neighborhood of P with \(\omega _{1}>0\)\allowbreak{}. Its Jacobian determinant in the coordinate order (\(\rho\)\allowbreak{},\(\alpha\)\allowbreak{}) is \(\rho\)\allowbreak{}, between one and two. Its area is \(|O|=(3/2)|I|\)\allowbreak{}, where \(|I|=\alpha _{+}-\alpha _{-}\)\allowbreak{}. Direct subtraction gives

\begin{equation*}
\fitmath[50pt]{\begin{gathered}
|\Psi (p)-\Psi (p')|_{\infty} \le  (A+2)|p-p'|_{\infty},\\
|\Psi ^{-1}(\omega)-\Psi ^{-1}(\omega ')|_{\infty}\\
\le  (1+A)|\omega -\omega '|_{\infty},\\
|\Psi (\rho ,\alpha)-\Psi (\sigma ,\alpha)|_{\infty}\\
\le  B |\rho -\sigma |.
\end{gathered}}
\tag{4.1}
\end{equation*}
For the inverse estimate use
\[
 \frac{\omega_2}{\omega_1}-\frac{\omega'_2}{\omega'_1}
 =\frac{\omega_2-\omega'_2}{\omega_1}
  +\frac{\omega'_2}{\omega'_1}\frac{\omega'_1-\omega_1}{\omega_1},
 \qquad \omega_1\ge1,\qquad \left|\frac{\omega'_2}{\omega'_1}\right|\le A.
\]

Let K be any nonempty closed subset of O. Since O is compact, K is a closed subset of \(\mathbb R^{2}\)\allowbreak{}, so Sections 1-2 apply with \(m=2\)\allowbreak{}. Let \(X_0=L^\infty(\mathbb T^2\times D)\), with D the unit disk, and take any finitely many additional Banach spaces \(X_{q}\)\allowbreak{} as in Section 2, all realized in a common Hausdorff vector space of distributions or functions. Let \(f:K\to X\)\allowbreak{} be real valued and assume the separate bounds \(M_{q}\)\allowbreak{},\(L_{q}\)\allowbreak{} in Section 2, measured in physical frequency with \(|\cdot|_{\infty}\)\allowbreak{}. Write

\begin{equation*}
\fitmath[0pt]{\begin{gathered}
V(\omega)=E_{K} f(\omega),\\
U(\rho ,\alpha)=V(\Psi (\rho ,\alpha)),\\
C_{2}=832\cdot 27=22464, M=M_{0}, \ell =C_{2} L_{0},\\
M_{1}=B \ell , \eta =6 M M_{1}.
\end{gathered}}
\end{equation*}
For \(q=0,\ldots ,s\)\allowbreak{} the same family U satisfies

\begin{equation*}
\fitmath[50pt]{\begin{gathered}
\sup _{P} \| U\| _{X_{q}} \le  M_{q},\\
\operatorname{Lip}_{P}(U;X_{q}) \le  (A+2) C_{2} L_{q},\\
\sup _{\alpha  \in  I} \operatorname{Lip}_{[1,2]}(U(.,\alpha);X_{q}) \le  B C_{2} L_{q}.
\end{gathered}}
\tag{4.2}
\end{equation*}
The Lipschitz constants in the middle line use the maximum norm on P. Equations (4.2) follow by substituting (4.1) into (2.1). The equality \(U(\Psi ^{-1}(\omega))=f(\omega)\)\allowbreak{} holds at every \(\omega\)\allowbreak{} in K. All real linear constraints from Section 2 persist. In particular this produces one jointly Lipschitz, hence jointly continuous, family; it is not a ray-by-ray measurable selection. For the spectral argument assume explicitly

\begin{equation*}
\fitmath[50pt]{\eta =6 B C_{2} M_{0} L_{0}<1.}
\tag{4.3}
\end{equation*}
On each ray the supremum and Lipschitz seminorm are bounded by
\(M\) and \(M_1\), respectively. Hence the parameter of
\hyperref[app:fact13]{Appendix~M} is bounded by \(6MM_1\le\eta\).
We can use \((1-\eta)/4\) as the constant of decrease and
\(1-\eta\) in the denominator of the measure estimate.

More generally, let \(V:O\to X\) be a real map with
\(\sup_O\|V\|_{X_q}\le M_q\) and
\(\operatorname{Lip}_O(V;X_q)\le\ell_q\). Suppose \(M=M_0\),
\(\ell=\ell_0\) and \(6BM\ell<1\). Substitution of (4.1) gives
(4.2) with \(\ell_q\) in place of \(C_2L_q\). Only these estimates
are used in Step~5. We apply this observation to the sums of
extended increments in Step~6.

\subsubsection*{5. Measurability and the excluded area}
Give \(\mathbb T^2\) normalized Haar measure. Let \(L\) be the
nonnegative Dirichlet Laplacian on complex \(L^2(D)\), defined by
the form \(\int_D|\nabla v|^2\) on \(H_0^1(D)\). Its operator domain is
\(D(L)=\{v\in H_0^1(D):-\Delta v\in L^2(D)\}\).
For an integer \(N\ge0\) let

\begin{equation*}
\fitmath[0pt]{\begin{gathered}
I_{N}=\{k \in  \mathbb Z^{2}: |k|_{\infty}\le N\}, r_{N}=(2N+1)^{2},\\
\mathcal{H}_{N}=\Pi _{N} L^{2}(\mathbb T^{2} \times  D),\\
V_{N}=\{\sum _{k \in  I_{N}} e^{i k \cdot  \phi} v_{k}(x): v_{k} \in  H_{0}^{1}(D)\},\\
D_{N}=\{\sum _{k \in  I_{N}} e^{i k \cdot  \phi} v_{k}(x): v_{k} \in  D(L)\}.
\end{gathered}}
\end{equation*}
Here \(\Pi _{N}\)\allowbreak{} is the orthogonal time Fourier projection onto \(I_{N}\)\allowbreak{}; it imposes no spatial cutoff. With V from Section 4 define on \(D_{N}\)\allowbreak{}

\begin{equation*}
\fitmath[0pt]{\begin{gathered}
H_{N}(\omega)=\Pi _{N}[(\omega .\partial _{\phi})^{2}+L+1+3 M_{V(\omega)^{2}}]\Pi _{N},\\
A_{N}(\rho ,\alpha)=\rho ^{-2} H_{N}(\Psi (\rho ,\alpha)),\\
d_{N}(\omega)=\operatorname{dist}(0,\operatorname{spectrum}(H_{N}(\omega))).
\end{gathered}}
\end{equation*}
\(M_{V(\omega)^{2}}\)\allowbreak{} is multiplication by the real nonnegative bounded function \(V(\omega)^{2}\)\allowbreak{}. At every \(\alpha\)\allowbreak{}, \hyperref[app:fact13]{Appendix~M}, with \(d=2\)\allowbreak{} and \(\omega _{\mathrm{bar}}=(1,\alpha)\)\allowbreak{}, applies by the bounds in Section 4. It proves self-adjointness, common form and operator domains, compact resolvent, and radial monotonicity: for the ordered eigenvalues \(\lambda _{j}\)\allowbreak{} of \(A_{N}\)\allowbreak{} and \(1\le \rho _{1}<\rho _{2}\le 2\)\allowbreak{},

\begin{equation*}
\fitmath[0pt]{\begin{gathered}
\lambda _{j}(\rho _{2},\alpha)\le \lambda _{j}(\rho _{1},\alpha)\\
-((1-\eta)/4)(\rho _{2}-\rho _{1}).
\end{gathered}}
\end{equation*}
The same fact gives the ray bad-set estimate with all spatial modes and multiplicities retained. It remains to establish the joint, rather than separate-ray, regularity needed for a two-dimensional measure statement.

For \(\omega\)\allowbreak{},\(\omega\)\allowbreak{}' in O, the unbounded spatial parts cancel. The difference \(H_N(\omega)-H_N(\omega')\) is a bounded self-adjoint operator on \(\mathcal{H}_{N}\)\allowbreak{}. The potential part has norm at most 6M \(\ell |\omega -\omega '|_{\infty}\)\allowbreak{}. Since \(\| \omega \| _{1},\| \omega '\| _{1}\le 2W\)\allowbreak{},

\begin{equation*}
\fitmath[0pt]{\begin{gathered}
|(\omega  \cdot  k)^{2}-(\omega '.k)^{2}|\\
\le  (4NW)(2N|\omega -\omega '|_{\infty})\\
=8N^{2} W |\omega -\omega '|_{\infty}.
\end{gathered}}
\end{equation*}
Consequently

\begin{equation*}
\fitmath[50pt]{\begin{gathered}
\| H_{N}(\omega)-H_{N}(\omega ')\| _{\mathcal{H}_{N}\to \mathcal{H}_{N}}\\
\le  L_{H} |\omega -\omega '|_{\infty},\\
L_{H}=6M \ell +8N^{2} W.
\end{gathered}}
\tag{5.1}
\end{equation*}
In (5.1) the norm refers to the bounded extension of the difference, not the norm of either unbounded operator.

Let \(\xi _{j}(\omega)\)\allowbreak{}, \(j\ge 1\)\allowbreak{}, be the eigenvalues of \(H_{N}(\omega)\)\allowbreak{}, ordered increasingly with every multiplicity. The compact-resolvent conclusion of the cited fact supplies an orthonormal eigenbasis at every \(\omega\)\allowbreak{}. For completeness the variational comparison used here follows directly from that basis. On the common form domain, the minimum over j-dimensional subspaces of the maximum unit-vector form value is \(\xi _{j}\)\allowbreak{}: the span of the first j eigenvectors gives the upper inequality; any j-dimensional subspace has a nonzero vector orthogonal to the first j-1 eigenvectors, whose normalized form value is at least \(\xi _{j}\)\allowbreak{}. Thus adding a bounded form between -b times the identity and b times the identity changes every ordered eigenvalue by at most b. Apply this with \(b=L_{H}|\omega -\omega '|_{\infty}\)\allowbreak{} in (5.1). It gives

\begin{equation*}
\fitmath[50pt]{\begin{gathered}
|\xi _{j}(\omega)-\xi _{j}(\omega ')|\\
\le L_{H} |\omega -\omega '|_{\infty} (\text{ all } j).
\end{gathered}}
\tag{5.2}
\end{equation*}
The Lipschitz constant is uniform in j. Taking infima of \(|\xi_j|\) in the two directions in (5.2) proves

\begin{equation*}
\fitmath[50pt]{|d_{N}(\omega)-d_{N}(\omega ')|\le L_{H} |\omega -\omega '|_{\infty}.}
\tag{5.3}
\end{equation*}
In particular \(d_{N}\)\allowbreak{} is jointly continuous. Positive scalar multiplication of the operator gives

\begin{equation*}
\fitmath[50pt]{\begin{gathered}
\operatorname{dist}(0,\operatorname{spectrum}(A_{N}(\rho ,\alpha)))\\
=\rho ^{-2}d_{N}(\Psi (\rho ,\alpha)),
\end{gathered}}
\tag{5.4}
\end{equation*}
which is also jointly continuous. For \(\delta >0\)\allowbreak{}, both sets

\begin{equation*}
\fitmath[0pt]{\begin{gathered}
B_{H}=\{\omega  \in  O: d_{N}(\omega)\le \delta\},\\
B_{A}=\{(\rho ,\alpha) \in  P:\rho ^{-2}d_{N}(\Psi (\rho ,\alpha))\le \delta\}
\end{gathered}}
\end{equation*}
are closed in their compact ambient domains and hence Borel. The strict bad set \(\{\omega :d_{N}(\omega)<\delta\}\)\allowbreak{} is relatively open and Borel as well. This proves the joint measurability required for Fubini without making choices of eigenvectors at multiplicities.

Write \(b_{N}(\delta)\)\allowbreak{} for the nonnegative number

\begin{equation*}
\fitmath[0pt]{b_{N}(\delta)=(128/\pi ^{2}) \delta  r_{N} (N^{2} W^{2}+\delta)/(1-\eta).}
\end{equation*}
At fixed \(\alpha\)\allowbreak{}, the ray part of \(B_{H}\)\allowbreak{} has length at most \(\min (1,b_{N}(\delta))\)\allowbreak{}: this is precisely the estimate in \hyperref[app:fact13]{Appendix~M} with \(\| \omega _{\mathrm{bar}}(\alpha)\| _{1}\le W\)\allowbreak{}. The same ray bound holds for the pullback bad set \(B_{A}\)\allowbreak{}. The usual change of variables can also be seen without a general chart theorem: for fixed \(\omega _{1}=\rho\)\allowbreak{}, substitute \(\omega _{2}=\rho \alpha\)\allowbreak{} in its one-dimensional Lebesgue integral, with d \(\omega _{2}=\rho\)\allowbreak{} d \(\alpha\)\allowbreak{}, and then apply Fubini to the nonnegative indicator. Thus

\begin{equation*}
\fitmath[0pt]{\begin{gathered}
|B_{H}|=\int _{I} \int _{1}^{2}\\
1_{B_{H}}(\Psi (\rho ,\alpha)) \rho  d \rho  d \alpha\\
\le 2 |I| b_{N}(\delta),\\
|B_{H}|\le |O|=(3/2)|I|.
\end{gathered}}
\end{equation*}
Combining these bounds gives

\begin{equation*}
\fitmath[50pt]{|B_{H}| \le  \min ((3/2)|I|, (256/\pi ^{2})|I| \delta  (2N+1)^{2} (N^{2} W^{2}+\delta)/(1-\eta)).}
\tag{5.5}
\end{equation*}
The same bound holds for \(|\Psi(B_A)|\). It holds for the intersection of either bad set with any Lebesgue measurable subset of O, in particular with K. Lipschitz coordinate changes preserve Lebesgue measurability: a measurable set is a Borel set up to a null set, and the image of a null set under a Lipschitz map between equal finite dimensions is null, by covering it by cubes and dilating the covering cubes by a fixed factor. The continuous inverse of \(\Psi\)\allowbreak{} preserves Borel sets between these compact domains. Alternatively, only Borel and closed subsets are needed for the Newton construction below.

If \(N\ge 1\)\allowbreak{}, \(0<\gamma \le 1\)\allowbreak{}, \(\tau \ge 0\)\allowbreak{} and \(\delta =\gamma N^{-\tau}\)\allowbreak{}, then \((2N+1)^{2}\le 9N^{2}\)\allowbreak{} and \(N^{2} W^{2}+\delta \le N^{2}(W^{2}+1)\)\allowbreak{}. Hence

\begin{equation*}
\fitmath[50pt]{\begin{gathered}
|B_{H}| \le  C_{I} \gamma  N^{4-\tau}/(1-\eta),\\
C_{I}=(2304/\pi ^{2})|I|(W^{2}+1).
\end{gathered}}
\tag{5.6}
\end{equation*}
This is a frequency-area bound; its radial version had exponent \(d+2-\tau =4-\tau\)\allowbreak{} and the Jacobian only changes the constant.

On the closed good set \(G_N(\delta)=\{\omega\in O:d_N(\omega)\ge\delta\}\), the eigenbasis gives an inverse on \(\mathcal{H}_{N}\)\allowbreak{} with norm at most \(\delta ^{-1}\)\allowbreak{}. Explicitly, inverse coefficients are divided by the real eigenvalues, all of whose absolute values are at least \(\delta\)\allowbreak{}; the resulting vector is in the operator domain because applying \(H_{N}\)\allowbreak{} recovers the original square-summable coefficient sequence. This includes equality \(d_{N}=\delta\)\allowbreak{}. The real-valued subspace is preserved, by the last assertion of \hyperref[app:fact13]{Appendix~M}. The resulting estimate is an \(L^{2}\)\allowbreak{} inverse estimate only.

There is also a pairwise \(L^{2}\)\allowbreak{} resolvent estimate on this possibly disconnected closed good set. For \(\omega\)\allowbreak{},\(\omega\)\allowbreak{}' in \(G_{N}(\delta)\)\allowbreak{}, the common operator domain and bounded difference in (5.1) justify

\begin{equation*}
\fitmath[0pt]{\begin{gathered}
H_{N}(\omega)^{-1}-H_{N}(\omega ')^{-1}\\
=H_{N}(\omega)^{-1}[H_{N}(\omega ')-H_{N}(\omega)]H_{N}(\omega ')^{-1}.
\end{gathered}}
\end{equation*}
Indeed, the rightmost inverse maps every \(L^{2}\)\allowbreak{} vector to \(D_{N}\)\allowbreak{}, where the displayed algebra is valid; all final operators are bounded on \(L^{2}\)\allowbreak{}. Therefore

\begin{equation*}
\fitmath[50pt]{\begin{gathered}
\| H_{N}(\omega)^{-1}-H_{N}(\omega ')^{-1}\| _{L^{2}\to L^{2}}\\
\le \delta ^{-2}L_{H} |\omega -\omega '|_{\infty}.
\end{gathered}}
\tag{5.7}
\end{equation*}
If \(r:G_{N}(\delta)\to \mathcal{H}_{N}\)\allowbreak{} has sup norm at most R and pairwise \(L^{2}\)\allowbreak{} Lipschitz constant at most \(L_{r}\)\allowbreak{}, then \(h(\omega)=-H_{N}(\omega)^{-1}r(\omega)\)\allowbreak{} satisfies

\begin{equation*}
\fitmath[50pt]{\begin{gathered}
\sup  \| h\| _{2}\le \delta ^{-1}R,\\
\operatorname{Lip}(h;L^{2})\le \delta ^{-1}L_{r}+\delta ^{-2}L_{H} R.
\end{gathered}}
\tag{5.8}
\end{equation*}
Subtract the two products, holding the first inverse fixed in the residual difference and then using (5.7) on the other term. These estimates require no path in the good set. They do not supply the \(X_{0}=L^{\infty}\)\allowbreak{} or high-norm increment bounds needed below.

\subsubsection*{6. Extension of the successive corrections}
Let O, I, A, B, W, \(X_{0}\)\allowbreak{},...,\(X_{s}\)\allowbreak{} and \(C_{2}\)\allowbreak{} have the meanings fixed in Sections 2 and 4, with \(X_0=L^\infty(\mathbb T^2\times D)\). Let \(K_{0}\)\allowbreak{} be a nonempty closed subset of O, and let

\begin{equation*}
\fitmath[0pt]{K_0\supseteq K_1\supseteq K_2\supseteq\cdots}
\end{equation*}
be nonempty closed sets. Suppose \(h_{0}:K_{0}\to X\)\allowbreak{} is a base family, and for each \(n\ge 1\)\allowbreak{} a correction \(h_{n}:K_{n}\to X\)\allowbreak{} is given. For each \(n\ge 0\)\allowbreak{} and \(q=0,\ldots ,s\)\allowbreak{} assume independently

\begin{equation*}
\fitmath[0pt]{\begin{gathered}
\sup _{K_{n}} \| h_{n}\| _{X_{q}} \le  a_{n,q},\\
\| h_{n}(\omega)-h_{n}(\omega ')\| _{X_{q}}\\
\le  l_{n,q}|\omega -\omega '|_{\infty},\\
a_{n,q},l_{n,q} \in  [0,\infty ).]
\end{gathered}}
\end{equation*}
Every \(h_{n}\)\allowbreak{} is real valued, and, if boundary or other linear constraints are desired, every \(h_{n}\)\allowbreak{} takes values in a fixed closed real linear subspace C of X as in Section 2. Define whole-parameter families and original-data iterates by

\begin{equation*}
\fitmath[50pt]{\begin{gathered}
V_{n}=\sum _{j=0}^{n} E_{K_{j}}h_{j} \text{ on } R^{2},\\
u_{0}=h_{0} \text{ on } K_{0},\\
u_{n}=u_{n-1}|_{K_{n}}+h_{n} \text{ on } K_{n} (n\ge 1).
\end{gathered}}
\tag{6.1}
\end{equation*}
In constructing each \(E_{K_{j}}\)\allowbreak{}, the weights and anchors depend only on \(K_{j}\)\allowbreak{} and are fixed once; the same choices apply to every norm and every occurrence of that operator. No relation between the anchors at different j is required. If \(\omega\)\allowbreak{} is in \(K_{n}\)\allowbreak{}, then it belongs to every \(K_{j}\)\allowbreak{} for \(j\le n\)\allowbreak{}. The extension identity at that point gives

\begin{equation*}
\fitmath[50pt]{V_{n}(\omega)=\sum _{j=0}^{n} h_{j}(\omega)=u_{n}(\omega).}
\tag{6.2}
\end{equation*}
Thus the extended family agrees with the actual iterate on its current closed set. Moreover, the difference of consecutive whole-parameter families is exactly \(E_{K_{n}} h_{n}\)\allowbreak{}, so (2.1) gives

\begin{equation*}
\fitmath[50pt]{\begin{gathered}
\sup _{R^{2}} \| V_{n}-V_{n-1}\| _{X_{q}} \le  a_{n,q},\\
\operatorname{Lip}(V_{n}-V_{n-1};X_{q}) \le  C_{2} l_{n,q} (n\ge 1),\\
\sup _{R^{2}} \| V_{n}\| _{X_{q}} \le  A_{n,q}:=\sum _{j=0}^{n} a_{j,q},\\
\operatorname{Lip}(V_{n};X_{q}) \le  C_{2} \Lambda _{n,q},\\
\Lambda _{n,q}:=\sum _{j=0}^{n} l_{j,q}.
\end{gathered}}
\tag{6.3}
\end{equation*}
These bounds are independent of the geometry and number of components of \(K_{n}\)\allowbreak{}. In particular shrinking parameter sets incur no repeated factor \(C_{2}\)\allowbreak{} on earlier increments.

For any fixed q, if \(A_{q}:=\sum _{j\ge 0}a_{j,q}<\infty\)\allowbreak{}, then \(V_{n}\)\allowbreak{} converges uniformly on \(\mathbb R^{2}\)\allowbreak{} in \(X_{q}\)\allowbreak{}, by completeness and the tail estimate \(\sum _{j>n}a_{j,q}\)\allowbreak{}. If also \(\Lambda _{q}:=\sum _{j\ge 0}l_{j,q}<\infty\)\allowbreak{}, its limit has sup bound \(A_{q}\)\allowbreak{} and Lipschitz bound \(C_{2} \Lambda _{q}\)\allowbreak{}; this follows by passing to the limit in the pairwise bound (6.3). Limits for several q agree in Z. If all \(A_{q}\)\allowbreak{} are finite, convergence is in X, and all closed constraints C pass to the limit. If only \(A_{0}\)\allowbreak{} is finite, the conclusion is merely an \(L^{\infty}\)\allowbreak{}-valued limit (with reality preserved); no boundary trace at the limit is asserted without convergence in an additional space carrying that trace. Formula (6.2) holds for every n on \(K_{\infty}=\bigcap _{n\ge 0}K_{n}\)\allowbreak{}, so the same limit is the limit of the original iterates there.

Assume now the uniform low-norm bounds

\begin{equation*}
\fitmath[50pt]{\begin{gathered}
A_{0}=\sum _{j\ge 0}a_{j,0}<\infty ,\\
\Lambda _{0}=\sum _{j\ge 0}l_{j,0}<\infty ,\\
\eta _{\ast}:=6 B C_{2} A_{0} \Lambda _{0}<1.
\end{gathered}}
\tag{6.4}
\end{equation*}
For every n and every \(\alpha\)\allowbreak{}, \(V_{n}(\Psi (.,\alpha))\)\allowbreak{} has amplitude at most \(A_{0}\)\allowbreak{} and radial Lipschitz constant at most B \(C_{2} \Lambda _{0}\)\allowbreak{}. Thus the same spectral-flow constants and measure bound apply at every stage. The high-norm partial sums \(A_{n,q}\)\allowbreak{},\(\Lambda _{n,q}\)\allowbreak{}, \(q>0\)\allowbreak{}, remain separate hypotheses and may grow with n. Their finiteness at each n supplies only the displayed bounds at that stage. Uniform bounds, convergence, and whatever growth bounds a future tame inverse needs must each be given in the norms actually used; none follows from (6.4).

Here is one precise closed-set selection rule to which these statements apply. Start with a compact \(K_{0}\)\allowbreak{} of positive area and the base \(h_{0}\)\allowbreak{}. At step \(n\ge 0\)\allowbreak{}, let \(N_{n}\)\allowbreak{} be an integer \(\ge 1\)\allowbreak{}, let \(\delta _{n}>0\)\allowbreak{}, and let \(d_{n}\)\allowbreak{} be the continuous spectral distance of \(H_{N_{n}}\)\allowbreak{} formed with the already defined whole-parameter family \(V_{n}\)\allowbreak{}. Set

\begin{equation*}
\fitmath[50pt]{K_{n+1}=K_{n} \cap  \{\omega  \in  O:d_{n}(\omega)\ge \delta _{n}\}.}
\tag{6.5}
\end{equation*}
The correction \(h_{n+1}\)\allowbreak{} is then given on this set. Continuity of \(d_{n}\)\allowbreak{} proved in (5.3) makes \(K_{n+1}\)\allowbreak{} closed and compact. The discarded set \(K_{n} \setminus K_{n+1}\)\allowbreak{} is contained in the closed spectral bad set \(\{d_{n}\le \delta _{n}\}\)\allowbreak{}. By (5.5) and (6.4), its area is at most

\begin{equation*}
\fitmath[50pt]{\beta _{n}=\min ((3/2)|I|, (256/\pi ^{2})|I| \delta _{n}(2N_{n}+1)^{2} (N_{n}^{2}W^{2}+\delta _{n})/(1-\eta _{\ast})).}
\tag{6.6}
\end{equation*}
Only the strict sublevel set is discarded in (6.5); deleting the closed bad set itself would not guarantee a closed next set. At a retained equality \(d_{n}=\delta _{n}\)\allowbreak{} the \(L^{2}\)\allowbreak{} inverse is still bounded by \(\delta _{n}^{-1}\)\allowbreak{}, as proved in Section 5.

If \(\sum _{n\ge 0}\beta _{n}<|K_{0}|\)\allowbreak{}, then every \(K_{n}\)\allowbreak{} has positive area and is nonempty, so every required extension operator is defined. To verify this without a circular nonemptiness assumption, induct on n: after the previous stages exist, the estimates just proved give \(|K_{n+1}|\ge |K_{0}|-\sum _{j=0}^{n} \beta _{j}>0\)\allowbreak{}; the hypothesis that an \(h_{n+1}\)\allowbreak{} with its stipulated bounds is given on that set then permits the next stage. The measurable discarded sets \(K_{n} \setminus K_{n+1}\)\allowbreak{} are pairwise disjoint. Their union is \(K_{0} \setminus K_{\infty}\)\allowbreak{}. Countable additivity therefore proves

\begin{equation*}
\fitmath[50pt]{|K_{0}\setminus K_{\infty}|\le \sum _{n\ge 0}\beta _{n}.}
\tag{6.7}
\end{equation*}

For a concrete summable bound take an integer \(N_{\mathrm{base}}\ge 1\)\allowbreak{},

\begin{equation*}
\fitmath[0pt]{\begin{gathered}
N_{n}=2^{n} N_{\mathrm{base}}, \delta _{n}=\gamma  N_{n}^{-\tau},\\
0<\gamma \le 1, \tau >4.
\end{gathered}}
\end{equation*}
Using (5.6) with \(\eta _{\ast}\)\allowbreak{} in place of \(\eta\)\allowbreak{} and summing the geometric series gives

\begin{equation*}
\fitmath[0pt]{\begin{gathered}
|K_{0}\setminus K_{\infty}|\\
\le  [C_{I}/(1-\eta _{\ast})]\\
\gamma  N_{\mathrm{base}}^{4-\tau}/(1-2^{4-\tau}), (6.8)\\
C_{I}=(2304/\pi ^{2})|I|(W^{2}+1).
\end{gathered}}
\end{equation*}
If the right side is less than \(|K_0|\), this supplies the preceding nonemptiness condition. Additional closed-set restrictions in an actual iteration require their own loss bounds and must be added to (6.7); they are not included implicitly.

\subsubsection*{7. Application to the Galerkin equations}
In Appendix~\ref{app:fact01} the estimates \(a_{n,0},l_{n,0}\)
in \(L^\infty\) satisfy (6.4), and \(a_{n,q},l_{n,q}\) control
the higher norms. The Lipschitz estimates must hold for every
pair of points of \(K_n\), since \(K_n\) can be disconnected.
The \(L^2\) bounds (5.7)--(5.8) enter the spectral selection.
The tame estimates used for the corrections require in addition
the inverse estimates of Appendices~\ref{app:fact02}
and~\ref{app:fact03}.

\section{Spatial regularity and multiplier estimates for Galerkin solutions}\label{app:fact06}
We estimate a Galerkin solution and the difference of two such
solutions in the ordinary Sobolev spaces of the disk. This is useful
when the forcing does not vanish on the boundary. In the difference
equation the forcing on the additional time modes must be retained.

\phantomsection\addcontentsline{toc}{subsection}{Statement}

Let \(D=\{x\in\mathbb R^2:|x|<1\}\)\allowbreak{}, \(A=1-\Delta_D\)\allowbreak{}, and \(E=D(A)=H^2(D)\cap H_0^1(D)\)\allowbreak{}, equipped with \(\|v\|_E=\|Av\|_{L^2(D)}\)\allowbreak{}. Let \(e_{\ell,n}\)\allowbreak{}, \(\ell\in\mathbb Z,n\ge1\)\allowbreak{}, be the normalized complex Dirichlet Fourier--Bessel basis, with \(\lambda_{\ell,n}=j_{|\ell|,n}\)\allowbreak{} and \(\mu_{\ell,n}=(1+\lambda_{\ell,n}^2)^{1/2}\)\allowbreak{}. Both signs of the angular label are retained. All torus measures below are normalized Haar measures.

Write \(R_\theta\)\allowbreak{} for planar rotation through angle \(\theta\)\allowbreak{}, and \(\Omega=x_1\partial_2-x_2\partial_1\)\allowbreak{}. For a function \(u(\varphi,x)\)\allowbreak{}, \(\varphi\in\mathbb T^2\)\allowbreak{}, define its rotational lift by

\begin{equation*}
\fitmath[0pt]{(\mathcal Lu)(\varphi,\theta,x)=u(\varphi,R_\theta x),\qquad (\varphi,\theta)\in\mathbb T^3.}
\end{equation*}
For \(a\ge0\)\allowbreak{} and integers \(r\in\{2,4,6\}\)\allowbreak{}, set

\begin{equation*}
\fitmath[0pt]{B_{a,r}(u)=\|\mathcal Lu\|_{H^a(\mathbb T^3;H^r(D))},\quad X_a(u)^2=\sum_{k\in\mathbb Z^2,\ell\in\mathbb Z,n\ge1} (1+|k|_2^2+\ell^2)^a\mu_{\ell,n}^4|u_{k,\ell,n}|^2.}
\end{equation*}
The square of the ordinary \(H^r(D)\) norm is the sum of the squared
\(L^2\) norms of all ordered Cartesian derivative tensors of orders
\(0,\ldots,r\). This rotation-invariant norm is equivalent to the usual
Sobolev norm. All Hilbert-valued torus Sobolev norms use the coefficient
weight \((1+|b|_2^2)^{a/2}\) at index \(b\).
Fix a real function \(f\) on \(\mathbb T^2\times D\) and put
\(F_a=B_{a,4}(f)\). Each forcing norm used in an assertion is assumed
finite, even for \(\varepsilon=0\). We impose no boundary condition
on \(f\). The norm \(X_a\) applies only to functions with values in
\(E\). We use the same symbol for the Hilbert space of such functions
with finite norm. All spatial norms are ordinary Sobolev norms except
for the stated order-two graph norm.

For \(s\ge0\)\allowbreak{}, \(0\le\beta<1\)\allowbreak{}, and a matrix \(T\) on indices \(z=(k,\ell,n)\)\allowbreak{}, define

\begin{equation*}
\fitmath[0pt]{|T|_{s,\beta}=\max_{\sigma\in\{0,2\}} \max\left\{ \sup_z\sum_{z'}w_{zz'}^{s,\beta,\sigma}|T_{zz'}|, \sup_{z'}\sum_z w_{zz'}^{s,\beta,\sigma}|T_{zz'}| \right\},}
\end{equation*}
where

\begin{equation*}
\fitmath[0pt]{w_{zz'}^{s,\beta,\sigma}= (1+|k-k'|_2+|\ell-\ell'|)^s(1+|n-n'|)^\beta (\mu_{\ell,n}/\mu_{\ell',n'})^\sigma.}
\end{equation*}
For a scalar potential \(V\), denote by \(T(V)\) its multiplication
matrix in the time Fourier and spatial Fourier--Bessel basis. All
estimates below also hold after compression to any set of time
indices. We retain every spatial mode.

\textbf{Joint algebra and refined multiplier estimate.} The lift identifies \(X_{a}\)\allowbreak{} isometrically with its image in \(H^a(\mathbb T^3;E)\)\allowbreak{}. For \(a\ge2\)\allowbreak{}, the space \(X_{a}\)\allowbreak{} is a Banach algebra and

\begin{equation*}
\fitmath[50pt]{X_a(uv)\le C_a\bigl(X_a(u)X_2(v)+X_2(u)X_a(v)\bigr).}
\tag{1}
\end{equation*}
For \(r=2,4,6\) the same estimate holds with \(B_{b,r}\)
in place of \(X_b\). We give the corresponding estimates for
squares, cubes and their differences in the proof.
For every integer \(s\ge0\),

\begin{equation*}
\fitmath[50pt]{|T(V)|_{s,\beta}\le C_{s,\beta}B_{s+4,6}(V)}
\tag{2}
\end{equation*}
whenever the right side is finite and \(V=\partial_\nu V=0\)\allowbreak{} on the boundary. The traces here are ordinary traces, defined by the resulting continuous \(C^4(\overline D)\)\allowbreak{} representatives.

\textbf{A single Galerkin solution.} Fix \(W,R<\infty\)\allowbreak{}, \(W,R\ge0\)\allowbreak{}, an integer \(s\ge0\)\allowbreak{}, \(\omega\in\mathbb R^2\)\allowbreak{} with \( |\omega|_2\le W\)\allowbreak{}, a real scalar \(\varepsilon\)\allowbreak{}, and an integer \(N\ge0\)\allowbreak{}. Let \(\Pi_N\)\allowbreak{} be the orthogonal time projection onto \(\{|k|_\infty\le N\}\)\allowbreak{}. Suppose a real \(U_N=\Pi_NU_N\)\allowbreak{} satisfies, as an equality of distributions,

\begin{equation*}
\fitmath[50pt]{AU_N=\varepsilon\Pi_N f-(\omega\cdot\partial_\varphi)^2U_N-\Pi_N(U_N^3), \qquad U_N(\varphi,\cdot)\in E,}
\tag{3}
\end{equation*}
and suppose \(X_{s+8}(U_N)+|\varepsilon|F_{s+6}<\infty\)\allowbreak{}. Define

\begin{equation*}
\fitmath[0pt]{L_N=X_6(U_N)+|\varepsilon|F_4,\qquad H_{N,s}=X_{s+8}(U_N)+|\varepsilon|F_{s+6}.}
\end{equation*}
If \(L_N\le R\)\allowbreak{}, then, uniformly in \(N\),

\begin{equation*}
\fitmath[50pt]{B_{a,6}(U_N)\le C_{a,R,W} \bigl(X_{a+4}(U_N)+|\varepsilon|F_{a+2}\bigr) \quad (2\le a\le s+4),}
\tag{4}
\end{equation*}
and

\begin{equation*}
\fitmath[50pt]{|T(3U_N^2)|_{s,\beta}\le C_{s,\beta,R,W}\,L_N H_{N,s}.}
\tag{5}
\end{equation*}
Estimate (4) holds for real \(a\ge2\) in the indicated range
whenever the right hand side is finite. The order in (5) is \(s+8\).
We require no smallness of \(H_{N,s}\). In particular we do not use
the estimate \(\|\Pi_Nu\|_{a+q}\lesssim N^q\|u\|_a\), which would
also require a cutoff in the angular index. At \(s=0\) smallness
of the matrix moment requires a bound on the product in (5).

\textbf{Two solutions at different cutoffs.}
Let \(0\le M<N\) be integers, and suppose \(U_N,U_M\) satisfy (3)
with their respective cutoffs at the same \(\omega,\varepsilon,f\).
Assume \(X_{s+8}(U_N)+X_{s+8}(U_M)+F_{s+6}<\infty\) and put

\begin{equation*}
\fitmath[0pt]{h=U_N-U_M,\qquad Q=(\Pi_N-\Pi_M)(\varepsilon f-U_M^3),}
\end{equation*}

\begin{equation*}
\fitmath[0pt]{L=X_6(U_N)+X_6(U_M)+|\varepsilon|F_4\le R,\qquad H_s=X_{s+8}(U_N)+X_{s+8}(U_M)+|\varepsilon|F_{s+6},}
\end{equation*}

\begin{equation*}
\fitmath[0pt]{d=X_6(h)+B_{4,4}(Q),\qquad D_s=X_{s+8}(h)+B_{s+6,4}(Q).}
\end{equation*}
The norms of \(Q\) displayed here are finite under these hypotheses. Then

\begin{equation*}
\fitmath[50pt]{|T(3U_N^2-3U_M^2)|_{s,\beta} \le C_{s,\beta,R,W}\bigl(LD_s+H_s d\bigr).}
\tag{6}
\end{equation*}
For every \(p\ge0\)\allowbreak{}, every real \(a\ge2\)\allowbreak{}, and every additional finite norm on the right,

\begin{equation*}
\fitmath[50pt]{B_{a,4}(Q)\le C_{a,p,R,W}(1+M^2)^{-p/2} \bigl(|\varepsilon|F_{a+p}+L^2X_{a+p+2}(U_M)\bigr).}
\tag{7}
\end{equation*}
In (6) the small factors come from the difference \(h\) and the
forcing \(Q\) on the new modes. The growth of the high norms is
estimated in Appendix~\ref{app:fact01}.

For nonintegral \(s\ge0\) we can replace \(s\) by \(\lceil s\rceil\)
on the right by monotonicity of the weights. This costs at most
nine joint derivatives.

We use the estimates for the radial sums in
\hyperref[app:fact14]{Appendix~N} and the description of the
Dirichlet domain in \hyperref[app:fact07]{Appendix~G}.

\subsection*{Proof}\phantomsection\addcontentsline{toc}{subsection}{Proof}

\subsubsection*{1. Products and the rotational lift}
By \hyperref[app:fact07]{Appendix~G},
\(D(-\Delta_D)=D(A)=H^2(D)\cap H_0^1(D)\).
The spectrum of \(A=1-\Delta_D\) is bounded below by one,
so \(D(A)\) with norm \(\|Av\|_2\) is a Hilbert space.
The identity from \(H^2(D)\cap H_0^1(D)\) with its \(H^2\) norm
onto this space is a bounded bijection. The bounded inverse
theorem gives equivalence of the two norms.

Here is a concrete extension construction sufficient for all ordinary spatial norms in this proof. Choose real numbers \(c_1,\ldots,c_7\)\allowbreak{} solving

\begin{equation*}
\fitmath[0pt]{\sum_{j=1}^7 c_j(-j)^q=1\quad(0\le q\le6).}
\end{equation*}
The coefficient matrix is a Vandermonde matrix on seven distinct numbers, so it is invertible. For \((1<r<1+1/28)\)\allowbreak{}, extend a smooth function \(v\)\allowbreak{} on the disk by

\begin{equation*}
\fitmath[0pt]{(Ev)(r,\theta)=\chi(r)\sum_{j=1}^7 c_jv(1-j(r-1),\theta),}
\end{equation*}
where \(\chi=1\)\allowbreak{} near \(r=1\)\allowbreak{} and is zero in a neighborhood of \(1+1/28\). Inside the disk set \(Ev=v\)\allowbreak{}, and set it to zero outside this enlarged disk. All reflected radii are at least (3/4). The matching equations make the normal derivatives through order six agree at \(r=1\)\allowbreak{}; tangential derivatives of these equalities match as well. On the annulus, polar and Cartesian derivatives of a fixed order have bounded changes of coordinates. The chain rule, change of radial variable, and the matching traces show

\begin{equation*}
\fitmath[50pt]{\|Ev\|_{H^r(\mathbb R^2)}\le C_r\|v\|_{H^r(D)}\quad(0\le r\le6).}
\tag{8}
\end{equation*}
For weak Sobolev functions the construction follows by density. One density construction on this disk first replaces \(v(x)\)\allowbreak{} by \(v((1-\delta)x)\)\allowbreak{}, which is defined on a larger disk, and then mollifies with radius smaller than that enlargement; dilation continuity and translation continuity in \(L^{2}\)\allowbreak{}, applied to each weak derivative, give convergence in \(H^{r}(D)\)\allowbreak{}. Matching the derivatives through order (r-1) prevents boundary \(\delta\)\allowbreak{} distributions in the derivatives of the extension of orders at most \(r\). Thus (8) holds on the stated Sobolev spaces.

For \(r\ge2\)\allowbreak{}, \(r\le6\)\allowbreak{}, the Fourier inequality

\begin{equation*}
\fitmath[0pt]{\langle\xi\rangle^r\le C_r (\langle\eta\rangle^r+\langle\xi-\eta\rangle^r)}
\end{equation*}
and convolution \(L^2*L^1\to L^2\)\allowbreak{} imply

\begin{equation*}
\fitmath[0pt]{\|vw\|_{H^r(\mathbb R^2)}\le C_r (\|v\|_{H^r}\|\widehat w\|_1+\|\widehat v\|_1\|w\|_{H^r}).}
\end{equation*}
Here \(\|\widehat v\|_1\le(\int_{\mathbb R^2}\langle\xi\rangle^{-4}d\xi)^{1/2}\|v\|_{H^2}\)\allowbreak{}, with a finite integral. Apply this to the extensions and restrict the product to \(D\). In particular \(H^{r}(D)\)\allowbreak{} is a Banach algebra for each of the fixed \(r=2,4,6\)\allowbreak{}. The same Fourier estimate proves \(H^2(D)\hookrightarrow C^0(\overline D)\)\allowbreak{} and \(H^6(D)\hookrightarrow C^4(\overline D)\)\allowbreak{}: for a derivative of order \(j\le4\)\allowbreak{}, the relevant Cauchy--Schwarz integral is \(\int |\xi|^{2j}\langle\xi\rangle^{-12}d\xi<\infty\)\allowbreak{}. The inverse Fourier transforms of these integrable transforms are continuous. If \(v,w\in E\)\allowbreak{}, the product has zero boundary trace and belongs to \(H^2\cap H_0^1\)\allowbreak{}. The graph norm equivalence therefore gives \(\|vw\|_E\le C\|v\|_E\|w\|_E\)\allowbreak{}.

Rotations are unitary on \(L^{2}(D)\)\allowbreak{}, on the stated tensor norms \(H^{r}(D)\)\allowbreak{}, and on \(E\). They preserve the zero Dirichlet trace and commute with \(A\), as can first be checked on smooth functions and then on the graph domain by closedness. Since

\begin{equation*}
\fitmath[0pt]{e_{\ell,n}(R_\theta x)=e^{i\ell\theta}e_{\ell,n}(x),}
\end{equation*}
Parseval on \(\mathbb T^3\)\allowbreak{}, using the orthogonal graph eigenbasis in \(E\), gives exactly

\begin{equation*}
\fitmath[50pt]{\|\mathcal Lu\|_{H^a(\mathbb T^3;E)}^2=X_a(u)^2.}
\tag{9}
\end{equation*}
Consequently \(B_{a,2}(u)\asymp X_a(u)\)\allowbreak{}, with constants independent of \(a\) and of any cutoff. The map in (9) has closed image, since its domain is the complete weighted coefficient space. Multiplication stays in that image because \(\mathcal L(uv)=(\mathcal Lu)(\mathcal Lv)\)\allowbreak{}. Differentiation in the added angle is the realization of \(\Omega\)\allowbreak{}: \(\partial_\theta\mathcal Lu=\mathcal L(\Omega u)\)\allowbreak{} in distributions and hence at every available Sobolev order.

Let \(B\) be one of the Banach algebras \(E,H^2(D),H^4(D),H^6(D)\).
For \(a\ge2\) the Fourier expansion on \(\mathbb T^3\) gives

\begin{equation*}
\fitmath[50pt]{\|vw\|_{H^a(\mathbb T^3;B)}\le C_a \bigl(\|v\|_{H^a(B)}\|w\|_{H^2(B)} +\|v\|_{H^2(B)}\|w\|_{H^a(B)}\bigr).}
\tag{10}
\end{equation*}
For completeness, the coefficient norm of a product is bounded by the scalar convolution of the coefficient norms, times the multiplication constant of \(B\). Distribute the weight \(\langle b\rangle^a\)\allowbreak{} to either of the two convolution indices, apply \(\ell^2*\ell^1\to\ell^2\)\allowbreak{}, and use \(\sum_{b\in\mathbb Z^3}\|v_b\|_B\le(\sum_b\langle b\rangle^{-4})^{1/2}\|v\|_{H^2(B)}\)\allowbreak{}. The latter sum is finite in dimension three. Approximation by torus Fourier polynomials proves (10) for all elements of the spaces. This proves (1) and its \(B_{a,r}\)\allowbreak{} versions.

We will use the following explicit polynomial Moser consequences of (10). If \(Z_a\)\allowbreak{} denotes any one of the corresponding scales, then

\begin{equation*}
\fitmath[50pt]{Z_a(u^2)\le C_a Z_2(u)Z_a(u),\qquad Z_a(u^3)\le C_a Z_2(u)^2Z_a(u).}
\tag{11}
\end{equation*}
If \((h=u-v)\)\allowbreak{}, \((P_{a}=Z_{a}(u)+Z_{a}(v))\)\allowbreak{}, then factoring \((u^{3}-v^{3}=h(u^{2}+uv+v^{2}))\)\allowbreak{} and applying (10) twice yields

\begin{equation*}
\fitmath[50pt]{Z_a(u^3-v^3)\le C_a\bigl(P_2^2Z_a(h)+P_2P_aZ_2(h)\bigr).}
\tag{12}
\end{equation*}
Applying (10) to \(u^2-v^2=h(u+v)\) gives the corresponding
bound \(C_a(P_2Z_a(h)+P_aZ_2(h))\).

The time projection \(\Pi_N\)\allowbreak{} commutes with the lift, with \(A\), and with \(\Omega\)\allowbreak{}. It is a contraction in every \(X_{a}\)\allowbreak{} and \(B_{a,r}\)\allowbreak{}, since it removes a subset of time Fourier coefficients in the defining Hilbert norms. All these statements are uniform in \(N\). This does not say that \(\Pi_N\)\allowbreak{} gains joint angular regularity.

\subsubsection*{2. Green's identity and summation of the matrix elements}
We derive the refined estimate needed here. The statement in \hyperref[app:fact14]{Appendix~N} does not state this refined estimate, but its proof gives both the elementary spacing/index estimates and the radial summation mechanism used below.

For \(W\in C^4(\overline D)\)\allowbreak{} with \(W=\partial_\nu W=0\)\allowbreak{}, set

\begin{equation*}
\fitmath[0pt]{B_W=[-\Delta,W]=-(\Delta W)-2\nabla W\cdot\nabla,}
\end{equation*}

\begin{equation*}
\fitmath[0pt]{C_W=[-\Delta,B_W]=(\Delta^2W) +4\sum_i(\partial_i\Delta W)\partial_i +4\sum_{i,j}(\partial_{ij}W)\partial_{ij}.}
\end{equation*}
For a Dirichlet eigenfunction \(e_{b}\)\allowbreak{}, both \(We_{b}\)\allowbreak{} and \(B_W e_b\) lie in \(H^2\cap H_0^1\)\allowbreak{}: the second boundary trace is \((B_We_b)|_{\partial D}=-2\partial_\nu W\partial_\nu e_b=0\)\allowbreak{}. Two Green identities therefore give

\begin{equation*}
\fitmath[0pt]{(\lambda_a^2-\lambda_b^2)^2 W_{ab}=\langle e_a,C_We_b\rangle.}
\end{equation*}
The graph-domain estimate, or the explicit convex-disk integration by parts in \hyperref[app:fact14]{Appendix~N}, bounds the right side by \(C\|W\|_{C^4}(1+\lambda_b^2)\)\allowbreak{}. Interchanging \(a,b\) and conjugating \(W\) gives the numerator \(1+\lambda_a^2\)\allowbreak{} as well. The zeroth bound is \(|W_{ab}|\le\|W\|_\infty\)\allowbreak{}. Hence, with the kernel \(K\) defined by

\begin{equation*}
\fitmath[0pt]{K(x,y)=\min\left(1,\frac{\min(1+x^2,1+y^2)}{(x^2-y^2)^2}\right) \quad(x\ne y),\qquad K(x,x)=1,}
\end{equation*}
we obtain

\begin{equation*}
\fitmath[50pt]{|W_{ab}|\le C\|W\|_{C^4}K(\lambda_a,\lambda_b).}
\tag{13}
\end{equation*}
For an integer \(J\ge0\)\allowbreak{}, suppose \(\Omega^jV\in C^4(\overline D)\)\allowbreak{}, \(0\le j\le J\)\allowbreak{}, and \(V\) has the two zero boundary traces. Rotations preserve both traces, so every \(\Omega^jV\)\allowbreak{} has them. Integrating the divergence-free tangential vector field \(\Omega\)\allowbreak{} by parts gives \((\Omega^jV)_{ab}=i^j(\ell-\ell')^jV_{ab}\)\allowbreak{}. Use (13) with \(j=J\)\allowbreak{} when \(\ell\ne\ell'\)\allowbreak{}, and with \(j=0\)\allowbreak{} otherwise. Because a nonzero angular difference is an integer,

\begin{equation*}
\fitmath[50pt]{|V_{ab}|\le C_J(1+|\ell-\ell'|)^{-J} \max_{0\le j\le J}\|\Omega^jV\|_{C^4}K(\lambda_a,\lambda_b).}
\tag{14}
\end{equation*}
Only four Cartesian derivatives of the angular derivatives occur here.

We recall exactly the uniform radial argument from the preceding proposition. Its elementary Bessel recurrence and Sturm calculation give spacing \(\lambda_{\ell,n+1}-\lambda_{\ell,n}\ge c_0=2\pi/\sqrt5\)\allowbreak{}, \(\lambda_{\ell,n}>1\)\allowbreak{}, and

\begin{equation*}
\fitmath[0pt]{|n-n'|\le |\ell-\ell'|+c_0^{-1}|\lambda_{\ell,n}-\lambda_{\ell',n'}|.}
\end{equation*}
For \(p=|\sigma|\)\allowbreak{}, \(\beta<1\)\allowbreak{}, \(p+\beta<3\)\allowbreak{}, and any \(c_{0}\)\allowbreak{}-separated sequence \((y_{j}>1)\)\allowbreak{}, its proof gives uniformly in \((x>1)\)\allowbreak{}

\begin{equation*}
\fitmath[0pt]{\sum_j(1+|x-y_j|)^\beta\max(x/y_j,y_j/x)^pK(x,y_j)\le C_{p,\beta}.}
\end{equation*}
For \(x/2\le y_j\le 2x\) the sum is bounded by a constant times
\(\sum_{h\ge0}(1+h)^{\beta-2}\). In the two remaining ranges we use
\[
 \begin{aligned}
 x^{2-p}\sum_{y_j>2x}y_j^{p+\beta-4}&\le Cx^{\beta-1},\\
 x^{p+\beta-4}\sum_{1<y_j<x/2}y_j^{2-p}&\le Cx^{\beta-1}.
 \end{aligned}
\]
Uniform occupancy of unit intervals follows from the spacing. The ratio of the \(\mu\)\allowbreak{}'s is bounded by \(2^{p/2}\max(x/y,y/x)^p\)\allowbreak{}. Combining this with (14), the radial index bound, and the angular sum proves

\begin{equation*}
\fitmath[50pt]{\|T(V)\|_{r,\beta,\sigma}^{\rm spatial} \le C\max_{j\le J}\|\Omega^jV\|_{C^4} \quad\text{if } J>r+\beta+1.}
\tag{15}
\end{equation*}
The symmetric radial majorant handles both row and column sums. It applies for \(\sigma=0,2\)\allowbreak{} and all \(0\le\beta<1\)\allowbreak{}. Equal eigenvalues, including the signs of an angular label, use \((K(x,x)=1)\)\allowbreak{}.

Let \(V_{q}\)\allowbreak{} be the time Fourier coefficients of \(V\), and fix an integer \(s\ge0\)\allowbreak{}. The base weight obeys

\begin{equation*}
\fitmath[0pt]{(1+|q|+|\ell-\ell'|)^s\le C_s\bigl((1+|q|)^s+(1+|\ell-\ell'|)^s\bigr).}
\end{equation*}
In the first summand apply (15) with \((r=0,J=2)\)\allowbreak{}; in the second apply it with \((r=s,J=s+2)\)\allowbreak{}. Both applications are valid because \(\beta<1\)\allowbreak{}. Summing the nonnegative row or column bounds in \(q\) gives

\begin{equation*}
\fitmath[50pt]{|T(V)|_{s,\beta}\le C_{s,\beta}\left[ \sum_q\langle q\rangle^s\sum_{j=0}^2\|\Omega^jV_q\|_{H^6} +\sum_q\sum_{j=0}^{s+2}\|\Omega^jV_q\|_{H^6}\right].}
\tag{16}
\end{equation*}
We used the proved embedding \(H^6\hookrightarrow C^4\)\allowbreak{}. Cauchy--Schwarz in \(q\in\mathbb Z^2\)\allowbreak{}, with the finite sum \(\sum_q\langle q\rangle^{-4}\)\allowbreak{}, bounds the squares of the two bracketed quantities by constants times, respectively,

\begin{equation*}
\fitmath[50pt]{\sum_q\langle q\rangle^{2s+4}\sum_{j=0}^2\|\Omega^jV_q\|_{H^6}^2, \qquad \sum_q\langle q\rangle^4\sum_{j=0}^{s+2}\|\Omega^jV_q\|_{H^6}^2.}
\tag{17}
\end{equation*}
The apparent evaluation at rotation angle zero loses no derivative. Indeed rotations are unitary on the chosen \(H^{6}\)\allowbreak{} norm, so \(\|\Omega^jV_q\|_{H^6}^2=\int_{\mathbb T}\|\partial_\theta^j\mathcal LV_q(\theta)\|_{H^6}^2d\theta\)\allowbreak{}. Parseval in \(\theta\)\allowbreak{} now bounds each expression in (17) by \(C_s B_{s+4,6}(V)^2\)\allowbreak{}: the respective total orders are \(((s+2)+2=s+4)\)\allowbreak{} and \((2+(s+2)=s+4)\)\allowbreak{}. This proves (2). To justify the argument at precisely the stated regularity, average \(V(\varphi-\psi,R_\eta x)\)\allowbreak{} against smooth approximate identities in \(\psi\in\mathbb T^2\)\allowbreak{} and \(\eta\in\mathbb T\)\allowbreak{}. These averages are again functions on \(\mathbb T^2\times D\)\allowbreak{} whose lifts converge to \(\mathcal LV\)\allowbreak{} in \(H^{s+4}(\mathbb T^3;H^6(D))\)\allowbreak{}. Each average is smooth in the time and rotation variables and retains both zero boundary traces, because rotations preserve the circle and its outward normal. For each average the argument above uses only \(C^{4}\)\allowbreak{} Cartesian regularity, given by \(H^{6}\)\allowbreak{}, and is therefore applicable without any spatial smoothing. The estimates have constants independent of the averaging parameter. Each fixed matrix entry converges, since the averaged potentials converge in \(L^{2}\)\allowbreak{} and the fixed basis functions are smooth and bounded. Fatou on each nonnegative weighted row and column sum, followed by taking the suprema, proves (2) for \(V\). No spatial eigenfunction truncation or high Dirichlet spectral compatibility is used.

\subsubsection*{3. The Dirichlet estimate on the disk}
We prove the following Dirichlet estimate for each integer \(m\ge0\).

\begin{equation*}
\fitmath[50pt]{g\in H^m(D),\quad v=A^{-1}g \quad\Longrightarrow\quad v\in H^{m+2}(D)\cap H_0^1(D),\qquad \|v\|_{H^{m+2}}\le C_m\|g\|_{H^m}.}
\tag{18}
\end{equation*}
Only \((m=2,4)\)\allowbreak{} will be needed. The spectral realization of \(A\) is positive, and \(A^{-1}:L^2\to E\)\allowbreak{} is bounded. The domain identity and graph equivalence in Section 1 thus give the \((m=0)\)\allowbreak{} bound. Also the energy identity gives \(\|v\|_2^2+\|\nabla v\|_2^2=\operatorname{Re}\langle g,v\rangle\)\allowbreak{}, so \(\|v\|_2\le\|g\|_2\)\allowbreak{}; the homogeneous zero-Dirichlet kernel is zero. This explains why no residual \(L^{2}\)\allowbreak{} term is needed in (18).

Rotations commute with \(A^{-1}\)\allowbreak{}. For \(j\le m\)\allowbreak{}, differentiating the rotation group in \(L^{2}\)\allowbreak{}, or first using angular convolution and taking limits, yields

\begin{equation*}
\fitmath[50pt]{\Omega^jv=A^{-1}\Omega^jg,\qquad \|\Omega^jv\|_{H^2}\le C_m\|g\|_{H^m}.}
\tag{19}
\end{equation*}
The second inequality follows since \(\Omega^j\)\allowbreak{} is an order-\(j\) differential operator with bounded smooth coefficients on the disk. This differentiation does not presuppose ordinary derivatives of \(v\) beyond order two: apply the bounded map \(A^{-1}:L^2\to H^2\)\allowbreak{} to the differentiable orbit of \(g\). It constructs the distributional angular derivatives of \(v\) in \(H^{2}\)\allowbreak{}.

On the annulus \((1/2<r<1)\)\allowbreak{}, polar coordinate derivatives and Cartesian Sobolev norms are equivalent with uniform fixed-order constants. The equation reads

\begin{equation*}
\fitmath[50pt]{v_{rr}=v-r^{-1}v_r-r^{-2}v_{\theta\theta}-g.}
\tag{20}
\end{equation*}
Equation (19) controls every derivative \(\partial_r^p\partial_\theta^qv\)\allowbreak{} with \(p\le2\)\allowbreak{} and \(p+q\le m+2\)\allowbreak{}: take at most \(m\) angular derivatives in (19), and use the remaining at most two derivatives in its \(H^{2}\)\allowbreak{} norm. Inductively suppose all derivatives of total order at most \(m+2\) with fewer than \(p\) normal derivatives have been controlled, where \(p\ge3\)\allowbreak{}. Apply \(\partial_r^{p-2}\partial_\theta^q\)\allowbreak{} to (20), for \(p+q\le m+2\)\allowbreak{}. The differentiated \(g\) has total order at most \(m\). Each term involving \(v\) has fewer than \(p\) normal derivatives and total order at most \(m+2\), including the term with \(p-2\) normal and \(q+2\) angular derivatives. Derivatives of the coefficients are bounded on this annulus. This proves all the desired derivatives in \(L^{2}\)\allowbreak{}, with bound \(C_m\|g\|_{H^m}\)\allowbreak{}. The argument is a distributional induction and thus also proves their existence; no unestablished smoothness is assumed.

Choose a smooth compactly supported disk cutoff \(\zeta\)\allowbreak{} equal to one on \(\{r\le2/3\}\)\allowbreak{}, zero on \(\{r\ge3/4\}\)\allowbreak{}, whose differentiated support lies in the annulus just treated. Extend \(w=\zeta v\)\allowbreak{} by zero to \(\mathbb R^2\)\allowbreak{}. Its distributional equation is

\begin{equation*}
\fitmath[0pt]{(1-\Delta)w=\zeta g-2\nabla\zeta\cdot\nabla v-(\Delta\zeta)v=:G.}
\end{equation*}
The first term has a bounded \(H^m(\mathbb R^2)\)\allowbreak{} norm because it is supported away from the disk boundary. The last two have that bound by the annular derivative estimates. Fourier transformation gives \(\widehat w=(1+|\xi|^2)^{-1}\widehat G\)\allowbreak{}, hence \(\|w\|_{H^{m+2}(\mathbb R^2)}\le C_m\|g\|_{H^m(D)}\)\allowbreak{}. Combine this interior estimate with the annular one to obtain (18).

Because \(A^{-1}\)\allowbreak{} is a fixed bounded linear operator from \(H^{m}(D)\)\allowbreak{} to \(H^{m+2}(D)\)\allowbreak{}, applying it to each torus Fourier coefficient proves

\begin{equation*}
\fitmath[50pt]{\|A^{-1}G\|_{H^a(\mathbb T^3;H^{m+2})} \le C_m\|G\|_{H^a(\mathbb T^3;H^m)}}
\tag{21}
\end{equation*}
for every real \(a\ge0\)\allowbreak{}. On lifted functions the result is again a lift, since \(A^{-1}\)\allowbreak{} commutes with rotations. This is the ordinary elliptic estimate needed for the actual Galerkin equation; it asserts only the zero trace of the solution, with no condition on the trace of \(g\).

Suppose \(v,g\) are functions on \(\mathbb T^2\times D\)\allowbreak{}, \(X_0(v)<\infty\)\allowbreak{}, \(Av=g\)\allowbreak{} in distributions, and \(\mathcal Lg\in H^a(\mathbb T^3;H^m(D))\)\allowbreak{}. Lift the equality using the commutation of \(A\) with rotations. At every torus Fourier index \(b\in\mathbb Z^3\)\allowbreak{}, let (\(v_{b}\)\allowbreak{},\(g_{b}\)\allowbreak{}) be the coefficients of \(\mathcal Lv,\mathcal Lg\)\allowbreak{}. Then \(v_b\in E\)\allowbreak{}, since \(\mathcal Lv\in L^2(\mathbb T^3;E)\)\allowbreak{}, and \(Av_{b}=g_{b}\)\allowbreak{} in spatial distributions. Both sides represent \(L^{2}\)\allowbreak{} functions, and \(v_b-A^{-1}g_b\in E\)\allowbreak{} solves the homogeneous equation. Its energy identity gives \(v_{b}=A^{-1}g_{b}\)\allowbreak{}. Thus \(\mathcal Lv=A^{-1}\mathcal Lg\)\allowbreak{}, and (21) supplies the asserted higher norm of the given solution. This argument uses no trace condition on \(g_{b}\)\allowbreak{}.

\subsubsection*{4. Regularity of a Galerkin solution}
Fix the solution \((U=U_{N})\)\allowbreak{} in the statement, and write \(L_*=X_6(U)+|\varepsilon|F_4\le R\)\allowbreak{}. All estimates in this section concern this same solution. For any \(b\ge0\)\allowbreak{} and any available spatial order \(r\), the time Fourier multiplier obeys

\begin{equation*}
\fitmath[50pt]{B_{b,r}((\omega\cdot\partial_\varphi)^2v) \le W^2 B_{b+2,r}(v).}
\tag{22}
\end{equation*}
Indeed on the lifted Fourier index \((k,j)\in\mathbb Z^2\times\mathbb Z\)\allowbreak{}, its absolute value is \((\omega\cdot k)^2\le W^2|k|_2^2\le W^2\langle(k,j)\rangle^2\)\allowbreak{}. The same assertion holds with \(X\) in place of \(B\). This uses the joint Sobolev weight itself, independently of the cutoff.

For \(b\ge2\)\allowbreak{} with the indicated norms finite, the right side of (3) belongs to \(H^b(\mathbb T^3;H^2(D))\)\allowbreak{} after lifting. Its three terms have bounds

\begin{equation*}
\fitmath[0pt]{|\varepsilon|B_{b,2}(f)\le |\varepsilon|F_b, \qquad W^2B_{b+2,2}(U)\le C W^2X_{b+2}(U),}
\end{equation*}

\begin{equation*}
\fitmath[0pt]{B_{b,2}(\Pi_NU^3)\le C_bX_2(U)^2X_b(U).}
\end{equation*}
The last inequality uses (11), the graph equivalence, and contraction of \(\Pi_N\)\allowbreak{}. Applying (21) with \((m=2)\)\allowbreak{} gives the first lift

\begin{equation*}
\fitmath[50pt]{B_{b,4}(U) \le C_b\bigl(|\varepsilon|F_b+W^2X_{b+2}(U) +X_2(U)^2X_b(U)\bigr) \le C_{b,R,W}\bigl(X_{b+2}(U)+|\varepsilon|F_b\bigr).}
\tag{23}
\end{equation*}
This application also proves the asserted membership in the higher space. To justify it for the given distributional solution, (3) identifies \(AU\) with the displayed \(H^{b}(H^{2})\)\allowbreak{} function. On every time/rotation Fourier coefficient, the zero-Dirichlet inverse of \(A\) is unique. Thus the given \(U\) equals the inverse furnished by (21); no extra regularity of \(U\) is assumed before this step.

In particular, taking \((b=2)\)\allowbreak{} gives the low estimate

\begin{equation*}
\fitmath[50pt]{B_{2,4}(U)\le C_{R,W}L_*.}
\tag{24}
\end{equation*}
For a real \(a\ge2\)\allowbreak{}, (23) at \((b=a+2)\)\allowbreak{} first supplies \(B_{a+2,4}(U)\)\allowbreak{}; its right side requires only \(X_{a+4}(U)+|\varepsilon|F_{a+2}\)\allowbreak{}. At this point all three terms of (3) are in the lifted \(H^{a}(H^{4})\)\allowbreak{} space. Specifically, (22), (11), and (24) give

\begin{equation*}
\fitmath[0pt]{B_{a,4}((\omega\cdot\partial_\varphi)^2U) \le W^2 B_{a+2,4}(U),\qquad B_{a,4}(\Pi_NU^3)\le C_a B_{2,4}(U)^2 B_{a,4}(U).}
\end{equation*}
Apply (21) with \((m=4)\)\allowbreak{}, and then (23) at \((b=a+2,a)\)\allowbreak{}. By monotonicity of the Sobolev weights and \(L_*\le R\)\allowbreak{}, this yields

\begin{equation*}
\fitmath[50pt]{\begin{aligned}
 B_{a,6}(U)
 &\le C_a\bigl(|\varepsilon|F_a+W^2 B_{a+2,4}(U)
                         +B_{2,4}(U)^2B_{a,4}(U)\bigr)\\
 &\le C_{a,R,W}\bigl(X_{a+4}(U)+|\varepsilon|F_{a+2}\bigr).
\end{aligned}}
\tag{25}
\end{equation*}
The inverse uniqueness argument used in (23) also applies to this second lift. This proves (4) throughout its stated range. The special case \((a=2)\)\allowbreak{} is

\begin{equation*}
\fitmath[50pt]{B_{2,6}(U)\le C_{R,W}L_*.}
\tag{26}
\end{equation*}
Every high norm in (23) and (25) occurs linearly. The constants absorb powers of \(R\) from low norms, without imposing smallness of any high norm.

The embedding \(H^2(\mathbb T^3;H^6(D))\hookrightarrow C^0(\mathbb T^3;C^4(\overline D))\)\allowbreak{} follows from the absolutely summable torus coefficients used in (10) and the spatial embedding proved in Section 1. Therefore \(U\) has the ordinary boundary representatives needed below. Its original zero Dirichlet trace remains zero after the two lifts. Consequently \((V=3U^{2})\)\allowbreak{} satisfies

\begin{equation*}
\fitmath[0pt]{V|_{\partial D}=0,\qquad (\partial_\nu V)|_{\partial D}=(6U\partial_\nu U)|_{\partial D}=0.}
\end{equation*}
Using (11) at \((a=s+4)\)\allowbreak{}, followed by (25)--(26), gives

\begin{equation*}
\fitmath[50pt]{B_{s+4,6}(3U^2) \le C_s B_{2,6}(U)B_{s+4,6}(U) \le C_{s,R,W}L_*\bigl(X_{s+8}(U)+|\varepsilon|F_{s+6}\bigr).}
\tag{27}
\end{equation*}
The refined multiplier bound (2) now gives (5). If a time compression is taken, each of its nonnegative weighted row and column sums is a subsum of the uncompressed one, so the same bound holds. No step uses a higher power domain of the Dirichlet Laplacian, an inverse bound depending on \(N\), or a bound replacing a high time norm by \(N\) times a lower one.

\subsubsection*{5. The difference of two Galerkin solutions}
Let \((u=U_{N})\)\allowbreak{}, \((v=U_{M})\)\allowbreak{}, and \((h=u-v)\)\allowbreak{}, with the common data and \((M<N)\)\allowbreak{} from the statement. Subtracting their distributional equations gives exactly

\begin{equation*}
\fitmath[50pt]{Ah=-(\omega\cdot\partial_\varphi)^2h -\Pi_N(u^3-v^3)+Q, \qquad Q=(\Pi_N-\Pi_M)(\varepsilon f-v^3).}
\tag{28}
\end{equation*}
In particular the cubic in \(Q\) is that of \(v\), not that of an independent extension of a correction. The difference \(h\) has zero Dirichlet trace. Although both solutions are supported in the \(N\) time box, that support will not be used to estimate any derivative.

The required ordinary norms of \(Q\) follow from the hypotheses, before they are used in the difference estimates. Namely, (23) at \((b=s+6)\)\allowbreak{} gives \(B_{s+6,4}(v)<\infty\)\allowbreak{} from \(X_{s+8}(v)+|\varepsilon|F_{s+6}<\infty\)\allowbreak{}. Formula (11) in the \(B_{b,4}\)\allowbreak{} scale then gives \(B_{s+6,4}(v^3)<\infty\)\allowbreak{}. The projection difference \(\Pi_N-\Pi_M\)\allowbreak{} is itself an orthogonal band projection, hence a contraction in this norm. It follows that \(B_{s+6,4}(Q)<\infty\)\allowbreak{}, and monotonicity gives \(B_{4,4}(Q)<\infty\)\allowbreak{}. No independent regularity hypothesis on \(Q\) is needed.

For this proof set, for each available \(b\ge2\)\allowbreak{},

\begin{equation*}
\fitmath[0pt]{P_b=X_b(u)+X_b(v),\qquad J_b=P_{b+2}+|\varepsilon|F_b,\qquad P^{(4)}_b=B_{b,4}(u)+B_{b,4}(v).}
\end{equation*}
These are auxiliary nonnegative numbers, not norms of \(h\). Since each solution has its low quantity at most \(L\le R\)\allowbreak{}, its individual estimate (23) gives

\begin{equation*}
\fitmath[50pt]{P^{(4)}_b\le C_{b,R,W}J_b,\qquad P^{(4)}_2\le C_{R,W}L.}
\tag{29}
\end{equation*}
Here the two copies of the forcing norm are bounded by twice the one copy in \(J_{b}\)\allowbreak{}. Also \(P_2\le L\)\allowbreak{} and \(J_2\le L\)\allowbreak{}.

The first lift of (28), using (12) in the graph scale, gives

\begin{equation*}
\fitmath[50pt]{\begin{aligned}
 B_{b,4}(h)
 &\le C_b\bigl(W^2 X_{b+2}(h)+B_{b,2}(Q)
                  +P_2^2X_b(h)+P_2P_bX_2(h)\bigr)\\
 &\le C_{b,R,W}\bigl(X_{b+2}(h)+B_{b,2}(Q)
                                      +L P_b X_2(h)\bigr).
\end{aligned}}
\tag{30}
\end{equation*}
Membership is justified by (21) and the uniqueness of the zero-Dirichlet inverse, exactly for the distributional equation (28). Thus (30) does not assume any \(H^{4}\)\allowbreak{} regularity of \(h\) before this lift. At the low index, \(P_2\le L\le R\)\allowbreak{} reduces it to

\begin{equation*}
\fitmath[50pt]{B_{2,4}(h)\le C_{R,W}e, \qquad e=X_4(h)+B_{2,4}(Q).}
\tag{31}
\end{equation*}
Only norms of \(h\) and \(Q\) occur in \(e\).

Apply the polynomial difference bound (12) in the \(B_{b,4}\)\allowbreak{} scale, and use (29). For every real \(a\ge2\)\allowbreak{},

\begin{equation*}
\fitmath[50pt]{B_{a,4}(u^3-v^3) \le C_{a,R,W}\bigl(L^2B_{a,4}(h)+LJ_a B_{2,4}(h)\bigr).}
\tag{32}
\end{equation*}
For the second lift, (30) with \((b=a+2)\)\allowbreak{} first supplies \(B_{a+2,4}(h)\)\allowbreak{}. Together with (32) this makes the right side of (28) an \(H^{a}(H^{4})\)\allowbreak{} function after lifting. Consequently (21) at \((m=4)\)\allowbreak{} implies

\begin{equation*}
\fitmath[50pt]{B_{a,6}(h)\le C_{a,R,W}\bigl( B_{a+2,4}(h)+B_{a,4}(Q) +L^2B_{a,4}(h)+LJ_a B_{2,4}(h)\bigr).}
\tag{33}
\end{equation*}
The coefficient \(W^{2}\)\allowbreak{} has been absorbed in the displayed constant, which is allowed also when \((W=0)\)\allowbreak{}.

Define

\begin{equation*}
\fitmath[0pt]{K_a=P_{a+4}+|\varepsilon|F_{a+2},\qquad Z_a=X_{a+4}(h)+B_{a+2,4}(Q).}
\end{equation*}
Substitute (30) with \(b=a+2\) and \(b=a\), and (31), in (33).
Using \(B_{b,2}(Q)\le B_{b,4}(Q)\), monotonicity in \(b\) and
\(L\le R\), we bound the terms without a high norm of the
background by \(C_{a,R,W}Z_a\). The remaining terms are bounded
by a constant times

\begin{equation*}
\fitmath[0pt]{L P_{a+2}X_2(h)+L^3P_aX_2(h)+LJ_a e \le C_R L K_a e,}
\end{equation*}
because \(P_a\le P_{a+2}\le K_a\)\allowbreak{}, \(J_a\le K_a\)\allowbreak{}, and \(X_2(h)\le e\)\allowbreak{}. We have therefore proved the more precise intermediate estimate

\begin{equation*}
\fitmath[50pt]{B_{a,6}(h)\le C_{a,R,W}\bigl(Z_a+LK_a e\bigr).}
\tag{34}
\end{equation*}
The high background norm is multiplied by an actual low norm of the difference or its tail. No occurrence of \(X_{b}(h)\)\allowbreak{} was replaced by \(P_{b}\)\allowbreak{}.

At \((a=2)\)\allowbreak{}, the definitions in the statement give \((K_{2}=L)\)\allowbreak{}, \((Z_{2}=d)\)\allowbreak{}, and \(e\le d\)\allowbreak{}. Hence

\begin{equation*}
\fitmath[50pt]{B_{2,6}(h)\le C_{R,W}d.}
\tag{35}
\end{equation*}
At \((a=s+4)\)\allowbreak{}, they give \((K_{s+4}=H_{s})\)\allowbreak{}, \((Z_{s+4}=D_{s})\)\allowbreak{}, so (34) yields

\begin{equation*}
\fitmath[50pt]{B_{s+4,6}(h)\le C_{s,R,W}\bigl(D_s+LH_s d\bigr).}
\tag{36}
\end{equation*}
The single-solution bounds (25)--(26), applied separately, give

\begin{equation*}
\fitmath[50pt]{B_{2,6}(u)+B_{2,6}(v)\le C_{R,W}L, \qquad B_{s+4,6}(u)+B_{s+4,6}(v)\le C_{s,R,W}H_s.}
\tag{37}
\end{equation*}
Use the exact factorization \((3u^{2}-3v^{2}=3h(u+v))\)\allowbreak{} and the product estimate (10). Equations (35)--(37) imply

\begin{equation*}
\fitmath[50pt]{\begin{aligned}
 B_{s+4,6}(3u^2-3v^2)
 &\le C_{s,R,W}\bigl(L(D_s+LH_s d)+H_s d\bigr)\\
 &\le C_{s,R,W}\bigl(LD_s+H_s d\bigr),
\end{aligned}}
\tag{38}
\end{equation*}
where \(L^2\le R^2\)\allowbreak{} is absorbed only into the constant. Each square has both ordinary zero boundary traces by the argument following (26), so their difference does too. Apply (2) to (38) to obtain (6), including its assertion for any common time compression.

\subsubsection*{6. The contribution of the additional time modes}
Let \(g\) have finite \(B_{a+p,4}\)\allowbreak{} norm, with \(a\ge2\)\allowbreak{} and \(p\ge0\)\allowbreak{}. In the lifted Fourier representation, \(\Pi_N-\Pi_M\)\allowbreak{} retains only indices ((k,j)) with \(M<|k|_\infty\le N\)\allowbreak{}. On those indices,

\begin{equation*}
\fitmath[0pt]{\langle(k,j)\rangle^p\ge (1+M^2)^{p/2}.}
\end{equation*}
Squaring the Hilbert norm, comparing each retained weighted coefficient, and summing proves

\begin{equation*}
\fitmath[50pt]{B_{a,4}((\Pi_N-\Pi_M)g) \le (1+M^2)^{-p/2}B_{a+p,4}(g).}
\tag{39}
\end{equation*}
This is a time-tail estimate even though its right side uses joint regularity: large time index is enough for the displayed lower bound. No converse angular smoothing assertion is used. It also holds at \((M=0)\)\allowbreak{} and \((p=0)\)\allowbreak{}.

Put \(b=a+p\ge2\)\allowbreak{}. The already proved first lift (23) for \((v=U_{M})\)\allowbreak{}, and its low estimate (24), give

\begin{equation*}
\fitmath[50pt]{\begin{aligned}
 B_{b,4}(v^3)
 &\le C_b B_{2,4}(v)^2B_{b,4}(v)\\
 &\le C_{b,R,W}L^2\bigl(X_{b+2}(v)+|\varepsilon|F_b\bigr).
\end{aligned}}
\tag{40}
\end{equation*}
Thus, by \(L\le R\)\allowbreak{},

\begin{equation*}
\fitmath[50pt]{B_{b,4}(\varepsilon f-v^3) \le C_{b,R,W}\bigl(|\varepsilon|F_b+L^2X_{b+2}(v)\bigr).}
\tag{41}
\end{equation*}
Absorb the forcing term in (40) into the coefficient of
\(|\varepsilon|F_b\). Applying (39) to (41) proves (7).

For clarity, if the additional \(p\)-higher norms are finite, the two tail terms in (6) satisfy

\begin{equation*}
\fitmath[50pt]{\begin{aligned}
 d&\le X_6(h)+C_{p,R,W}(1+M^2)^{-p/2}
        \bigl(|\varepsilon|F_{4+p}+L^2X_{6+p}(v)\bigr),\\
 D_s&\le X_{s+8}(h)+C_{s,p,R,W}(1+M^2)^{-p/2}
        \bigl(|\varepsilon|F_{s+6+p}+L^2X_{s+8+p}(v)\bigr).
\end{aligned}}
\tag{42}
\end{equation*}
These formulas exhibit the actual correction norms and the genuine cutoff source separately. They do not imply decay if the displayed high norms grow faster than the tail factor.

All moment estimates have been proved for integer \(s\ge0\)\allowbreak{}. For real \(s\ge0\)\allowbreak{}, set \(t=\lceil s\rceil\)\allowbreak{}. The matrix weights are monotone in their base exponent, so \(|T|_{s,\beta}\le |T|_{t,\beta}\)\allowbreak{}. Apply the integer assertions with \(t\); since \(t+8\le s+9\)\allowbreak{}, this is the fixed loss of at most nine claimed in the statement. The lift estimates and (39)--(42) themselves hold at all indicated real indices because their proofs used the Hilbert Fourier weights directly. This completes the proof.

\section{Radial elimination on the full graph domain}\label{app:fact07}
For a fixed time frequency and angular order there is at most one
singular radial index. We eliminate all other radial indices by a
Neumann series. In doing so we keep track of the domain of the
diagonal operator.

\phantomsection\addcontentsline{toc}{subsection}{Statement}
Let \(D=\{x\in\mathbb R^2:|x|_2<1\}\)\allowbreak{} be the unit disk, \(A=-\Delta_D\)\allowbreak{} the Dirichlet Laplacian without the mass term in \(L^2(D)\)\allowbreak{}, and \(e_{\ell,n}\)\allowbreak{} its normalized complex Fourier--Bessel eigenbasis, retaining every \(\ell\in\mathbb Z\)\allowbreak{} and \(n\geq1\)\allowbreak{}. Let \(j_{m,n}\)\allowbreak{} denote the \(n\)\allowbreak{}-th positive zero of the Bessel function \(J_m\)\allowbreak{} of the first kind, for each integer \(m\geq0\)\allowbreak{}. Put

\begin{equation*}
\fitmath[0pt]{\lambda_{\ell,n}=j_{|\ell|,n},\qquad \mu_{\ell,n}=(1+\lambda_{\ell,n}^2)^{1/2},\qquad c_0=2\pi/\sqrt5.}
\end{equation*}
Let \(\mathbb N=\{1,2,\ldots\}\)\allowbreak{}, and let \(\mathcal K\)\allowbreak{} be any subset of \(\mathbb Z^2\)\allowbreak{}, including \(\mathbb Z^2\)\allowbreak{} itself or the finite time cutoff \(\mathcal K_N=\{k\in\mathbb Z^2:|k|_\infty\leq N\}\)\allowbreak{} for an integer \(N\geq0\)\allowbreak{}. All coefficient spaces below are complex Hilbert spaces, and the torus \(\mathbb T^2=(\mathbb R/(2\pi\mathbb Z))^2\)\allowbreak{} has normalized Haar measure. The ambient index set is \(\mathcal Z=\mathcal K\times\mathbb Z\times\mathbb N\)\allowbreak{}, with \textbf{no spatial truncation}. For \(z=(k,\ell,n)\)\allowbreak{}, write \(\mu_z=\mu_{\ell,n}\)\allowbreak{}, \(b_z=(k,\ell)\)\allowbreak{}, and

\begin{equation*}
\fitmath[0pt]{a_k=\omega\cdot k+\vartheta,\quad d_z=\mu_z^2-a_k^2,\quad \rho(z,z')=|k-k'|_2+|\ell-\ell'|.}
\end{equation*}
Here \(\omega\in\mathbb R^2\)\allowbreak{}, \(\vartheta\in\mathbb R\)\allowbreak{}, and \(\Omega\geq\max(1,|\omega|_2)\)\allowbreak{}. Fix \(0<\Theta\leq1\)\allowbreak{} and define diagonal orthogonal projections onto

\begin{equation*}
\fitmath[0pt]{S=\{z:|d_z|\leq\Theta\},\qquad R=\mathcal Z\setminus S.}
\end{equation*}
Fix \(0\leq\beta<1\)\allowbreak{}. For \(s\geq0\)\allowbreak{} and \(\sigma\in\{0,2\}\)\allowbreak{}, define \(\|T\|_{s,\beta,\sigma}\)\allowbreak{} as the maximum of the weighted row and column sums of \(|T_{zz'}|\)\allowbreak{}, with weight

\begin{equation*}
\fitmath[0pt]{(1+\rho(z,z'))^s(1+|n-n'|)^\beta(\mu_z/\mu_{z'})^\sigma.}
\end{equation*}
Set \(|T|_s=\max_{\sigma\in\{0,2\}}\|T\|_{s,\beta,\sigma}\)\allowbreak{}. Matrices between subsets are extended by zero when taking this norm. Let \(T\)\allowbreak{} be a bounded self-adjoint matrix on \(H_0=\ell^2(\mathcal Z)\)\allowbreak{}, with

\begin{equation*}
\fitmath[0pt]{\varepsilon_0=|T|_0<\Theta,\qquad \varepsilon_s=|T|_s<\infty}
\end{equation*}
for each exponent \(s\)\allowbreak{} used below. Smallness is assumed \textbf{only at \(s=0\)\allowbreak{}}. It is not assumed uniformly in high regularity norms.

For \(\sigma=0,2\)\allowbreak{}, let \(H_\sigma=\{u:\sum_z\mu_z^{2\sigma}|u_z|^2<\infty\}\)\allowbreak{}. Realize the diagonal operator \(\mathscr D u=(d_zu_z)\)\allowbreak{} on its maximal closed domain

\begin{equation*}
\fitmath[0pt]{\mathcal D_\sigma=\{u\in H_\sigma:(d_zu_z)_z\in H_\sigma\}.}
\end{equation*}
Set \(\mathscr H=\mathscr D+T\)\allowbreak{}, with domain \(\mathcal D_0\)\allowbreak{} on \(H_0\)\allowbreak{}, and likewise use \(\mathcal D_2\)\allowbreak{} for its closed realization on \(H_2\)\allowbreak{}.

For a subset \(J\subset\mathcal Z\)\allowbreak{}, \(P_J\)\allowbreak{} is its diagonal coordinate projection, \(H_{\sigma,J}=P_JH_\sigma\)\allowbreak{}, and \(T_{IJ}=P_ITP_J\)\allowbreak{}; the same convention applies to diagonal operators. Empty-index spaces are allowed, with the usual zero-dimensional operator conventions. The notation \(|x|_2\)\allowbreak{} is Euclidean norm, \(|k|_\infty\)\allowbreak{} is the maximum norm, and \(\#J\)\allowbreak{} denotes cardinality. An unbounded closed operator is called invertible when it is bijective from its specified domain onto the target Hilbert space and its inverse is bounded into that Hilbert space.

The conclusions are the following.

\textbf{1. Singular radial fibres and their metric.} Every fibre \(\{(k,\ell,n):n\geq1\}\)\allowbreak{} contains at most one point of \(S\)\allowbreak{}. For \(z,z'\in S\)\allowbreak{},

\begin{equation*}
\fitmath[50pt]{|n-n'|\leq |\ell-\ell'| +c_0^{-1}\bigl(\sqrt2\,\Omega|k-k'|_2+2\Theta\bigr).}
\tag{1}
\end{equation*}
In particular \(1+|n-n'|\leq C_{\Omega,\Theta}(1+\rho(z,z'))\)\allowbreak{}, where one may use throughout

\begin{equation*}
\fitmath[0pt]{C_{\Omega,\Theta}=2+2\Theta/c_0+\sqrt2\,\Omega/c_0+\Theta+\Omega/\sqrt2.}
\end{equation*}
This constant is independent of the shift \(\vartheta\)\allowbreak{}, the location of the points, and any time cutoff. Also

\begin{equation*}
\fitmath[50pt]{\max(\mu_z/\mu_{z'},\mu_{z'}/\mu_z) \leq C_{\Omega,\Theta}(1+|k-k'|_2).}
\tag{2}
\end{equation*}
If \(\mathcal K=\mathcal K_N\)\allowbreak{}, put \(\kappa_N=\max_{k\in\mathcal K_N}|a_k|^2\)\allowbreak{}. Then \(S\)\allowbreak{} is finite, without inserting a spatial cutoff, and

\begin{equation*}
\fitmath[50pt]{\#S\leq(2N+1)^2\bigl(2\lfloor\sqrt{\kappa_N+\Theta}\rfloor+1\bigr).}
\tag{3}
\end{equation*}
\textbf{2. Weighted estimates for the regular inverse.} Let

\begin{equation*}
\fitmath[0pt]{L_R=\mathscr D_R+T_{RR}:\mathcal D_\sigma\cap H_{\sigma,R}\longrightarrow H_{\sigma,R}.}
\end{equation*}
It is bijective for \(\sigma=0,2\)\allowbreak{}, with consistent inverse \(G_R\)\allowbreak{}. Set \(q=\varepsilon_0/\Theta<1\)\allowbreak{}, and

\begin{equation*}
\fitmath[0pt]{\Phi_s(q)=\sum_{m=1}^\infty m^{\max(s,1)}q^{m-1}.}
\end{equation*}
At \(q=0\)\allowbreak{} the first summand is defined to be 1 and all subsequent summands are zero. Then

\begin{equation*}
\fitmath[50pt]{|G_R|_0\leq g_0:=(\Theta-\varepsilon_0)^{-1},\qquad |G_R|_s\leq g_s:=\Theta^{-1} \left(1+\Theta^{-1}\varepsilon_s\Phi_s(q)\right).}
\tag{4}
\end{equation*}
The first estimate is sharper than the second at \(s=0\)\allowbreak{}. In particular one fixed low-norm smallness hypothesis permits every finite base moment for which \(\varepsilon_s\)\allowbreak{} is finite. These estimates do not require \(\beta\geq1\)\allowbreak{}.

\textbf{3. The Schur complement and radial weights on \(S\).} Define

\begin{equation*}
\fitmath[0pt]{W=T_{SS}-T_{SR}G_RT_{RS},\qquad F=\mathscr D_S+W.}
\end{equation*}
These are bounded on \(H_{0,S}\)\allowbreak{} and \(H_{2,S}\)\allowbreak{}, and

\begin{equation*}
\fitmath[0pt]{|W|_0\leq \varepsilon_0+\varepsilon_0^2g_0,}
\end{equation*}

\begin{equation*}
\fitmath[50pt]{|W|_s\leq\varepsilon_s+ 3^{(s-1)_+}\left(2\varepsilon_s\varepsilon_0g_0+ \varepsilon_0^2g_s\right).}
\tag{5}
\end{equation*}
The symbol \((s-1)_+\)\allowbreak{} denotes \(\max(s-1,0)\)\allowbreak{}. Identify \(S\)\allowbreak{} with its image \(\mathcal B\subset\mathcal K\times\mathbb Z\)\allowbreak{} by forgetting its unique radial label. On this scalar lattice the effective interaction has every prescribed finite base moment allowed by the ordinary coefficient regularity. More strongly, for any \(b\geq0\)\allowbreak{}, \(\tau\in\mathbb R\)\allowbreak{}, and \(s\geq0\)\allowbreak{}, its weighted row/column norm satisfies

\begin{equation*}
\fitmath[50pt]{\|W\|_{s,b,\tau;S} \leq C_{\Omega,\Theta}^{b+|\tau|} \|W\|_{s+b+|\tau|,0,0;S}.}
\tag{6}
\end{equation*}
Here the norm on the left uses exactly the weights displayed earlier, with \(b,\tau\)\allowbreak{} in place of \(\beta,\sigma\)\allowbreak{}. The same implication holds for \textbf{any} matrix supported on \(S\times S\)\allowbreak{}, hence for \(F^{-1}\)\allowbreak{} whenever such an inverse and the norm on the right exist. Thus arbitrary radial moments on the effective singular matrix cost base regularity, not ambient high radial spectral compatibility.

For a matrix \(B\)\allowbreak{} supported on \(S\times S\)\allowbreak{}, let \(B^{\rho>\Lambda}\)\allowbreak{} keep exactly its entries with \(\rho(z,z')>\Lambda\)\allowbreak{}. For \(\Lambda\geq0\)\allowbreak{} and \(p\geq0\)\allowbreak{},

\begin{equation*}
\fitmath[50pt]{\|B^{\rho>\Lambda}\|_{s,0,0;S} \leq(1+\Lambda)^{-p}\|B\|_{s+p,0,0;S}.}
\tag{7}
\end{equation*}
For radial-distance truncation use (1) or directly (6) to obtain arbitrary powers as well. There is no independent infinite radial fibre left on \(S\)\allowbreak{}. This removes the specific obstruction that the only ambient tail bound is \(\beta<1\)\allowbreak{}. It does \textbf{not} by itself bound \(F^{-1}\)\allowbreak{}, prove singular-chain separation, or make a tail small after multiplication by an uncontrolled inverse norm.

\textbf{4. Exact inverse formula and function spaces.} On \(H_0\)\allowbreak{}, \(\mathscr H\)\allowbreak{} is invertible if and only if the bounded operator \(F\)\allowbreak{} on \(H_{0,S}\)\allowbreak{} is invertible. In that case, in the order \(R,S\)\allowbreak{},

\begin{equation*}
\fitmath[50pt]{\mathscr H^{-1}=\begin{pmatrix}
 G_R+G_RT_{RS}F^{-1}T_{SR}G_R&-G_RT_{RS}F^{-1}\\
 -F^{-1}T_{SR}G_R&F^{-1}
 \end{pmatrix}.}
\tag{8}
\end{equation*}
It maps into the actual domain \(\mathcal D_0\)\allowbreak{}. Separately, the realization with domain \(\mathcal D_2\)\allowbreak{} is invertible on \(H_2\)\allowbreak{} if and only if \(F\)\allowbreak{} is invertible on \(H_{2,S}\)\allowbreak{}; the same formula then maps into \(\mathcal D_2\)\allowbreak{}. No equivalence between invertibility of \(F\)\allowbreak{} on \(H_{0,S}\)\allowbreak{} and \(H_{2,S}\)\allowbreak{} is assumed. When both inverses exist, they agree on \(H_2\)\allowbreak{}. If an inverse on \(S\)\allowbreak{} has finite base-weighted Schur norms of the orders needed in (6), that formula gives its \((s,\beta,\sigma)\)\allowbreak{} norms, and (4) and the product estimates applied to (8) give finite corresponding norms for the full inverse. Such norms control its action on time-weighted \(H_0\)\allowbreak{} and \(H_2\)\allowbreak{}, with time weights \((1+|k|_2)^s\)\allowbreak{}. No singular inverse is assumed to exist merely because \(W\)\allowbreak{} is small: the diagonal \(\mathscr D_S\)\allowbreak{} can vanish.

Let \(E=D(A)=H^2(D)\cap H_0^1(D)\)\allowbreak{}, with spectral graph norm \(\|v\|_E=\|(1+A)v\|_2\)\allowbreak{}; in coefficients this is \(h^2=\{(v_{\ell,n}):\sum_{\ell,n}\mu_{\ell,n}^4|v_{\ell,n}|^2<\infty\}\)\allowbreak{}. Here \(H^2(D)\)\allowbreak{} is the ordinary order-two Sobolev space and \(H_0^1(D)\)\allowbreak{} is the closure of compactly supported smooth functions in \(H^1(D)\)\allowbreak{}. Let \(\Pi_N\)\allowbreak{} denote projection onto time indices in \(\mathcal K_N\)\allowbreak{}. For \(\mathcal K_N\)\allowbreak{}, the regular inverse maps full-spatial \(L^2\)\allowbreak{} into \(\Pi_NL^2_\varphi(E)\)\allowbreak{} and

\begin{equation*}
\fitmath[50pt]{\|G_Rf\|_{\Pi_NL^2(E)} \leq\left[1+\frac{\kappa_N+\varepsilon_0}{\Theta-\varepsilon_0}\right]\|f\|_2.}
\tag{9}
\end{equation*}
The full diagonal domain at this time cutoff is precisely \(\Pi_NL^2(E)\)\allowbreak{}. On the full time lattice the maximal diagonal domain need not be contained in \(L^2_\varphi(E)\)\allowbreak{}, and \(G_R\)\allowbreak{} need not be bounded from \(L^2\)\allowbreak{} to \(L^2_\varphi(E)\)\allowbreak{}. Concretely, take \(T=0\)\allowbreak{}, \(\omega=(\pi,\sqrt2)\)\allowbreak{}, \(\vartheta=-\pi/4\)\allowbreak{}, and \(z_n=((n,0),0,n)\)\allowbreak{}. With \(b_n=\pi(n-1/4)\)\allowbreak{} one has

\begin{equation*}
\fitmath[0pt]{d_{z_n}=\frac54-\frac7{48b_n^2}+O(n^{-4})\longrightarrow\frac54.}
\end{equation*}
Thus for every \(0<\Theta\leq1\)\allowbreak{}, all sufficiently large \(z_n\)\allowbreak{} belong to \(R\)\allowbreak{}, and a vector with coefficients \(n^{-1}\)\allowbreak{} on these sites and zero elsewhere belongs to \(\mathcal D_0\)\allowbreak{} but not \(L^2_\varphi(E)\)\allowbreak{}. The unit coordinate vectors also show failure of the stated bounded gain. There is instead an explicit two-time-derivative regular-inverse estimate: writing

\begin{equation*}
\fitmath[0pt]{Y^s=\{f:\sum_z(1+|k|_2)^{2s}|f_z|^2<\infty\},\quad X^s=\{u:\sum_z(1+|k|_2)^{2s}\mu_z^4|u_z|^2<\infty\},}
\end{equation*}
one has, for \(s\geq0\)\allowbreak{},

\begin{equation*}
\fitmath[50pt]{\|G_R f\|_{X^s}\leq \left(1+\Theta^{-1}\varepsilon_s\Phi_s(q)\right) \left(1+\Theta^{-1}(|\omega|_2+|\vartheta|)^2\right) \|f\|_{Y^{s+2}}.}
\tag{10}
\end{equation*}
Restrictions to \(R\)\allowbreak{} are understood. The convention \(1+|k|\)\allowbreak{} for time weights is equivalent to the usual Sobolev weight.

\textbf{5. Applicability to ordinary smooth potentials.} If \(T\)\allowbreak{} is the compression to \(\mathcal K\)\allowbreak{} of multiplication by a real \(V(\varphi,x)\)\allowbreak{} with \(V=\partial_\nu V=0\)\allowbreak{} on the disk boundary, \hyperref[app:fact14]{Appendix~N} supplies \(\varepsilon_s<\infty\)\allowbreak{} whenever

\begin{equation*}
\fitmath[0pt]{L>s+2,\quad M>s+\beta+1,\quad \|V\|_{L,M+4}<\infty,}
\end{equation*}
where \(L,M\)\allowbreak{} are nonnegative integers and

\begin{equation*}
\fitmath[0pt]{\|V\|_{L,M+4} =\max_{\substack{\alpha,\gamma\in\mathbb Z_{\geq0}^2\\ |\alpha|_1\leq L,\ |\gamma|_1\leq M+4}} \sup_{(\varphi,x)\in\mathbb T^2\times\overline D} |\partial_\varphi^\alpha\partial_x^\gamma V(\varphi,x)|.}
\end{equation*}
All these derivatives are assumed continuous, and \(\nu\)\allowbreak{} is the outward unit normal. For the low norm one may take \(L=3,M=2\)\allowbreak{}, so a sufficient smallness condition is

\begin{equation*}
\fitmath[0pt]{C_\beta\|V\|_{3,6}<\Theta.}
\end{equation*}
For \(V=3U^2\)\allowbreak{}, it suffices that \(U\)\allowbreak{} be real, have the indicated ordinary mixed derivatives, vanish on the boundary, and satisfy \(C'_\beta\|U\|_{3,6}^2<\Theta\)\allowbreak{}, for a constant \(C'_\beta\)\allowbreak{} depending only on \(\beta\)\allowbreak{} and the fixed disk. The same derivative-norm convention defines norms of \(U\)\allowbreak{}. Higher finite norms of \(U\)\allowbreak{} need only be finite, not small. Membership of \(U\)\allowbreak{} in \(X^s=H^s_\varphi(E)\)\allowbreak{} alone does not provide these ordinary spatial derivatives. No powers of the Dirichlet Laplacian beyond the stated \(E\)\allowbreak{} domain are imposed or inferred.

All conclusions are pointwise in \((\omega,\vartheta)\)\allowbreak{}. Sharp projections onto \(S,R\)\allowbreak{} are not generally norm-continuous functions of these parameters, even at a finite time cutoff. Parameter estimates need fixed-projection cells, or a separate argument comparing the full operators; they are not a consequence of (4)--(10).

\subsection*{Proof}\phantomsection\addcontentsline{toc}{subsection}{Proof}
\subsubsection*{A. Spacing and interlacing of the radial eigenfrequencies}
For an integer \(m\ge0\) we start with the series

\begin{equation*}
\fitmath[0pt]{J_m(x)=\sum_{j=0}^\infty \frac{(-1)^j(x/2)^{2j+m}}{j!(m+j)!}.}
\end{equation*}
This convergent series, for \(x>0\)\allowbreak{}, has alternating terms with successive absolute-term ratio at most \(1/4\)\allowbreak{} for \(0<x\leq1\)\allowbreak{}. Thus its positive zeros exceed 1. Differentiating this convergent power series gives

\begin{equation*}
\fitmath[0pt]{J_m'=mJ_m/x-J_{m+1},\qquad (x^{m+1}J_{m+1})'=x^{m+1}J_m.}
\end{equation*}
Zeros are simple by uniqueness for the nonsingular Bessel ODE away from zero. At successive zeros of \(J_m\)\allowbreak{}, the values \(J_{m+1}=-J_m'\)\allowbreak{} alternate in sign. Between these zeros the derivative of \(x^{m+1}J_{m+1}\)\allowbreak{} has constant strict sign; before the first zero this function is positive. It follows that

\begin{equation*}
\fitmath[0pt]{j_{m,n}<j_{m+1,n}<j_{m,n+1}.}
\end{equation*}
Existence of infinitely many zeros follows, for example, by setting \(y=\sqrt xJ_m(x)\)\allowbreak{}, writing \((y,y')=R(\sin\alpha,\cos\alpha)\)\allowbreak{}, and computing

\begin{equation*}
\fitmath[0pt]{\alpha'=\frac{(y')^2+[1-(m^2-1/4)/x^2]y^2}{y^2+(y')^2} \geq\frac12}
\end{equation*}
for sufficiently large \(x\)\allowbreak{}. This uses the equation \(y''+[1-(m^2-1/4)/x^2]y=0\)\allowbreak{}, obtained by differentiating the series; the vector \((y,y')\)\allowbreak{} never vanishes by ODE uniqueness.

On any interval between consecutive zeros, the coefficient of this last equation is at most \(5/4\)\allowbreak{}, because the interval starts above 1. Integration against \(y\)\allowbreak{} and the sine-series Dirichlet interval inequality give

\begin{equation*}
\fitmath[0pt]{(\pi/h)^2\int y^2\leq\int|y'|^2 \leq(5/4)\int y^2,}
\end{equation*}
so the zero spacing \(h\)\allowbreak{} is at least \(c_0\)\allowbreak{}. In particular the squared-eigenvalue spacing is greater than \(2c_0>2\Theta\)\allowbreak{}. Two different radial indices in the same \((k,\ell)\)\allowbreak{} fibre therefore cannot both satisfy \(|d|\leq\Theta\)\allowbreak{}.

Iterating interlacing gives \(j_{m,n}\leq j_{m+d,n}\leq j_{m,n+d}\)\allowbreak{}. If \(m'=m+d\)\allowbreak{} and \(n'\geq n\)\allowbreak{}, spacing yields \(j_{m',n'}-j_{m,n}\geq c_0(n'-n)\)\allowbreak{}. If \(n>n'+d\)\allowbreak{}, it yields \(j_{m,n}-j_{m',n'}\geq c_0(n-n'-d)\)\allowbreak{}. In the remaining case \(|n-n'|\leq d\)\allowbreak{}. Exchanging the two points if necessary proves

\begin{equation*}
\fitmath[50pt]{|n-n'|\leq|\ell-\ell'|+c_0^{-1}|\lambda_{\ell,n}-\lambda_{\ell',n'}|.}
\tag{11}
\end{equation*}
For a singular point,

\begin{equation*}
\fitmath[0pt]{|\mu_z-|a_k||=\frac{|d_z|}{\mu_z+|a_k|}\leq\Theta/\sqrt2.}
\end{equation*}
Therefore for two singular points

\begin{equation*}
\fitmath[0pt]{|\mu_z-\mu_{z'}|\leq\Omega|k-k'|_2+\sqrt2\Theta.}
\end{equation*}
The derivative of \(\sqrt{\mu^2-1}\)\allowbreak{} is at most \(\sqrt2\)\allowbreak{} on \(\mu>\sqrt2\)\allowbreak{}, so (11) proves (1). Dividing this bound for the \(\mu\)\allowbreak{} difference by either \(\mu_z\)\allowbreak{} or \(\mu_{z'}\)\allowbreak{}, both greater than \(\sqrt2\)\allowbreak{}, proves (2).

The angular component of the eigenfunction energy gives \(\lambda_{\ell,n}^2\geq\ell^2\)\allowbreak{}: in polar coordinates the corresponding part is \(\int_D\ell^2r^{-2}|e_{\ell,n}|^2\geq\ell^2\)\allowbreak{}. On \(S\)\allowbreak{} at finite time cutoff, \(\mu_z^2\leq\kappa_N+\Theta\)\allowbreak{}. Thus only the angular indices counted in (3) can occur, and each contributes at most one radial point for each \(k\)\allowbreak{}. This proves (3), including multiplicities from both signs of \(\ell\)\allowbreak{}.

\subsubsection*{B. The Neumann series in weighted norms}
The weights at each fixed \(s,\beta,\sigma\)\allowbreak{} are submultiplicative along paths: triangle inequalities handle the base and radial factors, and the \(\mu\)\allowbreak{} ratio telescopes. Writing \(w_{zz'}\)\allowbreak{} for any one of these weights, the row estimate follows from

\begin{equation*}
\fitmath[0pt]{\sum_{z'}w_{zz'}|(AB)_{zz'}| \leq\sum_y w_{zy}|A_{zy}|\sum_{z'}w_{yz'}|B_{yz'}| \leq \|B\|_{s,\beta,\sigma}\sum_yw_{zy}|A_{zy}|.}
\end{equation*}
Interchanging the order in the column sum gives the product of the two column bounds. The sums of absolute values converge: one may conjugate by the diagonal \(\mu^\sigma\)\allowbreak{}, use finite row sums for the first matrix and bounded entries for the second, and then take monotone limits. This proves submultiplicativity. A norm-Cauchy sequence has entrywise limits; Fatou applied to every weighted row and column of its difference from a fixed member gives convergence in the norm, proving completeness. Coordinate compressions have norm at most one. Cauchy--Schwarz in each row of \(\mu^\sigma T\mu^{-\sigma}\)\allowbreak{}, followed by summation in the column variable, gives its \(\ell^2\)\allowbreak{} operator norm at most \(\|T\|_{s,\beta,\sigma}\)\allowbreak{}, first on finitely supported vectors and then by density.

For a path \(z_0,\ldots,z_m\)\allowbreak{}, put \(a_i=1+\rho(z_{i-1},z_i)\)\allowbreak{}. For \(m\geq1\)\allowbreak{},

\begin{equation*}
\fitmath[50pt]{(1+\rho(z_0,z_m))^s\leq(\sum_{i=1}^m a_i)^s \leq m^{(s-1)_+}\sum_{i=1}^m a_i^s.}
\tag{12}
\end{equation*}
For \(0\leq s\leq1\)\allowbreak{} the last inequality is subadditivity of \(x^s\)\allowbreak{} (at \(s=0\)\allowbreak{} it reads \(1\leq m\)\allowbreak{}); for \(s\geq1\)\allowbreak{} it is the finite-sum convexity inequality. Radial weights still distribute multiplicatively across all edges. Summing the absolute path expansion in rows or columns, and choosing in turn the one edge carrying \(a_i^s\)\allowbreak{}, gives

\begin{equation*}
\fitmath[50pt]{|B^m|_s\leq m^{\max(s,1)}|B|_s|B|_0^{m-1}.}
\tag{13}
\end{equation*}
No positivity of the original matrix is needed, because the estimate uses its absolute entries. Absolute convergence follows first for finite path sums, then by monotone convergence using the finite low and high norms.

Extend \(\mathscr D_R^{-1}\)\allowbreak{} by zero on \(S\)\allowbreak{}. It has every displayed norm at most \(\Theta^{-1}\)\allowbreak{}. Let \(B=\mathscr D_R^{-1}T_{RR}\)\allowbreak{}, so \(|B|_0\leq q<1\)\allowbreak{} and \(|B|_s\leq\Theta^{-1}\varepsilon_s\)\allowbreak{}. The series

\begin{equation*}
\fitmath[0pt]{G_R=\sum_{m=0}^\infty(-B)^m\mathscr D_R^{-1}}
\end{equation*}
converges at every finite norm in use by (13), proving (4). Convergence at high order follows from \(\Phi_s(q)<\infty\)\allowbreak{} for fixed \(q<1\)\allowbreak{}, not from a high-norm contraction.

To check the unbounded domain rather than only formal matrix identities, take \(f\in H_{\sigma,R}\)\allowbreak{} and set \(u=G_Rf\)\allowbreak{}. The bounded equation \(u=\mathscr D_R^{-1}(f-T_{RR}u)\)\allowbreak{} shows that \(u\in\mathcal D_\sigma\cap H_{\sigma,R}\)\allowbreak{}, and then \(L_Ru=f\)\allowbreak{}. Conversely, any vector in that domain with \(L_Ru=0\)\allowbreak{} obeys \((I+B)u=0\)\allowbreak{}, hence vanishes. Diagonal maximal operators are closed by coordinate convergence; adding a bounded operator preserves closedness. At \(\sigma=0\)\allowbreak{}, the real diagonal is self-adjoint (its adjoint domain is checked coordinate by coordinate) and addition of bounded self-adjoint \(T_{RR}\)\allowbreak{} preserves self-adjointness. The common series proves consistency of the inverses on \(H_2\subset H_0\)\allowbreak{}.

\subsubsection*{C. Radial weights on the singular set}
Applying (12) with three edges to a product gives

\begin{equation*}
\fitmath[0pt]{|ABC|_s\leq3^{(s-1)_+} \bigl(|A|_s|B|_0|C|_0+|A|_0|B|_s|C|_0+|A|_0|B|_0|C|_s\bigr).}
\end{equation*}
The same low-order inequality with submultiplicativity gives the sharper \(|ABC|_0\leq|A|_0|B|_0|C|_0\)\allowbreak{}. Compression of \(T\)\allowbreak{} cannot increase any norm. Substitution of (4) gives (5). Since \(|d_z|\leq\Theta\)\allowbreak{} on \(S\)\allowbreak{}, the diagonal \(\mathscr D_S\)\allowbreak{} is bounded in all these norms.

For \(z,z'\in S\)\allowbreak{}, (1)--(2) give, pointwise,

\begin{equation*}
\fitmath[0pt]{(1+|n-n'|)^b(\mu_z/\mu_{z'})^\tau \leq C_{\Omega,\Theta}^{b+|\tau|}(1+\rho(z,z'))^{b+|\tau|}.}
\end{equation*}
Multiplication by the remaining base weight and summation proves (6). This argument makes no assumption about how the supported matrix was constructed, so it applies to a conditional singular inverse. Dividing a high base weight by \((1+\Lambda)^p\)\allowbreak{} on \(\rho>\Lambda\)\allowbreak{} gives (7). For a radial tail use the weight \((1+|n-n'|)^p\)\allowbreak{} in (6), giving

\begin{equation*}
\fitmath[0pt]{\|B^{|n-n'|>\Lambda}\|_{s,0,0;S} \leq (1+\Lambda)^{-p}C_{\Omega,\Theta}^{p} \|B\|_{s+p,0,0;S}.}
\end{equation*}
No counterpart of this arbitrary-radial-moment implication has been asserted off \(S\)\allowbreak{}.

\subsubsection*{D. Schur factorization on the operator domain}
With \(R,S\)\allowbreak{} in that order,

\begin{equation*}
\fitmath[50pt]{\mathscr H=
 \begin{pmatrix}I&0\\T_{SR}G_R&I\end{pmatrix}
 \begin{pmatrix}L_R&0\\0&F\end{pmatrix}
 \begin{pmatrix}I&G_RT_{RS}\\0&I\end{pmatrix}.}
\tag{14}
\end{equation*}
The right triangular factor preserves \((\mathcal D_\sigma\cap H_{\sigma,R})\oplus H_{\sigma,S}\)\allowbreak{}, because \(G_R\)\allowbreak{} maps into the regular operator domain. The left factor is bounded and invertible on the target Hilbert space; both triangular inverses are obtained by changing the sign of their off-diagonal entries. The displayed domain equals \(\mathcal D_\sigma\)\allowbreak{}, because \(\mathscr D_S\)\allowbreak{} is bounded. This proves (14) as an identity of closed operators with their domains, and proves invertibility equivalence and (8). In particular \(F^{-1}=P_S\mathscr H^{-1}P_S\)\allowbreak{} whenever these inverses exist on \(H_0\)\allowbreak{}. The same domain-preserving factorization gives the separately stated equivalence on \(H_2\)\allowbreak{}, without transferring invertibility from one space to the other. If both full inverses exist and \(f\in H_2\)\allowbreak{}, the \(H_2\)\allowbreak{} solution belongs to \(\mathcal D_2\subset\mathcal D_0\)\allowbreak{} and solves the \(H_0\)\allowbreak{} equation, so uniqueness gives consistency. Products of the proven matrix classes give the conditional weighted inverse formula.

\subsubsection*{E. Domain and range of the inverse}
On the disk the spectral \(h^2\)\allowbreak{} norm is the graph norm of \(1+A\)\allowbreak{}. Its identification with \(H^2\cap H_0^1\)\allowbreak{} can be checked here without assuming higher spectral compatibility. For a finite eigenfunction sum, the following integration-by-parts identity gives \(\|D^2u\|_2\leq\|\Delta u\|_2\)\allowbreak{}, because the boundary curvature contribution is \(\int_{\partial D}|\partial_\nu u|^2\geq0\)\allowbreak{}. The identity follows from

\begin{equation*}
\fitmath[0pt]{\int_D((\Delta u)^2-|D^2u|^2) =\int_{\partial D}(\Delta u\,\partial_\nu u-\nabla u\cdot D^2u\,\nu),}
\end{equation*}
and the facts \(\nabla u=\nu\partial_\nu u\)\allowbreak{} and \(D^2u(\tau,\tau)=\partial_\nu u\)\allowbreak{} for zero trace on the unit circle. Apply it to real and imaginary parts. Thus a Cauchy sequence of spectral partial sums in \(h^2\)\allowbreak{} is Cauchy in ordinary \(H^2\)\allowbreak{}; its limit has zero \(H^1\)\allowbreak{} trace. Conversely, for \(u\in H^2\cap H_0^1\)\allowbreak{}, Green's identity against eigenfunctions gives the Fourier coefficients of \(-\Delta u\)\allowbreak{} equal to \(\lambda_a^2u_a\)\allowbreak{}, so Parseval puts \(u\)\allowbreak{} in \(h^2\)\allowbreak{}.

At finite time cutoff, \(a_k^2\leq\kappa_N\)\allowbreak{}. The two inequalities \(|d_z|\leq\mu_z^2+\kappa_N\)\allowbreak{} and \(\mu_z^2\leq|d_z|+\kappa_N\)\allowbreak{} prove equality of the maximal diagonal domain and \(\Pi_NL^2(E)\)\allowbreak{}. For \(u=G_Rf\)\allowbreak{},

\begin{equation*}
\fitmath[0pt]{\|\mu^2u\|_2\leq\|\mathscr D_Ru\|_2+\kappa_N\|u\|_2 \leq\|f\|_2+(\varepsilon_0+\kappa_N)\|u\|_2.}
\end{equation*}
The low inverse estimate (4) gives (9).

For the full time lattice, use the factorization \(G_R=(I+B)^{-1}\mathscr D_R^{-1}\)\allowbreak{}. The diagonal inequality

\begin{equation*}
\fitmath[0pt]{\frac{\mu_z^2}{|d_z|(1+|k|_2)^2} \leq\frac{1}{(1+|k|_2)^2} +\frac{a_k^2}{\Theta(1+|k|_2)^2} \leq1+\Theta^{-1}(|\omega|_2+|\vartheta|)^2}
\end{equation*}
shows \(\mathscr D_R^{-1}:Y^{s+2}\to X^s\)\allowbreak{} with the second factor in (10). Conjugation by \((1+|k|_2)^s\mu_z^2\)\allowbreak{} has row/column estimates controlled by the \((s,\beta,2)\)\allowbreak{} norm, since \((1+|k|_2)^s/(1+|k'|_2)^s\leq(1+|k-k'|_2)^s\leq(1+\rho)^s\)\allowbreak{}. The series estimate for \((I+B)^{-1}\)\allowbreak{} therefore gives its \(X^s\)\allowbreak{} norm at most the first factor in (10). This proves (10). The solution produced agrees with the \(H_0\)\allowbreak{} inverse by uniqueness, and belongs to \(\mathcal D_0\)\allowbreak{} through its equation.

The absence of a full-time \(L^2\to E\)\allowbreak{} gain is real. Take \(T=0\)\allowbreak{}, \(\omega=(\pi,\sqrt2)\)\allowbreak{}, \(\vartheta=-\pi/4\)\allowbreak{}, and \(z_n=((n,0),0,n)\)\allowbreak{}. \hyperref[app:fact15]{Appendix~O}, at \(\nu=0\)\allowbreak{}, gives with \(b_n=\pi(n-1/4)\)\allowbreak{}

\begin{equation*}
\fitmath[0pt]{j_{0,n}=b_n+(8b_n)^{-1}-31(384b_n^3)^{-1}+O(n^{-5}).}
\end{equation*}
Squaring gives

\begin{equation*}
\fitmath[0pt]{d_{z_n}=j_{0,n}^2+1-b_n^2 =5/4-7/(48b_n^2)+O(n^{-4})\longrightarrow5/4.}
\end{equation*}
For every \(0<\Theta\leq1\)\allowbreak{}, these points are regular for all sufficiently large \(n\)\allowbreak{}, but \(\mu_{z_n}^2/|d_{z_n}|\to\infty\)\allowbreak{}. Unit coefficient vectors thus refute a uniform \(G_R:L^2\to L^2(E)\)\allowbreak{} bound, even at these fixed parameters. A vector supported there with coefficients \(n^{-1}\)\allowbreak{} belongs to the maximal diagonal domain but not to \(L^2(E)\)\allowbreak{}, because \(d_{z_n}\)\allowbreak{} stays bounded while \(\mu_{z_n}^2\asymp n^2\)\allowbreak{}.

\subsubsection*{F. Smooth potentials and dependence on the parameters}
The base weight obeys

\begin{equation*}
\fitmath[0pt]{(1+|q|_2+|h|)^s\leq2^{(s-1)_+}\bigl((1+|q|_2)^s+(1+|h|)^s\bigr).}
\end{equation*}
Apply \hyperref[app:fact14]{Appendix~N} once with time exponent \(s\)\allowbreak{}, angular exponent 0, and once with time exponent 0, angular exponent \(s\)\allowbreak{}. Its hypotheses \(L>s+2\)\allowbreak{}, \(M>s+\beta+1\)\allowbreak{}, and \(|\sigma|+\beta<3\)\allowbreak{} hold for both \(\sigma=0,2\)\allowbreak{}. This proves the asserted ordinary-regularity estimate. Compression to any \(\mathcal K\)\allowbreak{} only reduces row/column sums. For \(V=3U^2\)\allowbreak{}, Leibniz' rule bounds every indicated mixed derivative by a finite constant times \(\|U\|_{L,M+4}^2\)\allowbreak{}; boundary values \(V=0\)\allowbreak{} and \(\partial_\nu V=6U\partial_\nu U=0\)\allowbreak{} follow from \(U=0\)\allowbreak{}. This requires ordinary regularity of \(U\)\allowbreak{}; this regularity does not follow from \(E\)\allowbreak{}.

Sharp projections fail parameter continuity already at \(k=0,\ell=0,n=1\)\allowbreak{}. Let \(\vartheta_0=\sqrt{\mu_{0,1}^2-\Theta}>0\)\allowbreak{}. At \(\vartheta=\vartheta_0\)\allowbreak{}, this point belongs to \(S\)\allowbreak{}. For \(\vartheta<\vartheta_0\)\allowbreak{} sufficiently close it belongs to \(R\)\allowbreak{}, whereas for \(\vartheta>\vartheta_0\)\allowbreak{} sufficiently close it belongs to \(S\)\allowbreak{}. The difference of the two projections has operator norm 1. With \(T=0\)\allowbreak{}, the extended regular inverse at this coordinate jumps from a value tending to \(1/\Theta\)\allowbreak{} to zero. This example persists at every finite time cutoff and satisfies every potential smallness assumption.

On a parameter region at finite cutoff where \(S\)\allowbreak{} is fixed, the domains are common and resolvent comparison is legitimate. At two such parameter values, writing primes for the second value,

\begin{equation*}
\fitmath[0pt]{G_R'-G_R=-G_R'\bigl((\mathscr D_R'-\mathscr D_R)+(T_{RR}'-T_{RR})\bigr)G_R.}
\end{equation*}
Here the diagonal difference is bounded by

\begin{equation*}
\fitmath[0pt]{\max_{k\in\mathcal K_N}(|a_k'|+|a_k|) \max_{k\in\mathcal K_N}|(\omega'-\omega)\cdot k+(\vartheta'-\vartheta)|.}
\end{equation*}
The estimate is uniform in the spatial indices. At a fixed time
cutoff, only finitely many values of \(\mu^2\) can meet a threshold
in a compact parameter neighborhood. Away from the corresponding
crossing surfaces the projections are locally constant.
On the full time lattice this finiteness argument no longer applies.
The comparison above is restricted to regions with fixed projections.

\section{Multiscale estimates for the Schur matrix}\label{app:fact08}
We recall the multiscale estimate of Berti and Bolle and apply it
to the Schur complement of the disk operator. The matrix norm in
that estimate is defined by summing over diagonals. We first compare
it with the weighted row and column sums of Appendix~\ref{app:fact07}.

\phantomsection\addcontentsline{toc}{subsection}{Statement}
The three hypotheses concern the size of the interaction, the norm
of the inverse and the separation of bad sites. For the last
hypothesis we give a sufficient condition for a site to be good.

\subsubsection*{1. Two norms on finite matrices}
For \(i=(k_1,k_2,\ell)=(k,\ell)\in\mathbb Z^3\)\allowbreak{}, let \(\langle i\rangle=\max(1,|i|_\infty)\)\allowbreak{}. For two indices \(i=(k,\ell)\)\allowbreak{}, \(j=(k',\ell')\)\allowbreak{}, put \(\rho(i,j)=|k-k'|_2+|\ell-\ell'|\)\allowbreak{} and \(c_*=2+\sqrt2\)\allowbreak{}. For finite subsets \(E_1,E_2\subset\mathbb Z^3\)\allowbreak{}, a complex matrix \(A=(A_{ij})_{i\in E_1,j\in E_2}\)\allowbreak{} is extended by zero only for defining its entries outside these sets. Set

\begin{equation*}
\fitmath[0pt]{a_A(d)=\sup_{i-j=d}|A_{ij}|,\qquad D_s(A)=\left(K_0\sum_{d\in\mathbb Z^3}a_A(d)^2\langle d\rangle^{2s}\right)^{1/2},}
\end{equation*}
where the supremum runs over the declared row and column sets with difference \(d\)\allowbreak{}, the supremum of an empty set of nonnegative numbers is zero, and \(K_0>0\)\allowbreak{} is fixed. Every norm index is a real number. Define

\begin{equation*}
\fitmath[0pt]{P_s(A)=\max\left\{\sup_i\sum_j(1+\rho(i,j))^s|A_{ij}|, \sup_j\sum_i(1+\rho(i,j))^s|A_{ij}|\right\}.}
\end{equation*}
All row and column suprema run over the declared coordinate sets. Empty spaces have zero norms; the sole map on a zero-dimensional space is its own inverse. For sets of lattice indices, \(\operatorname{diam}_\infty\)\allowbreak{} is the supremum of pairwise maximum-norm distances, with value zero on the empty set, and \(\operatorname{dist}_\infty\)\allowbreak{} is the infimum of such distances, with value \(\infty\)\allowbreak{} if either set is empty. For \(r>3/2\)\allowbreak{}, put

\begin{equation*}
\fitmath[0pt]{M_r=\left(\sum_{d\in\mathbb Z^3}\langle d\rangle^{-2r}\right)^{1/2}<\infty.}
\end{equation*}
For every \(s\geq0\)\allowbreak{}, uniformly in the finite sets and their positions,

\begin{equation*}
\fitmath[50pt]{D_s(A)\leq\sqrt{K_0}M_r P_{s+r}(A),\qquad P_s(A)\leq c_*^s K_0^{-1/2}M_r D_{s+r}(A).}
\tag{1}
\end{equation*}
Both norms are monotone under deletion of entries. Extending an invertible matrix by zero to a larger space is not an operation on its inverse: the extended matrix is generally singular.

\subsubsection*{2. The multiscale estimate}
Choose \(s_0>3/2\)\allowbreak{}, \(r>3/2\)\allowbreak{}, \(\tau\geq0\)\allowbreak{}, \(0<\delta<1/2\)\allowbreak{}, \(C_1\geq2\)\allowbreak{}, \(\chi>1\)\allowbreak{}, and \(\tau'>2\tau+4\)\allowbreak{}. Put \(\kappa=\tau'+3+s_0\)\allowbreak{} and assume

\begin{equation*}
\fitmath[50pt]{\chi(\tau'-2\tau-3)>3\{\kappa+(s_0+3)C_1\},\qquad \chi\delta>C_1, \qquad S_*\geq s_1>3\kappa+\chi(\tau+3)+C_1s_0.}
\tag{2}
\end{equation*}
Use the normalization \(K_0\)\allowbreak{} of the Berti--Bolle \(s\)\allowbreak{}-norm for these fixed indices. It may be enlarged before fixing it. In particular, for the perturbation assertion in Section 4, fix it large enough that \(\sqrt{K_0}\geq 2^{1+(s_1-1)_+}M_{s_0}\)\allowbreak{}, where \(x_+=\max(x,0)\)\allowbreak{} for real \(x\)\allowbreak{}. This one normalization is fixed before choosing \(\Upsilon\)\allowbreak{}, \(\Theta_{\rm BB}\)\allowbreak{}, and \(N_0\)\allowbreak{}, and is used in every displayed norm.

Fix \(\Upsilon>0\)\allowbreak{}. Berti--Bolle, arXiv:1202.2424v1, Proposition 3.1 supplies \(\Theta_{\rm BB}=\Theta_{\rm BB}(\Upsilon,s_1)\geq1\)\allowbreak{}, and an integer \(N_0\geq1\)\allowbreak{}, such that the following assertions hold. The constants depend only on the displayed fixed exponents and normalization, \(\Upsilon\)\allowbreak{}, and the fixed upper index \(S_*<\infty\)\allowbreak{}; neither depends on the matrix, coordinate set, or scale. Let \(N\geq N_0\)\allowbreak{} be an integer, \(N'=N^\chi\)\allowbreak{}, and let \(E\subset\mathbb Z^3\)\allowbreak{} be finite with \(\operatorname{diam}_\infty E\leq4N'\)\allowbreak{}. Write \(A=D+W\)\allowbreak{}, with \(D\)\allowbreak{} diagonal and \(A\)\allowbreak{} a complex matrix on \(\ell^2(E)\)\allowbreak{}. Here \(A[J,J]\)\allowbreak{} denotes the principal matrix on a coordinate subset \(J\)\allowbreak{}, and \(\operatorname{Diag}\)\allowbreak{} keeps precisely the diagonal entries. Write \(W^\circ=W-\operatorname{Diag}(W)=A-\operatorname{Diag}(A)\)\allowbreak{}.

A site \(i\in E\)\allowbreak{} is called good if either \(|A_{ii}|\geq\Theta_{\rm BB}\)\allowbreak{}, or there is a subset \(J\subset E\)\allowbreak{} containing \(i\)\allowbreak{}, with

\begin{equation*}
\fitmath[0pt]{\operatorname{diam}_\infty J\leq4N,\qquad \operatorname{dist}_\infty(i,E\setminus J)\geq N/2,}
\end{equation*}
such that the actual principal matrix \(A[J,J]\)\allowbreak{} is invertible and

\begin{equation*}
\fitmath[50pt]{D_t(A[J,J]^{-1})\leq N^{\tau'+\delta t}\quad(s_0\leq t\leq s_1).}
\tag{3}
\end{equation*}
Distance to the empty set is \(\infty\)\allowbreak{}. All other sites are bad. Suppose

\begin{equation*}
\fitmath[50pt]{D_{s_1}(W^\circ)\leq\Upsilon,}
\tag{H1}
\end{equation*}

\begin{equation*}
\fitmath[50pt]{A\text{ is invertible and }\|A^{-1}\|_{\ell^2\to\ell^2}\leq(N')^\tau,}
\tag{H2}
\end{equation*}
and the set of these bad sites has a partition \(\bigcup_\alpha\Omega_\alpha\)\allowbreak{} with

\begin{equation*}
\fitmath[50pt]{\begin{gathered}
\operatorname{diam}_\infty\Omega_\alpha\leq N^{C_1},\\
 \operatorname{dist}_\infty(\Omega_\alpha,\Omega_\beta)\geq N^2\quad(\alpha\ne\beta).
\end{gathered}}
\tag{H3}
\end{equation*}
Then

\begin{equation*}
\fitmath[50pt]{D_t(A^{-1})\leq\tfrac14(N')^{\tau'}\{(N')^{\delta t}+D_t(W^\circ)\} \quad(s_0\leq t\leq S_*).}
\tag{4}
\end{equation*}
In particular, whenever \(s\geq0\)\allowbreak{} and \(s+r\in[s_0,S_*]\)\allowbreak{},

\begin{equation*}
\fitmath[50pt]{P_s(A^{-1})\leq \frac{c_*^sM_r}{4\sqrt{K_0}}(N')^{\tau'} \{(N')^{\delta(s+r)}+\sqrt{K_0}M_rP_{s+2r}(W^\circ)\}.}
\tag{5}
\end{equation*}
The sufficient H1 hypothesis \(\sqrt{K_0}M_rP_{s_1+r}(W^\circ)\leq\Upsilon\)\allowbreak{} may replace H1. Its bound is uniform in \(N\)\allowbreak{}; finiteness at each \(N\)\allowbreak{} alone is insufficient.

\subsubsection*{3. Application to the Schur complement on the disk}
Let \(D_{\rm disk}=\{x\in\mathbb R^2:|x|_2<1\}\)\allowbreak{}, and use the normalized Fourier--Bessel eigenbasis of its Dirichlet Laplacian, with every angular index \(\ell\in\mathbb Z\)\allowbreak{} and every radial index \(n\in\mathbb N=\{1,2,\ldots\}\)\allowbreak{}. For an integer \(M\geq0\)\allowbreak{}, set

\begin{equation*}
\fitmath[0pt]{\mathcal K_M=\{k\in\mathbb Z^2:|k|_\infty\leq M\},\qquad \mathcal Z_M=\mathcal K_M\times\mathbb Z\times\mathbb N.}
\end{equation*}
For \(z=(k,\ell,n)\in\mathcal Z_M\)\allowbreak{}, put

\begin{equation*}
\fitmath[0pt]{\mu_z=(1+j_{|\ell|,n}^2)^{1/2},\quad b_z=(k,\ell),\quad d_z=\mu_z^2-(\omega\cdot k+\vartheta)^2, \quad \rho(z,z')=|k-k'|_2+|\ell-\ell'|,}
\end{equation*}
where \(j_{m,n}\)\allowbreak{} is the \(n\)\allowbreak{}-th positive zero of \(J_m\)\allowbreak{}, \(\omega\in\mathbb R^2\)\allowbreak{}, and \(\vartheta\in\mathbb R\)\allowbreak{}. Fix \(0<\Theta\leq1\)\allowbreak{} and \(0\leq\beta<1\)\allowbreak{}, and define \(S=\{z:|d_z|\leq\Theta\}\)\allowbreak{}, \(R=\mathcal Z_M\setminus S\)\allowbreak{}. For an ambient matrix \(B\)\allowbreak{}, define \(|B|_u\)\allowbreak{}, for \(u\geq0\)\allowbreak{}, to be the maximum over \(\sigma\in\{0,2\}\)\allowbreak{} of its row and column absolute sums with weight

\begin{equation*}
\fitmath[0pt]{(1+\rho(z,z'))^u(1+|n-n'|)^\beta(\mu_z/\mu_{z'})^\sigma.}
\end{equation*}
Coordinate restrictions are extended by zero only when computing this norm. Let \(T\)\allowbreak{} be bounded and self-adjoint on \(\ell^2(\mathcal Z_M)\)\allowbreak{}, assume \(\varepsilon_0:=|T|_0<\Theta\)\allowbreak{}, and write \(\varepsilon_u=|T|_u<\infty\)\allowbreak{} for each higher exponent used below. Let \(\mathscr D=\operatorname{diag}(d_z)\)\allowbreak{} and \(\mathscr H=\mathscr D+T\)\allowbreak{} on the actual operator domain

\begin{equation*}
\fitmath[50pt]{\mathcal D_M=\{v\in\ell^2(\mathcal Z_M): \sum_z\mu_z^4|v_z|^2<\infty\}.}
\tag{6}
\end{equation*}
Under the Fourier--Bessel identification, (6) is precisely \(\Pi_M L^2(\mathbb T^2;H^2(D_{\rm disk})\cap H_0^1(D_{\rm disk}))\)\allowbreak{}, where \(\Pi_M\)\allowbreak{} retains time indices in \(\mathcal K_M\)\allowbreak{}, \(\mathbb T^2=(\mathbb R/(2\pi\mathbb Z))^2\)\allowbreak{}, and the spatial spaces are the ordinary Sobolev spaces with zero Dirichlet trace. This specifies the boundary condition and introduces no higher spectral compatibility requirement. A closed operator is called invertible if it is a bijection from its specified domain onto its Hilbert space with bounded inverse into that Hilbert space. There is no spatial cutoff. Write \(T_{IJ}=P_ITP_J\)\allowbreak{}, where \(P_I\)\allowbreak{} is the orthogonal coordinate projection for a subset \(I\subset\mathcal Z_M\)\allowbreak{}. \hyperref[app:fact07]{Appendix~G} gives the inverse on its specified closed domain

\begin{equation*}
\fitmath[50pt]{G_R=(\mathscr D_R+T_{RR})^{-1},\quad W=T_{SS}-T_{SR}G_RT_{RS},\quad F=\mathscr D_S+W.}
\tag{7}
\end{equation*}
The same fact makes \(b:S\longrightarrow E:=b(S)\subset\mathbb Z^3\)\allowbreak{} a bijection onto a finite set. Transfer matrices on \(S\)\allowbreak{} to \(E\)\allowbreak{} by this unitary coordinate identification; \(D_u\)\allowbreak{} and \(P_u\)\allowbreak{} always refer to these transferred matrices. In particular no radial counting factor enters either norm.

Set \(q=\varepsilon_0/\Theta<1\)\allowbreak{}, and define

\begin{equation*}
\fitmath[0pt]{\begin{gathered}
\Phi_u(q)=\sum_{m=1}^{\infty}m^{\max(u,1)}q^{m-1},\\
 g_{\rm low}=(\Theta-\varepsilon_0)^{-1},\quad \widehat g_u=\Theta^{-1}(1+\Theta^{-1}\varepsilon_u\Phi_u(q)),
\end{gathered}}
\end{equation*}

\begin{equation*}
\fitmath[50pt]{\mathcal W_u=\varepsilon_u+ 3^{(u-1)_+}(2\varepsilon_u\varepsilon_0g_{\rm low}+\varepsilon_0^2\widehat g_u), \qquad (u-1)_+=\max(u-1,0).}
\tag{8}
\end{equation*}
The notation \(g_{\rm low}\)\allowbreak{} denotes the sharper low bound; \(\widehat g_u\)\allowbreak{} is the displayed bound for each real \(u\geq0\)\allowbreak{}, including \(u=0\)\allowbreak{}. At \(q=0\)\allowbreak{}, the series \(\Phi_u\)\allowbreak{} has value one. These quantities satisfy

\begin{equation*}
\fitmath[50pt]{P_u(W^\circ)\leq P_u(W)\leq |W|_u\leq\mathcal W_u, \qquad D_u(W^\circ)\leq\sqrt{K_0}M_r\mathcal W_{u+r}.}
\tag{9}
\end{equation*}
Here \(W^\circ=W-\operatorname{Diag}(W)\)\allowbreak{}. Thus the explicit sufficient uniform H1 assumption is

\begin{equation*}
\fitmath[50pt]{\sqrt{K_0}M_r\mathcal W_{s_1+r}\leq\Upsilon.}
\tag{10}
\end{equation*}
For a family indexed by \(N\)\allowbreak{}, fixed \(\Theta\)\allowbreak{}, \(\sup_N\varepsilon_0(N)\leq e_0<\Theta\)\allowbreak{} and \(\sup_N\varepsilon_{s_1+r}(N)\leq e_*<\infty\)\allowbreak{} supply a finite uniform right side in (10), with \(\Upsilon\)\allowbreak{} chosen accordingly before \(N_0\)\allowbreak{}. Pointwise finiteness or an arbitrary polynomial growth of this moment does not establish H1 with fixed \(\Upsilon\)\allowbreak{}.

If \(\mathscr H:\mathcal D_M\to\ell^2(\mathcal Z_M)\)\allowbreak{} is invertible, then

\begin{equation*}
\fitmath[50pt]{\begin{gathered}
F^{-1}=P_S\mathscr H^{-1}|_{\ell^2(S)},\\
 \|F^{-1}\|_{\ell^2(S)\to\ell^2(S)} \leq\|\mathscr H^{-1}\|_{\ell^2(\mathcal Z_M)\to\ell^2(\mathcal Z_M)}.
\end{gathered}}
\tag{11}
\end{equation*}
The equality is an equality of the actual inverses, with no dimension constant. Therefore a full-operator bound \(\|\mathscr H^{-1}\|\leq(N')^\tau\)\allowbreak{} supplies H2. For the self-adjoint operator this is given by the spectral gap \(\operatorname{dist}(0,\operatorname{spec}\mathscr H)\geq(N')^{-\tau}\)\allowbreak{}.

For the scales and exponents of Section 2, assume in addition \(\operatorname{diam}_\infty E\leq4N'\)\allowbreak{}, (10), the bound in (11) required for H2, and H3 for the good/bad sites defined from the actual matrix \(F\)\allowbreak{} and its actual principal submatrices. Then (4)--(5) hold with \(A=F\)\allowbreak{}. For example, putting \(\kappa_M=\max_{k\in\mathcal K_M}|\omega\cdot k+\vartheta|^2\)\allowbreak{}, a sufficient diameter condition is

\begin{equation*}
\fitmath[50pt]{\max\{M,\sqrt{\kappa_M+\Theta}\}\leq2N'.}
\tag{12}
\end{equation*}
The diameter condition is retained when a different cutoff convention is used. This assertion supplies neither H3 nor the local inverses in (3).

\subsubsection*{4. A sufficient condition for local invertibility}
Retain the disk data of Section 3. Choose a base set \(B^+\subset\mathcal K_M\times\mathbb Z\)\allowbreak{} and put

\begin{equation*}
\fitmath[0pt]{O^+=\{z\in\mathcal Z_M:b_z\in B^+\},\quad R^+=R\cap O^+,\quad S^+=S\cap O^+.}
\end{equation*}
Choose \(J\subset S^+\)\allowbreak{}, a buffer width \(L\geq0\)\allowbreak{}, and \(p\geq0\)\allowbreak{}. Assume

\begin{equation*}
\fitmath[50pt]{\rho(z,y)\geq L\quad(z\in J,\ y\in R\setminus O^+).}
\tag{13}
\end{equation*}
There are still all radial indices above each base point of \(B^+\)\allowbreak{}. The regular inverse \(G_+=(\mathscr D_{R^+}+T_{R^+R^+})^{-1}\)\allowbreak{} is taken on its maximal closed domain. Define

\begin{equation*}
\fitmath[0pt]{F_+=\mathscr D_{S^+}+T_{S^+S^+}-T_{S^+R^+}G_+T_{R^+S^+},\quad B_J=F_+[J,J],\quad A_J=F[J,J],\quad \Delta_J=A_J-B_J.}
\end{equation*}
All \(D_t,P_t\)\allowbreak{} norms of these finite matrices are computed after the unique-radial-label identification of Section 3. Suppose specifically that \(B_J\)\allowbreak{} is invertible and put \(Q_J=B_J^{-1}\)\allowbreak{}. For \(s_0\leq t\leq s_1\)\allowbreak{}, suppose numerical bounds \(a_t\geq0\)\allowbreak{} are given such that \(D_t(Q_J)\leq a_t\)\allowbreak{}. Set

\begin{equation*}
\fitmath[0pt]{C_{\rm br}=\sqrt{K_0}M_r,\qquad \Psi_u(q)=\sum_{m=2}^{\infty}m^{\max(u,1)}q^{m-1}, \quad \Psi_u(0)=0,}
\end{equation*}

\begin{equation*}
\fitmath[50pt]{e_t=C_{\rm br}(1+2L)^{-p} \varepsilon_{t+r+p}\Psi_{t+r+p}(q),\qquad \eta_J=a_{s_0}e_{s_0}.}
\tag{14}
\end{equation*}
Every moment \(\varepsilon_{t+r+p}\)\allowbreak{} in this display is a separate assumption. The numbers \(e_t\)\allowbreak{} bound \(D_t(\Delta_J)\)\allowbreak{}. If \(\eta_J<1\)\allowbreak{}, then \(A_J\)\allowbreak{} is invertible and its inverse \(Q\)\allowbreak{} obeys

\begin{equation*}
\fitmath[50pt]{D_{s_0}(Q)\leq\frac{a_{s_0}}{1-\eta_J},\qquad D_t(Q)\leq\frac{a_t+a_{s_0}^{\,2}e_t}{(1-\eta_J)^2} \quad(s_0\leq t\leq s_1),}
\tag{15}
\end{equation*}

\begin{equation*}
\fitmath[50pt]{D_{s_0}(Q-Q_J)\leq\frac{a_{s_0}\eta_J}{1-\eta_J},\quad D_t(Q-Q_J)\leq a_t\bigl((1-\eta_J)^{-2}-1\bigr) +\frac{a_{s_0}^{\,2}e_t}{(1-\eta_J)^2}.}
\tag{16}
\end{equation*}
No high norm is required to be a contraction norm. In particular the following explicit sufficient conditions imply the whole local-good bound (3), simultaneously for every real \(t\in[s_0,s_1]\)\allowbreak{}:

\begin{equation*}
\fitmath[50pt]{\eta_J\leq\tfrac12,\qquad 4a_t+4a_{s_0}^{\,2}e_t\leq N^{\tau'+\delta t} \quad(s_0\leq t\leq s_1).}
\tag{17}
\end{equation*}
To declare a site \(i\in E\)\allowbreak{} good using this \(J\)\allowbreak{}, one must also check \(i\in b(J)\)\allowbreak{}, \(\operatorname{diam}_\infty b(J)\leq4N\)\allowbreak{}, and \(\operatorname{dist}_\infty(i,E\setminus b(J))\geq N/2\)\allowbreak{}. These geometric requirements are not consequences of (13).

One may supply the inverse hypotheses in weighted row/column norms by using

\begin{equation*}
\fitmath[50pt]{a_t=C_{\rm br}P_{t+r}(Q_J).}
\tag{18}
\end{equation*}
For \(s\geq0\)\allowbreak{} with \(s+r\in[s_0,s_1]\)\allowbreak{}, (15) then gives

\begin{equation*}
\fitmath[50pt]{P_s(Q)\leq \frac{c_*^sM_r}{\sqrt{K_0}} \frac{a_{s+r}+a_{s_0}^{\,2}e_{s+r}}{(1-\eta_J)^2}.}
\tag{19}
\end{equation*}
Thus (18)--(19) use the given inverse moment \(P_{s+2r}(Q_J)\)\allowbreak{} and the coefficient moment \(\varepsilon_{s+2r+p}\)\allowbreak{}. The total fixed norm conversion loss is \(2r\)\allowbreak{}; it is not a factor \(N^s\)\allowbreak{}. Once (17) holds,

\begin{equation*}
\fitmath[50pt]{P_s(Q)\leq c_*^sK_0^{-1/2}M_r N^{\tau'+\delta r+\delta s}.}
\tag{20}
\end{equation*}
Here is a uniform power bound that checks all of (17) without omitting the high-moment term. Consider a family indexed by integers \(N\geq1\)\allowbreak{}. Keep the fixed parameters of Section 2, and fix \(p>0\)\allowbreak{}, \(0<q_*<1\)\allowbreak{}, \(c_b,\alpha,E_T,A_*>0\)\allowbreak{}, \(\zeta\geq0\)\allowbreak{}, and \(\nu,\mathfrak a\in\mathbb R\)\allowbreak{}. Assume uniformly over the chosen local sets and other parameters that

\begin{equation*}
\fitmath[0pt]{q_N\leq q_*,\quad L_N\geq c_bN^\alpha,\quad a_t(N)\leq A_*N^{\mathfrak a+\delta t}\quad(s_0\leq t\leq s_1),}
\end{equation*}

\begin{equation*}
\fitmath[50pt]{\varepsilon_u(N)\leq E_TN^{\nu+\zeta u} \quad(s_0+r+p\leq u\leq s_1+r+p).}
\tag{21}
\end{equation*}
The estimate for \(a_t\)\allowbreak{} follows, for example, from \(P_u(Q_J)\leq C_GN^{\kappa_G+\delta u}\)\allowbreak{} on \([s_0+r,s_1+r]\)\allowbreak{}, with \(C_G>0\)\allowbreak{}, \(\kappa_G\in\mathbb R\)\allowbreak{}, by setting \(A_*=C_{\rm br}C_G\)\allowbreak{} and \(\mathfrak a=\kappa_G+\delta r\)\allowbreak{}. Define

\begin{equation*}
\fitmath[0pt]{B_*=C_{\rm br}E_T(2c_b)^{-p}\Psi_{s_1+r+p}(q_*),\quad d_* =\nu+\zeta(r+p)-\alpha p, \quad m_\zeta=\max\{(\zeta-\delta)s_0,(\zeta-\delta)s_1\},}
\end{equation*}

\begin{equation*}
\fitmath[50pt]{h_1=-\mathfrak a-d_*-(\delta+\zeta)s_0,\quad h_2=\tau'-\mathfrak a,\quad h_3=\tau'-2\mathfrak a-2\delta s_0-d_*-m_\zeta.}
\tag{22}
\end{equation*}
If \(h_1,h_2,h_3>0\)\allowbreak{}, then (17) holds for every integer

\begin{equation*}
\fitmath[50pt]{N\geq N_{\rm tr}:=\max\left\{1, (2A_*B_*)^{1/h_1},(8A_*)^{1/h_2}, (8A_*^2B_*)^{1/h_3}\right\}.}
\tag{23}
\end{equation*}
Use also \(N\geq N_0\)\allowbreak{} when applying Section 2. The explicit finite-scale conditions (17) remain available when one of the strict exponent inequalities in (22) is replaced by coefficient smallness. Moment growth in (21) is permitted for the buffer transfer; it does not replace the independent uniform H1 hypothesis (10).

The local inverse \(Q_J\)\allowbreak{} in this section is the inverse of the indicated principal matrix, not a compression of \(F_+^{-1}\)\allowbreak{} unless an additional identity proves that equality. By \hyperref[app:fact16]{Appendix~P}, the hybrid operator \(\mathscr H_{\rm hyb}=(\mathscr D+T)[J\cup R^+,J\cup R^+]\)\allowbreak{} on \(\mathcal D_M\cap\ell^2(J\cup R^+)\)\allowbreak{} as an operator into \(\ell^2(J\cup R^+)\)\allowbreak{} is invertible exactly when \(B_J\)\allowbreak{} is, and then

\begin{equation*}
\fitmath[50pt]{Q_J=(\mathscr H_{\rm hyb}^{-1})[J,J].}
\tag{24}
\end{equation*}
The stated high moments of the right-hand side imply (18). An \(L^2\)\allowbreak{} inverse bound on the hybrid supplies only an \(L^2\)\allowbreak{} bound in (24); the high-moment assumptions remain additional. If \(S^+=J\)\allowbreak{}, the full buffered operator on \(\mathcal D_M\cap\ell^2(O^+)\)\allowbreak{} can replace the hybrid in (24). With extra singular sites, full buffered invertibility alone does not supply the required principal inverse. Every assertion is pointwise in the parameters.

When \(E\)\allowbreak{} or \(J\)\allowbreak{} is empty the corresponding inverse statements follow the zero-dimensional conventions. An empty \(J\)\allowbreak{} cannot certify a good site because the membership condition then fails. No continuity of the sharp projections, no measure estimate, and no separation of the actual bad sites is inferred from the buffer estimate. In particular, connected components of the bare singular set \(S\)\allowbreak{} cannot be substituted for the actual bad-site subsets in H3.

\subsection*{Proof}\phantomsection\addcontentsline{toc}{subsection}{Proof}

\subsubsection*{1. Comparison of the norms in dimension three}
For \(d=(h,a)\in\mathbb Z^2\times\mathbb Z\)\allowbreak{},

\begin{equation*}
\fitmath[50pt]{\langle d\rangle\leq1+|h|_2+|a|\leq(2+\sqrt2)\langle d\rangle.}
\tag{P1}
\end{equation*}
The shell of integer vectors with \( |d|_\infty=m\)\allowbreak{}, \(m\geq1\)\allowbreak{}, contains \((2m+1)^3-(2m-1)^3=24m^2+2\)\allowbreak{} points. Consequently

\begin{equation*}
\fitmath[0pt]{M_r^2=1+\sum_{m\geq1}(24m^2+2)m^{-2r}<\infty\quad(r>3/2).}
\end{equation*}
For each pair \(i,j\)\allowbreak{}, its nonnegative weighted summand is at most the row supremum defining \(P_{s+r}(A)\)\allowbreak{}. By (P1),

\begin{equation*}
\fitmath[0pt]{|A_{ij}|\leq P_{s+r}(A)\langle i-j\rangle^{-s-r}.}
\end{equation*}
Taking the supremum on each difference diagonal, multiplying by \(\langle d\rangle^s\)\allowbreak{}, squaring, and summing gives the first inequality (1). No interchange of a sum and a supremum is used here. For empty row or column sets both sides vanish.

For a fixed row \(i\)\allowbreak{}, there is at most one possible column \(j=i-d\)\allowbreak{} for each \(d\in\mathbb Z^3\)\allowbreak{}. Thus (P1) and Cauchy--Schwarz give

\begin{equation*}
\fitmath[0pt]{\sum_j(1+\rho(i,j))^s|A_{ij}| \leq c_*^s\sum_d a_A(d)\langle d\rangle^s \leq c_*^sM_r\left(\sum_d a_A(d)^2\langle d\rangle^{2(s+r)}\right)^{1/2}.}
\end{equation*}
The identical argument for a fixed column proves the second inequality (1). Every constant is independent of cardinality, holes in the sets, and their positions. The exponent-dependent factor \(c_*^s\)\allowbreak{} has been retained.

\subsubsection*{2. The estimate of Berti and Bolle}
We apply Proposition~3.1 of Berti and Bolle \cite{BB12} with
\(b=3\), \(s_0>b/2\) and \(E\subset\mathbb Z^b\) finite.
Their Definitions~2.1 and~3.1--3.3 give the norms and the good
sites in (3). With \(\langle d\rangle=\max(1,|d|_\infty)\)
and the factor \(K_0\) in the squared norm, (2) and (H1)--(H3)
give (4) with coefficient \(1/4\).

As in \cite[(1.11)--(1.12)]{BB12}, we fix \(K_0\) large enough
for interpolation on the prescribed finite interval of indices.
The product estimate (P4) gives the coefficient \(1/2\) on
\([s_0,s_1]\), and at larger fixed indices the convolution
argument gives a constant depending on the index. We enlarge
\(K_0\) before fixing \(\Upsilon,\Theta_{\rm BB},N_0\).
Thus \(K_0\) is independent of \(N\). The proposition applies
to complex matrices on arbitrary finite subsets. Its hypotheses
require neither a particular form of the diagonal nor self-adjointness
or Toeplitz structure.

For the proof see Proposition~4.1 and Lemmas~4.1--4.3 of
\cite{BB10}, cited as reference [5] in \cite{BB12}.
The former allows subsets of \(\mathbb Z^b\times\{0,1\}\).
Fixing the last coordinate gives the scalar case.
Replacing the distance \(N\) there by \(N/2\) as in \cite{BB12}
multiplies the constant in the row estimate of Lemma~4.1 by
\(2^{s_1-s_0-b}\). The strict inequalities on the powers are
unchanged, so we can increase \(N_0\).

More explicitly, BB10 defines the rectangular matrices in Lemmas 4.1--4.3 over arbitrary subsets of the given finite coordinate set. The cluster neighborhoods are \(\Omega'_\alpha=\{i\in E:\operatorname{dist}_\infty(i,\Omega_\alpha)\leq N^2/4\}\)\allowbreak{}. They are disjoint by H3 and have diameter at most \(2N^{C_1}\)\allowbreak{}. Localizing a left inverse to these disjoint rectangular blocks preserves its left-inverse identity; each retained block is a coordinate compression, so the direct-sum operator norm is bounded by the original operator norm. This requires neither a principal-block inverse nor a rectangular index set \(E\)\allowbreak{}.

The proof uses local resolvent rows to eliminate good sites, then a rectangular reduced system on the bad sites. A left inverse of that system is obtained from the global inverse, rather than from inverses of all bad principal blocks. Bad clusters are thickened inside \(E\)\allowbreak{}; their mutually disjoint neighborhoods give a rectangular block matrix and a small remainder. Left inverses of the blocks are localized and a Neumann argument restores the remainder. Every sum and neighborhood is restricted to the given \(E\)\allowbreak{}. The sole volume estimates count lattice difference vectors or lattice points in diameter bounds; holes only reduce these counts. The calculations use absolute values of complex entries and matrix multiplication, with no reality or Toeplitz identity. This is precisely the point at which the irregular Schur lattice is admissible.

Applying BB12 with the definitions in the statement therefore gives (4). Apply the second inequality (1) at index \(s\)\allowbreak{}, (4) at \(t=s+r\)\allowbreak{}, and the first inequality (1) to \(W^\circ\)\allowbreak{} at \(t=s+r\)\allowbreak{}. This proves (5). In particular the scale factor from the first term is \((N')^{\tau'+\delta r+\delta s}\)\allowbreak{}, not \((N')^{\tau'+s}\)\allowbreak{}. The fixed regularity loss \(2r\)\allowbreak{} affects the high interaction moment and the intercept of the scale exponent, not its slope in \(s\)\allowbreak{}.

\subsubsection*{3. The interaction matrix and the inverse on the disk}
We use the statement in \hyperref[app:fact07]{Appendix~G}, parts 1--4, with its time index set \(\mathcal K_M\)\allowbreak{}. Its radial-fibre assertion says that for fixed \((k,\ell)\)\allowbreak{} there is at most one singular \(n\)\allowbreak{}. Its finite-cutoff assertion says that \(S\)\allowbreak{} is finite. Thus sending the coordinate vector at \((k,\ell,n)\in S\)\allowbreak{} to the coordinate vector at \((k,\ell)\in E\)\allowbreak{} is a unitary map \(\ell^2(S)\to\ell^2(E)\)\allowbreak{}. It preserves every entry and the base metric \(\rho\)\allowbreak{}. No sum over forgotten radial labels remains. Both angular signs remain distinct lattice coordinates. The fact also gives \(|\ell|\leq\sqrt{\kappa_M+\Theta}\)\allowbreak{} on \(S\)\allowbreak{}; combined with \(|k|_\infty\leq M\)\allowbreak{}, this proves (12) is sufficient.

For the ambient norm, selecting \(\sigma=0\)\allowbreak{} and deleting the radial factor \((1+|n-n'|)^\beta\geq1\)\allowbreak{} bounds \(P_u(W)\)\allowbreak{} by \(|W|_u\)\allowbreak{}. Removing diagonal entries cannot increase any absolute row/column sum. The estimates for \(G_R\)\allowbreak{} and \(W\)\allowbreak{} in parts 2--3 of the cited fact give exactly (8) and the first chain in (9). Apply the first bridge (1) at exponent \(u\)\allowbreak{} to obtain the last bound in (9). In particular \(u=s_1\)\allowbreak{} gives (10). If \(\varepsilon_0\leq e_0<\Theta\)\allowbreak{} and \(\varepsilon_{s_1+r}\leq e_*\)\allowbreak{}, replace \(\varepsilon_0\)\allowbreak{} by \(e_0\)\allowbreak{}, \(\varepsilon_{s_1+r}\)\allowbreak{} by \(e_*\)\allowbreak{}, \(q\)\allowbreak{} by \(e_0/\Theta\)\allowbreak{}, and \(g_{\rm low}\)\allowbreak{} by \((\Theta-e_0)^{-1}\)\allowbreak{} in (8). All coefficients in the series are nonnegative. This yields one finite constant independent of \(M,N,\omega,\vartheta\)\allowbreak{} and the position of \(E\)\allowbreak{}, whenever the given bounds themselves are uniform. It does not yield a uniform constant from moments whose bounds grow without control as \(N\)\allowbreak{} varies.

For clarity, the compression identity (11) also has a direct domain verification. Since \(|\omega\cdot k+\vartheta|^2\leq\kappa_M\)\allowbreak{}, \(\mu_z^2=d_z+(\omega\cdot k+\vartheta)^2\)\allowbreak{} shows that the maximal diagonal domain \(\{v\in\ell^2:(d_zv_z)_z\in\ell^2\}\)\allowbreak{} is (6). The domain-to-Sobolev identification is part 4 of \hyperref[app:fact07]{Appendix~G}: the Dirichlet Laplacian domain is \(H^2\cap H_0^1\)\allowbreak{}, and its graph norm is the spatial coefficient norm with squared weight \(\mu_z^4\)\allowbreak{}. The time cutoff is finite. Coordinate restrictions preserve this spectral domain, hence the same maximal-domain statement holds on \(R^+\)\allowbreak{}, \(O^+\)\allowbreak{}, and \(J\cup R^+\)\allowbreak{}. It splits as \(\mathcal D_{M,R}\oplus\ell^2(S)\)\allowbreak{}, where \(\mathcal D_{M,R}=\mathcal D_M\cap\ell^2(R)\)\allowbreak{}; the second factor has no domain restriction because \(S\)\allowbreak{} is finite. By the cited fact, \(L_R=\mathscr D_R+T_{RR}:\mathcal D_{M,R}\to\ell^2(R)\)\allowbreak{} is bijective and \(G_R\)\allowbreak{} takes values in \(\mathcal D_{M,R}\)\allowbreak{}. On this domain, in the order \(R,S\)\allowbreak{},

\begin{equation*}
\fitmath[50pt]{\mathscr H=
 \begin{pmatrix}I&0\\T_{SR}G_R&I\end{pmatrix}
 \begin{pmatrix}L_R&0\\0&F\end{pmatrix}
 \begin{pmatrix}I&G_RT_{RS}\\0&I\end{pmatrix}.}
\tag{P2}
\end{equation*}
The right triangular map preserves the stated domain in both directions: its added term is \(G_RT_{RS}v_S\in\mathcal D_{M,R}\)\allowbreak{}, and changing its sign gives the inverse. The left triangular map and its inverse are bounded on the target Hilbert space. Matrix multiplication on the domain in (P2) gives the original blocks \(L_R,T_{RS},T_{SR},\mathscr D_S+T_{SS}\)\allowbreak{}, because \(L_RG_R=I\)\allowbreak{} and \(F+T_{SR}G_RT_{RS}=\mathscr D_S+T_{SS}\)\allowbreak{}.

If \(\mathscr H\)\allowbreak{} is invertible and \(f_S\in\ell^2(S)\)\allowbreak{}, solve \(\mathscr H(v_R,v_S)=(0,f_S)\)\allowbreak{}. The first block equation forces \(v_R=-G_RT_{RS}v_S\)\allowbreak{}; the second is \(Fv_S=f_S\)\allowbreak{}. If \(Fv_S=0\)\allowbreak{}, this same formula produces a vector in the domain and kernel of \(\mathscr H\)\allowbreak{}, so \(v_S=0\)\allowbreak{}. Thus \(F\)\allowbreak{} is bijective and its inverse is the indicated compression of \(\mathscr H^{-1}\)\allowbreak{}. Both coordinate projection and inclusion have norm at most one, proving the inequality in (11). The empty case obeys the zero-dimensional conventions: if \(S\)\allowbreak{} is empty, \(F\)\allowbreak{} is the unique map on the zero space and the identity reduces to the regular inverse. The self-adjoint spectral calculus identifies the inverse norm with the reciprocal distance of its spectrum from zero. This proves the stated spectral sufficient condition. The unitary identification with \(E\)\allowbreak{} introduces no further constant. Conditions (10), (11), the explicit diameter bound, and the separately given H3 now verify every hypothesis of the finite-matrix assertion in Section 2.

\subsubsection*{4. Perturbation of the local inverse}
We first prove the finite-matrix product estimate needed for this section; it is an internal step in the present proposition. Extend each entry by zero outside its coordinate sets, as in Section 1. For composable matrices \(U,V\)\allowbreak{}, their difference-diagonal envelopes satisfy

\begin{equation*}
\fitmath[50pt]{a_{UV}(d)\leq\sum_{e\in\mathbb Z^3}a_U(e)a_V(d-e).}
\tag{P3}
\end{equation*}
Indeed in a fixed entry \((UV)_{ij}\)\allowbreak{}, each intermediate coordinate has one difference \(e=i-h\)\allowbreak{}, and the absolute value of that summand is at most \(a_U(e)a_V(d-e)\)\allowbreak{}; taking the supremum over \(i-j=d\)\allowbreak{} proves the inequality. Since \(\langle d\rangle\leq\langle e\rangle+\langle d-e\rangle\)\allowbreak{}, for \(t\geq0\)\allowbreak{}

\begin{equation*}
\fitmath[0pt]{\langle d\rangle^t\leq 2^{(t-1)_+}(\langle e\rangle^t+\langle d-e\rangle^t).}
\end{equation*}
The elementary convolution estimate \(\|f*g\|_{\ell^2}\leq\|f\|_{\ell^2}\|g\|_{\ell^1}\)\allowbreak{} follows by the triangle inequality in \(\ell^2\)\allowbreak{} applied to the sum of translates of \(f\)\allowbreak{}, first for finite sums and then by convergence. Cauchy--Schwarz also gives \(\|a_U\|_{\ell^1}\leq M_{s_0}D_{s_0}(U)/\sqrt{K_0}\)\allowbreak{}. Consequently (P3) yields, for \(s_0\leq t\leq s_1\)\allowbreak{},

\begin{equation*}
\fitmath[50pt]{D_t(UV)\leq \frac{2^{(t-1)_+}M_{s_0}}{\sqrt{K_0}} \{D_t(U)D_{s_0}(V)+D_{s_0}(U)D_t(V)\} \leq\tfrac12\{D_t(U)D_{s_0}(V)+D_{s_0}(U)D_t(V)\}.}
\tag{P4}
\end{equation*}
This is the reason for the fixed normalization of \(K_0\)\allowbreak{} in Section 2. At \(t=s_0\)\allowbreak{}, it implies \(D_{s_0}(UV)\leq D_{s_0}(U)D_{s_0}(V)\)\allowbreak{}. The row and column sums of \(U\)\allowbreak{} are bounded by \(\sum_d a_U(d)\leq M_{s_0}D_{s_0}(U)/\sqrt{K_0}\)\allowbreak{}. The unweighted Schur estimate therefore gives

\begin{equation*}
\fitmath[50pt]{\|U\|_{\ell^2\to\ell^2} \leq M_{s_0}D_{s_0}(U)/\sqrt{K_0}\leq D_{s_0}(U).}
\tag{P5}
\end{equation*}
There is no dependence on the number or shape of the coordinates.

Discarding the factor \(1/2\)\allowbreak{} in (P4), but retaining submultiplicativity at \(s_0\)\allowbreak{}, induction on the number \(j\geq1\)\allowbreak{} of factors proves

\begin{equation*}
\fitmath[50pt]{D_t(U_1\cdots U_j)\leq \sum_{i=1}^j D_t(U_i)\prod_{h\ne i}D_{s_0}(U_h).}
\tag{P6}
\end{equation*}
For the induction step, apply (P4) to \((U_1\cdots U_{j-1})U_j\)\allowbreak{}, bound its first high norm by the induction hypothesis, and bound its first low norm by the product of all its low norms. This produces exactly the displayed sum after dropping \(1/2\)\allowbreak{}.

Apply the buffer comparison (B1) in \hyperref[app:fact16]{Appendix~P} with its moment exponent \(s=t+r\)\allowbreak{} and its tail exponent \(p\)\allowbreak{}. Hypothesis (13) is precisely that proposition's buffer hypothesis, and its regular inverses and principal Schur matrices are the matrices defined here. It follows that

\begin{equation*}
\fitmath[0pt]{|\Delta_J|_{t+r}\leq(1+2L)^{-p} \varepsilon_{t+r+p}\Psi_{t+r+p}(q).}
\end{equation*}
Selecting \(\sigma=0\)\allowbreak{}, dropping the radial factor, and using the first bridge (1) gives \(D_t(\Delta_J)\leq e_t\)\allowbreak{}. This proves the error assertion preceding (15), including all real \(t\)\allowbreak{} in the stated interval.

Set \(a=a_{s_0}\)\allowbreak{}, \(e=e_{s_0}\)\allowbreak{} temporarily within this proof, so \(\eta_J=ae\)\allowbreak{}. By (P4)--(P5), \(\|Q_J\Delta_J\|_{\ell^2\to\ell^2}\leq ae<1\)\allowbreak{}. Because \(A_J=B_J(I+Q_J\Delta_J)\)\allowbreak{}, its inverse is the convergent series

\begin{equation*}
\fitmath[50pt]{Q=\sum_{m=0}^{\infty}(-Q_J\Delta_J)^m Q_J.}
\tag{P7}
\end{equation*}
Low-norm submultiplicativity bounds its \(m\)\allowbreak{}-th summand by \(a\eta_J^m\)\allowbreak{}, giving the first estimate of (15). For \(m\geq1\)\allowbreak{}, (P6), applied to the \(m+1\)\allowbreak{} factors \(Q_J\)\allowbreak{} and the \(m\)\allowbreak{} factors \(\Delta_J\)\allowbreak{} in that summand, bounds its high norm by

\begin{equation*}
\fitmath[50pt]{(m+1)a_t\eta_J^m + m a^2e_t\eta_J^{m-1}.}
\tag{P8}
\end{equation*}
These are polynomial expressions in the nonnegative low bounds; for \(m=1\)\allowbreak{} the last power is one even if \(\eta_J=0\)\allowbreak{}. The term \(m=0\)\allowbreak{} has high norm at most \(a_t\)\allowbreak{}. Since \(\sum_{m\geq0}(m+1)\eta_J^m=(1-\eta_J)^{-2}\)\allowbreak{} and \(\sum_{m\geq1}m\eta_J^{m-1}=(1-\eta_J)^{-2}\)\allowbreak{}, the series converges in every \(D_t\)\allowbreak{} under consideration and proves the second estimate of (15). Summing only \(m\geq1\)\allowbreak{} gives both estimates in (16). All the high-norm arguments are consequences of a single low contraction; they do not impose \(a_te_t<1\)\allowbreak{}.

When \(\eta_J\leq1/2\)\allowbreak{}, the high bound in (15) is at most \(4a_t+4a_{s_0}^2e_t\)\allowbreak{}, proving (17). The three separate geometric conditions stated after (17) are exactly those in definition (3), so they make this matrix estimate a local-good certificate for the site. The first bridge proves (18), the second bridge at exponent \(s\)\allowbreak{} applied to (15) at exponent \(s+r\)\allowbreak{} proves (19), and the same bridge applied to (3) proves (20). This checks both conversions explicitly: the moments used before the two conversions are \(s+2r\)\allowbreak{} for the given inverse and \(s+2r+p\)\allowbreak{} for the potential. The scale exponent in (20) has slope \(\delta\)\allowbreak{} in \(s\)\allowbreak{}.

For the uniform scale claim, monotonicity of \(\Psi_u(q)\)\allowbreak{} in both \(u\geq0\)\allowbreak{} and \(q\in[0,1)\)\allowbreak{}, and \(1+2L_N\geq2c_bN^\alpha\)\allowbreak{}, give from (14) and (21)

\begin{equation*}
\fitmath[50pt]{e_t(N)\leq B_*N^{d_*+\zeta t}.}
\tag{P9}
\end{equation*}
Thus, for every real \(t\in[s_0,s_1]\)\allowbreak{},

\begin{equation*}
\fitmath[0pt]{\eta_J\leq A_*B_*N^{-h_1},\qquad \frac{4a_t}{N^{\tau'+\delta t}}\leq4A_*N^{-h_2},}
\end{equation*}

\begin{equation*}
\fitmath[50pt]{\frac{4a_{s_0}^2e_t}{N^{\tau'+\delta t}} \leq4A_*^2B_* N^{2\mathfrak a+2\delta s_0+d_*-\tau'+(\zeta-\delta)t} \leq4A_*^2B_*N^{-h_3}.}
\tag{P10}
\end{equation*}
The last inequality holds uniformly on the entire interval because the maximum of its affine exponent in \(t\)\allowbreak{} occurs at one endpoint; this is exactly the definition of \(m_\zeta\)\allowbreak{}. Threshold (23) makes the first quantity at most \(1/2\)\allowbreak{}, and makes each of the last two quantities at most \(1/2\)\allowbreak{}. Their sum proves all of (17). Formula (18) gives the stated example of \(A_*\)\allowbreak{} and \(\mathfrak a\)\allowbreak{} directly, including the additional intercept \(\delta r\)\allowbreak{}.

Finally (24), including its specified domain, is (C2) of \hyperref[app:fact16]{Appendix~P}. Its (C1) covers the full buffered alternative when \(S^+=J\)\allowbreak{}. The same fact expressly distinguishes \(F_+[J,J]^{-1}\)\allowbreak{} from a compression of \(F_+^{-1}\)\allowbreak{} with additional singular sites. No step in the proof has given the high moments of \(Q_J\)\allowbreak{} from an operator-norm estimate, or given the geometric site certificate from the regular buffer alone.

When \(J=\varnothing\) the matrices and their inverses act on
the zero space. To certify a site one must still have \(i\in J\).
The domains in (24) retain every radial index over the indicated
base points. Condition (H3) concerns the bad sites of (3).
Separation of the singular components alone would not suffice.

\section{Variation of local inverses with the potential}\label{app:fact09}
We compare two potentials at a fixed frequency and shift. The
singular sites are then the same for both potentials. In each
Schur complement we eliminate the regular sites belonging to
the given restriction of the operator.

\phantomsection\addcontentsline{toc}{subsection}{Statement}
\subsubsection*{1. Coordinate restrictions and their Schur complements}
Let \(D\) be the open unit disk and give \(\mathbb T^2\) normalized
Haar measure. In the complex orthonormal Dirichlet Fourier--Bessel basis
retain all angular indices \(\ell\in\mathbb Z\) and all radial indices
\(n\in\mathbb N=\{1,2,\ldots\}\). Let \(j_{m,n}\) be the \(n\)-th
positive zero of \(J_m\). Fix an integer \(M\ge0\) and set
\(Z_M=\{k\in\mathbb Z^2:|k|_\infty\le M\}\times\mathbb Z\times\mathbb N\).
For \(z=(k,\ell,n)\) put

\begin{equation*}
\fitmath[0pt]{\begin{gathered}
\mu _{z}=(1+j_{|\ell |,n}^{2})^{1/2}, b_{z}=(k,\ell),\\
d_{z}=\mu _{z}^{2}-(\omega  \cdot  k+\theta)^{2},\\
\rho (z,z')=|k-k'|_{2}+|\ell -\ell '|,
\end{gathered}}
\end{equation*}
where \(\omega\in\mathbb R^{2}\)\allowbreak{} and \(\theta\)\allowbreak{} in \(\mathbb R\) are fixed when comparing two potentials. Fix \(0<\Theta \le 1\)\allowbreak{}, \(0\le \beta <1\)\allowbreak{}, and \(0<q_{\ast}<1\)\allowbreak{}. Define

\begin{equation*}
\fitmath[0pt]{S=\{z \in  Z_{M}: |d_{z}|\le \Theta\}, R=Z_{M}\setminus S.}
\end{equation*}
For a matrix \(C\) between coordinate subsets of \(Z_M\) and
\(s\ge0\), let \(|C|_s\) be the maximum, over \(\sigma\in\{0,2\}\),
of the absolute row and column sums with weight

\begin{equation*}
\fitmath[0pt]{(1+\rho (z,z'))^{s} (1+|n-n'|)^{\beta} (\mu _{z}/\mu _{z'})^{\sigma}.}
\end{equation*}
Extension by zero is only a convention for these norms. Let T,T' be bounded self-adjoint matrices on \(\ell ^{2}(Z_{M})\)\allowbreak{}, with

\begin{equation*}
\fitmath[0pt]{|T|_{0}, |T'|_{0} \le  q_{\ast} \Theta .}
\end{equation*}
Every high moment used below is separately assumed finite. Write \(\Delta T=T'-T\)\allowbreak{}, \(d_s^T=|\Delta T|_s\), and \(H_{s}=|T|_{s}+|T'|_{s}\)\allowbreak{}.

For any fixed coordinate set \(A\subset Z_M\), put
\(S_A=A\cap S\), \(R_A=A\cap R\). Denote by \(P_I\) the projection
onto the coordinates in \(I\). For \(\sigma=0,2\) set

\begin{equation*}
\fitmath[0pt]{\begin{gathered}
H_{\sigma ,A}=\{v\text{ supported in }A: \sum  \mu _{z}^{2\sigma}|v_{z}|^{2}<\infty\},\\
D_{\sigma ,A}=\{v \in  H_{\sigma ,A}: (d_zv_z)\in H_{\sigma,A}\}.
\end{gathered}}
\end{equation*}
On these domains set \(H_A(T)=\operatorname{diag}(d_z)_{z\in A}+T[A,A]\), and define

\begin{equation*}
\fitmath[0pt]{\begin{gathered}
G_{A}(T)=(\operatorname{diag}(d_{z})_{z \in  R_{A}}+T[R_{A},R_{A}])^{-1},\\
W_{A}(T)=T[S_{A},S_{A}]-T[S_{A},R_{A}]G_{A}(T)T[R_{A},S_{A}],\\
F_{A}(T)=\operatorname{diag}(d_{z})_{z \in  S_{A}}+W_{A}(T).
\end{gathered}}
\end{equation*}
The inverses \(G_{A}(T)\)\allowbreak{},\(G_{A}(T')\)\allowbreak{} exist on both indicated Hilbert spaces, are consistent on \(H_{2,R_{A}}\)\allowbreak{}, and map into their corresponding maximal domains. In particular \(D_{0,A}\)\allowbreak{} is the coordinate subspace of \(\Pi _{M} L^{2}(T^{2};H^{2}(D) \cap  H_{0}^{1}(D))\)\allowbreak{} given by \(\sum _{z \in  A} \mu _{z}^{4} |v_{z}|^{2}<\infty\)\allowbreak{}. No higher Dirichlet compatibility condition is inserted. The \(H_{2}\)\allowbreak{} realization has its own maximal domain; it is not identified with \(D_{0,A}\)\allowbreak{}.

All assertions below hold simultaneously for any collection of such fixed A, with constants independent of cardinality, shape, position, M, \(\omega\)\allowbreak{} and \(\theta\)\allowbreak{}. Sets A may have holes. At different parameter values the sets may be chosen differently, but each comparison uses the same A and the same true S/R on its two sides.

\subsubsection*{2. A difference estimate for the Schur complement}
For \(s\ge 0\)\allowbreak{} and \(0\le q<1\)\allowbreak{} define the convergent series

\begin{equation*}
\fitmath[0pt]{\begin{gathered}
\Phi _{s}(q)=\sum _{m\ge 1} m^{\max (s,1)} q^{m-1},\\
\Phi _{s}'(q)=\sum _{m\ge 2} m^{\max (s,1)}(m-1)q^{m-2}.
\end{gathered}}
\end{equation*}
The prime denotes the derivative of this explicitly defined series. For every \(s\ge 0\)\allowbreak{} with the displayed moments finite,

\begin{equation*}
\fitmath[50pt]{\begin{gathered}
|F_{A}(T')-F_{A}(T)|_{s} = |W_{A}(T')-W_{A}(T)|_{s}\\
\le  \Phi _{s}(q_{\ast}) d_{s}^{T}\\
+ \Theta ^{-1} \Phi _{s}'(q_{\ast}) H_{s} d_{0}^{T}.
\end{gathered}}
\tag{S1}
\end{equation*}
The sharper low estimate is

\begin{equation*}
\fitmath[50pt]{|W_{A}(T')-W_{A}(T)|_{0} \le  (1-q_{\ast})^{-2} d_{0}^{T}.}
\tag{S2}
\end{equation*}
The constants in (S1) use only s, \(\Theta\)\allowbreak{} and \(q_{\ast}\)\allowbreak{}; in particular no high norm is required to be small. The identities underlying these estimates, with all blocks relative to \(S_{A}\)\allowbreak{},\(R_{A}\)\allowbreak{}, are

\begin{equation*}
\fitmath[0pt]{G_{A}(T')-G_{A}(T)=-G_{A}(T') \Delta  T[R_{A},R_{A}] G_{A}(T),}
\end{equation*}

\begin{equation*}
\fitmath[50pt]{\begin{gathered}
\Delta  W_{A}=\Delta  T_{SS}\\
-\Delta  T_{SR} G_{A}(T') T'_{RS}\\
-T_{SR} G_{A}(T') \Delta  T_{RS}\\
+T_{SR} G_{A}(T') \Delta  T_{RR} G_{A}(T) T_{RS}.
\end{gathered}}
\tag{S3}
\end{equation*}
They are identities of the actual closed-domain inverses, not just formal products of entries.

For \(J\subset S_A\) let \(B=F_A(T)[J,J]\),
\(B'=F_A(T')[J,J]\). Restriction preserves (S1)--(S2).
When it exists, \(B^{-1}\) is the \((J,J)\) block of
\(H_{J\cup R_A}(T)^{-1}\). If \(J\ne S_A\), it need not coincide
with the corresponding block of \(F_A(T)^{-1}\) or \(H_A(T)^{-1}\).
In both potentials the eliminated set is \(R_A\).

\subsubsection*{3. Stability of the inverse estimates}
By \hyperref[app:fact07]{Appendix~G}, \(b\) is injective on \(S\).
We identify \(J\) with the finite subset \(b(J)\) of \(\mathbb Z^3\).
For \(v\in\mathbb Z^3\) write
\(\langle v\rangle=\max(1,|v|_\infty)\) and put

\begin{equation*}
\fitmath[0pt]{\begin{gathered}
a_{C}(v)=\sup _{i-j=v}|C_{ij}|,\\
D_{t}(C)=(K_{0} \sum _{v \in  \mathbb Z^{3}} a_{C}(v)^{2} \langle v\rangle^{2t})^{1/2}.
\end{gathered}}
\end{equation*}
An empty supremum of nonnegative numbers is zero. Fix real numbers \(s_{1}\ge s_{0}>3/2\)\allowbreak{} and \(r>3/2\)\allowbreak{}, and choose \(K_{0}>0\)\allowbreak{} with

\begin{equation*}
\fitmath[0pt]{\begin{gathered}
\sqrt{K_{0}}\ge 2^{1+\max (s_{1}-1,0)} M_{s_{0}},\\
M_{v}=(\sum _{d \in  \mathbb Z^{3}}\langle d\rangle^{-2v})^{1/2} \text{ for } v>3/2.
\end{gathered}}
\end{equation*}
This is one normalization used throughout. Put \(C_{br}=\sqrt{K_{0}} M_{r}\)\allowbreak{}. For \(s_{0}\le t\le s_{1}\)\allowbreak{} define the numerical upper bounds

\begin{equation*}
\fitmath[50pt]{e_{t}=C_{br} [\Phi _{t+r}(q_{\ast}) d_{t+r}^{T} +\Theta ^{-1}\Phi _{t+r}'(q_{\ast}) H_{t+r} d_{0}^{T}].}
\tag{S4}
\end{equation*}
Then \(D_{t}(B'-B)\le e_{t}\)\allowbreak{}. Suppose B is invertible, \(Q=B^{-1}\)\allowbreak{}, and \(D_{t}(Q)\le a_{t}\)\allowbreak{} for \(s_{0}\le t\le s_{1}\)\allowbreak{}. Put \(a=a_{s_{0}}\)\allowbreak{} and \(\eta =a e_{s_{0}}\)\allowbreak{}. If \(\eta <1\)\allowbreak{} then \(Q'=(B')^{-1}\)\allowbreak{} exists and

\begin{equation*}
\fitmath[50pt]{\begin{gathered}
D_{s_{0}}(Q') \le  a/(1-\eta),\\
D_{t}(Q') \le  (a_{t}+a^{2}e_{t})/(1-\eta)^{2}, (S5)\\
D_{s_{0}}(Q'-Q) \le  a \eta /(1-\eta),\\
D_{t}(Q'-Q) \le  a_{t}[(1-\eta)^{-2}-1]\\
+a^{2}e_{t}/(1-\eta)^{2}.
\end{gathered}}
\tag{S6}
\end{equation*}
In particular let \(N\ge 1\)\allowbreak{}, \(\tau '\ge 0\)\allowbreak{} and \(\delta \ge 0\)\allowbreak{} be real numbers with N an integer, and let \(0<c<c_{1}<1\)\allowbreak{}. Write

\begin{equation*}
\fitmath[0pt]{\begin{gathered}
B_{t}(N)=N^{\tau '+\delta  t},\\
\xi =(c_{1}-c)/(4 c c_{1}).
\end{gathered}}
\end{equation*}
Suppose \(D_{t}(Q)\le c B_{t}(N)\)\allowbreak{} for \(t=s_{0},s_{1}\)\allowbreak{}. The two sufficient conditions

\begin{equation*}
\fitmath[50pt]{\begin{gathered}
e_{t} \le  \xi  N^{-\tau '-2\delta  s_{0}+\delta  t}\\
\text{ for } t=s_{0},s_{1}
\end{gathered}}
\tag{S7}
\end{equation*}
imply

\begin{equation*}
\fitmath[50pt]{\begin{gathered}
D_{t}(Q') \le  c_{1} N^{\tau '+\delta  t}\\
\text{ for every }t \in  [s_{0},s_{1}].
\end{gathered}}
\tag{S8}
\end{equation*}
If \(s_{1}=s_{0}\)\allowbreak{} only one condition is needed. Thus the strict local-good inverse margin survives; neither a loss \(N^{t}\)\allowbreak{} from finite support nor a high-norm contraction enters this statement.

For any fixed ambient \(E=b(S_{A})\)\allowbreak{}, a local-good witness additionally requires i in \(b(J)\)\allowbreak{}, \(\operatorname{diam}_{\infty}(b(J))\le 4N\)\allowbreak{}, and \(\operatorname{dist}_{\infty}(i,E\setminus b(J))\ge N/2\)\allowbreak{}. These properties are unchanged in this comparison, and (S8) preserves the witness. A diagonal-good condition \(|F_{A}(T)_{ii}|\ge \Theta _{BB}+\kappa\)\allowbreak{}, with \(\Theta _{BB}\ge 0\)\allowbreak{} and \(\kappa >0\)\allowbreak{}, is preserved at threshold \(\Theta _{BB}\)\allowbreak{} if \((1-q_{\ast})^{-2}d_{0}^{T}\le \kappa\)\allowbreak{}; a strict inequality in either of these two margin conditions gives a strict resulting diagonal inequality. No stability at a zero initial margin is claimed.

An explicit smallness threshold follows by setting

\begin{equation*}
\fitmath[0pt]{C_{\ast}=C_{br} \max \{\Phi _{s_{1}+r}(q_{\ast}), \Theta ^{-1}\Phi _{s_{1}+r}'(q_{\ast})\}.}
\end{equation*}
It suffices in (S7) that, for \(t=s_{0},s_{1}\)\allowbreak{},

\begin{equation*}
\fitmath[50pt]{\begin{gathered}
d_{t+r}^{T} + H_{t+r}d_{0}^{T}\\
\le  (\xi /C_{\ast}) N^{-\tau '-2\delta  s_{0}+\delta  t}.
\end{gathered}}
\tag{S9}
\end{equation*}
Here is a power-law version with all exponents visible. Suppose, for \(u=s_{0}+r,s_{1}+r\)\allowbreak{},

\begin{equation*}
\fitmath[0pt]{\begin{gathered}
d_{u}^{T}\le D N^{-a_{\ast}+\zeta  u},\\
H_{u}\le H N^{\nu +\zeta  u}, d_{0}^{T}\le D_{0} N^{-b_{\ast}},
\end{gathered}}
\end{equation*}
where \(D,H,D_{0}\ge 0\)\allowbreak{}, \(\zeta \ge 0\)\allowbreak{} and \(a_{\ast}\)\allowbreak{},\(b_{\ast}\)\allowbreak{},\(\nu\)\allowbreak{} are real. Set

\begin{equation*}
\fitmath[0pt]{\begin{gathered}
m_{\zeta}=\max \{(\zeta -\delta)s_{0},(\zeta -\delta)s_{1}\},\\
h_{1}=a_{\ast}-\tau '-2\delta  s_{0}-\zeta  r-m_{\zeta},\\
h_{2}=b_{\ast}-\nu -\tau '-2\delta  s_{0}-\zeta  r-m_{\zeta}.
\end{gathered}}
\end{equation*}
If \(h_{1},h_{2}>0\)\allowbreak{}, (S8) holds whenever

\begin{equation*}
\fitmath[50pt]{N\ge \max \{1,(2C_{\ast}D/\xi)^{1/h_{1}}, (2C_{\ast}H D_{0}/\xi)^{1/h_{2}}\}.}
\tag{S10}
\end{equation*}
These bounds concern increments. They do not require \(\tau\)\allowbreak{}' to exceed the inverse exponent \(\tau\)\allowbreak{}' or demand smallness of all high moments.

\subsubsection*{4. Summation of the changes at a fixed scale}
Keep N,A,J,\(\omega\)\allowbreak{},\(\theta\)\allowbreak{} fixed. Let \(T_{j}\)\allowbreak{}, \(j=p,p+1\)\allowbreak{},..., be given self-adjoint potentials on the same \(Z_{M}\)\allowbreak{} with \(|T_{j}|_{0}\le q_{\ast}\Theta\)\allowbreak{}. Set

\begin{equation*}
\fitmath[0pt]{\begin{gathered}
d_{j,u}=|T_{j+1}-T_{j}|_{u},\\
H_{j,u}=|T_{j}|_{u}+|T_{j+1}|_{u},\\
e_{j,t}=C_{br} [\Phi _{t+r}(q_{\ast}) d_{j,t+r} +\Theta ^{-1}\Phi _{t+r}'(q_{\ast}) H_{j,t+r}d_{j,0}].
\end{gathered}}
\end{equation*}
Assume that \((F_A(T_p)[J,J])^{-1}\) has margin \(c\) at both
endpoint indices \(s_0,s_1\). If

\begin{equation*}
\fitmath[50pt]{\begin{gathered}
\sum _{j\ge p} e_{j,t}\\
\le \xi  N^{-\tau '-2\delta  s_{0}+\delta  t}, t=s_{0},s_{1},
\end{gathered}}
\tag{S11}
\end{equation*}
then every subsequent inverse \((F_A(T_m)[J,J])^{-1}\), \(m\ge p\),
has margin \(c_1\) in (S8). This fixed certificate requires no new
exclusion. One sufficient schedule is to take any nonnegative \(w_j\)
with \(\sum_{j\ge p}w_j\le1\), for example \(w_j=2^{-(j-p+1)}\), and impose

\begin{equation*}
\fitmath[50pt]{\begin{gathered}
d_{j,t+r}+H_{j,t+r}d_{j,0}\\
\le (\xi /C_{\ast}) w_{j} N^{-\tau '-2\delta  s_{0}+\delta  t}\\
\text{ for } j\ge p \text{ and } t=s_{0},s_{1}.
\end{gathered}}
\tag{S12}
\end{equation*}
The same conclusion holds for any family of certificates satisfying these assumptions uniformly. Assumption (S11) also implies convergence of \(T_{j}\)\allowbreak{} in \(|\cdot|_{s_{1}+r}\)\allowbreak{} to a self-adjoint \(T_{\infty}\)\allowbreak{} with the same low bound, and the conclusion includes that limit. Changing the time cutoff, A, or its regular set is an additional comparison, not given by (S11). No Newton increments are constructed here.

There is also an explicit simultaneous version for many old scales. Let integers \(N_{j}\)\allowbreak{} satisfy \(N_{j+1}\ge 2N_{j}\)\allowbreak{}. For each p let a fixed old certificate at scale \(N_{p}\)\allowbreak{} have initial margin c, its own fixed ambient \(A_{p}\)\allowbreak{} and principal set \(J_{p}\)\allowbreak{}, and the common low bound at every subsequent stage. All comparisons for that p take place in one common ambient time space containing \(A_{p}\)\allowbreak{}. Suppose the bounds in the paragraph preceding (S10) hold for every \(j\ge p\)\allowbreak{}, with N replaced by \(N_{j}\)\allowbreak{} and \(d_{u}^{T}\)\allowbreak{},\(H_{u}\)\allowbreak{},\(d_{0}^{T}\)\allowbreak{} replaced by the corresponding successive restricted moments \(d_{j,u}\)\allowbreak{},\(H_{j,u}\)\allowbreak{},\(d_{j,0}\)\allowbreak{}, uniformly in p. In addition to \(h_{1},h_{2}>0\)\allowbreak{} assume

\begin{equation*}
\fitmath[0pt]{\begin{gathered}
g_{1}=a_{\ast}-\zeta (s_{1}+r)>0,\\
g_{2}=b_{\ast}-\nu -\zeta (s_{1}+r)>0.
\end{gathered}}
\end{equation*}
Then all old certificates retain margin \(c_{1}\)\allowbreak{} at all later stages if

\begin{equation*}
\fitmath[50pt]{N_{0}\ge \max \{1, [2C_{\ast}D/(\xi (1-2^{-g_{1}}))]^{1/h_{1}}, [2C_{\ast}H D_{0}/(\xi (1-2^{-g_{2}}))]^{1/h_{2}}\}.}
\tag{S12a}
\end{equation*}
This conclusion still assumes the initial certificate at each new scale and the uniform restricted increment bounds. It only prevents the repeated loss of certificates already given.

\subsubsection*{5. Spectral gaps and the endpoints of the excluded sets}
Fix \(I\subset Z_M\) and two real bounded potentials \(V,V'\)
on \(\mathbb T^2\times D\). On \(D_{0,I}\) define

\begin{equation*}
\fitmath[0pt]{\begin{gathered}
H_{I}(V,\theta)=\operatorname{diag}(\mu _{z}^{2}-(\omega  \cdot  k+\theta)^{2})_{z \in  I}\\
+P_{I} \Pi _{M} M_{V} \Pi _{M} P_{I},
\end{gathered}}
\end{equation*}
where \(M_{V}\)\allowbreak{} is multiplication by V. This section does not require the weighted-moment or low-smallness assumptions of Sections 1--4. These operators are self-adjoint, bounded below and have compact resolvent, retaining all spatial indices that lie in I. For I nonempty put \(g_{I}(V,\theta)=\operatorname{dist}(0,\operatorname{spectrum}(H_{I}(V,\theta)))\)\allowbreak{}. Then

\begin{equation*}
\fitmath[50pt]{|g_{I}(V',\theta)-g_{I}(V,\theta)|\le \| V'-V\| _{L-\infty}.}
\tag{S13}
\end{equation*}
For I empty set the gap equal to \(+\infty\)\allowbreak{} and all its bad sets empty; (S13) is replaced by this convention, avoiding \(\infty-\infty\)\allowbreak{}.

Let \(J_\theta\) be any real shift window. The potentials may depend
on \(\theta\). Assume that
\(\sup_{\theta\in J_\theta}\|V'(\theta)-V(\theta)\|_\infty\le v_\ast\),
where \(v_\ast\ge0\). For \(h\ge0\) define

\begin{equation*}
\fitmath[0pt]{\begin{gathered}
B_{<}(V,h)=\{\theta  \in  J_{\theta}:g_{I}(V(\theta),\theta)<h\},\\
B_{<}=(V,h)=\{\theta  \in  J_{\theta}:g_{I}(V(\theta),\theta)\le h\}.
\end{gathered}}
\end{equation*}
For either subscript star in \(\{<,\le\}\)\allowbreak{},

\begin{equation*}
\fitmath[50pt]{B_{\mathrm{star}}(V',h) \subset  B_{\mathrm{star}}(V,h+v_{\ast}),}
\tag{S14}
\end{equation*}
and for \(h\ge v_{\ast}\)\allowbreak{},

\begin{equation*}
\fitmath[50pt]{B_{\mathrm{star}}(V,h-v_{\ast}) \subset  B_{\mathrm{star}}(V',h).}
\tag{S15}
\end{equation*}
The same statements hold with V,V' interchanged and for unions over any common fixed collection of I. In particular \(g_{I}(V)\ge h+v_{\ast}\)\allowbreak{} implies \(g_{I}(V')\ge h\)\allowbreak{}; for \(h>0\)\allowbreak{} the new inverse norm is \(\le h^{-1}\)\allowbreak{}. A strict initial gap \(>h+v_{\ast}\)\allowbreak{} gives a strict resulting gap \(>h\)\allowbreak{}. A bound \(v_{\ast}\le h\)\allowbreak{} permits comparison with the old bad set at threshold 2h; the factor two is a real threshold increase.

Thus a cover of \(B_{\mathrm{star}}(V,h+v_*)\) covers
\(B_{\mathrm{star}}(V',h)\). A cover at \(h\) alone need not
suffice. To enlarge intervals in \(\theta\) instead of increasing
the spectral threshold one would need a separate transversality
estimate. Enlarging at most \(L\) intervals by \(h_\theta\)
at each end adds at most \(2Lh_\theta\) to the total length.

For given \(V_{j}\)\allowbreak{}, a fixed old gap \(g_{I}(V_{p})\ge h+v_{\mathrm{budget}}\)\allowbreak{} remains \(\ge h\)\allowbreak{} at every later stage whenever

\begin{equation*}
\fitmath[0pt]{\sum _{j\ge p}\| V_{j+1}-V_{j}\| _{\infty} \le  v_{\mathrm{budget}}.}
\end{equation*}
This is the original-H analogue of (S11).

\subsubsection*{6. Estimates for multiplication operators}
The estimates concern the actual potentials. The following two legitimate sources of their moment bounds are distinguished.

Here \(T(V)\)\allowbreak{} denotes the multiplication matrix of V in the time Fourier--Bessel basis, optionally compressed to a common time cutoff. First let \(\epsilon\)\allowbreak{} be real, let f be a given forcing, and let \(0\le L<N\)\allowbreak{} be integers. Let \(U_{K}=\Pi _{K} U_{K}\)\allowbreak{}, \(K=L,N\)\allowbreak{}, be given real Dirichlet functions satisfying in distributions

\begin{equation*}
\fitmath[0pt]{\begin{gathered}
A_{D} U_{K}=\epsilon  \Pi _{K} f-(\omega  \cdot  \partial _{\phi})^{2}U_{K}\\
-\Pi _{K}(U_{K}^{3}),\\
A_{D}=1-\Delta _{D}.
\end{gathered}}
\end{equation*}
Assume all the corresponding regularity hypotheses of the two-exact-solutions part of \hyperref[app:fact06]{Appendix~F}. Its formula (6) bounds the difference moment \(|T(3U_{N}^{2}-3U_{L}^{2})|_{s}\)\allowbreak{} using its explicitly defined solution and correction norms and the genuine cutoff tail

\begin{equation*}
\fitmath[0pt]{Q=(\Pi _{N}-\Pi _{L})(\epsilon  f-U_{L}^{3}).}
\end{equation*}
Those stipulated high norms and tail bound remain hypotheses. Compressing both multiplication matrices onto one common \(Z_{M}\)\allowbreak{} or any common fixed A decreases the norms. This does not compare differing ambient Schur sets automatically.

Second, a direct ordinary-norm version applies whether or not an extended family satisfies a Galerkin equation. For a function u define its rotational lift by \((\mathrm{Lrot}\,u)(\phi,\alpha,x)=u(\phi,R_\alpha x)\), where \(R_{\alpha}\)\allowbreak{} is planar rotation, and put

\begin{equation*}
\fitmath[0pt]{B_{a,6}(u)=\| \mathrm{Lrot} u\| _{H^{a}(T^{3};H^{6}(D))},}
\end{equation*}
with the rotation-invariant ordinary spatial norm and normalized torus convention of \hyperref[app:fact06]{Appendix~F}. Let U,U' be real Dirichlet functions with the displayed finite norms and \(h=U'-U\)\allowbreak{}. For each integer \(s\ge 0\)\allowbreak{} define

\begin{equation*}
\fitmath[0pt]{\begin{gathered}
L_{U}=B_{2,6}(U)+B_{2,6}(U'),\\
H_{U,s}=B_{s+4,6}(U)+B_{s+4,6}(U'),\\
d_{U}=B_{2,6}(h), D_{U,s}=B_{s+4,6}(h).
\end{gathered}}
\end{equation*}
Then that proposition's algebra and refined multiplier assertions give

\begin{equation*}
\fitmath[50pt]{\begin{gathered}
|T(3U'^{2}-3U^{2})|_{s}\\
\le C_{s,\beta}[L_{U} D_{U,s}+H_{U,s}d_{U}].
\end{gathered}}
\tag{S16}
\end{equation*}
For a noninteger exponent take its ceiling. Since \(U,U'\)
vanish on the boundary, both \(3(U')^2-3U^2\) and its normal
derivative vanish there. At \(s=0\) we still require smallness
of the indicated products. A small \(B_{2,6}\) norm alone
gives no bound for the higher derivatives in those products.

The extension in \hyperref[app:fact05]{Appendix~E} uses the
same convex coefficients in any finite collection of these spaces.
It preserves the suprema as upper bounds and the zero trace, and
multiplies the Lipschitz bounds by a fixed constant. Away from
the original set we use ordinary Sobolev estimates such as (S16),
since the extended functions need not satisfy the Galerkin equation.

In the comparison for a sequence of potentials we assume the
initial local inverse estimates, a common margin in the low norm,
and the indicated summability of the increments.

\subsection*{Proof}\phantomsection\addcontentsline{toc}{subsection}{Proof}

We use \hyperref[app:fact07]{Appendix~G} for the regular inverse
and \hyperref[app:fact16]{Appendix~P} for the principal blocks.
The comparison of matrix norms is given in \hyperref[app:fact08]{Appendix~H}.
For the application to functions we use the product estimates
of \hyperref[app:fact06]{Appendix~F} and the extension
of \hyperref[app:fact05]{Appendix~E}.

\subsubsection*{A. Schur factorization on a coordinate subspace}
For each fixed \(\sigma\in\{0,2\}\), the weight

\begin{equation*}
\fitmath[0pt]{(1+|n-n'|)^{\beta} (\mu _{z}/\mu _{z'})^{\sigma}}
\end{equation*}
is submultiplicative along an intermediate index: the first factor uses \(1+|n-n''|\le(1+|n-n'|)(1+|n'-n''|)\), and the second factor telescopes exactly. The base factor is also submultiplicative. Weighted row/column summation therefore gives \(|BC|_{s}\le |B|_{s}|C|_{s}\)\allowbreak{} for composable matrices at any fixed s. The \(\sigma =2\)\allowbreak{} row/column bound is the ordinary Schur bound for \(\mu^2 B\mu^{-2}\), so it controls the operator on \(H_{2}\)\allowbreak{}, just as \(\sigma =0\)\allowbreak{} controls the operator on \(H_{0}\)\allowbreak{}. These facts and completeness of the matrix classes are part of the proved algebra in \hyperref[app:fact07]{Appendix~G}.

Coordinate restrictions decrease all these norms. In particular \(T^A=P_ATP_A\)\allowbreak{}, extended by zero on \(Z_{M}\)\allowbreak{}, is bounded self-adjoint on \(H_{0}\)\allowbreak{} with \(|T^{A}|_{0}\le q_{\ast}\Theta\)\allowbreak{} and finite required high moments. Apply the regular-inverse assertion of \hyperref[app:fact07]{Appendix~G} to \(T^{A}\)\allowbreak{} and the same diagonal. The splitting of its regular space into \(R_{A}\)\allowbreak{} and \(R\setminus A\) reduces both its diagonal and its perturbation. The Neumann inverse consequently preserves \(H_{\sigma ,R_{A}}\)\allowbreak{}, and its restriction is \(G_{A}(T)\)\allowbreak{} on \(D_{\sigma ,R_{A}}\)\allowbreak{}. This verifies every domain claim for arbitrary A, without requiring A to be a product set. The same reasoning applies to T'.

More explicitly, \(D_{R}^{-1}\)\allowbreak{} on \(R_{A}\)\allowbreak{} has every matrix norm at most \(\Theta ^{-1}\)\allowbreak{}, and the low norm of \(D_{R}^{-1} T_{RR}\)\allowbreak{} is at most \(q_{\ast}\)\allowbreak{}. The convergent series

\begin{equation*}
\fitmath[0pt]{G_{A}(T)=\sum _{j\ge 0}(-D_{R}^{-1}T_{RR})^{j} D_{R}^{-1}}
\end{equation*}
is consistent on \(H_{0}\)\allowbreak{} and \(H_{2}\)\allowbreak{}. For f in either space its value \(u\) satisfies \(u=D_R^{-1}(f-T_{RR}u)\), which places u in the maximal operator domain and proves \((D_{R}+T_{RR})u=f\)\allowbreak{}. The same low contraction proves uniqueness on that domain. Thus the inverse is an inverse of the specified closed operator.

For finite \(M\), the numbers \((\omega\cdot k+\theta)^2\)
are bounded as \(k\) ranges over the time indices. The inequalities

\begin{equation*}
\fitmath[0pt]{|d_{z}|\le \mu _{z}^{2}+C, \mu _{z}^{2}\le |d_{z}|+C}
\end{equation*}
for this finite constant C identify \(D_{0,A}\)\allowbreak{} with the \(\mu ^{4}\)\allowbreak{} domain. \hyperref[app:fact07]{Appendix~G} identifies the ambient \(\mu ^{4}\)\allowbreak{} domain with the stated ordinary order-two Dirichlet space; intersection with a coordinate subspace gives precisely the domain in the statement. This argument does not identify the \(H_{2}\)\allowbreak{} maximal domain with that \(H_{0}\)\allowbreak{} domain.

The bounded difference of the two regular closed operators is \(\Delta T_{RR}\)\allowbreak{} on their common domain. Applying each inverse to the other operator's equation gives

\begin{equation*}
\fitmath[0pt]{G_{A}(T')-G_{A}(T)=-G_{A}(T') \Delta  T_{RR} G_{A}(T).}
\end{equation*}
For example, \((D_{R}+T'_{RR})G_{A}(T)=I+\Delta T_{RR} G_{A}(T)\)\allowbreak{}; multiplying on the left by \(G_{A}(T')\)\allowbreak{} is legitimate because \(G_{A}(T)\)\allowbreak{} takes values in the common domain. Expanding the two Schur products with

\begin{equation*}
\fitmath[0pt]{A'B'C'-ABC=(A'-A)B'C'+AB'(C'-C)+A(B'-B)C}
\end{equation*}
and substituting the inverse difference proves all of (S3). Every displayed factor is bounded on each chosen \(H_{\sigma}\)\allowbreak{}; the domain verification has already justified the inverse identity.

For completeness the precise hybrid inverse follows by the closed-domain factorization, ordered as \(R_{A}\)\allowbreak{},J,

\begin{equation*}
\fitmath[0pt]{\begin{gathered}
H_{R_{A} \cup  J}(T)\\
= [I 0] [D_{R}+T_{RR} 0] [I G_{A}(T)T_{RJ}]\\
[T_{JR} G_{A}(T) I] [0 B] [0 I].
\end{gathered}}
\end{equation*}
Here \(B=D_{J}+T_{JJ}-T_{JR} G_{A}(T)T_{RJ}=F_{A}(T)[J,J]\)\allowbreak{}. The right triangular factor preserves \(D_{\sigma ,R_{A}}\oplus H_{\sigma ,J}\)\allowbreak{}, because its off-diagonal block has range in the regular domain. The left factor is bounded invertible on the target space. Both triangular inverses are obtained by changing the sign of their off-diagonal blocks. Consequently the hybrid is invertible exactly when B is, and its inverse's J,J block is \(B^{-1}\)\allowbreak{}. The factorization with all of \(S_{A}\)\allowbreak{} instead of J has \(F_{A}(T)\)\allowbreak{} in its lower block, and supplies \(F_{A}(T)^{-1}\)\allowbreak{}, whose J,J block need not be \(B^{-1}\)\allowbreak{}. This is precisely the distinction already emphasized by \hyperref[app:fact16]{Appendix~P}; no compression of an inverse has been substituted for the required principal inverse.

\subsubsection*{B. The difference of the two Neumann series}
If \(z_{0}\)\allowbreak{},...,\(z_{m}\)\allowbreak{} is a path of m non-diagonal factors and \(a_{i}=1+\rho (z_{i-1},z_{i})\)\allowbreak{}, then

\begin{equation*}
\fitmath[50pt]{\begin{gathered}
(1+\rho (z_{0},z_{m}))^{s}\\
\le  (\sum _{i=1}^{m} a_{i})^{s}\\
\le  m^{\max (s-1,0)} \sum _{i=1}^{m} a_{i}^{s}.
\end{gathered}}
\tag{P1}
\end{equation*}
For \(0<s\le 1\)\allowbreak{} the last step is subadditivity, for \(s\ge 1\)\allowbreak{} it follows by convexity, and for \(s=0\)\allowbreak{} its right side is \(m\ge 1\)\allowbreak{}. The radial weights multiply submultiplicatively across every factor and the \(\mu\)\allowbreak{} ratios telescope. Summing absolute paths in rows or columns therefore yields, for composable factors \(C_{1}\)\allowbreak{},...,\(C_{m}\)\allowbreak{},

\begin{equation*}
\fitmath[50pt]{\begin{gathered}
|C_{1} \ldots  C_{m}|_{s}\\
\le m^{\max (s-1,0)}\\
\sum _{h=1}^{m} |C_{h}|_{s} \prod_{i\ne h}|C_{i}|_{0}.
\end{gathered}}
\tag{P2}
\end{equation*}
Diagonal factors between these matrices introduce no displacement. If they are copies of \(D_{R}^{-1}\)\allowbreak{}, their contribution to each bound is only a factor at most \(\Theta ^{-1}\)\allowbreak{}. This observation applies equally to paths confined to arbitrary \(R_{A}\)\allowbreak{}. Infinite sums are justified by finite partial sums followed by monotone convergence of the absolute row/column sums.

Expanding \(G_{A}(T)\)\allowbreak{} in \(W_{A}(T)\)\allowbreak{}, let \(P_{m}(T)\)\allowbreak{} be the degree-m term without its sign: \(P_{1}(T)=T_{SS}\)\allowbreak{}, and for \(m\ge 2\)\allowbreak{} it is the sum over paths with m T factors, m-1 intervening \(D_{R}^{-1}\)\allowbreak{} factors, every intermediate coordinate in \(R_{A}\)\allowbreak{}, and endpoints in \(S_{A}\)\allowbreak{}. Thus

\begin{equation*}
\fitmath[50pt]{W_{A}(T)=\sum _{m\ge 1}(-1)^{m-1} P_{m}(T).}
\tag{P3}
\end{equation*}
For example \(P_{2}(T)=T_{SR} D_{R}^{-1} T_{RS}\)\allowbreak{}. Estimate (P2) bounds its general term by \(m^{\max (s,1)} |T|_{s} q_{\ast}^{m-1}\)\allowbreak{}, so the series is absolutely convergent in each required \(|\cdot|_{s}\)\allowbreak{}. This also justifies subtraction of the two series and termwise estimates.

Expanding \(P_m(T')-P_m(T)\) as a telescoping sum gives \(m\)
terms. Each contains one factor \(\Delta T\), with all other
interaction factors chosen from \(T,T'\). In (P2) the high
weight may fall on \(\Delta T\). Summing this contribution over
the \(m\) possible positions gives

\begin{equation*}
\fitmath[0pt]{m^{\max (s,1)} q_{\ast}^{m-1} d_{s}^{T}.}
\end{equation*}
If another factor carries the high norm, there are at most \(m(m-1)\)
choices for the difference position and the high position. Bound that
high norm by \(H_s\) and the product of the remaining \(m-2\) low
\(T\) norms by \((q_\ast\Theta)^{m-2}\). Including the \(m-1\)
regular diagonal factors gives

\begin{equation*}
\fitmath[0pt]{\Theta ^{-1} m^{\max (s,1)}(m-1) q_{\ast}^{m-2} H_{s} d_{0}^{T}.}
\end{equation*}
For \(m=1\)\allowbreak{} the second expression is omitted and the first is \(d_{s}^{T}\)\allowbreak{}. Summing these two estimates over m proves (S1), including both \(\sigma\)\allowbreak{} weights. All series converge because a geometric sequence times any fixed polynomial is summable at \(q_{\ast}<1\)\allowbreak{}.

For \(s=0\), apply low submultiplicativity directly to each telescoping
term, without (P1). The degree-\(m\) difference is bounded by
\(m q_\ast^{m-1}d_0^T\). Summing these bounds gives
\((1-q_\ast)^{-2}d_0^T\), proving (S2). The estimates are uniform
over all \(A\) and subsets \(J\), independently of the number and
location of retained indices.

\subsubsection*{C. Perturbation estimates in the \(D_t\) norm}
By \hyperref[app:fact07]{Appendix~G}, the map \(b\) is injective on
\(S\), which is finite at this time cutoff. For matrices on \(b(J)\)
let \(P_u\) denote the maximum absolute row or column sum with weight
\((1+|k-k'|_2+|\ell-\ell'|)^u\).
The norm comparison (1) of \hyperref[app:fact08]{Appendix~H} gives

\begin{equation*}
\fitmath[50pt]{D_{t}(C)\le \sqrt{K_{0}} M_{r} P_{t+r}(C), r>3/2.}
\tag{P4}
\end{equation*}
For \(C=(W_{A}(T')-W_{A}(T))[J,J]\)\allowbreak{}, choosing \(\sigma =0\)\allowbreak{} and dropping the radial factor shows \(P_{t+r}(C)\le|\Delta W_A|_{t+r}\). Together with (S1) this proves (S4). There is a fixed loss r in this conversion, with no scale- or dimension-dependent loss.

For clarity, the inverse argument from (15)--(16) of \hyperref[app:fact08]{Appendix~H} is repeated with its hypotheses checked in the present setting. Its chosen normalization gives

\begin{equation*}
\fitmath[50pt]{\begin{gathered}
D_{s_{0}}(UV)\le D_{s_{0}}(U)D_{s_{0}}(V),\\
D_{t}(UV)\le 1/2 [D_{t}(U)D_{s_{0}}(V)+D_{s_{0}}(U)D_{t}(V)],\\
\| U\| _{\ell ^{2}\to \ell ^{2}}\le D_{s_{0}}(U).
\end{gathered}}
\tag{P5}
\end{equation*}
These inequalities hold on arbitrary finite coordinate sets with the same normalization, including holey sets. Discarding the factor 1/2 in the high product inequality and using its low counterpart gives for any number of composable factors

\begin{equation*}
\fitmath[50pt]{\begin{gathered}
D_{t}(U_{1}\ldots U_{l})\\
\le \sum _{i=1}^{l} D_{t}(U_{i}) \prod_{h\ne i}D_{s_{0}}(U_{h}).
\end{gathered}}
\tag{P6}
\end{equation*}
Set \(\Delta =B'-B\)\allowbreak{} and \(\eta =a e_{s_{0}}\)\allowbreak{}. Then \(\|Q\Delta\|\le\eta<1\), \(B'=B(I+Q\Delta)\), and

\begin{equation*}
\fitmath[50pt]{Q'=\sum _{m\ge 0}(-Q \Delta)^{m} Q.}
\tag{P7}
\end{equation*}
Its mth term has low norm \(\le a \eta ^{m}\)\allowbreak{}. For \(m\ge 1\)\allowbreak{} its high norm, by (P6), is at most

\begin{equation*}
\fitmath[50pt]{(m+1)a_{t} \eta ^{m} + m a^{2} e_{t} \eta ^{m-1}.}
\tag{P8}
\end{equation*}
There are m+1 Q factors and m \(\Delta\)\allowbreak{} factors, so this count explicitly includes every possible high factor. These expressions are polynomials in nonnegative bounds, with \(\eta ^{0}=1\)\allowbreak{} even when \(\eta =0\)\allowbreak{}. Summing (P8), and separately summing only \(m\ge 1\)\allowbreak{}, uses

\begin{equation*}
\fitmath[0pt]{\begin{gathered}
\sum _{m\ge 0}(m+1)\eta ^{m}=(1-\eta)^{-2},\\
\sum _{m\ge 1}m \eta ^{m-1}=(1-\eta)^{-2}.
\end{gathered}}
\end{equation*}
It proves (S5)--(S6) with exactly their stated denominators. The series converges in each \(D_{t}\)\allowbreak{} because only the low quantity \(\eta\)\allowbreak{} contracts. A high quantity \(a_{t} e_{t}\)\allowbreak{} need not be \(<1\)\allowbreak{}.

\subsubsection*{D. Interpolation and the strict inverse bound}
For any fixed finite matrix C the definition of \(D_{t}\)\allowbreak{} and H\"older's inequality imply log convexity:

\begin{equation*}
\fitmath[50pt]{\begin{gathered}
D_{(1-\lambda)s_{0}+\lambda  s_{1}}(C)\\
\le D_{s_{0}}(C)^{1-\lambda} D_{s_{1}}(C)^{\lambda},\\
0\le \lambda \le 1.
\end{gathered}}
\tag{P9}
\end{equation*}
Indeed its squared summand at the intermediate index is the product of the squared endpoint summands to these powers, including \(K_{0}\)\allowbreak{}. If either endpoint norm is zero the whole matrix is zero and the conclusion follows directly. Thus the assumed two endpoint bounds for Q provide all intermediate \(a_{t}=c B_{t}(N)\)\allowbreak{}.

Put \(\Delta _{c}=c_{1}-c>0\)\allowbreak{} and \(x=\Delta _{c}/(4c_{1})=c \xi\)\allowbreak{}. Then \(0<x<1/4\)\allowbreak{}. The low endpoint of (S7) gives \(\eta \le x\)\allowbreak{}. For either endpoint t, the high numerator in (S5) satisfies

\begin{equation*}
\fitmath[0pt]{[a_{t}+a^{2}e_{t}]/B_{t}(N) \le  c+c^{2}\xi =c+c x.}
\end{equation*}
Now

\begin{equation*}
\fitmath[50pt]{\begin{gathered}
c_{1}(1-x)^{2}-(c+c x)\\
=\Delta _{c}-(2c_{1}+c)x+c_{1} x^{2}\\
\ge \Delta _{c}-3c_{1} x\\
=\Delta _{c}/4>0.
\end{gathered}}
\tag{P10}
\end{equation*}
Consequently (S5) is at most \(c_{1} B_{t}(N)\)\allowbreak{} at the endpoints, with strict spare room even when (S7) is an equality. Equation (P9) then proves (S8) throughout the real interval. The case \(s_{1}=s_{0}\)\allowbreak{} uses only the single bound.

The three site-geometry conditions depend only on A,J,S and N, all fixed here, so a local certificate with these conditions survives. For a diagonal certificate, \(|F_A(T')_{ii}|\ge|F_A(T)_{ii}|-|(\Delta W_A)_{ii}|\) and (S2) give the asserted diagonal margin, including its strict endpoints.

Both \(\Phi _{u}(q_{\ast})\)\allowbreak{} and \(\Phi _{u}'(q_{\ast})\)\allowbreak{} are nondecreasing in \(u\ge 0\)\allowbreak{}, as follows termwise from \(m\ge 1\)\allowbreak{} and their nonnegative coefficients. Thus \(e_{t}\le C_{\ast}[d_{t+r}^{T}+H_{t+r}d_{0}^{T}]\)\allowbreak{}, proving (S9). Under the power assumptions, divide this expression by the right-hand power of N in (S7). The result is at most

\begin{equation*}
\fitmath[0pt]{\begin{gathered}
C_{\ast}D N^{\tau '+2\delta  s_{0}+\zeta  r+(\zeta -\delta)t-a_{\ast}}\\
+C_{\ast}H D_{0}\\
N^{\tau '+2\delta  s_{0}+\zeta  r+(\zeta -\delta)t+\nu -b_{\ast}}.
\end{gathered}}
\end{equation*}
Its exponents are at most -\(h_{1}\)\allowbreak{} and -\(h_{2}\)\allowbreak{}, respectively, by the definition of \(m_{\zeta}\)\allowbreak{}. Threshold (S10) bounds each term by \(\xi\)\allowbreak{}/2. Their sum gives (S7). Vanishing D or H \(D_{0}\)\allowbreak{} causes no difficulty, with zero to a positive power interpreted as zero in the corresponding threshold.

\subsubsection*{E. Comparison with the initial potential}
For \(m>p\)\allowbreak{}, telescoping the actual Schur matrices, each on its own unchanged A, gives

\begin{equation*}
\fitmath[0pt]{\begin{gathered}
F_{A}(T_{m})[J,J]-F_{A}(T_{p})[J,J]\\
=\sum _{j=p}^{m-1}\\
(F_{A}(T_{j+1})[J,J]-F_{A}(T_{j})[J,J]).
\end{gathered}}
\end{equation*}
The triangle inequality and (S4) bound its \(D_{t}\)\allowbreak{} norm by \(\sum _{j=p}^{m-1}e_{j,t}\)\allowbreak{}. Assumption (S11) places these two endpoint perturbation bounds within (S7). Apply the inverse argument once with reference \(T_{p}\)\allowbreak{} to obtain (S8) for this m. Thus no successive consumption of the same margin is hidden in the proof. The same argument works uniformly for a family of sets and parameters with uniform assumptions.

By the monotonicity used in (S9),
\(e_{j,t}\le C_*[d_{j,t+r}+H_{j,t+r}d_{j,0}]\).
Thus (S12) implies (S11). The higher moments \(H_{j,t+r}\)
may grow provided the products with \(d_{j,0}\) remain summable.

In fact (S11) at \(t=s_{1}\)\allowbreak{} already implies \(\sum _{j\ge p}|T_{j+1}-T_{j}|_{s_{1}+r}<\infty\)\allowbreak{}, since the first coefficient in \(e_{j,s_{1}}\)\allowbreak{} is a fixed positive constant. Completeness of the weighted matrix class, proved in \hyperref[app:fact07]{Appendix~G}, gives \(T_{\infty}\)\allowbreak{} in that norm. The limit is self-adjoint because convergence includes the \(H_{0}\)\allowbreak{} operator norm, and its low norm remains \(\le q_{\ast}\Theta\)\allowbreak{}. All intermediate moments converge by monotonicity. Estimate (S1) shows convergence of its Schur matrices. The cumulative bound passes to the limit, and the same inverse argument gives (S8) at \(T_{\infty}\)\allowbreak{}. This also proves the stated conditional limit assertion.

For (S12a) fix \(p\) and one endpoint \(t\). The exponents
\(a_*-\zeta(t+r)\) and \(b_*-\nu-\zeta(t+r)\) are bounded below
by \(g_1>0\) and \(g_2>0\), respectively. Since
\(N_j\ge2^{j-p}N_p\) for \(j\ge p\), summing the two terms in the
bound for \(e_{j,t}\) gives

\begin{equation*}
\fitmath[0pt]{\begin{gathered}
\sum _{j\ge p}e_{j,t}\\
\le  C_{\ast}D N_{p}^{-a_{\ast}+\zeta (t+r)}/(1-2^{-g_{1}})\\
+ C_{\ast}H D_{0}\\
N_{p}^{\nu -b_{\ast}+\zeta (t+r)}/(1-2^{-g_{2}}).
\end{gathered}}
\end{equation*}
Divide by \(N_{p}^{-\tau '-2\delta  s_{0}+\delta  t}\)\allowbreak{}. The result is bounded by the same two expressions used for (S10), with D and H \(D_{0}\)\allowbreak{} additionally divided by the corresponding geometric denominators. Since \(N_{p}\ge N_{0}\)\allowbreak{} and \(h_{1},h_{2}>0\)\allowbreak{}, (S12a) makes each contribution at most \(\xi\)\allowbreak{}/2. This proves (S11) at \(N=N_{p}\)\allowbreak{}, simultaneously for every p. Every p uses its own fixed ambient throughout this sum; no enlargement of its regular set has been slipped into the telescoping identity.

\subsubsection*{F. Variation of the spectra and of the excluded intervals}
For fixed I the unperturbed diagonal is real with maximal domain \(D_{0,I}\)\allowbreak{}. At finite M its entries are bounded below, tend to \(\infty\)\allowbreak{} along escaping spatial indices, and its resolvent is compact. The latter assertion follows because its diagonal resolvent entries tend to zero and finite-coordinate truncations converge in operator norm. The spatial eigenvalues escape to \(\infty\)\allowbreak{}, with finitely many below each bound, as in the spectral and domain properties in \hyperref[app:fact07]{Appendix~G}.

The potential compression is bounded self-adjoint, with norm at most \(\| V\| _{\infty}\)\allowbreak{}. Bounded self-adjoint addition preserves self-adjointness on the same domain and the lower bound. For a large positive number L, chosen so the unperturbed diagonal plus L dominates \(\| V\| _{\infty}\)\allowbreak{}, the Neumann factorization of \(H_{I}(V)\)\allowbreak{}+L shows that its inverse is a compact diagonal inverse multiplied by a bounded factor. Hence its resolvent is compact. The coordinate projection in these arguments imposes no product shape or conjugation-invariance requirement.

The difference \(H_{I}(V')-H_{I}(V)\)\allowbreak{} has bounded extension of norm \(\le v=\| V'-V\| _{\infty}\)\allowbreak{}. For any real \(\lambda\)\allowbreak{} with distance from the spectrum of \(H_{I}(V)\)\allowbreak{} strictly greater than v, the self-adjoint resolvent norm is less than 1/v when \(v>0\)\allowbreak{}. The factorization

\begin{equation*}
\fitmath[0pt]{\begin{gathered}
H_{I}(V')-\lambda\\
=[I+(H_{I}(V')-H_{I}(V))(H_{I}(V)-\lambda)^{-1}]\\
(H_{I}(V)-\lambda)
\end{gathered}}
\end{equation*}
therefore proves that \(\lambda\)\allowbreak{} is not in the new spectrum. When \(v=0\)\allowbreak{} the two operators coincide. It follows that the new spectrum is in the closed v-neighborhood of the old spectrum. Interchanging V,V' gives the reverse inclusion. For a nonempty I take the distance from zero and use the triangle inequality in these two inclusions to obtain (S13). The empty case has been separated in the statement.

For (S14), \(g'<h\)\allowbreak{} implies \(g\le g'+v_{\ast}<h+v_{\ast}\)\allowbreak{}; \(g'\le h\)\allowbreak{} implies \(g\le h+v_{\ast}\)\allowbreak{}. For (S15), \(g<h-v_{\ast}\)\allowbreak{} implies \(g'\le g+v_{\ast}<h\)\allowbreak{}, and \(g\le h-v_{\ast}\)\allowbreak{} implies \(g'\le h\)\allowbreak{}. This verifies strict and nonstrict endpoints individually, also at \(h=v_{\ast}\)\allowbreak{}. Swapping potentials repeats these deductions in the opposite direction. Unions over the same collection preserve inclusions. The inverse and cumulative-gap assertions follow from \(g'\ge g-v_{\ast}\)\allowbreak{} and the self-adjoint inverse norm 1/g' when the lower gap is positive.

There is a concrete reason an old cover only at h cannot be reused without an additional estimate, even for cubic Dirichlet potentials. Take I consisting only of \(z=(0,0,1)\)\allowbreak{}, let \(\psi\)\allowbreak{} be the normalized real first radial disk eigenfunction, and set \(U=a \psi\)\allowbreak{}, \(U'=0\)\allowbreak{}, with \(a>0\)\allowbreak{} small. Let

\begin{equation*}
\fitmath[0pt]{\begin{gathered}
v=3a^{2}\| \psi \| _{\infty}^{2},\\
t=3a^{2} \int _{D} \psi ^{4}>0, \mu =\mu _{0,1}.
\end{gathered}}
\end{equation*}
The scalar compressed operators are \(\mu ^{2}\)\allowbreak{}+t-\(\theta ^{2}\)\allowbreak{} and \(\mu ^{2}-\theta ^{2}\)\allowbreak{}. Fix \(0<h<\mu ^{2}\)\allowbreak{} and choose a small enough that \(0<t<h\)\allowbreak{}. On the nonempty closed window defined by

\begin{equation*}
\fitmath[0pt]{\mu ^{2}-h+t/4 \le  \theta ^{2} \le  \mu ^{2}-h+3t/4, \theta >0,}
\end{equation*}
the old eigenvalue is in [h+t/4,h+3t/4], while the new one is in [h-3t/4,h-t/4], a positive interval below h. Thus both old bad sets at h are empty and both new bad sets at h are the whole window. The smooth Dirichlet U gives \(V=3U^{2}\)\allowbreak{} and its normal derivative zero at the boundary; scaling a makes its low matrix norm arbitrarily small by \hyperref[app:fact07]{Appendix~G}. The perturbation tends to zero with a, but an empty old cover has no geometric thickening that covers this new bad set. This example is an internal illustration of the limitation, not a claim that the allowed threshold-inflation inclusion (S14) fails.

If an independent transversality theorem does supply a \(\theta\)\allowbreak{}-enlargement \(h_{\theta}\)\allowbreak{} of each of L intervals, their total additional length is at most 2L \(h_{\theta}\)\allowbreak{} by subadditivity of length; overlaps can only reduce it. That payment is separate from (S13)--(S15).

\subsubsection*{G. Galerkin solutions and their extensions}
The exact time-Galerkin difference estimate is precisely (6) in \hyperref[app:fact06]{Appendix~F}, including its Q tail, low quantity d and high quantity \(D_{s}\)\allowbreak{}. No new use of that equation is made after extension. Coordinate compression reduces the relevant absolute matrix sums, so those bounds remain usable on a common chosen ambient cutoff.

For the ordinary version, \(V'-V=3h(U'+U)\)\allowbreak{}. The joint algebra in the same fact, applied with ordinary spatial order six and torus index \(a=s+4\ge 4\)\allowbreak{}, gives

\begin{equation*}
\fitmath[0pt]{\begin{gathered}
B_{s+4,6}(V'-V)\\
\le C_{s} [B_{s+4,6}(h) (B_{2,6}(U')+B_{2,6}(U)) +B_{2,6}(h) (B_{s+4,6}(U')+B_{s+4,6}(U))].
\end{gathered}}
\end{equation*}
The displayed regularity supplies continuous ordinary traces. Because U,U' vanish on the boundary, \(V'-V=0\)\allowbreak{} and \(\partial_\nu(V'-V)=6(U'\partial_\nu U'-U\partial_\nu U)=0\) there. The refined multiplier estimate (2) of that proposition, with its \(\beta\)\allowbreak{} in [0,1), now proves (S16). Ceilings and monotonicity cover the real exponents required in (S4).

The common extension of \hyperref[app:fact05]{Appendix~E} applies to the finite list of endpoint ordinary Banach norms just used (and any other given norms), realized in the common space of distributions. To check completeness of these spaces, if the lifts Lrot \(u_{j}\)\allowbreak{} converge in \(H^{a}(T^{3};H^{6}(D))\)\allowbreak{}, they also converge in \(L^{2}(T^{3};H^{6}(D))\)\allowbreak{}. Rotation invariance makes the latter norm of Lrot u equal to the \(L^{2}(T^{2};H^{6}(D))\)\allowbreak{} norm of u. Thus \(u_{j}\)\allowbreak{} converges to a function u in this last space, its lift is the given limit, and the lift image is closed in \(H^{a}(T^{3};H^{6}(D))\)\allowbreak{}. This proves the asserted Banach realization. Zero Dirichlet trace and reality are closed linear constraints there. Its single convex formula preserves the provided sup bounds for increments in every listed norm and supplies its stated pairwise Lipschitz constants. The nonlinear Galerkin equation is not a closed linear constraint preserved by this argument; convex combinations of solutions need not solve it. Consequently only the ordinary-norm argument, or a separately proved equation at the extension point, is valid there.

The preservation estimate assumes the initial high inverse moments and summable increments. For the nonlinear construction in Section~\DiskRef{sec:proof}{5} we use the comparison of spectral distances in Appendix~\ref{app:fact02}.

\section{Counting visits at low spatial radius}\label{app:fact10}
A translation of the time indices changes the scalar shift in the
diagonal entries. For a fixed spatial mode of low order the possible
shifts lie in a bounded interval. We enumerate the restrictions of
the operator that can occur in this interval and use the arithmetic
separation of the shifts to count the corresponding time indices.

\phantomsection\addcontentsline{toc}{subsection}{Statement}

Let \(D=\{x\in\mathbb R^2:|x|_2<1\}\) be the unit disk with Dirichlet boundary condition, and let \(\mathbb T^2=(\mathbb R/(2\pi\mathbb Z))^2\)\allowbreak{} have normalized Haar measure. Use the orthonormal complex Fourier--Bessel basis \(\exp (i k \cdot  \phi) \psi _{\ell ,n}(x)\)\allowbreak{}, \(k\in\mathbb Z^2\), \(\ell\in\mathbb Z\), \(n\in\mathbb N=\{1,2,\ldots\}\), where \(\psi _{\ell ,n}\)\allowbreak{} is a Dirichlet disk eigenfunction with eigenvalue \(j_{|\ell |,n}^{2}\)\allowbreak{} and \(j_{\nu ,n}\)\allowbreak{} is the n-th positive zero of the Bessel function \(J_{\nu}\)\allowbreak{}. Both angular signs and every radial index are retained. Define

\begin{equation*}
\fitmath[0pt]{\begin{gathered}
\mu _{\ell ,n}^{2}=1+j_{|\ell |,n}^{2}, Z_{\mathrm{full}}=\mathbb Z^{2} \times  \mathbb Z \times\mathbb N,\\
K_{N}=\{k \in  \mathbb Z^{2}:|k|_{\infty}\le N\}, r_{N}=(2N+1)^{2},\\
Z_{N}=K_{N} \times  \mathbb Z \times\mathbb N, \mu _{z}=\mu _{\ell ,n} \text{ for } z=(k,\ell ,n).
\end{gathered}}
\end{equation*}
Here \(|\cdot|_{\infty}\)\allowbreak{}, \(|\cdot|_{2}\)\allowbreak{} and \(\| .\| _{1}\)\allowbreak{} on finite-dimensional vectors are respectively the maximum, Euclidean and sum norms. On functions, \(\| .\| _{\infty}\)\allowbreak{} is the essential supremum norm. Lebesgue measure of dimension d is denoted by \(|\cdot|_{d}\)\allowbreak{}.

Fix real \(a<b\)\allowbreak{}, \(B=1+\max (|a|,|b|)\)\allowbreak{}, \(W=b-a\)\allowbreak{}, and

\begin{equation*}
\fitmath[0pt]{\Omega =\{\rho (1,\alpha):1\le \rho \le 2, a\le \alpha \le b\}.}
\end{equation*}
Thus \(|\Omega |_{2}=3W/2\)\allowbreak{}. Let \(U:\Omega\to L^\infty(\mathbb T^2\times D;\mathbb R)\) be given on the whole frequency region, independent of every artificial shift below. Write \(u(\rho ,\alpha)=U(\rho (1,\alpha))\)\allowbreak{} and assume finite nonnegative \(M_{U}\)\allowbreak{},\(M_{r}\)\allowbreak{},\(M_{a}\)\allowbreak{} such that

\begin{equation*}
\fitmath[50pt]{\begin{gathered}
\| u(\rho ,\alpha)\| _{\infty}\le M_{U},\\
\| u(\rho ,\alpha)-u(\rho ',\alpha)\| _{\infty}\le M_{r}|\rho -\rho '|,\\
\| u(\rho ,\alpha)-u(\rho ,\alpha ')\| _{\infty}\le M_{a}|\alpha -\alpha '|,\\
\kappa =1-6M_{U} M_{r}>0.
\end{gathered}}
\tag{1}
\end{equation*}
Let \(V(\omega)\) denote multiplication by \(3U(\omega)^2\)
expressed in this basis. For \(z=(k,\ell,n)\) and
\(\theta\in\mathbb R\) set

\begin{equation*}
\fitmath[0pt]{\begin{gathered}
d_{z}(\omega ,\theta)=\mu _{z}^{2}-(\omega  \cdot  k+\theta)^{2},\\
S_{\mathrm{full}}(\omega ,\theta)=\{z \in  Z_{\mathrm{full}}:|d_{z}(\omega ,\theta)|\le \Theta\},
\end{gathered}}
\end{equation*}
where \(0<\Theta\le1\). A compression \(A[I,J]\) means the map
\(P_IAP_J\) between the coordinate spaces. For any set \(I\)
with finitely many time indices define

\begin{equation*}
\fitmath[50pt]{\begin{gathered}
H_{I}(\omega ,\theta)=\operatorname{diag}(d_{z}(\omega ,\theta))_{[I]}+V(\omega)[I,I],\\
D_{I}=\{v \in  \ell ^{2}(I):\sum _{z \in  I}\mu _{z}^{4}|v_{z}|^{2}<\infty\},\\
V_{I}=\{v \in  \ell ^{2}(I):\sum _{z \in  I}\mu _{z}^{2}|v_{z}|^{2}<\infty\}.
\end{gathered}}
\tag{2}
\end{equation*}
The operator domain is \(D_{I}\)\allowbreak{}. The spaces are complex; arbitrary coordinate restrictions need not preserve real-valued functions. Invertibility of a closed operator means bijectivity from its specified domain onto its Hilbert space with bounded inverse into that Hilbert space. An empty coordinate space has its unique operator invertible with inverse norm zero and spectral distance from zero +\(\infty\)\allowbreak{}.

Fix an integer \(N\ge 1\)\allowbreak{} and \(R\ge 1\)\allowbreak{}, and set

\begin{equation*}
\fitmath[50pt]{\begin{gathered}
T=T_{R}=2\pi  R+2+2BN, A_{0}=2BN+T,\\
C=\{z \in  Z_{N}:\mu _{z}^{2}\le A_{0}^{2}+\Theta\}, P=\#C.
\end{gathered}}
\tag{3}
\end{equation*}
For every \(z=(k,\ell ,n)\)\allowbreak{} in C take the four affine planes in \(R^{3}\)\allowbreak{}, with coordinates (\(\omega _{1}\)\allowbreak{},\(\omega _{2}\)\allowbreak{},\(\theta\)\allowbreak{}),

\begin{equation*}
\fitmath[0pt]{\begin{gathered}
\omega  \cdot  k+\theta =\pm \sqrt{\mu _{z}^{2}-\Theta},\\
\omega  \cdot  k+\theta =\pm \sqrt{\mu _{z}^{2}+\Theta},
\end{gathered}}
\end{equation*}
and the six parameter boundary planes \(\omega _{1}=1\)\allowbreak{}, \(\omega _{1}=2\)\allowbreak{}, \(\omega _{2}=a \omega _{1}\)\allowbreak{}, \(\omega _{2}=b \omega _{1}\)\allowbreak{}, \(\theta =-T\)\allowbreak{}, \(\theta =T\)\allowbreak{}. Repeated planes are deleted; denote the number remaining by \(M\). A sign cell means a nonempty set on which the sign of each of these affine functions is fixed in \(\{-1,0,1\}\). Retain all sign cells contained in \(\Omega\times[-T,T]\), of every dimension. Denote this finite collection by \(A_{\mathrm{cells}}\)\allowbreak{}. The set \(S_{\mathrm{full}}(\omega ,\theta)\cap Z_{N}\)\allowbreak{} is constant on each such cell t; denote that set by \(S_{t}\)\allowbreak{}.

An integer base rectangle means a product of three nonempty finite integer intervals in the coordinates (\(k_{1}\)\allowbreak{},\(k_{2}\)\allowbreak{},\(\ell\)\allowbreak{}), or the empty set, which has only one representation. For each integer c with \(|c|\le R+N\)\allowbreak{} put

\begin{equation*}
\fitmath[0pt]{Q_c=K_N\times\{\ell\in\mathbb Z:|\ell-c|\le N\}.}
\end{equation*}
For \(t\in A_{\mathrm{cells}}\), every admissible \(c\), and any
two rectangles \(B_{\mathrm{in}}\subset B_{\mathrm{out}}\subset Q_c\),
define

\begin{equation*}
\fitmath[0pt]{\begin{gathered}
I_{t,c,B_{\mathrm{in}},B_{\mathrm{out}}}\\
=(S_{t} \cap  (B_{\mathrm{in}} \times\mathbb N)) \cup  ((B_{\mathrm{out}} \times\mathbb N) \setminus  S_{t}).
\end{gathered}}
\end{equation*}
Denote by \(F\) the family of distinct coordinate sets obtained in this way and put \(m=\# F\). The family is independent of \(\omega,\theta\) and \(U\). Each lift \(B\times\mathbb N\) includes all radial indices. We use \(C\) only to enumerate the sets. Define

\begin{equation*}
\fitmath[50pt]{\begin{gathered}
v_{N}=(2N+1)(N+1), u_{N}=\operatorname{binom}(2N+4,4),\\
b_{N}=1+v_{N}^{3}+u_{N}^{3}, m_{R}=2\lfloor R+N \rfloor+1.
\end{gathered}}
\tag{4}
\end{equation*}
The conclusions are as follows.

(A) Finite enumeration of every actual hybrid, including boundary parameters. One has

\begin{equation*}
\fitmath[50pt]{\begin{gathered}
P\le (4/\pi ^{2})r_{N} A_{0}^{2}, M\le 4P+6,\\
\#A_{\mathrm{cells}}\le 1+2M+4\operatorname{binom}(M,2)+8\operatorname{binom}(M,3)\le 686(P+1)^{3},\\
m\le 686 m_{R} b_{N}(P+1)^{3}\\
\le 175616 m_{R}(N+1)^{12}(P+1)^{3}.
\end{gathered}}
\tag{5}
\end{equation*}
Here binomial coefficients with lower index larger than their nonnegative integer upper index are zero. The numbers \(b_{N}\)\allowbreak{} and \(m_{R}\)\allowbreak{} are respectively the exact counts of admissible rectangle pairs in one \(Q_{c}\)\allowbreak{} and of allowed angular centers. Every parameter point in the closed region belongs to exactly one retained sign cell, including all faces, edges, vertices and multiple intersections.

Consequently, for every \((\omega,\theta)\in\Omega\times[-T,T]\)
and all admissible \(c,B_{\mathrm{in}},B_{\mathrm{out}}\), the set

\begin{equation*}
\fitmath[0pt]{\begin{gathered}
(S_{\mathrm{full}}(\omega ,\theta) \cap  (B_{\mathrm{in}} \times\mathbb N))\\
\cup  ((B_{\mathrm{out}} \times\mathbb N) \setminus  S_{\mathrm{full}}(\omega ,\theta))
\end{gathered}}
\end{equation*}
is a member of F. If \(B_{\mathrm{out}}\)\allowbreak{} is nonempty, that member retains every sufficiently large radial index over each of its base points. In particular the ambient operators have no radial cutoff.

(B) Fixed domains and translation in the time indices. Each operator in (2) is self-adjoint and bounded below, has compact resolvent and has form domain \(V_I\). For \(I\in F\) and \((\omega,\theta),(\omega',\theta')\in\Omega\times[-T,T]\), the difference of the two operators on their common domain extends to a bounded operator satisfying

\begin{equation*}
\fitmath[50pt]{\begin{gathered}
\| H_{I}(\omega ,\theta)-H_{I}(\omega ',\theta ')\|\\
\le (2A_{0} N+6M_{U} L_{U})\| \omega -\omega '\| _{1}\\
+2A_{0}|\theta -\theta '|,\\
L_{U}=M_{r}+B M_{a}.
\end{gathered}}
\tag{6}
\end{equation*}
For \(k_0\in\mathbb Z^2\) denote by \(I+k_0\) the translate
in the time indices alone. Multiplication by \(\exp(ik_0\cdot\phi)\)
defines a unitary \(E_{k_0}\) between the two spaces and preserves
the corresponding operator and form domains. For every
\(\theta_0\in\mathbb R\),

\begin{equation*}
\fitmath[50pt]{\begin{gathered}
E_{k_{0}}^{\ast} H_{I+k_{0}}(\omega ,\theta _{0}) E_{k_{0}}\\
=H_{I}(\omega ,\theta _{0}+\omega  \cdot  k_{0}).
\end{gathered}}
\tag{7}
\end{equation*}
No angular translation of the potential is used.

(C) Schur complements on a coordinate subspace.
Fix \((\omega,\theta_0)\) and \(A\subset Z_{\rm full}\). Write

\begin{equation*}
\fitmath[0pt]{\begin{gathered}
S_{A}=A \cap  S_{\mathrm{full}}(\omega ,\theta _{0}), R_{A}=A \setminus  S_{A},\\
T_{A}=V(\omega)[A,A], D_{A}=\operatorname{diag}(d_{z}(\omega ,\theta _{0}))_{[A]}.
\end{gathered}}
\end{equation*}
For \(\sigma\in\{0,2\}\), set

\begin{equation*}
\fitmath[0pt]{\begin{gathered}
H_{\sigma ,A}=\{v:\sum _{z \in  A}\mu _{z}^{2\sigma}|v_{z}|^{2}<\infty\},\\
D_{\sigma ,A}=\{v \in  H_{\sigma ,A}:(d_{z} v_{z})_{z \in  A} \in  H_{\sigma ,A}\}.
\end{gathered}}
\end{equation*}
These are the maximal diagonal domains, restricted to the
corresponding indices on any coordinate subspace. Fix
\(0\le\beta<1\). Extend the entries of \(C\) by zero to
\(Z_{\rm full}\times Z_{\rm full}\) and define

\begin{equation*}
\fitmath[0pt]{\begin{gathered}
\rho _{b}(z,z')=|k-k'|_{2}+|\ell -\ell '|,\\
w_{r,\sigma}(z,z')=(1+\rho _{b}(z,z'))^{r}\\
(1+|n-n'|)^{\beta}(\mu _{z}/\mu _{z'})^{\sigma},\\
|C|_{r}=\max _{\sigma  \in  \{0,2\}} \max \{\sup _{z} \sum _{z}' w_{r,\sigma}(z,z')|C_{zz}'|, \sup _{z}' \sum _{z} w_{r,\sigma}(z,z')|C_{zz}'|\}, r\ge 0.
\end{gathered}}
\end{equation*}
Assume \(\epsilon_0=|T_A|_0<\Theta\) and put
\(q=\epsilon_0/\Theta\). Each higher moment
\(\epsilon_r=|T_A|_r\) used below is assumed finite. These
conditions are in addition to (1). Given a finite base rectangle
\(B_{\rm out}\), put \(O_{\rm out}=B_{\rm out}\times\mathbb N\).
For any \(J\subset S_A\cap O_{\rm out}\) set

\begin{equation*}
\fitmath[0pt]{R_{+}=R_{A} \cap  O_{\mathrm{out}}, S_{+}=S_{A} \cap  O_{\mathrm{out}}, I=J \cup  R_{+}.}
\end{equation*}
Every (k,\(\ell\)\allowbreak{}) fibre contains at most one point of \(S_{A}\)\allowbreak{}, so J is finite, with \(\#J\le \#B_{\mathrm{out}}\)\allowbreak{}. For \(Q=R_{A}\)\allowbreak{} and \(Q=R_{+}\)\allowbreak{} the closed operator \(D_Q+T_A[Q,Q]\) is invertible on each \(H_{\sigma ,Q}\)\allowbreak{}, with consistent inverses \(G_{Q}\)\allowbreak{} into its actual domain, and

\begin{equation*}
\fitmath[0pt]{\begin{gathered}
\| G_{Q}\| _{H_{\sigma}\to H_{\sigma}}\le |G_{Q}|_{0}\\
\le (\Theta -\epsilon _{0})^{-1}.
\end{gathered}}
\end{equation*}
Write \(G_{R}=G_{R_{A}}\)\allowbreak{}, \(G_{+}=G_{R_{+}}\)\allowbreak{}, and define

\begin{equation*}
\fitmath[0pt]{\begin{gathered}
F_{A}=D_{S_{A}}+T_{A}[S_{A},S_{A}]-T_{A}[S_{A},R_{A}]G_{R} T_{A}[R_{A},S_{A}],\\
F_{+}=D_{S_{+}}+T_{A}[S_{+},S_{+}]-T_{A}[S_{+},R_{+}]G_{+T_{A}}[R_{+},S_{+}],\\
A_{J}=F_{+}[J,J].
\end{gathered}}
\end{equation*}
These operators are bounded on their respective singular spaces.
The hybrid operator \((D_A+T_A)[I,I]\), with domain \(D_{\sigma,I}\),
is invertible on \(H_{\sigma,I}\) if and only if \(A_J\) is invertible
on \(H_{\sigma,J}\). In that case the \(J,J\) corner of its inverse
equals \(A_J^{-1}\). The domain on \(H_0\) is \(D_I\) from (2).
On \(H_2\), for this finite time set, the domain is
\(\{v:\sum_{z\in I}\mu_z^8|v_z|^2<\infty\}\).

Define the relative buffer by

\begin{equation*}
\fitmath[0pt]{L_{\mathrm{rel}}=\inf \{\rho _{b}(z,y):z \in  J, y \in  R_{A} \setminus  O_{\mathrm{out}}\},}
\end{equation*}
with infimum +\(\infty\)\allowbreak{} when the pair set is empty. For every finite \(0\le L_{b}\le L_{\mathrm{rel}}\)\allowbreak{} and \(s,p\ge 0\)\allowbreak{} with \(\epsilon _{s+p}<\infty\)\allowbreak{},

\begin{equation*}
\fitmath[50pt]{\begin{gathered}
|F_{A}[J,J]-A_{J}|_{s}\\
\le (1+2L_{b})^{-p}\epsilon _{s+p}\Psi _{s+p}(q),\\
\Psi _{r}(q)=\sum _{j=2}^{\infty} j^{\max (r,1)} q^{j-1}, \Psi _{r}(0)=0.
\end{gathered}}
\tag{8}
\end{equation*}
If \(J\) or \(R_A\setminus O_{\mathrm{out}}\) is empty, the
difference is zero. Fix \(\sigma\in\{0,2\}\) and suppose the
inverse on \(H_{\sigma,I}\) has norm at most \(K>0\). Put
\(e_p=(1+2L_b)^{-p}\epsilon_p\Psi_p(q)\).
If \(K e_p<1\), then

\begin{equation*}
\fitmath[50pt]{\begin{gathered}
\| (F_{A}[J,J])^{-1}\| \le K/(1-K e_{p}),\\
\| (F_{A}[J,J])^{-1}-A_{J}^{-1}\| \le K^{2} e_{p}/(1-K e_{p}).
\end{gathered}}
\tag{9}
\end{equation*}
All norms in (9) are on \(H_{\sigma ,J}\)\allowbreak{}. For \(p>0\)\allowbreak{}, \((1+2L_{b})^{p}\ge 2K \epsilon _{p} \Psi _{p}(q)\)\allowbreak{} suffices for the bound 2K. More generally, if at integer scales \(N\ge 1\)\allowbreak{} the displayed data obey \(q_{N}\le q_{\ast}<1\)\allowbreak{}, \(L_{b}(N)\ge c N^{\alpha}\)\allowbreak{}, \(K_{N}\le C_{K} N^{t_{K}}\)\allowbreak{} and \(\epsilon _{p}(N)\le C_{p} N^{\nu _{p}}\)\allowbreak{}, with \(p,c,\alpha ,C_{K},C_{p}>0\)\allowbreak{} and real \(t_{K}\)\allowbreak{},\(\nu _{p}\)\allowbreak{}, then

\begin{equation*}
\fitmath[50pt]{\begin{gathered}
K_{N} e_{p}(N)\le C_{K} C_{p}(2c)^{-p}\Psi _{p}(q_{\ast})\\
N^{t_{K}+\nu _{p}-\alpha  p}.
\end{gathered}}
\tag{10}
\end{equation*}
Thus if \(\eta =\alpha p-t_{K}-\nu _{p}>0\)\allowbreak{}, it is at most 1/2 whenever

\begin{equation*}
\fitmath[0pt]{N\ge \max \{1,[2C_{K} C_{p}(2c)^{-p}\Psi _{p}(q_{\ast})]^{1/\eta}\}.}
\end{equation*}
These statements require an inverse on the indicated space. An \(L^{2}\)\allowbreak{} inverse hypothesis supplies (9) for \(\sigma =0\)\allowbreak{}; it supplies no high-moment inverse bound.

The relative geometry is intrinsic to A. If \(R_{A}\)\allowbreak{} lies over a base set \(B_{g}\)\allowbreak{} and \(J\) lies over \(B_{\mathrm{in}}\subseteq B_{\mathrm{out}}\subseteq B_g\), then the infimum of \(|k-k'|_2+|\ell-\ell'|\) over \((k,\ell)\in B_{\mathrm{in}}\) and \((k',\ell')\in B_g\setminus B_{\mathrm{out}}\) is a lower bound for \(L_{\mathrm{rel}}\)\allowbreak{}, with the same empty-set convention. If \(B_{\mathrm{out}}=B_g\cap C_{\mathrm{out}}\), the relevant outside set is \(B_{g}\setminus C_{\mathrm{out}}\)\allowbreak{}.

For explicit closure, let \(B_{\mathrm{in}}^{g}\subset B_{\mathrm{out}}^{g}\)\allowbreak{} be finite integer base rectangles, translated if desired, and set, at these fixed parameters,

\begin{equation*}
\fitmath[0pt]{\begin{gathered}
A=(S_{\mathrm{full}} \cap  (B_{\mathrm{in}}^{g} \times\mathbb N))\\
\cup  ((B_{\mathrm{out}}^{g} \times\mathbb N) \setminus  S_{\mathrm{full}}).
\end{gathered}}
\end{equation*}
Write \(R_{\mathrm{full}}=Z_{\mathrm{full}}\setminus S_{\mathrm{full}}\)\allowbreak{}. Retaining the parent's singular coordinates over a child rectangle \(C_{\mathrm{in}}\)\allowbreak{} and its regular coordinates over \(C_{\mathrm{out}}\)\allowbreak{}, where \(C_{\mathrm{in}}\subset C_{\mathrm{out}}\)\allowbreak{}, gives exactly

\begin{equation*}
\fitmath[50pt]{\begin{gathered}
(S_{\mathrm{full}} \cap  ((B_{\mathrm{in}}^{g} \cap  C_{\mathrm{in}}) \times\mathbb N))\\
\cup  (R_{\mathrm{full}} \cap  ((B_{\mathrm{out}}^{g} \cap  C_{\mathrm{out}}) \times\mathbb N)).
\end{gathered}}
\tag{11}
\end{equation*}
The intersections are nested, and each is either a rectangle or empty.
If the child pair lies in \(Q_c+k_0\) for an allowed \(c\) and
\(|\theta_0+\omega\cdot k_0|\le T\), then (11) is a time translate
of a member of \(F\). Its interaction is the direct compression of \(V\),
and (8) uses the parent's regular set \(R_A\). Intersecting with an
integer time rectangle also preserves this class without increasing
the family count.

(D) Shift-window covers and low-radius hybrid-\(L^{2}\)\allowbreak{}-bad sites. Fix \(0<\delta \le 1\)\allowbreak{} and \(\zeta >0\)\allowbreak{}. With the family F in (A), set

\begin{equation*}
\fitmath[50pt]{\begin{gathered}
S_{R}=T_{R}+1, Q_{R}=BN+S_{R}, \Lambda _{R}=2(2BN+S_{R}),\\
D_{\mathrm{hyb}}=(2048/\pi ^{2})m W S_{R} r_{N}(Q_{R}^{2}+2)/\kappa ,\\
h_{R}=\delta /(2\Lambda _{R}), C_{\mathrm{count}}=\lfloor 2D_{\mathrm{hyb}} \Lambda _{R}/\zeta \rfloor,\\
d_{\ast}(\omega ,t)=\min _{I \in  F}\operatorname{dist}(0,\operatorname{spec} H_{I}(\omega ,t)),\\
g(\omega)=|\{t \in  [-S_{R},S_{R}]:d_{\ast}(\omega ,t)<2\delta\}|_{1},\\
G_{\zeta}=\{\omega  \in  \Omega :g(\omega)\le \delta  D_{\mathrm{hyb}}/\zeta\}.
\end{gathered}}
\tag{12}
\end{equation*}
Here \(S_{R}\)\allowbreak{},\(Q_{R}\)\allowbreak{},\(D_{\mathrm{hyb}}\)\allowbreak{},\(C_{\mathrm{count}}\)\allowbreak{} are scalars, and the templates in F are evaluated on their fixed sets throughout [-\(S_{R}\)\allowbreak{},\(S_{R}\)\allowbreak{}], even outside their original defining sign cells. The set \(G_{\zeta}\)\allowbreak{} is compact and \(|\Omega\setminus G_\zeta|_2\le\zeta\). For every \(\omega\)\allowbreak{} in it,

\begin{equation*}
\fitmath[0pt]{\{t \in  [-T_{R},T_{R}]:d_{\ast}(\omega ,t)\le \delta\}}
\end{equation*}
has a cover by at most \(C_{\mathrm{count}}\)\allowbreak{} closed intervals of length \(h_{R}\)\allowbreak{}, with disjoint interiors, contained in [-\(S_{R}\)\allowbreak{},\(S_{R}\)\allowbreak{}] and in \(\{d_{\ast}\le 3\delta /2\}\)\allowbreak{}. If \(C_{\mathrm{count}}=0\)\allowbreak{} this bad section is empty.

For any \(\theta_0\in\mathbb R\) call a site \(z=(k,\ell,n)\)
bad in the local \(L^2\) sense at low radius if
\(|\ell|+n\le R\), \(|d_z(\omega,\theta_0)|\le\Theta\), and there
exist \(k_0\in\mathbb Z^2\), \(c\in\mathbb Z\), and rectangles
\(B_{\rm in}\subset B_{\rm out}\subset Q_c\) such that

\begin{equation*}
\fitmath[0pt]{|k_{0}-k|_{\infty}\le N, |c-\ell |\le N,}
\end{equation*}
and the operator \(H_{I_{\mathrm{act}}}(\omega ,\theta _{0})\)\allowbreak{}, with

\begin{equation*}
\fitmath[50pt]{\begin{gathered}
I_{\mathrm{act}}=(S_{\mathrm{full}}(\omega ,\theta _{0}) \cap  ((B_{\mathrm{in}}+k_{0}) \times\mathbb N))\\
\cup  (((B_{\mathrm{out}}+k_{0}) \times\mathbb N) \setminus  S_{\mathrm{full}}(\omega ,\theta _{0})),
\end{gathered}}
\tag{13}
\end{equation*}
fails to be invertible with inverse norm strictly less than \(\delta ^{-1}\)\allowbreak{}. Norm equality \(\delta ^{-1}\)\allowbreak{} counts as bad. This definition takes the union over all such witnesses; requiring additionally \((k,\ell)\in B_{\mathrm{in}}+k_0\) defines a subclass covered by the same bound.

Every such witness automatically satisfies \(|c|\le R+N\)\allowbreak{} and

\begin{equation*}
\fitmath[50pt]{|\theta _{0}+\omega  \cdot  k_{0}|\le T_{R}.}
\tag{14}
\end{equation*}
For every integer \(L\ge 1\)\allowbreak{}, define the compact frequency set

\begin{equation*}
\fitmath[0pt]{\begin{gathered}
G_{\mathrm{hyb}}=G_{\zeta} \cap\\
\{\omega  \in  \Omega :\min _{v \in  \mathbb Z^{2},0<|v|_{\infty}\le 2(L+N)} |\omega  \cdot  v|\ge 2h_{R}\}.
\end{gathered}}
\end{equation*}
It has complementary area at most \(\zeta+256B(L+N)h_R\). For every \(\omega\)\allowbreak{} in \(G_{\mathrm{hyb}}\)\allowbreak{}, every \(\theta _{0}\in\mathbb R\), every \(q_{0}\in\mathbb Z^{2}\)\allowbreak{}, and every spatial label (\(\ell\)\allowbreak{},n) with \(|\ell |+n\le R\)\allowbreak{}, simultaneously,

\begin{equation*}
\fitmath[50pt]{\begin{gathered}
\#\{k \in  q_{0}+K_{L}:(k,\ell ,n) \text{ is low-radius hybrid-}L^2\text{-bad}\}\\
\le K_{\mathrm{hyb}}:=r_{N} \lfloor 2D_{\mathrm{hyb}} \Lambda _{R}/\zeta \rfloor.
\end{gathered}}
\tag{15}
\end{equation*}
There are at most \(\lfloor R\rfloor^2 K_{\mathrm{hyb}}\) such sites
in the time window. The same conclusion holds on \(G_\zeta\) under
the sole strict separation condition
\(\min_{0<|v|_\infty\le2(L+N)}|\omega\cdot v|>h_R\).

Alternatively, for \(0<\gamma \le 1\)\allowbreak{} and \(b_{d}>1\)\allowbreak{} define the closed set

\begin{equation*}
\fitmath[0pt]{D_{\gamma ,b_{d}}=\{\omega  \in  \Omega :|\omega  \cdot  v|\ge \gamma |v|_{\infty}^{-b_{d}} \text{ for } \text{ every } \mathrm{nonzero} v \in  \mathbb Z^{2}\}.}
\end{equation*}
The conclusion holds on \(G_{\zeta}\cap D_{\gamma ,b_{d}}\)\allowbreak{} whenever \(h_{R}<\gamma [2(L+N)]^{-b_{d}}\)\allowbreak{}; its complementary area is at most \(\zeta+64B\gamma(1+1/(b_d-1))\).

(E) Polynomial and simultaneous-scale bounds for this hybrid family. The m in the count is the one in (5). In particular, with \(H=R+N+1\)\allowbreak{},

\begin{equation*}
\fitmath[50pt]{\begin{gathered}
K_{\mathrm{hyb}}\le (4096/\pi ^{2})m W S_{R} r_{N}^{2}(Q_{R}^{2}+2)\Lambda _{R}/(\kappa  \zeta)\\
\le C_{B}^{\mathrm{hyb}}(W/\kappa)(N+1)^{22} H^{11} \zeta ^{-1},
\end{gathered}}
\tag{16}
\end{equation*}
where the following explicit constant is allowed:

\begin{equation*}
\fitmath[0pt]{\begin{gathered}
c_{A}=2\pi +2+4B, c_{P}=1+(16/\pi ^{2})c_{A}^{2},\\
c_{S}=2\pi +3+2B, c_{Q}=B+c_{S}, c_{\Lambda}=2(2B+c_{S}),\\
C_{B}^{\mathrm{hyb}}=(131072\cdot 175616/\pi ^{2})c_{P}^{3} c_{S} c_{\Lambda}(c_{Q}^{2}+2).
\end{gathered}}
\end{equation*}
The bound is uniform for \(0<\Theta \le 1\)\allowbreak{}. It has no inverse power of \(\delta\)\allowbreak{} and is independent of L,\(q_{0}\)\allowbreak{},\(\theta _{0}\)\allowbreak{} once separation holds.

For a family of integer scales \(N\ge 1\)\allowbreak{}, fix the same a,b and suppose \(1\le R_{N}\le C_{R} N^{a_{R}}\)\allowbreak{}, \(1\le L_{N}\le C_{L} N^{\chi}\)\allowbreak{} with \(L_{N}\)\allowbreak{} integer, \(C_{R},C_{L}\ge 1\)\allowbreak{} and \(a_{R},\chi \ge 0\)\allowbreak{}. Let each \(U_{N}\)\allowbreak{} be given on the whole \(\Omega\)\allowbreak{} with (1) and \(\kappa _{N}\ge \kappa _{0}>0\)\allowbreak{}, and let \(0<\Theta _{N}\le 1\)\allowbreak{}. Set

\begin{equation*}
\fitmath[0pt]{\begin{gathered}
p_{R}=\max (a_{R},1), \chi '=\max (\chi ,1),\\
\zeta _{N}=\zeta _{\ast}N^{-s}, \delta _{N}=\delta _{\ast}N^{-\tau},\\
\zeta _{\ast}>0, s>0, 0<\delta _{\ast}\le 1, \tau \ge 0.
\end{gathered}}
\end{equation*}
Using the family and good set at each of its own parameters gives

\begin{equation*}
\fitmath[50pt]{\begin{gathered}
K_{\mathrm{hyb}}(N)\le 2^{22} C_{B}^{\mathrm{hyb}}(W/\kappa _{0})(C_{R}+2)^{11} \zeta _{\ast}^{-1}\\
N^{22+11p_{R}+s}, (17)\\
|\Omega  \setminus  G_{\mathrm{hyb}}(N)|_{2}\\
\le \zeta _{\ast}N^{-s}+32(C_{L}+1)\delta _{\ast}N^{\chi '-\tau -1}.
\end{gathered}}
\tag{18}
\end{equation*}
For dyadic \(N_{j}=2^j N_0\)\allowbreak{}, \(N_{0}\ge 1\)\allowbreak{} integer, if \(\tau +1>\chi '\)\allowbreak{}, the intersection of all these compact sets is compact and its complementary area is at most

\begin{equation*}
\fitmath[50pt]{\begin{gathered}
\zeta _{\ast}N_{0}^{-s}/(1-2^{-s})\\
+32(C_{L}+1)\delta _{\ast}N_{0}^{-(\tau +1-\chi ')}\\
/(1-2^{-(\tau +1-\chi ')}).
\end{gathered}}
\tag{19}
\end{equation*}
If (19) is less than 3W/2, the intersection has positive area. On it (15) holds at every listed scale for all original shifts and translated windows simultaneously. For the alternative fixed Diophantine set, the sufficient conditions

\begin{equation*}
\fitmath[0pt]{\begin{gathered}
\tau +1\ge b_{d} \chi ',\\
\delta _{\ast}<8B \gamma [2(C_{L}+1)]^{-b_{d}}
\end{gathered}}
\end{equation*}
give separation at every \(N\ge1\). Intersecting this fixed set
with all \(G_{\zeta_N}\) along the dyadic sequence costs at most
\[
 \frac{\zeta_\ast N_0^{-s}}{1-2^{-s}}
 +64B\gamma\bigl(1+1/(b_d-1)\bigr).
\]

Here we count the sites at which a local \(L^2\) bound fails for
one of the specified rectangles. We may replace \(|\ell|+n\le R\)
by \(|\ell|+n<R\) in this upper bound. Appendix~\ref{app:fact02}
applies this count to the multiscale induction.

\subsection*{Proof}\phantomsection\addcontentsline{toc}{subsection}{Proof}
We first construct a finite family of fixed coordinate sets. We
then compare the corresponding Schur complements by means of
\hyperref[app:fact16]{Appendix~P} and \hyperref[app:fact07]{Appendix~G}.
The interval estimate in \hyperref[app:fact17]{Appendix~Q} will be
applied to the resulting family.

\subsubsection*{1. Singular indices and the partition of parameter space}
Let \(N\ge1\) be an integer. Fix \(R,T\ge1\), \(a\le b\),
\(B=1+\max(|a|,|b|)\) and \(0<\Theta\le1\). Put
\(K_N=\{k\in\mathbb Z^2:|k|_\infty\le N\}\), \(r_N=(2N+1)^2\),
\(Z_N=K_N\times\mathbb Z\times\mathbb N\) and
\(\mu_{\ell,n}^2=1+j_{|\ell|,n}^2\).
The frequency region is
\(\Omega=\{\rho(1,\alpha):1\le\rho\le2,\ a\le\alpha\le b\}\).
Put

\begin{equation*}
\fitmath[0pt]{\begin{gathered}
A_{0}=2BN+T,\\
C=\{z \in  Z_{N}:\mu _{z}^{2}\le A_{0}^{2}+\Theta\}, P=\#C.
\end{gathered}}
\end{equation*}
For each \((\omega,\theta)\in\Omega\times[-T,T]\) and \(k\in K_N\),
we have \(|\omega\cdot k+\theta|\le 2BN+T=A_0\). Hence
\[
 S(\omega,\theta)=\{z:|\mu_z^2-(\omega\cdot k+\theta)^2|
                 \le\Theta\}\subseteq C.
\]
This argument leaves the ambient operator untruncated.

The square comparison recorded in \hyperref[app:fact17]{Appendix~Q}, proof (2.1), states, with all disk multiplicities retained, that

\begin{equation*}
\fitmath[0pt]{\begin{gathered}
\#\{(\ell ,n):j_{|\ell |,n}^{2}\le x\}\\
\le  Q_{sq}(x) \le  (4/\pi ^{2}) \max (x,0),\\
Q_{sq}(x)=\#\{(u,v) \in  N^{2}:(\pi ^{2}/4)(u^{2}+v^{2})\le x\}.
\end{gathered}}
\end{equation*}
Extend the Dirichlet disk functions by zero to the square
\((-1,1)^2\). This preserves \(L^2\) norms and Dirichlet energies.
Separation of variables gives the square eigenvalues
\((\pi^2/4)(u^2+v^2)\). By the min--max principle, the \(j\)-th disk
eigenvalue is at least the \(j\)-th square eigenvalue. Counting pairs
\((u,v)\) whose coordinates are both at most \((2/\pi)\sqrt{x}\)
gives the displayed upper bound. The same argument yields
\(j_{|\ell|,n}^2\ge\pi^2/2\). Consequently \(C\) is finite and

\begin{equation*}
\fitmath[50pt]{\begin{gathered}
P \le  r_{N} Q_{sq}(A_{0}^{2}+\Theta -1)\\
\le  (4/\pi ^{2}) r_{N} A_{0}^{2}.
\end{gathered}}
\tag{P1}
\end{equation*}
The last inequality uses \(\Theta \le 1\)\allowbreak{}. In particular \(\mu _{z}^{2}-\Theta >0\)\allowbreak{}.

For every \(z=(k,\ell ,n)\)\allowbreak{} in C introduce the four affine planes in \(R^{3}\)\allowbreak{} with coordinates (\(\omega _{1}\)\allowbreak{},\(\omega _{2}\)\allowbreak{},\(\theta\)\allowbreak{}):

\begin{equation*}
\fitmath[0pt]{\begin{gathered}
\omega  \cdot  k+\theta  = \pm \sqrt{\mu _{z}^{2}-\Theta},\\
\omega  \cdot  k+\theta  = \pm \sqrt{\mu _{z}^{2}+\Theta}.
\end{gathered}}
\end{equation*}
Include also the six supporting planes

\begin{equation*}
\fitmath[0pt]{\begin{gathered}
\omega _{1}=1, \omega _{1}=2,\\
\omega _{2}=a \omega _{1}, \omega _{2}=b \omega _{1},\\
\theta =-T, \theta =T.
\end{gathered}}
\end{equation*}
After deleting repeated planes, let M denote their number, so \(M\le 4P+6\)\allowbreak{}. Planes corresponding to \(k=0\)\allowbreak{} are retained; their \(\theta\)\allowbreak{} coefficient is 1. In particular they are genuine planes. No general-position assumption is made. A stratum is a nonempty sign cell of this arrangement: for each affine defining function its sign is fixed in \{-1,0,1\}. Such a cell is convex and relatively open in its affine span. These cells, in dimensions 0,1,2,3, partition \(R^{3}\)\allowbreak{}.

An arrangement of \(m\) affine hyperplanes in dimension \(d\)
has at most \(\sum_{i=0}^d\binom mi\) full-dimensional cells.
Indeed, each new cell produced by the last plane corresponds to
a cell of the induced arrangement on that plane. The increase is
therefore bounded by the corresponding count for \(m-1\) planes
in dimension \(d-1\). The assertion follows by Pascal's identity,
starting with one region for \(m=0\). This argument applies on
every affine flat and includes coincident planes.

A stratum of codimension \(j\) spans the intersection of \(j\)
of the \(M\) planes with independent normals. Its remaining strict
inequalities define a relatively open subset of this intersection.
Choose such \(j\) planes in a fixed order. On the resulting flat
there are at most \(\sum_{i=0}^{3-j}\binom{M-j}{i}\) full-dimensional
cells of the restricted arrangement. Summing over the choices of
planes gives

\begin{equation*}
\fitmath[50pt]{\begin{gathered}
\#\text{ all } \mathrm{strata} \le  \sum _{j=0}^{3} \operatorname{binom}(M,j)\\
\sum _{i=0}^{3-j} \operatorname{binom}(M-j,i)\\
= \sum _{q=0}^{3} 2^{q} \operatorname{binom}(M,q)\\
= 1+2M+4 \operatorname{binom}(M,2)+8 \operatorname{binom}(M,3)\\
\le  2(M+1)^{3}\\
\le  686(P+1)^{3}.
\end{gathered}}
\tag{P2}
\end{equation*}
Binomial coefficients vanish when the lower index exceeds the upper one.
For the middle identity, sum
\(\binom{M}{j}\binom{M-j}{i}=\binom{M}{i+j}\binom{i+j}{j}\)
over \(j\). For the penultimate inequality, bound the preceding polynomial
by \(1+2M+2M^2+(4/3)M^3\) and compare its coefficients with those of
\(2(M+1)^3\). The last inequality uses \(M+1\le4P+7\le7(P+1)\).

The six parameter supporting planes imply that each whole sign cell is either contained in \(\Omega\times[-T,T]\) or disjoint from it. Retain the contained cells, denoted by A. This statement remains true when \(a=b\)\allowbreak{}: the parameter region then lies on the coincident frequency-side plane, and its cells are lower-dimensional cells already counted in (P2).

For any z in C, singular membership is exactly

\begin{equation*}
\fitmath[0pt]{\begin{gathered}
\sqrt{\mu _{z}^{2}-\Theta}\le |\omega  \cdot  k+\theta |\\
\le \sqrt{\mu _{z}^{2}+\Theta}.
\end{gathered}}
\end{equation*}
The four signs of the corresponding affine functions determine these two closed inequalities, including all equalities. Hence S is constant on each cell t in A; write its value as \(S_{t}\)\allowbreak{}. Every point of the closed parameter region lies on exactly one retained cell. In particular no edge, face, multiple intersection or vertex is omitted.

\subsubsection*{2. Enumeration of the nested rectangles}
For each integer c with \(|c|\le R+N\)\allowbreak{} set

\begin{equation*}
\fitmath[0pt]{Q_c=K_N\times([c-N,c+N]\cap\mathbb Z).}
\end{equation*}
An integer rectangle in \(Q_{c}\)\allowbreak{} means the product of three nonempty integer intervals contained in the three coordinate intervals of \(Q_{c}\)\allowbreak{}, or the empty set. Empty rectangles have only one representation. An admissible pair is (\(B_{\mathrm{in}}\)\allowbreak{},\(B_{\mathrm{out}}\)\allowbreak{}) with \(B_{\mathrm{in}}\subset B_{\mathrm{out}}\subset Q_{c}\)\allowbreak{}, both rectangles. Put \(O_{\mathrm{in}}=B_{\mathrm{in}}\times\mathbb N\) and \(O_{\mathrm{out}}=B_{\mathrm{out}}\times\mathbb N\). Every radial index is included in these lifts. Define

\begin{equation*}
\fitmath[0pt]{I_{t,c,B_{\mathrm{in}},B_{\mathrm{out}}}=(S_{t} \cap  O_{\mathrm{in}}) \cup  (O_{\mathrm{out}} \setminus  S_{t}).}
\end{equation*}
Let F be the set of distinct coordinate sets obtained by taking every retained cell, every c, and every admissible pair. This is an explicitly prescribed finite family; it does not depend on actual \(\omega\)\allowbreak{}, \(\theta\)\allowbreak{} or U.

In each coordinate there are \(d=2N+1\) points and
\(v_N=d(d+1)/2=(2N+1)(N+1)\) nonempty intervals. A nested pair
of nonempty intervals has endpoints
\(1\le x_1\le x_2\le x_3\le x_4\le d\), ordered from the outer left
endpoint to the outer right endpoint. The map
\((x_1,x_2,x_3,x_4)\mapsto(x_1,x_2+1,x_3+2,x_4+3)\)
is a bijection onto the strictly increasing quadruples in
\(\{1,\ldots,d+3\}\). Hence there are
\(u_N=\binom{d+3}4=\binom{2N+4}4\) choices.
In three coordinates there are \(u_N^3\) pairs with nonempty
inner rectangle and \(1+v_N^3\) with empty inner rectangle. Set

\begin{equation*}
\fitmath[0pt]{\begin{gathered}
b_{N}=1+v_{N}^{3}+u_{N}^{3},\\
m_{R}=2 \lfloor R+N \rfloor+1.
\end{gathered}}
\end{equation*}
These are the exact counts of admissible pairs and angular centers. For a convenient coarse bound, the number of nested pairs is no larger than the number of all ordered rectangle pairs, so

\begin{equation*}
\fitmath[50pt]{b_{N} \le  (1+v_{N}^{3})^{2} \le 4v_{N}^{6}\le 256(N+1)^{12}.}
\tag{P3}
\end{equation*}
The last step uses \(v_{N}<2(N+1)^{2}\)\allowbreak{}. Combining (P2) and (P3) proves

\begin{equation*}
\fitmath[50pt]{\begin{gathered}
m:=\#F \le  m_{R} b_{N} [1+2M+4 \operatorname{binom}(M,2)+8 \operatorname{binom}(M,3)]\\
\le 686 m_{R} b_{N}(P+1)^{3}\\
\le 175616 m_{R}(N+1)^{12}(P+1)^{3}.
\end{gathered}}
\tag{P4}
\end{equation*}
At a parameter point choose its unique cell t. Then \(S_{t}=S(\omega ,\theta)\)\allowbreak{}, so the actual hybrid \(I=(S\cap O_{\mathrm{in}})\cup(O_{\mathrm{out}}\setminus S)\) equals the corresponding member of F. Conversely a fixed member remains a legitimate fixed coordinate compression at parameters outside its defining cell, even though it need not then be the actual hybrid. This is precisely what permits using one finite-family spectral theorem.

If \(B_{\mathrm{out}}\)\allowbreak{} is nonempty, every base point of \(B_{\mathrm{out}}\)\allowbreak{} retains all sufficiently large radial indices: the removed set is contained in the finite set C. In particular the construction has no radial cutoff. If \(B_{\mathrm{out}}\)\allowbreak{} is empty, I is empty. Rectangular clipping by an external axis-parallel integer time box preserves admissibility after time translation; no choices of that external box and no size of that box enter (P4).

\subsubsection*{3. The operator domains under translation}
Let \(U:\Omega\to L^\infty(\mathbb T^2\times D;\mathbb R)\) be given on the whole frequency region and be independent of \(\theta\)\allowbreak{}. In the chart \(u(\rho ,\alpha)= U(\rho (1,\alpha))\)\allowbreak{}, suppose its supremum is at most \(M_{U}\)\allowbreak{} and its separate Lipschitz constants are \(M_{r}\)\allowbreak{} and \(M_{a}\)\allowbreak{}. No smallness of these constants is needed in this section. Write \(V(\omega)=3 M_{U(\omega)^{2}}\)\allowbreak{}. For a fixed coordinate subset I of \(Z_{N}\)\allowbreak{} define

\begin{equation*}
\fitmath[0pt]{\begin{gathered}
H_{I}(\omega ,\theta)=\operatorname{diag}(\mu _{z}^{2}-(\omega  \cdot  k+\theta)^{2})_{[I]}\\
+V(\omega)[I,I],\\
D_{I}=\{v \in  \ell ^{2}(I):\sum _{z \in  I} \mu _{z}^{4} |v_{z}|^{2}<\infty\},\\
V_{I}=\{v \in  \ell ^{2}(I):\sum _{z \in  I} \mu _{z}^{2} |v_{z}|^{2}<\infty\}.
\end{gathered}}
\end{equation*}
The empty-set conventions are those of \hyperref[app:fact17]{Appendix~Q}: the operator on the zero space is invertible, its inverse norm is zero, and its spectral distance from zero is +\(\infty\)\allowbreak{}. Arbitrary coordinate subsets and nonzero shifts are interpreted on the complex spaces.

The diagonal operator \(P_I\) with entries \(\mu_z^2\) is self-adjoint
on \(D_I\). The entries \(\mu_z^{-2}\) of its inverse tend to zero
outside finite subsets of \(I\), since the spatial comparison in section~1
gives finite sublevel sets and there are only \(r_N\) time labels.
Thus \(P_I\) has compact resolvent. Throughout the parameter window,
the time diagonal has norm at most \(A_0^2\), while \(V[I,I]\) is
self-adjoint with norm at most \(3M_U^2\). These bounded perturbations
preserve self-adjointness on \(D_I\) and a finite lower bound. The form
domain is \(V_I\), since the only unbounded form term is
\(\sum_{z\in I}\mu_z^2|v_z|^2\). For a sufficiently negative real
spectral parameter, the resolvent identity and the Neumann series
for the bounded perturbation composed with the unperturbed resolvent
give compactness of the perturbed resolvent.

The domain, self-adjointness and compact-resolvent argument also applies to any fixed finite set of time labels: its use of \(K_{N}\)\allowbreak{} was only the finiteness of those labels and boundedness of the time diagonal. The uniform bound (P5) below is stated for I in F.

Equivalently, on a fixed finite set of time labels the maximal diagonal
domain \(\{v:(d_zv_z)_{z\in I}\in\ell^2\}\) equals \(D_I\).
Both inclusions follow from \(\mu_z^2=d_z+(\omega\cdot k+\theta)^2\)
and boundedness of the second term on that time set. The argument works
uniformly in the choice of \(I\). On the full time lattice we make no
uniform graph equivalence claim and use the maximal diagonal domain
as in \hyperref[app:fact07]{Appendix~G}.

The inverse chart gives

\begin{equation*}
\fitmath[0pt]{\begin{gathered}
\| U(\omega)-U(\omega ')\| _{\infty}\\
\le L_{U} \| \omega -\omega '\| _{1}, L_{U}=M_{r}+B M_{a}.
\end{gathered}}
\end{equation*}
To see the bound, \(|\rho -\rho '|=|\omega _{1}-\omega '_{1}|\)\allowbreak{} and \(|\alpha -\alpha '|\le |\omega _{2}-\omega '_{2}|+A|\omega _{1}-\omega '_{1}|\)\allowbreak{}, where \(A=\max (|a|,|b|)\)\allowbreak{}; join two chart points by the two coordinate segments, both inside the chart rectangle. Consequently, on the window, the difference of two \(H_{I}\)\allowbreak{} extends to a bounded operator with

\begin{equation*}
\fitmath[50pt]{\begin{gathered}
\| H_{I}(\omega ,\theta)-H_{I}(\omega ',\theta ')\|\\
\le (2A_{0} N+6M_{U} L_{U})\| \omega -\omega '\| _{1}\\
+2A_{0}|\theta -\theta '|.
\end{gathered}}
\tag{P5}
\end{equation*}
Indeed \(|x^{2}-y^{2}|\le 2A_{0}|x-y|\)\allowbreak{} when \(|x|,|y|\le A_{0}\)\allowbreak{}, and \(\| 3U^{2}-3(U')^{2}\| _{\infty}\le 6M_{U}\| U-U'\| _{\infty}\)\allowbreak{}. There is no derivative of a moving projection in (P5): each I is fixed.

For \(k_0\in\mathbb Z^2\) let \(I+k_0\) denote translation in the time coordinates alone and put \(E_{k_0}v=\exp(i k_0\cdot\phi)v\). This unitary maps \(D_{I}\)\allowbreak{} onto \(D_{I+k_{0}}\)\allowbreak{} and \(V_{I}\)\allowbreak{} onto \(V_{I+k_{0}}\)\allowbreak{}, since it changes no spatial label. The diagonal identity and the multiplication identity are respectively

\begin{equation*}
\fitmath[0pt]{\begin{gathered}
\mu _{z}^{2}-(\omega  \cdot (k+k_{0})+\theta _{0})^{2}\\
=\mu _{z}^{2}-(\omega  \cdot  k+(\theta _{0}+\omega  \cdot  k_{0}))^{2},\\
E_{k_{0}}^{\ast} M_{U^{2}} E_{k_{0}}=M_{U^{2}}.
\end{gathered}}
\end{equation*}
Coordinate projections are carried to their time translates. Therefore

\begin{equation*}
\fitmath[50pt]{\begin{gathered}
E_{k_{0}}^{\ast} H_{I+k_{0}}(\omega ,\theta _{0}) E_{k_{0}}\\
=H_{I}(\omega ,\theta _{0}+\omega  \cdot  k_{0})
\end{gathered}}
\tag{P6}
\end{equation*}
as closed operators on the specified domains. This is also part (iv) of \hyperref[app:fact17]{Appendix~Q}. It holds for every real \(\theta _{0}\)\allowbreak{} and every \(k_{0}\)\allowbreak{}; neither is required to be bounded. There is no angular translation identity, and angular centers are counted separately in (P4).

\subsubsection*{4. The regular sites and the principal Schur matrix}
This section makes explicit a relative-ambient version of the path argument in \hyperref[app:fact16]{Appendix~P}. The generality is needed when the global operator is itself a hybrid or is clipped by a larger box. All its claims are at one parameter value; no regularity of sharp projections in the parameters is used.

Let \(Z_{\mathrm{full}}=\mathbb Z^2\times\mathbb Z\times\mathbb N\)
and fix any coordinate subset \(A\) of \(Z_{\mathrm{full}}\).
It may be the full set, a time cutoff, a base-box lift or a hybrid.
At fixed \((\omega,\theta_0)\) put
\[
 \begin{aligned}
 d_z&=\mu_z^2-(\omega\cdot k+\theta_0)^2,
 & S_A&=\{z\in A:|d_z|\le\Theta\},\\
 R_A&=A\setminus S_A,
 & T_A&=V(\omega)[A,A].
 \end{aligned}
\]
Extend matrices by zero to \(Z_{\mathrm{full}}\) when taking their
weighted norms. Fix \(0\le\beta<1\) and set

\begin{equation*}
\fitmath[0pt]{\begin{gathered}
\rho _{b}(z,z')=|k-k'|_{2}+|\ell -\ell '|,\\
w_{r,\sigma}(z,z')=(1+\rho _{b}(z,z'))^{r}\\
(1+|n-n'|)^{\beta}(\mu _{z}/\mu _{z'})^{\sigma},\\
|C|_{r}=\max _{\sigma  \in  \{0,2\}} \max \{\sup _{z} \sum _{z}' w_{r,\sigma}(z,z')|C_{zz}'|, \sup _{z}' \sum _{z} w_{r,\sigma}(z,z')|C_{zz}'|\}.
\end{gathered}}
\end{equation*}
Assume independently that \(\epsilon _{0}=|T_{A}|_{0}<\Theta\)\allowbreak{}; write \(q=\epsilon _{0}/\Theta\)\allowbreak{}. Every higher \(\epsilon _{r}=|T_{A}|_{r}\)\allowbreak{} used below is separately assumed finite. \(L^{\infty}\)\allowbreak{} boundedness of U alone does not supply these hypotheses. For \(\sigma =0,2\)\allowbreak{} use

\begin{equation*}
\fitmath[0pt]{\begin{gathered}
H_{\sigma ,A}=\{v:\sum _{z \in  A}\mu _{z}^{2\sigma}|v_{z}|^{2}<\infty\},\\
D_{\sigma ,A}=\{v \in  H_{\sigma ,A}:(d_{zv_{z}}) \in  H_{\sigma ,A}\}.
\end{gathered}}
\end{equation*}
These are the maximal diagonal domains. Coordinate restrictions of them define all domains below. Let \(O_{\mathrm{out}}\)\allowbreak{} be the complete-radial lift of a finite base rectangle and let J be any subset of \(S_{A}\cap O_{\mathrm{out}}\)\allowbreak{}. Define

\begin{equation*}
\fitmath[0pt]{\begin{gathered}
R_{+}=R_{A} \cap  O_{\mathrm{out}}, S_{+}=S_{A} \cap  O_{\mathrm{out}},\\
I=J \cup  R_{+}.
\end{gathered}}
\end{equation*}
The singular-fibre conclusion of \hyperref[app:fact07]{Appendix~G}, part 1, applies on \(Z_{\mathrm{full}}\)\allowbreak{} at these \(\omega\)\allowbreak{},\(\theta _{0}\)\allowbreak{} and \(0<\Theta \le 1\)\allowbreak{}. Thus each (k,\(\ell\)\allowbreak{}) has at most one singular radial index; restricting to A preserves this property. In particular J is finite and has at most as many coordinates as the base rectangle defining \(O_{\mathrm{out}}\)\allowbreak{}. Both angular signs remain separate base labels. This conclusion does not impose a cutoff on the infinitely many regular indices.

For the local finite-time set \(I\), we have \(D_{0,I}=D_I\)
as in section~3. In general the domain on \(H_2\) is
\(D_{2,I}=\{v:\sum_{z\in I}\mu_z^8|v_z|^2<\infty\}\).
This can differ from \(D_I\), and each assertion on \(H_2\)
uses its specified domain.

The weighted row and column sums give operator norms on \(H_{\sigma}\)\allowbreak{} by conjugating with \(\mu ^{\sigma}\)\allowbreak{} and applying the Schur test. The radial and base weights are submultiplicative and the \(\mu\)\allowbreak{} ratios telescope; hence coordinate restrictions decrease the norms and \(|AB|_{r}\le |A|_{r}|B|_{r}\)\allowbreak{}. These are the weighted algebra estimates in facts \hyperref[app:fact07]{Appendix~G} and \hyperref[app:fact16]{Appendix~P}.

On either regular set \(R_{A}\)\allowbreak{} or \(R_{+}\)\allowbreak{}, the diagonal inverse is bounded by \(\Theta ^{-1}\)\allowbreak{} and takes \(H_{\sigma}\)\allowbreak{} into its maximal diagonal domain. For either such set Q, the Neumann series

\begin{equation*}
\fitmath[50pt]{G_{Q}=\sum _{j\ge 0}(-D_{Q}^{-1}T_{A}[Q,Q])^{j} D_{Q}^{-1}}
\tag{P7}
\end{equation*}
converges in the low weighted matrix norm and on both \(H_\sigma\)
spaces with norm at most \((\Theta-\epsilon_0)^{-1}\). If
\(u=G_Q f\), then \(u=D_Q^{-1}(f-T_A[Q,Q]u)\), so \(u\) belongs
to the operator domain and \((D_Q+T_A[Q,Q])u=f\). The same Neumann
inverse forces \(u=0\) in the homogeneous equation. A maximal diagonal
operator is closed and remains closed under bounded perturbations.
Thus (P7) gives the regular inverse on the stated domain. The two
weighted spaces share the same entrywise series.

Use the abbreviations \(G_{R}=G_{R_{A}}\)\allowbreak{}, \(G_{+}=G_{R_{+}}\)\allowbreak{}. Define

\begin{equation*}
\fitmath[0pt]{\begin{gathered}
F_{A}=D_{S_{A}}+T_{A}[S_{A},S_{A}]-T_{A}[S_{A},R_{A}]G_{R} T_{A}[R_{A},S_{A}],\\
F_{+}=D_{S_{+}}+T_{A}[S_{+},S_{+}]-T_{A}[S_{+},R_{+}]G_{+T_{A}}[R_{+},S_{+}].
\end{gathered}}
\end{equation*}
These are bounded operators on the singular spaces since \(|d_{z}|\le \Theta\)\allowbreak{} there. Write \(A_{J}=F_{+}[J,J]\)\allowbreak{}. In the order \(R_{+}\)\allowbreak{},J, the actual hybrid operator has domain \(D_{\sigma ,R_{+}}\oplus H_{\sigma ,J}\)\allowbreak{} and factors as

\begin{equation*}
\fitmath[50pt]{\begin{gathered}
H_{I} = [1 0; T_{A}[J,R_{+}]G_{+} 1]\\
\operatorname{diag}(D_{R_{+}}+T_{A}[R_{+},R_{+}], A_{J})\\
[1 G_{+T_{A}}[R_{+},J]; 0 1].
\end{gathered}}
\tag{P8}
\end{equation*}
The outer factors and their inverses are bounded. The right factor and its inverse preserve the domain, because \(G_{+}\)\allowbreak{} maps into the actual regular domain. Multiplication of these factors on that domain proves (P8). It follows that, separately on each \(H_{\sigma}\)\allowbreak{},

\begin{equation*}
\fitmath[50pt]{\begin{gathered}
H_{I} \text{ is } \mathrm{invertible} \Longleftrightarrow  A_{J} \text{ is } \mathrm{invertible},\\
(H_{I}^{-1})[J,J]=A_{J}^{-1}.
\end{gathered}}
\tag{P9}
\end{equation*}
In particular an \(L^{2}\)\allowbreak{} hybrid inverse bound K supplies \(\| A_{J}^{-1}\| _{H_{0}\to H_{0}}\le K\)\allowbreak{}. A full outer inverse supplies the inverse of \(F_{+}\)\allowbreak{} on \(S_{+}\)\allowbreak{}, whose JJ corner need not be \(A_{J}^{-1}\)\allowbreak{}. It supplies the needed principal inverse by this reasoning when \(S_{+}=J\)\allowbreak{}. This is exactly the distinction in \hyperref[app:fact16]{Appendix~P}, now on the actual ambient A.

Define the actual relative buffer distance by

\begin{equation*}
\fitmath[50pt]{L_{\mathrm{rel}}=\inf \{\rho _{b}(z,y):z \in  J, y \in  R_{A} \setminus  O_{\mathrm{out}}\},}
\tag{P10}
\end{equation*}
with infimum +\(\infty\)\allowbreak{} for an empty pair set. For any finite \(L_{b}\ge 0\)\allowbreak{} with \(L_{b}\le L_{\mathrm{rel}}\)\allowbreak{} and any \(s,p\ge 0\)\allowbreak{} with \(\epsilon _{s+p}<\infty\)\allowbreak{},

\begin{equation*}
\fitmath[50pt]{\begin{gathered}
|F_{A}[J,J]-A_{J}|_{s}\\
\le (1+2L_{b})^{-p} \epsilon _{s+p} \Psi _{s+p}(q),\\
\Psi _{r}(q)=\sum _{m\ge 2}m^{\max (r,1)} q^{m-1}, \Psi _{r}(0)=0.
\end{gathered}}
\tag{P11}
\end{equation*}
If J or \(R_{A}\setminus O_{\mathrm{out}}\)\allowbreak{} is empty the difference is exactly zero. Here is the reason the ambient A in (P10) is essential and sufficient. Expanding (P7), the self-energy with \(m\ge 2\)\allowbreak{} factors of \(T_{A}\)\allowbreak{} has paths \(z_{0}\)\allowbreak{},\(z_{m}\)\allowbreak{} in J and \(z_{1}\)\allowbreak{},...,\(z_{m-1}\)\allowbreak{} in \(R_{A}\)\allowbreak{}, with value

\begin{equation*}
\fitmath[0pt]{\begin{gathered}
(-1)^{m-2} \prod_{i=1}^{m} (T_{A})_{z_{i-1},z_{i}}\\
/ \prod_{i=1}^{m-1} d_{z_{i}}.
\end{gathered}}
\end{equation*}
Its absolute low row and column sums are at most \(\epsilon _{0}^{m} \Theta ^{-(m-1)}=\epsilon _{0} q^{m-1}\)\allowbreak{}, which is summable. Subtraction of the local series cancels precisely the paths entirely inside \(R_{+}\)\allowbreak{}. Every remaining path visits y in \(R_{A}\setminus O_{\mathrm{out}}\)\allowbreak{}. If \(h_{i}=\rho _{b}(z_{i-1},z_{i})\)\allowbreak{}, its outbound and return lengths are each at least \(L_{b}\)\allowbreak{}, so \(\sum _{i} h_{i}\ge 2L_{b}\)\allowbreak{}. Put \(r=s+p\)\allowbreak{}. Then

\begin{equation*}
\fitmath[0pt]{\begin{gathered}
(1+\rho _{b}(z_{0},z_{m}))^{s}\\
\le (1+2L_{b})^{-p} (1+\sum _{i} h_{i})^{s+p}\\
\le (1+2L_{b})^{-p} m^{\max (r-1,0)} \sum _{a=1}^{m}(1+h_{a})^{r}.
\end{gathered}}
\end{equation*}
For \(r=0\)\allowbreak{} the last inequality reads \(1\le m\)\allowbreak{}; for \(0<r\le 1\)\allowbreak{} it is subadditivity, and for \(r\ge 1\)\allowbreak{} it follows from convexity applied to the average of 1+\(h_{i}\)\allowbreak{}. Put the high base weight on the indicated edge a and low base weights on all others. Radial factors are submultiplicative and \(\mu\)\allowbreak{} ratios telescope along the path. Repeated row or column summation bounds each term by \(\epsilon _{r} \epsilon _{0}^{m-1} \Theta ^{-(m-1)}\)\allowbreak{}. Summing over a gives the additional factor m, and summing over m proves (P11). All these arguments use nonnegative absolute majorants, so infinite regular tails cause no interchange problem. When \(\epsilon _{0}=0\)\allowbreak{} every entry of \(T_{A}\)\allowbreak{} vanishes and (P11) follows directly. This is the proof of the buffer estimate of \hyperref[app:fact16]{Appendix~P} with its path set restricted to the actual \(R_{A}\)\allowbreak{}; no absent ambient vertex is inserted.

For example, suppose \(R_{A}\)\allowbreak{} is contained in the complete-radial lift of a base set \(B_{g}\)\allowbreak{}, and J lies over \(B_{\mathrm{in}}\subset B_{\mathrm{out}}\subset B_{g}\)\allowbreak{}. Then

\begin{equation*}
\fitmath[50pt]{\begin{gathered}
L_{\mathrm{geom}}=\inf \{\operatorname{dist}_{b}(b,b'):b \in  B_{\mathrm{in}},b' \in  B_{g} \setminus  B_{\mathrm{out}}\}\\
\le L_{\mathrm{rel}},
\end{gathered}}
\tag{P12}
\end{equation*}
with the same empty-set convention. Here \(\operatorname{dist}_{b}((k,\ell),(k',\ell '))=|k-k'|_{2}+|\ell -\ell '|\)\allowbreak{}. In particular if a nominal outer box \(C_{\mathrm{out}}\)\allowbreak{} is clipped to \(B_{\mathrm{out}}=B_{g}\cap C_{\mathrm{out}}\)\allowbreak{}, then \(B_{g}\setminus B_{\mathrm{out}}=B_{g}\setminus C_{\mathrm{out}}\)\allowbreak{}. Points outside \(B_{g}\)\allowbreak{} do not reduce this geometric buffer. A lower bound asserted only for a different set of outside vertices does not replace (P10).

Finally set \(e_{p}=(1+2L_{b})^{-p}\epsilon _{p} \Psi _{p}(q)\)\allowbreak{}. If \(H_{I}\)\allowbreak{} has an inverse bound K on a specified \(H_{\sigma}\)\allowbreak{} and K \(e_{p}<1\)\allowbreak{}, then

\begin{equation*}
\fitmath[50pt]{\begin{gathered}
\| (F_{A}[J,J])^{-1}\|  \le  K/(1-K e_{p}),\\
\| (F_{A}[J,J])^{-1}-A_{J}^{-1}\|  \le K^{2} e_{p}/(1-K e_{p}).
\end{gathered}}
\tag{P13}
\end{equation*}
Indeed the Schur test bounds the error by \(e_{p}\)\allowbreak{} on that \(H_{\sigma}\)\allowbreak{}, and factorization \(A_{J}+E=A_{J}(1+A_{J}^{-1}E)\)\allowbreak{} gives its Neumann inverse. For \(p>0\)\allowbreak{} the sufficient bound \((1+2L_{b})^{p}\ge 2K \epsilon _{p} \Psi _{p}(q)\)\allowbreak{} gives the bound 2K. The hypothesis requires an inverse on the specified space; neither an \(H_{2}\)\allowbreak{} inverse norm nor a high matrix norm of an inverse is inferred from an \(L^{2}\)\allowbreak{} bound.

For later scale choices, if \(q_{N}\le q_{\ast}<1\)\allowbreak{}, \(L_{b}(N)\ge c N^{\alpha}\)\allowbreak{}, \(K_{N}\le C_{K} N^{\tau}\)\allowbreak{}, \(\epsilon _{p}(N)\le C_{p} N^{\nu}\)\allowbreak{} with \(p,c,\alpha >0\)\allowbreak{}, then

\begin{equation*}
\fitmath[50pt]{\begin{gathered}
K_{N} e_{p}(N)\le C_{K} C_{p} (2c)^{-p} \Psi _{p}(q_{\ast})\\
N^{\tau +\nu -\alpha  p}.
\end{gathered}}
\tag{P14}
\end{equation*}
Thus \(\alpha p>\tau +\nu\)\allowbreak{} is a sufficient decay exponent; the exact threshold is 
\begin{equation*}\fitmath{N\ge \max (1,(2C_{K} C_{p}(2c)^{-p}\Psi _{p}(q_{\ast}))^{1/(\alpha  p-\tau -\nu)})}\end{equation*}
. Moment finiteness without the displayed growth bound does not give this scale bound. If the local inverse is given by spectral goodness with gap \(\delta\)\allowbreak{}, one may use \(K=\delta ^{-1}\)\allowbreak{} in (P13).

\subsubsection*{5. Intersections of nested rectangles}
Fix the parameters and put
\(S_{\mathrm{full}}=\{z\in Z_{\mathrm{full}}:|d_z|\le\Theta\}\)
and \(R_{\mathrm{full}}=Z_{\mathrm{full}}\setminus S_{\mathrm{full}}\).
Suppose a parent operator is compressed to

\begin{equation*}
\fitmath[0pt]{\begin{gathered}
A=(S_{\mathrm{full}} \cap  (B_{\mathrm{in}}^{g} \times\mathbb N))\\
\cup  (R_{\mathrm{full}} \cap  (B_{\mathrm{out}}^{g} \times\mathbb N)),\\
B_{\mathrm{in}}^{g} \subset  B_{\mathrm{out}}^{g},
\end{gathered}}
\end{equation*}
where the base sets are axis-parallel integer rectangles,
possibly translated. The singular and regular sets are
\(S_A=S_{\rm full}\cap(B_{\rm in}^g\times\mathbb N)\) and
\(R_A=R_{\rm full}\cap(B_{\rm out}^g\times\mathbb N)\).
For nested rectangles \(C_{\rm in}\subset C_{\rm out}\), retain
the singular sites in \(A\) over \(C_{\rm in}\) and the regular
ones in \(A\) over \(C_{\rm out}\). This gives

\begin{equation*}
\fitmath[50pt]{\begin{gathered}
(S_{\mathrm{full}} \cap  ((B_{\mathrm{in}}^{g} \cap  C_{\mathrm{in}}) \times\mathbb N))\\
\cup  (R_{\mathrm{full}} \cap  ((B_{\mathrm{out}}^{g} \cap  C_{\mathrm{out}}) \times\mathbb N)).
\end{gathered}}
\tag{P15}
\end{equation*}
The two displayed intersections are nested: membership in the first implies membership in both \(B_{\mathrm{out}}^{g}\)\allowbreak{} and \(C_{\mathrm{out}}\)\allowbreak{}. Intersections of integer rectangles are rectangles or empty. If the child pair lies in a time-translated \(Q_{c}\)\allowbreak{}, so does the intersection pair. After undoing that time translation, (P15) is one of the actual hybrids enumerated in section 2 whenever its effective shift lies in [-T,T]. No radial label is cut in either rectangular lift.

The compressed parent interaction restricted to (P15) equals the direct compression of V, by the identity \(P_{I} P_{A}=P_{I}\)\allowbreak{} for I subset A. Thus (P9) and (P11) apply relative to the parent's actual \(R_{A}\)\allowbreak{}. More explicitly take \(O_{\mathrm{out}}=(B_{\mathrm{out}}^g\cap C_{\mathrm{out}})\times\mathbb N\) in Section 4 and \(J=S_{\mathrm{full}}\cap((B_{\mathrm{in}}^g\cap C_{\mathrm{in}})\times\mathbb N)\). This gives \(I=J\cup(R_A\cap O_{\mathrm{out}})\). In (P12) take \(B_{g}=B_{\mathrm{out}}^{g}\)\allowbreak{}; the omitted regular sites are in \(B_{\mathrm{out}}^{g}\setminus C_{\mathrm{out}}\)\allowbreak{}. Neither the complement of the parent box nor removed singular sites contribute to an exiting regular path.

Intersecting both rectangles with the lift of an integer time
rectangle also gives a pair of the same form and the corresponding
compression of the original operator.

\subsubsection*{6. The number of visits to a spatial mode}
In this section \(a<b\)\allowbreak{}, \(W=b-a>0\)\allowbreak{}, and the whole-frequency family from section 3 satisfies the additional radial smallness hypothesis

\begin{equation*}
\fitmath[0pt]{\kappa =1-6M_{U} M_{r}>0.}
\end{equation*}
There is no Schur-norm smallness assumption in this section. Such smallness and the high moments in section 4 are separate hypotheses. Fix \(R\ge 1\)\allowbreak{}, integer \(N\ge 1\)\allowbreak{}, \(0<\Theta \le 1\)\allowbreak{}, \(0<\delta \le 1\)\allowbreak{} and \(\zeta >0\)\allowbreak{}, and now choose the enumeration window in sections 1--2 to be

\begin{equation*}
\fitmath[50pt]{\begin{gathered}
T=T_{R}=2\pi  R+2+2BN,\\
S_{R}=T_{R}+1, Q_{R}=BN+S_{R}, \Lambda _{R}=2(2BN+S_{R}),\\
D_{\mathrm{hyb}}=(2048/\pi ^{2}) m W S_{R} r_{N}(Q_{R}^{2}+2)/\kappa ,\\
h_{R}=\delta /(2\Lambda _{R}),\\
C_{\mathrm{hyb}_{\mathrm{count}}}=\lfloor 2D_{\mathrm{hyb}} \Lambda _{R}/\zeta \rfloor.
\end{gathered}}
\tag{P16}
\end{equation*}
Here m is the actual number of distinct sets in the fixed family F of section 2, not just the number \(m_{R}\)\allowbreak{} of angular centers. In particular the planes, their retained cells, and all coordinate sets in F are constructed once using \(T_{R}\)\allowbreak{}. The letters \(S_{R}\)\allowbreak{} and \(Q_{R}\)\allowbreak{} in (P16) are scalars, not the singular set or the base boxes \(Q_{c}\)\allowbreak{}. Also define

\begin{equation*}
\fitmath[50pt]{\begin{gathered}
d_{\ast}(\omega ,t)=\min _{I \in  F} \operatorname{dist}(0,\operatorname{spec} H_{I}(\omega ,t)),\\
g(\omega)=|\{t \in  [-S_{R},S_{R}]:d_{\ast}(\omega ,t)<2\delta\}|_{1},\\
G_{\zeta}=\{\omega  \in  \Omega :g(\omega)\le \delta  D_{\mathrm{hyb}}/\zeta\}.
\end{gathered}}
\tag{P17}
\end{equation*}
An empty member has spectral distance +\(\infty\)\allowbreak{}. The family has a nonempty member: choose any c, \(B_{\mathrm{in}}=B_{\mathrm{out}}=Q_{c}\)\allowbreak{}, and any retained parameter cell. Thus \(d_{\ast}\)\allowbreak{} is finite. Each template \(H_{I}\)\allowbreak{} is evaluated on its fixed set I throughout the enlarged window [-\(S_{R}\)\allowbreak{},\(S_{R}\)\allowbreak{}], even outside the cell that originally produced I. No assertion that it is then an actual hybrid is needed, and no new enumeration is needed on the enlarged window.

\subsubsection*{6.1. Application of the spectral covering estimate}
Use parts (i)--(v) of \hyperref[app:fact17]{Appendix~Q}, with its \(J=[a,b]\)\allowbreak{}, N, \(M=M_{U}\)\allowbreak{}, \(M_{r}\)\allowbreak{}, \(M_{a}\)\allowbreak{} and \(\kappa\)\allowbreak{} as here, its family equal to F, and its \(T=T_{R}\)\allowbreak{}. Every family member is a fixed coordinate subset of \(Z_{N}\)\allowbreak{}; it is independent of \(\omega\)\allowbreak{}, t and U. Finiteness and its cardinality estimate are (P4). The given U is real, defined on the whole frequency region, independent of t, and has the required two chart Lipschitz constants. The common domains and exact time-translation identity are (P5)--(P6). These check every non-arithmetic hypothesis of those parts of that proposition.

In particular, for every \(X>0\)\allowbreak{} and \(\epsilon >0\)\allowbreak{}, that proposition gives

\begin{equation*}
\fitmath[50pt]{\begin{gathered}
|\{(\omega ,t) \in  \Omega\times [-X,X]:d_{\ast}(\omega ,t)\le \epsilon\}|_{3}\\
\le  \min \{3WX,(1024/\pi ^{2})m W X \epsilon  r_{N} ((BN+X)^{2}+\epsilon)/\kappa\}.
\end{gathered}}
\tag{P18}
\end{equation*}
This uses fixed compressions only. It does not differentiate a parameter-dependent projection. With \(X=S_{R}\)\allowbreak{} and \(\epsilon =2\delta\)\allowbreak{}, the right side is at most \(\delta D_{\mathrm{hyb}}\)\allowbreak{}. The frequency set \(G_{\zeta}\)\allowbreak{} in (P17) is compact, and

\begin{equation*}
\fitmath[50pt]{|\Omega  \setminus  G_{\zeta}|_{2}\le \zeta .}
\tag{P19}
\end{equation*}
For clarity, the closed-set feature uses the open widened sublevel \(d_{\ast}<2\delta\)\allowbreak{}: continuity gives lower semicontinuity of its indicator at each fixed t, and Fatou gives lower semicontinuity of g. Its sublevel in (P17) is therefore closed. The area estimate follows by integrating g, using (P18), and dividing by \(\delta D_{\mathrm{hyb}}/\zeta\). Here \(D_{\mathrm{hyb}}>0\)\allowbreak{} because m,W,\(S_{R}\)\allowbreak{},\(r_{N}\)\allowbreak{},\(\kappa\)\allowbreak{} are positive.

For every \(\omega\)\allowbreak{} in \(G_{\zeta}\)\allowbreak{} the set

\begin{equation*}
\fitmath[50pt]{\{t \in  [-T_{R},T_{R}]:d_{\ast}(\omega ,t)\le \delta\}}
\tag{P20}
\end{equation*}
is covered by at most \(C_{\mathrm{hyb}_{\mathrm{count}}}\)
closed intervals of length \(h_R\) and disjoint interiors in
\([-S_R,S_R]\cap\{d_*\le3\delta/2\}\).
Indeed, by part (iii) of \hyperref[app:fact17]{Appendix~Q},
\(d_*\) is \(\Lambda_R\)-Lipschitz on this larger interval.
A cell of width \(\delta/(2\Lambda_R)\) meeting (P20) therefore
lies in \(\{d_*\le3\delta/2\}\subset\{d_*<2\delta\}\).
Every retained cell is contained in \([-S_R,S_R]\), so the number
of cells times \(h_R\) is at most \(g(\omega)\). This gives (P16),
including the empty set when \(C_{\mathrm{hyb}_{\mathrm{count}}}=0\).
It bounds the size of the cover, irrespective of the number of
components of (P20).

\subsubsection*{6.2. The range of the translated shift}
We include the elementary spatial upper estimate used in the proof of part (vi) of \hyperref[app:fact17]{Appendix~Q}:

\begin{equation*}
\fitmath[50pt]{j_{\nu ,n}^{2}\le 4\pi ^{2} n^{2}+4\nu ^{2}\le 4\pi ^{2}(n+\nu)^{2}.}
\tag{P21}
\end{equation*}
Indeed in the angular sector \(\exp (i \nu  \vartheta)\)\allowbreak{}, take radial trial functions \(v(r)=r^{-1/2}f(r)\)\allowbreak{} supported on \(1/2<r<1\)\allowbreak{} and extended by zero to the smaller disk, with f in the n-dimensional span of \(\sin (2\pi  j(r-1/2))\)\allowbreak{}, \(1\le j\le n\)\allowbreak{}. They are in the Dirichlet form domain. Integration of the derivative cross term, using the zero endpoint values of f, gives the radial energy and mass as

\begin{equation*}
\fitmath[0pt]{\begin{gathered}
\int _{1/2}^{1} (|f'|^{2}+(\nu ^{2}-1/4)r^{-2}|f|^{2}) dr,\\
\int _{1/2}^{1} |f|^{2} dr.
\end{gathered}}
\end{equation*}
The sine expansion bounds the derivative term by 4\(\pi ^{2} n^{2}\)\allowbreak{} times the mass. The potential term is at most 4\(\nu ^{2}\)\allowbreak{} times the mass, including \(\nu =0\)\allowbreak{}, when that potential is negative. Min-max in this angular sector of the Fourier--Bessel realization in \hyperref[app:fact07]{Appendix~G} proves the first inequality in (P21). The second uses \(n,\nu \ge 0\)\allowbreak{} and \(\pi ^{2}\ge 1\)\allowbreak{}. This is a trial-space argument for an upper bound, not a truncation of the operators being estimated.

Fix an original shift \(\theta_0\in\mathbb R\) and a time label
\(k\in\mathbb Z^2\). For \(z=(k,\ell,n)\) with \(|\ell|+n\le R\)
and \(|\mu_z^2-(\theta_0+\omega\cdot k)^2|\le\Theta\), (P21) implies

\begin{equation*}
\fitmath[50pt]{\begin{gathered}
|\theta _{0}+\omega  \cdot  k|\\
\le \sqrt{j_{|\ell |,n}^{2}+2}\le 2\pi  R+2.
\end{gathered}}
\tag{P22}
\end{equation*}
Every nearby associated center \(k_{0}\)\allowbreak{} with \(|k_{0}-k|_{\infty}\le N\)\allowbreak{} therefore satisfies, since \(\| \omega \| _{1}\le 2B\)\allowbreak{},

\begin{equation*}
\fitmath[50pt]{\begin{gathered}
|\theta _{0}+\omega  \cdot  k_{0}|\\
\le 2\pi  R+2+2BN=T_{R}.
\end{gathered}}
\tag{P23}
\end{equation*}
Every integer c with \(|c-\ell |\le N\)\allowbreak{} also satisfies \(|c|\le R+N\)\allowbreak{}. Thus c belongs to the angular-center family of section 2. This argument uses the true radius \(|\ell|+n\), and does not substitute an angular cutoff for the required low-radius hypothesis. It is valid for every \(\theta _{0}\)\allowbreak{}, however large, and every location of k and \(k_{0}\)\allowbreak{}.

\subsubsection*{6.3. Counting the possible centers}
At the original parameters (\(\omega\)\allowbreak{},\(\theta _{0}\)\allowbreak{}) let \(S_{\mathrm{full}}\)\allowbreak{} be the true singular set on \(Z_{\mathrm{full}}\)\allowbreak{} as in section 5. If B is a base rectangle, write B+\(k_{0}\)\allowbreak{} for translation in its two time coordinates only. For any allowed c and any nested pair \(B_{\mathrm{in}}\subset B_{\mathrm{out}}\subset Q_{c}\)\allowbreak{} define the actual local hybrid coordinate set

\begin{equation*}
\fitmath[50pt]{\begin{gathered}
I_{\mathrm{act}}=(S_{\mathrm{full}} \cap  ((B_{\mathrm{in}}+k_{0}) \times\mathbb N))\\
\cup  (((B_{\mathrm{out}}+k_{0}) \times\mathbb N) \setminus  S_{\mathrm{full}}).
\end{gathered}}
\tag{P24}
\end{equation*}
It carries the compression of \(\operatorname{diag}(d_z)+V(\omega)\)
on \(D_{I_{\mathrm{act}}}\). Thus the local \(L^2\) criterion of
part (D) concerns a singular \(z=(k,\ell,n)\) with \(|\ell|+n\le R\)
for which some \(k_0\in\mathbb Z^2\), \(c\in\mathbb Z\) satisfy
\(|k_0-k|_\infty\le N\), \(|c-\ell|\le N\), and for some nested
pair in \(Q_c\) the operator on (P24) fails to be invertible or
has \(L^2\) inverse norm at least \(\delta^{-1}\).
We do not require \(z\) to be in the inner rectangle. Adding that
condition only decreases the count.

For any witness put \(t_0=\theta_0+\omega\cdot k_0\).
By (P23), \(t_0\in[-T_R,T_R]\). Translating (P24) by \(-k_0\)
changes its singular test to the one at \((\omega,t_0)\). The unique
arrangement cell containing this parameter point determines exactly
that singular set on \(Z_N\). Hence \(I_{\mathrm{act}}-k_0\) belongs
to the fixed family \(F\), including points on a face, edge, vertex or
multiple intersection. Identity (P6) identifies the closed operators
and their inverse norms. By self-adjointness and compact resolvent,

\begin{equation*}
\fitmath[50pt]{\begin{gathered}
H_{I} \mathrm{invertible} \text{ and } \| H_{I}^{-1}\| <\delta ^{-1}\\
\Longleftrightarrow  \operatorname{dist}(0,\operatorname{spec} H_{I})>\delta .
\end{gathered}}
\tag{P25}
\end{equation*}
For \(d_{I}>0\)\allowbreak{} the inverse is given by division in the orthonormal eigenbasis and has norm 1/\(d_{I}\)\allowbreak{}; its image belongs to \(D_{I}\)\allowbreak{} since the image multiplied by the eigenvalues is the original \(L^{2}\)\allowbreak{} datum. For \(d_{I}=0\)\allowbreak{}, compact resolvent makes zero an eigenvalue. This proves (P25), including equality at \(\delta ^{-1}\)\allowbreak{} in the bad class. The empty-space convention obeys the same equivalence. Thus every witness center has \(t_{0}\)\allowbreak{} in (P20).

Fix an integer \(L\ge 1\)\allowbreak{}. On \(G_{\zeta}\)\allowbreak{} impose

\begin{equation*}
\fitmath[50pt]{\min _{v \in  \mathbb Z^{2},0<|v|_{\infty}\le 2(L+N)} |\omega  \cdot  v|>h_{R}.}
\tag{P26}
\end{equation*}
For every \(q_{0}\in\mathbb Z^{2}\)\allowbreak{} and every \(\theta _{0}\in\mathbb R\), two different centers in \(q_{0}+K_{L+N}\)\allowbreak{} have effective shifts separated by more than \(h_{R}\)\allowbreak{}. Therefore each closed cover interval in (P20) contains at most one such shift. Centers with effective shift in [-\(T_{R}\)\allowbreak{},\(T_{R}\)\allowbreak{}] and with at least one bad member of F number at most \(C_{\mathrm{hyb}_{\mathrm{count}}}\)\allowbreak{}. The interval cover is already for the minimum over F, so there is no further multiplier for c, for a parameter cell or for the rectangle choice at this stage.

Fix a spatial label (\(\ell\)\allowbreak{},n) with \(|\ell |+n\le R\)\allowbreak{}. Every bad k in \(q_{0}+K_{L}\)\allowbreak{} has a witness center \(k_{0}\)\allowbreak{} in \(q_{0}+K_{L+N}\)\allowbreak{}, and k lies in \(k_{0}+K_{N}\)\allowbreak{}. This containment shows, without choosing a unique witness,

\begin{equation*}
\fitmath[50pt]{\begin{gathered}
\#\{k \in  q_{0}+K_{L}:(k,\ell ,n) \text{ is low-radius hybrid-}L^2\text{-bad}\}\\
\le K_{\mathrm{hyb}}:=r_{N} \lfloor 2D_{\mathrm{hyb}} \Lambda _{R}/\zeta \rfloor.
\end{gathered}}
\tag{P27}
\end{equation*}
The nearby-time multiplicity is \(r_{N}\)\allowbreak{}. All other discrete choices were included in m in (P16). The number of spatial labels with \(|\ell |+n\le R\)\allowbreak{} is \(\lfloor R \rfloor^{2}\)\allowbreak{}, because with \(t=\lfloor R \rfloor\)\allowbreak{} it is \(\sum _{n=1}^{t} (2(t-n)+1)=t^{2}\)\allowbreak{}. Hence all counted sites in the time window number at most \(\lfloor R \rfloor^{2} K_{\mathrm{hyb}}\)\allowbreak{}. Both angular signs are included, and \(\ell =0\)\allowbreak{} occurs once. If \(K_{\mathrm{hyb}}=0\)\allowbreak{} there are no counted sites. The conclusion holds simultaneously for every \(q_{0}\)\allowbreak{}, \(\theta _{0}\)\allowbreak{} and spatial label on the same frequency set; none of them occurs in (P17) or (P26).

One can impose the stronger, closed separation condition

\begin{equation*}
\fitmath[50pt]{\begin{gathered}
G_{\mathrm{hyb}}=G_{\zeta} \cap\\
\{\omega :\min _{0<|v|_{\infty}\le 2(L+N)}|\omega  \cdot  v|\ge 2h_{R}\}.
\end{gathered}}
\tag{P28}
\end{equation*}
It makes (P26) hold strictly and is compact. Part (v) of \hyperref[app:fact17]{Appendix~Q}, with L there replaced by L+N, gives

\begin{equation*}
\fitmath[50pt]{|\Omega  \setminus  G_{\mathrm{hyb}}|_{2}\le \zeta +256B(L+N)h_{R}.}
\tag{P29}
\end{equation*}
Alternatively define the closed set

\begin{equation*}
\fitmath[0pt]{\begin{gathered}
D_{\gamma ,b_{d}}=\{\omega  \in  \Omega :|\omega  \cdot  v|\ge \gamma  |v|_{\infty}^{-b_{d}} \text{ for } \text{ all } \mathrm{nonzero} v \in  \mathbb Z^{2}\},\\
0<\gamma \le 1, b_{d}>1.
\end{gathered}}
\end{equation*}
Then \(G_{\zeta}\cap D_{\gamma ,b_{d}}\)\allowbreak{} suffices if \(h_{R}<\gamma [2(L+N)]^{-b_{d}}\)\allowbreak{}, and its complementary area is at most \(\zeta+64B\gamma(1+1/(b_d-1))\), again by that proposition. This is a separate way to impose separation, not an assertion that an arbitrary frequency satisfying only (P17) is arithmetically good.

\subsubsection*{6.4. Polynomial bounds and summation over scales}
Substitution of (P16) into (P27) gives the exact upper bound

\begin{equation*}
\fitmath[50pt]{K_{\mathrm{hyb}}\le (4096/\pi ^{2})m W S_{R} r_{N}^{2}(Q_{R}^{2}+2)\Lambda _{R}/(\kappa  \zeta).}
\tag{P30}
\end{equation*}
In particular m must satisfy the actual enumeration (P4). It cannot be replaced by \(m_{R}\)\allowbreak{}. To display the resulting polynomial, put \(H=R+N+1\)\allowbreak{} and

\begin{equation*}
\fitmath[0pt]{\begin{gathered}
c_{A}=2\pi +2+4B, c_{P}=1+(16/\pi ^{2})c_{A}^{2},\\
c_{S}=2\pi +3+2B, c_{Q}=B+c_{S}, c_{\Lambda}=2(2B+c_{S}),\\
C_{B}^{\mathrm{hyb}}=(131072\cdot 175616/\pi ^{2})c_{P}^{3} c_{S} c_{\Lambda}(c_{Q}^{2}+2).
\end{gathered}}
\end{equation*}
Then \(A_0=2BN+T_R\le c_A H\) and \(r_N\le4(N+1)^2\).
Since \((N+1)^2H^2\ge1\), (P1) yields

\begin{equation*}
\fitmath[0pt]{P+1\le c_{P}(N+1)^{2} H^{2}.}
\end{equation*}
Also \(m_{R}\le 2H\)\allowbreak{}, \(S_{R}\le c_{S}\)\allowbreak{} H, \(Q_{R}\le c_{Q}\)\allowbreak{} H, \(\Lambda _{R}\le c_{\Lambda}\)\allowbreak{} H and \(r_{N}^{2}\le 16(N+1)^{4}\)\allowbreak{}. Consequently

\begin{equation*}
\fitmath[50pt]{\begin{gathered}
m\le 351232 c_{P}^{3} (N+1)^{18} H^{7},\\
K_{\mathrm{hyb}}\le C_{B}^{\mathrm{hyb}} (W/\kappa)(N+1)^{22} H^{11} \zeta ^{-1}.
\end{gathered}}
\tag{P31}
\end{equation*}
The first inequality substitutes the P bound into (P4). The second substitutes that first inequality and the other four bounds into (P30): the power of N+1 is \(18+4=22\)\allowbreak{}, the power of H is \(7+1+2+1=11\)\allowbreak{}, and \(4096\cdot 351232\cdot 16=131072\cdot 175616\)\allowbreak{}. The family depends on \(\Theta\)\allowbreak{}, but these upper bounds are uniform for \(0<\Theta \le 1\)\allowbreak{}. Neither (P30) nor (P31) has an inverse power of \(\delta\)\allowbreak{}: the section length and the grid width contain the same factor \(\delta\)\allowbreak{}, which cancels. The small \(\delta\)\allowbreak{} is instead used to bound for arithmetic separation at a large time window.

For a scale statement, fix the frequency chart and suppose, for every integer \(N\ge 1\)\allowbreak{} under consideration, that \(R_{N}\ge 1\)\allowbreak{}, \(R_{N}\le C_{R} N^{a_{R}}\)\allowbreak{}, \(1\le L_{N}\le C_{L} N^{\chi}\)\allowbreak{}, with \(C_{R},C_{L}\ge 1\)\allowbreak{}, \(a_{R},\chi \ge 0\)\allowbreak{} and \(L_{N}\)\allowbreak{} integer. Let \(U_{N}\)\allowbreak{} be given on the whole frequency region with its own stated bounds and \(\kappa _{N}\ge \kappa _{0}>0\)\allowbreak{}. The thresholds \(\Theta _{N}\)\allowbreak{} may be any numbers in (0,1]. Put

\begin{equation*}
\fitmath[0pt]{\begin{gathered}
p_{R}=\max (a_{R},1), \chi '=\max (\chi ,1),\\
\zeta _{N}=\zeta _{\ast} N^{-s}, \delta _{N}=\delta _{\ast} N^{-\tau},\\
\zeta _{\ast}>0, s>0, 0<\delta _{\ast}\le 1, \tau \ge 0.
\end{gathered}}
\end{equation*}
Since \(N+1\le 2N\)\allowbreak{} and \(R_{N}+N+1\le (C_{R}+2)N^{p_{R}}\)\allowbreak{}, (P31) implies

\begin{equation*}
\fitmath[50pt]{\begin{gathered}
K_{\mathrm{hyb}}(N)\le 2^{22} C_{B}^{\mathrm{hyb}}(W/\kappa _{0})(C_{R}+2)^{11} \zeta _{\ast}^{-1}\\
N^{22+11p_{R}+s}.
\end{gathered}}
\tag{P32}
\end{equation*}
The compact sets (P28) have complementary area at most

\begin{equation*}
\fitmath[50pt]{\zeta _{\ast}N^{-s}+32(C_{L}+1)\delta _{\ast}N^{\chi '-\tau -1}.}
\tag{P33}
\end{equation*}
Indeed \(\Lambda _{R}\ge 4BN\)\allowbreak{} gives \(h_{R}\le \delta _{\ast}N^{-\tau -1}/(8B)\)\allowbreak{}, and \(L_{N}+N\le (C_{L}+1)N^{\chi '}\)\allowbreak{}. This proves (P33) by (P29). For dyadic \(N_{j}=2^{j} N_{0}\)\allowbreak{}, \(N_{0}\ge 1\)\allowbreak{} integer, if \(\tau +1>\chi '\)\allowbreak{}, their intersection is compact and has complementary area at most

\begin{equation*}
\fitmath[50pt]{\begin{gathered}
\zeta _{\ast}N_{0}^{-s}/(1-2^{-s})\\
+32(C_{L}+1)\delta _{\ast} N_{0}^{-(\tau +1-\chi ')}\\
/(1-2^{-(\tau +1-\chi ')}).
\end{gathered}}
\tag{P34}
\end{equation*}
This is countable subadditivity and the two convergent geometric series. If the displayed loss is smaller than 3W/2, that single compact set is nonempty and has positive area. It has (P27) at every listed scale, for every original shift and every translated time window simultaneously. With the alternative fixed set \(D_{\gamma ,b_{d}}\)\allowbreak{}, sufficient uniform separation conditions are

\begin{equation*}
\fitmath[50pt]{\begin{gathered}
\tau +1\ge b_{d} \chi ',\\
\delta _{\ast}<8B \gamma [2(C_{L}+1)]^{-b_{d}}.
\end{gathered}}
\tag{P35}
\end{equation*}
Compare the bound for \(h_R\) with
\(\gamma[2(C_L+1)]^{-b_d}N^{-b_d\chi'}\). The strict inequality
between the constants also covers the case of equal exponents.
Intersecting all \(G_{\zeta_N}\) with the fixed Diophantine set
costs at most
\[
 \frac{\zeta_\ast N_0^{-s}}{1-2^{-s}}
 +64B\gamma\bigl(1+1/(b_d-1)\bigr).
\]

We may take $R$ to be the threshold in the chain estimate.
Replacing $r\le R$ by $r<R$ preserves the bound, with the same
$T_R$ and family size $m$. The count uses the given $U_N$ and
the local $L^2$ criterion. Appendix~\ref{app:fact02} relates this
criterion to failure of a local inverse estimate at the current
potential. The bound is uniform under time translation because a
low spatial label confines the effective shift to a bounded interval.

\section{Length of chains of nearly resonant sites}\label{app:fact11}
We prove the chain estimate used in Section~\DiskRef{sec:geometry}{3}.
At large radius, Appendix~\ref{app:fact18} reduces the problem
to counting lattice points on a line. We give a bound for this
number which is uniform in the time shift.

\phantomsection\addcontentsline{toc}{subsection}{Statement}
Let \(\mathbb N=\{1,2,\ldots\}\)\allowbreak{}. For a vector, \(|\cdot|_\infty\)\allowbreak{} denotes its maximum norm; for a measurable subset of \(\mathbb R^2\)\allowbreak{}, \(|\cdot|\)\allowbreak{} denotes Lebesgue area. Let \(j_{\nu,n}\)\allowbreak{} be the \(n\)\allowbreak{}-th positive zero of the Bessel function \(J_\nu\)\allowbreak{}, for integers \(\nu\ge0\)\allowbreak{}, \(n\ge1\)\allowbreak{}. For real \(\nu\ge0\)\allowbreak{}, \(t>0\)\allowbreak{}, define \(X(\nu,t)>\nu\)\allowbreak{} by

\begin{equation*}
\fitmath[0pt]{\sqrt{X(\nu,t)^2-\nu^2}-\nu\arccos(\nu/X(\nu,t))=t, \qquad X(\nu,0)=\nu.}
\end{equation*}
Fix an absolute constant \(C_{\rm aff}\ge1\)\allowbreak{} for which

\begin{equation*}
\fitmath[50pt]{|j_{\nu,n}^2-X(\nu,\pi(n-1/4))^2| \le C_{\rm aff}(1+\nu/n)^{4/3}}
\tag{S1}
\end{equation*}
for every pair of integer indices. Such a constant exists by \hyperref[app:fact19]{Appendix~S}.

The following definitions specify the low-radius threshold. Fix \(\Omega\ge1\)\allowbreak{}, \(0<\gamma\le1\)\allowbreak{}, and an integer \(\Gamma\ge2\)\allowbreak{}. Put

\begin{equation*}
\fitmath[0pt]{A=8+\pi^2,\quad B_0=A+\tfrac14,\quad L_0=\sqrt{1+A/4}, \quad c=\pi/\sqrt{2B_0},\quad c_0=2\pi/\sqrt5,}
\end{equation*}

\begin{equation*}
\fitmath[0pt]{C_{\rm iso}=\max\{1,((2\Omega+L_0+2)/c)^3\}, \quad \delta_\Gamma=\gamma\Gamma^{-6},\quad \kappa_\Gamma=\gamma\Gamma^{-5},\quad \epsilon_\Gamma=\gamma^6\Gamma^{-46},}
\end{equation*}

\begin{equation*}
\fitmath[0pt]{M_\Gamma=\Gamma+\max\left\{ 2C_{\rm iso}\Gamma^3,8,4\Omega\Gamma,\sqrt2, (2A\Gamma/\delta_\Gamma)^{3/2}, \sqrt{2\Gamma/\delta_\Gamma},8/\delta_\Gamma\right\},}
\end{equation*}

\begin{equation*}
\fitmath[0pt]{G_\Gamma=\left\lceil\Gamma+c_0^{-1}(2\sqrt2\,\Omega\Gamma+2)\right\rceil, \quad u_\Gamma=1+M_\Gamma,\quad s_\Gamma=3/(4u_\Gamma),}
\end{equation*}

\begin{equation*}
\fitmath[0pt]{Q_\Gamma=2+C_{\rm aff}u_\Gamma^{4/3},\quad F_\Gamma=4Q_\Gamma+(1+\pi)^2G_\Gamma^2s_\Gamma^{-4},}
\end{equation*}

\begin{equation*}
\fitmath[50pt]{R_\Gamma=\left\lceil8(Q_\Gamma+1+\Omega G_\Gamma) +2F_\Gamma/\epsilon_\Gamma\right\rceil.}
\tag{S2}
\end{equation*}
Here \(R_\Gamma\)\allowbreak{} depends only on \(\Omega,\gamma,\Gamma\)\allowbreak{} and the fixed absolute constant \(C_{\rm aff}\)\allowbreak{}; it is independent of the frequency, the temporal shift, the singular threshold, and the chain.

For completeness the frequency set is specified explicitly. Let

\begin{equation*}
\fitmath[0pt]{V_\Gamma=\{v=(h,a,b)\in\mathbb Z^2\times\mathbb Z\times\mathbb Z: 0<|v|_\infty\le G_\Gamma\}.}
\end{equation*}
A vector in this set is primitive if the greatest common divisor of its four coordinates is one. Two vectors are called nonproportional if they are linearly independent over \(\mathbb R\)\allowbreak{}. For \(\omega\in\mathbb R^2\)\allowbreak{}, set

\begin{equation*}
\fitmath[0pt]{\eta_\Gamma(\omega)= \min_{\substack{(h,a)\in\mathbb Z^2\times\mathbb Z\\ 0<\max(|h|_\infty,|a|)\le\Gamma}}|\omega\cdot h-a|,}
\end{equation*}

\begin{equation*}
\fitmath[0pt]{\chi_\Gamma(\omega)= \min_{\substack{v=(h,a,b),\ w=(h',a',b')\in V_\Gamma\\ v,w\ \mathrm{nonproportional}}} \ \min_{\theta\in[s_\Gamma,\pi/2]} \max\{|a\theta+\pi b-(\omega\cdot h)\sin\theta|, |a'\theta+\pi b'-(\omega\cdot h')\sin\theta|\},}
\end{equation*}

\begin{equation*}
\fitmath[0pt]{\zeta_\Gamma(\omega)= \min_{\substack{v=(h,a,b)\in V_\Gamma\ \mathrm{primitive}\\ e\in\{-1,1\}}} |\omega\cdot h+eX(|a|,\pi|b|)|.}
\end{equation*}
Define one set, common to all scales, by

\begin{equation*}
\fitmath[50pt]{\mathcal G_\gamma=[-\Omega,\Omega]^2\cap \bigcap_{\Gamma=2}^{\infty} \{\omega:\eta_\Gamma(\omega)\ge\delta_\Gamma, \chi_\Gamma(\omega)\ge2\epsilon_\Gamma, \zeta_\Gamma(\omega)\ge\kappa_\Gamma\}.}
\tag{S3}
\end{equation*}
There is a finite constant \(C_\Omega\)\allowbreak{}, depending only on \(\Omega\)\allowbreak{} and the fixed absolute choice in (S1), with the following properties. The set \(\mathcal G_\gamma\)\allowbreak{} is closed and

\begin{equation*}
\fitmath[50pt]{|[-\Omega,\Omega]^2\setminus\mathcal G_\gamma|\le C_\Omega\gamma, \qquad R_\Gamma\le C_\Omega\gamma^{-12}\Gamma^{92}.}
\tag{S4}
\end{equation*}
For every \(\omega\in\mathcal G_\gamma\)\allowbreak{}, every integer \(\Gamma\ge2\)\allowbreak{}, every real \(\vartheta\)\allowbreak{}, every \(0<\Theta\le1\)\allowbreak{}, every real \(K\ge1\)\allowbreak{}, and every finite ordered sequence of distinct sites

\begin{equation*}
\fitmath[0pt]{z_i=(k_i,\ell_i,n_i)\in\mathbb Z^2\times\mathbb Z\times\mathbb N, \qquad i=1,\ldots,N,}
\end{equation*}
assume

\begin{equation*}
\fitmath[0pt]{|j_{|\ell_i|,n_i}^2+1-(\omega\cdot k_i+\vartheta)^2|\le\Theta,}
\end{equation*}

\begin{equation*}
\fitmath[50pt]{|k_{i+1}-k_i|_\infty\le\Gamma,\qquad |\ell_{i+1}-\ell_i|\le\Gamma\qquad(1\le i<N),}
\tag{S5}
\end{equation*}
with no assumed bound on radial steps. Assume the multiplicity condition only for the following spatial labels:

\begin{equation*}
\fitmath[50pt]{\#\{i:(\ell_i,n_i)=(\ell,n)\}\le K \quad\text{whenever }(\ell,n)\in\mathbb Z\times\mathbb N \text{ and }|\ell|+n<R_\Gamma.}
\tag{S6}
\end{equation*}
Then

\begin{equation*}
\fitmath[50pt]{N\le C_\Omega\gamma^{-31}\Gamma^{234}K.}
\tag{S7}
\end{equation*}
All quantifiers in (S5)--(S7) hold simultaneously on the single set (S3). In particular a multiplicity bound for every spatial label is sufficient, but no multiplicity bound above \(R_\Gamma\)\allowbreak{} is needed. Both angular signs, every positive radial label, and all time labels are retained. The angular pair \(\ell,-\ell\)\allowbreak{} for \(\ell>0\)\allowbreak{} is counted with its two real sine/cosine multiplicities, and the angular zero mode is counted once. No operator-inverse estimate or assertion that a particular multiscale construction supplies (S6) is part of this theorem.

\subsection*{Proof}\phantomsection\addcontentsline{toc}{subsection}{Proof}

By \hyperref[app:fact18]{Appendix~R}, away from the exceptional
frequencies each part of the chain at large radius lies on a line
after reflection. To bound the number of sites on a line we use
the pointwise error in \hyperref[app:fact19]{Appendix~S} and the
derivative estimates for the action in \hyperref[app:fact20]{Appendix~T}.
In particular we only differentiate the action.

\subsubsection*{1. A bound for the number of points on a line}
In this lemma (1)--(19) and the constants
\(B,\sigma,\lambda,T,R_{\mathrm{cut}},L\) are local.
We allow \(\Omega\ge0\) here and take \(\Omega\ge1\) in the
application.

Let \(j_{\nu ,n}\)\allowbreak{} be the nth positive zero of the Bessel function \(J_{\nu}\)\allowbreak{}. For real \(\nu \ge 0\)\allowbreak{} and \(t>0\)\allowbreak{}, let \(X(\nu ,t)>\nu\)\allowbreak{} be the unique solution of

\begin{equation*}
\fitmath[0pt]{\sqrt{X^{2}-\nu ^{2}}-\nu  \arccos (\nu /X)=t,}
\end{equation*}
and set \(X(\nu ,0)=\nu\)\allowbreak{} for \(\nu \ge 0\)\allowbreak{}. Fix once and for all an absolute constant \(C_{\mathrm{aff}}\ge 1\)\allowbreak{} such that

\begin{equation*}
\fitmath[0pt]{|j_{\nu ,n}^{2}-X(\nu ,\pi (n-1/4))^{2}| \le  C_{\mathrm{aff}}(1+\nu /n)^{4/3}}
\end{equation*}
for integers \(\nu \ge 0,n\ge 1\)\allowbreak{}; such a constant is given by \hyperref[app:fact19]{Appendix~S}.

Let \(G\ge 1\)\allowbreak{}, \(M\ge 0\)\allowbreak{}, \(\Omega \ge 0\)\allowbreak{}, \(\kappa >0\)\allowbreak{}, and \(0<\Theta \le 1\)\allowbreak{} be real parameters. Define

\begin{equation*}
\fitmath[0pt]{\begin{gathered}
B = 2[1+\Theta +C_{\mathrm{aff}}(1+M)^{2}],\\
\sigma  = 1/[3(1+M)],\\
\lambda  = \kappa ^{2} \sigma ^{4}/(12288 \pi),\\
T = 1+8 \sqrt{12288 \pi} B \sigma ^{-2} \kappa ^{-1},\\
R_{\mathrm{cut}} = 1+8B+8B/\kappa +8(1+\Omega)G^{2}+8G(T+G),\\
L = R_{\mathrm{cut}}+2(T+G)+4.
\end{gathered}}
\end{equation*}
Thus T, \(R_{\mathrm{cut}}\)\allowbreak{}, and L are explicit polynomials in G, M, \(\Omega\)\allowbreak{}, \(\Theta\)\allowbreak{}, and \(\kappa ^{-1}\)\allowbreak{}, with absolute coefficients depending only on the fixed \(C_{\mathrm{aff}}\)\allowbreak{}; no base point or temporal shift enters these quantities.

Let \(\omega\in\mathbb R^2\) satisfy \(|\omega|_\infty\le\Omega\), and let \(\vartheta\in\mathbb R\). Let \(z_{0}=(k_{0},\nu _{0},n_{0})\)\allowbreak{} in \(\mathbb Z^2\times\mathbb Z\times\mathbb Z\), and let \(v=(h,a,b)\)\allowbreak{} in \(\mathbb Z^2\times\mathbb Z\times\mathbb Z\) be nonzero and primitive, meaning that the greatest common divisor of its four components is one. Assume \(|v|_{\infty}\le G\)\allowbreak{} and

\begin{equation*}
\fitmath[0pt]{\min _{\epsilon  \in  \{-1,1\}} |\omega  \cdot  h + \epsilon  X(|a|,\pi |b|)| \ge  \kappa . (NR)}
\end{equation*}
For \(q\in\mathbb Z\) put

\begin{equation*}
\fitmath[0pt]{\begin{gathered}
k(q)=k_{0}+qh, \nu (q)=\nu _{0}+qa, n(q)=n_{0}+qb,\\
\ell _{\mathrm{time}}(q)=\omega  \cdot  k(q)+\vartheta ,\\
d(q)=j_{\nu (q),n(q)}^{2}+1-\ell _{\mathrm{time}}(q)^{2},\\
R(q)=\nu (q)+n(q).
\end{gathered}}
\end{equation*}
We use \(j_{\nu(q),n(q)}\) and \(d(q)\) only for \(\nu(q)\ge0\)
and \(n(q)\ge1\). Let \(Q\subset\mathbb Z\) be nonempty and
suppose that each \(q\in Q\) satisfies

\begin{equation*}
\fitmath[0pt]{\nu (q)\ge 0, n(q)\ge 1, \nu (q)\le M n(q), |d(q)|\le \Theta .}
\end{equation*}
Suppose the graph on Q with an edge between q and q' whenever \(0<|q-q'|\le G\)\allowbreak{} is connected. Equivalently, consecutive elements in the increasing ordering of Q have gaps at most G. Infinite sets are allowed in this hypothesis. Then Q is finite and

\begin{equation*}
\fitmath[50pt]{\#Q \le  L.}
\tag{1}
\end{equation*}
If \((a,b)\ne (0,0)\)\allowbreak{}, there are the more informative separate bounds

\begin{equation*}
\fitmath[50pt]{\begin{gathered}
\#\{q \in  Q: R(q)<R_{\mathrm{cut}}\} \le  R_{\mathrm{cut}}+1,\\
\#\{q \in  Q: R(q)\ge R_{\mathrm{cut}}\} \le  2(T+G)+3.
\end{gathered}}
\tag{2}
\end{equation*}
All the high-radius points in Q have the same sign of \(\ell _{\mathrm{time}}\)\allowbreak{}. If \(a=b=0\)\allowbreak{}, the bound

\begin{equation*}
\fitmath[50pt]{\#Q \le  2+4\Theta /\kappa}
\tag{3}
\end{equation*}
holds without any connectivity hypothesis.

The result counts distinct sites, since v is nonzero. In particular it applies to the set of distinct sites visited by any possibly backtracking chain on this line whose successive full coordinate differences have maximum norm at most \(\Gamma\)\allowbreak{}, whenever \(\Gamma \le G\)\allowbreak{}. No monotone ordering of the given walk is assumed.

For a signed angular line \((k_0+qh,\ell_0+qa,n_0+qb)\), replace \(\nu(q)\) by \(|\ell_0+qa|\) in the singularity and cone hypotheses. Under the same (NR) and the same integer-gap connectivity, the corresponding bound is \(\#Q\le 2L\)\allowbreak{}. This includes angular reflection through zero and preserves both signs of the angular label.

Here is a simultaneous parameter statement. For \(0<\kappa \le 1\)\allowbreak{} define the finite-direction exceptional set in the square \([-\Omega ,\Omega]^{2}\)\allowbreak{} by

\begin{equation*}
\fitmath[0pt]{\begin{gathered}
E(G,\kappa,\Omega)=
\bigcup_{\substack{v=(h,a,b)\in\mathbb Z^4\ \mathrm{primitive}\\0<|v|_\infty\le G}}\\
\left\{\omega\in[-\Omega,\Omega]^2:
\min_{\epsilon\in\{-1,1\}}|\omega\cdot h+\epsilon X(|a|,\pi|b|)|<\kappa\right\}.
\end{gathered}}
\end{equation*}
If \(N=\lfloor G \rfloor\)\allowbreak{}, its two-dimensional Lebesgue measure satisfies

\begin{equation*}
\fitmath[50pt]{\begin{gathered}
|E(G,\kappa ,\Omega)| \le  \min \{4\Omega ^{2}, 64 \Omega  \kappa  N(2N+1)^{2}\}\\
\le  \min \{4\Omega ^{2},576 \Omega  \kappa  G^{3}\}.
\end{gathered}}
\tag{4}
\end{equation*}
Every frequency outside this exceptional set satisfies (1)--(3), and the signed-angular bound, simultaneously for all indicated directions, all integer base points, and all real \(\vartheta\), with the displayed common constants. This assertion assumes collinearity; it does not establish collinearity of a general multidirectional chain.

\subsubsection*{1.1. The equation on the line}
We use (2) of \hyperref[app:fact19]{Appendix~S} and the Hessian
formula (5) of \hyperref[app:fact20]{Appendix~T}.

Write \(\theta=\arccos(\nu/X)\), \(s=\sin\theta\),
\(c=\cos\theta\), \(H=s-\theta c\). Then \(\nu=Xc\) and
\(t=XH\). Differentiation gives

\begin{equation*}
\fitmath[0pt]{\nabla  X = (\theta ,1)/s.}
\end{equation*}
Since \(E=X^{2}\)\allowbreak{}, its Hessian satisfies \(D^2 E=2(\nabla X)(\nabla X)^T+2X D^2X\). Substituting the cited Hessian formula gives

\begin{equation*}
\fitmath[50pt]{D^{2}X = -(H,-c)^{T}(H,-c)/(X s^{4}).}
\tag{5}
\end{equation*}
In particular X is concave, \(X_{\nu}=\theta /s\)\allowbreak{} is between 1 and \(\pi\)\allowbreak{}/2, and \(X_{t}=1/s>0\)\allowbreak{}. The derivatives at \(\nu =0\)\allowbreak{} can be taken in the smooth local extension provided by \hyperref[app:fact20]{Appendix~T}; one-sided restrictions suffice below. At \(t=0\)\allowbreak{} the definition \(X(\nu ,0)=\nu\)\allowbreak{} is the continuous extension: t tends to zero in the defining increasing action function precisely when X tends to \(\nu\)\allowbreak{}.

The defining equation and \(\sqrt{X^{2}-\nu ^{2}}\ge X-\nu\)\allowbreak{} show

\begin{equation*}
\fitmath[50pt]{\max (\nu ,t) \le  X \le  t+(1+\pi /2)\nu  \le  3(\nu +t).}
\tag{6}
\end{equation*}
Consider the real interval

\begin{equation*}
\fitmath[0pt]{D = \{q \in \mathbb R: \nu _{0}+qa\ge 0, n_{0}+qb\ge 1, \nu _{0}+qa\le M(n_{0}+qb)\}.}
\end{equation*}
It is an intersection of three affine half-lines, hence an interval. It contains Q and every segment joining two points of Q. Put \(t(q)=\pi (n(q)-1/4)\)\allowbreak{} on D. Since \(n(q)\ge 1\)\allowbreak{}, \(t(q)\ge n(q)\)\allowbreak{}, and \(\nu (q)/t(q)\le M\)\allowbreak{}. Thus, for every real q in D,

\begin{equation*}
\fitmath[50pt]{\begin{gathered}
R/2 \le  X \le  3\pi  R,\\
H=t/X \ge  1/[3(1+M)] = \sigma ,\\
s\ge H\ge \sigma .
\end{gathered}}
\tag{7}
\end{equation*}
For q in Q, the pointwise estimate, the singularity condition, and \((1+M)^{4/3}\le (1+M)^{2}\)\allowbreak{} give

\begin{equation*}
\fitmath[0pt]{|X^{2}-\ell _{\mathrm{time}}^{2}| \le  1+\Theta +C_{\mathrm{aff}}(1+M)^{2} = B/2.}
\end{equation*}
Dividing by \(X+|\ell _{\mathrm{time}}|\ge X\ge R/2\)\allowbreak{} gives

\begin{equation*}
\fitmath[50pt]{\bigl|X-|\ell_{\mathrm{time}}|\bigr|\le B/R.}
\tag{8}
\end{equation*}
No assertion about a derivative of a spectral remainder is involved.

Along \(D\), write \(\alpha=\omega\cdot h\), and

\begin{equation*}
\fitmath[0pt]{\begin{gathered}
d_{X} = (\theta  a+\pi  b)/s,\\
e_{X} = Ha-c \pi  b.
\end{gathered}}
\end{equation*}
Formula (5) gives

\begin{equation*}
\fitmath[50pt]{X'=d_{X}, X''=-e_{X}^{2}/(X s^{4}).}
\tag{9}
\end{equation*}
For either fixed \(\epsilon\)\allowbreak{} in \{-1,1\}, \(f(q)=X(\nu (q),t(q))-\epsilon \ell _{\mathrm{time}}(q)\)\allowbreak{} is concave and satisfies \(f'=d_{X}-\epsilon \alpha\)\allowbreak{}, \(f''=X''\)\allowbreak{}.

\subsubsection*{1.2. The first and second directional derivatives}
Fix \(q\in D\). Solving the equations defining \(d_X,e_X\) gives

\begin{equation*}
\fitmath[0pt]{a=c d_{X}+e_{X}/s, \pi  b=H d_{X}-\theta  e_{X}/s.}
\end{equation*}
Put \(u=|d_{X}|\)\allowbreak{} and \(x_{v}=X(|a|,\pi |b|)\)\allowbreak{}. The reverse triangle inequality gives

\begin{equation*}
\fitmath[50pt]{\begin{gathered}
\bigl||a|-uc\bigr|\le |e_X|/s,\\
\bigl|\pi|b|-uH\bigr|\le\theta |e_X|/s.
\end{gathered}}
\tag{10}
\end{equation*}
We claim

\begin{equation*}
\fitmath[50pt]{|x_{v}-u| \le  32 \sigma ^{-2}|e_{X}|.}
\tag{11}
\end{equation*}
First change the first coordinate from \(|a|\) to \(uc\) with the second coordinate fixed at \(\pi|b|\). Since \(X_{\nu}\le \pi /2\)\allowbreak{}, its cost is at most \((\pi/2)|e_X|/s\). This bound also holds if the second coordinate is zero, because \(X(\nu ,0)=\nu\)\allowbreak{}. If \(u=0\)\allowbreak{}, (6) and (10) give \(x_{v}\le 3(1+\pi /2)|e_{X}|/s<32\sigma ^{-2}|e_{X}|\)\allowbreak{}, proving (11).

Suppose \(u>0\)\allowbreak{}. Homogeneity of the defining equation gives \(X(uc,uH)=u\), and the angle there is \(\theta\)\allowbreak{}. Write \(\delta=\bigl|\pi|b|-uH\bigr|\). If the second coordinate increases from \(uH\), concavity in \(t\) from (5) bounds the change by \(\delta/s\). If it decreases and \(\delta\ge uH/2\), monotonicity bounds the decrease by \(u\le 2\delta /H\)\allowbreak{}. If it decreases and \(\delta<uH/2\), each intermediate \(t'\) is at least \(uH/2\) and (6) gives \(X(uc,t')\le3u(c+H)\le6u\). Consequently its sine is at least \(t'/X\ge H/12\)\allowbreak{}, so integration of \(X_{t}=1/s\)\allowbreak{} gives a change at most \(12\delta/H\). The same bound holds in all three cases, since \(H\le s\)\allowbreak{}. Therefore the total change is at most

\begin{equation*}
\fitmath[0pt]{\begin{gathered}
(\pi /2)|e_{X}|/s + 6\pi |e_{X}|/(sH)\\
\le  32\sigma ^{-2}|e_{X}|.
\end{gathered}}
\end{equation*}
This proves (11) for all signs and zero coordinates of (a,b).

For every real \(\alpha\)\allowbreak{} and \(x_{v}\ge 0\)\allowbreak{},

\begin{equation*}
\fitmath[0pt]{\min \{|\alpha -x_{v}|,|\alpha +x_{v}|\}=\bigl||\alpha|-x_v\bigr|.}
\end{equation*}
Hence (NR), together with \(|f'|=|d_{X}-\epsilon \alpha |\le \kappa /2\)\allowbreak{}, implies

\begin{equation*}
\fitmath[0pt]{\bigl||d_X|-x_v\bigr|\ge\kappa/2.}
\end{equation*}
By (11), \(|e_X|\ge\kappa\sigma^2/64\). From (7), (9), and \(s\le 1\)\allowbreak{} we obtain the quantified implication

\begin{equation*}
\fitmath[50pt]{|f'|\le \kappa /2 \Longrightarrow  -f'' \ge  \lambda /R.}
\tag{12}
\end{equation*}
This includes \(h=0\)\allowbreak{} and every sign pattern of a,b. When \(a=b=0\)\allowbreak{}, (NR) forces \(|\alpha |\ge \kappa\)\allowbreak{} and the antecedent in (12) is empty; that case is counted separately in Step~1.5.

\subsubsection*{1.3. Gaps between successive parameters}
For a finite subset A of Z, connectivity under edges of length at most G is equivalent to gaps at most G between consecutive sorted elements. A larger gap separates the graph into two nonempty sets with no edge between them. Conversely the sorted successive edges connect the entire set. A walk with step lengths at most G, with repeats or reversals permitted, gives a connected graph on its distinct visited vertices.

For any interval \(I\subset\mathbb R\), consecutive points in
\(A\cap I\) are consecutive in \(A\), since every point between
them belongs to \(I\). Thus the same bound \(G\) applies to
\(A\cap I\), regardless of the order in which the points are visited.

The same assertion holds for infinite connected subsets of Z. All intervals between two fixed integers contain only finitely many integers, so a larger sorted gap again disconnects the graph. Conversely sorted finite paths join any two elements when all gaps are at most G. Any finite restriction A intersect [u,v], with u,v in A, inherits the gap bound. We first prove the uniform cardinality estimates for finite Q. If an infinite connected Q existed, arbitrarily large such finite restrictions would satisfy the identical hypotheses and contradict their uniform bound.

Assume now that \(Q\) is finite. The following ordering and sign argument also applies when \(a=b=0\)\allowbreak{}; that case will be counted directly in Step~1.5. Since \(R(q)=\nu _{0}+n_{0}+(a+b)q\)\allowbreak{} is affine, both \(R<R_{\mathrm{cut}}\)\allowbreak{} and \(R\ge R_{\mathrm{cut}}\)\allowbreak{} define intervals of q. The high-radius restriction

\begin{equation*}
\fitmath[0pt]{Q_{hi}=\{q \in  Q:R(q)\ge R_{\mathrm{cut}}\}}
\end{equation*}
therefore has sorted gaps at most G, even if R is constant along the line.

At any q in \(Q_{hi}\)\allowbreak{}, (7)--(8), \(R\ge R_{\mathrm{cut}}\ge 8B\)\allowbreak{}, and \(B\ge 1\)\allowbreak{} give

\begin{equation*}
\fitmath[50pt]{|\ell _{\mathrm{time}}(q)| \ge  R/2-B/R \ge  R/4 \ge  R_{\mathrm{cut}}/4.}
\tag{13}
\end{equation*}
The inequality \(B/R\le R/4\)\allowbreak{} follows from \(R^{2}\ge 4B\)\allowbreak{}. In particular these temporal values do not vanish. If consecutive \(q<q'\)\allowbreak{} in \(Q_{hi}\)\allowbreak{} had opposite signs, then

\begin{equation*}
\fitmath[0pt]{|\ell _{\mathrm{time}}(q')-\ell _{\mathrm{time}}(q)| \ge  R_{\mathrm{cut}}/2.}
\end{equation*}
On the other hand \(|\alpha|\le2\Omega G\) and \(q'-q\le G\)\allowbreak{}, so the left side is at most 2\(\Omega G^{2}\)\allowbreak{}. This contradicts \(R_{\mathrm{cut}}>8(1+\Omega)G^{2}\)\allowbreak{}. Thus all of \(Q_{hi}\)\allowbreak{} has one temporal sign \(\epsilon\)\allowbreak{}. By (8), the fixed concave function \(f=X-\epsilon \ell _{\mathrm{time}}\)\allowbreak{} satisfies

\begin{equation*}
\fitmath[50pt]{|f(q)|\le B/R(q) \text{ for } \text{ every } q \in  Q_{hi}.}
\tag{14}
\end{equation*}
\subsubsection*{1.4. The intervals of large and small derivative}
The derivative f' is nonincreasing on D by (9). Therefore each of

\begin{equation*}
\fitmath[0pt]{\begin{gathered}
I_{+}=\{q \in  D:f'(q)>\kappa /2\},\\
I_{0}=\{q \in  D:|f'(q)|\le \kappa /2\},\\
I_{-}=\{q \in  D:f'(q)<-\kappa/2\}
\end{gathered}}
\end{equation*}
is an interval, possibly empty; they partition D. In particular the middle set is an interval because a nonincreasing function can enter and leave \([-\kappa/2,\kappa/2]\) at most once. Intersecting these intervals with \(R\ge R_{\mathrm{cut}}\)\allowbreak{} and using Step~1.3 proves the sorted gap bound for each corresponding restriction of \(Q_{hi}\)\allowbreak{}.

If \(q_{1}<q_{2}\)\allowbreak{} lie in \(Q_{hi}\cap I_{+}\)\allowbreak{}, integration of \(f'>\kappa /2\)\allowbreak{} on their whole segment and (14) give

\begin{equation*}
\fitmath[0pt]{\begin{gathered}
(\kappa /2)(q_{2}-q_{1}) \le  |f(q_{2})-f(q_{1})|\\
\le  2B/R_{\mathrm{cut}}.
\end{gathered}}
\end{equation*}
For \(I_{-}\)\allowbreak{} the integration of \(-f'>\kappa /2\)\allowbreak{} gives the identical estimate. As \(R_{\mathrm{cut}}\ge 8B/\kappa\)\allowbreak{}, either such set has diameter at most 1/2 and hence contains at most one integer.

It remains to count \(A=Q_{hi}\cap I_0\). Suppose
\(\operatorname{diam} A\ge2(T+G)\). Let \(q_0=\min A\) and
let \(q_1\) be the first element of \(A\) at least \(q_0+T\).
Such a point exists by the diameter assumption. The gap bound gives

\begin{equation*}
\fitmath[0pt]{T\le q_{1}-q_{0}\le T+G.}
\end{equation*}
Since \(\max A\ge q_0+2(T+G)\ge q_1+T+G\), the first element
\(q_2\in A\) at least \(q_1+T\) exists and satisfies

\begin{equation*}
\fitmath[50pt]{T\le q_{2}-q_{1}\le T+G.}
\tag{15}
\end{equation*}
These are three actual singular lattice points, not auxiliary interpolated spectral values. The entire real segment [\(q_{0}\)\allowbreak{},\(q_{2}\)\allowbreak{}] lies in D, in \(R\ge R_{\mathrm{cut}}\)\allowbreak{}, and in \(I_{0}\)\allowbreak{}, because each is an interval containing its endpoints. Thus throughout this segment \(n\ge 1\)\allowbreak{} and \(\nu \le Mn\)\allowbreak{}, and (12) applies.

Put \(R_{0}=R(q_{0})\)\allowbreak{}. Because \(|a+b|\le 2G\)\allowbreak{} and \(q_{2}-q_{0}\le 2(T+G)\)\allowbreak{},

\begin{equation*}
\fitmath[0pt]{|R(q)-R_{0}|\le 4G(T+G)\le R_{\mathrm{cut}}/2\le R_{0}/2}
\end{equation*}
on this segment. In particular \(R_{0}/2\le R(q)\le 2R_{0}\)\allowbreak{}. Equations (12) and (14) yield

\begin{equation*}
\fitmath[50pt]{\begin{gathered}
-f''(q)\ge \lambda /(2R_{0}) \text{ on } [q_{0},q_{2}],\\
|f(q_{i})|\le 2B/R_{0} \text{ for } i=0,1,2.
\end{gathered}}
\tag{16}
\end{equation*}
Let \(\delta _{1}=q_{1}-q_{0}\)\allowbreak{}, \(\delta _{2}=q_{2}-q_{1}\)\allowbreak{}, and \(w=\delta _{2}/(\delta _{1}+\delta _{2})\)\allowbreak{}. Concavity of \(f(q)+\lambda q^2/(4R_0)\), which follows by differentiating twice in (16), gives

\begin{equation*}
\fitmath[50pt]{\begin{gathered}
f(q_{1})-[w f(q_{0})+(1-w)f(q_{2})]\\
\ge  \lambda  \delta _{1} \delta _{2}/(4R_{0})\\
\ge  \lambda  T^{2}/(4R_{0}).
\end{gathered}}
\tag{17}
\end{equation*}
By the three bounds in (16) the left hand side is at most
\(4B/R_0\). On the other hand \(T=1+8B/\sqrt\lambda\) implies

\begin{equation*}
\fitmath[0pt]{\lambda  T^{2} > 64B^{2} \ge  64B > 16B,}
\end{equation*}
where \(B\ge 1\)\allowbreak{} was used. This contradicts (17). Consequently diam \(A<2(T+G)\)\allowbreak{}, and since A consists of distinct integers,

\begin{equation*}
\fitmath[0pt]{\#A \le  2(T+G)+1.}
\end{equation*}
Adding the at most one point from each of \(I_{+}\)\allowbreak{},\(I_{-}\)\allowbreak{} proves

\begin{equation*}
\fitmath[50pt]{\#Q_{hi} \le  2(T+G)+3.}
\tag{18}
\end{equation*}
\subsubsection*{1.5. Small radii and lines parallel to the time variables}
If \((a,b)\ne (0,0)\)\allowbreak{}, choose a nonzero one of these integer components. If \(a\ne 0\)\allowbreak{}, all low-radius points have \(\nu (q)\)\allowbreak{} in [0,\(R_{\mathrm{cut}}\)\allowbreak{}); for two such integers q,q',

\begin{equation*}
\fitmath[0pt]{|a|\,|q-q'|=|\nu(q)-\nu(q')|<R_{\mathrm{cut}}.}
\end{equation*}
Since \(|a|\ge 1\)\allowbreak{}, their q-diameter is less than \(R_{\mathrm{cut}}\)\allowbreak{}. If \(a=0\)\allowbreak{}, then \(b\ne 0\)\allowbreak{}, and the same reasoning with \(n(q)\)\allowbreak{} in [1,\(R_{\mathrm{cut}}\)\allowbreak{}) gives the same bound. Hence

\begin{equation*}
\fitmath[50pt]{\#Q_{lo}\le R_{\mathrm{cut}}+1.}
\tag{19}
\end{equation*}
This remains valid when \(a+b=0\)\allowbreak{}, so a constant radius causes no exception. Combining (18) and (19) proves (1) and (2) for nonconstant spatial directions. The finite-restriction argument in Step~1.3 then excludes infinite \(Q\).

If \(a=b=0\)\allowbreak{}, the spatial labels are fixed, \(h\ne 0\)\allowbreak{}, and (NR) gives \(|\alpha |\ge \kappa\)\allowbreak{}. Set \(A_{\ast}=j_{\nu _{0},n_{0}}^{2}+1\ge 1\)\allowbreak{}. The condition \(|A_{\ast}-\ell _{\mathrm{time}}(q)^{2}|\le \Theta\)\allowbreak{} confines \(\ell _{\mathrm{time}}(q)\)\allowbreak{} to the two intervals

\begin{equation*}
\fitmath[0pt]{\begin{gathered}
[\sqrt{A_{\ast}-\Theta},\sqrt{A_{\ast}+\Theta}]\\
\text{ and } [-\sqrt{A_{\ast}+\Theta},-\sqrt{A_{\ast}-\Theta}].
\end{gathered}}
\end{equation*}
Here \(A_{\ast}-\Theta \ge 0\)\allowbreak{} because \(\Theta \le 1\)\allowbreak{}. Each interval has length

\begin{equation*}
\fitmath[0pt]{2\Theta /[\sqrt{A_{\ast}+\Theta}+\sqrt{A_{\ast}-\Theta}] \le  2\Theta ,}
\end{equation*}
since \(\sqrt{A_{\ast}+\Theta}\ge 1\)\allowbreak{}. Their inverse images under the affine map \(\ell_{\mathrm{time}}(q)=\ell_{\mathrm{time}}(0)+\alpha q\) have lengths at most \(2\Theta/\kappa\), so their integer points total at most \(2+4\Theta/\kappa\). This proves (3), including for initially infinite Q, without a connectivity assumption. It is bounded by L, since \(L\ge 4+8B/\kappa\)\allowbreak{} and \(B\ge 2\Theta\)\allowbreak{}.

Estimate (19) uses the injectivity of the spatial projection of
a line with nonzero spatial direction. For the general chain we
need the multiplicity bound \(K\) at each spatial label. On a line
in the time variables alone, (3) follows directly from (NR).

For a chain of sites \(z_{q}\)\allowbreak{} with full maximum-norm step at most \(\Gamma \le G\)\allowbreak{}, the corresponding parameter step has size at most \(\Gamma /|v|_{\infty}\le G\)\allowbreak{}, because \(|v|_{\infty}\ge 1\)\allowbreak{}. Thus its distinct parameters satisfy Step~1.3. This explains the claimed backtracking-chain application.

\subsubsection*{1.6. Reflection of the angular index}
For a signed angular line, restrict \(Q\) to each of the two intervals \(\ell _{0}+qa\ge 0\)\allowbreak{} and \(\ell _{0}+qa\le 0\)\allowbreak{}. Each restriction retains its integer gaps by Step~1.3. On the first, \(\nu (q)=\ell _{0}+qa\)\allowbreak{}; on the second, \(\nu (q)=-\ell _{0}-qa\)\allowbreak{}. The two folded directions are \((h,a,b)\) and \((h,-a,b)\), respectively. They have the same maximum norm, primitivity, and ray speed \(X(|a|,\pi |b|)\)\allowbreak{}, so all hypotheses of (1) hold on both restrictions. Summing their two bounds, with harmless double counting if \(\ell _{0}+qa=0\)\allowbreak{}, gives \(\#Q\le 2L\)\allowbreak{}. If \(a=0\)\allowbreak{} and \(\ell _{0}=0\)\allowbreak{}, both restrictions are \(Q\) itself; even in this case the asserted upper bound follows from either copy of (1).

\subsubsection*{1.7. Exclusion of the exceptional directions}
Assume \(0<\kappa \le 1\)\allowbreak{} and put \(N=\lfloor G\rfloor\). A direction with \(h=0\)\allowbreak{} must have \((a,b)\ne (0,0)\)\allowbreak{}. By (6) and the boundary definition,

\begin{equation*}
\fitmath[0pt]{X(|a|,\pi |b|)\ge \max (|a|,\pi |b|)\ge 1.}
\end{equation*}
It contributes no point to the strict exceptional inequality with \(\kappa \le 1\)\allowbreak{}.

For any \(h\ne 0\)\allowbreak{}, choose j in \{1,2\} with \(|h_{j}|=|h|_{\infty}\)\allowbreak{}. For fixed value of the other coordinate of \(\omega\)\allowbreak{}, the inequality

\begin{equation*}
\fitmath[0pt]{|\omega  \cdot  h-c_{\ast}|<\kappa}
\end{equation*}
cuts an interval of length at most \(2\kappa/|h|_\infty\) in \(\omega _{j}\)\allowbreak{}, for every real constant \(c_{\ast}\)\allowbreak{}. Integration over the other coordinate of \([-\Omega ,\Omega]^{2}\)\allowbreak{} gives area at most \(4\Omega\kappa/|h|_\infty\). Both signs together contribute at most \(8\Omega\kappa/|h|_\infty\) for each pair (a,b).

There are \((2N+1)^2\) possible spatial pairs. For each \(m\ge1\), the number of vectors \(h\in\mathbb Z^2\) with \(|h|_\infty=m\) is
\((2m+1)^2-(2m-1)^2=8m\).
Dropping the primitivity restriction enlarges the union. Summing the areas gives

\begin{equation*}
\fitmath[0pt]{\begin{gathered}
|E| \le  8\Omega  \kappa  (2N+1)^{2}\\
\sum _{m=1}^{N} (8m/m)\\
= 64\Omega  \kappa  N(2N+1)^{2}\\
\le  576\Omega  \kappa  G^{3}.
\end{gathered}}
\end{equation*}
The trivial square-area bound is 4\(\Omega ^{2}\)\allowbreak{}. This proves (4). Outside the exceptional set, (NR) holds for every direction in the finite family, so the already proved bounds apply with the same constants for all base points and shifts. No further spectral or arithmetic assumption is used.

\subsubsection*{2. Choice of the scales in the line estimate}
From this point onward, all quantities with subscript \(\Gamma\)\allowbreak{} have their definitions in (S2). Constants denoted by \(C_{\Omega}\)\allowbreak{} are finite and depend only on \(\Omega\)\allowbreak{} and the fixed \(C_{\mathrm{aff}}\)\allowbreak{}. Their value may increase between displayed inequalities. We use \(0<\gamma \le 1\)\allowbreak{} and \(\Gamma \ge 2\)\allowbreak{} in each comparison of powers below.

The definition of \(C_{\mathrm{iso}}\)\allowbreak{} is the one in equation (6) of \hyperref[app:fact18]{Appendix~R} evaluated at singular threshold \(\Theta =1\)\allowbreak{}. Thus \(C_{\mathrm{iso}}\)\allowbreak{} depends only on \(\Omega\)\allowbreak{}. With \(\delta _{\Gamma}=\gamma \Gamma ^{-6}\)\allowbreak{}, the three terms in \(M_{\Gamma}\)\allowbreak{} involving \(\delta _{\Gamma}\)\allowbreak{} are exactly

\begin{equation*}
\fitmath[0pt]{\begin{gathered}
(2A \Gamma /\delta _{\Gamma})^{3/2}\\
= (2A)^{3/2} \gamma ^{-3/2} \Gamma ^{21/2},\\
\sqrt{2\Gamma /\delta _{\Gamma}}\\
= \sqrt{2} \gamma ^{-1/2} \Gamma ^{7/2},\\
8/\delta _{\Gamma} = 8 \gamma ^{-1} \Gamma ^{6}.
\end{gathered}}
\end{equation*}
Each of these, and each remaining term in the definition of \(M_{\Gamma}\)\allowbreak{}, is at most \(C_{\Omega} \gamma ^{-3/2} \Gamma ^{11}\)\allowbreak{}. Taking the maximum and adding \(\Gamma\)\allowbreak{} preserves that estimate. Consequently

\begin{equation*}
\fitmath[50pt]{\begin{gathered}
1 \le  u_{\Gamma}=1+M_{\Gamma}\\
\le  C_{\Omega} \gamma ^{-3/2} \Gamma ^{11},\\
\Gamma  \le  G_{\Gamma} \le  C_{\Omega} \Gamma .
\end{gathered}}
\tag{20}
\end{equation*}
For the upper bound on \(G_{\Gamma}\)\allowbreak{}, the expression inside its ceiling is a fixed multiple of \(\Gamma\)\allowbreak{} plus a fixed constant, and the ceiling adds at most one. These constants depend only on \(\Omega\)\allowbreak{}. In particular \(G_{\Gamma}\)\allowbreak{} is an integer and is at least one.

Since \(s_{\Gamma}=3/(4u_{\Gamma})\)\allowbreak{},

\begin{equation*}
\fitmath[50pt]{\begin{gathered}
Q_{\Gamma} \le  (2+C_{\mathrm{aff}}) u_{\Gamma}^{4/3},\\
F_{\Gamma} \le  C u_{\Gamma}^{4} G_{\Gamma}^{2},
\end{gathered}}
\tag{21}
\end{equation*}
where the second constant depends only on \(C_{\mathrm{aff}}\).
Since \(u_\Gamma\ge1\) and \(G_\Gamma\ge1\), the term \(4Q_\Gamma\)
is absorbed into a constant multiple of \(u_\Gamma^4G_\Gamma^2\).
The other term in \(F_\Gamma\) equals
\((1+\pi)^2(4/3)^4 G_\Gamma^2u_\Gamma^4\).
As \(\epsilon_\Gamma\le1\), the ceiling and the first summand in
\(R_\Gamma\) are absorbed into the same bound multiplied by
\(\epsilon_\Gamma^{-1}\). Hence

\begin{equation*}
\fitmath[50pt]{\begin{gathered}
R_{\Gamma} \le  C_{\Omega} u_{\Gamma}^{4} G_{\Gamma}^{2} \epsilon _{\Gamma}^{-1}\\
\le  C_{\Omega} \gamma ^{-12} \Gamma ^{92}.
\end{gathered}}
\tag{22}
\end{equation*}
The powers in the last step are explicit: \(u_{\Gamma}^{4}\)\allowbreak{} contributes \(\gamma ^{-6} \Gamma ^{44}\)\allowbreak{}, \(G_{\Gamma}^{2}\)\allowbreak{} contributes \(\Gamma ^{2}\)\allowbreak{}, and \(\epsilon _{\Gamma}^{-1}\)\allowbreak{} contributes \(\gamma ^{-6} \Gamma ^{46}\)\allowbreak{}. This proves the radius assertion in (S4).

We will use the internal line lemma with \(G=G_{\Gamma}\)\allowbreak{}, \(M=M_{\Gamma}\)\allowbreak{}, \(\kappa =\kappa _{\Gamma}\)\allowbreak{}, and singular threshold equal to 1. Denote its resulting constants by

\begin{equation*}
\fitmath[50pt]{\begin{gathered}
B_{\Gamma} = 2[2+C_{\mathrm{aff}} u_{\Gamma}^{2}],\\
\sigma _{\Gamma} = 1/(3u_{\Gamma}),\\
T_{\Gamma} = 1+8 \sqrt{12288 \pi} B_{\Gamma} \sigma _{\Gamma}^{-2}\\
\kappa _{\Gamma}^{-1},\\
D_{\Gamma} = 1+8B_{\Gamma}+8B_{\Gamma}/\kappa _{\Gamma}\\
+8(1+\Omega)G_{\Gamma}^{2}+8G_{\Gamma}(T_{\Gamma}+G_{\Gamma}),\\
L_{\Gamma} = D_{\Gamma}+2(T_{\Gamma}+G_{\Gamma})+4.
\end{gathered}}
\tag{23}
\end{equation*}
Here \(D_{\Gamma}\)\allowbreak{} is the line lemma's \(R_{\mathrm{cut}}\)\allowbreak{}, and is not the threshold \(R_{\Gamma}\)\allowbreak{} in (S2). No comparison between these two thresholds is needed. The line lemma bounds the entire connected set on a line by \(L_{\Gamma}\)\allowbreak{} regardless of its position relative to \(D_{\Gamma}\)\allowbreak{}.

The definitions and (20) give

\begin{equation*}
\fitmath[50pt]{\begin{gathered}
B_{\Gamma} \le  C u_{\Gamma}^{2},\\
T_{\Gamma} \le  C u_{\Gamma}^{4} \kappa _{\Gamma}^{-1}\\
\le  C_{\Omega} \gamma ^{-7} \Gamma ^{49}.
\end{gathered}}
\tag{24}
\end{equation*}
For the first inequality in the second line, the additive 1 can be absorbed because \(u_{\Gamma}\ge 1\)\allowbreak{} and \(\kappa _{\Gamma}\le 1\)\allowbreak{}. Each term in \(D_{\Gamma}\)\allowbreak{} and \(L_{\Gamma}\)\allowbreak{} is bounded by a constant times

\begin{equation*}
\fitmath[0pt]{(1+\Omega)G_{\Gamma}^{2} + G_{\Gamma} u_{\Gamma}^{4} \kappa _{\Gamma}^{-1}.}
\end{equation*}
For example \(B_\Gamma/\kappa_\Gamma\le C u_\Gamma^4/\kappa_\Gamma\), \(T_{\Gamma}\)\allowbreak{} has this same upper bound, and multiplication by \(G_{\Gamma}\ge 1\)\allowbreak{} covers their separate appearances. Applying (20) and \(\kappa _{\Gamma}^{-1}=\gamma ^{-1}\Gamma ^{5}\)\allowbreak{} yields

\begin{equation*}
\fitmath[50pt]{1 \le  L_{\Gamma} \le  C_{\Omega} \gamma ^{-7} \Gamma ^{50}.}
\tag{25}
\end{equation*}
Equations (22) and (25) use the single threshold value 1, so these constants are independent of every later choice of \(0<\Theta \le 1\)\allowbreak{}.

\subsubsection*{3. Summation of the exceptional areas}
We first prove continuity of the three functions in (S3), for a fixed \(\Gamma\)\allowbreak{}. The index sets in \(\eta _{\Gamma}\)\allowbreak{} and \(\zeta _{\Gamma}\)\allowbreak{} are finite and nonempty. Every indexed expression is the absolute value of an affine function of \(\omega\)\allowbreak{}. Each minimum is therefore continuous. More quantitatively, in the maximum norm their Lipschitz constants are at most 2\(\Gamma\)\allowbreak{} and 2\(G_{\Gamma}\)\allowbreak{}, respectively.

For \(\chi _{\Gamma}\)\allowbreak{}, fix a nonproportional pair \(v=(h,a,b)\)\allowbreak{}, \(w=(h',a',b')\)\allowbreak{} in \(V_{\Gamma}\)\allowbreak{} and write

\begin{equation*}
\fitmath[0pt]{H_{vw}(\theta ,\omega) = \max (|a \theta +\pi  b-(\omega  \cdot  h)\sin (\theta)|, |a' \theta +\pi  b'-(\omega  \cdot  h')\sin (\theta)|).}
\end{equation*}
The interval [\(s_{\Gamma}\)\allowbreak{},\(\pi\)\allowbreak{}/2] is nonempty and compact, since \(0<s_{\Gamma}\le 3/4\)\allowbreak{}. The function \(H_{vw}\)\allowbreak{} is continuous there and attains its minimum. For any \(\omega\)\allowbreak{},\(\omega\)\allowbreak{}' and every \(\theta\)\allowbreak{} in that interval,

\begin{equation*}
\fitmath[0pt]{\begin{gathered}
|H_{vw}(\theta ,\omega)-H_{vw}(\theta ,\omega ')|\\
\le  2G_{\Gamma} |\omega -\omega '|_{\infty}.
\end{gathered}}
\end{equation*}
Taking minima in \(\theta\)\allowbreak{} preserves this estimate: apply the displayed inequality at a minimizing \(\theta\)\allowbreak{} for either frequency to obtain the two one-sided bounds. The set of nonproportional pairs is finite and nonempty (it contains the first two time-coordinate unit vectors). Taking its minimum again preserves the estimate. This proves that \(\chi _{\Gamma}\)\allowbreak{} is continuous and that all the minima in its definition are attained.

It follows that each superlevel condition in (S3) is closed. Intersecting those conditions for every integer \(\Gamma \ge 2\)\allowbreak{} with the closed square proves that \(\mathcal G_\gamma\)\allowbreak{} is closed, and hence is Lebesgue measurable. In fact it is compact, as a closed subset of that square.

We estimate its complement scale by scale. Define subsets of \([-\Omega ,\Omega]^{2}\)\allowbreak{} by

\begin{equation*}
\fitmath[0pt]{\begin{gathered}
A_{\Gamma} = \{\omega : \eta _{\Gamma}(\omega)<\delta _{\Gamma}\},\\
B_{\Gamma}^{\mathrm{bad}} = \{\omega : \chi _{\Gamma}(\omega)<2\epsilon _{\Gamma}\},\\
E_{\Gamma} = \{\omega : \zeta _{\Gamma}(\omega)<\kappa _{\Gamma}\}.
\end{gathered}}
\end{equation*}
The superscript in \(B_{\Gamma}^{\mathrm{bad}}\)\allowbreak{} distinguishes this set from the positive constant \(B_{\Gamma}\)\allowbreak{} in (23). By equation (8) of \hyperref[app:fact18]{Appendix~R}, with \(\delta =\delta _{\Gamma}\)\allowbreak{},

\begin{equation*}
\fitmath[50pt]{\begin{gathered}
|A_{\Gamma}| \le  C \Omega  \Gamma ^{3} \delta _{\Gamma}\\
\le  C_{\Omega} \gamma  \Gamma ^{-3}.
\end{gathered}}
\tag{26}
\end{equation*}
By attainment of the minima defining \(\chi _{\Gamma}\)\allowbreak{}, \(B_{\Gamma}^{\mathrm{bad}}\)\allowbreak{} is contained in the finite-direction collision set denoted by

\begin{equation*}
\fitmath[0pt]{\mathcal{B}(\Omega ,G_{\Gamma},s_{\Gamma},2\epsilon _{\Gamma})}
\end{equation*}
in equation (1) of \hyperref[app:fact18]{Appendix~R}. That measure estimate is stated for every positive collision tolerance; no upper bound on 2\(\epsilon _{\Gamma}\)\allowbreak{} is needed. It gives

\begin{equation*}
\fitmath[50pt]{\begin{gathered}
|B_{\Gamma}^{\mathrm{bad}}| \le  C \Omega ^{2} G_{\Gamma}^{11} s_{\Gamma}^{-3}\\
(2\epsilon _{\Gamma})\\
\le  C_{\Omega} \Gamma ^{11}\\
(\gamma ^{-3/2} \Gamma ^{11})^{3}\\
\gamma ^{6} \Gamma ^{-46}\\
= C_{\Omega} \gamma ^{3/2} \Gamma ^{-2}\\
\le  C_{\Omega} \gamma  \Gamma ^{-2}.
\end{gathered}}
\tag{27}
\end{equation*}
Section 1, equation (4), applies to \(E_{\Gamma}\)\allowbreak{} with \(G=G_{\Gamma}\)\allowbreak{} and \(\kappa =\kappa _{\Gamma}\)\allowbreak{}, since \(0<\kappa _{\Gamma}\le 1\)\allowbreak{} and its primitive directions and two signs are exactly those in \(\zeta _{\Gamma}\)\allowbreak{}. Therefore

\begin{equation*}
\fitmath[50pt]{\begin{gathered}
|E_{\Gamma}| \le  576 \Omega  \kappa _{\Gamma} G_{\Gamma}^{3}\\
\le  C_{\Omega} \gamma  \Gamma ^{-2}.
\end{gathered}}
\tag{28}
\end{equation*}
De Morgan's law identifies the complement of \(\mathcal G_\gamma\)\allowbreak{} inside the square with the union over \(\Gamma \ge 2\)\allowbreak{} of these three bad sets. Countable subadditivity and (26)--(28) yield

\begin{equation*}
\fitmath[50pt]{\begin{gathered}
|[-\Omega,\Omega]^2\setminus\mathcal G_\gamma|\\
\le  C_{\Omega} \gamma  \sum _{\Gamma =2}^{\infty}\\
(\Gamma ^{-3}+2\Gamma ^{-2})\\
\le  C_{\Omega} \gamma .
\end{gathered}}
\tag{29}
\end{equation*}
For a direct convergence bound, \(\Gamma ^{-3}\le \Gamma ^{-2}\)\allowbreak{} and \(\Gamma ^{-2}\le 1/[\Gamma (\Gamma -1)]\)\allowbreak{}, whose sum from 2 to \(\infty\)\allowbreak{} is 1 by telescoping. Thus the numerical series in (29) is at most 3.

There is a deliberate margin between the frequency condition and the collision exclusion needed later. Namely \(\chi _{\Gamma}\ge 2\epsilon _{\Gamma}\)\allowbreak{} implies \(\chi _{\Gamma}>\epsilon _{\Gamma}\)\allowbreak{}, since \(\epsilon _{\Gamma}>0\)\allowbreak{}. Therefore every \(\omega\)\allowbreak{} in \(\mathcal G_\gamma\)\allowbreak{} lies outside the closed collision set

\begin{equation*}
\fitmath[50pt]{\mathcal{B}(\Omega ,G_{\Gamma},s_{\Gamma},\epsilon _{\Gamma}).}
\tag{30}
\end{equation*}
In particular the proof has not obtained closedness by taking the complement of a closed collision set; closedness follows from the continuous superlevel definitions themselves. The \(\eta\)\allowbreak{} and \(\zeta\)\allowbreak{} superlevels also ensure their nonresonance inequalities at equality, which is permitted in the estimates to which they will be applied.

\subsubsection*{4. Decomposition into connected subsets of lines}
Fix an arbitrary \(\omega\)\allowbreak{} in \(\mathcal G_\gamma\)\allowbreak{}, integer \(\Gamma \ge 2\)\allowbreak{}, real \(\vartheta\), \(0<\Theta\le1\), real \(K\ge 1\)\allowbreak{}, and a chain satisfying (S5)--(S6). The empty chain, if allowed, satisfies (S7). A one-vertex chain also satisfies it after making \(C_{\Omega}\ge 1\)\allowbreak{}, because \(\gamma ^{-31} \Gamma ^{234} K\ge 1\)\allowbreak{}. No cone bound is needed for those cases. Suppose henceforth \(N\ge 2\)\allowbreak{}.

Every vertex of the chain satisfies the singularity inequality with threshold 1. Give its N distinct vertices the undirected graph consisting of its consecutive edges. This is a connected subgraph of the original singular graph in equation (7) of \hyperref[app:fact18]{Appendix~R}, using threshold 1. Subgraphs formed by deleting edges or vertices are explicitly allowed in that proposition. Since \(\eta _{\Gamma}(\omega)\ge \delta _{\Gamma}\)\allowbreak{}, its original-graph conclusion with \(\delta =\delta _{\Gamma}\)\allowbreak{} gives, at every chain vertex,

\begin{equation*}
\fitmath[50pt]{|\ell _{i}|/n_{i} < M_{\Gamma},}
\tag{31}
\end{equation*}
and at every consecutive edge,

\begin{equation*}
\fitmath[50pt]{\begin{gathered}
|(k_{i+1},|\ell _{i+1}|,n_{i+1})\\
-(k_{i},|\ell _{i}|,n_{i})|_{\infty} \le  G_{\Gamma}.
\end{gathered}}
\tag{32}
\end{equation*}
The definitions of \(M_{\Gamma}\)\allowbreak{} and \(G_{\Gamma}\)\allowbreak{} in (S2) match that proposition exactly when its threshold is 1. This is why no bound on the original radial steps is needed here. Each vertex belongs to a component with at least two vertices before the low-radius deletion, even if it becomes an isolated high vertex afterward.

Call a chain vertex low when \(r_{i}=|\ell _{i}|+n_{i}<R_{\Gamma}\)\allowbreak{}, and let \(N_{\mathrm{low}}\)\allowbreak{} be their number. Since \(R_{\Gamma}\)\allowbreak{} is a positive integer, the labels of such vertices belong to

\begin{equation*}
\fitmath[0pt]{\{\ell  \in  \mathbb Z: |\ell |\le R_{\Gamma}\}\times \{1,\ldots ,R_{\Gamma}\},}
\end{equation*}
which has \((2R_{\Gamma}+1)R_{\Gamma}\le 3R_{\Gamma}^{2}\)\allowbreak{} elements. Each of the labels actually occurring in the low set satisfies \(r<R_{\Gamma}\)\allowbreak{}, so (S6), applied only to those labels, gives

\begin{equation*}
\fitmath[50pt]{N_{\mathrm{low}} \le  (2R_{\Gamma}+1)R_{\Gamma} K \le  3R_{\Gamma}^{2} K.}
\tag{33}
\end{equation*}
The argument uses no integer assumption on K. Cardinalities bounded by a real K can be summed in the same way. It uses no multiplicity assumption for any spatial label with \(r\ge R_{\Gamma}\)\allowbreak{}.

Delete the low vertices from the ordered list and split the remaining indices into maximal consecutive runs. There are at most \(N_{\mathrm{low}}+1\) nonempty runs, since a new run can start only at the beginning of the list or immediately after a deleted index. On each run use the graph given by its consecutive original edges. Every vertex satisfies (31), has \(r\ge R_{\Gamma}\)\allowbreak{}, and is singular at threshold 1; every edge satisfies (32). The constants Q,F,\(R_{\ast}\)\allowbreak{} in equation (2) of \hyperref[app:fact18]{Appendix~R}, evaluated at threshold 1, \(M=M_{\Gamma}\)\allowbreak{}, \(G=G_{\Gamma}\)\allowbreak{}, \(\epsilon =\epsilon _{\Gamma}\)\allowbreak{}, are exactly \(Q_{\Gamma}\)\allowbreak{},\(F_{\Gamma}\)\allowbreak{},\(R_{\Gamma}\)\allowbreak{}. In view of (30), the true-spectrum graph conclusion of that proposition applies to each run. Its folded image under

\begin{equation*}
\fitmath[0pt]{p(k,\ell ,n)=(k,|\ell |,n)}
\end{equation*}
is either a singleton, or is contained in \(p_0+\mathbb Z d\) for an integer base point \(p_{0}\)\allowbreak{} and a primitive nonzero \(d=(h,a,b)\)\allowbreak{} in \(Z^{4}\)\allowbreak{} with \(|d|_{\infty}\le G_{\Gamma}\)\allowbreak{}.

Consider a nonsingleton folded image. Choose the base point to be one of its points: translating the given \(p_{0}\)\allowbreak{} by an integer multiple of d gives this choice without changing the line. Define the finite set of distinct integer parameters

\begin{equation*}
\fitmath[0pt]{Q_{\mathrm{run}} = \{q \in  \mathbb Z: p_{0}+q d \text{ is the folded image of a vertex of the run}\}.}
\end{equation*}
The parameter of a folded point is unique because d is nonzero. Projecting the original consecutive path gives a walk visiting every folded point. A zero folded increment merely repeats the same point. A nonzero folded increment is of the form (q'-q)d and, by (32), satisfies

\begin{equation*}
\fitmath[50pt]{0<|q'-q| \le  G_{\Gamma}/|d|_{\infty} \le  G_{\Gamma}.}
\tag{34}
\end{equation*}
Consequently the graph on \(Q_{\mathrm{run}}\)\allowbreak{} with edges at integer distance at most \(G_{\Gamma}\)\allowbreak{} is connected. To see this without any restriction on the order of visits, take the original path between any two visits; project each of its edges and remove steps that repeat their endpoint. The remaining finite sequence is a walk in this graph joining the corresponding q-values. Further repeated vertices or reversals do not affect connectedness. In particular, if two consecutive elements in the increasing ordering of \(Q_{\mathrm{run}}\)\allowbreak{} had a gap larger than \(G_{\Gamma}\)\allowbreak{}, the lower and upper subsets would have no possible connecting edge, contradicting connectedness. Thus the integer-gap hypothesis of the line lemma is satisfied even for a backtracking original chain and after all folded duplicates are removed.

Every q in \(Q_{\mathrm{run}}\)\allowbreak{} gives nonnegative integer \(\nu (q)\)\allowbreak{}, positive integer \(n(q)\)\allowbreak{}, and \(\nu (q)\le M_{\Gamma} n(q)\)\allowbreak{}, by (31). Its true diagonal equals the diagonal of either original lift, since the spatial spectrum depends on \(|\ell|\) and its time coordinate is unchanged. It is therefore singular at threshold 1. Moreover d is a primitive member of \(V_{\Gamma}\)\allowbreak{}, and the \(\zeta\)\allowbreak{} condition in (S3) says exactly

\begin{equation*}
\fitmath[50pt]{\begin{gathered}
\min _{e \in  \{-1,1\}} |\omega  \cdot  h+e X(|a|,\pi |b|)|\\
\ge  \kappa _{\Gamma}.
\end{gathered}}
\tag{35}
\end{equation*}
Equations (31), (34), and (35) verify every hypothesis of the internal line lemma with the constants (23). It yields

\begin{equation*}
\fitmath[50pt]{\#Q_{\mathrm{run}} \le  L_{\Gamma}.}
\tag{36}
\end{equation*}
For a pure time direction \(a=b=0\), (3) of the line estimate
gives (36) independently of \(K\). If the folded image is a singleton
we use \(L_\Gamma\ge1\).

The only lifts of \((k,\nu,n)\) are \((k,\nu,n)\) and
\((k,-\nu,n)\). These coincide for \(\nu=0\).
Since the original sites are distinct, each run therefore has
at most \(2L_\Gamma\) vertices. This includes changes of angular
sign and repeated visits to a folded point.

\subsubsection*{5. The length of the chain}
Combining the run count, (33), and (36) gives

\begin{equation*}
\fitmath[50pt]{\begin{gathered}
N \le  N_{\mathrm{low}}+2L_{\Gamma}(N_{\mathrm{low}}+1)\\
\le  3R_{\Gamma}^{2} K+2L_{\Gamma}(3R_{\Gamma}^{2} K+1)\\
\le  11L_{\Gamma} R_{\Gamma}^{2} K.
\end{gathered}}
\tag{37}
\end{equation*}
Since $R_\Gamma,K,L_\Gamma\ge1$, the first term is at most
$3L_\Gamma R_\Gamma^2K$ and the others sum to at most
$8L_\Gamma R_\Gamma^2K$. This includes the case of a single high
run with $N_{\rm low}=0$. Using (22) and (25) in (37) gives
\begin{equation*}
\fitmath[0pt]{N\le C_\Omega(\gamma^{-7}\Gamma^{50})(\gamma^{-12}\Gamma^{92})^2K
 =C_\Omega\gamma^{-31}\Gamma^{234}K,}
\end{equation*}
which is (S7). Equations (22) and (29) give (S4).

The set $\mathcal G_\gamma$ depends only on $\Omega,\gamma$ and the
fixed $C_{\rm aff}$, since all integer scales enter its definition.
The estimates therefore apply simultaneously for every shift,
threshold and chain. We enlarged $\Theta$ to one only in the geometric
estimates. Hypothesis (S6) applies to the original chain alone.
The two angular signs give separate sites except at $\ell=0$,
as required for the real cosine and sine modes.
Appendix~\ref{app:fact10} supplies the low-radius count used in the
operator application.

\section{Multiscale induction for a fixed potential}\label{app:fact12}
We first prove the inverse estimates when the potential is fixed.
The induction runs over all sufficiently large integers. This allows
us to use the result at the prescribed sequence of time cutoffs.

\phantomsection\addcontentsline{toc}{subsection}{Statement}
For each restriction at the current scale an \(L^2\) bound on
the inverse will imply weighted matrix estimates. All the smaller
rectangles carry the same potential.

\subsubsection*{Notation}
Let \(D=\{x\in\mathbb R^2:|x|_2<1\}\) with real Dirichlet boundary condition. Give \(\mathbb T^2=(\mathbb R/(2\pi\mathbb Z))^2\)\allowbreak{} normalized Haar measure. Use the complex time Fourier--Dirichlet Fourier--Bessel basis of \(L^{2}(T^{2} \times  D)\)\allowbreak{}, indexed by \(z=(k,\ell,n)\in\mathbb Z^2\times\mathbb Z\times\mathbb N\), where \(\mathbb N=\{1,2,\ldots\}\)\allowbreak{}. If \(j_{\nu ,n}\)\allowbreak{} is the nth positive zero of \(J_{\nu}\)\allowbreak{}, put

\begin{equation*}
\fitmath[0pt]{\begin{gathered}
\mu _{z}=(1+j_{|\ell |,n}^{2})^{1/2}, b_{z}=(k,\ell),\\
\rho _{b}(z,z')=|k-k'|_{2}+|\ell -\ell '|.
\end{gathered}}
\end{equation*}
Both angular signs and every radial index are retained. Fix real \(a<b\)\allowbreak{}, \(B=1+\max (|a|,|b|)\)\allowbreak{}, and

\begin{equation*}
\fitmath[0pt]{\Omega =\{\varrho (1,\alpha):1\le \varrho \le 2, a\le \alpha \le b\}.}
\end{equation*}
Let a single real family \(U:\Omega\to L^\infty(\mathbb T^2\times D)\) be given on the whole chart, independent of all shifts and all scales below. Write \(u(\varrho ,\alpha)=U(\varrho (1,\alpha))\)\allowbreak{}. Suppose finite constants \(M_{U},M_{r},M_{a}\ge 0\)\allowbreak{} and \(\kappa _{0}>0\)\allowbreak{} satisfy

\begin{equation*}
\fitmath[0pt]{\begin{gathered}
\| u(\varrho ,\alpha)\| _{\infty}\le M_{U},\\
\| u(\varrho ,\alpha)-u(\varrho ',\alpha)\| _{\infty}\le M_{r}|\varrho -\varrho '|,\\
\| u(\varrho ,\alpha)-u(\varrho ,\alpha ')\| _{\infty}\le M_{a}|\alpha -\alpha '|,\\
1-6M_{U} M_{r}\ge \kappa _{0}.
\end{gathered}}
\end{equation*}
Let \(T(\omega)\) be the full matrix of multiplication by
\(3U(\omega)^2\). Fix \(0\le\beta<1\). For a matrix \(C\) on
coordinate subsets and \(u\ge0\), denote by \(|C|_u\) the maximum,
over \(\sigma\in\{0,2\}\), of the absolute row and column sums
with weight

\begin{equation*}
\fitmath[0pt]{(1+\rho _{b}(z,z'))^{u} (1+|n-n'|)^{\beta} (\mu _{z}/\mu _{z'})^{\sigma}.}
\end{equation*}
Use zero extension solely to compute these norms. Set \(\epsilon_u=\sup_{\omega\in\Omega}|T(\omega)|_u\). The moment hypotheses below are independent assumptions, additional to the \(L^{\infty}\)\allowbreak{} bounds.

Fix the integer exponents and real slope

\begin{equation*}
\fitmath[0pt]{\begin{gathered}
s_{0}=r=2, \delta =1/4, C_{1}=2520,\\
\chi =4C_{1}+4, \tau =6\chi +1, \tau '=3\tau +12,\\
\kappa _{BB}=\tau '+5,\\
s_{1}=3\kappa _{BB}+\chi (\tau +3)+2C_{1}+1,\\
p=\tau '+2, S_{\mathrm{mom}}=s_{1}+r+p.
\end{gathered}}
\end{equation*}
Choose also a fixed finite real \(S_{\mathrm{out}}\ge s_{1}\)\allowbreak{}. It is a regularity index, chosen before the normalization and scale thresholds; the coefficient cap E below is still required only through \(S_{\mathrm{mom}}\)\allowbreak{}.

For finite scalar matrices Q between subsets of \(\mathbb Z^{3}\)\allowbreak{} set

\begin{equation*}
\fitmath[0pt]{\begin{gathered}
a_{Q}(h)=\sup _{i-j=h}|Q_{ij}|,\\
D_{t}(Q)=[K_{0} \sum _{h \in  \mathbb Z^{3}}a_{Q}(h)^{2} \max (1,|h|_{\infty})^{2t}]^{1/2}.
\end{gathered}}
\end{equation*}
We take the supremum of an empty set of nonnegative numbers to be zero.
Choose \(K_0\) as in \hyperref[app:fact08]{Appendix~H} for the displayed indices
and the upper regularity index \(S_\ast=S_{\mathrm{out}}\), with
\[
 \sqrt{K_0}\ge 2^{1+(s_1-1)_+}M_{\mathrm{lattice}}(s_0),
 \qquad x_+=\max(x,0).
\]
Here
\[
 M_{\mathrm{lattice}}(v)=
 \left(\sum_{h\in\mathbb Z^3}\max(1,|h|_\infty)^{-2v}\right)^{1/2},
 \qquad v>3/2.
\]
This lattice constant is distinct from the Lipschitz bound \(M_r\) above.

Fix \(\Omega _{0}\ge 1\)\allowbreak{} with \(\Omega\)\allowbreak{} contained in \([-\Omega _{0},\Omega _{0}]^{2}\)\allowbreak{}, \(0<\gamma \le 1\)\allowbreak{}, \(0<\zeta _{\ast}\le 1\)\allowbreak{}, and \(E\ge 1\)\allowbreak{}. Let \(G_{\gamma}\)\allowbreak{} and the integer \(R_{\Gamma}\)\allowbreak{}, \(\Gamma \ge 2\)\allowbreak{}, be the common true-spectrum chain set and thresholds of \hyperref[app:fact11]{Appendix~K} with parameter \(\Omega _{0}\)\allowbreak{} and \(\gamma\)\allowbreak{}. Thus for a fixed constant \(C_{\ast}\ge 1\)\allowbreak{} depending only on \(\Omega _{0}\)\allowbreak{} and the spectral constant in that proposition,

\begin{equation*}
\fitmath[0pt]{\begin{gathered}
|[-\Omega _{0},\Omega _{0}]^{2} \setminus  G_{\gamma}|\le C_{\ast} \gamma ,\\
R_{\Gamma}\le C_{\ast} \gamma ^{-12} \Gamma ^{92},
\end{gathered}}
\end{equation*}
and the chain length is at most \(C_*\gamma^{-31}\Gamma^{234}K\)
if the spatial multiplicity at low radius is bounded by \(K\ge1\).

\subsubsection*{The scales and the smallness condition}
There is an integer \(N_{\ast}\ge 2\)\allowbreak{}, depending only on E,\(\kappa _{0}\)\allowbreak{},a,b,\(\beta\)\allowbreak{}, \(\Omega _{0}\)\allowbreak{},\(\gamma\)\allowbreak{},\(\zeta _{\ast}\)\allowbreak{}, \(S_{\mathrm{out}}\)\allowbreak{}, and the fixed indices and normalization, with the following property. Choose any integer \(N_{b}\ge N_{\ast}\)\allowbreak{}, put \(M_{b}=N_{b}^{\chi}\)\allowbreak{}, and require the given potential to satisfy

\begin{equation*}
\fitmath[0pt]{\begin{gathered}
\epsilon _{S_{\mathrm{mom}}}\le E,\\
\epsilon _{0}\le M_{b}^{-\tau}/4=N_{b}^{-\chi \cdot \tau}/4. (A)
\end{gathered}}
\end{equation*}
We fix the lower bounds defining \(N_*\) before testing (A) on
the low norm \(\epsilon_0\).

For every integer \(N\ge N_{b}\)\allowbreak{} there is a compact set \(E_{N}\subset \Omega\)\allowbreak{}, depending on this same U, with

\begin{equation*}
\fitmath[0pt]{|\Omega  \setminus  E_{N}|\le \zeta _{\ast} N^{-2}. (B)}
\end{equation*}
For an integer m define

\begin{equation*}
\fitmath[0pt]{\begin{gathered}
G_{m}=\Omega  \cap  G_{\gamma}, m<N_{b},\\
G_{m}=\Omega  \cap  G_{\gamma} \cap  (\bigcap _{N=N_{b}}^{m} E_{N}),\\
m\ge N_{b},\\
G_{\infty}=\bigcap _{m\ge N_{b}} G_{m}.
\end{gathered}}
\end{equation*}
All these frequency sets are independent of \(\theta\)\allowbreak{}, parent rectangles, time-window centers, and subsequent choices of integer scales. Moreover

\begin{equation*}
\fitmath[0pt]{\begin{gathered}
|\Omega  \setminus  G_{\infty}|\\
\le C_{\ast} \gamma +\zeta _{\ast} \sum _{N=N_{b}}^{\infty} N^{-2}\\
\le C_{\ast} \gamma +\zeta _{\ast} /(N_{b}-1). (C)
\end{gathered}}
\end{equation*}
In particular the set has positive area whenever the last expression is less than \(|\Omega |=3(b-a)/2\)\allowbreak{}.

\subsubsection*{Restrictions to nested rectangles}
For \(\omega\)\allowbreak{} in \(\Omega\)\allowbreak{} and \(\theta\)\allowbreak{} in \(\mathbb R\) put

\begin{equation*}
\fitmath[0pt]{\begin{gathered}
d_{z}=\mu _{z}^{2}-(\omega  \cdot  k+\theta)^{2},\\
S=\{z:|d_z|\le1\},\qquad R=(\mathbb Z^2\times\mathbb Z\times\mathbb N)\setminus S.
\end{gathered}}
\end{equation*}
A finite base rectangle is a product of three finite integer intervals in (\(k_{1}\)\allowbreak{},\(k_{2}\)\allowbreak{},\(\ell\)\allowbreak{}), or the empty set. Let \(B_{\mathrm{in}}\)\allowbreak{} be such a rectangle and let \(B_{\mathrm{out}}\)\allowbreak{} contain \(B_{\mathrm{in}}\)\allowbreak{}. The time intervals of \(B_{\mathrm{out}}\)\allowbreak{} are finite; its angular interval may be finite or infinite. Empty rectangles are allowed. Define

\begin{equation*}
\fitmath[0pt]{\begin{gathered}
A=(S \cap  (B_{\mathrm{in}} \times \mathbb N)) \cup  (R \cap  (B_{\mathrm{out}} \times \mathbb N)),\\
S_{A}=S \cap  (B_{\mathrm{in}} \times \mathbb N), R_{A}=R \cap  (B_{\mathrm{out}} \times \mathbb N),\\
H_{A}=\operatorname{diag}(d_{z})_{[A]}+T[A,A],\\
\operatorname{Dom}(H_{A})=\{v \in  \ell ^{2}(A):\sum _{z \in  A}\mu _{z}^{4} |v_{z}|^{2}<\infty\}.
\end{gathered}}
\end{equation*}
This is the actual self-adjoint graph-domain operator; there is no radial cutoff. Invertibility means bijectivity from this domain onto \(\ell ^{2}(A)\)\allowbreak{} with bounded inverse into \(\ell ^{2}(A)\)\allowbreak{}. Its regular inverse and its own Schur matrix are

\begin{equation*}
\fitmath[0pt]{\begin{gathered}
G_{A}=(\operatorname{diag}(d_{z})_{[R_{A}]}+T[R_{A},R_{A}])^{-1},\\
F_{A}=\operatorname{diag}(d_{z})_{[S_{A}]}+T[S_{A},S_{A}]-T[S_{A},R_{A}]G_{A} T[R_{A},S_{A}].
\end{gathered}}
\end{equation*}
The regular inverse exists under (A). There is at most one singular radial label over each (k,\(\ell\)\allowbreak{}), by \hyperref[app:fact07]{Appendix~G}. Accordingly \(F_{A}\)\allowbreak{} is a finite matrix on \(E_{A}=b(S_{A})\)\allowbreak{}, and \(D_{t}\)\allowbreak{} refers to that identification. An empty space has the unique inverse with norm zero.

For \(q\ge 1\)\allowbreak{} and \(i\in\mathbb Z^3\) let \(C_q(i)=\{b\in\mathbb Z^3:|b-i|_\infty\le q\}\). Let \(A(q)\)\allowbreak{} denote the class of all preceding hybrids for which \(B_{\mathrm{in}}\)\allowbreak{} is contained in some \(C_{q}(i_{0})\)\allowbreak{}. There is no additional size restriction on \(B_{\mathrm{out}}\)\allowbreak{}. Norms and all assertions are evaluated at the stated parameters; the sets A,\(S_{A}\)\allowbreak{},\(R_{A}\)\allowbreak{} may change when \(\omega\)\allowbreak{} or \(\theta\)\allowbreak{} changes.

\subsubsection*{Inverse estimates and the separation of bad sites}
For every integer \(M\ge N_{b}\)\allowbreak{}, every \(\omega\)\allowbreak{} in \(G_{M-1}\)\allowbreak{}, every \(\theta\)\allowbreak{} in \(\mathbb R\), and every A in \(A(M)\)\allowbreak{}, one has

\begin{equation*}
\fitmath[0pt]{\begin{gathered}
H_A\text{ is invertible and }\|H_A^{-1}\|_{L^2\to L^2}<M^{\tau}\\
\Longrightarrow  D_{t}(F_{A}^{-1})\le (3/8)M^{\tau '+\delta \cdot t}\\
\text{ for } \text{ all } \text{ real } t \in  [s_{0},s_{1}]. (D)
\end{gathered}}
\end{equation*}
For the whole finite base band \(N_{b}\le M\le M_{b}\)\allowbreak{}, (D) holds on all \(\Omega\)\allowbreak{}. For \(M>M_{b}\)\allowbreak{} it is proved by strong induction using the smaller integer \(N=\lceil M^{1/\chi} \rceil<M\)\allowbreak{} and the multiscale result at its exact large scale \(N'=N^{\chi}\)\allowbreak{}. No high inverse or separation hypothesis at M is assumed.

The following conclusions also hold for every integer \(N\ge N_{b}\)\allowbreak{}. For \(\omega\)\allowbreak{} in \(G_{N-1}\)\allowbreak{}, \(\theta\)\allowbreak{} in \(\mathbb R\), any parent hybrid A with finite \(B_{\mathrm{in}}\)\allowbreak{} of unrestricted size, and i in \(E_{A}\)\allowbreak{}, put

\begin{equation*}
\fitmath[0pt]{\begin{gathered}
J=S_{A} \cap  (C_{N}(i) \times \mathbb N),\\
I=(S \cap  ((B_{\mathrm{in}} \cap  C_{N}(i)) \times \mathbb N))\\
\cup  (R \cap  ((B_{\mathrm{out}} \cap  C_{2N}(i)) \times \mathbb N)).
\end{gathered}}
\end{equation*}
Then I is an actual hybrid in \(A(N)\)\allowbreak{}, with singular set J. If its actual operator \(H_{I}\)\allowbreak{} is invertible and \(\| H_{I}^{-1}\| <N^{\tau}\)\allowbreak{}, then

\begin{equation*}
\fitmath[0pt]{\begin{gathered}
D_{t}((F_{A}[J,J])^{-1})\le (420/841)N^{\tau '+\delta \cdot t}\\
<(1/2)N^{\tau '+\delta \cdot t}, s_{0}\le t\le s_{1}. (E)
\end{gathered}}
\end{equation*}
On identifying \(J\) with \(b(J)\), the matrix \(F_A[J,J]\) is a principal submatrix of the Schur complement for the parent. The set \(b(J)\) contains \(i\), has diameter at most \(2N\) in the maximum norm and satisfies \(\operatorname{dist}_\infty(i,E_A\setminus b(J))>N\), where the distance to the empty set is infinite. Thus (E) gives the local estimate of \hyperref[app:fact08]{Appendix~H} for every \(\theta\), including rectangles cut by a face of the parent and rectangles of lower dimension.

Use the BB-good definition from that proposition: a site is good either if its diagonal entry has absolute value at least the fixed threshold \(\Theta _{BB}\)\allowbreak{}, or if an actual principal inverse with diameter \(\le 4N\)\allowbreak{}, distance \(\ge N/2\)\allowbreak{}, and \(D_{t}\)\allowbreak{} norm \(\le N^{\tau '+\delta \cdot t}\)\allowbreak{} for every t in [\(s_{0}\)\allowbreak{},\(s_{1}\)\allowbreak{}] certifies it. The proof fixes \(\Theta _{BB}\)\allowbreak{} from a uniform bound on the Schur interaction. Every site lacking such a local certificate has a canonical child \(H_{I}\)\allowbreak{} failing the strict bound \(<N^{\tau}\)\allowbreak{}; equality of its inverse norm counts as bad.

For every \(\omega\)\allowbreak{} in \(G_{N}\)\allowbreak{}, \(\theta\)\allowbreak{} in \(\mathbb R\), and A in \(A(N^{\chi})\)\allowbreak{}, the BB-bad set for \(F_{A}\)\allowbreak{} at local scale N has, for each spatial label (\(\ell\)\allowbreak{},n) with \(|\ell |+n<R_{N^{2}}\)\allowbreak{}, at most

\begin{equation*}
\fitmath[0pt]{C_{K} \gamma ^{-132} \zeta _{\ast}^{-1} N^{2048} (F)}
\end{equation*}
sites in the parent's singular time window. The constant \(C_{K}\)\allowbreak{} depends only on the chart, \(\kappa _{0}\)\allowbreak{}, \(\Omega _{0}\)\allowbreak{}, and the fixed absolute spectral constant. All bad sites, including those above this radial threshold, partition into sets with maximum-norm diameter \(\le N^{C_{1}}\)\allowbreak{} and mutual distance \(\ge N^{2}\)\allowbreak{}. This is an actual conclusion, not an H3 hypothesis.

There is also a higher-order conclusion without enlarging the uniform moment cap in (A). Put \(W_{A}=F_{A}-\operatorname{diag}(d_{z})_{[S_{A}]}\)\allowbreak{} and let \(W_{A}^{\mathrm{circ}}\)\allowbreak{} be \(W_{A}\)\allowbreak{} with its diagonal entries removed. For every integer \(M>M_{b}\)\allowbreak{}, \(\omega\)\allowbreak{} in \(G_{M-1}\)\allowbreak{}, \(\theta\)\allowbreak{} in \(\mathbb R\), and A in \(A(M)\)\allowbreak{} satisfying the \(L^{2}\)\allowbreak{} premise of (D),

\begin{equation*}
\fitmath[0pt]{\begin{gathered}
D_{t}(F_{A}^{-1})\\
\le (3/10)M^{\tau '}[M^{\delta \cdot t}+D_{t}(W_{A}^{\mathrm{circ}})],\\
\text{ for } \text{ every } \text{ real } s_{0}\le t\le S_{\mathrm{out}}. (G)
\end{gathered}}
\end{equation*}
The finite singular matrix makes \(D_{t}(W_{A}^{\mathrm{circ}})\)\allowbreak{} well defined without an additional uniform cap on its high norms. To express it in coefficient norms, put \(e_{u}(\omega)=|T(\omega)|_{u}\)\allowbreak{}. Whenever \(e_{t+r}(\omega)<\infty\)\allowbreak{},

\begin{equation*}
\fitmath[0pt]{\begin{gathered}
D_{t}(W_{A}^{\mathrm{circ}})\le C_{br} C_{t+r} e_{t+r}(\omega),\\
C_{br}=\sqrt{K_{0}}M_{\mathrm{lattice}}(r),\\
C_{u}=1+3^{\max (u-1,0)}[3+\Phi _{u}(1/2)],\\
\Phi _{u}(q)=\sum _{m\ge 1}m^{\max (u,1)}q^{m-1}, 0\le q<1. (H)
\end{gathered}}
\end{equation*}
Thus this higher-order estimate is linear in the one displayed high coefficient moment. No uniform bound \(e_{S_{\mathrm{out}}+r}\le E\)\allowbreak{} is imposed.

There is a coefficient-form higher-order estimate also covering the finite base band. With

\begin{equation*}
\fitmath[0pt]{C_{\mathrm{out}}=1+C_{br}[4/3+(16/9)\Phi _{S_{\mathrm{out}}+r}(1/3)+C_{S_{\mathrm{out}}+r}],}
\end{equation*}
for every integer \(M\ge N_{b}\)\allowbreak{}, \(\omega\)\allowbreak{} in \(G_{M-1}\)\allowbreak{}, \(\theta\)\allowbreak{} in \(\mathbb R\), and A in \(A(M)\)\allowbreak{} satisfying the \(L^{2}\)\allowbreak{} premise of (D), one has

\begin{equation*}
\fitmath[0pt]{\begin{gathered}
D_{t}(F_{A}^{-1})\le C_{\mathrm{out}} M^{\tau '}[M^{\delta \cdot t}+e_{t+r}(\omega)]\\
\text{ for } s_{0}\le t\le S_{\mathrm{out}} (I)
\end{gathered}}
\end{equation*}
whenever the displayed coefficient moment is finite. This retains one high coefficient factor, with a constant independent of M and of the value of that moment. It uses no additional uniform high-moment cap.

On \(G_\infty\) the estimates (D)--(I) hold at all integer scales
in their respective ranges. In particular, take \(Q_{j+1}=Q_j^2\)
with \(Q_0\ge N_b\). For a restriction in \(A(Q_j)\) satisfying the
\(L^2\) bound, the contribution of the high order \(t\) to the
exponent is \(\delta t\). The factor \(\chi\) does not enter
this exponent.

\subsection*{Proof}\phantomsection\addcontentsline{toc}{subsection}{Proof}

We fix the frequency and shift when forming each restriction.
All estimates are uniform in these parameters. Throughout the
proof \(U\) is the same function on \(\Omega\).

\subsubsection*{1. Operator domains and matrix norms}
For fixed \((\omega,\theta)\), the time indices of each ambient set \(A\)
belong to a finite set. Hence
\(c_A=\max_{k\ \mathrm{retained}}|\omega\cdot k+\theta|^2\)
is finite and

\begin{equation*}
\fitmath[0pt]{\mu _{z}^{2}=d_{z}+(\omega  \cdot  k+\theta)^{2}.}
\end{equation*}
It follows that the maximal multiplication domain of \(\operatorname{diag}(d_{z})\)\allowbreak{} in \(\ell ^{2}(A)\)\allowbreak{} is exactly the displayed \(\mu _{z}^{4}\)\allowbreak{} graph domain. This equivalence does not impose a uniform bound on \(c_{A}\)\allowbreak{} and is used only to identify the domain. The diagonal is self-adjoint and bounded below; the bounded self-adjoint compression of T preserves self-adjointness on that domain.

Since \(|d_{z}|>1\)\allowbreak{} on \(R_{A}\)\allowbreak{} and \(\epsilon _{0}\le 1/2\)\allowbreak{}, the regular series

\begin{equation*}
\fitmath[0pt]{\begin{gathered}
G_{A}=\sum _{m\ge 0}(-\operatorname{diag}(d)_{[R_{A}]}^{-1} T[R_{A},R_{A}])^{m}\\
\operatorname{diag}(d)_{[R_{A}]}^{-1}
\end{gathered}}
\end{equation*}
converges in the low weighted row/column norm, with \(|G_{A}|_{0}\le 2\)\allowbreak{}. Its image lies in the actual diagonal domain: the identity \(v=\operatorname{diag}(d)_{[R_{A}]}^{-1}(f-T[R_{A},R_{A}]v)\)\allowbreak{} proves this inclusion. These assertions also follow directly from part (C) of \hyperref[app:fact10]{Appendix~J}, whose ambient A is arbitrary and whose singular threshold is set to 1.

The singular radial fiber over each \(b=(k,\ell)\)\allowbreak{} has at most one element by \hyperref[app:fact07]{Appendix~G}. Because \(B_{\mathrm{in}}\)\allowbreak{} is finite, \(S_{A}\)\allowbreak{} is finite. In the order \(R_{A}\)\allowbreak{},\(S_{A}\)\allowbreak{} the actual operator has the block factorization

\begin{equation*}
\fitmath[50pt]{\begin{gathered}
H_{A} = [1 0; T_{SR} G_{A} 1]\\
\operatorname{diag}(\operatorname{diag}(d)_{[R_{A}]}+T_{RR},F_{A})\\
[1 G_{A} T_{RS}; 0 1].
\end{gathered}}
\tag{1}
\end{equation*}
The first factor and its inverse are bounded on \(\ell ^{2}(A)\)\allowbreak{}. The last factor and its inverse preserve the operator domain, since \(G_{A} T_{RS}\)\allowbreak{} sends the finite singular space into the regular operator domain. Multiplication on that domain verifies (1). Consequently \(H_{A}\)\allowbreak{} is invertible exactly when \(F_{A}\)\allowbreak{} is, and

\begin{equation*}
\fitmath[50pt]{\begin{gathered}
F_{A}^{-1}=(H_{A}^{-1})[S_{A},S_{A}],\\
\| F_{A}^{-1}\| _{\ell ^{2}\to \ell ^{2}}\le \| H_{A}^{-1}\| _{\ell ^{2}\to \ell ^{2}}.
\end{gathered}}
\tag{2}
\end{equation*}
This is the JJ inverse corner for the actual ambient. It is not a claim that a principal compression of an invertible matrix remains invertible.

For a matrix on singular fibers, transferring by the unique labels b turns it into a scalar matrix on a subset of \(\mathbb Z^{3}\)\allowbreak{}. Its unweighted-in-radius base row/column norm \(P_{u}\)\allowbreak{} is at most its ambient \(|\cdot|_{u}\)\allowbreak{} norm: use \(\sigma =0\)\allowbreak{} and drop the radial weight, which is \(\ge 1\)\allowbreak{}. The first norm bridge of \hyperref[app:fact08]{Appendix~H} therefore gives

\begin{equation*}
\fitmath[50pt]{D_{t}(C)\le C_{br} |C|_{t+r}, C_{br}=\sqrt{K_{0}} M_{\mathrm{lattice}}(r).}
\tag{3}
\end{equation*}
Deleting entries only decreases either norm. All these statements remain valid for clipped hybrids and for infinite regular radial tails.

\subsubsection*{2. Uniform estimates for the interaction}
Define the convergent numerical series, for \(v\ge 0\)\allowbreak{} and \(0\le q<1\)\allowbreak{},

\begin{equation*}
\fitmath[0pt]{\begin{gathered}
\Phi _{v}(q)=\sum _{m\ge 1}m^{\max (v,1)}q^{m-1},\\
\Psi _{v}(q)=\sum _{m\ge 2}m^{\max (v,1)}q^{m-1}.
\end{gathered}}
\end{equation*}
The former equals 1 at \(q=0\)\allowbreak{} and the latter equals 0 there. Each is nondecreasing in v and q. Put \(v_{\ast}=s_{1}+r\)\allowbreak{} and set

\begin{equation*}
\fitmath[50pt]{\begin{gathered}
W_{\ast}=E+3^{\max (v_{\ast}-1,0)}[2E+1+E \Phi _{v_{\ast}}(1/2)],\\
H_{\ast}=C_{br} W_{\ast},\\
B_{\mathrm{buf}}=C_{br} 2^{-p} E \Psi _{S_{\mathrm{mom}}}(1/2),\\
C_{\mathrm{base}}=C_{br}[4/3+(16/9)E \Phi _{s_{1}+r}(1/3)].
\end{gathered}}
\tag{4}
\end{equation*}
These constants use only the upper bounds \(\epsilon _{0}\le 1/2\)\allowbreak{} and \(\epsilon _{S_{\mathrm{mom}}}\le E\)\allowbreak{}, not its eventual smaller value in (A).

Write \(W_A=F_A-\operatorname{diag}(d)_{[S_A]}\).
The regular inverse and product bounds in \hyperref[app:fact07]{Appendix~G},
also stated in (8)--(9) of \hyperref[app:fact08]{Appendix~H}, apply with
the same constants to this arbitrary ambient set.
Each diagonal inverse in the regular Neumann series has all weighted norms
at most one. The term with \(m\ge1\) interaction edges has \(u\)-norm at most
\(m^{\max(u,1)}\epsilon_u\epsilon_0^{m-1}\).
To see this, distribute the base weight to one edge, use
submultiplicativity of the radial weights and telescope the spectral ratios.
Thus \(|G_A|_u\le1+\epsilon_u\Phi_u(\epsilon_0)\),
and the low norm satisfies the sharper bound \((1-\epsilon_0)^{-1}\).
The three-factor product estimate assigns the \(u\)-weight to each factor
in turn and incurs a factor \(3^{\max(u-1,0)}\).
Applying it to \(T_{SR}G_A T_{RS}\) gives, for \(0\le u\le v_\ast\),

\begin{equation*}
\fitmath[0pt]{\begin{gathered}
|W_{A}|_{u}\le \epsilon _{u}+3^{\max (u-1,0)}\\
[2\epsilon _{u} \epsilon _{0}/(1-\epsilon _{0}) +\epsilon _{0}^{2}(1+\epsilon _{u} \Phi _{u}(\epsilon _{0}))]\\
\le W_{\ast}.
\end{gathered}}
\end{equation*}
The hypotheses are satisfied on every ambient compression because compression decreases the coefficient norms. Thus, if \(W_{A}^{\mathrm{circ}}\)\allowbreak{} is \(W_{A}\)\allowbreak{} with diagonal entries removed, (3) implies

\begin{equation*}
\fitmath[50pt]{D_{t}(W_{A}^{\mathrm{circ}})\le H_{\ast} \text{ for } s_{0}\le t\le s_{1}.}
\tag{5}
\end{equation*}
This is a uniform \(H^{1}\)\allowbreak{} bound. No scale-dependent finite moment is being substituted for a uniform bound.

We use the finite-matrix theorem in \hyperref[app:fact08]{Appendix~H} with \(\Upsilon =H_{\ast}\)\allowbreak{} and \(S_{\ast}=S_{\mathrm{out}}\)\allowbreak{}, fixed before the normalization and base thresholds. Its fixed base threshold is denoted \(N_{BB}\)\allowbreak{} and its diagonal-good threshold \(\Theta _{BB}\)\allowbreak{}. The choices in the statement satisfy all its exponent inequalities. Indeed

\begin{equation*}
\fitmath[0pt]{\begin{gathered}
\tau '>2\tau +4, \chi \cdot \delta =C_{1}+1>C_{1},\\
s_{1}>3(\tau '+5)+\chi (\tau +3)+2C_{1}.
\end{gathered}}
\end{equation*}
The remaining inequality is

\begin{equation*}
\fitmath[0pt]{\chi (6\chi +10)>3(18\chi +20+5C_{1}).}
\end{equation*}
After substituting \(C_{1}=(\chi -4)/4\)\allowbreak{} its difference is \(6\chi^2-(191/4)\chi-45\), positive for \(\chi \ge 12\)\allowbreak{}. Our \(\chi =4C_{1}+4\)\allowbreak{} has that property. This checks the exact large-scale theorem before applying it to any matrix.

\subsubsection*{3. A local inverse in the larger rectangle}
For any parent A and site i in \(E_{A}\)\allowbreak{}, form J and I at integer \(N\ge N_{b}\)\allowbreak{} as in the statement. The two clipped rectangles are nested: \(B_{\mathrm{in}}\)\allowbreak{} is contained in \(B_{\mathrm{out}}\)\allowbreak{} and \(C_{N}(i)\)\allowbreak{} in \(C_{2N}(i)\)\allowbreak{}. The resulting I is a subset of A, belongs to \(A(N)\)\allowbreak{}, and its singular set is exactly J. Its interaction is T[I,I]. The identity (2) for I therefore reads \(F_{I}^{-1}=(H_{I}^{-1})[J,J]\)\allowbreak{}.

The set \(b(J)\)\allowbreak{} contains i, has diameter at most 2N, and every other label of \(E_{A}\)\allowbreak{} has distance \(>N\)\allowbreak{} from i. If z is in J and y in \(R_{A}\)\allowbreak{} has base outside \(C_{2N}(i)\)\allowbreak{}, then \(\rho _{b}(z,y)>N\)\allowbreak{} by the triangle inequality in maximum norm and the fact that \(\rho_b\) dominates the maximum norm. Thus the relative regular buffer is at least N. Points absent from the actual parent are not outside points for this comparison.

Use (8) of part (C) of \hyperref[app:fact10]{Appendix~J} with ambient A, the outer rectangle \(B_{\mathrm{out}}\cap C_{2N}(i)\)\allowbreak{}, singular subset J, \(L_{b}=N\)\allowbreak{}, and high exponent t+r+p. That proposition uses precisely the parent's regular set \(R_{A}\)\allowbreak{}. It gives, with (3),

\begin{equation*}
\fitmath[50pt]{\begin{gathered}
D_{t}(F_{A}[J,J]-F_{I})\\
\le C_{br}(1+2N)^{-p}\epsilon _{t+r+p}\Psi _{t+r+p}(\epsilon _{0})\\
\le B_{\mathrm{buf}} N^{-p}=:e_{N}, s_{0}\le t\le s_{1}.
\end{gathered}}
\tag{6}
\end{equation*}
If the outside regular set is empty the difference is zero, which is also covered by (6). The closure formula (11) in the same fact shows that every clipped child is an actual nested-rectangle hybrid. This also handles clipping by a finite parent time window.

Suppose the implication (D) has already been proved at the integer N and that \(\omega\)\allowbreak{} belongs to its required layer \(G_{N-1}\)\allowbreak{}. If \(H_{I}\)\allowbreak{} has inverse norm \(<N^{\tau}\)\allowbreak{}, it supplies

\begin{equation*}
\fitmath[0pt]{a_{t}=(3/8)N^{\tau '+\delta \cdot t}}
\end{equation*}
as bounds for \(D_{t}(F_{I}^{-1})\)\allowbreak{}. Set \(x_{N}=B_{\mathrm{buf}} N^{\tau '+\delta \cdot s_{0}-p}\)\allowbreak{}. If \(x_{N}\le 1/4\)\allowbreak{}, then

\begin{equation*}
\fitmath[0pt]{\begin{gathered}
a_{s_{0}}e_{N}\le 3/32,\\
a_{s_{0}}^{2} e_{N} /N^{\tau '+\delta \cdot t}\\
\le (9/64)x_{N} N^{\delta \cdot (s_{0}-t)}\le 9/256.
\end{gathered}}
\end{equation*}
Apply the exact perturbation inequality (15) of \hyperref[app:fact08]{Appendix~H} to \(F_{I}\)\allowbreak{} and \(F_A[J,J]\). Its norm normalization is the fixed \(K_{0}\)\allowbreak{} of the statement and its low product is at most \(3/32<1\)\allowbreak{}. The conclusion is

\begin{equation*}
\fitmath[50pt]{\begin{gathered}
D_{t}((F_{A}[J,J])^{-1})/N^{\tau '+\delta \cdot t}\\
\le (3/8+9/256)/(1-3/32)^{2}=420/841<1/2.
\end{gathered}}
\tag{7}
\end{equation*}
Together with the checked geometry this is an actual local-good certificate. The outer radius 2N has not changed the inverse scale N. The contrapositive shows that every site without a local certificate has a canonical child failing the strict \(L^{2}\)\allowbreak{} inverse bound \(N^{\tau}\)\allowbreak{}. This includes equality as bad and holds at every radius and shift.

\subsubsection*{4. The initial scales}
Fix any integer M with \(N_{b}\le M\le M_{b}=N_{b}^{\chi}\)\allowbreak{}, any \(\omega\)\allowbreak{} in \(\Omega\)\allowbreak{}, any \(\theta\)\allowbreak{}, and A in \(A(M)\)\allowbreak{} with \(\| H_{A}^{-1}\| <M^{\tau}\)\allowbreak{}. Set \(\Delta _{M}=M^{-\tau}\)\allowbreak{}. For every coordinate vector \(e_{z}\)\allowbreak{} in the operator domain, bounded invertibility implies

\begin{equation*}
\fitmath[0pt]{\begin{gathered}
\| H_{A} e_{z}\| \ge \Delta _{M},\\
\| H_{A} e_{z}\| \le |d_{z}|+\| T[A,A]e_{z}\| \le |d_{z}|+\epsilon _{0}.
\end{gathered}}
\end{equation*}
The last inequality follows from the unweighted Schur bound, since \(|T|_{0}\)\allowbreak{} dominates both unweighted row and column sums. Condition (A) gives \(\epsilon _{0}\le M_{b}^{-\tau}/4\le \Delta _{M}/4\)\allowbreak{}. Consequently

\begin{equation*}
\fitmath[50pt]{\begin{gathered}
|d_{z}|\ge 3\Delta _{M}/4=:a_{M} \text{ for } \text{ every } z \in  A,\\
\epsilon _{0}/a_{M}\le 1/3.
\end{gathered}}
\tag{8}
\end{equation*}
The full diagonal Neumann inverse converges. Its domain is the actual one: if v is the series inverse applied to f, then \(v=\operatorname{diag}(d)^{-1}(f-Tv)\)\allowbreak{}, and the right side has \(\operatorname{diag}(d)v\) in \(\ell ^{2}\)\allowbreak{}. The finite-time domain equivalence in section 1 applies.

We spell out the high norm estimate, since it is needed uniformly over the whole base band and may not be replaced by a diameter bound. For a term with \(m\ge 1\)\allowbreak{} interaction edges, all diagonal inverses have norm at most \(a_{M}^{-1}\)\allowbreak{}. The base weight of order u is put on one interaction edge using

\begin{equation*}
\fitmath[0pt]{\begin{gathered}
(1+\sum _{j=1}^{m} h_{j})^{u}\\
\le m^{\max (u-1,0)} \sum _{j=1}^{m}(1+h_{j})^{u}, h_{j}\ge 0.
\end{gathered}}
\end{equation*}
The radial weights are submultiplicative and spectral ratios telescope. Summing absolute paths gives at most

\begin{equation*}
\fitmath[0pt]{a_{M}^{-m-1}m^{\max (u,1)}\epsilon _{u} \epsilon _{0}^{m-1}.}
\end{equation*}
Both row and column sums obey this estimate. All sums are justified by these convergent majorants. Including the no-interaction diagonal term,

\begin{equation*}
\fitmath[0pt]{\begin{gathered}
|H_{A}^{-1}|_{u}\\
\le a_{M}^{-1}+a_{M}^{-2}\epsilon _{u} \Phi _{u}(\epsilon _{0}/a_{M}).
\end{gathered}}
\end{equation*}
Take the actual singular corner, use (3), (8), and \(\epsilon _{s_{1}+r}\le E\)\allowbreak{}. For every real t in [\(s_{0}\)\allowbreak{},\(s_{1}\)\allowbreak{}] this yields

\begin{equation*}
\fitmath[50pt]{D_{t}(F_{A}^{-1})\le C_{\mathrm{base}} M^{2\tau}.}
\tag{9}
\end{equation*}
Since \(\tau '-2\tau +\delta \cdot s_{0}>0\)\allowbreak{}, the sufficient base condition

\begin{equation*}
\fitmath[50pt]{N_{b}^{\tau '-2\tau +\delta \cdot s_{0}}\ge (8/3)C_{\mathrm{base}}}
\tag{10}
\end{equation*}
implies (D) for every integer M in the band. In particular (9) does not introduce \(M^{t}\)\allowbreak{}. No frequency exclusion is needed for this base implication. For an empty singular set its conclusion is zero and the same reasoning is unnecessary.

At the upper end of the initial range we use
\(\epsilon_0\le N_b^{-\chi\tau}/4\). The weaker condition
\(\epsilon_0\le N_b^{-\tau}/4\) would not suffice for this
argument in (8).

\subsubsection*{5. Frequency selection at a fixed scale}
For each integer \(N\ge N_{b}\)\allowbreak{} set \(n_{o}=2N\)\allowbreak{}, \(R_{N}=R_{N^{2}}\)\allowbreak{}, \(\Delta _{N}=N^{-\tau}\)\allowbreak{}, and \(\zeta _{N}=\zeta _{\ast}N^{-2}\)\allowbreak{}. Apply parts (A), (D), and (E) of \hyperref[app:fact10]{Appendix~J} with its parameters

\begin{equation*}
\fitmath[0pt]{N=n_{o}, R=R_{N}, \Theta =1, \delta =\Delta _{N}, \zeta =\zeta _{N},}
\end{equation*}
and the one given U on the whole chart. In particular \(\kappa \ge \kappa _{0}\)\allowbreak{} and \(\delta \le 1\)\allowbreak{}, as required. Denote by \(E_{N}\)\allowbreak{} its compact set \(G_{\zeta}\)\allowbreak{}, not the optional further finite-Diophantine intersection. Then \(|\Omega\setminus E_N|\le\zeta_N\).

Appendix~\ref{app:fact10} enumerates the coordinate sets for
all the sign cells in \((\omega,\theta)\), including their
equality faces, and all nested pairs of base rectangles in
\(Q_c=K_{n_o}\times[c-n_o,c+n_o]\), \(|c|\le R_N+n_o\).
Every set retains the regular radial tails. The constants in the
covering estimate are

\begin{equation*}
\fitmath[50pt]{\begin{gathered}
T_{R}=2\pi  R_{N}+2+2B n_{o}, S_{R}=T_{R}+1,\\
Q_{R}=B n_{o}+S_{R}, \Lambda _{R}=2(2B n_{o}+S_{R}),\\
h_{N}=\Delta _{N}/(2\Lambda _{R}).
\end{gathered}}
\tag{11}
\end{equation*}
Consider a site \(z=(k,\ell,n_{\rm rad})\) in Step~3 with
\(|\ell|+n_{\rm rad}\le R_N\). Take \(k_0=k\) and \(c=\ell\) and
translate the time indices by \(-k_0\). The inner rectangle is
contained in the cube of radius \(N\), the outer one in \(Q_c\)
of radius \(n_o\). They remain nested and \(|c|\le R_N\).
By (7) of Appendix~\ref{app:fact10} the shift becomes
\(\theta+\omega\cdot k_0\), preserving the domains, the multiplication
matrix and the singular pattern under this identification. By (14)
there the new shift lies in \([-T_R,T_R]\). The angular indices
are unchanged.

Part (D) therefore bounds the number of these \(L^{2}\)\allowbreak{}-bad canonical sites for any fixed low-radius spatial label in any translated time window q+\(K_{L}\)\allowbreak{} by \(K_{\mathrm{hyb}}\)\allowbreak{}, on \(E_{N}\)\allowbreak{}, provided

\begin{equation*}
\fitmath[50pt]{\min _{0<|v|_{\infty}\le 2(L+n_{o})}|\omega .v|>h_{N}.}
\tag{12}
\end{equation*}
This counts the larger union of all nearby nested witnesses, so it also counts the specified canonical witnesses of every parent, without a union bound over parents, windows, or shifts.

For explicit uniform constants put

\begin{equation*}
\fitmath[0pt]{\begin{gathered}
c_{A}=2\pi +2+4B, c_{P}=1+(16/\pi ^{2})c_{A}^{2},\\
c_{S}=2\pi +3+2B, c_{Q}=B+c_{S}, c_{\Lambda}=2(2B+c_{S}),\\
C_{\mathrm{cnt}}=(131072\cdot 175616/\pi ^{2})c_{P}^{3} c_{S} c_{\Lambda}(c_{Q}^{2}+2)\\
(b-a)/\kappa _{0}.
\end{gathered}}
\end{equation*}
Equation (16) of \hyperref[app:fact10]{Appendix~J} gives

\begin{equation*}
\fitmath[0pt]{\begin{gathered}
K_{N}:=\max (1,K_{\mathrm{hyb}})\\
\le 1+C_{\mathrm{cnt}}(n_{o}+1)^{22}(R_{N}+n_{o}+1)^{11} \zeta _{N}^{-1}.
\end{gathered}}
\end{equation*}
Since \(R_{N}\le C_{\ast}\gamma ^{-12}N^{184}\)\allowbreak{}, \(n_{o}+1\le 3N\)\allowbreak{}, and \(R_{N}+n_{o}+1\le (C_{\ast}+3)\gamma ^{-12}N^{184}\)\allowbreak{}, this proves

\begin{equation*}
\fitmath[50pt]{\begin{gathered}
K_{N}\le C_{K} \gamma ^{-132}\zeta _{\ast}^{-1}N^{2048},\\
C_{K}=1+C_{\mathrm{cnt}} 3^{22}(C_{\ast}+3)^{11}.
\end{gathered}}
\tag{13}
\end{equation*}
The exponent 2048 is 22+11*184+2. The inverse threshold \(\Delta _{N}\)\allowbreak{}, the large time radius L, and the induction exponent \(\chi\)\allowbreak{} have introduced no extra power into (13).

\subsubsection*{6. Verification of (H3) by the chain estimate}
From the \(\eta _{\Gamma}\)\allowbreak{} inequality defining \(G_{\gamma}\)\allowbreak{} in \hyperref[app:fact11]{Appendix~K}, by taking the integer affine label \(a=0\)\allowbreak{} and \(\Gamma =\max (2,|v|_{\infty})\)\allowbreak{}, every \(\omega\)\allowbreak{} in \(G_{\gamma}\)\allowbreak{} satisfies

\begin{equation*}
\fitmath[50pt]{\begin{gathered}
|\omega .v|\ge \gamma _{d} |v|_{\infty}^{-6},\\
\gamma _{d}=\gamma /64, v \in  \mathbb Z^{2} \setminus  \{0\}.
\end{gathered}}
\tag{14}
\end{equation*}
For any parent in \(A(M)\)\allowbreak{} with \(M\le N^{\chi}\)\allowbreak{}, its singular time indices lie in a translate of \(K_{L}\)\allowbreak{} with the integer \(L=N^{\chi}\)\allowbreak{}. Its outer regular rectangle can be much larger; it does not enter this time-window count. Since \(L+n_{o}\le 3N^{\chi}\)\allowbreak{} and \(\Lambda _{R}\ge 8BN\)\allowbreak{}, (11) and (14) imply

\begin{equation*}
\fitmath[0pt]{\begin{gathered}
h_{N}\le N^{-\tau -1}/(16B),\\
\min _{0<|v|_{\infty}\le 2(L+n_{o})}|\omega .v|\\
\ge \gamma _{d} 6^{-6}N^{-6\chi}.
\end{gathered}}
\end{equation*}
As \(\tau =6\chi +1\)\allowbreak{}, the sufficient condition

\begin{equation*}
\fitmath[50pt]{N_{b}^{2}>6^{6}/(16B \gamma _{d})}
\tag{15}
\end{equation*}
makes (12) strict at every \(N\ge N_{b}\)\allowbreak{}. No additional Diophantine measure loss is charged at each integer scale.

Assume the implication (D) is proved at N. On \(G_{N}\)\allowbreak{}, its frequency requirements \(G_{N-1}\)\allowbreak{} and the new \(E_{N}\)\allowbreak{} both hold. The contrapositive of (7) puts all BB-bad sites with \(|\ell |+n<R_{N}\)\allowbreak{} into the set counted in (13). A BB-bad site is always one of the true singular sites \(S_{A}\)\allowbreak{}, including at higher radius. The alternative diagonal-good criterion can only remove sites from this bad set.

Partition the finite BB-bad set by joining two distinct sites whenever their base maximum-norm distance is strictly less than \(N^{2}\)\allowbreak{}. Distinct components have distance at least \(N^{2}\)\allowbreak{}. Two sites of the same component can be joined by a simple path. Lifting by the unique radial label gives distinct true disk singular sites whose time and angular steps are \(\le N^{2}\)\allowbreak{}. For each spatial label of radius \(<R_{N}\)\allowbreak{}, their multiplicity is at most \(K_{N}\)\allowbreak{} by (13). The exact hypotheses (S5)--(S6) of \hyperref[app:fact11]{Appendix~K} are therefore satisfied with \(\Gamma =N^{2}\)\allowbreak{} and singular threshold 1. Its length bound gives at most \(C_{\ast} \gamma ^{-31} N^{468} K_{N}\)\allowbreak{} sites on the path. Multiplying by the maximum step \(N^{2}\)\allowbreak{} bounds the distance between its endpoints. Thus every component has diameter at most

\begin{equation*}
\fitmath[50pt]{\begin{gathered}
C_{d} \gamma ^{-163}\zeta _{\ast}^{-1}N^{2518},\\
C_{d}=C_{\ast} C_{K}.
\end{gathered}}
\tag{16}
\end{equation*}
The sufficient condition

\begin{equation*}
\fitmath[50pt]{N_{b}^{2}\ge C_{d} \gamma ^{-163}\zeta _{\ast}^{-1}}
\tag{17}
\end{equation*}
makes this \(\le N^{2520}=N^{C_{1}}\)\allowbreak{}. This proves (H3) for all parents in \(A(N^{\chi})\)\allowbreak{}, provided only the already-established implication at N. There is no claim of a Hamiltonian path in a component: a simple path between the two chosen endpoints suffices to bound its diameter.

\subsubsection*{7. Choice of \(N_b\) and the effect of rounding}
The exponent slack relevant to (6) and (10) is

\begin{equation*}
\fitmath[0pt]{\begin{gathered}
p-\tau '-\delta \cdot s_{0}=3/2>0,\\
\tau '-2\tau +\delta \cdot s_{0}=\tau +25/2>0.
\end{gathered}}
\end{equation*}
All constants in sections 1--6 are fixed before choosing \(N_{b}\)\allowbreak{}. Choose an integer \(N_{b}\ge \max (2,N_{BB})\)\allowbreak{} satisfying the following finite list:

\begin{equation*}
\fitmath[50pt]{\begin{gathered}
H_{\ast} N_{b}^{-\delta \cdot s_{0}}\le 1/4,\\
B_{\mathrm{buf}} N_{b}^{-(p-\tau '-\delta \cdot s_{0})}\le 1/4,\\
N_{b}^{\tau '-2\tau +\delta \cdot s_{0}}\ge (8/3)C_{\mathrm{base}},\\
N_{b}^{2}\ge C_{d} \gamma ^{-163}\zeta _{\ast}^{-1},\\
N_{b}^{2}>6^{6}/(16B \gamma _{d}),\\
(1+1/N_{b})^{[\chi \cdot (\tau '+\delta \cdot S_{\mathrm{out}})]}\le 6/5.
\end{gathered}}
\tag{18}
\end{equation*}
Each condition is eventually true as \(N_{b}\)\allowbreak{} tends to \(\infty\)\allowbreak{}. The last one uses the fixed finite upper index \(S_{\mathrm{out}}\)\allowbreak{}; it is not a bound uniform over all \(t\ge s_{0}\)\allowbreak{}. For example it is enough to impose

\begin{equation*}
\fitmath[0pt]{N_{b}\ge \chi \cdot (\tau '+\delta \cdot S_{\mathrm{out}})/\log (6/5),}
\end{equation*}
since \(\log (1+x)\le x\)\allowbreak{} for \(x\ge 0\)\allowbreak{}. The numerical size of this base is not being optimized. A finite \(N_{\ast}\)\allowbreak{} can be chosen so that (18) holds for every integer \(N_{b}\ge N_{\ast}\)\allowbreak{}.

Only after this choice do we require \(\epsilon _{0}\le N_{b}^{-\chi \cdot \tau}/4\)\allowbreak{}. All estimates used to choose \(N_{b}\)\allowbreak{} were computed with \(\epsilon _{0}\le 1/2\)\allowbreak{}, so this order has no circular dependence on the actual low norm.

For every integer \(M>M_{b}=N_{b}^{\chi}\)\allowbreak{} put

\begin{equation*}
\fitmath[0pt]{N=\lceil M^{1/\chi} \rceil, N'=N^{\chi}.}
\end{equation*}
Then \(N\ge N_{b}+1\)\allowbreak{} and \(N'\le (M^{1/\chi}+1)^{\chi}\)\allowbreak{}. Hence

\begin{equation*}
\fitmath[50pt]{\begin{gathered}
1\le N'/M\le (1+M^{-1/\chi})^{\chi}\le (1+1/N_{b})^{\chi},\\
(N'/M)^{\tau '+\delta \cdot t}\le 6/5, s_{0}\le t\le S_{\mathrm{out}}.
\end{gathered}}
\tag{19}
\end{equation*}
The inequalities also cover M equal to a perfect \(\chi\)\allowbreak{}-th power, when the ratio is exactly one. Furthermore \(N<M\)\allowbreak{}: because \(\chi \ge 2\)\allowbreak{} and \(M\ge 3\)\allowbreak{}, \(M^{1/\chi}\le \sqrt{M}\le M-1\)\allowbreak{}, the latter following by squaring \((M-1)^{2}\ge M\)\allowbreak{} for \(M\ge 3\)\allowbreak{}; taking the ceiling preserves \(N\le M-1\)\allowbreak{}. Thus the canonical child scale is an earlier integer in the induction.

\subsubsection*{8. Induction on the integer scale}
Define \(P(M)\)\allowbreak{} to mean the complete implication (D), simultaneously for every \(\theta\)\allowbreak{}, parent A in \(A(M)\)\allowbreak{}, and t in [\(s_{0}\)\allowbreak{},\(s_{1}\)\allowbreak{}], on \(G_{M-1}\)\allowbreak{}. Section 4 proves \(P(M)\)\allowbreak{} for every integer in [\(N_{b}\)\allowbreak{},\(M_{b}\)\allowbreak{}], in fact on all \(\Omega\)\allowbreak{}. This is the entire base band, not one base scale.

Let \(M>M_{b}\)\allowbreak{} and suppose \(P(q)\)\allowbreak{} holds for all integers \(N_{b}\le q<M\)\allowbreak{}. Fix \(\omega\)\allowbreak{} in \(G_{M-1}\)\allowbreak{}, \(\theta\)\allowbreak{} in \(\mathbb R\), and A in \(A(M)\)\allowbreak{} with \(\| H_{A}^{-1}\| <M^{\tau}\)\allowbreak{}. Choose N,N' as in section 7. We have \(N_{b}\le N<M\)\allowbreak{}. Consequently

\begin{equation*}
\fitmath[50pt]{G_{M-1} \subset  G_{N} \subset  G_{N-1}.}
\tag{20}
\end{equation*}
The induction hypothesis \(P(N)\)\allowbreak{} applies to every canonical child of every parent at this \(\omega\)\allowbreak{}, because it requires only \(G_{N-1}\)\allowbreak{}. The additional exclusion \(E_{N}\)\allowbreak{} is available because \(N\le M-1\)\allowbreak{}. Sections 3, 5, and 6 therefore prove H3 for the actual bad set of \(F_{A}\)\allowbreak{}. The containment A in \(A(N^{\chi})\)\allowbreak{} needed there follows from \(M\le N^{\chi}\)\allowbreak{}. No assertion at M has been used to prove its own local invertibility hypothesis.

The other finite-matrix hypotheses of \hyperref[app:fact08]{Appendix~H} are now checked as follows:

\begin{itemize}[leftmargin=*]
\item \(H^{1}\)\allowbreak{} is (5), with the already fixed \(\Upsilon =H_{\ast}\)\allowbreak{}.
\item \(H^{2}\)\allowbreak{} follows from the actual corner identity (2):    \(\| F_{A}^{-1}\| \le \| H_{A}^{-1}\| <M^{\tau}\le (N')^{\tau}\)\allowbreak{}.
\item The finite singular lattice has diameter \(\le 2M\le 2N'\le 4N'\)\allowbreak{}.
\item Its local-good criterion is exactly that used in sections 3 and 6.
\item H3 has just been proved at the smaller scale N.
\end{itemize}
The theorem is applied at the exact pair N and \(N'=N^{\chi}\)\allowbreak{}, not at the rounded target M. It gives, for all t in [\(s_{0}\)\allowbreak{},\(s_{1}\)\allowbreak{}],

\begin{equation*}
\fitmath[50pt]{\begin{gathered}
D_{t}(F_{A}^{-1})\\
\le (1/4)(N')^{\tau '}[(N')^{\delta \cdot t}+D_{t}(W_{A}^{\mathrm{circ}})]\\
\le (1/4)(N')^{\tau '+\delta \cdot t}\\
[1+H_{\ast}(N')^{-\delta \cdot t}]\\
\le (1/4)\cdot (6/5)\cdot (5/4) M^{\tau '+\delta \cdot t}\\
=(3/8)M^{\tau '+\delta \cdot t}.
\end{gathered}}
\tag{21}
\end{equation*}
Here the factor 6/5 is (19), and the factor 5/4 uses the first condition in (18), since \(N'\ge N_{b}\)\allowbreak{} and \(t\ge s_{0}\)\allowbreak{}. This proves \(P(M)\)\allowbreak{}. Strong induction establishes \(P(M)\)\allowbreak{} for every integer \(M\ge N_{b}\)\allowbreak{}.

At each such \(N\), Step~3 applies on \(G_{N-1}\) without a size
restriction on the larger rectangle. This gives (E). Intersecting
with \(E_N\), we obtain (F) and (H3) on \(G_N\) for every restriction
in \(A(N^\chi)\) by Steps~5--6.

\subsubsection*{9. Estimates at higher orders}
The strong induction used the BB conclusion only for \(t\le s_{1}\)\allowbreak{}. Its application in section 8 was, from the outset, made with the fixed upper regularity index \(S_{\ast}=S_{\mathrm{out}}\)\allowbreak{}. \(H^{1}\)\allowbreak{} and every local-good certificate remain conditions only through \(s_{1}\)\allowbreak{}, as specified in the finite-matrix theorem. Thus at each integer \(M>M_{b}\)\allowbreak{} the very same application also gives, for \(s_{0}\le t\le S_{\mathrm{out}}\)\allowbreak{},

\begin{equation*}
\fitmath[0pt]{\begin{gathered}
D_{t}(F_{A}^{-1})\\
\le (1/4)(N')^{\tau '}[(N')^{\delta \cdot t}+D_{t}(W_{A}^{\mathrm{circ}})].
\end{gathered}}
\end{equation*}
Do not absorb this high interaction norm into \(H_{\ast}\)\allowbreak{}. Instead use (19) on its first term, and also \((N'/M)^{\tau '}\le 6/5\)\allowbreak{} on its second. This gives exactly (G). No previous-scale high inverse beyond \(s_{1}\)\allowbreak{} was used, and the finite high norm of \(W_{A}\)\allowbreak{} is a term in the estimate, not a uniform \(H^{1}\)\allowbreak{} hypothesis. The coefficient cap in the recursive argument is still only \(\epsilon _{S_{\mathrm{mom}}}\le E\)\allowbreak{}.

For (H), fix a parameter where \(e_{u}=|T(\omega)|_{u}\)\allowbreak{} is finite, and write \(e_{0}=|T(\omega)|_{0}\le 1/2\)\allowbreak{}. Compression does not increase these norms. The regular inverse and single-high-factor Schur bound used in section 2, now at this u, gives

\begin{equation*}
\fitmath[0pt]{\begin{gathered}
|W_{A}|_{u}\le e_{u}+3^{\max (u-1,0)}\\
[2e_{u} e_{0}/(1-e_{0})+e_{0}^{2}(1+e_{u} \Phi _{u}(e_{0}))].
\end{gathered}}
\end{equation*}
Since \(e_{u}\ge e_{0}\)\allowbreak{}, one has \(e_{0}^{2}\le e_{0} e_{u}\)\allowbreak{}, and hence the right side is at most

\begin{equation*}
\fitmath[0pt]{\begin{gathered}
e_{u}\{1+3^{\max (u-1,0)} [2e_{0}/(1-e_{0})+e_{0}+e_{0}^{2} \Phi _{u}(e_{0})]\}\\
\le e_{u}\{1+3^{\max (u-1,0)}[3+\Phi _{u}(1/2)]\}=C_{u} e_{u}.
\end{gathered}}
\end{equation*}
If \(e_{u}=0\)\allowbreak{} both sides vanish, so no division by a zero norm was used. Apply the bridge (3) with \(u=t+r\)\allowbreak{} and remove diagonal entries. This proves (H), retaining a single high coefficient factor and constants independent of M, the ambient, \(\theta\)\allowbreak{}, and the actual high norm.

For the finite base band, the path estimate preceding (9) can be applied at any real \(u=t+r\le S_{\mathrm{out}}+r\)\allowbreak{} for which the pointwise moment \(e_{u}(\omega)\)\allowbreak{} is finite; it does not require that moment to be \(\le E\)\allowbreak{}. It gives the more precise bound

\begin{equation*}
\fitmath[0pt]{D_{t}(F_{A}^{-1})\le C_{br}[(4/3)M^{\tau} +(16/9)M^{2\tau}e_{t+r}(\omega)\Phi _{t+r}(1/3)].}
\end{equation*}
Because \(\tau '>2\tau\)\allowbreak{} and \(M\ge 1\)\allowbreak{}, this is at most \(C_{\mathrm{out}} M^{\tau '}\)\allowbreak{}[\(M^{\delta \cdot t}+e_{t+r}(\omega)\)\allowbreak{}] with \(C_{\mathrm{out}}\)\allowbreak{} as in the statement. For \(M>M_{b}\)\allowbreak{}, combine (G) and (H); the same \(C_{\mathrm{out}}\)\allowbreak{} dominates both coefficients, since \(C_{u}\)\allowbreak{} and \(\Phi _{u}\)\allowbreak{} are nondecreasing in u. This proves (I) at every integer \(M\ge N_{b}\)\allowbreak{}, with exactly the coefficient index t+r and no extra high norm in the assumptions of the induction.

\subsubsection*{10. Summation over scales}
Each \(E_{N}\)\allowbreak{} is compact by the fixed-template construction; \(G_{\gamma}\)\allowbreak{} is closed. Thus every \(G_{m}\)\allowbreak{} and their common intersection in the compact \(\Omega\)\allowbreak{} are compact. Subadditivity gives

\begin{equation*}
\fitmath[0pt]{\begin{gathered}
|\Omega  \setminus  G_{\infty}|\\
\le C_{\ast} \gamma +\zeta _{\ast} \sum _{N=N_{b}}^{\infty} N^{-2}.
\end{gathered}}
\end{equation*}
Since $x^{-2}$ decreases,
$\sum_{N=N_b}^\infty N^{-2}\le\int_{N_b-1}^\infty x^{-2}\dd x
=1/(N_b-1)$. This pays for every integer scale.

On $G_\infty$ we may apply $P(Q_j)$ to any sequence of integers
$Q_j\ge N_b$, in particular when $Q_{j+1}=Q_j^2$. The power in
(21) remains $Q_j^{\tau'+\delta t}$. Rounding the auxiliary scale
inside the proof costs only the margin in (19).
The gap $\|H_A^{-1}\|<Q_j^\tau$ is still an independent hypothesis
at the current scale, as are the high moment bound and the small
low norm on the base interval. Here the sets $E_N$ all use the same
$U$. Appendix~\ref{app:fact02} gives the corresponding argument
when the potential changes.

\section{Radial spectral flow and interval covers}\label{app:fact13}
We estimate the measure of the frequencies at which the spectrum
meets a short interval. After division by the square of the radial
parameter, the quadratic forms decrease along each ray. The
min--max principle permits us to follow the eigenvalues in increasing
order, including at a multiple eigenvalue.

\phantomsection\addcontentsline{toc}{subsection}{Statement}
Let \(d\) be a positive integer and \(N\) a nonnegative integer.
Write \(D=\{x\in\mathbb R^2:|x|<1\}\) and equip
\(\mathbb T^d=(\mathbb R/(2\pi\mathbb Z))^d\) with normalized Haar measure.
All \(L^2\) spaces in this statement are complex Hilbert spaces.
Let \(L\) be the nonnegative Dirichlet Laplacian on \(L^2(D)\),
defined by the quadratic form \(\int_D|\nabla v|^2\) on \(H_0^1(D)\).
Thus
\[
 D(L)=\{v\in H_0^1(D):-\Delta v\in L^2(D)
                \text{ in the distributional sense}\}.
\]
Fix \(\omega_{\mathrm{bar}}\in\mathbb R^d\) and write

\begin{equation*}
\fitmath[0pt]{\begin{gathered}
I_{N}=\{k \in  \mathbb Z^{d}: |k|_{\infty} \le  N\}, r_{N}=(2N+1)^{d},\\
a_{k}=\omega _{\mathrm{bar}} \cdot  k, K_{\ast} = \max _{k \in  I_{N}} a_{k}^{2}.
\end{gathered}}
\end{equation*}
Let \(\Pi_N\) denote the orthogonal projection in the time
variables onto the modes \(\exp(ik\cdot\phi)\), \(k\in I_N\). Put

\begin{equation*}
\fitmath[0pt]{\begin{gathered}
\mathcal{H}_{N}=\Pi _{N} L^{2}(\mathbb T^{d} \times  D),\\
V_{N}=\{\sum _{k \in  I_{N}} \exp (i k \cdot  \phi) v_{k}(x): v_{k} \in  H_{0}^{1}(D)\},\\
D_{N}=\{\sum _{k \in  I_{N}} \exp (i k \cdot  \phi) v_{k}(x): v_{k} \in  D(L)\},\\
p[v]=\sum _{k \in  I_{N}} (\| \nabla  v_{k}\| _{2}^{2}+\| v_{k}\| _{2}^{2}).
\end{gathered}}
\end{equation*}
Let \(U:[1,2]\to L^\infty(\mathbb T^d\times D;\mathbb R)\)
be Lipschitz. Write \(M=\sup_\rho\|U(\rho)\|_\infty\), and let
\(M_1\) be an upper bound for the Lipschitz seminorm. Suppose

\begin{equation*}
\fitmath[0pt]{\eta =6 M M_{1} < 1, c=(1-\eta)/4.}
\end{equation*}
For \(\rho\)\allowbreak{} in [1,2], multiplication by \(U(\rho)^{2}\)\allowbreak{} is denoted \(M_{U(\rho)^{2}}\)\allowbreak{}. On \(D_{N}\)\allowbreak{} define

\begin{equation*}
\fitmath[0pt]{\begin{gathered}
H_{N}(\rho)=\Pi _{N}[(\rho  \omega _{\mathrm{bar}} \cdot  \partial _{\phi})^{2}+L+1 +3 M_{U(\rho)^{2}}]\Pi _{N},\\
A_{N}(\rho)=\rho ^{-2} H_{N}(\rho).
\end{gathered}}
\end{equation*}
Here \(\Pi _{N}\)\allowbreak{} restricts only the time Fourier index: every spatial mode is retained. The following assertions hold.

1. \(A_{N}(\rho)\)\allowbreak{} and \(H_{N}(\rho)\)\allowbreak{} are self-adjoint, bounded below, and have compact resolvent, with common operator domain \(D_{N}\)\allowbreak{}. The forms of \(A_{N}(\rho)\)\allowbreak{} are closed on the common form domain \(V_{N}\)\allowbreak{} and are given by

\begin{equation*}
\fitmath[0pt]{\begin{gathered}
q_{\rho}[v]=\rho ^{-2}(p[v]+3\| U(\rho)v\| _{2}^{2})\\
-\sum _{k \in  I_{N}} a_{k}^{2} \| v_{k}\| _{2}^{2}.
\end{gathered}}
\end{equation*}
For \(1\le \rho _{1}<\rho _{2}\le 2\)\allowbreak{} they satisfy

\begin{equation*}
\fitmath[0pt]{q_{\rho _{2}}[v] \le  q_{\rho _{1}}[v] - c(\rho _{2}-\rho _{1})\| v\| _{2}^{2}.}
\end{equation*}
If \(U\) is \(C^1\) with values in \(L^\infty\), one may take
\(M_1=\sup_\rho\|\partial_\rho U(\rho)\|_\infty\).
Then \(\partial_\rho q_\rho[v]\le-c\|v\|_2^2\), with one-sided
derivatives at the endpoints.

2. The eigenvalues of \(A_{N}(\rho)\)\allowbreak{}, listed in nondecreasing order with every multiplicity, are \(\lambda _{1}(\rho)\le \lambda _{2}(\rho)\le\)\allowbreak{}... tending to +\(\infty\)\allowbreak{}. Each ordered eigenvalue is Lipschitz on [1,2], and

\begin{equation*}
\fitmath[0pt]{\begin{gathered}
\lambda _{j}(\rho _{2}) \le  \lambda _{j}(\rho _{1})-c(\rho _{2}-\rho _{1})\\
(j\ge 1, 1\le \rho _{1}<\rho _{2}\le 2).
\end{gathered}}
\end{equation*}
The eigenvalues of \(H_{N}(\rho)\)\allowbreak{} in the same order are \(\rho ^{2} \lambda _{j}(\rho)\)\allowbreak{}. No differentiable labeling at a multiple eigenvalue is asserted or needed.

3. For \(R\in\mathbb R\) let

\begin{equation*}
\fitmath[0pt]{\begin{gathered}
Q(R)=\#\{(m,n) \in  \{1,2,\ldots\}^{2}: (\pi ^{2}/4)(m^{2}+n^{2})\le R\},\\
R_{+}=\max (R,0),\\
C_{N}(\delta)=\sum _{k \in  I_{N}} Q(4a_{k}^{2}+4\delta -1) (\delta >0).
\end{gathered}}
\end{equation*}
Then the number of indices j for which \(|\lambda _{j}(\rho)|\le \delta\)\allowbreak{} at some \(\rho\)\allowbreak{} in [1,2] is at most \(C_{N}(\delta)\)\allowbreak{}, and

\begin{equation*}
\fitmath[0pt]{\begin{gathered}
C_{N}(\delta) \le  \sum _{k \in  I_{N}}\\
\lfloor (2/\pi) \sqrt{(4a_{k}^{2}+4\delta -1)_{+}} \rfloor^{2}\\
\le  (4/\pi ^{2}) \sum _{k \in  I_{N}}(4a_{k}^{2}+4\delta -1)_{+}\\
\le  (16/\pi ^{2}) r_{N} (N^{2} \| \omega _{\mathrm{bar}}\| _{1}^{2}+\delta).
\end{gathered}}
\end{equation*}
In particular there is no dimension-of-\(\mathcal{H}_{N}\)\allowbreak{} factor. For k with \(a_{k}=0\)\allowbreak{}, the corresponding summand \(Q(4\delta -1)\)\allowbreak{} vanishes when \(0<\delta <(1+\pi ^{2}/2)/4\)\allowbreak{}; this includes the zero time mode \(k=0\)\allowbreak{}. This is a statement about the comparison count and does not assume that the potential preserves individual time modes.

4. Define \(\operatorname{dist}(0,\sigma(T))=\inf\{|z|:z\in\sigma(T)\}\), and put

\begin{equation*}
\fitmath[0pt]{\begin{gathered}
B_{A}(\delta)=\{\rho  \in  [1,2]:\operatorname{dist}(0,\sigma (A_{N}(\rho)))\le \delta\},\\
B_{H}(\delta)=\{\rho  \in  [1,2]:\operatorname{dist}(0,\sigma (H_{N}(\rho)))\le \delta\}.
\end{gathered}}
\end{equation*}
\(B_{A}(\delta)\)\allowbreak{} is a union of at most \(C_{N}(\delta)\)\allowbreak{} closed intervals, allowing singletons. Each interval has length at most \(8\delta/(1-\eta)\). \(B_{H}(\delta)\)\allowbreak{} is contained in that union. With \(|\cdot|\) denoting Lebesgue measure,

\begin{equation*}
\fitmath[0pt]{\begin{gathered}
|B_{H}(\delta)| \le  |B_{A}(\delta)|\\
\le  \min (1, 8\delta  C_{N}(\delta)/(1-\eta))\\
\le  \min (1, (128/\pi ^{2}) \delta  r_{N} (N^{2}\| \omega _{\mathrm{bar}}\| _{1}^{2}+\delta)/(1-\eta)).
\end{gathered}}
\end{equation*}
Outside \(B_{H}(\delta)\)\allowbreak{}, \(H_{N}(\rho)\)\allowbreak{} is invertible and its \(L^{2}\)\allowbreak{} operator inverse norm is at most \(\delta ^{-1}\)\allowbreak{}. Outside \(B_{A}(\delta)\)\allowbreak{} the stronger estimate \(\| H_{N}(\rho)^{-1}\| _{L^{2}\to L^{2}} \le \rho ^{-2} \delta ^{-1}\)\allowbreak{} holds. For \(N\ge 1\)\allowbreak{}, \(\delta =\gamma N^{-\tau}\)\allowbreak{}, \(0<\gamma \le 1\)\allowbreak{} and \(\tau \ge 0\)\allowbreak{}, the measure bound in particular gives

\begin{equation*}
\fitmath[0pt]{\begin{gathered}
|B_{H}(\gamma  N^{-\tau})|\\
\le  (128\cdot 3^{d}/\pi ^{2}) (\| \omega _{\mathrm{bar}}\| _{1}^{2}+1)\\
\gamma  N^{d+2-\tau}/(1-\eta).
\end{gathered}}
\end{equation*}
All statements retain the full Dirichlet disk spectrum and its angular multiplicities. Since the operators commute with complex conjugation, the same inverse bounds and spectral multiplicity counts hold on the real-valued subspace.

\subsection*{Proof}\phantomsection\addcontentsline{toc}{subsection}{Proof}
We use the compact-form min--max principle of Mugnolo and Nittka
\cite[Definition~2.1, Remark~2.2 and Lemma~2.10]{MN11compactminmax}.
Let \(a\) be a continuous symmetric sesquilinear form on a Hilbert space \(V\)
and \(j:V\to H\) a compact map with dense range. The ellipticity condition
requires some \(\omega\in\mathbb R\) and \(\mu>0\) with
\[
 a[v]-\omega\|jv\|_H^2\ge\mu\|v\|_V^2 .
\]
The associated self-adjoint operator has compact resolvent. The ordered
eigenvalues, counted with multiplicity, tend to \(+\infty\) in infinite
dimension and are given by
\[
 \lambda_l=\min_{\substack{E\subset V(a)\\\dim E=l}}
    \ \max_{v\in E\setminus\{0\}}\frac{a[v]}{\|jv\|_H^2},
 \qquad V(a)=\{v\in V:a(v,w)=0\text{ for all }w\in\ker j\}.
\]
Here \(j\) is an injective inclusion, so \(V(a)=V\).
We verify compactness and coercivity below.

\subsubsection*{Step 1. Compactness of the form embedding and the operator domains}

Let \(S=(-1,1)^{2}\)\allowbreak{}. Extension by zero is an isometry from \(H_{0}^{1}(D)\)\allowbreak{} into \(H_{0}^{1}(S)\)\allowbreak{} for both the \(L^{2}\)\allowbreak{} norm and the Dirichlet energy: extend the compactly supported smooth approximations that define \(H_{0}^{1}(D)\)\allowbreak{}. On S the normalized products

\begin{equation*}
\fitmath[0pt]{e_{mn}(x)=\sin (m \pi (x_{1}+1)/2) \sin (n \pi (x_{2}+1)/2), m,n\ge 1,}
\end{equation*}
are an orthonormal \(L^{2}\)\allowbreak{} basis. Their Dirichlet eigenvalues are \(b_{mn}=(\pi ^{2}/4)(m^{2}+n^{2})\)\allowbreak{}, as follows by differentiating each sine twice. The one-dimensional sine expansion in each coordinate and Parseval's identity give, for w in \(H_{0}^{1}(S)\)\allowbreak{},

\begin{equation*}
\fitmath[0pt]{\begin{gathered}
\| w\| _{2}^{2}=\sum _{m,n}|(w,e_{mn})|^{2},\\
\| \nabla  w\| _{2}^{2}=\sum _{m,n} b_{mn}|(w,e_{mn})|^{2}.
\end{gathered}}
\end{equation*}
The energy identity holds first for finite sine sums. The one-dimensional
\(H_0^1\) sine expansion and tensor products extend it to \(H_0^1(S)\).
For every \(R>0\), the part with \(b_{mn}>R\) has squared \(L^2\) norm
at most \(R^{-1}\|\nabla w\|_2^2\). The part with \(b_{mn}\le R\)
is finite dimensional. By finite-dimensional subsequence extraction
and the uniform tail bound, every bounded sequence in \(H_0^1(S)\)
has a subsequence converging in \(L^2(S)\). Restriction gives the compact
inclusion \(H_0^1(D)\hookrightarrow L^2(D)\).
Taking finitely many time Fourier modes gives the compact embedding
\(V_N\hookrightarrow\mathcal H_N\).
The norm \(p[v]^{1/2}\) makes \(V_N\) a Hilbert space, and the inclusion
has dense range.

Let \(P\) denote the direct sum of \(L+1\) over the time modes,
\(K\) the bounded operator \((Kv)_k=a_k^2v_k\), and
\(W_\rho=3\Pi_NM_{U(\rho)^2}\Pi_N\) on \(\mathcal H_N\).
Then \(W_\rho\) is bounded, self-adjoint and nonnegative, with
\(\|W_\rho\|\le3M^2\), since

\begin{equation*}
\fitmath[0pt]{(W_{\rho} v,v)=3 \int _{\mathbb T^{d} \times  D} U(\rho)^{2} |v|^{2}.}
\end{equation*}
The form \(q_{\rho}\)\allowbreak{} in the statement is symmetric and continuous on \(V_{N}\)\allowbreak{}. For all \(\rho\)\allowbreak{} in [1,2],

\begin{equation*}
\fitmath[0pt]{q_{\rho}[v]+(K_{\ast}+1)\| v\| _{2}^{2} \ge  (1/4)p[v]+\| v\| _{2}^{2}.}
\end{equation*}
It is also bounded above by a constant times p[v] after the same shift. Hence the shifted form norm is equivalent to the complete \(V_{N}\)\allowbreak{} norm; \(q_{\rho}\)\allowbreak{} is closed and lower bounded. It satisfies the cited j-ellipticity condition with j the inclusion, \(\omega =-(K_{\ast}+1)\)\allowbreak{} and \(\mu =1/4\)\allowbreak{}. The cited lemma gives a self-adjoint compact-resolvent operator with the min-max eigenvalue characterization.

For clarity its operator domain is exactly \(D_{N}\)\allowbreak{}, independently of \(\rho\)\allowbreak{}. The operator P associated with p has domain \(D_{N}\)\allowbreak{}, by the weak definition of L in the statement applied to each coefficient. If v is in the operator domain of \(q_{\rho}\)\allowbreak{}, there is f in \(\mathcal{H}_{N}\)\allowbreak{} such that

\begin{equation*}
\fitmath[0pt]{\rho ^{-2} p(v,w)+(\rho ^{-2}W_{\rho} v-Kv,w)=(f,w) \text{ for } \text{ all } w \in  V_{N}.}
\end{equation*}
The bounded last term can be moved to the right, so \(p(v,w)\)\allowbreak{} is represented by an \(L^{2}\)\allowbreak{} vector. Thus v is in \(D_{N}\)\allowbreak{}. The converse follows by inserting v in \(D_{N}\)\allowbreak{} into this identity. The operator is therefore \(A_{N}(\rho)=\rho ^{-2}(P+W_{\rho})-K\)\allowbreak{}. Multiplication by the positive scalar \(\rho ^{2}\)\allowbreak{} gives \(H_{N}(\rho)=P+W_{\rho}-\rho ^{2}\)\allowbreak{} K on the same domain, with the same compactness and self-adjointness properties. No spatial projection has been introduced.

\subsubsection*{Step 2. Strict decrease of the forms}

For \(1\le s<t\le2\) and \(v\in V_N\), subtract the two forms,
keeping the nonnegative potential at \(s\) in the negative term.
We obtain

\begin{equation*}
\fitmath[0pt]{\begin{gathered}
q_{t}[v]-q_{s}[v]\\
=(t^{-2}-s^{-2})(p[v]+3\| U(s)v\| _{2}^{2})\\
+3t^{-2} \int  (U(t)^{2}-U(s)^{2})|v|^{2}\\
\le  -(t-s)(s+t)/(s^{2} t^{2}) p[v]\\
+6MM_{1} t^{-2}(t-s)\| v\| _{2}^{2}.
\end{gathered}}
\end{equation*}
We have \(\|U(t)^2-U(s)^2\|_\infty\le2MM_1(t-s)\).
Since \(p[v]\ge\|v\|_2^2\), \((s+t)/s^2\ge2/s\ge1\), and
\(t^2\le4\), the preceding expression is at most

\begin{equation*}
\fitmath[0pt]{\begin{gathered}
-(t-s)t^{-2}((s+t)/s^{2}-\eta)\| v\| _{2}^{2}\\
\le  -(t-s)(1-\eta)\| v\| _{2}^{2}/4.
\end{gathered}}
\end{equation*}
This proves the common-form inequality even when the \(L^{\infty}\)\allowbreak{}-valued map has no derivative. If U is \(C^{1}\)\allowbreak{} in that norm, the Banach-valued fundamental theorem of calculus makes \(M_1=\sup_\rho\|\partial_\rho U\|_\infty\) a Lipschitz bound. Direct differentiation, justified by norm-\(C^{1}\)\allowbreak{} multiplication in \(L^{\infty}\)\allowbreak{}, gives

\begin{equation*}
\fitmath[0pt]{\begin{gathered}
\partial _{\rho} q_{\rho}[v]\\
=-2\rho ^{-3}p[v]-6\rho ^{-3}\| U(\rho)v\| _{2}^{2}\\
+6\rho ^{-2} \int  U(\rho) \partial _{\rho} U(\rho)|v|^{2}\\
\le  \rho ^{-3}(-2+\rho  \eta)\| v\| _{2}^{2}\\
\le  -2(1-\eta)\rho ^{-3}\| v\| _{2}^{2}\\
\le  -(1-\eta)\| v\| _{2}^{2}/4.
\end{gathered}}
\end{equation*}
\subsubsection*{Step 3. Continuity of the ordered eigenvalues}

The min-max formula from Step 1 reads

\begin{equation*}
\fitmath[0pt]{\begin{gathered}
\lambda _{j}(\rho)=\min _{E \subset  V_{N}, \dim  E=j}\\
\max _{v \in  E, \| v\| _{2}=1} q_{\rho}[v].
\end{gathered}}
\end{equation*}
Insert the form inequality of Step 2 into this expression. Taking the maximum and then the minimum preserves it and yields \(\lambda _{j}(t)\le \lambda _{j}(s)-c(t-s)\)\allowbreak{}, including at eigenvalue crossings.

For continuity of the eigenvalues we first consider \(H_N\).
The difference \(H_N(t)-H_N(s)\) extends to the bounded operator
\(W_t-W_s-(t^2-s^2)K\), whose norm is at most

\begin{equation*}
\fitmath[0pt]{(6MM_{1}+4K_{\ast})|t-s|.}
\end{equation*}
Denote this bound by \(b\). Applying the min--max principle to
\(-bI\le H_N(t)-H_N(s)\le bI\), we obtain
\(|\xi_j(t)-\xi_j(s)|\le(6MM_1+4K_*)|t-s|\)
for the ordered eigenvalues \(\xi_j\) of \(H_N\).
Positive scalar multiplication preserves order and multiplicity,
so \(\lambda_j(\rho)=\rho^{-2}\xi_j(\rho)\). Each \(\xi_j\) is
bounded on \([1,2]\), and hence each \(\lambda_j\) is Lipschitz.

\subsubsection*{Step 4. Counting eigenvalues by comparison with a square}

Denote the ordered eigenvalues of L by \(\ell _{1}\le \ell _{2}\le\)\allowbreak{}..., with every multiplicity. Compactness proved in Step 1 and min-max applied to its Dirichlet form justify this enumeration. Zero extension sends each j-dimensional subspace of \(H_{0}^{1}(D)\)\allowbreak{} isometrically into \(H_{0}^{1}(S)\)\allowbreak{}, preserving the Rayleigh quotient. The min-max formula therefore gives \(\ell _{j} \ge b_{j}\)\allowbreak{}, where \(b_{j}\)\allowbreak{} is the ordered list of \(b_{mn}\)\allowbreak{} on S, with all repetitions. Consequently

\begin{equation*}
\fitmath[0pt]{\#\{j:\ell _{j}\le R\} \le  Q(R) \text{ for } \text{ every } \text{ real } R.}
\end{equation*}
This inequality also implies \(\ell _{1}\ge \pi ^{2}/2\)\allowbreak{}.

At \(\rho =2\)\allowbreak{} the nonnegative potential gives the form comparison

\begin{equation*}
\fitmath[0pt]{A_{N}(2) \ge  B_{N} := (1/4)P-K.}
\end{equation*}
Taking products of the time exponentials and the Dirichlet
eigenfunctions, we find the eigenvalues of \(B_N\) with their
multiplicities. They are \((\ell_j+1)/4-a_k^2\), \(k\in I_N\),
\(j\ge1\). Only finitely many are at most \(\delta\), and their
number is

\begin{equation*}
\fitmath[0pt]{\sum _{k \in  I_{N}} \#\{j:\ell _{j}\le 4a_{k}^{2}+4\delta -1\} \le  C_{N}(\delta).}
\end{equation*}
The endpoint form comparison and min-max show that the number of eigenvalues of \(A_{N}(2) \le \delta\)\allowbreak{} is no larger than this number. If \(|\lambda _{j}(\rho)|\le \delta\)\allowbreak{} at any \(\rho\)\allowbreak{} in [1,2], monotonicity gives \(\lambda _{j}(2)\le \lambda _{j}(\rho)\le \delta\)\allowbreak{}. Hence every index that ever enters the strip [-\(\delta\)\allowbreak{},\(\delta\)\allowbreak{}] belongs to this finite endpoint list.

For \(R>0\)\allowbreak{} each integer pair counted by \(Q(R)\)\allowbreak{} satisfies \(1\le m,n\le \lfloor (2/\pi)\sqrt{R} \rfloor\)\allowbreak{}, so \(Q(R)\le \lfloor (2/\pi)\sqrt{R} \rfloor^{2}\le (4/\pi ^{2})R\)\allowbreak{}. For \(R\le 0\)\allowbreak{} both the count and the corresponding \(R_{+}\)\allowbreak{} bound vanish. Sum this inequality and use

\begin{equation*}
\fitmath[0pt]{\begin{gathered}
(4a_{k}^{2}+4\delta -1)_{+} \le 4a_{k}^{2}+4\delta ,\\
|a_{k}|\le N\| \omega _{\mathrm{bar}}\| _{1}.
\end{gathered}}
\end{equation*}
This proves all the bounds on \(C_{N}(\delta)\)\allowbreak{}. The first square eigenvalue is \(\pi ^{2}\)\allowbreak{}/2, so \(Q(4\delta -1)=0\)\allowbreak{} when \(4\delta -1<\pi ^{2}/2\)\allowbreak{}. This addresses all \(a_{k}=0\)\allowbreak{}, including \(k=0\)\allowbreak{}, without claiming these modes are invariant for \(W_{\rho}\)\allowbreak{}. It is essential that the endpoint count is a spectral count, not the infinite dimension of \(\mathcal{H}_{N}\)\allowbreak{}.

\subsubsection*{Step 5. Interval covers and bounds for the inverse}

For each index in the finite endpoint list, put
\[
 J_j=\{\rho\in[1,2]:-\delta\le\lambda_j(\rho)\le\delta\}.
\]
Continuity and strict monotonicity make \(J_j\) empty, a singleton
or a closed interval. Indeed, every intermediate eigenvalue lies
between the two endpoint values. If \(s<t\) belong to \(J_j\), Step~3 gives
\(c(t-s)\le\lambda_j(s)-\lambda_j(t)\le2\delta\).
Thus the length is at most \(2\delta/c=8\delta/(1-\eta)\).
By the compact-resolvent spectral enumeration, \(B_A(\delta)\)
is exactly the union of the nonempty \(J_j\).
There are at most \(C_N(\delta)\) such intervals.
Summing their lengths and using the ambient interval length one
proves the first measure bound.

For fixed \(\rho\) we have \(\sigma(H_N(\rho))=\rho^2\sigma(A_N(\rho))\).
Since \(\rho\ge1\),
\[
 \operatorname{dist}(0,\sigma(H_N(\rho)))\le\delta
 \ \Longrightarrow\
 \operatorname{dist}(0,\sigma(A_N(\rho)))\le\delta/\rho^2\le\delta .
\]
Consequently \(B_H(\delta)\subseteq B_A(\delta)\).
We need no representation of \(B_H\) itself by the same monotone preimages.
The polynomial bound in Step~4 gives the stated constant \(128/\pi^2\).

For a self-adjoint operator with compact resolvent whose eigenvalues avoid
\([-\delta,\delta]\), expansion in the orthonormal eigenbasis gives
a bounded inverse on \(L^2\) of norm at most \(\delta^{-1}\),
with range in the operator domain.
Applying this to \(H_N\) proves the asserted bound outside \(B_H\).
Applying it to \(A_N\) and using \(H_N^{-1}=\rho^{-2}A_N^{-1}\)
gives the stronger bound outside \(B_A\).
For \(N\ge1\) the last measure estimate follows from
\[
 (2N+1)^d\le3^dN^d,\qquad
 N^2\|\omega_{\mathrm{bar}}\|_1^2+\gamma N^{-\tau}
 \le N^2(\|\omega_{\mathrm{bar}}\|_1^2+1).
\]

Finally, \(\Pi _{N}\)\allowbreak{} is invariant under complex conjugation because \(I_{N}=-I_{N}\)\allowbreak{}; the squared time derivative, L, and multiplication by real \(U^{2}\)\allowbreak{} commute with conjugation. Every finite-dimensional complex eigenspace is the complexification of its real fixed subspace (split a vector into its real and imaginary parts). The real dimension of that fixed subspace equals the complex dimension of the eigenspace. Its eigenvalues and multiplicities are therefore unchanged on the real Hilbert space, and the inverse preserves real data. This accounts for both time signs and all angular multiplicities without removing any spatial modes.

\section{Boundary cancellation and weighted radial sums}\label{app:fact14}
We estimate the matrix of multiplication by a function whose value
and normal derivative vanish on the boundary. These two conditions
allow us to use Green's identity twice. Interchanging the two
eigenfunctions then gives the smaller of the two spectral parameters
in the numerator.

\phantomsection\addcontentsline{toc}{subsection}{Statement}
Let \(D=\{x\in\mathbb R^2:|x|<1\}\) and let \(A=-\Delta_D\)
denote the Dirichlet Laplacian without the mass term in \(L^2(D)\).
Put \(I=\mathbb Z\times\mathbb N\), with \(\mathbb N=\{1,2,\ldots\}\).
For \(a=(\ell,n)\in I\), let \(\lambda_a=j_{|\ell|,n}\) be the \(n\)-th
positive zero of \(J_{|\ell|}\) and put \(\mu_a=(1+\lambda_a^2)^{1/2}\).
Choose the \(L^2\)-normalized eigenfunctions
\(e_a(r,\theta)=c_a J_{|\ell|}(\lambda_a r)\exp(i\ell\theta)\)
with \(c_a>0\). Both signs of \(\ell\) are retained.
Write \([z]=1+|z|\) for a scalar or Euclidean vector \(z\).

For an integer \(M\ge0\), suppose \(V\in C^{M+4}(\overline D;\mathbb C)\)
satisfies \(V=\partial_\nu V=0\) on the boundary.
Here \(\nu\) is the outward unit normal. The \(C^q\) norm is the maximum
of the suprema of all Cartesian derivatives of order at most \(q\).
Let \(V_{ab}=\int_D\overline{e_a}\,V e_b\). Define

\[
 K(x,y)=\min\left(1,\frac{\min(1+x^2,1+y^2)}{(x^2-y^2)^2}\right)
 \quad(x\ne y),\qquad K(x,x)=1.
\]

There is a constant \(C_{M}\)\allowbreak{} depending only on M and the fixed unit disk such that, for every \(a=(\ell ,n)\)\allowbreak{}, \(b=(\ell ',n')\)\allowbreak{},

\begin{equation*}
\fitmath[50pt]{|V_{ab}| \le  C_{M} \| V\| _{C^{M+4}} [\ell -\ell ']^{-M} K(\lambda _{a},\lambda _{b}).}
\tag{1}
\end{equation*}
For \(r\ge 0\)\allowbreak{}, \(0\le \beta <1\)\allowbreak{}, \(\sigma\in\mathbb R\) with \(|\sigma |+\beta <3\)\allowbreak{}, and an integer \(M>r+\beta +1\)\allowbreak{}, define, for a complex matrix \(T=(T_{ab})\)\allowbreak{},

\begin{equation*}
\fitmath[0pt]{\| T\| _{r,\beta ,\sigma}=\max (\sup _{a} \sum _{b} [\ell -\ell ']^{r} [n-n']^{\beta} (\mu _{a}/\mu _{b})^{\sigma} |T_{ab}|, \sup _{b} \sum _{a} [\ell -\ell ']^{r} [n-n']^{\beta} (\mu _{a}/\mu _{b})^{\sigma} |T_{ab}|).}
\end{equation*}
Then

\begin{equation*}
\fitmath[50pt]{\| (V_{ab})\| _{r,\beta ,\sigma} \le  C_{M,r,\beta ,\sigma} \| V\| _{C^{M+4}}.}
\tag{2}
\end{equation*}
Matrices with finite displayed norm form a unital Banach algebra
with submultiplicative norm. They act boundedly on
\(h^\sigma=\{u:\sum_a\mu_a^{2\sigma}|u_a|^2<\infty\}\),
with operator norm at most the displayed matrix norm.
For \(R\ge1\), let \(T^{>R}\) retain precisely the entries with
\(|n-n'|>R\). Then

\begin{equation*}
\fitmath[50pt]{\| T^{>R}\| _{r,0,\sigma} \le  (1+R)^{-\beta} \| T\| _{r,\beta ,\sigma}.}
\tag{3}
\end{equation*}
In particular (2) applies with \(\sigma =2\)\allowbreak{} and every \(\beta <1\)\allowbreak{}. The stated range is sufficient; no sharpness or necessity is asserted.

For the full time-Fourier version, fix \(t\ge0\), an integer \(L>t+2\)
and the same spatial parameters. Let \(V(\phi,x)\) be \(2\pi\)-periodic in
each variable of \(\phi\in\mathbb T^2\), with continuous mixed derivatives
\(\partial_\phi^\alpha\partial_x^\gamma V\) for \(|\alpha|\le L\) and
\(|\gamma|\le M+4\). Assume \(V(\phi,\cdot)=\partial_\nu V(\phi,\cdot)=0\)
on the boundary for each \(\phi\).
Denote the largest supremum of these derivatives by \(\|V\|_{L,M+4}\).
For \(q,k,k'\in\mathbb Z^2\) set
\[
 V_q(x)=(2\pi)^{-2}\int_{\mathbb T^2} e^{-iq\cdot\phi}V(\phi,x)\,d\phi,
 \qquad T_{(k,a),(k',b)}=(V_{k-k'})_{ab}.
\]
The maximum of the row and column sums of the absolute entries weighted by

\[
 [k-k']^t[\ell-\ell']^r[n-n']^\beta
 \left(\frac{\mu_a}{\mu_b}\right)^\sigma
\]

is at most \(C_{L,M,t,r,\beta ,\sigma} \| V\| _{L,M+4}\)\allowbreak{}. No spatial truncation is present.

\subsection*{Proof}\phantomsection\addcontentsline{toc}{subsection}{Proof}
\subsubsection*{1. Spacing and interlacing of Bessel zeros}
For an integer \(m\ge 0\)\allowbreak{}, the convergent power series

\begin{equation*}
\fitmath[0pt]{J_{m}(x)=(x/2)^{m} \sum _{q=0}^{\infty} (-x^{2}/4)^{q}/(q!(m+q)!)}
\end{equation*}
shows \(J_{m}(x)>0\)\allowbreak{} for \(0<x\le 1\)\allowbreak{}: successive absolute terms have ratio at most 1/4, and the first term exceeds the second. Termwise differentiation gives the Bessel differential equation and the identities

\begin{equation*}
\fitmath[0pt]{\begin{gathered}
J_{m}'=m J_{m}/x-J_{m+1},\\
(d/dx)(x^{m+1}J_{m+1})=x^{m+1}J_{m}.
\end{gathered}}
\end{equation*}
Every positive zero of \(J_m\) is simple. A simultaneous zero of \(J_m\)
and \(J_m'\) would force the solution of the nonsingular second-order
equation there to vanish identically.
To prove that there are infinitely many positive zeros, put
\(y=\sqrt{x}J_m(x)\). Then \(y''+q_m(x)y=0\), where
\(q_m(x)=1-(m^2-1/4)/x^2\).
For sufficiently large \(x\), we have \(1/2\le q_m(x)\le2\).
Since \((y,y')\) never vanishes, write \(y=R\sin\theta\) and
\(y'=R\cos\theta\) with a continuous angle. Differentiating yields
\[
 \theta'=\frac{(y')^2+q_m y^2}{y^2+(y')^2}\ge\frac12 .
\]
Thus \(\theta\) passes through infinitely many multiples of \(\pi\).
Uniqueness rules out finite accumulation of positive zeros.

Before the first zero \(j_{m,1}\)\allowbreak{}, the second displayed differential identity and the positive near-zero behavior show \(J_{m+1}>0\)\allowbreak{}. At \(j_{m,n}\)\allowbreak{}, the first identity gives \(J_{m+1}(j_{m,n})=-J_{m}'(j_{m,n})\)\allowbreak{}; these nonzero values alternate signs. On (\(j_{m,n}\)\allowbreak{},\(j_{m,n+1}\)\allowbreak{}), the derivative of \(x^{m+1}J_{m+1}\)\allowbreak{} has the constant strict sign of \(J_{m}\)\allowbreak{}. Therefore this function has exactly one zero in that interval. These observations enumerate all positive zeros of \(J_{m+1}\)\allowbreak{} and give

\begin{equation*}
\fitmath[0pt]{j_{m,n}<j_{m+1,n}<j_{m,n+1}.}
\end{equation*}
On the interval between consecutive zeros \(\alpha,\alpha+h\)
of \(J_m\) we have \(\alpha>1\) and \(q_m(x)\le5/4\).
Multiplying the equation by \(y\), integrating and using the Dirichlet
inequality on this interval gives
\[
 \left(\frac{\pi}{h}\right)^2\int y^2
 \le \int |y'|^2=\int q_m y^2\le\frac54\int y^2 .
\]
The first inequality follows by expanding a smooth function vanishing
at both endpoints in the Fourier sine series and comparing squared
frequencies. Density extends it to \(H_0^1\).
Thus \(h\ge c_0=2\pi/\sqrt5\), so the sequence \(j_{m,n}\)
is \(c_0\)-separated for each \(m\), uniformly in \(m\).

Iterating interlacing d times gives

\begin{equation*}
\fitmath[0pt]{j_{m,n} \le  j_{m+d,n} \le  j_{m,n+d}.}
\end{equation*}
For \(m'=m+d\)\allowbreak{}, if \(n'\ge n\)\allowbreak{} then \(j_{m',n'}-j_{m,n}\ge c_{0}(n'-n)\)\allowbreak{}. If \(n>n'+d\)\allowbreak{} then \(j_{m,n}-j_{m',n'}\ge c_{0}(n-n'-d)\)\allowbreak{}. In the remaining case \(|n-n'|\le d\)\allowbreak{}. Exchanging the pair covers \(m'<m\)\allowbreak{}. Consequently, for all signed labels,

\begin{equation*}
\fitmath[50pt]{\begin{gathered}
|n-n'| \le  \bigl||\ell|-|\ell'|\bigr| +c_{0}^{-1}|\lambda _{a}-\lambda _{b}|\\
\le  |\ell -\ell '|+c_{0}^{-1}|\lambda _{a}-\lambda _{b}|.
\end{gathered}}
\tag{4}
\end{equation*}
In particular,
\[
 [n-n']^\beta\le C_\beta[\ell-\ell']^\beta[\lambda_a-\lambda_b]^\beta.
\]
Every \(\lambda_a>1\). The argument uses neither asymptotics nor an
upper bound on the spacing at fixed order.

\subsubsection*{2. Two applications of Green's identity}
Write \(B_{W}=[-\Delta ,W]\)\allowbreak{} as a differential expression. For a \(C^{4}\)\allowbreak{} function W and a smooth function u,

\begin{equation*}
\fitmath[0pt]{B_{W} u=-(\Delta  W)u-2 \sum _{i} (\partial _{i} W)(\partial _{i} u),}
\end{equation*}

\begin{equation*}
\fitmath[0pt]{\begin{gathered}
C_{W} u=[-\Delta ,B_{W}]u=(\Delta ^{2} W)u+4 \sum _{i} (\partial _{i} \Delta  W)(\partial _{i} u)\\
+4 \sum _{i,j}(\partial _{ij}W)(\partial _{ij}u).
\end{gathered}}
\end{equation*}
These formulas follow by applying the product rule to each displayed term; the third derivatives of u cancel in the second commutator.

Suppose \(W=\partial _{\nu} W=0\)\allowbreak{} at the boundary. Since \(e_{b}\)\allowbreak{} has zero trace, W \(e_{b}\)\allowbreak{} also has zero trace. The boundary gradient of \(e_{b}\)\allowbreak{} is \(\nu \partial _{\nu} e_{b}\)\allowbreak{}, so

\begin{equation*}
\fitmath[0pt]{(B_{W} e_{b})|_{\mathrm{boundary}}=-2 \partial _{\nu} W \partial _{\nu} e_{b}=0.}
\end{equation*}
Both \(We_b\) and \(B_W e_b\) belong to \(H^2(D)\cap H_0^1(D)\).
Indeed, \(W\) is \(C^4\) up to the boundary, \(e_b\) is smooth,
and the preceding identities give the zero traces.
Put \(d=\lambda_a^2-\lambda_b^2\).
Applying Green's formula to the zero-trace pair \(e_a,We_b\) gives

\begin{equation*}
\fitmath[0pt]{d W_{ab}=\int  \overline{e_a}B_{W} e_{b}.}
\end{equation*}
Applying it a second time with the zero-trace pair \(e_{a}\)\allowbreak{},\(B_{W} e_{b}\)\allowbreak{} gives

\begin{equation*}
\fitmath[0pt]{d^{2} W_{ab}=\int  \overline{e_a}C_{W} e_{b}.}
\end{equation*}
There is no assertion that \(B_{W}\)\allowbreak{} preserves the entire domain of A or that W \(e_{b}\)\allowbreak{} belongs to domains of arbitrary powers of A. The two particular zero-trace functions are all that is required.

We establish the derivative bound for \(e_b\) directly.
Integration by parts gives \(\|\nabla e_b\|_2=\lambda_b\).
For a smooth real function \(u\) with zero trace, integration by parts
in Cartesian coordinates gives

\begin{equation*}
\fitmath[0pt]{\begin{gathered}
\int _{D} ((\Delta  u)^{2}-\sum _{i,j}u_{ij}^{2})\\
= \int _{\mathrm{boundary}} (\Delta  u \partial _{\nu} u-\sum _{i,j}u_{i} u_{ij}\nu _{j}).
\end{gathered}}
\end{equation*}
At the boundary, \(\nabla u=\nu\,\partial_\nu u\).
Differentiating the zero boundary restriction twice with respect
to arclength on the unit circle yields \(D^2u(\tau,\tau)=\partial_\nu u\),
because the acceleration vector is \(-\nu\).
The boundary integral therefore equals
\(\int_{\partial D}|\partial_\nu u|^2\ge0\).
Applying this identity to the real and imaginary parts yields
\(\|D^2 e_b\|_2\le\|\Delta e_b\|_2=\lambda_b^2\).
The formula for \(C_W\) now implies

\begin{equation*}
\fitmath[0pt]{|d|^{2} |W_{ab}| \le  C \| W\| _{C^{4}}(1+\lambda _{b}^{2}).}
\end{equation*}
Applying the inequality to \(\overline W\) with \(a,b\) interchanged
gives the same bound with \(\lambda_a^2\) on the right, since
\((\overline W)_{ba}=\overline{W_{ab}}\).
Also \(|W_{ab}|\le\|W\|_\infty\).
Combining the three estimates, using the last one when \(d=0\), gives

\begin{equation*}
\fitmath[50pt]{|W_{ab}|\le C\| W\| _{C^{4}}K(\lambda _{a},\lambda _{b}).}
\tag{5}
\end{equation*}
\subsubsection*{3. Decay in the angular indices}
The field \(\Omega=x_1\partial_2-x_2\partial_1=\partial_\theta\)
is tangent to the circle and divergence free. Since
\([\partial_\theta,\partial_r]=0\) near \(r=1\), each
\(W=\Omega^jV\), \(0\le j\le M\), satisfies
\(W=\partial_\nu W=0\) on the boundary.
Its \(C^4\) norm is at most \(C_M\|V\|_{C^{M+4}}\), since
the coefficients of \(\Omega\) are polynomials on the closed disk.

Integration of \(\Omega\)\allowbreak{} by parts has zero boundary flux and yields

\begin{equation*}
\fitmath[0pt]{(\Omega  V)_{ab}=i(\ell -\ell ')V_{ab}.}
\end{equation*}
For \(\ell \ne \ell '\)\allowbreak{}, use \(j=M\)\allowbreak{} and (5); for \(\ell =\ell '\)\allowbreak{}, use \(j=0\)\allowbreak{} and (5). Since \([\ell -\ell ']^{M}\le 2^{M}|\ell -\ell '|^{M}\)\allowbreak{} for a nonzero integer difference, this proves (1). It also handles equal eigenvalues, including \(\ell\)\allowbreak{} versus -\(\ell\)\allowbreak{}, by the stipulated value \(K(x,x)=1\)\allowbreak{}.

\subsubsection*{4. Summation over the radial indices}
Put \(p=|\sigma |\)\allowbreak{}. For \(x,y>1\)\allowbreak{},

\begin{equation*}
\fitmath[0pt]{(\mu _{x}/\mu _{y})^{\sigma} \le  2^{p/2} \max (x/y,y/x)^{p},}
\end{equation*}
where \(\mu _{x}=\sqrt{1+x^{2}}\)\allowbreak{}. This symmetric majorant can be used for both row and column sums. Fix \(x>1\)\allowbreak{} and any \(c_{0}\)\allowbreak{}-separated sequence \(y_{j}>1\)\allowbreak{}. We claim

\begin{equation*}
\fitmath[50pt]{\sum _{j} [x-y_{j}]^{\beta} \max (x/y_{j},y_{j}/x)^{p} K(x,y_{j}) \le  C_{\beta ,p}}
\tag{6}
\end{equation*}
provided \(\beta <1\)\allowbreak{} and \(p+\beta <3\)\allowbreak{}. The constant is independent of x and of the sequence.

For \(x/2\le y\le 2x\)\allowbreak{}, the ratio factor is bounded, and

\begin{equation*}
\fitmath[0pt]{K(x,y)\le C \min (1,|x-y|^{-2})\le C'[x-y]^{-2}.}
\end{equation*}
At \(x=y\), the second inequality follows from \(K(x,x)=1\).
For \(0<|x-y|\le1\) use the bound by one.
For each integer \(h\ge0\), the set \(h\le|x-y|<h+1\) contains at most
a fixed number of \(y_j\) by \(c_0\)-separation, including any \(y_j=x\).
The total contribution is at most \(C\sum_{h=0}^\infty(1+h)^{\beta-2}\),
which is finite for \(\beta<1\).

For \(y>2x\)\allowbreak{}, one has \(K(x,y)\le C x^{2} y^{-4}\)\allowbreak{}, \([x-y]^{\beta}\le C y^{\beta}\)\allowbreak{}, and the summand is at most C \(x^{2-p} y^{p+\beta -4}\)\allowbreak{}. Put \(a=p+\beta-4<-1\)\allowbreak{}. A \(c_{0}\)\allowbreak{}-separated sequence has uniformly bounded occupancy in unit intervals. Comparison with the decreasing integral gives \(\sum _{y_{j}>2x}y_{j}^{a}\le C_{a} x^{a+1}\)\allowbreak{}. This part of the sum is bounded by C \(x^{\beta -1}\le C\)\allowbreak{}.

For \(1<y<x/2\)\allowbreak{}, one has \(K(x,y)\le C y^{2} x^{-4}\)\allowbreak{}, \([x-y]^{\beta}\le C x^{\beta}\)\allowbreak{}, and the summand is at most C \(x^{p+\beta -4} y^{2-p}\)\allowbreak{}. Here \(p<3\)\allowbreak{}, so \(b=2-p>-1\)\allowbreak{}. Unit-interval occupancy and integral comparison give \(\sum _{1<y_{j}<x/2} y_{j}^{b}\le C_{b} x^{b+1}\)\allowbreak{}. If \(x\le 2\)\allowbreak{} this set is empty. This part is again at most C \(x^{\beta -1}\le C\)\allowbreak{}. These three regions prove (6).

Fix a row \(a\) and apply (4), followed by (1) and the ratio majorant.
For each \(\ell'\), sum first over the \(c_0\)-separated sequence
\(y_{n'}=j_{|\ell'|,n'}\) using (6). This gives the row bound

\[
 C\|V\|_{C^{M+4}}\sum_{\ell'\in\mathbb Z}[\ell-\ell']^{r+\beta-M}.
\]

The integer sum converges exactly under the sufficient condition \(M>r+\beta +1\)\allowbreak{}, uniformly in \(\ell\)\allowbreak{}. For a column with b fixed, sum first over a's radial label and apply the same symmetric expression (6) with \(x=\lambda _{b}\)\allowbreak{}; the resulting angular sum has the identical bound. This proves (2). Thus the stated range has been checked in all three frequency regions, rather than assumed from the comparable-frequency estimate alone.

\subsubsection*{5. The matrix algebra and its action on weighted spaces}
Let \(w_{ab}=[\ell -\ell ']^{r}[n-n']^{\beta}\)\allowbreak{}. The triangle inequality implies \(w_{ac}\le w_{ab} w_{bc}\)\allowbreak{} for every a,b,c. Let \(D_{\sigma}\)\allowbreak{} be the diagonal matrix with entries \(\mu _{a}^{\sigma}\)\allowbreak{}. For T with finite displayed norm, its conjugate \(S=D_\sigma T D_\sigma^{-1}\) has finite ordinary row and column sums. For two such matrices T,U, the summation defining each entry of their product is absolutely convergent: for fixed a,c it is a finite factor \(\mu_c^\sigma/\mu_a^\sigma\) times \(\sum_b|S_{ab}R_{bc}|\), bounded using the finite row sum of S and the bounded entries of R. Here \(R=D_\sigma U D_\sigma^{-1}\).

Using \(w_{ac}\le w_{ab} w_{bc}\)\allowbreak{} and interchanging nonnegative sums shows

\begin{equation*}
\fitmath[0pt]{\sup _{a} \sum _{c} w_{ac} |(SR)_{ac}| \le  (\sup _{a} \sum _{b} w_{ab}|S_{ab}|)(\sup _{b} \sum _{c} w_{bc}|R_{bc}|).}
\end{equation*}
For columns the same expansion, now summing a first and using the two column suprema, gives the product of the column bounds. Hence \(\| TU\| \le \| T\| \| U\|\)\allowbreak{}. The identity has norm one. Completeness follows by taking entrywise limits of a norm-Cauchy sequence and applying Fatou to each weighted row and column, including to its difference from any fixed member of the sequence. This proves the Banach-algebra assertion.

For a finitely supported vector v, Cauchy--Schwarz in a row gives

\begin{equation*}
\fitmath[0pt]{|\sum _{b} S_{ab} v_{b}|^{2} \le  (\sum _{b} |S_{ab}|)(\sum _{b} |S_{ab}|\,|v_b|^2).}
\end{equation*}
Summing a and using the row and column bounds proves \(\| Sv\| _{2}\le \| T\| _{r,\beta ,\sigma}\| v\| _{2}\)\allowbreak{}; density proves boundedness on \(h^{\sigma}\)\allowbreak{}. For entries with \(|n-n'|>R\)\allowbreak{}, \([n-n']^{-\beta}\le (1+R)^{-\beta}\)\allowbreak{}. Removing this factor from each row and column proves (3).

\subsubsection*{6. Time Fourier coefficients}
Each \(V_{q}\)\allowbreak{} inherits the two zero boundary traces by differentiating under the compact torus integral. If \(q\ne 0\)\allowbreak{}, select a coordinate j with \(|q_{j}|\ge |q|/\sqrt{2}\)\allowbreak{} and integrate by parts L times in \(\phi _{j}\)\allowbreak{}. For every Cartesian derivative of order at most M+4 this yields

\begin{equation*}
\fitmath[0pt]{\| V_{q}\| _{C^{M+4}} \le  C_{L} [q]^{-L}\| V\| _{L,M+4}.}
\end{equation*}
For \(q=0\) the same estimate holds without integration by parts.
Apply (2) to \(V_q\) and sum with weight \([q]^t\)
over \(q=k-k'\in\mathbb Z^2\).
The series \(\sum_q[q]^{t-L}\) converges for \(L>t+2\).
Indeed, each Euclidean annulus \(h\le |q|<h+1\) contains at most
\(C(h+1)\) lattice points, reducing the sum to
\(\sum_{h\ge0}(h+1)^{t-L+1}\).
The row and column estimates are uniform in \(k,k'\).
This proves the full time-Fourier assertion and completes the proof.

\section{Uniform approximation of Bessel zeros}\label{app:fact15}
For the chain estimate both the order of the Bessel function and
the index of its zero may be large. We use the Airy approximation
near the turning point and obtain a remainder estimate uniform in
both indices. We also identify the number of the zero obtained by
inverting the phase.

\phantomsection\addcontentsline{toc}{subsection}{Statement}
Let \(J_\nu\)\allowbreak{} denote the Bessel function of the first kind and \(j_{\nu,n}\)\allowbreak{} its \(n\)\allowbreak{}-th positive zero, numbered increasingly. Let \(a_n<0\)\allowbreak{} be the \(n\)\allowbreak{}-th negative zero of the Airy function \(\operatorname{Ai}\)\allowbreak{}, numbered by increasing absolute value. For real \(z>1\)\allowbreak{}, define the negative real function \(\zeta(z)\)\allowbreak{} and the positive real function \(\sigma(z)\)\allowbreak{} by

\begin{equation*}
\fitmath[0pt]{\frac23(-\zeta(z))^{3/2}=\sqrt{z^2-1}-\arccos(1/z),\qquad \sigma(z)=\sqrt{\frac{\zeta(z)}{1-z^2}}.}
\end{equation*}
Define

\begin{equation*}
\fitmath[0pt]{U_1(z)=\frac{10\sigma^3-6\sigma\zeta-5}{48\zeta^2},}
\end{equation*}

\begin{equation*}
\fitmath[0pt]{U_2(z)=\frac{11050\sigma^9-19890\sigma^7\zeta+9558\sigma^5\zeta^2-125\sigma^6+150\sigma^4\zeta-45\sigma^2\zeta^2-250(3\zeta^3-2)\sigma^3-300\sigma\zeta-1600}{11520\zeta^5}.}
\end{equation*}
Here all occurrences of \(\zeta,\sigma\)\allowbreak{} in a formula are evaluated at \(z\)\allowbreak{}, and primes in the next formulas mean ordinary differentiation in \(z\)\allowbreak{}. Set

\begin{equation*}
\fitmath[0pt]{b_1(z)=-\frac{U_1(z)}{\zeta'(z)},\qquad b_2(z)=-\frac{\tfrac12\zeta''(z)b_1(z)^2+U_1'(z)b_1(z)+U_2(z)}{\zeta'(z)}.}
\end{equation*}
For integers \(\nu\ge1,n\ge1\)\allowbreak{}, let \(z_0=z_0(\nu,n)>1\)\allowbreak{} be the unique solution of

\begin{equation*}
\fitmath[0pt]{\zeta(z_0)=\nu^{-2/3}a_n,}
\end{equation*}
and define

\begin{equation*}
\fitmath[0pt]{\mathcal J_{\nu,n}=\nu z_0+\nu^{-1}b_1(z_0)+\nu^{-3}b_2(z_0).}
\end{equation*}
For \(\nu=0\)\allowbreak{}, put \(\beta_n=\pi(n-1/4)\)\allowbreak{} and

\begin{equation*}
\fitmath[0pt]{\mathcal J_{0,n}=\beta_n+\frac1{8\beta_n}-\frac{31}{384\beta_n^3}.}
\end{equation*}
There is a constant \(C<\infty\)\allowbreak{}, independent of both integer indices, such that

\begin{equation*}
\fitmath[0pt]{|j_{\nu,n}-\mathcal J_{\nu,n}|\le C(\nu+n)^{-5} \quad(\nu\in\mathbb Z_{\ge0},\ n\in\mathbb Z_{\ge1}).}
\end{equation*}
We use only a bound on the absolute value of the remainder.

\subsection*{Proof}\phantomsection\addcontentsline{toc}{subsection}{Proof}
\subsubsection*{The coefficients in the Airy approximation}
We use Dunster's coefficients \(U_1,U_2,U_3\)
\cite[(3.15)--(3.17)]{Dunster2024coeff}. For the Bessel equation
\(f(z)=(1-z^2)/z^2\), \(g(z)=-1/(4z^2)\), and \(z=1\) is a
simple turning point. The Liouville variable is the \(\zeta\)
defined above. We verify directly the analyticity at \(z=1\)
and the orders \(z^{-4/3},z^{-10/3},z^{-16/3}\) at infinity
given in Theorem~2.2 and (3.19)--(3.25) of that paper.

For the variation of parameters and the coefficient identities
see \cite[(1.33)--(1.35), (3.1)--(3.7) and the calculation
preceding (3.24)]{Dunster2025residual}. We derive the error bounds
below. This avoids any use of numerical information about the
signs or extrema of the coefficients.

For the Airy equation and Wronskian, the negative-axis asymptotics
and the expansion of the zeros we use
\cite[(9.2.1), (9.2.7), (9.7.9), (9.7.11), (9.9.6), (9.9.18)]{DLMFAiry}.
For the Bessel equation, Wronskian, large-argument asymptotics
and McMahon expansion we use
\cite[(10.2.1), (10.5.2), (10.17.3), (10.17.4), (10.21.19)]{DLMFBessel}.

All arguments are real. We apply the fixed-order expansions only
at fixed order.

The constants \(c,C,C_r\) are independent of \(\nu\ge1\), \(n\)
and \(z\ge1\). In the derivative estimates for the coefficients
we differentiate the explicit expressions.

\subsubsection*{0. Estimates for the Airy and Bessel functions}
The real Airy functions \(\operatorname{Ai},\operatorname{Bi}\)\allowbreak{} solve \(P''(s)=sP(s)\)\allowbreak{} and have Wronskian \(\operatorname{Ai}(s)\operatorname{Bi}'(s)-\operatorname{Ai}'(s)\operatorname{Bi}(s)=1/\pi\)\allowbreak{}. With \(\chi(s)=\frac23(-s)^{3/2}-\pi/4\)\allowbreak{}, their real negative-axis expansions imply

\begin{equation*}
\fitmath[0pt]{\begin{gathered}
\operatorname{Ai}(s)=\pi^{-1/2}|s|^{-1/4}(\cos\chi(s)+O(|s|^{-3/2})),\\
 -\operatorname{Bi}(s)=\pi^{-1/2}|s|^{-1/4}(\sin\chi(s)+O(|s|^{-3/2})) \quad(s\to-\infty).
\end{gathered}}
\end{equation*}
These are the leading terms, including their remainder orders, of DLMF 9.7.9 and 9.7.11. Their common zero is excluded by the Wronskian. DLMF 9.9.6 and 9.9.18 give, with \(t_n=\frac32\pi(n-\frac14)\)\allowbreak{},

\begin{equation*}
\fitmath[0pt]{a_n=-t_n^{2/3}(1+O(t_n^{-2})),\qquad \frac23|a_n|^{3/2}=\pi(n-\tfrac14)+O(n^{-1}).}
\end{equation*}
Only this scalar sequence asymptotic is used, with \(n\to\infty\)\allowbreak{}.

For every fixed real \(\nu\ge0\)\allowbreak{}, the conventional real Bessel functions \(J_\nu,Y_\nu\)\allowbreak{} solve

\begin{equation*}
\fitmath[0pt]{x^2v''+xv'+(x^2-\nu^2)v=0,\qquad J_\nu Y_\nu'-J_\nu'Y_\nu=\frac2{\pi x}\quad(x>0).}
\end{equation*}
They form a basis of solutions on \(x>0\)\allowbreak{}. With \(\chi_\nu(x)=x-\nu\pi/2-\pi/4\)\allowbreak{}, DLMF 10.17.3 and 10.17.4 imply

\begin{equation*}
\fitmath[0pt]{\begin{gathered}
J_\nu(x)=\sqrt{\frac2{\pi x}}(\cos\chi_\nu(x)+O_\nu(x^{-1})),\\
 Y_\nu(x)=\sqrt{\frac2{\pi x}}(\sin\chi_\nu(x)+O_\nu(x^{-1})) \quad(x\to\infty).
\end{gathered}}
\end{equation*}
For \(\beta_{\nu,n}=\pi(n+\nu/2-1/4)\)\allowbreak{}, the first terms of DLMF 10.21.19 imply

\begin{equation*}
\fitmath[0pt]{j_{\nu,n}=\beta_{\nu,n}+O_\nu(n^{-1})\quad(n\to\infty).}
\end{equation*}
At the single order zero, its next terms give

\begin{equation*}
\fitmath[0pt]{j_{0,n}=\beta_{0,n}+\frac1{8\beta_{0,n}}-\frac{31}{384\beta_{0,n}^3} +O(\beta_{0,n}^{-5}).}
\end{equation*}
The notation of \cite[(10.21.19)]{DLMFBessel} is \(\mu=4\nu^2\)\allowbreak{} and \(a=\beta_{\nu,n}\)\allowbreak{} for the zeros of \(J_\nu\)\allowbreak{}. Thus its cubic coefficient is \(-4(\mu-1)(7\mu-31)/(3(8a)^3)\)\allowbreak{}, giving \(-31/(384a^3)\)\allowbreak{} at \(\nu=0\)\allowbreak{}. No constant marked \(O_\nu\)\allowbreak{} enters a uniform estimate below: these formulas identify exact solutions and exact integer phase labels for each fixed order.

\subsubsection*{1. The coefficients and the residual}
Write \(D=d/d\zeta=-z\sigma(z)d/dz\)\allowbreak{}. Differentiating the defining equation gives

\begin{equation*}
\fitmath[0pt]{\zeta'=-\frac1{z\sigma},\qquad \sigma'=\frac{2z^2\sigma^3-1}{2z\zeta}.}
\end{equation*}
At the turning point, write \(h=z-1\)\allowbreak{}. The integral defining \(F(z)=\tfrac23(-\zeta)^{3/2}\)\allowbreak{} is \(h^{3/2}G(h)\)\allowbreak{}, where \(G\)\allowbreak{} is analytic near zero and \(G(0)=2\sqrt2/3\)\allowbreak{}; this follows by expanding \(\sqrt{2+h}/(1+h)\)\allowbreak{} in the integrand \(\sqrt h\sqrt{2+h}/(1+h)\)\allowbreak{}. Thus \(\zeta=-h[(3/2)G(h)]^{2/3}\)\allowbreak{} is analytic with nonzero derivative, and \(\sigma\)\allowbreak{} is analytic and positive there. In particular \(\zeta=-2^{1/3}(z-1)+O((z-1)^2)\)\allowbreak{}. At \(\infty\)\allowbreak{}, \(\zeta=- (3/2)^{2/3}z^{2/3}(1+O(z^{-1}))\)\allowbreak{}. Consequently

\begin{equation*}
\fitmath[50pt]{c z^{-1/3}\le-\zeta'(z)\le C z^{-1/3},\qquad |\zeta^{(r)}(z)|\le C_r z^{2/3-r}\quad(1\le r\le3).}
\tag{1}
\end{equation*}
For definiteness the third coefficient needed only inside this proof is

\begin{equation*}
\fitmath[50pt]{\begin{aligned}
5806080\zeta^8 U_3={}&156539250\sigma^{15}-469617750\sigma^{13}\zeta+509154660\sigma^{11}\zeta^2
-580125\sigma^{12}+1392300\sigma^{10}\zeta-1128330\sigma^8\zeta^2\\
&-140(1681389\zeta^3-8350)\sigma^9
+90(450441\zeta^3-23380)\sigma^7\zeta
-378(3219\zeta^3-2680)\sigma^5\zeta^2\\
&+147(2316\zeta^3-625)\sigma^6
-7875(3\zeta^3-14)\sigma^4\zeta-33075\sigma^2\zeta^2
-6720(12\zeta^3-125)\sigma^3-504000\sigma\zeta-5398750.
\end{aligned}}
\tag{2}
\end{equation*}
The apparent singularities of the three coefficients at \(z=1\)\allowbreak{} are removable, as proved by the finite identities and Laurent argument below. At \(\infty\)\allowbreak{}, \(\zeta/z^{2/3}\)\allowbreak{} and \(\sigma z^{2/3}\)\allowbreak{} are analytic functions of \(1/z\)\allowbreak{} near zero, with nonzero constant terms. The respective denominators have orders \(z^{4/3},z^{10/3},z^{16/3}\)\allowbreak{}, and each numerator is bounded with a convergent power series in \(1/z\)\allowbreak{}: each displayed monomial \(\sigma^i\zeta^j\)\allowbreak{} has \(i-j\)\allowbreak{} a nonnegative multiple of three. These expansions can be differentiated any fixed finite number of times. Together with compactness of bounded real \(z\)\allowbreak{}-intervals and the removability proved below this gives, for \(k=1,2,3\)\allowbreak{} and \(0\le r\le3\)\allowbreak{},

\begin{equation*}
\fitmath[50pt]{|\partial_z^r U_k|\le C_r z^{2/3-2k-r},\qquad |D^r U_k|\le C_r z^{2/3-2k-2r/3}.}
\tag{3}
\end{equation*}
Here compactness is applied only to known analytic functions, without any positivity assertion about them.

The Bessel Liouville equation is

\begin{equation*}
\fitmath[50pt]{W_{\zeta\zeta}=(\nu^2\zeta+\psi)W,\qquad \psi=\frac5{16\zeta^2}+\frac{\zeta z^2(z^2+4)}{4(z^2-1)^3}.}
\tag{4}
\end{equation*}
For an explicit check of regularity, with derivatives here in \(z\)\allowbreak{}, the same function is

\begin{equation*}
\fitmath[0pt]{\psi=\frac{-1/(4z^2)}{(\zeta')^2} +\frac{\zeta'''}{2(\zeta')^3} -\frac{3(\zeta'')^2}{4(\zeta')^4}.}
\end{equation*}
This follows by writing \(w=(-\zeta')^{-1/2}W\)\allowbreak{} in \(w''=(\nu^2(1-z^2)/z^2-1/(4z^2))w\)\allowbreak{} and using \(\zeta(\zeta')^2=(1-z^2)/z^2\)\allowbreak{}. It proves analyticity of \(\psi\)\allowbreak{} at \(1\)\allowbreak{}, since \(\zeta'\ne0\)\allowbreak{} there. At \(\infty \psi=O(z^{-4/3})\)\allowbreak{}, whence

\begin{equation*}
\fitmath[50pt]{\int_{-\infty}^0 |t|^{-1/2}|\psi(t)|\,dt<\infty.}
\tag{5}
\end{equation*}
In (5), and below, functions written in the \(\zeta\)\allowbreak{}-variable are composed with the inverse \(z=z(\zeta)\)\allowbreak{}.

Put \(\delta=\nu^{-2}\)\allowbreak{}, \(\eta=\delta U_1+\delta^2U_2+\delta^3U_3\)\allowbreak{}, and \(S=\zeta+\eta\)\allowbreak{}. By (3),

\begin{equation*}
\fitmath[50pt]{|D\eta|\le C(\nu z)^{-2},\qquad |\nu^{2/3}\eta|\le C(\nu z)^{-4/3}.}
\tag{6}
\end{equation*}
Choose a fixed threshold \(T\)\allowbreak{} large enough that \(|D\eta|\le1/2\)\allowbreak{} whenever \(\nu z\ge T\)\allowbreak{}. This set is preserved on moving from \(z\)\allowbreak{} to any larger real value. No estimate on the sign of \(D\eta\)\allowbreak{} is needed.

For either \(P=\operatorname{Ai}\)\allowbreak{} or \(P=-\operatorname{Bi}\)\allowbreak{}, define

\begin{equation*}
\fitmath[0pt]{A_P=(1+D\eta)^{-1/2}P(\nu^{2/3}S).}
\end{equation*}
Differentiating twice and using \(P''(s)=sP(s)\)\allowbreak{} yields

\begin{equation*}
\fitmath[0pt]{A_P''=(\nu^2\zeta+\psi-\gamma)A_P,}
\end{equation*}
where primes in this equation mean \(\zeta\)\allowbreak{}-derivatives and

\begin{equation*}
\fitmath[50pt]{\gamma=\psi-\nu^2\{\eta+2\zeta D\eta+2\eta D\eta+\zeta(D\eta)^2+\eta(D\eta)^2\} +\frac{D^3\eta}{2(1+D\eta)}-\frac{3(D^2\eta)^2}{4(1+D\eta)^2}.}
\tag{7}
\end{equation*}
The coefficients of \(\delta^0,\delta^1,\delta^2\)\allowbreak{} in (7) vanish. To specify the algebraic check completely, with \(A=U_1,B=U_2,H=U_3\)\allowbreak{}, the three identities are

\begin{equation*}
\fitmath[50pt]{\begin{aligned}
\psi&=A+2\zeta DA,\\
B+2\zeta DB&=-2A DA-\zeta(DA)^2+\tfrac12 D^3A,\\
H+2\zeta DH&=-2A DB-2B DA-2\zeta DA DB-A(DA)^2
+\tfrac12(D^3B-DA D^3A)-\tfrac34(D^2A)^2.
\end{aligned}}
\tag{8}
\end{equation*}
Here is a finite algebraic certificate for the identities, specifying all differentiation operations without any numerical check. Let \(s,t\)\allowbreak{} be formal variables, and let \(P_1,P_2,P_3\)\allowbreak{} be the numerator polynomials displayed for \(U_1,U_2,U_3\)\allowbreak{}, replacing \(\sigma,\zeta\)\allowbreak{} by \(s,t\)\allowbreak{}. Their respective denominators are \(d_1t^2,d_2t^5,d_3t^8\)\allowbreak{}, with \((d_1,d_2,d_3)=(48,11520,5806080)\)\allowbreak{}. Define the polynomial operator

\begin{equation*}
\fitmath[0pt]{\mathscr R_p P=t\partial_tP+\tfrac12(s-2s^4+2ts^2)\partial_sP-pP.}
\end{equation*}
For each integer \(p\)\allowbreak{}, the chain rule gives \(D(t^{-p}P)=t^{-p-1}\mathscr R_pP\)\allowbreak{} at \((s,t)=(\sigma,\zeta)\)\allowbreak{}. Set

\begin{equation*}
\fitmath[0pt]{\begin{gathered}
P_{1,1}=\mathscr R_2P_1,\quad P_{1,2}=\mathscr R_3P_{1,1},\quad P_{1,3}=\mathscr R_4P_{1,2},\\
 P_{2,1}=\mathscr R_5P_2,\quad P_{2,3}=\mathscr R_7\mathscr R_6P_{2,1}.
\end{gathered}}
\end{equation*}
Substitution of the displayed polynomials and collection of powers of \(s,t\)\allowbreak{} gives exactly

\begin{equation*}
\fitmath[50pt]{\begin{aligned}
P_1+2\mathscr R_2P_1&=3(5-20s^6+24ts^4-4t^2s^2),\\
P_2+2\mathscr R_5P_2&=-10P_1P_{1,1}-5P_{1,1}^2+120P_{1,3},\\
P_3+2\mathscr R_8P_3&=-21(P_1P_{2,1}+P_2P_{1,1}+P_{1,1}P_{2,1})
-\tfrac{105}{2}P_1P_{1,1}^2\\
&\quad+252P_{2,3}-1260P_{1,1}P_{1,3}-1890P_{1,2}^2.
\end{aligned}}
\tag{8a}
\end{equation*}
Every operation in (8a) is an operation on finite polynomials. In particular, its coefficients can be checked without differentiating any implicit function, using the single monomial rule

\begin{equation*}
\fitmath[50pt]{\mathscr R_p(s^it^j)=(j+i/2-p)s^it^j-i s^{i+3}t^j+i s^{i+1}t^{j+1}\quad(i,j\in\mathbb Z_{\ge0}).}
\tag{8b}
\end{equation*}
The denominator multipliers in the second line of (8a) are \(-2d_2/d_1^2=-10\)\allowbreak{}, \(-d_2/d_1^2=-5\)\allowbreak{}, and \(d_2/(2d_1)=120\)\allowbreak{}. In the third line they are \(-2d_3/(d_1d_2)=-21\)\allowbreak{}, \(-d_3/d_1^3=-105/2\)\allowbreak{}, \(d_3/(2d_2)=252\)\allowbreak{}, \(-d_3/(2d_1^2)=-1260\)\allowbreak{}, and \(-3d_3/(4d_1^2)=-1890\)\allowbreak{}. These also check the powers of \(t\)\allowbreak{} and the normalization in all three identities. For example \(P_{1,1}=-5s^3+3st+10-30s^6+36ts^4-6t^2s^2\)\allowbreak{}. Also \(\psi=(5-20s^6+24ts^4-4t^2s^2)/(16t^2)\)\allowbreak{}, obtained by replacing \(z^2\)\allowbreak{} with \(1-t/s^2\)\allowbreak{} in (4). Dividing the three lines of (8a) by \(48t^2,11520t^5,5806080t^8\)\allowbreak{} proves (8). These are the first three coefficient cancellations also stated before (3.24) of source 2; none involves a bound or a graph.

There is also a direct proof of the coefficient regularity used in (3). Each explicit \(U_k\)\allowbreak{} is meromorphic at \(\zeta=0\)\allowbreak{}, because \(\sigma\)\allowbreak{} is analytic there. If a meromorphic function \(V\)\allowbreak{} obeys \(V+2\zeta DV=H_0\)\allowbreak{} with analytic \(H_0\)\allowbreak{}, a lowest negative Laurent term \(v_m\zeta^m\)\allowbreak{} would produce the nonzero term \((1+2m)v_m\zeta^m\)\allowbreak{} on the left, since \(m\)\allowbreak{} is an integer. Hence \(V\)\allowbreak{} has no pole. Apply this first to the first line of (8), then to the second and third, whose right sides have become analytic. This proves the claimed removability for all three explicit coefficients independently of any asymptotic remainder theorem.

For clarity about the decay of the remaining terms, give \(D^rU_k\)\allowbreak{} the bound \(z^{2/3-2k-2r/3}\)\allowbreak{} in (3). Put \(a=D\eta\)\allowbreak{}. For \(|a|\le1/2\)\allowbreak{},

\begin{equation*}
\fitmath[0pt]{(1+a)^{-1}=1-a+\frac{a^2}{1+a},\qquad |(1+a)^{-2}-1|\le C|a|.}
\end{equation*}
Replacing the last two terms of (7) by \(\frac12D^3\eta-\frac12(D\eta)D^3\eta-\frac34(D^2\eta)^2\)\allowbreak{} therefore leaves a remainder bounded by

\begin{equation*}
\fitmath[0pt]{C\bigl(|D\eta|^2|D^3\eta|+|D\eta||D^2\eta|^2\bigr) \le C\delta^3 z^{-22/3}.}
\end{equation*}
The resulting expression is a finite polynomial in \(\delta\)\allowbreak{}. Each coefficient of \(\delta^m\)\allowbreak{}, after the \(\nu^2=\delta^{-1}\)\allowbreak{} factor is accounted for, has bound \(Cz^{-4/3-2m}\)\allowbreak{}. For example the products arising from \(\nu^2\eta D\eta\)\allowbreak{}, \(\nu^2\zeta(D\eta)^2\)\allowbreak{}, and \(D^3\eta\)\allowbreak{} have those respective weights with \(m=k+l-1,k+l-1,k\)\allowbreak{}. The cubic product and the squared second-derivative product obey the same rule. Equations (8) cancel its coefficients of degrees 0, 1 and 2. Since \(\delta\le1\)\allowbreak{} and \(z\ge1\)\allowbreak{}, all its remaining finitely many terms are bounded by \(C\delta^3z^{-22/3}\)\allowbreak{}. Including the rational remainder proves

\begin{equation*}
\fitmath[50pt]{|\gamma(\nu,\zeta(z))|\le C\nu^{-6}z^{-22/3}\qquad(\nu z\ge T).}
\tag{9}
\end{equation*}
\subsubsection*{2. The Volterra equations for two independent solutions}
Let \(M(s)=(\operatorname{Ai}(s)^2+\operatorname{Bi}(s)^2)^{1/2}\)\allowbreak{}. The Airy Wronskian is \(1/\pi\)\allowbreak{}, so \(M>0\)\allowbreak{}. Negative-axis asymptotics give \(M(s)\sim\pi^{-1/2}|s|^{-1/4}\)\allowbreak{} as \(s\to-\infty\)\allowbreak{}. Positivity and continuity on bounded intervals therefore give

\begin{equation*}
\fitmath[50pt]{c(1+|s|)^{-1/4}\le M(s)\le C(1+|s|)^{-1/4}\quad(s\le1).}
\tag{10}
\end{equation*}
Increase \(T\)\allowbreak{} so that the argument shift in (6) is at most one. The bounded shift and (10) show that \(M(\nu^{2/3}S)\)\allowbreak{} and \(M(\nu^{2/3}\zeta)\)\allowbreak{} are uniformly comparable, and

\begin{equation*}
\fitmath[50pt]{|A_P|\le C M(\nu^{2/3}\zeta).}
\tag{11}
\end{equation*}
For each fixed \(\nu\ge1\)\allowbreak{}, restrict to the interval of \(\zeta\le0\)\allowbreak{} corresponding to \(z\ge1\)\allowbreak{} and \(\nu z\ge T\)\allowbreak{}. We construct \(W_P=A_P+e_P\)\allowbreak{} solving (4) with the same oscillatory leading behavior as \(A_P\)\allowbreak{} at \(\zeta=-\infty\)\allowbreak{}. The equation for the error is \(e_P''-\nu^2\zeta e_P=\psi e_P+\gamma A_P\)\allowbreak{}. Its Volterra equation is \(e_P(\zeta)=\int_{-\infty}^{\zeta}K_\nu(\zeta,t)[\psi(t)e_P(t)+\gamma(\nu,t)A_P(t)]\,dt\)\allowbreak{}, where the Green kernel is

\begin{equation*}
\fitmath[50pt]{K_\nu(\zeta,t)=\pi\nu^{-2/3}\{\operatorname{Bi}(\nu^{2/3}\zeta)\operatorname{Ai}(\nu^{2/3}t) -\operatorname{Ai}(\nu^{2/3}\zeta)\operatorname{Bi}(\nu^{2/3}t)\}.}
\tag{12}
\end{equation*}
The determinant in braces has absolute value at most \(M(\nu^{2/3}\zeta)M(\nu^{2/3}t)\)\allowbreak{}, by the two-dimensional Cauchy--Schwarz inequality. Further, (10) implies \(M(\nu^{2/3}t)^2\le C\nu^{-1/3}|t|^{-1/2}\)\allowbreak{} for \(t<0\)\allowbreak{}. Consequently the integral equation and Gronwall's integral inequality imply

\begin{equation*}
\fitmath[50pt]{\frac{|e_P(\zeta)|}{M(\nu^{2/3}\zeta)} \le C\nu^{-1}\!\int_{-\infty}^{\zeta}|t|^{-1/2}|\gamma(\nu,t)|\,dt \exp\!\left(C\nu^{-1}\!\int_{-\infty}^{\zeta}|t|^{-1/2}|\psi(t)|\,dt\right).}
\tag{13}
\end{equation*}
For completeness, divide the integral equation by \(M(\nu^{2/3}\zeta)\)\allowbreak{}. Its linear operator has kernel bounded in absolute value by \(b(t)=C\nu^{-1}|t|^{-1/2}|\psi(t)|\)\allowbreak{}. The inhomogeneous term is bounded by the nondecreasing function \(G_\nu(\zeta)=C\nu^{-1}\int_{-\infty}^{\zeta}|t|^{-1/2}|\gamma(\nu,t)|dt\)\allowbreak{}. The \(k\)\allowbreak{}-th iterated integral is bounded by \(G_\nu(\zeta) B(\zeta)^k/k!\)\allowbreak{}, where \(B(\zeta)=\int_{-\infty}^{\zeta}b(t)dt\)\allowbreak{}. The series of iterates converges in the norm \(\sup_{\zeta\le\zeta_*}|e(\zeta)|/M(\nu^{2/3}\zeta)\)\allowbreak{} for every endpoint \(\zeta_*\)\allowbreak{} in the permitted interval. Summing gives existence, uniqueness in this weighted integral class, and (13). The integrals are finite by (5),(9). On compact subintervals, the \(\zeta\)\allowbreak{}-derivative of the Green kernel is bounded by a constant depending on that compact interval and on the fixed \(\nu\)\allowbreak{}, times \(M(\nu^{2/3}t)\)\allowbreak{}. The differentiated integrands are thus integrable by the same \(|t|^{-1/2}(|\psi|+|\gamma|)\)\allowbreak{} majorant and the weighted bounds on \(A_P,e_P\)\allowbreak{}. Hence differentiation is permitted. The identities \(K_\nu(t,t)=0\)\allowbreak{}, \(\partial_\zeta K_\nu(t,t)=1\)\allowbreak{} then give the displayed error differential equation and twice differentiability. If \(0\)\allowbreak{} belongs to the permitted interval, integrability of the majorants gives continuous \(e_P,e_P'\)\allowbreak{} there, and the differential equation with continuous coefficients gives the endpoint continuation. This constructs the solutions rather than presupposing an \(\infty\)\allowbreak{} boundary condition has a solution.

The change of variable in the first integral is

\begin{equation*}
\fitmath[0pt]{\frac{|d\zeta|}{|\zeta|^{1/2}}= \frac{\sqrt{z^2-1}}{z|\zeta(z)|}\,dz.}
\end{equation*}
Its density is \(O((z-1)^{-1/2})\)\allowbreak{} near 1 and \(O(z^{-2/3})\)\allowbreak{} at \(\infty\)\allowbreak{}. For \(z\ge2\)\allowbreak{}, the tail integral of (9) is bounded by \(C\nu^{-6}\int_z^\infty u^{-8}du=C\nu^{-6}z^{-7}/7\)\allowbreak{}. For \(1\le z\le2\)\allowbreak{}, its integral over \([z,2]\)\allowbreak{} is bounded by \(C\nu^{-6}\)\allowbreak{}, and the remaining tail has the same bound; since \(z^{-7}\ge2^{-7}\)\allowbreak{}, both are bounded by a larger constant times \(\nu^{-6}z^{-7}\)\allowbreak{}. In combination with (5),(13), this proves

\begin{equation*}
\fitmath[50pt]{|e_P(\zeta(z))|\le C(\nu z)^{-7}M(\nu^{2/3}\zeta(z)).}
\tag{14}
\end{equation*}
No sign estimate on a coefficient or evaluation of an integral constant was used.

For each fixed real \(\nu\ge1\)\allowbreak{}, the ordinary large-argument Bessel asymptotics identify these exact solutions as

\begin{equation*}
\fitmath[50pt]{\begin{gathered}
W_{\operatorname{Ai}}=\nu^{1/3}\left(\frac{1-z^2}{4\zeta}\right)^{1/4}J_\nu(\nu z),\\
 W_{-\operatorname{Bi}}=\nu^{1/3}\left(\frac{1-z^2}{4\zeta}\right)^{1/4}Y_\nu(\nu z).
\end{gathered}}
\tag{15}
\end{equation*}
Here is the normalization check in detail. The transformation from the Bessel equation is

\begin{equation*}
\fitmath[0pt]{W=(-\zeta')^{1/2}z^{1/2}v(\nu z) =\left(\frac{1-z^2}{\zeta}\right)^{1/4}v(\nu z);}
\end{equation*}
it solves (4) for \(v=J_\nu,Y_\nu\)\allowbreak{}, and multiplication by the constant \(\nu^{1/3}/\sqrt2\)\allowbreak{} gives the prefactors in (15). Writing \(F(z)=\tfrac23(-\zeta)^{3/2}\)\allowbreak{}, the Airy phase at \(\infty\)\allowbreak{} is \(\nu F(z)-\pi/4=\nu z-\nu\pi/2-\pi/4+o(1)\)\allowbreak{}, since \(F(z)=z-\pi/2+O(z^{-1})\)\allowbreak{} and \(\nu\)\allowbreak{} is fixed for this identification. By section 0, \(\operatorname{Ai}\)\allowbreak{} has cosine leading term and \(-\operatorname{Bi}\)\allowbreak{} has sine leading term for this phase. Both the Airy pair and the transformed Bessel pair in (15) have leading amplitude \(\pi^{-1/2}\nu^{-1/6}|\zeta|^{-1/4}\)\allowbreak{}: for the Bessel pair the extra factor is \(((z^2-1)/z^2)^{1/4}\to1\)\allowbreak{}. The shift \(\eta=O_\nu(z^{-4/3})\)\allowbreak{} changes the phase by \(O_\nu(z^{-1})\)\allowbreak{}, and the multiplier \((1+D\eta)^{-1/2}\)\allowbreak{} tends to 1. The error in (14) is \(o(M)\)\allowbreak{}. The difference between either constructed solution and its claimed Bessel expression solves the same second-order equation, so it is a constant linear combination of the two transformed Bessel solutions. After division by the common leading amplitude, a nonzero such combination is a nonzero sine-cosine combination plus \(o(1)\)\allowbreak{}, which cannot tend to zero (evaluate along sequences of fixed phase). Thus each difference vanishes. This proves (15); the fixed-order asymptotics perform only this exact identification, and the uniform estimates remain those already proved in (13).

\subsubsection*{3. Numbering the zeros and estimating the inverse phase}
Let \(\alpha(s)\)\allowbreak{} be the continuous phase of \(\operatorname{Ai}(s)-i\operatorname{Bi}(s)\)\allowbreak{}, normalized by \(\alpha(s)=\tfrac23(-s)^{3/2}-\pi/4+o(1)\)\allowbreak{} at \(-\infty\)\allowbreak{}. The Airy Wronskian gives

\begin{equation*}
\fitmath[50pt]{\alpha'(s)=-\frac1{\pi M(s)^2},\qquad \alpha(a_n)=\pi(n-1/2).}
\tag{16}
\end{equation*}
To justify the integer in the second identity, DLMF (9.9.6),(9.9.18) give the stronger statement \((2/3)|a_n|^{3/2}=\pi(n-1/4)+O(n^{-1})\)\allowbreak{}. Therefore \(\alpha(a_n)=\pi(n-1/2)+o(1)\)\allowbreak{} as \(n\to\infty\)\allowbreak{}. At each Airy zero, the real part of \(\operatorname{Ai}-i\operatorname{Bi}\)\allowbreak{} vanishes, so the phase is an odd multiple of \(\pi/2\)\allowbreak{}; hence the identity is exact for every sufficiently large integer \(n\)\allowbreak{}. Between consecutive Airy zeros the strictly monotone phase traverses exactly one such level, since any additional level would be another zero. This propagates the identity to every \(n\ge1\)\allowbreak{}.

Let \(\theta_\nu(x)\)\allowbreak{} be the continuous phase of \(J_\nu(x)+iY_\nu(x)\)\allowbreak{}, normalized by \(\theta_\nu(x)=x-\nu\pi/2-\pi/4+o(1)\)\allowbreak{} at \(\infty\)\allowbreak{}. The Wronskian \(J_\nu Y_\nu'-J_\nu'Y_\nu=2/(\pi x)\)\allowbreak{} gives \(\theta_\nu'>0\)\allowbreak{}. For each fixed \(\nu\)\allowbreak{}, DLMF (10.21.19) gives \(j_{\nu,n}=\pi(n+\nu/2-1/4)+O_\nu(n^{-1})\)\allowbreak{}. It fixes the phase level for all sufficiently large \(n\)\allowbreak{}, and strict monotonicity and consecutive zero ordering propagate it to all \(n\)\allowbreak{}, giving

\begin{equation*}
\fitmath[50pt]{\theta_\nu(j_{\nu,n})=\pi(n-1/2).}
\tag{17}
\end{equation*}
These phase identities are exact; no uniform fixed-order remainder is used.

In complex notation, set

\begin{equation*}
\fitmath[0pt]{\begin{gathered}
V=W_{\operatorname{Ai}}+iW_{-\operatorname{Bi}},\\
 V_0=(1+D\eta)^{-1/2}\bigl(\operatorname{Ai}(\nu^{2/3}S)-i\operatorname{Bi}(\nu^{2/3}S)\bigr).
\end{gathered}}
\end{equation*}
The norm of \(V_0\)\allowbreak{} is uniformly comparable to \(M(\nu^{2/3}\zeta)\)\allowbreak{}, since \(1+D\eta\in[1/2,3/2]\)\allowbreak{} and the shifted moduli are comparable. Equations (14),(15) give \(|V/V_0-1|\le C(\nu z)^{-7}\)\allowbreak{}. Increase \(T\)\allowbreak{} so this is less than \(1/4\)\allowbreak{}. The quotient lies in the disk \(|w-1|<1/4\)\allowbreak{}, where its principal argument has absolute value at most \(2|w-1|\)\allowbreak{}. Thus the difference of the continuous phases of \(V\)\allowbreak{} and \(V_0\)\allowbreak{} differs from this argument by a constant multiple of \(2\pi\)\allowbreak{} on the connected permitted interval. Their common normalization at \(\infty\)\allowbreak{} makes that multiple zero. Therefore

\begin{equation*}
\fitmath[50pt]{|\theta_\nu(\nu z)-\alpha(\nu^{2/3}S(z))|\le C(\nu z)^{-7}.}
\tag{18}
\end{equation*}
Let \(f_\nu(z)=\alpha(\nu^{2/3}S(z))\)\allowbreak{}. Since \(S'=\zeta'(1+D\eta)\)\allowbreak{}, (1),(6),(10),(16) yield

\begin{equation*}
\fitmath[50pt]{f_\nu'(z)\ge c\nu^{2/3}z^{-1/3}.}
\tag{19}
\end{equation*}
This differentiates only the explicitly defined approximate phase. It does not differentiate (18) or (14).

Put \(X=\nu z_0\)\allowbreak{}. For all sufficiently large \(X\)\allowbreak{}, the equation \(S(q)=\zeta(z_0)\)\allowbreak{} has a unique root in an interval

\begin{equation*}
\fitmath[50pt]{|q-z_0|\le L\nu^{-2}z_0^{-1}}
\tag{20}
\end{equation*}
with a fixed \(L\)\allowbreak{}. Here is the domain check for (20), including a buffer for later steps. For any fixed \(L>0\)\allowbreak{}, both the interval in (20) and its doubled interval \(I=[z_0-2L\nu^{-2}z_0^{-1},\,z_0+2L\nu^{-2}z_0^{-1}]\)\allowbreak{} have \(z\)\allowbreak{} comparable with \(z_0\)\allowbreak{} for all sufficiently large \(X\)\allowbreak{}, since their relative radii are at most \(2LX^{-2}\)\allowbreak{}. If \(z_0\ge2\)\allowbreak{}, \(I\subset(1,\infty)\)\allowbreak{} for large \(X\)\allowbreak{}. If \(z_0<2\)\allowbreak{}, the identity \(-\zeta(z_0)=\nu^{-2/3}|a_n|\ge\nu^{-2/3}|a_1|\)\allowbreak{} and the upper bound on \(-\zeta'\)\allowbreak{} in \([1,2]\)\allowbreak{} give \(z_0-1\ge c\nu^{-2/3}\)\allowbreak{}. The radius \(2L\nu^{-2}z_0^{-1}\)\allowbreak{} is at most \((z_0-1)/2\)\allowbreak{} for large \(X\)\allowbreak{}, because \(X<2\nu\)\allowbreak{} in this case. Also \(\nu z\ge X/2\ge T\)\allowbreak{} throughout \(I\)\allowbreak{}. At the endpoints of the inner interval (20), the changes in \(\zeta\)\allowbreak{} have magnitude at least \(cL\nu^{-2}z_0^{-4/3}\)\allowbreak{}, whereas \(|\eta|\le C\nu^{-2}z_0^{-4/3}\)\allowbreak{}. Choose a fixed \(L\)\allowbreak{} sufficiently large to bracket the target value. Strict monotonicity of \(S\)\allowbreak{} gives the root \(q\)\allowbreak{} and uniqueness throughout \(I\)\allowbreak{}. Increasing this fixed \(L\)\allowbreak{}, if needed, will also contain the Taylor point below in the inner interval; only afterwards is the fixed lower threshold on \(X\)\allowbreak{} chosen.

By (16), \(f_\nu(q)=\pi(n-1/2)\)\allowbreak{}. On \(I\)\allowbreak{}, (18) is at most \(CX^{-7}\)\allowbreak{}, while (19) is bounded below by \(c\nu X^{-1/3}\)\allowbreak{}. Take \(r=K\nu^{-1}X^{-20/3}\)\allowbreak{}, where \(K\)\allowbreak{} is a fixed constant large enough that \(cK>2C\)\allowbreak{}. The ratio of \(r\)\allowbreak{} to the available buffer \(L\nu^{-2}z_0^{-1}\)\allowbreak{} is \((K/L)X^{-17/3}\)\allowbreak{}, so \(q-r,q+r\in I\)\allowbreak{} for all sufficiently large \(X\)\allowbreak{}. Integrating (19) from \(q\)\allowbreak{} to these endpoints and applying (18) places \(\pi(n-1/2)\)\allowbreak{} strictly between \(\theta_\nu(\nu(q-r))\)\allowbreak{} and \(\theta_\nu(\nu(q+r))\)\allowbreak{}. Monotonicity and (17) identify the intervening root with the given label, and yield

\begin{equation*}
\fitmath[50pt]{|j_{\nu,n}-\nu q|\le C X^{-20/3}.}
\tag{21}
\end{equation*}
\subsubsection*{4. Inversion of the phase and the remaining orders}
The definitions of \(b_1,b_2\)\allowbreak{} and (1),(3) imply that these functions extend smoothly to 1 and satisfy \(|b_1|\le Cz^{-1}\)\allowbreak{}, \(|b_2|\le Cz^{-3}\)\allowbreak{}. For \(b_2\)\allowbreak{}, its three numerator terms have respective bounds \(Cz^{-4/3}z^{-2}\)\allowbreak{}, \(Cz^{-7/3}z^{-1}\)\allowbreak{}, and \(Cz^{-10/3}\)\allowbreak{}; division by \(|\zeta'|\ge cz^{-1/3}\)\allowbreak{} gives the asserted bound. Let \(\tau=z_0+\delta b_1(z_0)+\delta^2b_2(z_0)\)\allowbreak{}. Its displacement is at most \(C\delta z_0^{-1}\)\allowbreak{}, so the fixed \(L\)\allowbreak{} in (20) can be chosen to put \(\tau\)\allowbreak{} in the inner interval. The segment between \(q\)\allowbreak{} and \(\tau\)\allowbreak{} is then contained in \(I\)\allowbreak{}. Taylor's theorem with bounded derivatives from (1),(3) gives

\begin{equation*}
\fitmath[50pt]{S(\tau)-\zeta(z_0)=O(\delta^3 z_0^{-16/3}).}
\tag{22}
\end{equation*}
Specifically the coefficients of \(\delta,\delta^2\)\allowbreak{} vanish by the two definitions of \(b_1,b_2\)\allowbreak{}; the remaining terms are bounded by constant multiples of \(\delta^3|\zeta'''b_1^3|\)\allowbreak{}, \(\delta^3|\zeta''b_1b_2|\)\allowbreak{}, \(\delta^3|U_1''b_1^2|\)\allowbreak{}, \(\delta^3|U_1'b_2|\)\allowbreak{}, \(\delta^3|U_2'b_1|\)\allowbreak{}, and \(\delta^3|U_3|\)\allowbreak{}, with higher powers absorbed using \(\delta z_0^{-2}\le1\)\allowbreak{}. Every expression has the displayed bound. The mean value theorem and \(-S'\ge c z_0^{-1/3}\)\allowbreak{} then imply

\begin{equation*}
\fitmath[50pt]{\nu|q-\tau|\le C\nu^{-5}z_0^{-5}=CX^{-5}.}
\tag{23}
\end{equation*}
Combining (21),(23) proves \(|j_{\nu,n}-\mathcal J_{\nu,n}|\le CX^{-5}\)\allowbreak{} for all sufficiently large \(X\)\allowbreak{}.

To compare \(X\)\allowbreak{} with the indices, use \(|a_n|^{3/2}\asymp n\)\allowbreak{}, a direct consequence of the Airy zero asymptotic and the finitely many earlier zeros. The elementary inequalities

\begin{equation*}
\fitmath[0pt]{z-1-\pi/2\le F(z)<z}
\end{equation*}
and \(\nu F(z_0)=2|a_n|^{3/2}/3\)\allowbreak{}, together with \(z_0>1\)\allowbreak{}, show

\begin{equation*}
\fitmath[50pt]{c(\nu+n)\le X\le C(\nu+n).}
\tag{24}
\end{equation*}
Hence the integer pairs with bounded \(X\)\allowbreak{} are finite. Increasing the constant by the maximum of \((\nu+n)^5|j_{\nu,n}-\mathcal J_{\nu,n}|\)\allowbreak{} over that finite set extends the result to all \(\nu\ge1,n\ge1\)\allowbreak{}. This argument asserts finiteness, not numerical evaluation, of that maximum.

Finally, DLMF (10.21.19) at the single fixed order \(\nu=0\)\allowbreak{} gives

\begin{equation*}
\fitmath[0pt]{j_{0,n}=\beta_n+\frac1{8\beta_n}-\frac{31}{384\beta_n^3}+O(\beta_n^{-5})\quad(n\to\infty).}
\end{equation*}
The finitely many earlier \(n\)\allowbreak{} are absorbed into the same constant, and \(\beta_n\asymp n\)\allowbreak{}. This proves the claimed result including order zero.

\subsubsection*{5. Verification of the polynomial identities (8a)}
We give the coefficient calculation for (8a). On \(s\ne0\)
put \(u=s^3\), \(v=t/s^2\). For an integer \(k\ge0\) define

\begin{equation*}
\fitmath[0pt]{T_k f(v)=(v-1)(3k f(v)-2v f'(v)).}
\end{equation*}
The chain rule gives

\begin{equation*}
\fitmath[50pt]{\mathscr R_p(u^kf)=(3k/2-p)u^kf+u^{k+1}T_kf, \qquad T_{k+l}(fg)=(T_kf)g+f(T_lg).}
\tag{25}
\end{equation*}
Define the following polynomials in the one variable \(v\)\allowbreak{}:

\begin{equation*}
\fitmath[50pt]{\begin{aligned}
a&=10-6v,\\
b=T_1a&=-30+36v-6v^2,\\
c=T_2b&=180-324v+156v^2-12v^3,\\
d=T_3c&=-1620+3888v-3048v^2+816v^3-36v^4,\\
h=T_4d&=19440-58320v+63264v^2-29280v^3+5040v^4-144v^5,\\
i=T_5h&=-291600+1049760v-1454064v^2+959424v^3-298800v^4+36000v^5-720v^6,\\
B&=11050-19890v+9558v^2-750v^3,\\
C&=156539250-469617750v+509154660v^2-235394460v^3
       +40539690v^4-1216782v^5.
\end{aligned}}
\tag{26}
\end{equation*}
The polynomials in (8a), rewritten in these variables, are exactly

\begin{equation*}
\fitmath[50pt]{\begin{aligned}
P_1&=-5+au,\\
P_2&=-1600+50au-\tfrac54a^2u^2+Bu^3,\\
P_3&=-5398750+84000au-\tfrac{3675}{4}a^2u^2
 +(105B+\tfrac{35}{4}a^3)u^3-\tfrac{21}{4}aB u^4+Cu^5.
\end{aligned}}
\tag{27}
\end{equation*}
For instance (25) gives

\begin{equation*}
\fitmath[50pt]{\begin{aligned}
P_{1,1}&=10-\tfrac12au+bu^2,\\
P_{1,2}&=-30+\tfrac34au-\tfrac12bu^2+cu^3,\\
P_{1,3}&=120-\tfrac{15}{8}au+\tfrac54bu^2+du^4.
\end{aligned}}
\tag{28}
\end{equation*}
The first line of (8a) has both sides equal to \(15+2bu^2\)\allowbreak{}. The constant through cubic coefficients of both sides of its second line are, respectively,

\begin{equation*}
\fitmath[0pt]{14400,\quad -300a,\quad \tfrac{15}{4}a^2+100b,\quad -5ab.}
\end{equation*}
Its quartic coefficient identity is

\begin{equation*}
\fitmath[50pt]{2T_3 B=-5b^2+120d =-198900+477360v-374040v^2+100080v^3-4500v^4.}
\tag{29}
\end{equation*}
Set \(e=T_3B\)\allowbreak{}, \(f=T_4e\)\allowbreak{}, and \(g=T_5f\)\allowbreak{}. Formula (29) yields

\begin{equation*}
\fitmath[50pt]{e=-\tfrac52b^2+60d,\quad f=-5bc+60h,\quad g=-5(c^2+bd)+60i.}
\tag{30}
\end{equation*}
To make the higher derivative in the third line of (8a) explicit, (25) gives

\begin{equation*}
\fitmath[50pt]{\begin{aligned}
P_{2,1}={}&8000-175au+(50b+\tfrac52a^2)u^2
 +(-\tfrac12B-\tfrac52ab)u^3+eu^4,\\
P_{2,3}={}&336000-\tfrac{17325}{4}au
 +(\tfrac{4175}{2}b+30a^2)u^2
 +(-450c-\tfrac{295}{8}ab-\tfrac{15}{8}B)u^3\\
&+(50d+\tfrac{45}{4}(b^2+ac)+\tfrac54e)u^4
 +(-\tfrac{15}{2}bc-\tfrac52ad)u^5+gu^6.
\end{aligned}}
\tag{31}
\end{equation*}
Using (27), (28), and (31), the coefficients of \(u^0,\ldots,u^5\)\allowbreak{} on either side of the third line of (8a) are

\begin{equation*}
\fitmath[50pt]{\begin{array}{c|l}
0&80981250\\
1&-1008000a\\
2&168000b+\tfrac{33075}{4}a^2\\
3&-630B-3675ab-\tfrac{105}{2}a^3\\
4&210e+\tfrac{63}{4}aB+\tfrac{105}{2}a^2b\\
5&-\tfrac{21}{2}(ae+bB).
\end{array}}
\tag{32}
\end{equation*}
For the last coefficient, its left side is \(2T_5C\)\allowbreak{}. Its right side is

\begin{equation*}
\fitmath[0pt]{-21be+252g-1260bd-1890c^2 =\tfrac{105}{2}b^3-3780bd-3150c^2+15120i.}
\end{equation*}
In increasing powers \(v^0,\ldots,v^6\)\allowbreak{}, both are the polynomial with coefficient list

\begin{equation*}
\fitmath[50pt]{(-4696177500,\ 16906239000,\ -23411464020,\ 15438502800, -4804655940,\ 579723480,\ -12167820).}
\tag{33}
\end{equation*}
This verifies (8a) on \(s\ne0\). Since both sides are polynomials
in \(s,t\), the identities hold everywhere.

\section{Comparison of local and global Schur complements}\label{app:fact16}
Restricting a Schur complement and eliminating the regular sites
after restriction need not give the same matrix. The terms of the
difference correspond to paths that leave the larger rectangle
and return to the smaller one. We estimate their sum in terms of
the distance between the smaller rectangle and the complement of
the larger one.

\phantomsection\addcontentsline{toc}{subsection}{Statement}

Let \(\mathbb N=\{1,2,\ldots\}\)\allowbreak{}, let \(\mathcal K\subset\mathbb Z^2\)\allowbreak{} be arbitrary, and set \(\mathcal Z=\mathcal K\times\mathbb Z\times\mathbb N\)\allowbreak{}. For \(m\geq0\)\allowbreak{} integer, \(j_{m,n}\)\allowbreak{} denotes the \(n\)\allowbreak{}-th positive zero of the Bessel function \(J_m\)\allowbreak{}. For \(z=(k,\ell,n)\in\mathcal Z\)\allowbreak{}, define

\begin{equation*}
\fitmath[0pt]{\mu_z=(1+j_{|\ell|,n}^2)^{1/2},\quad d_z=\mu_z^2-(\omega\cdot k+\vartheta)^2,\quad \rho(z,z')=|k-k'|_2+|\ell-\ell'|,}
\end{equation*}
where \(\omega\in\mathbb R^2\)\allowbreak{}, \(\vartheta\in\mathbb R\)\allowbreak{}, and \(|\cdot|_2\)\allowbreak{} is Euclidean norm. Fix \(0<\Theta\leq1\)\allowbreak{}, \(0\leq\beta<1\)\allowbreak{}, and put

\begin{equation*}
\fitmath[0pt]{S=\{z\in\mathcal Z:|d_z|\leq\Theta\},\qquad R=\mathcal Z\setminus S.}
\end{equation*}
There is no spatial truncation. For \(\sigma\in\{0,2\}\)\allowbreak{}, let

\begin{equation*}
\fitmath[0pt]{H_\sigma=\{u:\sum_{z\in\mathcal Z}\mu_z^{2\sigma}|u_z|^2<\infty\}, \qquad \mathcal D_\sigma=\{u\in H_\sigma:(d_zu_z)_z\in H_\sigma\}.}
\end{equation*}
The diagonal operator \(\mathscr D u=(d_zu_z)_z\)\allowbreak{} has precisely this maximal domain. For \(I\subset\mathcal Z\)\allowbreak{}, let \(P_I\)\allowbreak{} be coordinate projection, \(H_{\sigma,I}=P_IH_\sigma\)\allowbreak{}, and \(\mathcal D_{\sigma,I}=\mathcal D_\sigma\cap H_{\sigma,I}\)\allowbreak{}. Write \(A_{IJ}=P_IAP_J\)\allowbreak{} and \(A[I,I]=A_{II}\)\allowbreak{} for compressions when defined. Empty subsets and their zero-dimensional spaces are allowed.

For \(r\geq0\)\allowbreak{} and a matrix \(A\)\allowbreak{} between coordinate subsets, extend its entries by zero to \(\mathcal Z\times\mathcal Z\)\allowbreak{} and define

\begin{equation*}
\fitmath[0pt]{|A|_r=\max_{\sigma\in\{0,2\}}\max\left\{ \sup_z\sum_{z'}w_{r,\sigma}(z,z')|A_{zz'}|, \ \sup_{z'}\sum_z w_{r,\sigma}(z,z')|A_{zz'}| \right\}, \quad w_{r,\sigma}(z,z')=(1+\rho(z,z'))^r (1+|n-n'|)^\beta(\mu_z/\mu_{z'})^\sigma .}
\end{equation*}
Let \(T\)\allowbreak{} be bounded and self-adjoint on \(H_0\)\allowbreak{}, assume \(\varepsilon_0=|T|_0<\Theta\)\allowbreak{}, and write \(\varepsilon_r=|T|_r\)\allowbreak{}; finiteness of each higher norm used below is an explicit hypothesis, with no smallness required there. Put \(q=\varepsilon_0/\Theta\in[0,1)\)\allowbreak{}. Boundedness of \(T\)\allowbreak{} on \(H_2\)\allowbreak{} follows from the displayed norm. A closed operator is called invertible when it is bijective from its specified domain onto its Hilbert space and has a bounded inverse into that Hilbert space.

Let \(B^+\subset\mathcal K\times\mathbb Z\)\allowbreak{} be any base set, and let

\begin{equation*}
\fitmath[0pt]{O^+=\{(k,\ell,n)\in\mathcal Z:(k,\ell)\in B^+\},\quad R^+=R\cap O^+,\quad S^+=S\cap O^+.}
\end{equation*}
Let \(J\subset S^+\)\allowbreak{}, and suppose \(L\geq0\)\allowbreak{} has the buffer property

\begin{equation*}
\fitmath[50pt]{\rho(z,y)\geq L \quad\hbox{for every }z\in J,\ y\in R\setminus O^+.}
\tag{A}
\end{equation*}
The assertion is vacuous if one of these sets is empty.

The regular operators

\begin{equation*}
\fitmath[0pt]{\begin{gathered}
\mathscr D_R+T_{RR}:\mathcal D_{\sigma,R}\longrightarrow H_{\sigma,R}, \\
 \mathscr D_{R^+}+T_{R^+R^+}:\mathcal D_{\sigma,R^+} \longrightarrow H_{\sigma,R^+}
\end{gathered}}
\end{equation*}
are invertible for both \(\sigma=0,2\)\allowbreak{}, with consistent inverses \(G_R,G_+\)\allowbreak{}. Define the bounded Schur operators

\begin{equation*}
\fitmath[0pt]{F=\mathscr D_S+T_{SS}-T_{SR}G_RT_{RS},\qquad F_+=\mathscr D_{S^+}+T_{S^+S^+}-T_{S^+R^+}G_+T_{R^+S^+},}
\end{equation*}
on the respective singular spaces, and let \(E_J=F[J,J]-F_+[J,J]\)\allowbreak{}. For \(r\geq0\)\allowbreak{} define

\begin{equation*}
\fitmath[0pt]{\Psi_r(q)=\sum_{m=2}^\infty m^{\max(r,1)}q^{m-1},\qquad \Psi_r(0)=0.}
\end{equation*}
For every \(s,p\geq0\)\allowbreak{} with \(\varepsilon_{s+p}<\infty\)\allowbreak{},

\begin{equation*}
\fitmath[50pt]{|E_J|_s\leq (1+2L)^{-p}\varepsilon_{s+p}\Psi_{s+p}(q).}
\tag{B1}
\end{equation*}
The constant in (B1) is exactly one. This holds with arbitrary infinite regular radial fibres and arbitrary \(\mathcal K,B^+,J\)\allowbreak{}, uniformly in their locations, in time cutoffs, and in \(\omega,\vartheta\)\allowbreak{} apart from the explicitly displayed norms and parameters. If \(R\setminus O^+=\varnothing\)\allowbreak{}, then \(E_J=0\)\allowbreak{}. If \(q=0\)\allowbreak{}, then \(T=0\)\allowbreak{} and \(E_J=0\)\allowbreak{}. For \(r\geq0\)\allowbreak{} and any \(q_*\in(0,1)\)\allowbreak{}, one may explicitly use

\begin{equation*}
\fitmath[0pt]{\Psi_r(q)\leq C_r(q_*)q\quad(0\leq q\leq q_*),\qquad C_r(q_*)=\sum_{m=2}^\infty m^{\max(r,1)}q_*^{m-2}<\infty .}
\end{equation*}
The path inequality responsible for the additional buffer power is the following. For any \(m\geq2\)\allowbreak{}, \(z_0,z_m\in J\)\allowbreak{}, \(z_1,\ldots,z_{m-1}\in R\)\allowbreak{}, set \(h_i=\rho(z_{i-1},z_i)\)\allowbreak{}. Then

\begin{equation*}
\fitmath[50pt]{(1+\rho(z_0,z_m))^s {\bf1}_{\{\exists j\in\{1,\ldots,m-1\}:z_j\notin O^+\}} \leq (1+2L)^{-p} m^{\max(s+p-1,0)} \sum_{a=1}^m(1+h_a)^{s+p}.}
\tag{B2}
\end{equation*}
Here \({\bf1}\)\allowbreak{} is the indicator, and all zero-exponent cases are included.

Fix separately either \(\sigma=0\)\allowbreak{} or \(\sigma=2\)\allowbreak{}. Suppose that the specific principal compression \(F_+[J,J]\)\allowbreak{} is invertible on \(H_{\sigma,J}\)\allowbreak{}, with \(\|(F_+[J,J])^{-1}\|_{H_{\sigma,J}\to H_{\sigma,J}}\leq K\)\allowbreak{}, where \(K>0\)\allowbreak{}. For any \(p\geq0\)\allowbreak{} with \(\varepsilon_p<\infty\)\allowbreak{} put

\begin{equation*}
\fitmath[0pt]{\delta_p=(1+2L)^{-p}\varepsilon_p\Psi_p(q).}
\end{equation*}
If \(K\delta_p<1\)\allowbreak{}, then \(F[J,J]\)\allowbreak{} is invertible on the same space and, with every norm in the next two formulas taken on that space,

\begin{equation*}
\fitmath[50pt]{\|(F[J,J])^{-1}\|\leq\frac{K}{1-K\delta_p},}
\tag{B3}
\end{equation*}

\begin{equation*}
\fitmath[50pt]{\|(F[J,J])^{-1}-(F_+[J,J])^{-1}\| \leq\frac{K^2\delta_p}{1-K\delta_p}.}
\tag{B4}
\end{equation*}
An \(H_0\)\allowbreak{} inverse hypothesis is not an \(H_2\)\allowbreak{} inverse hypothesis. When both resulting inverses exist, their actions agree on \(H_{2,J}\)\allowbreak{}.

Here are sufficient hypotheses that provide the particular local inverse used in (B3)--(B4). Define the full buffered and the hybrid local operators by

\begin{equation*}
\fitmath[0pt]{\mathscr H_+=(\mathscr D+T)[O^+,O^+],\qquad \mathscr H_{\rm hyb}=(\mathscr D+T)[J\cup R^+,J\cup R^+],}
\end{equation*}
with domains \(\mathcal D_{\sigma,O^+}\)\allowbreak{} and \(\mathcal D_{\sigma,J\cup R^+}\)\allowbreak{}, respectively. For each fixed \(\sigma=0,2\)\allowbreak{}, \(\mathscr H_+\)\allowbreak{} is invertible if and only if \(F_+\)\allowbreak{} is invertible; in that event

\begin{equation*}
\fitmath[50pt]{(\mathscr H_+^{-1})_{S^+S^+}=F_+^{-1}.}
\tag{C1}
\end{equation*}
The hybrid operator is invertible if and only if \(F_+[J,J]\)\allowbreak{} is invertible; in that event

\begin{equation*}
\fitmath[50pt]{(\mathscr H_{\rm hyb}^{-1})_{JJ}=(F_+[J,J])^{-1}.}
\tag{C2}
\end{equation*}
Thus \(\|\mathscr H_{\rm hyb}^{-1}\|\leq K\)\allowbreak{} supplies the required local inverse bound. Also, if \(S^+=J\)\allowbreak{}, then \(\|\mathscr H_+^{-1}\|\leq K\)\allowbreak{} supplies it. With extra singular sites in \(S^+\setminus J\)\allowbreak{}, no inference from the full buffered inverse alone to invertibility of its principal Schur compression is asserted.

For \(p>0\)\allowbreak{} the explicit sufficient buffer inequality

\begin{equation*}
\fitmath[50pt]{(1+2L)^p\geq2K\varepsilon_p\Psi_p(q)}
\tag{C3}
\end{equation*}
gives \(K\delta_p\leq1/2\)\allowbreak{} and hence the upper bound \(2K\)\allowbreak{} in (B3). More generally, consider any family of these data indexed by integers \(N\geq1\)\allowbreak{}, with fixed \(p>0\)\allowbreak{}, \(q_*\in(0,1)\)\allowbreak{}, \(c,\alpha,C_K,C_p>0\)\allowbreak{}, and real \(\kappa,\nu_p\)\allowbreak{}, satisfying

\begin{equation*}
\fitmath[0pt]{q_N\leq q_*,\quad L_N\geq cN^\alpha,\quad K_N\leq C_KN^\kappa,\quad \varepsilon_p(N)\leq C_pN^{\nu_p}.}
\end{equation*}
The local inverse bound with constant \(K_N\)\allowbreak{} on the chosen space is assumed at each scale. Set

\begin{equation*}
\fitmath[0pt]{C=C_KC_p(2c)^{-p}\Psi_p(q_*).}
\end{equation*}
Then

\begin{equation*}
\fitmath[50pt]{K_N\delta_p(N)\leq C N^{\kappa+\nu_p-\alpha p}.}
\tag{C4}
\end{equation*}
If \(\eta=\alpha p-\kappa-\nu_p>0\)\allowbreak{}, all integer \(N\geq\max\{1,(2C)^{1/\eta}\}\)\allowbreak{} satisfy \(K_N\delta_p(N)\leq1/2\)\allowbreak{}. In particular this sufficient bound is not implied merely by finiteness of moments at every scale without a growth estimate for \(\varepsilon_p(N)\)\allowbreak{}.

We work at a fixed parameter throughout. No continuity of the
coordinate projections is required.

\subsection*{Proof}\phantomsection\addcontentsline{toc}{subsection}{Proof}
We apply the regular inverse estimate of
\hyperref[app:fact07]{Appendix~G} on each of the two coordinate
sets. The difference of the resulting expansions gives the
dependence on the distance between the two boundaries.

\subsubsection*{1. Weighted estimates for the regular inverse}

For a fixed \(\sigma\)\allowbreak{}, conjugation by the diagonal \(\mu^\sigma\)\allowbreak{} identifies \(H_\sigma\)\allowbreak{} with unweighted \(\ell^2\)\allowbreak{}. The absolute row and column sums of the conjugated \(T\)\allowbreak{} are at most \(\varepsilon_0\)\allowbreak{}, because the additional radial weight is at least one. For completeness, if a matrix \(A\)\allowbreak{} has absolute row sums at most \(a\)\allowbreak{} and column sums at most \(b\)\allowbreak{}, then for a finitely supported vector \(v\)\allowbreak{},

\begin{equation*}
\fitmath[0pt]{\sum_z\left|\sum_{z'}A_{zz'}v_{z'}\right|^2 \leq a\sum_{z,z'}|A_{zz'}||v_{z'}|^2 \leq ab\sum_{z'}|v_{z'}|^2 .}
\end{equation*}
Density extends the inequality. It follows that \(\|T\|_{H_\sigma\to H_\sigma}\leq\varepsilon_0\)\allowbreak{}. Coordinate restrictions only decrease these row and column bounds.

The radial factor is submultiplicative:

\begin{equation*}
\fitmath[0pt]{1+|n-n''|\leq(1+|n-n'|)(1+|n'-n''|).}
\end{equation*}
The base factor has the same property with \(\rho\)\allowbreak{}, and the \(\mu\)\allowbreak{} ratios multiply exactly. Thus weighted absolute row sums of a product are bounded by the product of its two weighted row bounds: insert the intermediate coordinate, use the weight inequality, and sum the second factor first. Weighted column sums obey the product of the column bounds by summing the first factor first. Nonnegative sums justify these operations by monotone convergence, including on infinite sets. These observations also justify products of the rectangular zero-extended matrices used below.

On \(R^+\)\allowbreak{}, the inverse diagonal \(\mathscr D_{R^+}^{-1}\)\allowbreak{} is bounded in every displayed norm by \(\Theta^{-1}\)\allowbreak{}, and it maps \(H_{\sigma,R^+}\)\allowbreak{} into \(\mathcal D_{\sigma,R^+}\)\allowbreak{}. With \(B_+=\mathscr D_{R^+}^{-1}T_{R^+R^+}\)\allowbreak{}, both the low matrix norm and the \(H_\sigma\)\allowbreak{} operator norm are at most \(q<1\)\allowbreak{}. Consequently

\begin{equation*}
\fitmath[50pt]{G_+=\sum_{a=0}^{\infty}(-B_+)^a\mathscr D_{R^+}^{-1}}
\tag{P1}
\end{equation*}
converges in the low weighted row/column norm and on both Hilbert spaces, with norm at most \((\Theta-\varepsilon_0)^{-1}\)\allowbreak{}. One can see the matrix-norm convergence directly by summing the geometric majorants; each entry has an absolutely convergent sum, and the row and column norm of its tail is bounded by the corresponding geometric tail. The common entrywise series and \(H_2\subset H_0\)\allowbreak{} show consistency.

If \(u=G_+f\)\allowbreak{}, its bounded equation is \(u=\mathscr D_{R^+}^{-1}(f-T_{R^+R^+}u)\)\allowbreak{}. The right side lies in \(\mathcal D_{\sigma,R^+}\)\allowbreak{}, so \((\mathscr D_{R^+}+T_{R^+R^+})u=f\)\allowbreak{} on the stated domain. Any solution of the homogeneous equation on that domain obeys \((I+B_+)u=0\)\allowbreak{}, and hence is zero by the Neumann inverse. Maximal diagonal operators are closed: convergence of a vector and of its diagonal image implies the same coordinate identities in the limit. A bounded perturbation remains closed. This proves that (P1) is the actual inverse of the indicated closed operator, even for infinite \(R^+\)\allowbreak{}. The global \(G_R\)\allowbreak{} is given by \hyperref[app:fact07]{Appendix~G}, and has the same series with \(R\)\allowbreak{} in place of \(R^+\)\allowbreak{}.

On \(S\)\allowbreak{} and \(S^+\)\allowbreak{} the diagonal has norm at most \(\Theta\)\allowbreak{}. The product bounds therefore show that \(F,F_+\)\allowbreak{} are bounded on both indicated singular spaces. They also have finite low weighted matrix norm. No assertion that \(\mathcal D_\sigma\)\allowbreak{} is an ordinary spatial Sobolev domain on the full time lattice is needed.

\subsubsection*{2. Cancellation of paths in the two expansions}

Write \(U=T_{SR}G_RT_{RS}\)\allowbreak{} and \(U_+=T_{S^+R^+}G_+T_{R^+S^+}\)\allowbreak{}. For endpoints \(z_0,z_m\in J\)\allowbreak{}, the term with \(m\geq2\)\allowbreak{} factors of \(T\)\allowbreak{} in \(U[J,J]\)\allowbreak{} is the sum over \(z_1,\ldots,z_{m-1}\in R\)\allowbreak{} of

\begin{equation*}
\fitmath[50pt]{(-1)^{m-2} \frac{\prod_{i=1}^m T_{z_{i-1}z_i}} {\prod_{i=1}^{m-1}d_{z_i}}.}
\tag{P2}
\end{equation*}
The corresponding local expression restricts all intermediate vertices to \(R^+\)\allowbreak{}. Absolute low weighted row and column sums of the \(m\)\allowbreak{}-th global term, with the signs removed before all summations, are bounded by \(\varepsilon_0^m\Theta^{-(m-1)}=\varepsilon_0q^{m-1}\)\allowbreak{}. The sum over \(m\geq2\)\allowbreak{} is finite, and also bounds the local terms. Thus subtraction and cancellation of the common paths are legitimate with absolute convergence. The \(\mathscr D[J,J]\)\allowbreak{} and \(T[J,J]\)\allowbreak{} terms in \(F[J,J]\)\allowbreak{} and \(F_+[J,J]\)\allowbreak{} agree. It follows that \(E_J\)\allowbreak{} is the sum of the paths (P2) with at least one intermediate vertex in \(R\setminus O^+\)\allowbreak{}, with overall sign \((-1)^{m-1}\)\allowbreak{}.

For such a path choose any exiting intermediate vertex \(z_j\)\allowbreak{}. The triangle inequality and (A) give

\begin{equation*}
\fitmath[0pt]{\sum_{i=1}^{j}h_i\geq\rho(z_0,z_j)\geq L,\qquad \sum_{i=j+1}^{m}h_i\geq\rho(z_j,z_m)\geq L.}
\end{equation*}
Hence \(H:=\sum_{i=1}^m h_i\geq2L\)\allowbreak{} and \(\rho(z_0,z_m)\leq H\)\allowbreak{}. With \(r=s+p\)\allowbreak{},

\begin{equation*}
\fitmath[0pt]{(1+\rho(z_0,z_m))^s \leq (1+2L)^{-p}(1+H)^{s+p}.}
\end{equation*}
For the positive numbers \(a_i=1+h_i\)\allowbreak{}, one has \(1+H\leq\sum_i a_i\)\allowbreak{}. If \(0<r\leq1\)\allowbreak{}, subadditivity gives \((\sum_i a_i)^r\leq\sum_i a_i^r\)\allowbreak{}. If \(r\geq1\)\allowbreak{}, convexity applied to their average gives \((\sum_i a_i)^r\leq m^{r-1}\sum_i a_i^r\)\allowbreak{}. At \(r=0\)\allowbreak{}, the needed statement is \(1\leq m\)\allowbreak{}. For a path not exiting, the left side of (B2) is zero. These facts prove (B2) for all the stipulated exponents.

Along any path, independently of exiting,

\begin{equation*}
\fitmath[0pt]{\begin{gathered}
(1+|n_0-n_m|)^\beta \leq\prod_{i=1}^m(1+|n_{i-1}-n_i|)^\beta,\\
 (\mu_{z_0}/\mu_{z_m})^\sigma =\prod_{i=1}^m(\mu_{z_{i-1}}/\mu_{z_i})^\sigma.
\end{gathered}}
\end{equation*}
For a chosen edge \(a\)\allowbreak{} on the right side of (B2), place the base weight \((1+h_a)^r\)\allowbreak{} on that edge's \(T\)\allowbreak{} factor and use base weight zero on every other edge. Include the radial weight and the \(\mu\)\allowbreak{} ratio on every edge. The resulting nonnegative matrix on edge \(a\)\allowbreak{} has row and column bounds at most \(\varepsilon_r\)\allowbreak{}; the other edge matrices have bounds at most \(\varepsilon_0\)\allowbreak{}, for each fixed \(\sigma=0,2\)\allowbreak{}. Successive row summation of their product, beginning with the last edge, bounds it by \(\varepsilon_r\varepsilon_0^{m-1}\)\allowbreak{}. Successive column summation, beginning with the first edge, gives the same bound. Removing intermediate-coordinate or endpoint restrictions can only increase these nonnegative sums. Every denominator is at least \(\Theta\)\allowbreak{} in absolute value.

There are \(m\)\allowbreak{} choices of the high-weight edge. After the factor \(m^{\max(r-1,0)}\)\allowbreak{} in (B2), the total \(m\)\allowbreak{}-th contribution is bounded by

\begin{equation*}
\fitmath[50pt]{(1+2L)^{-p} m^{\max(r,1)}\varepsilon_r \varepsilon_0^{m-1}\Theta^{-(m-1)} = (1+2L)^{-p}m^{\max(r,1)}\varepsilon_rq^{m-1}.}
\tag{P3}
\end{equation*}
All estimates hold separately for both weighted row and weighted column sums and for both values of \(\sigma\)\allowbreak{}. Summing (P3) proves convergence in the high matrix norm and proves (B1). This is a single-high-norm estimate: no factor \(\varepsilon_r\)\allowbreak{} is inserted at a second edge.

If \(\varepsilon_0=0\)\allowbreak{}, every entry of \(T\)\allowbreak{} is zero because each weight is positive; the conclusion then follows directly without division by \(\varepsilon_0\)\allowbreak{}. The series defining \(\Psi_r\)\allowbreak{} converges for \(q<1\)\allowbreak{}, as a polynomial in \(m\)\allowbreak{} times a geometric sequence. For \(q\leq q_*\)\allowbreak{}, comparison of \(q^{m-1}\)\allowbreak{} with \(q q_*^{m-2}\)\allowbreak{} proves the stated explicit \(C_r(q_*)q\)\allowbreak{} bound, including \(q=0\)\allowbreak{}. If \(R\setminus O^+\)\allowbreak{} is empty, there are no exiting paths and \(E_J=0\)\allowbreak{}. This also covers \(J=\varnothing\)\allowbreak{}.

\subsubsection*{3. Transfer of the inverse estimate}

Apply (B1) with \(s=0\)\allowbreak{}. The weighted Schur bound in part 1 gives

\begin{equation*}
\fitmath[0pt]{\|E_J\|_{H_{\sigma,J}\to H_{\sigma,J}}\leq|E_J|_0\leq\delta_p}
\end{equation*}
for either fixed \(\sigma=0,2\)\allowbreak{}. Put \(A=F_+[J,J]\)\allowbreak{}. Under the local inverse hypothesis,

\begin{equation*}
\fitmath[0pt]{F[J,J]=A+E_J=A(I+A^{-1}E_J),\qquad \|A^{-1}E_J\|\leq K\delta_p<1.}
\end{equation*}
The Neumann series of the second factor shows

\begin{equation*}
\fitmath[0pt]{(A+E_J)^{-1}=(I+A^{-1}E_J)^{-1}A^{-1}, \qquad \|(A+E_J)^{-1}\|\leq K/(1-K\delta_p).}
\end{equation*}
The identity

\begin{equation*}
\fitmath[0pt]{(A+E_J)^{-1}-A^{-1}=-(A+E_J)^{-1}E_JA^{-1}}
\end{equation*}
then proves (B4). These are statements on the single Hilbert space on which the inverse of \(A\)\allowbreak{} was assumed. If both \(H_0\)\allowbreak{} and \(H_2\)\allowbreak{} inverses exist, a solution in \(H_2\)\allowbreak{} is an \(H_0\)\allowbreak{} solution for the same common bounded operator, so uniqueness on \(H_0\)\allowbreak{} proves consistency. This does not infer existence on \(H_2\)\allowbreak{} from existence on \(H_0\)\allowbreak{}.

\subsubsection*{4. The local inverse and its principal submatrices}

Fix \(\sigma\)\allowbreak{}, and let \(A_0\)\allowbreak{} denote either \(S^+\)\allowbreak{} or \(J\)\allowbreak{}; this auxiliary subset is distinct from the operator \(A\)\allowbreak{} in part 3. Work on \(H_{\sigma,R^+}\oplus H_{\sigma,A_0}\)\allowbreak{}. The diagonal is bounded on \(A_0\)\allowbreak{}, so the domain of the compressed full operator on \(R^+\cup A_0\)\allowbreak{} is precisely \(\mathcal D_{\sigma,R^+}\oplus H_{\sigma,A_0}\)\allowbreak{}. Its Schur operator is

\begin{equation*}
\fitmath[0pt]{F_{A_0}=\mathscr D_{A_0}+T_{A_0A_0} -T_{A_0R^+}G_+T_{R^+A_0}.}
\end{equation*}
For \(A_0=S^+\)\allowbreak{} this is \(F_+\)\allowbreak{}; for \(A_0=J\)\allowbreak{} it is \(F_+[J,J]\)\allowbreak{}, because compression of the two endpoint sets in the self-energy restricts only those endpoints.

On the displayed domain one has the exact factorization

\begin{equation*}
\fitmath[50pt]{\begin{pmatrix}
 \mathscr D_{R^+}+T_{R^+R^+}&T_{R^+A_0}\\
 T_{A_0R^+}&\mathscr D_{A_0}+T_{A_0A_0}
 \end{pmatrix}
 =
 \begin{pmatrix}I&0\\T_{A_0R^+}G_+&I\end{pmatrix}
 \begin{pmatrix}\mathscr D_{R^+}+T_{R^+R^+}&0\\0&F_{A_0}\end{pmatrix}
 \begin{pmatrix}I&G_+T_{R^+A_0}\\0&I\end{pmatrix}.}
\tag{P4}
\end{equation*}
The outer factors and their inverses, obtained by negating their off-diagonal entries, are bounded on the ambient Hilbert space. The right factor and its inverse preserve the domain: their added regular component belongs to \(\mathcal D_{\sigma,R^+}\)\allowbreak{} by the range property of \(G_+\)\allowbreak{}. Multiplication of (P4) is legitimate there, using \((\mathscr D_{R^+}+T_{R^+R^+})G_+=I\)\allowbreak{} on the regular Hilbert space and \(G_+(\mathscr D_{R^+}+T_{R^+R^+})=I\)\allowbreak{} on its domain. It follows that invertibility is equivalent to that of \(F_{A_0}\)\allowbreak{}, since the regular diagonal factor is already invertible. If the full inverse is bounded, the inverse of the middle factor is bounded by multiplication with the two bounded outer factors, so this also proves the bounded-inverse part of the converse.

Inverting the factors gives the \(A_0A_0\)\allowbreak{} corner equal to \(F_{A_0}^{-1}\)\allowbreak{}. A coordinate projection has norm at most one on either \(H_\sigma\)\allowbreak{}. Consequently an inverse bound \(K\)\allowbreak{} for the full compressed operator bounds that Schur inverse by \(K\)\allowbreak{}. This proves (C1)--(C2), including the \(S^+=J\)\allowbreak{} sufficient condition and the hybrid sufficient condition for arbitrary \(J\)\allowbreak{}.

To see why a principal submatrix requires a separate hypothesis,
consider the following example on \(\mathbb C^2\).
For \(0<t<\Theta/2\) take

\begin{equation*}
\fitmath[0pt]{D_0=-tI,\quad T_0=t\begin{pmatrix}1&1\\1&1\end{pmatrix}.}
\end{equation*}
Both sites are singular. The interaction \(T_0\) is positive
semidefinite and its absolute row and column sums are \(2t<\Theta\).
The matrix \(D_0+T_0=\begin{pmatrix}0&t\\t&0\end{pmatrix}\)
has inverse norm \(1/t\), while each one-coordinate compression
is zero. This elementary matrix example illustrates why, if
\(S^+\setminus J\ne\varnothing\), the existence of
\(\mathscr H_+^{-1}\) alone cannot justify the use of
\((F_+[J,J])^{-1}\) by a general compression argument.

\subsubsection*{5. Dependence on the scale}

Inequality (C3), whose left side is strictly positive, implies \(K(1+2L)^{-p}\varepsilon_p\Psi_p(q)\leq1/2\)\allowbreak{}; this proves its conclusion even if \(\varepsilon_p\Psi_p(q)=0\)\allowbreak{}. For the scale family, \(\Psi_p\)\allowbreak{} is nondecreasing on \([0,1)\)\allowbreak{}, all of its series coefficients being nonnegative. Also \(1+2L_N\geq2cN^\alpha\)\allowbreak{}. Substitution into the definition of \(\delta_p(N)\)\allowbreak{} yields

\begin{equation*}
\fitmath[0pt]{K_N\delta_p(N)\leq C_KN^\kappa(2cN^\alpha)^{-p}C_pN^{\nu_p}\Psi_p(q_*) = C N^{\kappa+\nu_p-\alpha p}.}
\end{equation*}
This proves (C4). If \(\eta>0\)\allowbreak{} and \(N\geq\max\{1,(2C)^{1/\eta}\}\)\allowbreak{}, then \(CN^{-\eta}\leq1/2\)\allowbreak{}, proving the threshold statement. The geometric condition on the two boxes must be checked separately.

The factor \(2L\) comes from the portions of a path before and
after its visit to an omitted site. The estimate is linear in
the high moment because we put the high weight on a single
interaction. In Appendix~\ref{app:fact02} the inverse needed here
is obtained by induction at the smaller scale.

\section{Frequency selection for a fixed family of projections}\label{app:fact17}
We first choose the coordinate projections independently of the
frequency and the shift. Thus each of the corresponding operators
has a fixed form domain. We estimate the volume of the exceptional
set in the three parameters and then cover its sections in the shift
variable by intervals.

\phantomsection\addcontentsline{toc}{subsection}{Statement}
\subsubsection*{1. The family of projections and the exceptional sets}
Let \(D\) be the open unit disk in \(\mathbb R^2\), and \(L\)
the nonnegative Dirichlet Laplacian on \(D\). Write
\(\mathbb T^2=(\mathbb R/(2\pi\mathbb Z))^2\).
For integers \(\nu\ge0\), \(n\ge1\), let \(j_{\nu,n}\) be the
\(n\)-th positive zero of \(J_\nu\).
In \(L^2(\mathbb T^2\times D)\) we use normalized Haar measure
on \(\mathbb T^2\) and the complex orthonormal basis
\(e^{ik\cdot\phi}\psi_{\ell,n}(x)\), \(k\in\mathbb Z^2\),
\(\ell\in\mathbb Z\), \(n\in\mathbb N=\{1,2,\ldots\}\).
Here \(\psi_{\ell,n}\) is the normalized Dirichlet eigenfunction
with eigenvalue \(j_{|\ell|,n}^2\). Put

\begin{equation*}
\fitmath[0pt]{\begin{gathered}
\mu _{\ell ,n}^{2} = 1+j_{|\ell |,n}^{2},\\
K_{N} = \{k\in \mathbb Z^{2}: |k|_{\infty}\le N\}, r_{N}=(2N+1)^{2},\\
Z_{N} = K_{N}\times \mathbb Z\times\mathbb N,
\end{gathered}}
\end{equation*}
where \(N\ge 0\)\allowbreak{} is an integer. Both angular signs and every radial index are retained in the ambient space. For \(z=(k,\ell ,n)\)\allowbreak{}, write \(\mu _{z}=\mu _{\ell ,n}\)\allowbreak{}. The norms \(|\cdot |_{\infty}\)\allowbreak{} and \(\| \cdot \| _{1}\)\allowbreak{} on real vectors are the maximum and sum norms, respectively; \(\| \cdot \| _{\infty}\)\allowbreak{} on functions denotes the essential supremum.

Let \(J=[a,b]\)\allowbreak{}, \(a<b\)\allowbreak{}, \(W=b- a\)\allowbreak{}, \(A=\max (|a|,|b|)\)\allowbreak{}, \(B=1+A\)\allowbreak{}, and

\begin{equation*}
\fitmath[0pt]{\Omega _{J} = \{\omega =\rho (1,\alpha): 1\le \rho \le 2, \alpha \in J\}.}
\end{equation*}
Here \(|\Omega_J|=3W/2\). Let
\(U:\Omega_J\to L^\infty(\mathbb T^2\times D;\mathbb R)\)
be independent of the shift \(\theta\). Write
\(u(\rho,\alpha)=U(\rho(1,\alpha))\) and suppose that

\begin{equation*}
\fitmath[50pt]{\begin{gathered}
\| u(\rho ,\alpha)\| _{\infty}\le M,\\
\| u(\rho ,\alpha)- u(\rho ',\alpha)\| _{\infty}\le M_{r} |\rho - \rho '|,\\
\| u(\rho ,\alpha)- u(\rho ,\alpha ')\| _{\infty}\le M_{a} |\alpha - \alpha '|,\\
\kappa =1- 6MM_{r}>0.
\end{gathered}}
\tag{1.1}
\end{equation*}
Here \(M,M_r,M_a\) are finite nonnegative constants. We allow
different Lipschitz bounds along and across rays. If \(U\) has
Lipschitz constant \(L_U\) in the \(\ell^1\) distance of the
frequency plane, one may take \(M_r=BL_U\) and \(M_a=2L_U\).
Conversely (1.1) gives the frequency Lipschitz constant

\begin{equation*}
\fitmath[50pt]{L_{\omega}=M_{r}+B M_{a}.}
\tag{1.2}
\end{equation*}
Let \(F=\{I_{1},\ldots ,I_{m}\}\)\allowbreak{}, \(m\ge 0\)\allowbreak{}, be a fixed finite family of coordinate subsets of \(Z_{N}\)\allowbreak{}. Each I may be empty, finite, or infinite; no I depends on \(\omega\)\allowbreak{} or \(\theta\)\allowbreak{}. On \(H_{I}=\ell ^{2}(I)\)\allowbreak{} define

\begin{equation*}
\fitmath[50pt]{\begin{gathered}
D_{I}=\{v\in H_{I}: \sum _{z\in I} \mu _{z}^{4} |v_{z}|^{2}<\infty\},\\
V_{I}=\{v\in H_{I}: \sum _{z\in I} \mu _{z}^{2} |v_{z}|^{2}<\infty\},\\
p_{I}[v]=\sum _{z\in I} \mu _{z}^{2} |v_{z}|^{2},\\
H_{I}(\omega ,\theta)v = (\mu _{z}^{2}- (\omega \cdot k+\theta)^{2})v_{z}\\
+3 P_{I} M_{U(\omega)^{2}}P_{I} v, v\in D_{I}.
\end{gathered}}
\tag{1.3}
\end{equation*}
Projections and coefficient maps in (1.3) are understood inside \(L^{2}(\mathbb T^{2}\times D)\)\allowbreak{}. The differential expression for the diagonal part is
\((\omega\cdot\partial_\phi+i\theta)^2+L+1\).
On the mode \(e^{ik\cdot\phi}\psi_{\ell,r}\) its eigenvalue is
\(\mu_z^2-(\omega\cdot k+\theta)^2\), in agreement with (1.3). All spaces and spectral assertions here are complex. Arbitrary I and nonzero \(\theta\)\allowbreak{} need not preserve the real-valued subspace.

For nonempty I put \(d_I(\omega,\theta)=\operatorname{dist}(0,\operatorname{spec}H_I(\omega,\theta))\). For \(I=\varnothing\)\allowbreak{} set \(d_{I}=+\infty\)\allowbreak{}; the zero-dimensional operator is invertible, with inverse norm zero. Invertibility means bijectivity from the specified operator domain onto its Hilbert space, with bounded inverse into that Hilbert space. Every inverse norm in the proposition is this \(L^{2}\)\allowbreak{} operator norm. Put

\begin{equation*}
\fitmath[0pt]{d_{\ast}(\omega ,\theta)=\min _{I\in F}d_{I}(\omega ,\theta).}
\end{equation*}
The minimum over the empty family is \(+\infty\). If \(m=0\)\allowbreak{} or all I are empty, every bad set is empty and every actual bad-center/site count is zero (upper-bound expressions need not vanish when \(m>0\)). Otherwise \(d_{\ast}\)\allowbreak{} is finite and continuous. For \(X>0\)\allowbreak{} and \(\varepsilon >0\)\allowbreak{} set

\begin{equation*}
\fitmath[0pt]{B_{X}(\varepsilon)=\{(\omega ,\theta)\in \Omega _{J}\times [- X,X]: d_{\ast}(\omega ,\theta)\le \varepsilon\}.}
\end{equation*}
Fix \(T\ge 1\)\allowbreak{} and \(0<\delta \le 1\)\allowbreak{}, and define

\begin{equation*}
\fitmath[50pt]{\begin{gathered}
S=T+1, Q=BN+S, \Lambda =2(2BN+S),\\
D_{F}=(2048/\pi ^{2}) m W S r_{N} (Q^{2}+2)/\kappa ,\\
h=\delta /(2\Lambda).
\end{gathered}}
\tag{1.4}
\end{equation*}
Here \(D_F\) is a scalar. Lebesgue measure is taken in the original
coordinates \((\omega_1,\omega_2,\theta)\), or \((\omega_1,\omega_2)\)
for subsets of the frequency plane.

\textbf{Proposition.} The following assertions hold.

(i) For each fixed \(I\) the operator (1.3) is self-adjoint,
bounded below and has compact resolvent, with common operator
domain \(D_I\) and form domain \(V_I\). For fixed
\(\alpha\in J\) and \(\eta\in\mathbb R\), the forms of

\begin{equation*}
\fitmath[0pt]{A_{I}(\rho ;\alpha ,\eta)=\rho ^{- 2} H_{I}(\rho (1,\alpha),\rho \eta)}
\end{equation*}
obey, for \(1\le s<t\le 2\)\allowbreak{},

\begin{equation*}
\fitmath[50pt]{q_{t}[v]\le q_{s}[v]- (\kappa /4)(t- s)\| v\| ^{2}.}
\tag{1.5}
\end{equation*}
The eigenvalues, ordered with multiplicities, obey the same inequality. For fixed \(|\eta |\le X\)\allowbreak{} the number of branches ever meeting \([-\varepsilon,\varepsilon]\) is at most

\begin{equation*}
\fitmath[50pt]{\begin{gathered}
C_{N}(\alpha ,\eta ;\varepsilon)\\
=\sum _{k\in K_{N}} Q_{sq}(4(k_{1}+\alpha k_{2}+\eta)^{2}+4\varepsilon - 1)\\
\le (16/\pi ^{2})r_{N}((BN+X)^{2}+\varepsilon),
\end{gathered}}
\tag{1.6}
\end{equation*}
where \(Q_{sq}(R)=\#\{(p,q)\in\mathbb N^2:
(\pi^2/4)(p^2+q^2)\le R\}\). We count only existing branches
when \(I\) is finite, and none for \(I=\varnothing\).
The inverse image of \([-\varepsilon,\varepsilon]\) under each
rescaled branch is a closed interval, possibly empty or a singleton,
of length at most \(8\varepsilon/\kappa\).

(ii) For every \(X>0\)\allowbreak{} and \(\varepsilon >0\)\allowbreak{},

\begin{equation*}
\fitmath[50pt]{|B_{X}(\varepsilon)|_{3} \le  \min \{3WX, (1024/\pi ^{2}) m W X \varepsilon  r_{N}((BN+X)^{2}+\varepsilon)/\kappa\}.}
\tag{1.7}
\end{equation*}
In particular \(|B_S(2\delta)|_3\le\delta D_F\).
On \(\Omega_J\times[-S,S]\),

\begin{equation*}
\fitmath[50pt]{\begin{gathered}
|d_{\ast}(\omega ,\theta)- d_{\ast}(\omega ',\theta ')|\\
\le (\Lambda N+6M L_{\omega})\| \omega - \omega '\| _{1} + \Lambda |\theta - \theta '|,
\end{gathered}}
\tag{1.8}
\end{equation*}
when at least one family member is nonempty. Thus the \(\alpha\)\allowbreak{}-Lipschitz constant is needed for measurability and joint continuity, while the volume and complexity constants depend on U only through \(\kappa\)\allowbreak{}. No spatial dimension factor or hidden finite radial cutoff occurs.

(iii) Define the length of the open widened section by

\begin{equation*}
\fitmath[0pt]{g(\omega)=|\{\theta \in [- S,S]:d_{\ast}(\omega ,\theta)<2\delta\}|_{1}.}
\end{equation*}
For every \(\zeta >0\)\allowbreak{} the set

\begin{equation*}
\fitmath[0pt]{G_{\zeta}=\{\omega \in \Omega _{J}:g(\omega)\le \delta D_{F}/\zeta\}}
\end{equation*}
is compact and \(|\Omega _{J}\setminus G_{\zeta}|_{2}\le \zeta\)\allowbreak{}. Its complement \(E_{\zeta}=\Omega _{J}\setminus G_{\zeta}\)\allowbreak{} is relatively open. For every \(\omega \in G_{\zeta}\)\allowbreak{} the set

\begin{equation*}
\fitmath[0pt]{B_{\omega}=\{\theta \in [- T,T]:d_{\ast}(\omega ,\theta)\le \delta\}}
\end{equation*}
has a cover by at most

\begin{equation*}
\fitmath[50pt]{C_{F}(\zeta)=\lfloor 2D_{F} \Lambda /\zeta \rfloor}
\tag{1.9}
\end{equation*}
closed intervals, each of length \(h=\delta /(2\Lambda)\le \delta\)\allowbreak{}, lying in \([-S,S]\). The interiors of these chosen intervals are disjoint. Their union lies in \(\{\theta \in [- S,S]:d_{\ast}(\omega ,\theta)\le 3\delta /2\}\)\allowbreak{}, and hence in the open widened section \(\{d_{\ast}<2\delta\}\)\allowbreak{}. If the right side of (1.9) is zero, \(B_{\omega}\)\allowbreak{} is empty. This is a bound on a covering number, not an assertion that \(B_{\omega}\)\allowbreak{} itself has finitely many connected components.

(iv) For \(k_{0} \in \mathbb Z^{2}\)\allowbreak{} let \(I+k_{0}=\{(k+k_{0},\ell ,n):(k,\ell ,n)\in I\}\)\allowbreak{}. Define the same operator on this translated, finite-time index set. Multiplication \(E_{k_{0}}v=e^{ik_{0}\cdot \phi}v\)\allowbreak{} gives the exact domain-preserving identity

\begin{equation*}
\fitmath[50pt]{\begin{gathered}
E_{k_{0}}^{\ast} H_{I+k_{0}}(\omega ,\theta _{0}) E_{k_{0}}\\
= H_{I}(\omega ,\theta _{0}+\omega \cdot k_{0}).
\end{gathered}}
\tag{1.10}
\end{equation*}
For an integer \(L\ge 1\)\allowbreak{} suppose

\begin{equation*}
\fitmath[50pt]{\min _{h'\in \mathbb Z^{2}, 0<|h'|_\infty \le 2L}|\omega \cdot h'| > h.}
\tag{1.11}
\end{equation*}
If \(\omega\notin E_\zeta\), then for every
\(\theta_0\in\mathbb R\) there are at most \(C_F(\zeta)\)
distinct \(k_0\in K_L\) for which
\(\theta_0+\omega\cdot k_0\in[-T,T]\) and some \(I\in F\)
has \(H_{I+k_0}(\omega,\theta_0)\) noninvertible or its inverse
of norm at least \(\delta^{-1}\). The bound holds for any translate
of \(K_L\), uniformly in \(\theta_0\).

(v) The arithmetic separation hypothesis can be imposed by a measure estimate at one finite scale. The set where (1.11) fails has frequency area at most

\begin{equation*}
\fitmath[50pt]{\min \{3W/2, 128 B L h\}.}
\tag{1.12}
\end{equation*}
Consequently (iv) holds outside a Borel set of area at most
\(\zeta+128BLh\). We can also use the compact set

\begin{equation*}
\fitmath[0pt]{G_{\zeta}\cap \{\omega \in \Omega _{J}: \min _{0<|h'|_\infty \le 2L}|\omega \cdot h'|\ge 2h\},}
\end{equation*}
on which (iv) holds with complementary area at most
\(\zeta+256BLh\). Alternatively suppose \(0<\gamma\le1\),
\(b_d>1\), and
\(|\omega\cdot h'|\ge\gamma|h'|_\infty^{-b_d}\)
for all \(0\ne h'\in\mathbb Z^2\). This implies (1.11) whenever
\(h<\gamma(2L)^{-b_d}\). The arithmetic condition defines a
closed set whose complement in the chart has area at most
\(64B\gamma(1+1/(b_d-1))\). Its intersection with \(G_\zeta\)
is compact with complementary area at most
\(\zeta+64B\gamma(1+1/(b_d-1))\).

(vi) Here is the local-site specialization. Fix \(R\ge 1\)\allowbreak{}, \(0<\Theta \le 1\)\allowbreak{}, \(N\ge 0\)\allowbreak{} an integer, and use the fixed complete-radial family

\begin{equation*}
\fitmath[50pt]{\begin{gathered}
F_{N,R}=\{I_{c}:c\in \mathbb Z, |c|\le R+N\},\\
I_{c}=K_{N}\times \{\ell \in \mathbb Z:|\ell - c|\le N\}\times\mathbb N,\\
m_{R}=2\lfloor R+N \rfloor+1,\\
T_{R}=2\pi R+2+2BN.
\end{gathered}}
\tag{1.13}
\end{equation*}
Apply (1.4) and (iii) with \(m=m_R\), \(T=T_R\). Write
\(S_R,Q_R,\Lambda_R,D_R,h_R\) for the resulting constants
and \(G_{N,R,\zeta}\) for the compact set obtained. In particular
\(h_R=\delta/(2\Lambda_R)\). The set also depends on
\(\delta,\zeta,U,J\). For \(\theta_0\in\mathbb R\) and
\(z=(k,\ell,n)\in\mathbb Z^2\times\mathbb Z\times\mathbb N\) put

\begin{equation*}
\fitmath[0pt]{\begin{gathered}
\tau _{z}=\theta _{0}+\omega \cdot k,\\
d_{z}=1+j_{|\ell |,n}^{2}- \tau _{z}^{2}.
\end{gathered}}
\end{equation*}
We call \(z\) bad in the local \(L^2\) sense at low radius if

\begin{equation*}
\fitmath[0pt]{|\ell |+n\le R, |d_{z}|\le \Theta ,}
\end{equation*}
and there exist \(k_0\in\mathbb Z^2\) and \(c\in\mathbb Z\)
with \(|k_0-k|_\infty\le N\), \(|c-\ell|\le N\) such that
\(H_{I_c+k_0}(\omega,\theta_0)\) is noninvertible or has inverse
norm at least \(\delta^{-1}\). The index \(c\) then belongs to
the range used in \(F_{N,R}\). The operators retain all radial
indices and the domains of (1.3).

For any integer \(L\ge1\), \(q\in\mathbb Z^2\),
\(\theta_0\in\mathbb R\), and fixed \((\ell,n)\) with
\(|\ell|+n\le R\), if \(\omega\in G_{N,R,\zeta}\) and

\begin{equation*}
\fitmath[50pt]{\min _{0<|h'|_\infty \le 2(L+N)}|\omega \cdot h'|>h_{R},}
\tag{1.14}
\end{equation*}
the number of \(k\in q+K_L\) for which \((k,\ell,n)\) is bad
in this sense is at most

\begin{equation*}
\fitmath[50pt]{K_{\mathrm{loc}}=r_{N} \lfloor 2D_{R} \Lambda _{R}/\zeta \rfloor.}
\tag{1.15}
\end{equation*}
All low-radius bad sites in that time window consequently number at most \(\lfloor R \rfloor^{2} K_{\mathrm{loc}}\)\allowbreak{}. These bounds hold simultaneously for every q and \(\theta _{0}\)\allowbreak{} on the same frequency set. The angular-center multiplicity is included in \(m_{R}\)\allowbreak{} in \(D_{R}\)\allowbreak{}; the nearby-time multiplicity is \(r_{N}\)\allowbreak{} in (1.15). One may impose (1.14) on a compact good set with complementary area at most \(\zeta\)\allowbreak{}+256 \(B(L+N) h_{R}\)\allowbreak{}, by requiring the minimum to be \(\ge 2h_{R}\)\allowbreak{}. Alternatively the closed Diophantine condition of (v) suffices when \(h_{R}<\gamma [2(L+N)]^{- b_{d}}\)\allowbreak{}, with the complementary-area bound of (v).

These are bounds for the defined local \(L^{2}\)\allowbreak{} criterion. They do not state that every diagonally singular site, or every site bad for a stronger tame inverse criterion, satisfies this local \(L^{2}\)\allowbreak{} criterion.

(vii) The bounds are polynomial and uniform in the large time window once (1.14) is imposed. With \(H=R+N+1\)\allowbreak{}, one has the exact bound

\begin{equation*}
\fitmath[50pt]{K_{\mathrm{loc}}\le (4096/\pi ^{2}) m_{R} W S_{R} r_{N}^{2}(Q_{R}^{2}+2)\Lambda _{R}/(\kappa \zeta),}
\tag{1.16}
\end{equation*}
and the coarser bound

\begin{equation*}
\fitmath[50pt]{K_{\mathrm{loc}}\le C_{B} (W/\kappa) (N+1)^{4} H^{5} \zeta ^{- 1},}
\tag{1.17}
\end{equation*}
where one may take

\begin{equation*}
\fitmath[0pt]{\begin{gathered}
c_{S}=2\pi +3+2B, c_{Q}=B+c_{S}, c_{\Lambda}=2(2B+c_{S}),\\
C_{B}=(131072/\pi ^{2})c_{S} c_{\Lambda}(c_{Q}^{2}+2).
\end{gathered}}
\end{equation*}
For example, for every integer \(N\ge 1\)\allowbreak{} let \(R_{N}\le C_{R} N^{a}\)\allowbreak{} with \(R_{N}\ge 1\)\allowbreak{} and \(a\ge 0\)\allowbreak{}, and let \(1\le L_{N}\le C_{L} N^{\chi}\)\allowbreak{} be integers, with \(C_{R},C_{L}\ge 1\)\allowbreak{} and \(\chi \ge 0\)\allowbreak{}. Put \(p=\max (a,1)\)\allowbreak{}, \(\chi '=\max (\chi ,1)\)\allowbreak{}, \(\zeta _{N}=\zeta _{\ast}N^{- s}\)\allowbreak{}, \(\delta _{N}=\delta _{\ast}N^{- \tau}\)\allowbreak{}, where \(\zeta _{\ast}>0\)\allowbreak{}, \(s>0\)\allowbreak{}, \(0<\delta _{\ast}\le 1\)\allowbreak{} and \(\tau \ge 0\)\allowbreak{}. Assume all given \(U_{N}\)\allowbreak{} have the stated bounds with their own constants and \(\kappa _{N}=1- 6M_{N} M_{r,N}\ge \kappa _{0}>0\)\allowbreak{}. The chart J is fixed for the entire family. Then

\begin{equation*}
\fitmath[50pt]{\begin{gathered}
K_{\mathrm{loc}}(N)\le 16 C_{B}(W/\kappa _{0})(C_{R}+2)^{5} \zeta _{\ast}^{- 1}\\
N^{4+5p+s}.
\end{gathered}}
\tag{1.18}
\end{equation*}
The finite-scale compact good sets have complementary area at most

\begin{equation*}
\fitmath[50pt]{\zeta _{\ast}N^{- s}+32(C_{L}+1)\delta _{\ast}N^{\chi '- \tau - 1}.}
\tag{1.19}
\end{equation*}
Under the fixed Diophantine condition of (v), (1.14) holds for all \(N\ge 1\)\allowbreak{} provided

\begin{equation*}
\fitmath[50pt]{\tau +1\ge b_{d}\chi ', \delta _{\ast}<8B\gamma [2(C_{L}+1)]^{- b_{d}}.}
\tag{1.20}
\end{equation*}
Neither (1.18) nor its constant depends on \(\delta _{\ast}\)\allowbreak{}, \(\tau\)\allowbreak{}, \(L_{N}\)\allowbreak{}, q or \(\theta _{0}\)\allowbreak{}. For dyadic \(N_{j}=2^j N_0\)\allowbreak{}, \(N_{0}\ge 1\)\allowbreak{} integer, if \(\tau +1>\chi '\)\allowbreak{}, the intersection of the finite-scale compact good sets has complementary area at most

\begin{equation*}
\fitmath[50pt]{\begin{gathered}
\zeta _{\ast}N_{0}^{- s}/(1- 2^{- s})\\
+32(C_{L}+1)\delta _{\ast}N_{0}^{- (\tau +1- \chi ')}/(1- 2^{- (\tau +1- \chi ')}).
\end{gathered}}
\tag{1.21}
\end{equation*}
If this is less than \(|\Omega_J|\), the intersection has positive
area. We require the hypotheses on \(U_N\) throughout \(\Omega_J\)
at each scale.

\subsection*{Proof}\phantomsection\addcontentsline{toc}{subsection}{Proof}
\subsubsection*{2. Common domains, spectral flow and the count in (i)}
The disk coefficient realization and identification of the Dirichlet graph domain are given by \hyperref[app:fact07]{Appendix~G}. \hyperref[app:fact13]{Appendix~M} supplies the compact Dirichlet form embedding, the min-max principle in this setting, and the comparison

\begin{equation*}
\fitmath[50pt]{\#\{(\ell ,n):j_{|\ell |,n}^{2}\le Y\} \le  Q_{sq}(Y)}
\tag{2.1}
\end{equation*}
for every real Y, counting both angular signs. In particular only finitely many disk coordinates have \(\mu ^{2}\)\allowbreak{} below any fixed bound. We give the extension to arbitrary fixed coordinate subsets and to the shift explicitly.

On \(H_{I}\)\allowbreak{} let \(P_{I}^{\operatorname{diag}}\)\allowbreak{} be the diagonal operator \(\mu _{z}^{2}\)\allowbreak{} on \(D_{I}\)\allowbreak{} (this notation is distinct from the orthogonal coordinate projection \(P_{I}\)\allowbreak{}). It is self-adjoint and positive by the coefficient description of its adjoint: testing the adjoint relation on individual coordinates forces the vector \((\mu_z^2v_z)_z\) to lie in \(H_{I}\)\allowbreak{}, which is exactly membership in \(D_{I}\)\allowbreak{}. Its form is \(p_{I}\)\allowbreak{} on \(V_{I}\)\allowbreak{}. Finite-support vectors prove density of \(V_{I}\)\allowbreak{} and \(D_{I}\)\allowbreak{}. The weighted norm \(p_{I}^{1/2}\)\allowbreak{} is complete. Moreover

\begin{equation*}
\fitmath[0pt]{\sum _{z\in I:\mu _{z}^{2}>Y}|v_{z}|^{2} \le  Y^{-1}p_{I}[v] (Y>0),}
\end{equation*}
and the complementary coordinate space is finite dimensional, since \(k\in K_{N}\)\allowbreak{}. Finite-coordinate subsequence extraction followed by this uniform tail estimate proves that \(V_{I}\)\allowbreak{} embeds compactly into \(H_{I}\)\allowbreak{}. These arguments also cover finite-dimensional nonempty I.

The time diagonal in (1.3) is bounded for every fixed (\(\omega\)\allowbreak{},\(\theta\)\allowbreak{}), and \(W_{I}(\omega)=3P_{I} M_{U(\omega)^{2}} P_{I}\)\allowbreak{} is bounded, self-adjoint, and nonnegative, with norm at most 3\(M^{2}\)\allowbreak{}. Thus the form of \(H_{I}\)\allowbreak{} is closed and lower bounded on \(V_{I}\)\allowbreak{}: adding [\(\max _{k\in K_{N}}(\omega \cdot k+\theta)^{2}\)\allowbreak{}+1]\(\| v\| ^{2}\)\allowbreak{} gives a form norm equivalent to \(p_{I}^{1/2}\)\allowbreak{}. Its associated operator has compact resolvent by the compact-form principle used in \hyperref[app:fact13]{Appendix~M}. Its domain is exactly \(D_{I}\)\allowbreak{}. Indeed, if the form at v is represented by an \(H_{I}\)\allowbreak{} vector, subtracting the bounded time and potential terms represents \(p_{I}(v,.)\)\allowbreak{} by an \(H_{I}\)\allowbreak{} vector, so \((\mu_z^2v_z)_z \in H_{I}\)\allowbreak{}. Conversely every \(v\in D_{I}\)\allowbreak{} represents the form by the vector in (1.3). This also identifies the operator as the displayed bounded perturbation of \(P_{I}^{\operatorname{diag}}\)\allowbreak{}; the domains do not depend on \(\omega\)\allowbreak{},\(\theta\)\allowbreak{}. The empty space has all assertions with the stated zero-dimensional conventions.

Fix \(\alpha\in J\) and \(\eta\in\mathbb R\).
Put \(a_k=k_1+\alpha k_2+\eta\), \(u_\rho=u(\rho,\alpha)\).
The form of \(A_{I}(\rho ;\alpha ,\eta)\)\allowbreak{} is

\begin{equation*}
\fitmath[50pt]{\begin{gathered}
q_{\rho}[v]=\rho ^{-2}(p_{I}[v]+3\| u_{\rho} v\| ^{2})\\
- \sum _{z\in I}a_{k}^{2}|v_{z}|^{2}.
\end{gathered}}
\tag{2.2}
\end{equation*}
Here multiplication and its norm are in the physical \(L^{2}\)\allowbreak{} realization; the vector v may have support in any I. For \(1\le s<t\le 2\)\allowbreak{}, subtraction gives

\begin{equation*}
\fitmath[50pt]{\begin{gathered}
q_{t}[v]- q_{s}[v]\\
=(t^{-2}- s^{-2})(p_{I}[v]+3\| u_{s} v\| ^{2})\\
+3t^{-2}\int (u_{t}^{2}- u_{s}^{2})|v|^{2}\\
\le - (t- s)(s+t)/(s^{2}t^{2}) p_{I}[v]\\
+6MM_{r} t^{-2}(t- s)\| v\| ^{2}\\
\le - (t- s)t^{-2}((s+t)/s^{2}- 6MM_{r})\| v\| ^{2}\\
\le - (\kappa /4)(t- s)\| v\| ^{2}.
\end{gathered}}
\tag{2.3}
\end{equation*}
The last step uses \((s+t)/s^{2}\ge 1\)\allowbreak{}, \(t^{2}\le 4\)\allowbreak{}, and \(p_{I}[v]\ge \| v\| ^{2}\)\allowbreak{}. This argument requires only the stated Lipschitz bound, not a Banach-valued derivative of u. Inserting (2.3) in the min-max formula proves (1.5) for the ordered eigenvalues \(\lambda _{j}(\rho)\)\allowbreak{} of \(A_{I}\)\allowbreak{}, including at multiple eigenvalues. In finite dimension use only \(1\le j\le \dim H_{I}\)\allowbreak{}.

For completeness these ordered branches are continuous. First use \(H_{I}(\rho (1,\alpha),\rho \eta)=P_{I}^{\operatorname{diag}}+W_{I}(\rho)- \rho ^{2} \operatorname{diag}(a_{k}^{2})\)\allowbreak{}. Its difference between t and s extends to a bounded operator of norm at most

\begin{equation*}
\fitmath[0pt]{[6MM_{r}+4 \max _{k\in K_{N}}a_{k}^{2}]|t- s|.}
\end{equation*}
The two min-max comparisons bound the difference of each ordered eigenvalue of \(H_{I}\)\allowbreak{} by this number. Multiplication of the j-th branch by \(\rho ^{-2}\)\allowbreak{} gives \(\lambda _{j}\)\allowbreak{}; it is Lipschitz on [1,2] because that branch of \(H_{I}\)\allowbreak{} is bounded on this compact interval. An unbounded difference of two scaled operators has not been assigned an operator norm.

At \(\rho =2\)\allowbreak{} nonnegativity of \(W_{I}\)\allowbreak{} gives

\begin{equation*}
\fitmath[50pt]{A_{I}(2) \ge  (1/4)P_{I}^{\operatorname{diag}}- \operatorname{diag}(a_{k}^{2}).}
\tag{2.4}
\end{equation*}
The comparison operator on the right is diagonal on I. Its number of eigenvalues \(\le \varepsilon\)\allowbreak{} is at most the corresponding count on \(Z_{N}\)\allowbreak{}, which, by (2.1), is at most

\begin{equation*}
\fitmath[0pt]{\sum _{k\in K_{N}}Q_{sq}(4a_{k}^{2}+4\varepsilon - 1).}
\end{equation*}
Min-max implies the same upper bound for the number of eigenvalues of \(A_{I}(2)\)\allowbreak{} that are \(\le \varepsilon\)\allowbreak{}. If \(\lambda _{j}\)\allowbreak{} enters \([-\varepsilon,\varepsilon]\) at any \(\rho\)\allowbreak{}, (2.3) implies \(\lambda _{j}(2)\le \varepsilon\)\allowbreak{}, so every entering branch is in that finite endpoint list. For \(Y\le 0\)\allowbreak{}, \(Q_{sq}(Y)=0\)\allowbreak{}; for \(Y>0\)\allowbreak{} each counted p,q is at most \(\lfloor (2/\pi)\sqrt{} Y \rfloor\)\allowbreak{}. Hence \(Q_{sq}(Y)\le (4/\pi ^{2})\max (Y,0)\)\allowbreak{}. Since \(|a_{k}|\le BN+X\)\allowbreak{} for \(|\eta |\le X\)\allowbreak{}, summing gives (1.6).

Finally, the inverse image of \([-\varepsilon,\varepsilon]\) under a continuous strictly decreasing branch is a closed interval, possibly empty or a singleton. If \(s<t\)\allowbreak{} belong to it, (2.3) gives \((\kappa /4)(t- s)\le 2\varepsilon\)\allowbreak{}. Its length is therefore at most 8\(\varepsilon\)\allowbreak{}/\(\kappa\)\allowbreak{}. This completes (i).

\subsubsection*{3. Joint continuity and the volume estimate in (ii)}
We first establish the continuity needed for integration. For \(\omega\)\allowbreak{},\(\omega\)\allowbreak{}'\(\in \Omega _{J}\)\allowbreak{} write \(\rho =\omega _{1}\)\allowbreak{}, \(\rho '=\omega _{1}'\)\allowbreak{}, \(\alpha =\omega _{2}/\omega _{1}\)\allowbreak{}, \(\alpha '=\omega _{2}'/\omega _{1}'\)\allowbreak{}. The exact identity

\begin{equation*}
\fitmath[0pt]{\alpha - \alpha '=[(\omega _{2}- \omega _{2}')- \alpha '(\omega _{1}- \omega _{1}')]/\omega _{1}}
\end{equation*}
and \(\omega _{1}\ge 1\)\allowbreak{} imply \(|\alpha - \alpha '|\le |\omega _{2}- \omega _{2}'|+A|\omega _{1}- \omega _{1}'|\)\allowbreak{}. Moving first along a radial line and then in \(\alpha\)\allowbreak{} inside \([1,2]\times J\) gives

\begin{equation*}
\fitmath[50pt]{\begin{gathered}
\| U(\omega)- U(\omega ')\| _{\infty}\\
\le (M_{r}+A M_{a})|\omega _{1}- \omega _{1}'|+M_{a}|\omega _{2}- \omega _{2}'|\\
\le L_{\omega}\| \omega - \omega '\| _{1}.
\end{gathered}}
\tag{3.1}
\end{equation*}
This proves that (1.2) is sufficient; optimality of that constant is not required. Conversely, the chart increments at fixed \(\alpha\)\allowbreak{} have \(\ell ^{1}\)\allowbreak{} frequency length \((1+|\alpha |)|\rho - \rho '|\le B|\rho - \rho '|\)\allowbreak{}, and those at fixed \(\rho\)\allowbreak{} have length \(\rho |\alpha - \alpha '|\le 2|\alpha - \alpha '|\)\allowbreak{}, proving the alternative bounds in \S{}1.

For \(|\theta |,|\theta '|\le S\)\allowbreak{} and \(k\in K_{N}\)\allowbreak{}, the numbers \(t_{k}=\omega \cdot k+\theta\)\allowbreak{} and \(t_{k}'=\omega '\cdot k+\theta '\)\allowbreak{} have absolute values at most 2BN+S. Thus

\begin{equation*}
\fitmath[50pt]{\begin{gathered}
|t_{k}^{2}- (t_{k}')^{2}|\le \Lambda (N\| \omega - \omega '\| _{1}+|\theta - \theta '|),\\
\| W_{I}(\omega)- W_{I}(\omega ')\| \le 6M L_{\omega}\| \omega - \omega '\| _{1}.
\end{gathered}}
\tag{3.2}
\end{equation*}
The operator difference on the common domain extends boundedly with norm at most the right side of (1.8). Min-max bounds the difference of every pair of equally numbered eigenvalues by that same norm. Taking absolute values and then the infimum over the eigenvalue index proves the corresponding bound for \(d_{I}\)\allowbreak{}. (For nonempty finite-dimensional I the index set is finite.) Taking the minimum over the finite nonempty members of F preserves this Lipschitz bound. The identical argument with S replaced by any finite X proves continuity on every compact \(\theta\)\allowbreak{} window. Consequently \(B_{X}(\varepsilon)\)\allowbreak{} is compact, including when it is empty.

Consider the one-to-one change of variables

\begin{equation*}
\fitmath[50pt]{(\rho ,\alpha ,\eta) \mapsto (\omega _{1},\omega _{2},\theta)=(\rho ,\rho \alpha ,\rho \eta).}
\tag{3.3}
\end{equation*}
Its Jacobian determinant is \(\rho ^{2}\)\allowbreak{}. The inverse image of \(\Omega_J\times[-X,X]\) is \(\{1\le\rho\le2,\ \alpha\in J,\ |\rho\eta|\le X\}\), contained in \([1,2]\times J\times[-X,X]\). If \(d_{I}(\rho (1,\alpha),\rho \eta)\le \varepsilon\)\allowbreak{}, the scaled spectral distance is \(\le \varepsilon /\rho ^{2}\le \varepsilon\)\allowbreak{}. For each fixed (\(\alpha\)\allowbreak{},\(\eta\)\allowbreak{}), (i) therefore bounds the one-dimensional measure of the bad \(\rho\)\allowbreak{} set for this I by

\begin{equation*}
\fitmath[50pt]{(128/\pi ^{2}) \varepsilon  r_{N}((BN+X)^{2}+\varepsilon)/\kappa .}
\tag{3.4}
\end{equation*}
Sum over the \(m\) members and use \(\rho^2\le4\).
Integration over \(J\times[-X,X]\), of area \(2WX\), gives the
second bound in (1.7) with coefficient \(1024/\pi^2\).
The first is the volume \(|\Omega_J|\cdot2X=3WX\), since the
Jacobian of \((\rho,\alpha)\mapsto(\rho,\rho\alpha)\) is \(\rho\)
and \(\int_1^2\rho\,d\rho=3/2\). Now \(X=S\),
\(\varepsilon=2\delta\) and \(\delta\le1\) give
\(|B_S(2\delta)|_3\le\delta D_F\). Only the radial Lipschitz bound
enters (3.4). The angular bound gives measurability and joint
continuity. Empty members and the empty family contribute zero.
This proves (ii).

\subsubsection*{4. The compact frequency set and the interval cover in (iii)}
If the family has no nonempty member, g is identically zero, \(G_{\zeta}=\Omega _{J}\)\allowbreak{}, and \(B_{\omega}\)\allowbreak{} is empty. The empty cover proves every assertion in (iii), including when \(m=0\)\allowbreak{} and \(D_{F}=0\)\allowbreak{}. Hence suppose some member is nonempty; then \(m\ge 1\)\allowbreak{} and \(D_{F}>0\)\allowbreak{}. Joint continuity of \(d_{\ast}\)\allowbreak{} was proved in \S{}3.

For every sequence \(\omega_j\to\omega\) in \(\Omega_J\) and
each \(\theta\in[-S,S]\),

\begin{equation*}
\fitmath[50pt]{1_{d_{\ast}(\omega ,\theta)<2\delta} \le  \liminf _{j} 1_{d_{\ast}(\omega _{j},\theta)<2\delta}.}
\tag{4.1}
\end{equation*}
Indeed, when the left side is one, continuity and the strict inequality make every sufficiently late indicator on the right equal to one; when it is zero the inequality holds by nonnegativity. Fatou's lemma on the fixed interval \([-S,S]\) gives \(g(\omega)\le \liminf _{j} g(\omega _{j})\)\allowbreak{}. Thus g is lower semicontinuous on \(\Omega _{J}\)\allowbreak{}. Its sublevel \(G_{\zeta}\)\allowbreak{} is relatively closed and hence compact, since \(\Omega _{J}\)\allowbreak{} is the continuous image of the compact rectangle \([1,2]\times J\). Its strict superlevel \(E_{\zeta}\)\allowbreak{} is relatively open.

Fubini's theorem and (ii), applied to the measurable strict sublevel, give

\begin{equation*}
\fitmath[50pt]{\begin{gathered}
\int _{\Omega _{J}}g(\omega)d\omega\\
= |\{(\omega ,\theta)\in \Omega _{J}\times [- S,S]:d_{\ast}(\omega ,\theta)<2\delta\}|_{3}\\
\le  |B_{S}(2\delta)|_{3} \le  \delta D_{F}.
\end{gathered}}
\tag{4.2}
\end{equation*}
The threshold \(a=\delta D_{F}/\zeta\)\allowbreak{} is positive. On \(E_{\zeta}\)\allowbreak{} one has \(g>a\)\allowbreak{}, so \(a|E_{\zeta}|_{2}\le \int g\le \delta D_{F}\)\allowbreak{}, yielding \(|E_{\zeta}|_{2}\le \zeta\)\allowbreak{}. This proof is valid for every \(\zeta >0\)\allowbreak{}; if \(a\ge 2S\)\allowbreak{}, \(E_{\zeta}\)\allowbreak{} is empty because \(g\le 2S\)\allowbreak{}.

Fix \(\omega\in G_\zeta\). For \(j\in\mathbb Z\) put
\(C_j=[jh,(j+1)h]\), \(h=\delta/(2\Lambda)\).
Retain the cells meeting \(B_\omega\). Since \(B_\omega\subset[-T,T]\),
there are finitely many. At a grid point in \(B_\omega\) both
adjacent cells may be retained, since their interiors are disjoint.
Choose \(t_j\in C_j\cap B_\omega\) in each retained cell.
We have \(\Lambda\ge2S\ge4\) and \(\delta\le1\), so
\(h\le1/8<1\). Thus every \(\theta\in C_j\) satisfies

\begin{equation*}
\fitmath[50pt]{\begin{gathered}
|\theta |\le T+h<S, |\theta - t_{j}|\le h,\\
d_{\ast}(\omega ,\theta)\le d_{\ast}(\omega ,t_{j})+\Lambda h\le 3\delta /2<2\delta .
\end{gathered}}
\tag{4.3}
\end{equation*}
In particular the entire closed cell lies in the prescribed enlarged window and in the open widened section. If \(n_{\omega}\)\allowbreak{} is the number of retained cells, finite additivity of length (cell overlaps are only endpoints) gives

\begin{equation*}
\fitmath[0pt]{\begin{gathered}
n_{\omega} h = |\bigcup _{j \mathrm{retained}}C_{j}|_{1}\\
\le g(\omega)\le \delta D_{F}/\zeta .
\end{gathered}}
\end{equation*}
Thus \(n_\omega\le 2D_F\Lambda/\zeta\), which gives (1.9) since \(n_\omega\) is an integer. If the integer part of the bound is zero, \(B_\omega\) is empty. The strict margin in (4.3) suffices also for a singleton, for either endpoint \(\pm T\) and for \(d_*=\delta\). The argument does not require a bound on the number of components of \(B_\omega\). This proves (iii).

\subsubsection*{5. Translation and arithmetic separation in (iv)--(v)}
For \(I\subset Z_N\), multiplication by \(e^{ik_0\cdot\phi}\)
is a unitary map \(E_{k_0}:H_I\to H_{I+k_0}\). It leaves the
spatial indices unchanged and maps \(D_I,V_I\) isometrically
onto \(D_{I+k_0},V_{I+k_0}\), respectively. At \((k,\ell,n)\),
conjugating the diagonal at time index \(k+k_0\) gives

\begin{equation*}
\fitmath[50pt]{\begin{gathered}
\mu _{\ell ,n}^{2}- (\omega \cdot (k+k_{0})+\theta _{0})^{2}\\
=\mu _{\ell ,n}^{2}- (\omega \cdot k+(\theta _{0}+\omega \cdot k_{0}))^{2}.
\end{gathered}}
\tag{5.1}
\end{equation*}
The coordinate projections satisfy \(P_{I+k_{0}}E_{k_{0}}=E_{k_{0}}P_{I}\)\allowbreak{}. Multiplication by \(U(\omega)^{2}\)\allowbreak{} commutes with multiplication by \(e^{ik_{0}\cdot \phi}\)\allowbreak{}, even when U depends on \(\phi\)\allowbreak{}. Conjugating the compressed potential therefore gives 3\(P_{I} M_{U(\omega)^{2}} P_{I}\)\allowbreak{}. Together with the domain identity and (5.1), this proves (1.10) as an identity of closed operators, not only of their entries. It involves no angular translation of U.

For a nonempty I, the self-adjoint spectral decomposition from (i) gives the following exact equivalence:

\begin{equation*}
\fitmath[50pt]{\begin{gathered}
H_{I} \text{ is } \mathrm{invertible} \text{ with } \| H_{I}^{-1}\| <\delta ^{-1}\\
\text{ if and only if } d_{I}>\delta .
\end{gathered}}
\tag{5.2}
\end{equation*}
To justify the inverse statement on its domain, if \(d_{I}>0\)\allowbreak{}, division by each nonzero eigenvalue defines a bounded inverse of norm 1/\(d_{I}\)\allowbreak{}. The resulting vector belongs to \(D(H_{I})\)\allowbreak{}, because multiplying its spectral coefficients by the eigenvalues gives the original square-summable data. Conversely a bounded inverse implies distance at least the reciprocal of its norm. Compact resolvent ensures that \(d_{I}=0\)\allowbreak{} is a zero eigenvalue, hence prevents invertibility. This also proves that equality \(d_{I}=\delta\)\allowbreak{} corresponds to inverse norm exactly \(\delta ^{-1}\)\allowbreak{}. For the empty space (5.2) agrees with the conventions \(d_{I}=+\infty\)\allowbreak{} and inverse norm zero.

For each \(k_{0}\)\allowbreak{} counted in (iv), (1.10) and (5.2) show that the single number \(t_{k_{0}}=\theta _{0}+\omega \cdot k_{0}\)\allowbreak{} belongs to \(B_{\omega}\)\allowbreak{}. By (iii) it lies in one of at most \(C_{F}(\zeta)\)\allowbreak{} closed intervals of length h. Two distinct centers in \(K_{L}\)\allowbreak{} have difference \(v\in \mathbb Z^{2}\)\allowbreak{} with \(0<|v|_\infty \le 2L\)\allowbreak{}; under (1.11),

\begin{equation*}
\fitmath[50pt]{|t_{k_{0}}- t_{k_{0}'}|=|\omega \cdot (k_{0}- k_{0}')|>h.}
\tag{5.3}
\end{equation*}
By (5.3) no two such numbers can lie in the same covering
interval. This gives the bound \(C_F(\zeta)\), since the cover
already concerns the minimum over \(I\in F\). For centers
\(k_0\in q+K_L\) write \(k_0=q+j\) and replace \(\theta_0\)
by \(\theta_0+\omega\cdot q\). The same argument applies to
\(j\in K_L\) for this shift. This proves (iv).

We prove (v). The region \(\Omega_J\) is contained in
\([-2B,2B]^2\). For \(0\ne v\in\mathbb Z^2\) put
\(r=|v|_\infty\) and take \(i\) with \(|v_i|=r\). Holding the
other coordinate fixed, the strip \(|\omega\cdot v|\le t\)
has length at most \(2t/r\) in direction \(i\). The range in
the other direction has length at most \(4B\). Thus, for \(t>0\),

\begin{equation*}
\fitmath[50pt]{|\{\omega \in \Omega _{J}:|\omega \cdot v|\le t\}|_{2}\le 8Bt/r.}
\tag{5.4}
\end{equation*}
The same estimate holds with a strict inequality. There are exactly \((2r+1)^{2}- (2r- 1)^{2}=8r\)\allowbreak{} integer vectors of maximum norm r. For an integer \(L\ge 1\)\allowbreak{}, summing (5.4) with \(t=h\)\allowbreak{} for \(1\le r\le 2L\)\allowbreak{} gives

\begin{equation*}
\fitmath[50pt]{\begin{gathered}
|\{\omega \in \Omega _{J}:\min _{0<|v|_\infty \le 2L}|\omega \cdot v|\le h\}|_{2}\\
\le  \sum _{r=1}^{2L}(8r)(8Bh/r)=128BLh.
\end{gathered}}
\tag{5.5}
\end{equation*}
Intersecting with \(\Omega _{J}\)\allowbreak{} gives also the bound 3W/2, proving (1.12). The finite minimum in (5.5) is continuous. Its strict superlevel \(\{\min >h\}\)\allowbreak{} is relatively open, so its intersection with the compact \(G_{\zeta}\)\allowbreak{} is Borel; the complementary area is at most \(\zeta\)\allowbreak{}+128BLh. Its closed superlevel \(\{\min \ge 2h\}\)\allowbreak{} is compact after intersection with \(G_{\zeta}\)\allowbreak{}. Because \(h>0\)\allowbreak{}, \(\min \ge 2h\)\allowbreak{} implies \(\min >h\)\allowbreak{}. Applying (5.4) with \(t=2h\)\allowbreak{} to its strict complement gives area at most \(\zeta\)\allowbreak{}+256BLh. Boundary equalities cause no separation loss on this compact good set.

For the alternative condition define

\begin{equation*}
\fitmath[0pt]{D_{\gamma ,b_{d}}=\{\omega \in \Omega _{J}: |\omega \cdot v|\ge \gamma |v|_\infty ^{-b_{d}} \text{ for } \text{ every } v\in \mathbb Z^{2}\{0\}\}.}
\end{equation*}
It is closed as a countable intersection of closed sets. Its complement is a countable union of strips with thresholds \(t=\gamma r^{-b_{d}}\)\allowbreak{}. Countable subadditivity, (5.4), and the shell count give

\begin{equation*}
\fitmath[50pt]{\begin{gathered}
|\Omega _{J}\setminus D_{\gamma ,b_{d}}|_{2}\\
\le 64B\gamma  \sum _{r=1}^{\infty} r^{-b_{d}}\\
\le 64B\gamma (1+\int _{1}^{\infty}x^{-b_{d}}dx)\\
=64B\gamma (1+1/(b_{d}- 1)).
\end{gathered}}
\tag{5.6}
\end{equation*}
For \(0<|v|_\infty \le 2L\)\allowbreak{}, membership in \(D_{\gamma ,b_{d}}\)\allowbreak{} gives \(|\omega \cdot v|\ge \gamma (2L)^{-b_{d}}>h\)\allowbreak{} under the displayed strict condition in (v). Intersecting with \(G_{\zeta}\)\allowbreak{} preserves compactness and adds at most \(\zeta\)\allowbreak{} to the complementary area. This proves (v).

\subsubsection*{6. The multiplicity estimate in (vi)}
We first establish the spatial upper estimate needed to control the effective shift. For every integer \(\nu \ge 0\)\allowbreak{} and \(n\ge 1\)\allowbreak{},

\begin{equation*}
\fitmath[50pt]{j_{\nu ,n}^{2}\le 4\pi ^{2}n^{2}+4\nu ^{2}\le 4\pi ^{2}(n+\nu)^{2}.}
\tag{6.1}
\end{equation*}
Here is a variational proof, included to avoid invoking an additional Bessel-zero bound. In the angular sector \(e^{i\nu \vartheta}\)\allowbreak{}, write a radial test function on \(1/2<r<1\)\allowbreak{} as \(v(r)=r^{-1/2}f(r)\)\allowbreak{}, where \(f\in H_0^1((1/2,1))\), and extend it by zero to \(r\le 1/2\)\allowbreak{}. It belongs to the Dirichlet disk form domain. Omitting the common angular normalization, its \(L^{2}\)\allowbreak{} norm is \(\int_{1/2}^1|f|^2\,dr\). Expanding the radial derivative and integrating the cross term, using \(f=0\)\allowbreak{} at both endpoints, gives

\begin{equation*}
\fitmath[50pt]{\begin{gathered}
\int _{1/2}^{1}(|v'|^{2}+\nu ^{2}r^{-2}|v|^{2})r\,\mathrm dr\\
=\int _{1/2}^{1}(|f'|^{2}+(\nu ^{2}- 1/4)r^{-2}|f|^{2})dr.
\end{gathered}}
\tag{6.2}
\end{equation*}
On the \(n\)-dimensional span of \(f_j(r)=\sin(2\pi j(r-1/2))\),
\(1\le j\le n\), orthogonality of the sines and cosines gives
\(\int |f'|^2\le(2\pi n)^2\int |f|^2\). For \(r\ge1/2\)
we have \((\nu^2-1/4)r^{-2}\le4\nu^2\), also for \(\nu=0\).
Thus the Rayleigh quotient on this trial space is at most
\(4\pi^2 n^2+4\nu^2\). By the min--max principle in the angular
sector of \hyperref[app:fact07]{Appendix~G}, this proves the
first inequality in (6.1). The second follows from
\(\pi^2(n+\nu)^2-\pi^2n^2-\nu^2\ge0\).
These finite-dimensional trial spaces are used only for the
upper bound.

Let \(z=(k,\ell ,n)\)\allowbreak{} satisfy \(|\ell |+n\le R\)\allowbreak{} and \(|d_{z}|\le \Theta\)\allowbreak{}. With \(\nu =|\ell |\)\allowbreak{}, (6.1) and \(\Theta \le 1\)\allowbreak{} imply

\begin{equation*}
\fitmath[50pt]{\begin{gathered}
|\tau _{z}|^{2}=1+j_{\nu ,n}^{2}- d_{z}\le j_{\nu ,n}^{2}+2,\\
|\tau _{z}|\le j_{\nu ,n}+2\le 2\pi R+2.
\end{gathered}}
\tag{6.3}
\end{equation*}
The first inequality is valid also at \(d_{z}=- \Theta\)\allowbreak{}. If a time center \(k_{0}\)\allowbreak{} satisfies \(|k_{0}- k|_\infty \le N\)\allowbreak{}, then \(\| \omega \| _{1}\le 2B\)\allowbreak{} gives

\begin{equation*}
\fitmath[50pt]{\begin{gathered}
|\theta _{0}+\omega \cdot k_{0}|\\
\le |\tau _{z}|+|\omega \cdot (k_{0}- k)|\le 2\pi R+2+2BN=T_{R}.
\end{gathered}}
\tag{6.4}
\end{equation*}
If \(|c- \ell |\le N\)\allowbreak{}, then \(|c|\le |\ell |+N\le R+N\)\allowbreak{}, so the nearby angular center indeed indexes the fixed family \(F_{N,R}\)\allowbreak{}. All its templates are fixed coordinate sets, independent of \(\omega\)\allowbreak{} and \(\theta _{0}\)\allowbreak{}, and retain every radial index. Formula (6.4) is the reason this finite family and the fixed shift window in (1.13) suffice for the local-site criterion, even for unbounded q and \(\theta _{0}\)\allowbreak{}.

Fix \(\omega\) as in (vi), \(q\in\mathbb Z^2\) and \(\theta_0\in\mathbb R\). Denote by \(C\) the set of centers \(k_0\in q+K_{L+N}\) for which both

\begin{equation*}
\fitmath[0pt]{\theta _{0}+\omega \cdot k_{0}\in [- T_{R},T_{R}]}
\end{equation*}
and at least one operator \(H_{I_{c}+k_{0}}(\omega ,\theta _{0})\)\allowbreak{}, \(I_{c} \in F_{N,R}\)\allowbreak{}, fails the strict inverse bound \(\delta ^{-1}\)\allowbreak{}. Apply (iv) with the same family, \(T=T_{R}\)\allowbreak{}, and time-window size L+N. This is an integer at least one, and its separation hypothesis is precisely (1.14). Hence

\begin{equation*}
\fitmath[50pt]{\#C\le \lfloor 2D_{R}\Lambda _{R}/\zeta \rfloor.}
\tag{6.5}
\end{equation*}
Fix \((\ell,n)\) with \(|\ell|+n\le R\). For every \(k\in q+K_L\) counted as locally \(L^2\)-bad, choose a pair \((k_0,c)\) in the definition. Since \(|k_0-k|_\infty\le N\), we have \(k_0\in q+K_{L+N}\). By (6.4) the translated shift lies in the prescribed interval, and \(c\) is one of the allowed centers. Hence \(k_0\in C\) and \(k\in k_0+K_N\). The set of such \(k\) is contained in \(\bigcup_{k_0\in C}(k_0+K_N)\), so its cardinality is at most

\begin{equation*}
\fitmath[50pt]{r_{N} \#C\le r_{N} \lfloor 2D_{R}\Lambda _{R}/\zeta \rfloor=K_{\mathrm{loc}}.}
\tag{6.6}
\end{equation*}
Multiple witnesses cause no extra factor: this is a union bound on possible time labels, while all angular centers were already included in the definition of C. It includes inverse norm exactly \(\delta ^{-1}\)\allowbreak{} through (5.2). If the floor in (6.5) is zero, C is empty and there are no such bad sites.

For a real \(R\ge 1\)\allowbreak{} let \(t=\lfloor R \rfloor\)\allowbreak{}. The number of allowed spatial labels is exactly

\begin{equation*}
\fitmath[50pt]{\begin{gathered}
\sum _{n=1}^{t} \#\{\ell \in \mathbb Z:|\ell |\le t- n\}\\
=\sum _{n=1}^{t}(2(t- n)+1)=t^{2}.
\end{gathered}}
\tag{6.7}
\end{equation*}
This counts both signs and only one copy of \(\ell =0\)\allowbreak{}. Summing (6.6) over these labels proves the total-site bound. When \(N=0\)\allowbreak{} there is one nearby time center, \(r_{N}=1\)\allowbreak{}; (6.4) has zero time enlargement, and all preceding arguments still hold. When R is not an integer, (6.7) and the definition \(m_{R}=2\lfloor R+N \rfloor+1\)\allowbreak{} give the stated floors without rounding R upward.

The frequency restrictions used in (6.5) depend on N,R,\(\delta\)\allowbreak{},\(\zeta\)\allowbreak{},U,J and L, but not on q, \(\theta _{0}\)\allowbreak{}, or the chosen spatial label. The proof thus gives the asserted simultaneous quantifiers, with no additional exceptional sets. Apply the compact version of (v) with L+N and \(h_{R}\)\allowbreak{} to get loss \(\zeta+256B(L+N)h_R\). Alternatively apply \(D_{\gamma ,b_{d}}\)\allowbreak{} and the condition \(h_{R}<\gamma [2(L+N)]^{-b_{d}}\)\allowbreak{}. This proves (vi), solely for the local \(L^{2}\)\allowbreak{} criterion stated there.

\subsubsection*{7. The bounds at successive scales in (vii)}
Since \(\lfloor x \rfloor\le x\)\allowbreak{} for \(x\ge 0\)\allowbreak{}, substituting \(D_{R}\)\allowbreak{} from (1.4) into (1.15) gives

\begin{equation*}
\fitmath[0pt]{\begin{gathered}
K_{\mathrm{loc}}\le (2r_{N}\Lambda _{R}/\zeta)\\
(2048/\pi ^{2})m_{R} W S_{R} r_{N}(Q_{R}^{2}+2)/\kappa ,
\end{gathered}}
\end{equation*}
which is (1.16). Put \(H=R+N+1\ge 1\)\allowbreak{}. For all real \(R\ge 1\)\allowbreak{} and integers \(N\ge 0\)\allowbreak{} the following bounds hold with the constants stated in (vii):

\begin{equation*}
\fitmath[50pt]{\begin{gathered}
m_{R}=2\lfloor R+N \rfloor+1\le 2H,\\
r_{N}^{2}=(2N+1)^{4}\le 16(N+1)^{4},\\
S_{R}=2\pi R+3+2BN\le c_{S} H,\\
Q_{R}=BN+S_{R}\le c_{Q} H,\\
\Lambda _{R}=2(2BN+S_{R})\le c_{\Lambda} H,\\
Q_{R}^{2}+2\le (c_{Q}^{2}+2)H^{2}.
\end{gathered}}
\tag{7.1}
\end{equation*}
Their product in (1.16) proves (1.17), because \(4096\cdot 2\cdot 16=131072\)\allowbreak{} and the powers of H add to \(1+1+2+1=5\)\allowbreak{}. In particular this upper bound has no inverse power of \(\delta\)\allowbreak{}; the length estimate and the grid width both contained one factor \(\delta\)\allowbreak{}, which canceled in (4.3) and the subsequent cell count.

For the scale family in (vii), \(N\ge 1\)\allowbreak{} and \(p=\max (a,1)\)\allowbreak{} give

\begin{equation*}
\fitmath[0pt]{\begin{gathered}
N+1\le 2N, R_{N}+N+1\le (C_{R}+2)N^{p},\\
\zeta _{N}^{-1}=\zeta _{\ast}^{-1}N^{s}, \kappa _{N}^{-1}\le \kappa _{0}^{-1}.
\end{gathered}}
\end{equation*}
Insert these into (1.17) to obtain (1.18). No restriction on \(\delta _{\ast}\)\allowbreak{} or \(\tau\)\allowbreak{} beyond the stated ones was needed for this numerical bound on \(K_{\mathrm{loc}}\)\allowbreak{}.

For the compact finite-scale good set, write its complement bound from (vi) as \(\zeta _{N}\)\allowbreak{}+256\(B(L_{N}+N) h_{R_{N}}\)\allowbreak{}. Since \(N\ge 1\)\allowbreak{},

\begin{equation*}
\fitmath[50pt]{\begin{gathered}
\Lambda _{R_{N}}=2(2BN+S_{R_{N}})\ge 4BN,\\
h_{R_{N}}=\delta _{N}/(2\Lambda _{R_{N}})\le \delta _{\ast}N^{- \tau - 1}/(8B),\\
L_{N}+N\le (C_{L}+1)N^{\chi '}, \chi '=\max (\chi ,1).
\end{gathered}}
\tag{7.2}
\end{equation*}
Thus the second loss is at most 32(\(C_{L}\)\allowbreak{}+1)\(\delta _{\ast} N^{\chi '- \tau - 1}\)\allowbreak{}, giving (1.19). This estimate is deliberately stated for \(N\ge 1\)\allowbreak{}; no division by N occurred in (iii) or (vi), which include \(N=0\)\allowbreak{}.

On the fixed set \(D_{\gamma ,b_{d}}\)\allowbreak{}, for every nonzero integer v with \(|v|_\infty \le 2(L_{N}+N)\)\allowbreak{} one has

\begin{equation*}
\fitmath[50pt]{\begin{gathered}
|\omega \cdot v|\ge \gamma [2(L_{N}+N)]^{- b_{d}}\\
\ge \gamma [2(C_{L}+1)]^{- b_{d}}N^{- b_{d}\chi '}.
\end{gathered}}
\tag{7.3}
\end{equation*}
Under (1.20), (7.2) and \(\tau +1\ge b_{d}\chi '\)\allowbreak{} give

\begin{equation*}
\fitmath[0pt]{\begin{gathered}
h_{R_{N}}\le (\delta _{\ast}/(8B))N^{- \tau - 1}\\
<\gamma [2(C_{L}+1)]^{- b_{d}}N^{- b_{d}\chi '}.
\end{gathered}}
\end{equation*}
This proves the strict separation (1.14) at every \(N\ge 1\)\allowbreak{}, including the borderline equality \(\tau +1=b_{d}\chi '\)\allowbreak{}. The strict constant inequality in (1.20) is what supplies strictness in that case.

Finally, for \(N_{j}=2^j N_0\)\allowbreak{} let \(G_{j}\)\allowbreak{} be the compact finite-scale set of (vi), formed with its own given \(U_{N_{j}}\)\allowbreak{}, \(R_{N_{j}}\)\allowbreak{}, \(L_{N_{j}}\)\allowbreak{}, \(\delta _{N_{j}}\)\allowbreak{}, \(\zeta _{N_{j}}\)\allowbreak{}. All lie in the same compact \(\Omega _{J}\)\allowbreak{}. The intersection \(\bigcap _{j\ge 0}G_{j}\)\allowbreak{} is compact. Its complement is a countable union, so (1.19), \(s>0\)\allowbreak{} and \(\tau +1- \chi '>0\)\allowbreak{} imply

\begin{equation*}
\fitmath[0pt]{\begin{gathered}
|\Omega _{J}\setminus \bigcap _{j\ge 0}G_{j}|_{2}\\
\le \zeta _{\ast} \sum _{j\ge 0}(2^j N_0)^{- s}\\
+32(C_{L}+1)\delta _{\ast} \sum _{j\ge 0}(2^j N_0)^{- (\tau +1- \chi ')}.
\end{gathered}}
\end{equation*}
Summing the geometric series gives (1.21). If the right hand side
is less than \(|\Omega_J|\), the intersection has positive area.
On this set the multiplicity bounds hold at all the indicated
scales, for every \(q\) and \(\theta_0\).

\section{Exclusion of pairs of directions and collinearity at large radius}\label{app:fact18}
If two nonparallel steps meet at a singular site of large radius,
the frequency satisfies two inequalities involving the same angular
parameter. We estimate the area of this set of frequencies and
deduce that the remaining connected components lie on lines after
replacing the angular index by its absolute value.

\phantomsection\addcontentsline{toc}{subsection}{Statement}
Write \(\mathbb N=\{1,2,\ldots\}\)\allowbreak{}, use \(|\cdot|_\infty\)\allowbreak{} for the maximum norm and \(|\cdot|_2\)\allowbreak{} for the Euclidean norm, and let \(|A|\)\allowbreak{} denote two-dimensional Lebesgue measure for a measurable set \(A\subset\mathbb R^2\)\allowbreak{}. For integers \(\nu\ge0,n\ge1\)\allowbreak{}, let \(j_{\nu,n}\)\allowbreak{} be the \(n\)\allowbreak{}-th positive zero of the Bessel function \(J_\nu\)\allowbreak{}. For real \(\nu\ge0,t>0\)\allowbreak{}, define \(X(\nu,t)>\nu\)\allowbreak{} as the unique solution of

\begin{equation*}
\fitmath[0pt]{\sqrt{X^2-\nu^2}-\nu\arccos(\nu/X)=t.}
\end{equation*}
Fix an absolute constant \(C_{\rm aff}\ge1\)\allowbreak{} such that, for every pair of integer indices,

\begin{equation*}
\fitmath[0pt]{|j_{\nu,n}^2-X(\nu,\pi(n-1/4))^2| \le C_{\rm aff}(1+\nu/n)^{4/3}.}
\end{equation*}
Such a constant exists by \hyperref[app:fact19]{Appendix~S}.

\textbf{Finite-direction exceptional set.} Let \(\Omega\ge1\)\allowbreak{}, let \(G\ge1\)\allowbreak{} be an integer, let \(0<\theta_*\le\pi/2\)\allowbreak{}, and let \(\epsilon>0\)\allowbreak{}. Define

\begin{equation*}
\fitmath[0pt]{V_G=\{v=(h,a,b)\in\mathbb Z^2\times\mathbb Z\times\mathbb Z: 0<\max(|h|_\infty,|a|,|b|)\le G\}, \quad f_v(\theta;\omega)=a\theta+\pi b-(\omega\cdot h)\sin\theta.}
\end{equation*}
Two vectors in \(V_G\subset\mathbb R^4\)\allowbreak{} are called nonproportional when they are linearly independent over \(\mathbb R\)\allowbreak{}. Set

\begin{equation*}
\fitmath[0pt]{\mathcal B(\Omega,G,\theta_*,\epsilon)= \{\omega\in[-\Omega,\Omega]^2:\exists v,w\in V_G\text{ nonproportional},\ \exists\theta\in[\theta_*,\pi/2],\ |f_v(\theta;\omega)|\le\epsilon,\ |f_w(\theta;\omega)|\le\epsilon\}.}
\end{equation*}
There is an absolute constant \(C\)\allowbreak{} such that this set is compact and

\begin{equation*}
\fitmath[50pt]{|\mathcal B(\Omega,G,\theta_*,\epsilon)| \le C\Omega^2G^{11}\theta_*^{-3}\epsilon.}
\tag{1}
\end{equation*}
No rank restriction is imposed on the two time vectors \(h\)\allowbreak{}.

\textbf{Application to the disk eigenvalues.} For \(M\ge0\)\allowbreak{}, \(\Theta>0\)\allowbreak{}, and \(0<\epsilon\le1\)\allowbreak{}, keep \(\Omega,G\)\allowbreak{} as above and define

\begin{equation*}
\fitmath[0pt]{Q=\Theta+1+C_{\rm aff}(1+M)^{4/3},\qquad s_*=\frac{3}{4(1+M)},}
\end{equation*}

\begin{equation*}
\fitmath[50pt]{F=4Q+(1+\pi)^2G^2s_*^{-4},\qquad R_*=\left\lceil8(Q+1+\Omega G)+\frac{2F}{\epsilon}\right\rceil.}
\tag{2}
\end{equation*}
For every \(\omega\in[-\Omega,\Omega]^2\)\allowbreak{}, every \(\vartheta\in\mathbb R\)\allowbreak{}, and every site \(z=(k,\ell,n)\in\mathbb Z^2\times\mathbb Z\times\mathbb N\)\allowbreak{}, write

\begin{equation*}
\fitmath[0pt]{\nu_z=|\ell|,\quad r_z=|\ell|+n,\quad \tau_z=\omega\cdot k+\vartheta,\quad d_z=j_{|\ell|,n}^2+1-\tau_z^2,\quad p(z)=(k,|\ell|,n)\in\mathbb Z^4.}
\end{equation*}
A site is called singular when \(|d_z|\le\Theta\)\allowbreak{}. Let \(P\)\allowbreak{} be any set of distinct singular sites satisfying \(\nu_z\le Mn\)\allowbreak{} and \(r_z\ge R_*\)\allowbreak{}. Give \(P\)\allowbreak{} any undirected graph whose edges between distinct vertices satisfy

\begin{equation*}
\fitmath[50pt]{|p(z')-p(z)|_\infty\le G.}
\tag{3}
\end{equation*}
For an edge write \(p(z')-p(z)=(h,a,b)\)\allowbreak{}, and at its first endpoint put

\begin{equation*}
\fitmath[0pt]{X_z=X(\nu_z,\pi(n-1/4)),\qquad \theta_z=\arccos(\nu_z/X_z).}
\end{equation*}
The endpoint values \(\tau_z,\tau_{z'}\)\allowbreak{} are nonzero and have a common sign \(\sigma\in\{-1,1\}\)\allowbreak{}. They satisfy \(\theta_z\in[s_*,\pi/2]\)\allowbreak{} and

\begin{equation*}
\fitmath[50pt]{|a\theta_z+\pi b-\sigma(\omega\cdot h)\sin\theta_z| \le F/R_*\le\epsilon/2.}
\tag{4}
\end{equation*}
This estimate uses the same \(\theta_z\)\allowbreak{} for every edge issuing from \(z\)\allowbreak{}; it includes \(\nu_z=0\)\allowbreak{}.

If additionally \(\omega\notin\mathcal B(\Omega,G,s_*,\epsilon)\)\allowbreak{}, then the folded image under \(p\)\allowbreak{} of every connected component of this graph is either a singleton or lies on one affine integer line

\begin{equation*}
\fitmath[0pt]{p_0+\mathbb Z d,}
\end{equation*}
where \(p_0\in\mathbb Z^4\)\allowbreak{} and \(d\in\mathbb Z^4\setminus\{0\}\)\allowbreak{} is primitive (the greatest common divisor of its coordinates is one). One may choose \(|d|_\infty\le G\)\allowbreak{}. Each folded point has at most two original lifts, corresponding to \(\ell=\nu\)\allowbreak{} and \(\ell=-\nu\)\allowbreak{}, with only one lift at \(\nu=0\)\allowbreak{}. Consequently a component with \(N\)\allowbreak{} distinct folded points has at most \(2N\)\allowbreak{} original vertices when \(N\)\allowbreak{} is finite. A component folding to a singleton has at most two vertices. No angular sign is fixed, and edges with zero folded increment are included in these cardinalities. In original coordinates, the component is contained in the union of the two affine lines obtained by the two signs of its folded angular coordinate, or in the corresponding at most two points in the singleton case.

There is an absolute constant \(C_R\)\allowbreak{} such that

\begin{equation*}
\fitmath[50pt]{R_*\le C_R(1+\Theta+C_{\rm aff}+\Omega)(1+M)^4G^2\epsilon^{-1}, \quad |\mathcal B(\Omega,G,s_*,\epsilon)| \le C\Omega^2G^{11}(1+M)^3\epsilon.}
\tag{5}
\end{equation*}
All sets and bounds are independent of \(\vartheta\)\allowbreak{} and the location of the component.

\textbf{Chains without a bound on the radial step.} Now assume \(0<\Theta\le1\)\allowbreak{}, let \(\Gamma\ge2\)\allowbreak{} be an integer, and let \(0<\delta\le1\)\allowbreak{}. For every \(\omega\in[-\Omega,\Omega]^2\)\allowbreak{}, define

\begin{equation*}
\fitmath[0pt]{\begin{gathered}
\eta_\Gamma(\omega)= \min_{\substack{(h,a)\in\mathbb Z^2\times\mathbb Z\\ 0<\max(|h|_\infty,|a|)\le\Gamma}}|\omega\cdot h-a|, \\
 \mathcal A_\delta=\{\omega\in[-\Omega,\Omega]^2:\eta_\Gamma(\omega)<\delta\}.
\end{gathered}}
\end{equation*}
Define the positive constants

\begin{equation*}
\fitmath[0pt]{A=8+\pi^2,\quad B_0=A+\tfrac14,\quad L_0=\sqrt{1+A/4},\quad c=\pi/\sqrt{2B_0},\quad c_0=2\pi/\sqrt5,}
\end{equation*}

\begin{equation*}
\fitmath[0pt]{C_{\rm iso}=\max\{1,((2\Omega+L_0+\Theta+1)/c)^3\},}
\end{equation*}

\begin{equation*}
\fitmath[0pt]{M_\delta=\Gamma+\max\left\{2C_{\rm iso}\Gamma^3,8,4\Omega\Gamma, \sqrt{2\Theta},(2A\Gamma/\delta)^{3/2}, \sqrt{2\Gamma/\delta},8\Theta/\delta\right\},}
\end{equation*}

\begin{equation*}
\fitmath[50pt]{G=\left\lceil\Gamma+c_0^{-1}(2\sqrt2\,\Omega\Gamma+2\Theta)\right\rceil.}
\tag{6}
\end{equation*}
Let the original singular graph have all singular sites as vertices and edges between distinct sites when

\begin{equation*}
\fitmath[50pt]{|k'-k|_\infty\le\Gamma,\qquad |\ell'-\ell|\le\Gamma,}
\tag{7}
\end{equation*}
with no restriction on \(|n'-n|\)\allowbreak{}. Subgraphs formed by removing vertices or edges are also allowed. Every such edge satisfies (3) with (6). For \(\omega\notin\mathcal A_\delta\)\allowbreak{}, every vertex in every component with at least two vertices has \(|\ell|/n<M_\delta\)\allowbreak{}. Moreover

\begin{equation*}
\fitmath[50pt]{|\mathcal A_\delta|\le C\Omega\Gamma^3\delta.}
\tag{8}
\end{equation*}
Use (2) with \(M=M_\delta\)\allowbreak{} and \(G\)\allowbreak{} from (6). Outside

\begin{equation*}
\fitmath[50pt]{\mathcal A_\delta\ \cup\ \mathcal B(\Omega,G,3/[4(1+M_\delta)],\epsilon),}
\tag{9}
\end{equation*}
every connected component of the induced subgraph on \(r_z\ge R_*\)\allowbreak{} inside every nontrivial original component has the folded-line conclusion above. The set in (9) has measure at most

\begin{equation*}
\fitmath[50pt]{C\Omega\Gamma^3\delta+C\Omega^2G^{11}(1+M_\delta)^3\epsilon.}
\tag{10}
\end{equation*}
The ratio reduction uses the original singular threshold \(\Theta\)\allowbreak{}.

Finally, for a finite ordered chain \(z_0,\ldots,z_q\)\allowbreak{} of distinct original singular vertices with consecutive vertices satisfying (7), let \(K\ge1\)\allowbreak{} be an integer such that for each fixed spatial label \((\ell,n)\)\allowbreak{} the chain contains at most \(K\)\allowbreak{} time labels \(k\)\allowbreak{}. The number \(N_{\rm low}\)\allowbreak{} of its vertices with \(r_z<R_*\)\allowbreak{} satisfies

\begin{equation*}
\fitmath[50pt]{N_{\rm low}\le K(2\lceil R_*\rceil+1)\lceil R_*\rceil.}
\tag{11}
\end{equation*}
Outside (9), deletion of these vertices leaves at most
\(N_{\rm low}+1\) runs at large radius. Each folds onto a single
point or a subset of one affine integer line. Every folded point
has at most two lifts. A singleton needs no bound on the ratio
of the indices. Appendix~\ref{app:fact11} estimates the number
of distinct points visited on a line.

\subsection*{Proof}\phantomsection\addcontentsline{toc}{subsection}{Proof}

We first estimate the area of the exceptional set. We then use
the action estimates of \hyperref[app:fact19]{Appendix~S} and
\hyperref[app:fact20]{Appendix~T}, the spacing of the zeros in
\hyperref[app:fact07]{Appendix~G}, and the isolation estimate of
\hyperref[app:fact21]{Appendix~U}. The letter \(C\) denotes an
absolute constant which may vary from line to line.

\subsubsection*{1. The exceptional set for a pair of directions}
Let \(\Omega \ge 1\)\allowbreak{}, \(G\ge 1\)\allowbreak{} be an integer, \(0<\theta _{\ast}\le \pi /2\)\allowbreak{}, and \(\epsilon >0\)\allowbreak{}. Let \(V_{G}\)\allowbreak{} be the nonzero vectors \(v=(h,a,b)\in\mathbb Z^2\times\mathbb Z\times\mathbb Z\) with \(\max (|h|_{\infty},|a|,|b|)\le G\)\allowbreak{}. Put

\begin{equation*}
\fitmath[0pt]{f_{v}(\theta ;\omega)=a \theta +\pi  b-(\omega  \cdot  h) \sin (\theta).}
\end{equation*}
Two such vectors are nonproportional when they are linearly independent in \(\mathbb R^4\). Define \(B=B(\Omega ,G,\theta _{\ast},\epsilon)\)\allowbreak{} to be the \(\omega\)\allowbreak{} in \([-\Omega ,\Omega]^{2}\)\allowbreak{} for which some nonproportional v,w in \(V_{G}\)\allowbreak{} and some \(\theta\)\allowbreak{} in [\(\theta _{\ast}\)\allowbreak{},\(\pi\)\allowbreak{}/2] obey \(|f_{v}|,|f_{w}|\le \epsilon\)\allowbreak{}.

Claim: B is compact and its two-dimensional Lebesgue measure obeys

\begin{equation*}
\fitmath[50pt]{|B| \le  C \Omega ^{2} G^{11} \theta _{\ast}^{-3} \epsilon ,}
\tag{1.1}
\end{equation*}
with an absolute constant C. In particular the exponent of \(\epsilon\)\allowbreak{} is one. This includes \(h=0\)\allowbreak{}, time rank zero/one/two, and proportional time steps with nonproportional full four-dimensional steps.

For measurability, for each pair the simultaneous closed inequalities define a compact subset of \([-\Omega,\Omega]^2\times[\theta_\ast,\pi/2]\). Its projection is compact. There are finitely many pairs.

If \(\epsilon \ge 1/(4G)\)\allowbreak{}, the box bound \(4\Omega^2\) proves (1.1) after increasing the absolute constant \(C\), since \(G\ge1\) and \(\theta_\ast\le\pi/2\). Hence suppose \(\epsilon <1/(4G)\)\allowbreak{}. Fix \(v=(h,a,b)\)\allowbreak{}, \(w=(g,c,d)\)\allowbreak{}. Split by the rank of the two time vectors h,g.

Rank zero. Nonproportionality makes \(ad-bc\) a nonzero integer. But

\begin{equation*}
\fitmath[0pt]{\pi (ad-bc)=a f_{w}-c f_{v},}
\end{equation*}
so \(\pi \le 2G \epsilon <1/2\)\allowbreak{}, a contradiction.

Rank one. Exchange v,w if necessary to have \(h\ne 0\)\allowbreak{}. Choose a coordinate j with \(h_{j}\ne 0\)\allowbreak{}. Since h,g are parallel, \(g_jh=h_jg\), and consequently

\begin{equation*}
\fitmath[50pt]{\begin{gathered}
g_{j} f_{v}-h_{j} f_{w}=A \theta +\pi  B,\\
A=g_{j} a-h_{j} c, B=g_{j} b-h_{j} d.
\end{gathered}}
\tag{1.2}
\end{equation*}
The integers A,B are not both zero: otherwise \(w=(g_{j}/h_{j})v\)\allowbreak{}, contrary to the hypothesis. If \(A=0\)\allowbreak{}, (1.2) gives \(\pi \le 2G \epsilon\)\allowbreak{}, impossible. Thus \(|A|\ge 1\)\allowbreak{}, and all possible angles lie in a closed interval J, intersected with [\(\theta _{\ast}\)\allowbreak{},\(\pi\)\allowbreak{}/2], of length at most 4G \(\epsilon\)\allowbreak{}. Empty J gives an empty set. Choose \(\theta _{0}\)\allowbreak{} in J otherwise. Set \(q(\theta)=(a\theta+\pi b)/\sin\theta\). The inequality \(\sin (\theta)\ge 2\theta /\pi\)\allowbreak{} on [0,\(\pi\)\allowbreak{}/2] gives

\begin{equation*}
\fitmath[0pt]{\begin{gathered}
|q'(\theta)|\le 15G \theta _{\ast}^{-2},\\
|\omega  \cdot  h-q(\theta)|\le \epsilon /\sin (\theta)\\
\le (\pi /2)\epsilon /\theta _{\ast}.
\end{gathered}}
\end{equation*}
It follows that the pair bad set lies in

\begin{equation*}
\fitmath[50pt]{|\omega  \cdot  h-q(\theta _{0})|\le 70G^{2} \theta _{\ast}^{-2}\epsilon .}
\tag{1.3}
\end{equation*}
To bound its area, use orthonormal coordinates along h and perpendicular to h. The allowed coordinate along h has length at most twice the right-hand side of (1.3) divided by \(|h|_{2}\)\allowbreak{}; the box has perpendicular projection of length at most 2 \(\sqrt{2} \Omega\)\allowbreak{}. Since \(|h|_{2}\ge 1\)\allowbreak{}, the area is at most C \(\Omega G^{2} \theta _{\ast}^{-2}\)\allowbreak{}\(\epsilon\)\allowbreak{}.

Rank two. Write \(H\) for the integer \(2\times2\) matrix with rows \(h,g\). Its nonzero integer determinant has absolute value at least one. Every entry of \(H^{-1}\)\allowbreak{} has absolute value at most G. Put

\begin{equation*}
\fitmath[0pt]{\begin{gathered}
q(\theta)=((a \theta +\pi  b)/\sin (\theta), (c \theta +\pi  d)/\sin (\theta)),\\
\gamma (\theta)=H^{-1}q(\theta).
\end{gathered}}
\end{equation*}
The two residual inequalities imply that \(\omega\)\allowbreak{} is within Euclidean distance \(r=5G\epsilon/\theta_\ast\) of \(\gamma (\theta)\)\allowbreak{}. Each component of q' is bounded by 15G \(\theta _{\ast}^{-2}\)\allowbreak{}, whence the curve \(\gamma\)\allowbreak{} has length \(L\le 70G^{2} \theta _{\ast}^{-2}\)\allowbreak{}. The r-neighborhood of any continuous finite-length curve of length L is covered by at most L/r+2 disks of radius 2r: partition its arc-length into pieces of length at most r and use their starting points. Its area is at most 8\(\pi (Lr+r^{2})\)\allowbreak{}. Since \(\epsilon <1\)\allowbreak{}, \(G\ge 1\)\allowbreak{}, and \(\theta _{\ast}\le \pi /2\)\allowbreak{}, this is at most C \(G^{3} \theta _{\ast}^{-3}\)\allowbreak{}\(\epsilon\)\allowbreak{}. A constant curve is covered by one disk and satisfies the same bound.

Both nonempty rank cases are therefore bounded by C \(\Omega ^{2} G^{3} \theta _{\ast}^{-3}\)\allowbreak{}\(\epsilon\)\allowbreak{}. Since \(|V_{G}|\le (2G+1)^{4}\le 81G^{4}\)\allowbreak{}, there are at most 6561\(G^{8}\)\allowbreak{} ordered pairs. Summing proves (1.1). No nonzero determinant was asserted in a rank-deficient case.

\subsubsection*{2. Passage from the action to the disk eigenvalues}
We use \hyperref[app:fact19]{Appendix~S} (pointwise affine spectral comparison), \hyperref[app:fact20]{Appendix~T} (smooth inverse action including \(\nu=0\)), and, for original graph edges, \hyperref[app:fact07]{Appendix~G} (radial step bound).

Let \(C_{\mathrm{aff}}\ge 1\)\allowbreak{} be an absolute constant for the bound \(|j_{\nu ,n}^{2}-X(\nu ,\pi (n-1/4))^{2}|\le C_{\mathrm{aff}}(1+\nu /n)^{4/3}\)\allowbreak{} from \hyperref[app:fact19]{Appendix~S}. At a singular site set

\begin{equation*}
\fitmath[0pt]{\begin{gathered}
\nu =|\ell |, r=\nu +n, t=\pi (n-1/4), \tau =\omega  \cdot  k+\vartheta ,\\
\theta =\arccos (\nu /X), s=\sin (\theta), c=\cos (\theta),\\
h(\theta)=s-\theta  c.
\end{gathered}}
\end{equation*}
Assume \(\nu \le Mn\)\allowbreak{} and \(|j_{\nu ,n}^{2}+1-\tau ^{2}|\le \Theta\)\allowbreak{}. Define

\begin{equation*}
\fitmath[0pt]{Q=\Theta +1+C_{\mathrm{aff}}(1+M)^{4/3}, s_{\ast}=3/[4(1+M)].}
\end{equation*}
The action equation gives \(t=Xh(\theta)\)\allowbreak{}, \(\nu =Xc\)\allowbreak{}. Thus \(X\ge \max (\nu ,t)\ge r/2\)\allowbreak{}. Also \(\sqrt{X^{2}-\nu ^{2}}=t+\nu \theta\)\allowbreak{} and \(X\le \nu +\sqrt{X^{2}-\nu ^{2}}\)\allowbreak{}, so \(X\le t+(1+\pi/2)\nu\le\pi r\). Consequently \(s\ge h=t/X\ge s_{\ast}\)\allowbreak{}, and \(\theta \ge s_{\ast}\)\allowbreak{}. The entire straight spatial segment between two endpoints satisfying \(\nu \le Mn\)\allowbreak{} retains this ratio condition, \(n\ge 1\)\allowbreak{}, and any lower bound on r.

Pointwise spectral comparison gives

\begin{equation*}
\fitmath[50pt]{\begin{gathered}
|\tau ^{2}-X^{2}|\le Q,\\
\bigl||\tau|-X\bigr|\le Q/X\le 2Q/r.
\end{gathered}}
\tag{2.1}
\end{equation*}
Differentiation of the smooth action equation, not of a spectral remainder, gives

\begin{equation*}
\fitmath[50pt]{\begin{gathered}
X_{\nu}=\theta /s, X_{t}=1/s,\\
\theta _{\nu}=-h/(Xs^{2}), \theta _{t}=c/(Xs^{2}),\\
D^{2} X=-(1/(Xs^{4}))(h,-c)^{T}(h,-c).
\end{gathered}}
\tag{2.2}
\end{equation*}
These formulas hold at \(\nu =0\)\allowbreak{} by the smooth extension in \hyperref[app:fact20]{Appendix~T}. For a folded edge \((h_{\mathrm{time}},a,b)\) with coordinates of modulus at most \(G\), the spatial increment is \((a,\pi b)\). Along its segment \(r\ge R\)\allowbreak{} and \(s\ge s_{\ast}\)\allowbreak{}, so Taylor's integral remainder satisfies

\begin{equation*}
\fitmath[50pt]{|X'-X-DX(a,\pi  b)| \le  (1+\pi)^{2} G^{2}/(R s_{\ast}^{4}).}
\tag{2.3}
\end{equation*}
If \(R\ge8(Q+1+\Omega G)\), then \(r^{2}\ge 8Q\)\allowbreak{}, so (2.1) and \(X\ge r/2\)\allowbreak{} imply \(|\tau|\ge r/2-2Q/r\ge r/4>\Omega G\). As \(|\omega\cdot h_{\mathrm{time}}|\le2\Omega G\), adjacent temporal values cannot have opposite signs. Write their common sign as \(\sigma\)\allowbreak{} in \{-1,1\}. Then

\begin{equation*}
\fitmath[50pt]{\begin{gathered}
|a \theta +\pi  b-\sigma (\omega  \cdot  h_{\mathrm{time}})\sin (\theta)|\\
\le  [4Q+(1+\pi)^{2} G^{2} s_{\ast}^{-4}]/R.
\end{gathered}}
\tag{2.4}
\end{equation*}
The same estimate uses the same \(\theta\)\allowbreak{} at a central vertex for every incident edge. Choosing R at least twice the bracket divided by \(\epsilon\)\allowbreak{} makes each residual \(\le \epsilon /2\)\allowbreak{}. Reflection \(h_{\mathrm{time}} \to \sigma h_{\mathrm{time}}\)\allowbreak{} is an invertible integer transformation preserving bounds and proportionality.

\subsubsection*{3. Collinearity of the connected components}
Fix \(M\ge 0\)\allowbreak{}, \(\Theta >0\)\allowbreak{}, \(0<\epsilon \le 1\)\allowbreak{}, and put

\begin{equation*}
\fitmath[50pt]{\begin{gathered}
F=4Q+(1+\pi)^{2} G^{2} s_{\ast}^{-4},\\
R_{\ast}=\lceil 8(Q+1+\Omega  G)+2F/\epsilon \rceil.
\end{gathered}}
\tag{3.1}
\end{equation*}
This is a sufficient explicit radius, and for an absolute \(C_{R}\)\allowbreak{} it satisfies

\begin{equation*}
\fitmath[50pt]{R_{\ast} \le  C_{R}(1+\Theta +C_{\mathrm{aff}}+\Omega)(1+M)^{4} G^{2}/\epsilon .}
\tag{3.2}
\end{equation*}
Indeed \(Q\le \Theta +1+C_{\mathrm{aff}}(1+M)^{2}\)\allowbreak{}, \(s_{\ast}^{-4}=(4/3)^{4}(1+M)^{4}\)\allowbreak{}, \(G\ge 1\)\allowbreak{}, \(\epsilon \le 1\)\allowbreak{}, and the ceiling adds at most one. These inequalities bound every term in (3.1) by the displayed polynomial times an absolute constant. Thus no unspecified 'sufficiently large radius' is used.

Let P be any collection of distinct original sites (k,\(\ell\)\allowbreak{},n), k in \(Z^{2}\)\allowbreak{}, \(\ell\)\allowbreak{} in Z, \(n\ge 1\)\allowbreak{}, satisfying the true singular inequality, \(|\ell |\le Mn\)\allowbreak{}, and \(|\ell |+n\ge R_{\ast}\)\allowbreak{}. On P put any undirected edges for which the folded coordinate differences all have absolute value \(\le G\)\allowbreak{}. The folding map is

\begin{equation*}
\fitmath[0pt]{p(k,\ell,n)=(k,|\ell|,n)\in\mathbb Z^2\times\mathbb Z_{\ge0}\times\mathbb N.}
\end{equation*}
Fix \(\omega\)\allowbreak{} outside \(B(\Omega ,G,s_{\ast},\epsilon)\)\allowbreak{}. For any original edge, Section 2 shows that its endpoint time signs agree. A connected component therefore has a single temporal sign \(\sigma\)\allowbreak{}. The estimate (2.4) applies at each end of every edge, with residual \(\le \epsilon /2\)\allowbreak{}.

Consider a vertex p in the folded image and two incident nonzero folded edge increments \(e=(h,a,b)\)\allowbreak{}, \(e'=(g,c,d)\)\allowbreak{}. The underlying original edges may use different lifts of p; both lifts nevertheless have the same k,\(\nu\)\allowbreak{},n, \(\theta\)\allowbreak{}, and temporal sign. Apply (2.4) to the two edges from this common folded endpoint. Their reflected integer vectors \((\sigma h,a,b)\) and \((\sigma g,c,d)\) both belong to \(V_{G}\)\allowbreak{} and obey the two small-residual inequalities at this single \(\theta\)\allowbreak{} in [\(s_{\ast}\)\allowbreak{},\(\pi\)\allowbreak{}/2]. By the definition of the excluded set they are proportional. Reflection in the first two coordinates is invertible, so e,e' themselves are proportional.

Zero folded edges connect only two lifts of the same folded vertex and have no direction. Remove them when forming the folded quotient graph. The image of every connected original component remains connected: the folded image of an original finite path is a path with possible repeats, and consecutive equal vertices can be removed. At each folded vertex all nonzero incident edges are parallel by the preceding paragraph. Start from any nonzero edge \(e_{0}\)\allowbreak{}. Along any path from it, each next nonzero edge is parallel to the preceding edge, so every vertex reached belongs to the same affine line \(p_{0}\)\allowbreak{}+R \(e_{0}\)\allowbreak{}. Since a connected graph connects any two of its vertices by a finite path, the whole folded component is contained in that line. If it has only one folded vertex it is a singleton.

For completeness, this is an affine integer line in the precise sense \(p_0+\mathbb Z d\), where d is a primitive nonzero integer vector. Divide \(e_{0}\)\allowbreak{} by the positive greatest common divisor of its four coordinates to obtain d. Integers \(u_{1}\)\allowbreak{},...,\(u_{4}\)\allowbreak{} satisfy \(\sum_i u_i d_i=1\). If an integer point \(x\) is \(p_0+td\), then \(t=\sum u_{i}(x_{i}-(p_{0})_{i})\)\allowbreak{} is an integer. This proves the claimed lattice-line containment, not just real collinearity. The chosen d has maximum norm at most G because \(e_{0}\)\allowbreak{} does.

No original vertex or angular multiplicity was deleted. Each folded point (k,\(\nu\)\allowbreak{},n) has at most two original lifts, namely \(\ell =\nu\)\allowbreak{} and \(\ell =-\nu\)\allowbreak{}, and at \(\nu =0\)\allowbreak{} it has exactly one. Thus an original distinct chain in a folded set of N distinct vertices has at most 2N vertices. A chain whose folded image is a singleton has at most two vertices. Consecutive zero folded steps may be removed for the direction argument only; they remain included in this cardinality statement. There is no fixed-angular-sign hypothesis: crossing \(\ell =0\)\allowbreak{} is already covered by the smooth \(\nu =0\)\allowbreak{} formulas and by considering the segments between the nonnegative folded orders. In original coordinates the inverse image of a folded line is contained in its two reflected affine lines, with coincidences allowed at \(\nu =0\)\allowbreak{}.

The measure of the frequency set removed for this conclusion is, by (1.1),

\begin{equation*}
\fitmath[50pt]{\begin{gathered}
C \Omega ^{2} G^{11} s_{\ast}^{-3}\epsilon\\
\le  C' \Omega ^{2} G^{11}(1+M)^{3} \epsilon .
\end{gathered}}
\tag{3.3}
\end{equation*}
This set and \(R_{\ast}\)\allowbreak{} are independent of \(\vartheta\) and the component's location.

\subsubsection*{4. The radial step and the decomposition of a chain}
Let \(0<\Theta \le 1\)\allowbreak{} and let \(\Gamma \ge 2\)\allowbreak{} be an integer. Original graph edges obey \(|k'-k|_{\infty}\le \Gamma\)\allowbreak{} and \(|\ell '-\ell |\le \Gamma\)\allowbreak{}; no radial restriction is imposed. \hyperref[app:fact07]{Appendix~G}, applied with its \(\Omega\)\allowbreak{} parameter equal to \(\sqrt{2} \Omega\)\allowbreak{} (since \(\omega\)\allowbreak{} is in \([-\Omega ,\Omega]^{2}\)\allowbreak{}), gives

\begin{equation*}
\fitmath[0pt]{\begin{gathered}
|n'-n| \le  \Gamma +c_{0}^{-1}(2\sqrt{2}\Omega  \Gamma +2\Theta),\\
c_{0}=2\pi /\sqrt{5}.
\end{gathered}}
\end{equation*}
Hence all folded coordinates of every such edge differ by at most

\begin{equation*}
\fitmath[50pt]{G=\lceil \Gamma +c_{0}^{-1}(2\sqrt{2}\Omega  \Gamma +2\Theta) \rceil.}
\tag{4.1}
\end{equation*}
The bound on the folded angular difference follows from \(\bigl||\ell'|-|\ell|\bigr| \le |\ell '-\ell |\)\allowbreak{}. Thus Section 3 applies directly to the induced high-radius subgraph of any such graph whose vertices satisfy \(\nu \le Mn\)\allowbreak{}.

Here is an optional uniform way of obtaining this ratio condition for every vertex of every nontrivial component. Choose \(0<\delta \le 1\)\allowbreak{} and define

\begin{equation*}
\fitmath[0pt]{\eta _{\Gamma}(\omega)=\min  |\omega  \cdot  h-a|,}
\end{equation*}
where the minimum runs over \((h,a)\in\mathbb Z^2\times\mathbb Z\)
with \(0<\max(|h|_\infty,|a|)\le\Gamma\).
Let \(A_\delta\) be the subset of the frequency box where
\(\eta_\Gamma<\delta\).
When \(h=0\), the integer \(a\) is nonzero and cannot give this strict
inequality. For each remaining pair the strip argument of Section~1 gives
area at most \(4\sqrt2\,\Omega\delta\), since \(|h|\ge1\).
There are at most \((2\Gamma+1)^3\) such pairs. Therefore

\begin{equation*}
\fitmath[50pt]{|A_{\delta}|\le C \Omega  \Gamma ^{3} \delta .}
\tag{4.2}
\end{equation*}
Use the constants of \hyperref[app:fact21]{Appendix~U}:

\begin{equation*}
\fitmath[50pt]{\begin{gathered}
A=8+\pi ^{2}, B_{0}=A+1/4, L_{0}=\sqrt{1+A/4}, c=\pi /\sqrt{2B_{0}},\\
C_{\mathrm{iso}}=\max (1,((2\Omega +L_{0}+\Theta +1)/c)^{3}),\\
M_{\delta}=\Gamma +\max (2C_{\mathrm{iso}} \Gamma ^{3}, 8, 4\Omega  \Gamma , \sqrt{2\Theta}, (2A \Gamma /\delta)^{3/2}, \sqrt{2\Gamma /\delta}, 8\Theta /\delta).
\end{gathered}}
\tag{4.3}
\end{equation*}
Suppose \(\omega\notin A_\delta\). Apply the isolation theorem with frequency
norm bound \(2\Omega\) and the actual gap \(\eta_\Gamma\ge\delta\).
Each vertex of a component with at least two vertices has a distinct neighbor.
The contrapositive of the theorem gives
\(\nu<F(\Gamma,n,2\Omega,\Theta,\eta_\Gamma)\).
The explicit \(F\) equals \(\Gamma\) plus the maximum of
\[
 \begin{gathered}
 C_{\mathrm{iso}}\Gamma^3(n+1),\quad 8n,\quad
 4\Omega\Gamma,\quad \sqrt{2\Theta},\\
 (2A\Gamma/\eta_\Gamma)^{3/2}n,\quad
 \sqrt{2\Gamma/\eta_\Gamma},\quad 8\Theta/\eta_\Gamma .
 \end{gathered}
\]
Dividing by \(n\ge1\) and using \((n+1)/n\le2\) and then
\(\eta_\Gamma\ge\delta\) gives \(\nu/n<M_\delta\).
The isolation theorem is applied throughout at the original threshold \(\Theta\).

Take \(M=M_{\delta}\)\allowbreak{} in Section 3. Outside the union

\begin{equation*}
\fitmath[0pt]{A_{\delta} \cup  B(\Omega ,G,3/[4(1+M_{\delta})],\epsilon),}
\end{equation*}
whose measure is bounded by

\begin{equation*}
\fitmath[50pt]{\begin{gathered}
C \Omega  \Gamma ^{3} \delta\\
+C \Omega ^{2} G^{11}(1+M_{\delta})^{3} \epsilon ,
\end{gathered}}
\tag{4.4}
\end{equation*}
every high-radius connected component inside every nontrivial original singular component folds to one affine integer line. The two finite frequency exclusions are independent of the shift and all space/time locations. Isolated vertices require no ratio statement.

Finally take a chain $z_0,\ldots,z_L$ of distinct vertices with
at most $K\ge1$ time labels per spatial label $(\ell,n)$, where $K$
is integral. The number of vertices with $|\ell|+n<R_*$ is at most
\begin{equation*}
\fitmath[50pt]{K(2\lceil R_{\ast} \rceil+1)\lceil R_{\ast} \rceil.}
\tag{4.5}
\end{equation*}
Indeed $n,|\ell|\le\lceil R_*\rceil$ there. Removing these vertices
leaves at most one more high run than the number removed. Each
run folds onto one integer line, and each folded point has at most
two lifts. A singleton needs no ratio bound. Appendix~\ref{app:fact11}
bounds the number of distinct visits along each line.

\section{Comparison of the squared Bessel zeros with the action}\label{app:fact19}
The uniform expansion of Appendix~\ref{app:fact15} involves the
zeros of the Airy function. For the arithmetic argument we replace
the corresponding phases by an arithmetic progression. We compute
the first correction to the squared Bessel zeros and keep its
dependence on the ratio of the two indices.

\phantomsection\addcontentsline{toc}{subsection}{Statement}
Let \(J_\nu\)\allowbreak{} be the Bessel function of the first kind and let \(j_{\nu,n}\)\allowbreak{} be its \(n\)\allowbreak{}-th positive zero in increasing order. Let \(a_n<0\)\allowbreak{} be the negative zeros of the Airy function \(\operatorname{Ai}\)\allowbreak{}, ordered by increasing absolute value, and put \(q_n=\frac23|a_n|^{3/2}\)\allowbreak{}. For real \(\nu\ge0,t>0\)\allowbreak{}, define \(X(\nu,t)>\nu\)\allowbreak{} by

\begin{equation*}
\fitmath[0pt]{\sqrt{X(\nu,t)^2-\nu^2}-\nu\arccos(\nu/X(\nu,t))=t, \qquad E(\nu,t)=X(\nu,t)^2.}
\end{equation*}
For integer \(\nu\ge0,n\ge1\)\allowbreak{}, put

\begin{equation*}
\fitmath[0pt]{\beta_n=\pi(n-\tfrac14),\quad R=\nu+n,\quad E_\beta=E(\nu,\beta_n),\quad Q_\beta=E_\beta-\nu^2,\quad \mathcal D_{\nu,n}=\frac{E_\beta(3E_\beta+2\nu^2)}{12Q_\beta^2}.}
\end{equation*}
There are absolute constants \(c>0,C<\infty\)\allowbreak{} and an integer \(n_*\ge1\)\allowbreak{}, independent of both indices, for which all the following assertions hold.

The uniform affine-action expansion and the size of its first correction are

\begin{equation*}
\fitmath[50pt]{\begin{gathered}
\left|j_{\nu,n}^2-E_\beta-\mathcal D_{\nu,n}\right| \le C R^{4/3}n^{-10/3},\\
 \frac14\le\mathcal D_{\nu,n},\\
 c(R/n)^{4/3}\le\mathcal D_{\nu,n}\le C(R/n)^{4/3}.
\end{gathered}}
\tag{1}
\end{equation*}
In particular, for every \(\nu\ge0,n\ge1\)\allowbreak{},

\begin{equation*}
\fitmath[50pt]{|j_{\nu,n}^2-E_\beta|\le C(1+\nu/n)^{4/3},}
\tag{2}
\end{equation*}
and, whenever \(n\ge n_*\)\allowbreak{},

\begin{equation*}
\fitmath[50pt]{\tfrac12\mathcal D_{\nu,n}\le j_{\nu,n}^2-E_\beta \le\tfrac32\mathcal D_{\nu,n}.}
\tag{3}
\end{equation*}
The remainder in (1) divided by \(\mathcal D_{\nu,n}\)\allowbreak{} has absolute value at most \(Cn^{-2}\)\allowbreak{}. At order zero, \(E_\beta=\beta_n^2\)\allowbreak{}, \(\mathcal D_{0,n}=1/4\)\allowbreak{}, and

\begin{equation*}
\fitmath[50pt]{j_{0,n}^2-\beta_n^2=\tfrac14+O(n^{-2})\qquad(n\to\infty).}
\tag{4}
\end{equation*}
In the joint turning limit \(n\to\infty,\ \nu/n\to\infty\)\allowbreak{},

\begin{equation*}
\fitmath[50pt]{j_{\nu,n}^2-E_\beta= \frac{5}{12\,3^{4/3}}(\nu/\beta_n)^{4/3} \left[1+O(n^{-2})+O((\beta_n/\nu)^{2/3})\right].}
\tag{5}
\end{equation*}
The constants in these two error terms are absolute once \(\beta_n/\nu\)\allowbreak{} is sufficiently small. For each fixed \(n\ge1\)\allowbreak{}, the distinct fixed-index limit is

\begin{equation*}
\fitmath[50pt]{j_{\nu,n}^2-E_\beta= 3^{2/3}\nu^{4/3}(q_n^{2/3}-\beta_n^{2/3})+O_n(\nu^{2/3}) \quad(\nu\to\infty\text{ through integers}).}
\tag{6}
\end{equation*}
No sign claim for the coefficient in (6) at each small fixed \(n\)\allowbreak{} is required.

Here is a threshold-transfer consequence that retains the true spatial indices. For any \(\omega\in\mathbb R^2\)\allowbreak{}, \(\vartheta\in\mathbb R\)\allowbreak{}, site \(s=(k,\ell,n)\in\mathbb Z^2\times\mathbb Z\times\mathbb N\)\allowbreak{}, where \(\mathbb N=\{1,2,\ldots\}\)\allowbreak{}, and threshold \(\Theta\ge0\)\allowbreak{}, put \(\nu=|\ell|\)\allowbreak{} and

\begin{equation*}
\fitmath[0pt]{d(s)=j_{\nu,n}^2+1-(\omega\cdot k+\vartheta)^2, \quad d_0(s)=E_\beta+1-(\omega\cdot k+\vartheta)^2, \quad d_1(s)=E_\beta+\mathcal D_{\nu,n}+1-(\omega\cdot k+\vartheta)^2.}
\end{equation*}
Then

\begin{equation*}
\fitmath[50pt]{|d(s)-d_0(s)|\le C(1+\nu/n)^{4/3},\qquad |d(s)-d_1(s)|\le CR^{4/3}n^{-10/3}.}
\tag{7}
\end{equation*}
Each bound \(|d-d_i|\le b_i\)\allowbreak{} implies both \(|d|\le\Theta\Rightarrow|d_i|\le\Theta+b_i\)\allowbreak{} and \(|d_i|\le\Theta\Rightarrow|d|\le\Theta+b_i\)\allowbreak{}. Thus on \(\nu/n\le M\)\allowbreak{}, for any fixed real \(M\ge0\)\allowbreak{}, the bare action permits widening by \(C(1+M)^{4/3}\)\allowbreak{}, independent of the indices. On any family with \(n\ge n_*\)\allowbreak{} and unbounded \(\nu/n\)\allowbreak{}, the absolute discrepancy between the true squared spectrum and bare action is unbounded. For corrected action, an additional tolerance \(\eta>0\)\allowbreak{} is ensured by

\begin{equation*}
\fitmath[50pt]{R\le(\eta/C)^{3/4}n^{5/2}.}
\tag{8}
\end{equation*}
For comparison, if \(\mathcal J_{\nu,n}\)\allowbreak{} is exactly the explicit two-correction approximation in \hyperref[app:fact15]{Appendix~O}, then

\begin{equation*}
\fitmath[50pt]{|j_{\nu,n}^2-\mathcal J_{\nu,n}^2|\le CR^{-4};}
\tag{9}
\end{equation*}
the same threshold transfer with model \(\mathcal J_{\nu,n}^2\)\allowbreak{} therefore has tolerance \(\eta\)\allowbreak{} whenever \(R\ge(C/\eta)^{1/4}\)\allowbreak{}. These are pointwise statements. No derivatives of any spectral remainder, estimates for chain length, or operator inverse estimates are asserted.

\subsection*{Proof}\phantomsection\addcontentsline{toc}{subsection}{Proof}
We start with the expansion of \hyperref[app:fact15]{Appendix~O}.
To replace \(q_n\) by \(\beta_n\) we shall use the derivatives
computed in \hyperref[app:fact20]{Appendix~T}. We first estimate
the coefficients of the expansion.

\subsubsection*{1. Bounds for the coefficients}
For real \(z>1\)\allowbreak{} define

\begin{equation*}
\fitmath[0pt]{F(z)=\sqrt{z^2-1}-\arccos(1/z)=\tfrac23(-\zeta(z))^{3/2}, \qquad \sigma(z)=\sqrt{\zeta(z)/(1-z^2)}>0,}
\end{equation*}
where \(\zeta<0\)\allowbreak{}. The coefficient functions used in \hyperref[app:fact15]{Appendix~O} are

\begin{equation*}
\fitmath[0pt]{U_1=\frac{10\sigma^3-6\sigma\zeta-5}{48\zeta^2},}
\end{equation*}

\begin{equation*}
\fitmath[0pt]{U_2=\frac{11050\sigma^9-19890\sigma^7\zeta+9558\sigma^5\zeta^2-125\sigma^6+150\sigma^4\zeta-45\sigma^2\zeta^2-250(3\zeta^3-2)\sigma^3-300\sigma\zeta-1600}{11520\zeta^5},}
\end{equation*}

\begin{equation*}
\fitmath[50pt]{b_1=-U_1/\zeta',\qquad b_2=-\bigl(\tfrac12\zeta''b_1^2+U_1'b_1+U_2\bigr)/\zeta'.}
\tag{10}
\end{equation*}
Primes in (10) mean \(z\)\allowbreak{}-derivatives. We prove, with values at 1 defined by analytic continuation,

\begin{equation*}
\fitmath[50pt]{|b_1(z)|\le Bz^{-1},\qquad |b_1'(z)|\le Bz^{-2},\qquad |b_2(z)|\le Bz^{-3}\qquad(z\ge1)}
\tag{11}
\end{equation*}
for an absolute finite \(B\)\allowbreak{}.

First we prove removability at the turning point. Since \(F'(z)=\sqrt{z^2-1}/z\)\allowbreak{}, putting \(h=z-1\)\allowbreak{} gives

\begin{equation*}
\fitmath[0pt]{F(1+h)=\int_0^h v^{1/2}\frac{\sqrt{2+v}}{1+v}\,dv=h^{3/2}G(h).}
\end{equation*}
The Taylor series of \(\sqrt{2+v}/(1+v)\)\allowbreak{}, integrated term by term near zero, defines a real analytic \(G\)\allowbreak{} with \(G(0)=2\sqrt2/3\)\allowbreak{}. Therefore

\begin{equation*}
\fitmath[50pt]{\zeta(1+h)=-h[(3/2)G(h)]^{2/3},\qquad \sigma(1+h)^2=[(3/2)G(h)]^{2/3}/(2+h).}
\tag{12}
\end{equation*}
Both functions have real analytic extensions around \(h=0\)\allowbreak{}, taking the positive branch for \(\sigma\)\allowbreak{}; \(\zeta'(1)=-2^{1/3}\ne0\)\allowbreak{}. Thus \(\sigma\)\allowbreak{}, expressed as a function of \(\zeta\)\allowbreak{}, is analytic near zero. The rational formulas for \(U_1,U_2\)\allowbreak{} are consequently meromorphic in \(\zeta\)\allowbreak{}, with possible poles of finite integral order only.

Write \(\partial_\zeta=-z\sigma\partial_z\)\allowbreak{}. Direct differentiation gives

\begin{equation*}
\fitmath[50pt]{\zeta'=-1/(z\sigma),\qquad \sigma'=(2z^2\sigma^3-1)/(2z\zeta).}
\tag{13}
\end{equation*}
Define a function \(\psi\)\allowbreak{} for \(z>1\)\allowbreak{} by either of the following equal expressions:

\begin{equation*}
\fitmath[50pt]{\psi=\frac5{16\zeta^2}+\frac{\zeta z^2(z^2+4)}{4(z^2-1)^3} =\frac{-1/(4z^2)}{(\zeta')^2} +\frac{\zeta'''}{2(\zeta')^3}-\frac{3(\zeta'')^2}{4(\zeta')^4}.}
\tag{14}
\end{equation*}
The equality is a differentiation identity: use \(\zeta(\zeta')^2=(1-z^2)/z^2\)\allowbreak{} and its first two derivatives. More explicitly, putting \(p=\zeta'\)\allowbreak{} gives \(p'/p=1/[z(z^2-1)]-p/(2\zeta)\)\allowbreak{}; substitution of this expression and its derivative into the right side of (14) yields the left side. By (12), the right side of (14) is analytic at \(z=1\)\allowbreak{}, and hence \(\psi\)\allowbreak{} is analytic in \(\zeta\)\allowbreak{} at zero.

The two identities needed to remove the coefficient poles are

\begin{equation*}
\fitmath[50pt]{\begin{gathered}
U_1+2\zeta\partial_\zeta U_1=\psi, \\
 U_2+2\zeta\partial_\zeta U_2 =-2U_1\partial_\zeta U_1-\zeta(\partial_\zeta U_1)^2 +\tfrac12\partial_\zeta^3U_1.
\end{gathered}}
\tag{15}
\end{equation*}
Here is a finite algebraic verification, including the cancellation in the second identity. For formal variables \(s,t\)\allowbreak{}, let \(P_1,P_2\)\allowbreak{} be the displayed numerators of \(U_1,U_2\)\allowbreak{} with \(\sigma,\zeta\)\allowbreak{} replaced by \(s,t\)\allowbreak{}. Define

\begin{equation*}
\fitmath[0pt]{\mathscr R_pP=t\partial_tP+\tfrac12(s-2s^4+2ts^2)\partial_sP-pP.}
\end{equation*}
Equations (13) give \(\partial_\zeta(t^{-p}P)=t^{-p-1}\mathscr R_pP\)\allowbreak{} at \((s,t)=(\sigma,\zeta)\)\allowbreak{}. In particular the rule on monomials is

\begin{equation*}
\fitmath[50pt]{\mathscr R_p(s^it^j)=(j+i/2-p)s^it^j-is^{i+3}t^j+is^{i+1}t^{j+1}.}
\tag{16}
\end{equation*}
Put \(P_{11}=\mathscr R_2P_1\)\allowbreak{}, \(P_{12}=\mathscr R_3P_{11}\)\allowbreak{}, and \(P_{13}=\mathscr R_4P_{12}\)\allowbreak{}. The exact polynomial identities are

\begin{equation*}
\fitmath[0pt]{P_1+2\mathscr R_2P_1=3(5-20s^6+24ts^4-4t^2s^2),}
\end{equation*}

\begin{equation*}
\fitmath[50pt]{P_2+2\mathscr R_5P_2=-10P_1P_{11}-5P_{11}^2+120P_{13}.}
\tag{17}
\end{equation*}
To check every coefficient of (17), on \(s\ne0\)\allowbreak{} put \(u=s^3,v=t/s^2\)\allowbreak{}, and define \(T_k f=(v-1)(3kf-2vf')\)\allowbreak{}, where this prime means \(v\)\allowbreak{}-differentiation. Then

\begin{equation*}
\fitmath[0pt]{\mathscr R_p(u^kf)=(3k/2-p)u^kf+u^{k+1}T_kf.}
\end{equation*}
Set

\begin{equation*}
\fitmath[0pt]{\begin{aligned}
a&=10-6v,\qquad b=T_1a=-30+36v-6v^2,\\
c&=T_2b=180-324v+156v^2-12v^3,\\
d&=T_3c=-1620+3888v-3048v^2+816v^3-36v^4,\\
B_0&=11050-19890v+9558v^2-750v^3.
\end{aligned}}
\end{equation*}
The polynomials in question become

\begin{equation*}
\fitmath[0pt]{\begin{aligned}
P_1&=-5+au,&P_2&=-1600+50au-\tfrac54a^2u^2+B_0u^3,\\
P_{11}&=10-\tfrac12au+bu^2,&
P_{12}&=-30+\tfrac34au-\tfrac12bu^2+cu^3,\\
P_{13}&=120-\tfrac{15}{8}au+\tfrac54bu^2+du^4.
\end{aligned}}
\end{equation*}
Both sides of the first identity in (17) equal \(15+2bu^2\)\allowbreak{}. The coefficients of \(u^0,u^1,u^2,u^3\)\allowbreak{} on both sides of the second identity are respectively

\begin{equation*}
\fitmath[0pt]{14400,\qquad -300a,\qquad \tfrac{15}{4}a^2+100b,\qquad -5ab.}
\end{equation*}
The coefficient of \(u^4\)\allowbreak{} agrees because

\begin{equation*}
\fitmath[0pt]{2T_3B_0=-5b^2+120d =-198900+477360v-374040v^2+100080v^3-4500v^4.}
\end{equation*}
There are no higher powers of \(u\)\allowbreak{}. This verifies (17) on \(s\ne0\)\allowbreak{}, and thus identically as polynomial identities in \(s,t\)\allowbreak{}. The relation \(z^2=1-t/s^2\)\allowbreak{} gives \(\psi=(5-20s^6+24ts^4-4t^2s^2)/(16t^2)\)\allowbreak{}. Dividing the first line of (17) by \(48t^2\)\allowbreak{} proves the first line of (15). Dividing the second by \(11520t^5\)\allowbreak{} proves the second: the factors are \(-2\cdot11520/48^2=-10\)\allowbreak{}, \(-11520/48^2=-5\)\allowbreak{}, and \(11520/(2\cdot48)=120\)\allowbreak{}, with precisely the powers of \(t\)\allowbreak{} displayed. This establishes (15) directly from the explicit formulas.

If a meromorphic function \(V(\zeta)\)\allowbreak{} satisfies \(V+2\zeta V'=H\)\allowbreak{}, where \(H\)\allowbreak{} is analytic, its lowest negative Laurent term \(v_m\zeta^m\)\allowbreak{}, if present, would give \((1+2m)v_m\zeta^m\ne0\)\allowbreak{} on the left for a negative integer \(m\)\allowbreak{}. This is impossible. Apply this argument to the first identity of (15) using analyticity of \(\psi\)\allowbreak{}. It proves analyticity of \(U_1\)\allowbreak{}. All derivatives on the right side of the second identity are then analytic, so a second application proves analyticity of \(U_2\)\allowbreak{}. As \(\zeta'(1)\ne0\)\allowbreak{}, (10) proves that \(b_1,b_2\)\allowbreak{} and \(b_1'\)\allowbreak{} are analytic at 1.

Next we prove decay at \(\infty\)\allowbreak{}, including the derivative bound rather than differentiating an unspecified remainder. Put \(w=1/z\)\allowbreak{} and

\begin{equation*}
\fitmath[0pt]{H(w)=\sqrt{1-w^2}-\tfrac\pi2 w+w\arcsin w.}
\end{equation*}
This is analytic near zero, \(H(0)=1\)\allowbreak{}, and \(F(z)=zH(1/z)\)\allowbreak{}. Consequently

\begin{equation*}
\fitmath[50pt]{\zeta=-z^{2/3}[(3/2)H(w)]^{2/3},\qquad \sigma=z^{-2/3}[(3/2)H(w)]^{1/3}(1-w^2)^{-1/2}.}
\tag{18}
\end{equation*}
The two bracketed analytic factors have nonzero limits. In each monomial \(\sigma^i\zeta^j\)\allowbreak{} of either numerator in (10), the integer \(i-j\)\allowbreak{} is a nonnegative multiple of three. Each monomial is therefore a nonnegative even integral power of \(w\)\allowbreak{} times an analytic function near zero. Dividing by the denominators now shows, with analytic functions \(K_1,K_2\)\allowbreak{} near zero,

\begin{equation*}
\fitmath[0pt]{U_1(z)=z^{-4/3}K_1(1/z),\qquad U_2(z)=z^{-10/3}K_2(1/z).}
\end{equation*}
Differentiation of these convergent representations gives \(|U_1'|\le Cz^{-7/3}\)\allowbreak{}, while (18) and (13) give \(-\zeta'\asymp z^{-1/3}\)\allowbreak{} and \(|\zeta''|\le Cz^{-4/3}\)\allowbreak{}. Formula (10) yields \(|b_1|\le Cz^{-1}\)\allowbreak{}. The identity

\begin{equation*}
\fitmath[0pt]{b_1'=-U_1'/\zeta'+U_1\zeta''/(\zeta')^2}
\end{equation*}
gives \(|b_1'|\le Cz^{-2}\)\allowbreak{}. Each of \(\zeta''b_1^2\)\allowbreak{}, \(U_1'b_1\)\allowbreak{}, and \(U_2\)\allowbreak{} is bounded by \(Cz^{-10/3}\)\allowbreak{}; division by \(|\zeta'|\)\allowbreak{} gives \(|b_2|\le Cz^{-3}\)\allowbreak{}. On a remaining compact interval \([1,Z]\)\allowbreak{}, analyticity just proved and \(\zeta'\ne0\)\allowbreak{} give finite bounds; multiplication by \(z,z^2,z^3\)\allowbreak{} is bounded there. Increasing \(B\)\allowbreak{} proves (11) globally. No spectral remainder has been differentiated.

\subsubsection*{2. The Airy phases and the error in the squared zeros}
The Airy-zero asymptotics used here are equations 9.9.6 and 9.9.18 of the NIST Digital Library of Mathematical Functions \cite{DLMF-Ch9-AiZeros}. The negative real Ai zeros are numbered by increasing absolute value, exactly as in this statement. With \(u_n=3\pi(4n-1)/8=3\beta_n/2\)\allowbreak{}, its Poincare expansion implies

\begin{equation*}
\fitmath[0pt]{|a_n|=u_n^{2/3}\left(1+\frac5{48u_n^2}+O(u_n^{-4})\right)\quad(n\to\infty).}
\end{equation*}
The next displayed relative term is \(-5/(36u_n^4)\)\allowbreak{}, so this error interpretation uses an actual truncation of the stated Poincare asymptotic expansion. Raising to the power \(3/2\)\allowbreak{} gives

\begin{equation*}
\fitmath[50pt]{q_n=\beta_n+\frac{\gamma}{\beta_n}+e_n, \qquad \gamma=\frac5{72},\qquad |e_n|\le C_A n^{-3}.}
\tag{19}
\end{equation*}
The bound in (19) extends to all \(n\ge1\)\allowbreak{} by increasing \(C_A\)\allowbreak{} over the finite initial set. Likewise, \(q_n\asymp\beta_n\asymp n\)\allowbreak{}, and \(|q_n-\beta_n|\le Cn^{-1}\)\allowbreak{} for every \(n\ge1\)\allowbreak{}. These are estimates of discrete scalar values; no interpolation or derivative estimate is used. The Airy-zero expansion and its ordering convention are those stated in the cited DLMF formulas.

For \(\nu\ge1\)\allowbreak{}, put \(z_q=X(\nu,q_n)/\nu\)\allowbreak{} and \(z_\beta=X(\nu,\beta_n)/\nu\)\allowbreak{}. Homogeneity of the action gives \(\nu F(z_q)=q_n\)\allowbreak{}, and hence \(\zeta(z_q)=\nu^{-2/3}a_n\)\allowbreak{}. Thus \(z_q\)\allowbreak{} is exactly the argument \(z_0\)\allowbreak{} in \hyperref[app:fact15]{Appendix~O}, and its approximation reads

\begin{equation*}
\fitmath[50pt]{\mathcal J_{\nu,n}=\nu z_q+\nu^{-1}b_1(z_q)+\nu^{-3}b_2(z_q).}
\tag{20}
\end{equation*}
\hyperref[app:fact20]{Appendix~T} and \(q_n\asymp n\)\allowbreak{} give \(\nu z_q\asymp R\)\allowbreak{}. By (11), the two corrections in (20) are respectively \(O(R^{-1})\)\allowbreak{} and \(O(R^{-3})\)\allowbreak{}. Therefore \(|\mathcal J_{\nu,n}|\le CR\)\allowbreak{}, and the spectral bound in \hyperref[app:fact15]{Appendix~O} implies \(j_{\nu,n}\le CR\)\allowbreak{}. Factoring the difference of squares gives

\begin{equation*}
\fitmath[50pt]{|j_{\nu,n}^2-\mathcal J_{\nu,n}^2|\le CR^{-4}.}
\tag{21}
\end{equation*}
For \(\nu=0\)\allowbreak{}, the explicit polynomial defining \(\mathcal J_{0,n}\)\allowbreak{} in that proposition is \(O(n)\)\allowbreak{}, and the same argument gives (21).

For \(\nu\ge1\)\allowbreak{}, squaring (20) exactly gives

\begin{equation*}
\fitmath[50pt]{\begin{aligned}
\mathcal J_{\nu,n}^2=E(\nu,q_n)&+2z_qb_1(z_q)
+\nu^{-2}\bigl(b_1(z_q)^2+2z_qb_2(z_q)\bigr)\\
&+2\nu^{-4}b_1(z_q)b_2(z_q)+\nu^{-6}b_2(z_q)^2.
\end{aligned}}
\tag{22}
\end{equation*}
The last three displayed summands have bounds \(CR^{-2},CR^{-4},CR^{-6}\)\allowbreak{}, respectively. Defining \(A(z)=2zb_1(z)\)\allowbreak{}, we obtain

\begin{equation*}
\fitmath[50pt]{j_{\nu,n}^2=E(\nu,q_n)+A(z_q)+O(R^{-2}).}
\tag{23}
\end{equation*}
This reduction is used only to find the first affine-action correction. Estimate (21) retains the full square (22) when higher pointwise accuracy is needed.

\subsubsection*{3. Cancellation of the first correction terms}
For every action \(t\)\allowbreak{} on the segment with endpoints \(q_n,\beta_n\)\allowbreak{}, we have \(t\asymp n\)\allowbreak{} and \(\nu+t\asymp R\)\allowbreak{}, with absolute comparison constants by (19). \hyperref[app:fact20]{Appendix~T} supplies

\begin{equation*}
\fitmath[50pt]{E(\nu,t)\asymp R^2,\quad Q(\nu,t):=E(\nu,t)-\nu^2\asymp R^{4/3}n^{2/3}, \quad |E_{tt}(\nu,t)|\le CR^{4/3}n^{-4/3}.}
\tag{24}
\end{equation*}
Differentiating only the defining smooth action equation yields

\begin{equation*}
\fitmath[50pt]{X_t=X/\sqrt Q,\qquad E_t=2E/\sqrt Q\asymp R^{4/3}n^{-1/3}.}
\tag{25}
\end{equation*}
Taylor's theorem with integral remainder, (19), and (24)-(25) give

\begin{equation*}
\fitmath[50pt]{E(\nu,q_n)=E_\beta+\frac{\gamma}{\beta_n}E_t(\nu,\beta_n) +O(R^{4/3}n^{-10/3}).}
\tag{26}
\end{equation*}
Indeed the omitted linear part is \(e_nE_t\)\allowbreak{}, with bound \(CR^{4/3}n^{-10/3}\)\allowbreak{}. The quadratic remainder has bound \(CR^{4/3}n^{-4/3}|q_n-\beta_n|^2\)\allowbreak{}, which has the same order.

By (11), \(|A'(z)|\le C/z\)\allowbreak{}. For \(z=X(\nu,t)/\nu\)\allowbreak{}, (25) gives \(z_t=z/\sqrt Q\)\allowbreak{}, so

\begin{equation*}
\fitmath[50pt]{|A(z_q)-A(z_\beta)|\le C|q_n-\beta_n|R^{-2/3}n^{-1/3} \le CR^{-2/3}n^{-4/3}.}
\tag{27}
\end{equation*}
Both (27) and \(R^{-2}\)\allowbreak{} are at most \(CR^{4/3}n^{-10/3}\)\allowbreak{}, since their respective ratios to this bound are \((n/R)^2\)\allowbreak{} and \((n/R)^{10/3}\)\allowbreak{}, at most 1.

It remains to compute the exact leading sum in (23) and (26). At \(z=z_\beta\)\allowbreak{}, we have \(\beta_n=\nu F(z)\)\allowbreak{}. Equations (10),(13),(25) give

\begin{equation*}
\fitmath[0pt]{\frac{\gamma}{\beta_n}E_t(\nu,\beta_n) =\frac{5z^2}{36F(z)\sqrt{z^2-1}}, \quad A(z)=\frac{z^2\sigma(10\sigma^3-6\sigma\zeta-5)}{24\zeta^2}.}
\end{equation*}
Since

\begin{equation*}
\fitmath[0pt]{\frac{\sigma}{\zeta^2}=\frac{2}{3F(z)\sqrt{z^2-1}},\quad \frac{\sigma^4}{\zeta^2}=(z^2-1)^{-2},\quad \frac{\sigma^2}{\zeta}=-(z^2-1)^{-1},}
\end{equation*}
the term \(-5\)\allowbreak{} in the numerator of \(A\)\allowbreak{} cancels the entire preceding Airy-mesh correction. The remaining two terms give

\begin{equation*}
\fitmath[50pt]{\frac{\gamma}{\beta_n}E_t(\nu,\beta_n)+A(z_\beta) =\frac{z_\beta^2(3z_\beta^2+2)}{12(z_\beta^2-1)^2} =\frac{E_\beta(3E_\beta+2\nu^2)}{12Q_\beta^2} =\mathcal D_{\nu,n}.}
\tag{28}
\end{equation*}
Combining (23),(26)-(28) proves (1)'s error bound for \(\nu\ge1\)\allowbreak{}.

For \(\nu=0\)\allowbreak{}, the action equation gives \(X(0,t)=t\)\allowbreak{}, and thus \(\mathcal D_{0,n}=1/4\)\allowbreak{}. By Appendix~\ref{app:fact15}, \(\mathcal J_{0,n}=\beta_n+1/(8\beta_n)-31/(384\beta_n^3)\)\allowbreak{}. Its square equals \(\beta_n^2+1/4+O(n^{-2})\)\allowbreak{}, with a bound valid for all \(n\ge1\)\allowbreak{} because \(\beta_n\ge3\pi/4\)\allowbreak{}. Equation (21) proves the error bound in (1) for this case, since \(R^{4/3}n^{-10/3}=n^{-2}\)\allowbreak{}, and proves (4).

\subsubsection*{4. The sign and size of the correction near the turning point}
Put \(v=\nu^2/E_\beta\in[0,1)\)\allowbreak{}. Then

\begin{equation*}
\fitmath[0pt]{\mathcal D_{\nu,n}=\frac{3+2v}{12(1-v)^2}\ge\tfrac14.}
\end{equation*}
Using (24) at \(\beta_n\)\allowbreak{} in its defining rational expression gives \(\mathcal D_{\nu,n}\asymp R^4/(R^{8/3}n^{4/3})=(R/n)^{4/3}\)\allowbreak{}. Dividing the error bound already proved by this positive comparison gives an absolute bound \(C_0n^{-2}\)\allowbreak{} for the relative error. Choose \(n_*\)\allowbreak{} large enough that \(C_0n_*^{-2}\le1/2\)\allowbreak{}. This proves (3). Since \(n^{-2}\le1\)\allowbreak{} for every \(n\ge1\)\allowbreak{}, it also proves (2) for all indices, without a sign assumption at the finitely many small radial indices.

For \(0<\beta_n/\nu\le r_0\)\allowbreak{}, with a sufficiently small absolute \(r_0\)\allowbreak{}, \hyperref[app:fact20]{Appendix~T} gives

\begin{equation*}
\fitmath[0pt]{Q_\beta=3^{2/3}\nu^{4/3}\beta_n^{2/3} \left(1+O((\beta_n/\nu)^{2/3})\right).}
\end{equation*}
Therefore \(E_\beta=\nu^2(1+O((\beta_n/\nu)^{2/3}))\)\allowbreak{}. Substitution in the rational expression for \(\mathcal D\)\allowbreak{} yields

\begin{equation*}
\fitmath[0pt]{\mathcal D_{\nu,n}=\frac5{12\,3^{4/3}}(\nu/\beta_n)^{4/3} \left(1+O((\beta_n/\nu)^{2/3})\right).}
\end{equation*}
Combining this with the relative error \(O(n^{-2})\)\allowbreak{} proves (5). For a fixed \(n\)\allowbreak{}, apply the same small-action-ratio expansion separately at the two fixed positive actions \(q_n\)\allowbreak{} and \(\beta_n\)\allowbreak{}. It gives

\begin{equation*}
\fitmath[0pt]{E(\nu,q_n)-E(\nu,\beta_n) =3^{2/3}\nu^{4/3}(q_n^{2/3}-\beta_n^{2/3})+O_n(\nu^{2/3}).}
\end{equation*}
By (11), \(A\)\allowbreak{} is bounded. Equation (23) then proves (6); the bounded term is absorbed into \(O_n(\nu^{2/3})\)\allowbreak{}. This argument retains the exact Airy zero for each fixed radial index.

\subsubsection*{5. Comparison of the resonance inequalities}
The two differences in (7) cancel the identical time term and the identical fixed mass 1, so (7) is precisely (2) and the error bound in (1). Both implications stated after (7) follow from the triangle inequality. On \(\nu/n\le M\)\allowbreak{}, the first bound is at most \(C(1+M)^{4/3}\)\allowbreak{}. On a family with \(n\ge n_*\)\allowbreak{} and unbounded \(\nu/n\)\allowbreak{}, (3) and the lower comparison for \(\mathcal D\)\allowbreak{} force an unbounded positive discrepancy. Solving \(CR^{4/3}n^{-10/3}\le\eta\)\allowbreak{} for \(R\)\allowbreak{} gives (8). Equation (21) is (9), whose tolerance condition follows by solving \(CR^{-4}\le\eta\)\allowbreak{}. All constants may be enlarged once to a common absolute \(C\)\allowbreak{}. The estimates use only the pointwise remainder and are uniform in the time shift and both angular signs. This completes the proof.

\section{Derivatives and curvature of the action}\label{app:fact20}
We collect the estimates for the inverse \(X(\nu,t)\) of the radial
action. The Hessian of the homogeneous function \(X\) annihilates
the vector \((\nu,t)\), while that of \(X^2\) has one positive and
one negative eigenvalue. We compute both Hessians in the angular
coordinates used in Section~\DiskRef{sec:geometry}{3}.

\phantomsection\addcontentsline{toc}{subsection}{Statement}
Let \(\mathcal D=\{(\nu,t)\in\mathbb R^2:\nu\geq0,\ t>0\}\)\allowbreak{}. For \((\nu,t)\in\mathcal D\)\allowbreak{}, let \(X=X(\nu,t)>\nu\)\allowbreak{} be the unique solution of

\begin{equation*}
\fitmath[0pt]{\sqrt{X^2-\nu^2}-\nu\arccos(\nu/X)=t.}
\end{equation*}
Set \(E=X^2\)\allowbreak{}, \(Q=E-\nu^2\)\allowbreak{}, \(R=\nu+t\)\allowbreak{}, \(\rho=t/R\)\allowbreak{}, and \(W=R^{4/3}t^{2/3}\)\allowbreak{}. Partial derivatives at \(\nu=0\)\allowbreak{} mean the derivatives of the smooth local extension given by the same equation. Set

\begin{equation*}
\fitmath[0pt]{\theta=\arccos(\nu/X)\in(0,\pi/2],\quad s=\sin\theta,\quad c=\cos\theta,\quad h=s-\theta c.}
\end{equation*}
All constants below are independent of \(\nu,t\)\allowbreak{}.

\textbf{Global weighted calculus.} There are positive constants \(c_0,C_0\)\allowbreak{} such that

\begin{equation*}
\fitmath[50pt]{c_0R\leq X\leq C_0R,\qquad c_0W\leq Q\leq C_0W, \qquad c_0\rho^{1/3}\leq\theta\leq C_0\rho^{1/3}.}
\tag{1}
\end{equation*}
For every pair of nonnegative integers \(a,b\)\allowbreak{}, there is a constant \(C_{a,b}\)\allowbreak{} such that

\begin{equation*}
\fitmath[50pt]{|\partial_\nu^a\partial_t^bQ(\nu,t)| \leq C_{a,b}R^{4/3-a}t^{2/3-b}.}
\tag{2}
\end{equation*}
For a vector \(v=(A,B)\in\mathbb R^2\)\allowbreak{}, write \(D_v=A\partial_\nu+B\partial_t\)\allowbreak{} and \(\eta=|A|/R+|B|/t\)\allowbreak{}. Suppose \(|A|\leq R/4\)\allowbreak{}, \(|B|\leq t/4\)\allowbreak{}, and the segment \(p+uv\)\allowbreak{}, \(0\leq u\leq1\)\allowbreak{}, lies in \(\mathcal D\)\allowbreak{}, where \(p=(\nu,t)\)\allowbreak{}. For every integer \(m\geq0\)\allowbreak{},

\begin{equation*}
\fitmath[50pt]{\left|E(p+v)-(\nu+A)^2- \sum_{j=0}^{m}\frac{D_v^jQ(p)}{j!}\right| \leq C_mW\eta^{m+1}.}
\tag{3}
\end{equation*}
Under the same small-step bounds \(|A|\leq R/4\)\allowbreak{} and \(|B|\leq t/4\)\allowbreak{}, if the entire segment \(p+uv\)\allowbreak{}, \(-1\leq u\leq1\)\allowbreak{}, lies in \(\mathcal D\)\allowbreak{}, define \(\Delta_v^2E(p)=E(p+v)+E(p-v)-2E(p)\)\allowbreak{}. Then

\begin{equation*}
\fitmath[50pt]{|\Delta_v^2E(p)-v^{\mathsf T}D^2E(p)v|\leq CW\eta^4, \qquad |\Delta_v^2E(p)|\leq 2A^2+CW\eta^2.}
\tag{4}
\end{equation*}
Here the constants in (3) and (4) are universal except for the indicated dependence on \(m\)\allowbreak{}.

\textbf{Directional curvature and its endpoints.} Define the column vectors \(u_\theta=(\theta,1)^{\mathsf T}\)\allowbreak{} and \(w_\theta=(h,-c)^{\mathsf T}\)\allowbreak{}. The Hessian, in the coordinate order \((\nu,t)\)\allowbreak{}, is

\begin{equation*}
\fitmath[50pt]{D^2E=\frac{2}{s^2}u_\theta u_\theta^{\mathsf T} -\frac{2}{s^4}w_\theta w_\theta^{\mathsf T}, \qquad \det D^2E=-\frac4{s^4}.}
\tag{5}
\end{equation*}
Here \(D^2E\)\allowbreak{} denotes the matrix of second partial derivatives and the products are outer products. There are universal \(0<c_1\leq C_1\)\allowbreak{} such that

\begin{equation*}
\fitmath[50pt]{c_1\leq E_{\nu\nu}\leq C_1,\qquad E_{tt}=\frac{2(s^2-c^2)}{s^4}.}
\tag{6}
\end{equation*}
Consequently the Hessian has one positive and one negative eigenvalue at every point. For \(\nu>0\)\allowbreak{}, putting \(\kappa=1-\pi/4\)\allowbreak{}, the sign of \(E_{tt}\)\allowbreak{} is the sign of \(t-\kappa\nu\)\allowbreak{}, and \(E_{tt}=0\)\allowbreak{} exactly at \(t=\kappa\nu\)\allowbreak{}. At \(\nu=0\)\allowbreak{}, \(X=t\)\allowbreak{}, \(E=t^2\)\allowbreak{}, and \(E_{tt}=2\)\allowbreak{}. For every real \(A\)\allowbreak{} with \(\nu\pm A\geq0\)\allowbreak{}, without any small-step restriction,

\begin{equation*}
\fitmath[50pt]{c_1A^2\leq E(\nu+A,t)+E(\nu-A,t)-2E(\nu,t)\leq C_1A^2.}
\tag{7}
\end{equation*}
As \(t/\nu\to0\)\allowbreak{} with \(\nu>0\)\allowbreak{},

\begin{equation*}
\fitmath[50pt]{Q=3^{2/3}\nu^{4/3}t^{2/3} \bigl(1+O((t/\nu)^{2/3})\bigr),\qquad E_{tt}=-\frac{2}{3^{4/3}}\nu^{4/3}t^{-4/3} \bigl(1+O((t/\nu)^{2/3})\bigr).}
\tag{8}
\end{equation*}
These error constants hold uniformly once \(0<t/\nu\leq r_0\)\allowbreak{} for a sufficiently small absolute \(r_0>0\)\allowbreak{}.

\textbf{Moves that preserve the large radial phase.} Fix any \(\zeta_0\in(0,2/\pi)\)\allowbreak{} and put \(P=t+\pi\nu/2\)\allowbreak{}. If \(A\in\mathbb R\)\allowbreak{}, \(\nu+A\geq0\)\allowbreak{}, and \((\nu+|A|)/P\leq\zeta_0\)\allowbreak{}, then

\begin{equation*}
\fitmath[50pt]{\left|E(\nu+A,t-\pi A/2)-E(\nu,t)+2\nu A+A^2\right| \leq C_{\zeta_0}\frac{|A|(\nu+|A|)^3}{P^2}.}
\tag{9}
\end{equation*}
The hypotheses ensure that both arguments are in \(\mathcal D\)\allowbreak{}. If also \(\nu-A\geq0\)\allowbreak{}, then

\begin{equation*}
\fitmath[50pt]{\left|\Delta_{(A,-\pi A/2)}^2E(\nu,t)+2A^2\right| \leq C_{\zeta_0}\frac{A^2(\nu+|A|)^2}{P^2}.}
\tag{10}
\end{equation*}
In particular, (9) covers fixed \(\nu,A\)\allowbreak{} and \(t\to\infty\)\allowbreak{}, and also moving labels with \((\nu+|A|)/t\to0\)\allowbreak{}. The result concerns the exact action model, not a replacement of an Airy zero mesh by an affine mesh.

\subsection*{Proof}\phantomsection\addcontentsline{toc}{subsection}{Proof}
\subsubsection*{The inverse of the radial action}
For \(x>\nu\geq0\)\allowbreak{}, define \(F(\nu,x)=\sqrt{x^2-\nu^2}-\nu\arccos(\nu/x)\)\allowbreak{}. Differentiation gives \(F_x=\sqrt{x^2-\nu^2}/x>0\)\allowbreak{}. Moreover \(F(\nu,x)\to0\)\allowbreak{} as \(x\downarrow\nu\)\allowbreak{}, and \(F(\nu,x)\to\infty\)\allowbreak{} as \(x\to\infty\)\allowbreak{}. For \(\nu=0\)\allowbreak{}, these assertions read \(F(0,x)=x\)\allowbreak{} for \(x>0\)\allowbreak{}. Thus the solution exists and is unique. The implicit function theorem gives smoothness on \(\nu>0,t>0\)\allowbreak{}. At a point \((0,t_0)\)\allowbreak{}, \(t_0>0\)\allowbreak{}, the displayed formula for \(F\)\allowbreak{} is smooth on an open neighborhood with \(|\nu|<x\)\allowbreak{}; since \(F_x>0\)\allowbreak{} there after shrinking the neighborhood, it also supplies the asserted smooth extension. Since \(F(\lambda\nu,\lambda x)=\lambda F(\nu,x)\)\allowbreak{} for \(\lambda>0\)\allowbreak{}, uniqueness gives \(X(\lambda\nu,\lambda t)=\lambda X(\nu,t)\)\allowbreak{}.

The definitions imply

\begin{equation*}
\fitmath[50pt]{\nu=Xc,\qquad t=Xh,\qquad R=X(c+h),\qquad \rho=\frac{h}{c+h},\qquad Q=X^2s^2.}
\tag{11}
\end{equation*}
On \(0<\theta\leq\pi/2\)\allowbreak{}, \(h'=\theta\sin\theta>0\)\allowbreak{}, so \(h>0\)\allowbreak{}. The function \(c+h\)\allowbreak{} is positive, extends continuously to the closed interval \([0,\pi/2]\)\allowbreak{}, and equals 1 at both endpoints. It therefore has positive minimum and finite maximum. Taylor's formula at zero gives

\begin{equation*}
\fitmath[50pt]{s=\theta+O(\theta^3),\quad c=1-\theta^2/2+O(\theta^4),\quad h=\theta^3/3+O(\theta^5).}
\tag{12}
\end{equation*}
Thus \(\rho/\theta^3\to1/3\)\allowbreak{} at zero, and \(s^2/((c+h)^2\rho^{2/3})\to3^{2/3}\)\allowbreak{}. Away from zero both ratios are positive continuous functions. Compactness applied to their continuous positive extensions proves (1).

\subsubsection*{Estimates for the mixed partial derivatives}
First take \(\nu>0\)\allowbreak{} and \(r=t/\nu\)\allowbreak{} sufficiently small. Equation (11) gives

\begin{equation*}
\fitmath[50pt]{r=\tan\theta-\theta=\theta^3 a(\theta^2),\qquad a(0)=1/3,}
\tag{13}
\end{equation*}
where \(a\)\allowbreak{} is real analytic near zero and positive there. Put \(y=r^{1/3}\)\allowbreak{}. The map \(\theta\mapsto\theta a(\theta^2)^{1/3}\)\allowbreak{} is odd and real analytic with nonzero derivative at zero. Its local inverse \(\theta=\psi(y)\)\allowbreak{} is odd and real analytic, with \(\psi'(0)=3^{1/3}\)\allowbreak{}. Since \(Q=\nu^2\tan^2\theta\)\allowbreak{}, the even analytic function \(\tan^2\psi(y)\)\allowbreak{} has the form \(y^2b(y^2)\)\allowbreak{}, where \(b\)\allowbreak{} is analytic near zero and \(b(0)=3^{2/3}\)\allowbreak{}. Consequently

\begin{equation*}
\fitmath[50pt]{Q=\nu^{4/3}t^{2/3}b(z),\qquad z=(t/\nu)^{2/3}.}
\tag{14}
\end{equation*}
Choose a fixed positive \(r_0\)\allowbreak{} small enough that \(b\)\allowbreak{} is smooth on an open neighborhood of \([0,r_0^{2/3}]\)\allowbreak{}. Since \(\partial_\nu z=-2z/(3\nu)\)\allowbreak{} and \(\partial_tz=2z/(3t)\)\allowbreak{}, repeated differentiation of (14) gives

\begin{equation*}
\fitmath[50pt]{\partial_\nu^a\partial_t^bQ =\nu^{4/3-a}t^{2/3-b}b_{a,b}(z).}
\tag{15}
\end{equation*}
Here each \(b_{a,b}\)\allowbreak{} is smooth and bounded on that fixed interval. To check the induction explicitly, differentiating any expression on the right replaces its coefficient by \((4/3-a)b_{a,b}-(2/3)zb_{a,b}'\)\allowbreak{} for a \(\nu\)\allowbreak{}-derivative, and by \((2/3-b)b_{a,b}+(2/3)zb_{a,b}'\)\allowbreak{} for a \(t\)\allowbreak{}-derivative. On this region \(R/\nu=1+r\)\allowbreak{} is bounded above and below, so (15) proves (2).

On the remaining region \(t/\nu\geq r_0\)\allowbreak{}, including \(\nu=0\)\allowbreak{}, normalize to \(R=1\)\allowbreak{}. The parameter \(\rho\)\allowbreak{} then belongs to the compact interval \([r_0/(1+r_0),1]\)\allowbreak{}. Smoothness already proved above bounds every mixed derivative on this interval. Homogeneity makes a derivative of total order \(a+b\)\allowbreak{} homogeneous of degree \(2-a-b\)\allowbreak{}, giving a bound \(CR^{2-a-b}\)\allowbreak{}. On this compact \(\rho\)\allowbreak{}-interval, \(R^{2-a-b}\)\allowbreak{} and \(R^{4/3-a}t^{2/3-b}\)\allowbreak{} differ by the bounded positive factor \(\rho^{b-2/3}\)\allowbreak{}. This completes (2).

\subsubsection*{Finite differences}
Along any segment in (3), or along the symmetric segment in (4), write \(R_u=\nu+uA+t+uB\)\allowbreak{} and \(t_u=t+uB\)\allowbreak{}. The step restrictions give

\begin{equation*}
\fitmath[50pt]{R/2\leq R_u\leq3R/2,\qquad 3t/4\leq t_u\leq5t/4.}
\tag{16}
\end{equation*}
Expanding \(D_v^j\)\allowbreak{} by the binomial theorem and using (2) and (16) yields

\begin{equation*}
\fitmath[50pt]{|D_v^jQ(p+uv)|\leq C_jW \sum_{a+b=j}\binom ja (|A|/R)^a(|B|/t)^b =C_jW\eta^j.}
\tag{17}
\end{equation*}
The one-variable Taylor formula with integral remainder, applied to \(u\mapsto Q(p+uv)\)\allowbreak{}, proves (3). Applying it through degree three at \(u=1\)\allowbreak{} and \(u=-1\)\allowbreak{} and adding cancels the odd powers and bounds the remainder by \(CW\eta^4\)\allowbreak{}. The term \(\nu^2\)\allowbreak{} has second difference exactly \(2A^2\)\allowbreak{}, so the first estimate of (4) follows. The identity

\begin{equation*}
\fitmath[50pt]{\Delta_v^2Q(p)=\int_{-1}^1(1-|u|)D_v^2Q(p+uv)\,du}
\tag{18}
\end{equation*}
and (17) prove the second estimate. The same formulas hold when an endpoint has \(\nu=0\)\allowbreak{}, by the local extension or by continuity from interior segments.

\subsubsection*{The Hessians of \(X\) and \(X^2\)}
One has \(F_x=s\)\allowbreak{} and \(F_\nu=-\theta\)\allowbreak{}, hence

\begin{equation*}
\fitmath[50pt]{dX=\frac{\theta\,d\nu+dt}{s}.}
\tag{19}
\end{equation*}
Differentiating \(\cos\theta=\nu/X\)\allowbreak{} and substituting (19) gives

\begin{equation*}
\fitmath[50pt]{d\theta=\frac{-h\,d\nu+c\,dt}{Xs^2}.}
\tag{20}
\end{equation*}
The derivatives of \(\theta/s\)\allowbreak{} and \(1/s\)\allowbreak{} with respect to \(\theta\)\allowbreak{} are \(h/s^2\)\allowbreak{} and \(-c/s^2\)\allowbreak{}. Thus

\begin{equation*}
\fitmath[50pt]{D^2X=-\frac1{Xs^4}
\begin{pmatrix}h^2&-hc\\-hc&c^2\end{pmatrix}.}
\tag{21}
\end{equation*}
Using \(D^2(X^2)=2\nabla X\nabla X^{\mathsf T}+2XD^2X\)\allowbreak{} proves (5)'s matrix formula. The determinant of a difference of two rank-one matrices \(\alpha uu^{\mathsf T}-\beta vv^{\mathsf T}\)\allowbreak{} in dimension two is \(-\alpha\beta\det(u,v)^2\)\allowbreak{}, as follows by expanding its four entries. Here \(\det((\theta,1)^{\mathsf T},(h,-c)^{\mathsf T})=-\theta c-h=-s\)\allowbreak{}, proving \(\det D^2E=-4/s^4\)\allowbreak{}.

The first diagonal entry is \(2\theta^2/s^2-2h^2/s^4\)\allowbreak{}. Since

\begin{equation*}
\fitmath[50pt]{h=\int_0^\theta u\sin u\,du <\theta\int_0^\theta\sin u\,du=\theta(1-c)\leq\theta s,}
\tag{22}
\end{equation*}
it is positive for every \(\theta\in(0,\pi/2]\)\allowbreak{}. The last inequality follows from \(s+c\geq1\)\allowbreak{} on this interval. Formula (12) gives \(E_{\nu\nu}\to2\)\allowbreak{} at zero. It is therefore a continuous positive function on the compact interval with finite maximum and positive minimum, proving its bounds in (6). The second diagonal entry immediately gives the formula for \(E_{tt}\)\allowbreak{}. Its sign is the sign of \(\theta-\pi/4\)\allowbreak{}. For \(\nu>0\)\allowbreak{}, the strictly increasing relation \(t/\nu=\tan\theta-\theta\)\allowbreak{} converts this to the stated ray \(t=\kappa\nu\)\allowbreak{}. At \(\nu=0\)\allowbreak{} the defining equation gives \(X=t\)\allowbreak{}. Equation (18) with \(v=(A,0)\)\allowbreak{}, applied now directly to \(E\)\allowbreak{} and using (6), proves (7) without a small-step assumption. The determinant is negative, so the real symmetric Hessian has exactly one positive and one negative eigenvalue. Finally (14) yields the first expansion in (8). From (13), \(\theta=(3t/\nu)^{1/3}(1+O((t/\nu)^{2/3}))\)\allowbreak{}; substituting this into \(E_{tt}=2(s^2-c^2)/s^4\)\allowbreak{} proves the second expansion.

\subsubsection*{Differences at fixed radial phase}
Rewrite the defining equation as

\begin{equation*}
\fitmath[50pt]{P=\sqrt{X^2-\nu^2}+\nu\arcsin(\nu/X).}
\tag{23}
\end{equation*}
For \(-1<z<1\)\allowbreak{}, put \(B_0(z)=\sqrt{1-z^2}+z\arcsin z\)\allowbreak{}. This is even and positive, and \(B_0'(z)=\arcsin z\)\allowbreak{}. The map \(z\mapsto y=z/B_0(z)\)\allowbreak{} has derivative

\begin{equation*}
\fitmath[50pt]{\frac{B_0(z)-zB_0'(z)}{B_0(z)^2} =\frac{\sqrt{1-z^2}}{B_0(z)^2}>0.}
\tag{24}
\end{equation*}
It maps \((-1,1)\)\allowbreak{} onto \((-2/\pi,2/\pi)\)\allowbreak{} and has an odd smooth inverse \(z=z(y)\)\allowbreak{}, analytic at zero. With \(y=\nu/P\)\allowbreak{}, (23) gives

\begin{equation*}
\fitmath[50pt]{E=P^2H(y),\qquad H(y)=B_0(z(y))^{-2}.}
\tag{25}
\end{equation*}
Since \(B_0(z)=1+z^2/2+O(z^4)\)\allowbreak{}, one has \(z(y)=y+O(y^3)\)\allowbreak{} and \(H(y)=1-y^2+O(y^4)\)\allowbreak{}. Evenness and smoothness imply that \(J(y)=(H(y)-1+y^2)/y^4\)\allowbreak{}, initially for \(y\ne0\)\allowbreak{}, extends smoothly through zero. All derivatives of \(J\)\allowbreak{} are bounded on \([-\zeta_0,\zeta_0]\)\allowbreak{}. Therefore, with \(P\)\allowbreak{} fixed,

\begin{equation*}
\fitmath[50pt]{E=P^2-\nu^2+\frac{\nu^4}{P^2}J(\nu/P),}
\tag{26}
\end{equation*}
and the last term, denoted \(T_P(\nu)\)\allowbreak{}, satisfies

\begin{equation*}
\fitmath[50pt]{|T_P'(\nu)|\leq C_{\zeta_0}\nu^3/P^2,\qquad |T_P''(\nu)|\leq C_{\zeta_0}\nu^2/P^2}
\tag{27}
\end{equation*}
for \(0\leq\nu/P\leq\zeta_0\)\allowbreak{}. A displacement \((A,-\pi A/2)\)\allowbreak{} keeps \(P\)\allowbreak{} fixed. Every intermediate angular coordinate is between 0 and \(\nu+|A|\)\allowbreak{}, and its action is at least \(P(1-\pi\zeta_0/2)>0\)\allowbreak{}. Integrating the first inequality of (27) proves (9). Applying the second-difference identity (18) to \(T_P\)\allowbreak{} and using the second inequality of (27) proves (10).

\section{Isolation at large angular momentum}\label{app:fact21}
Near the turning point we compare the Bessel zeros directly.
The first step is to exclude the two adjacent radial levels. By
monotonicity this determines the second radial index, even though
the hypotheses on the step involve only the time and angular
indices.

\phantomsection\addcontentsline{toc}{subsection}{Statement}
For each integer \(\nu\geq0\)\allowbreak{}, define

\begin{equation*}
\fitmath[0pt]{J_\nu(x)=\sum_{q=0}^{\infty} \frac{(-1)^q(x/2)^{2q+\nu}}{q!(q+\nu)!}.}
\end{equation*}
Let \(j_{\nu,m}\)\allowbreak{} be its \(m\)\allowbreak{}-th positive zero in increasing order, for \(m\in\mathbb N=\{1,2,\ldots\}\)\allowbreak{}, and put \(\rho_{\nu,m}=\sqrt{j_{\nu,m}^2+1}\)\allowbreak{}. Define universal constants

\begin{equation*}
\fitmath[0pt]{A=8+\pi^2,\quad B=A+\tfrac14,\quad L=\sqrt{1+A/4},\quad c=\frac{\pi}{\sqrt{2B}}.}
\end{equation*}
Fix \(\Omega\geq1\)\allowbreak{}, \(\Theta>0\)\allowbreak{}, \(\Gamma\geq2\)\allowbreak{}, \(\omega=(\omega_1,\omega_2)\in\mathbb R^2\)\allowbreak{} with \(\|\omega\|_1=|\omega_1|+|\omega_2|\leq\Omega\)\allowbreak{}, and \(\vartheta\in\mathbb R\)\allowbreak{}. For a site \(z=(k,\ell,n)\in\mathbb Z^2\times\mathbb Z\times\mathbb N\)\allowbreak{}, define

\begin{equation*}
\fitmath[0pt]{D(z)=j_{|\ell|,n}^2+1-(\omega\cdot k+\vartheta)^2.}
\end{equation*}
Call \(z\)\allowbreak{} singular if \(|D(z)|\leq\Theta\)\allowbreak{}. Write

\begin{equation*}
\fitmath[0pt]{C_{\Omega,\Theta} =\max\left\{1,\left(\frac{\Omega+L+\Theta+1}{c}\right)^3\right\}, \qquad R_\Gamma(n)=C_{\Omega,\Theta}\Gamma^3(n+1).}
\end{equation*}
For \(h=(h_1,h_2)\)\allowbreak{}, use \(\|h\|_\infty=\max(|h_1|,|h_2|)\)\allowbreak{}. The finite arithmetic gap is

\begin{equation*}
\fitmath[0pt]{\eta_\Gamma(\omega)= \min_{\substack{(h,a)\in\mathbb Z^2\times\mathbb Z\\ 0<\max(\|h\|_\infty,|a|)\leq\Gamma}} |\omega\cdot h-a|.}
\end{equation*}
This is a minimum over a nonempty finite set and belongs to \([0,1]\)\allowbreak{}. For any \(0<\eta\leq1\)\allowbreak{}, define

\begin{equation*}
\fitmath[50pt]{\begin{gathered}
V_{\Gamma,n}(\eta)= \max\left\{ 8n,\ 2\Omega\Gamma,\ \sqrt{2\Theta},\ \left(\frac{2A\Gamma}{\eta}\right)^{3/2}n,\ \sqrt{\frac{2\Gamma}{\eta}},\ \frac{8\Theta}{\eta} \right\}, \\
 F(\Gamma,n,\Omega,\Theta,\eta) =\Gamma+\max\{R_\Gamma(n),V_{\Gamma,n}(\eta)\}.
\end{gathered}}
\tag{1}
\end{equation*}
Let \(z=(k,\ell,n)\)\allowbreak{} and \(z'=(k',\ell',n')\)\allowbreak{} be singular sites satisfying

\begin{equation*}
\fitmath[50pt]{\|k'-k\|_\infty\leq\Gamma,\qquad |\ell'-\ell|\leq\Gamma.}
\tag{2}
\end{equation*}
We impose no condition on \(|n'-n|\). Then

\noindent (i) If \(|\ell|\ge\Gamma+R_\Gamma(n)\), then \(n'=n\).

\noindent (ii) If \(\eta=\eta_\Gamma(\omega)>0\) and

\begin{equation*}
\fitmath[50pt]{|\ell|\geq F(\Gamma,n,\Omega,\Theta,\eta),}
\tag{3}
\end{equation*}
then \(z'=z\)\allowbreak{}.

The threshold in (3) involves \(n\) only. Both assertions hold
for every shift \(\vartheta\) and either sign of the angular and
temporal labels. Thus a vertex satisfying (3) is isolated in the
graph of singular sites whose distinct neighbors satisfy (2).

\subsection*{Proof}\phantomsection\addcontentsline{toc}{subsection}{Proof}
\subsubsection*{1. The radial quadratic forms}
Both thresholds imply \(|\ell|,|\ell'|\ge1\). We can therefore
use the same form domain for all the orders that occur in the
comparison.

For an integer \(\alpha\geq1\)\allowbreak{}, work in \(L^2((0,1),dr)\)\allowbreak{} on the common form domain \(H_0^1(0,1)\)\allowbreak{}. Define

\begin{equation*}
\fitmath[0pt]{T[u]=\int_0^1|u'|^2\,dr,\quad R[u]=\int_0^1r^{-2}|u|^2\,dr,\quad q_\alpha[u]=T[u]+(\alpha^2-\tfrac14)R[u].}
\end{equation*}
For smooth compactly supported \(u\)\allowbreak{}, integration by parts gives

\begin{equation*}
\fitmath[0pt]{T[u]-\tfrac14R[u] =\int_0^1\left|u'-\frac{u}{2r}\right|^2\,dr\geq0.}
\end{equation*}
Applying this inequality to differences of smooth approximants proves \(R[u]\leq4T[u]\)\allowbreak{} on \(H_0^1\)\allowbreak{}. Thus the forms all have this same domain, are closed, and obey

\begin{equation*}
\fitmath[50pt]{T[u]\leq q_\alpha[u]\leq4\alpha^2T[u],\qquad q_\alpha[u]\geq\alpha^2R[u]\geq\alpha^2\|u\|_2^2.}
\tag{4}
\end{equation*}
The derivative norm controls the supremum norm and the modulus of continuity: \(|u(x)-u(y)|\leq\|u'\|_2|x-y|^{1/2}\)\allowbreak{}. Bounded sets of the form domain therefore have uniformly convergent subsequences, so the embedding into \(L^2\)\allowbreak{} is compact. For \(f\in L^2(0,1)\)\allowbreak{}, the Hilbert-space representation theorem applied to the inner product \(q_\alpha\)\allowbreak{} gives a unique \(K_\alpha f\in H_0^1(0,1)\)\allowbreak{} such that \(q_\alpha(K_\alpha f,v)=\langle f,v\rangle\)\allowbreak{} for every \(v\in H_0^1\)\allowbreak{}. The inequalities (4) show that \(K_\alpha:L^2\to H_0^1\)\allowbreak{} is bounded. It is therefore compact as an operator on \(L^2\)\allowbreak{}, and the displayed variational identity makes it self-adjoint, positive and injective. Its range is dense because its kernel is zero and it is self-adjoint. The spectral theorem for a compact positive self-adjoint operator gives an orthonormal eigenbasis with positive eigenvalues tending to zero. The reciprocals, denoted \(\lambda_{\alpha,m}\)\allowbreak{}, are the eigenvalues of the positive operator defined by \(q_\alpha\)\allowbreak{}, ordered increasingly with multiplicities. They satisfy

\begin{equation*}
\fitmath[50pt]{\lambda_{\alpha,m} =\inf_{\substack{S\subset H_0^1(0,1)\\\dim S=m}} \sup_{0\ne u\in S}\frac{q_\alpha[u]}{\|u\|_2^2}.}
\tag{5}
\end{equation*}
Indeed the first \(m\)\allowbreak{} eigenfunctions give the upper bound, and every \(m\)\allowbreak{}-dimensional subspace has a nonzero vector orthogonal to the first \(m-1\)\allowbreak{} eigenfunctions, which gives the lower bound.

Termwise differentiation of the defining convergent series gives the Bessel equation. For \(b>0\)\allowbreak{}, the function \(u_b(r)=r^{1/2}J_\alpha(br)\)\allowbreak{} solves

\begin{equation*}
\fitmath[0pt]{-u_b''+(\alpha^2-\tfrac14)r^{-2}u_b=b^2u_b.}
\end{equation*}
It has leading behavior \(d\,r^{\alpha+1/2}(1+O(r^2))\)\allowbreak{} at zero with \(d\ne0\)\allowbreak{}. Reduction of order supplies a second solution \(u_b(r)\int_{r_0}^{r}u_b(s)^{-2}\,ds\)\allowbreak{}, whose leading behavior is a nonzero multiple of \(r^{1/2-\alpha}\)\allowbreak{}; it is not square integrable at zero for \(\alpha\geq1\)\allowbreak{}. Interior regularity for the weak eigenvalue equation shows that each eigenfunction is a multiple of \(u_b\)\allowbreak{}, and the boundary condition at 1 is \(J_\alpha(b)=0\)\allowbreak{}. Conversely every positive zero \(b\)\allowbreak{} gives an \(H_0^1\)\allowbreak{} eigenfunction; integrate against compactly supported tests and then use density in the common form domain. The eigenfunctions are unique up to a scalar by the local solution description. The positive zeros are simple by regular ODE uniqueness. Consequently

\begin{equation*}
\fitmath[50pt]{\lambda_{\alpha,m}=j_{\alpha,m}^2,\qquad j_{\alpha,m}\geq\alpha,\qquad \rho_{\alpha,m}\geq\alpha,}
\tag{6}
\end{equation*}
and the sequence is strictly increasing in \(m\)\allowbreak{}. The compact inverse has infinitely many positive eigenvalues, which also proves existence of all these positive zeros.

For integer orders \(\beta\geq\alpha\geq1\)\allowbreak{}, the common-domain identities

\begin{equation*}
\fitmath[0pt]{q_\beta-q_\alpha=(\beta^2-\alpha^2)R \geq(\beta^2-\alpha^2)\|\cdot\|_2^2, \quad q_\beta-\frac{\beta^2}{\alpha^2}q_\alpha =\left(\frac{\beta^2}{\alpha^2}-1\right)(R/4-T)\leq0}
\end{equation*}
and (5) imply, for every radial index \(m\)\allowbreak{},

\begin{equation*}
\fitmath[50pt]{j_{\beta,m}^2-j_{\alpha,m}^2\geq\beta^2-\alpha^2,\qquad j_{\beta,m}^2\leq\frac{\beta^2}{\alpha^2}j_{\alpha,m}^2.}
\tag{7}
\end{equation*}
In particular, both \(j_{\alpha,m}\)\allowbreak{} and \(\rho_{\alpha,m}\)\allowbreak{} are nondecreasing in the order at a fixed radial index.

\subsubsection*{2. Estimates for the radial gap and the angular increments}
Suppose \(\alpha\geq8m\)\allowbreak{}, and set \(d=(m/\alpha)^{2/3}\leq1/4\)\allowbreak{}. The first \(m\)\allowbreak{} Dirichlet sines on \((1-d,1)\)\allowbreak{}, extended by zero, span an \(m\)\allowbreak{}-dimensional subspace of \(H_0^1(0,1)\)\allowbreak{}. On that subspace,

\begin{equation*}
\fitmath[0pt]{T[u]\leq(\pi m/d)^2\|u\|_2^2,\qquad R[u]\leq(1-d)^{-2}\|u\|_2^2.}
\end{equation*}
Since \((1-d)^{-2}-1\leq8d\)\allowbreak{}, formula (5) gives

\begin{equation*}
\fitmath[50pt]{\alpha^2\leq j_{\alpha,m}^2 \leq\alpha^2+A\alpha^{4/3}m^{2/3},\qquad j_{\alpha,m}/\alpha\leq L.}
\tag{8}
\end{equation*}
Taking square roots in (7) and using the last inequality proves

\begin{equation*}
\fitmath[50pt]{|\rho_{\beta,m}-\rho_{\alpha,m}|\leq L|\beta-\alpha| \quad\text{if }\min(\alpha,\beta)\geq8m.}
\tag{9}
\end{equation*}
Here the function \(x\mapsto\sqrt{x^2+1}\)\allowbreak{} is 1-Lipschitz for \(x>0\)\allowbreak{}.

For \(p\geq1\)\allowbreak{} and \(\alpha\geq8(p+1)\)\allowbreak{}, put \(a=j_{\alpha,p}\)\allowbreak{}, \(b=j_{\alpha,p+1}\)\allowbreak{}. The function \(w(x)=\sqrt{x}J_\alpha(x)\)\allowbreak{}, nonzero on \((a,b)\)\allowbreak{}, solves

\begin{equation*}
\fitmath[0pt]{w''+Q_\alpha(x)w=0,\qquad Q_\alpha(x)=1-\frac{\alpha^2-1/4}{x^2},}
\end{equation*}
and vanishes at the endpoints. Integration against \(w\)\allowbreak{}, the Dirichlet interval inequality, and the monotonicity of \(Q_\alpha\)\allowbreak{} give

\begin{equation*}
\fitmath[0pt]{\frac{\pi^2}{(b-a)^2} \leq\frac{\int_a^b|w'|^2}{\int_a^b|w|^2} =\frac{\int_a^bQ_\alpha(x)|w|^2}{\int_a^b|w|^2} \leq Q_\alpha(b).}
\end{equation*}
The interval inequality follows by expansion in the Dirichlet sine basis. By (8) at \(m=p+1\)\allowbreak{} and \(b\geq\alpha\)\allowbreak{},

\begin{equation*}
\fitmath[0pt]{Q_\alpha(b) \leq A((p+1)/\alpha)^{2/3}+(4\alpha^2)^{-1} \leq B((p+1)/\alpha)^{2/3}.}
\end{equation*}
The last inequality uses \(\alpha^{-2}\leq((p+1)/\alpha)^{2/3}\)\allowbreak{} for positive integers. Since the derivative of \(\sqrt{x^2+1}\)\allowbreak{} is at least \(1/\sqrt2\)\allowbreak{} on \(x\geq1\)\allowbreak{}, this proves the exact adjacent-level estimate

\begin{equation*}
\fitmath[50pt]{\rho_{\alpha,p+1}-\rho_{\alpha,p} \geq c\left(\frac{\alpha}{p+1}\right)^{1/3}.}
\tag{10}
\end{equation*}
Only the two displayed adjacent indices have entered (10).

For use after the radial labels have been identified, a more precise angular increment follows from (7). Suppose \(\beta\geq\alpha\geq8m\)\allowbreak{}, and put \(b=\beta-\alpha\)\allowbreak{}. The mass-one frequencies satisfy

\begin{equation*}
\fitmath[0pt]{\rho_{\beta,m}^2-\rho_{\alpha,m}^2\geq\beta^2-\alpha^2, \qquad \rho_{\beta,m}\leq(\beta/\alpha)\rho_{\alpha,m}.}
\end{equation*}
Factor the first difference of squares and use the second inequality to bound its denominator. Subtract \(\rho_{\alpha,m}\)\allowbreak{} directly in the second inequality for the upper bound. The results are

\begin{equation*}
\fitmath[0pt]{b\,\frac{\alpha}{\rho_{\alpha,m}} \leq\rho_{\beta,m}-\rho_{\alpha,m} \leq b\,\frac{\rho_{\alpha,m}}{\alpha}.}
\end{equation*}
By (8),

\begin{equation*}
\fitmath[0pt]{1\leq\frac{\rho_{\alpha,m}}{\alpha} \leq\sqrt{1+\delta},\qquad \delta=A(m/\alpha)^{2/3}+\alpha^{-2}.}
\end{equation*}
The inequalities \(\sqrt{1+\delta}-1\leq\delta/2\)\allowbreak{} and \(1-(1+\delta)^{-1/2}\leq\delta/2\)\allowbreak{} follow by integrating their derivatives for \(\delta\geq0\)\allowbreak{}. After interchanging the two orders when necessary, they give, with \(u=\min(\alpha,\beta)\)\allowbreak{},

\begin{equation*}
\fitmath[50pt]{|\rho_{\beta,m}-\rho_{\alpha,m}-(\beta-\alpha)| \leq\frac{|\beta-\alpha|}{2} \left[A(m/u)^{2/3}+u^{-2}\right] \quad (u\geq8m).}
\tag{11}
\end{equation*}
No derivative of an approximation or of a spectral residual is used.

\subsubsection*{3. Equality of the two radial indices}
For the two sites in the statement write

\begin{equation*}
\fitmath[0pt]{\nu=|\ell|,\quad \mu=|\ell'|,\quad v=\min(\nu,\mu),\quad t=\omega\cdot k+\vartheta,\quad t'=\omega\cdot k'+\vartheta.}
\end{equation*}
Then \(|\mu-\nu|\leq\Gamma\)\allowbreak{}, so \(v\geq\nu-\Gamma\)\allowbreak{}. Whenever \(v\geq1\)\allowbreak{}, exact factorization of the two singularity bounds and (6), valid for every radial index including \(n'\)\allowbreak{}, give

\begin{equation*}
\fitmath[0pt]{\big|\rho_{\nu,n}-|t|\big|\leq\Theta/v,\qquad \big|\rho_{\mu,n'}-|t'|\big|\leq\Theta/v.}
\end{equation*}
As \(\big||t'|-|t|\big|\leq|\omega\cdot(k'-k)|\leq\Omega\Gamma\)\allowbreak{}, we obtain

\begin{equation*}
\fitmath[50pt]{|\rho_{\mu,n'}-\rho_{\nu,n}| \leq\Omega\Gamma+2\Theta/v.}
\tag{12}
\end{equation*}
Assume now that \(v\geq R_\Gamma(n)\)\allowbreak{}. This implies \(v\geq8(n+1)\)\allowbreak{} because \(C_{\Omega,\Theta}\geq1\)\allowbreak{} and \(\Gamma^3\geq8\)\allowbreak{}. If \(n'>n\)\allowbreak{}, radial monotonicity is used first, at the second order \(\mu\)\allowbreak{}:

\begin{equation*}
\fitmath[50pt]{\begin{aligned}
\rho_{\mu,n'}-\rho_{\nu,n}
&\geq \rho_{\mu,n+1}-\rho_{\nu,n}\\
&=(\rho_{\mu,n+1}-\rho_{\mu,n})
  +(\rho_{\mu,n}-\rho_{\nu,n})\\
&\geq c(\mu/(n+1))^{1/3}-L\Gamma\\
&\geq c(v/(n+1))^{1/3}-L\Gamma.
\end{aligned}}
\tag{13}
\end{equation*}
Estimate (10) here has \(p=n\)\allowbreak{}; estimate (9) has \(m=n\)\allowbreak{}, never \(n'\)\allowbreak{}. Both applicability conditions follow from \(v\geq8(n+1)\)\allowbreak{}.

If \(n'<n\)\allowbreak{}, necessarily \(n\geq2\)\allowbreak{}. Radial monotonicity is again used before the angular comparison:

\begin{equation*}
\fitmath[50pt]{\begin{aligned}
\rho_{\nu,n}-\rho_{\mu,n'}
&\geq \rho_{\nu,n}-\rho_{\mu,n-1}\\
&=(\rho_{\nu,n}-\rho_{\nu,n-1})
  +(\rho_{\nu,n-1}-\rho_{\mu,n-1})\\
&\geq c(\nu/n)^{1/3}-L\Gamma\\
&\geq c(v/(n+1))^{1/3}-L\Gamma.
\end{aligned}}
\tag{14}
\end{equation*}
This time (10) has \(p=n-1\)\allowbreak{} at the original order \(\nu\)\allowbreak{}, and (9) has \(m=n-1\)\allowbreak{}. Its weaker conditions also follow from \(v\geq8(n+1)\)\allowbreak{}. There is no \(n'<n\)\allowbreak{} case when \(n=1\)\allowbreak{}.

If \(n'\ne n\)\allowbreak{}, (12), (13) or (14) imply

\begin{equation*}
\fitmath[50pt]{c(v/(n+1))^{1/3}\leq(\Omega+L)\Gamma+2\Theta/v.}
\tag{15}
\end{equation*}
By the definition of \(C_{\Omega,\Theta}\)\allowbreak{}, the left side is at least \((\Omega+L+\Theta+1)\Gamma\)\allowbreak{}. Since \(v\geq1\)\allowbreak{} and \(\Gamma\geq2\)\allowbreak{}, the right side is at most \((\Omega+L+\Theta)\Gamma\)\allowbreak{}. This is a contradiction. Thus \(n'=n\)\allowbreak{} when \(v\geq R_\Gamma(n)\)\allowbreak{}, and in particular when \(\nu\geq\Gamma+R_\Gamma(n)\)\allowbreak{}. This proves the first assertion with no bound on \(n'\)\allowbreak{}.

\subsubsection*{4. Isolation by the arithmetic condition}
Assume (3) and \(\eta=\eta_\Gamma(\omega)>0\)\allowbreak{}. Then

\begin{equation*}
\fitmath[0pt]{v\geq\nu-\Gamma\geq \max\{R_\Gamma(n),V_{\Gamma,n}(\eta)\}.}
\end{equation*}
Step 3 gives \(n'=n\)\allowbreak{}. From \(v\geq\sqrt{2\Theta}\)\allowbreak{} and the factorizations preceding (12), both \(|t|\)\allowbreak{} and \(|t'|\)\allowbreak{} are at least \(v-\Theta/v\geq v/2>0\)\allowbreak{}. If their signs differed then

\begin{equation*}
\fitmath[0pt]{|t'-t|=|t'|+|t|\geq v\geq2\Omega\Gamma>\Omega\Gamma,}
\end{equation*}
contradicting (2). Hence they share a sign \(\sigma\in\{-1,1\}\)\allowbreak{}, and subtraction of the signed errors gives

\begin{equation*}
\fitmath[50pt]{|\sigma\omega\cdot(k'-k)-(\rho_{\mu,n}-\rho_{\nu,n})| \leq2\Theta/v.}
\tag{16}
\end{equation*}
The angular labels are nonzero and have the same sign: opposite signs would imply \(|\ell'-\ell|=\nu+\mu\geq2v>\Gamma\)\allowbreak{}.

Suppose, seeking a contradiction, that \(z'\ne z\)\allowbreak{}. Let \(h=k'-k\)\allowbreak{} and \(a=\mu-\nu\)\allowbreak{}. Then \(\max(\|h\|_\infty,|a|)\leq\Gamma\)\allowbreak{}. If \(h=0\)\allowbreak{} and \(a=0\)\allowbreak{}, the common angular sign would imply \(\ell'=\ell\)\allowbreak{}; together with \(n'=n\)\allowbreak{} this would give \(z'=z\)\allowbreak{}. Thus \((h,\sigma a)\)\allowbreak{} is a nonzero pair in the minimum defining \(\eta_\Gamma(\omega)\)\allowbreak{}. Apply (11) at \(m=n\)\allowbreak{} and (16) to get

\begin{equation*}
\fitmath[50pt]{\begin{aligned}
\eta
&\leq|\omega\cdot h-\sigma a|\\
&\leq\frac{A\Gamma}{2}(n/v)^{2/3}
     +\frac{\Gamma}{2v^2}+\frac{2\Theta}{v}.
\end{aligned}}
\tag{17}
\end{equation*}
The three last terms are each at most \(\eta/4\)\allowbreak{}, respectively by

\begin{equation*}
\fitmath[0pt]{v\geq(2A\Gamma/\eta)^{3/2}n,\qquad v\geq\sqrt{2\Gamma/\eta},\qquad v\geq8\Theta/\eta.}
\end{equation*}
Thus (17) says \(\eta\leq3\eta/4\)\allowbreak{}, a contradiction. It follows that \(z'=z\)\allowbreak{}, proving the isolation statement.

\clearpage
\section{A linear comparison on the whole disk}\label{app:linear}
The following calculation isolates the cost of two external
frequencies before the potential begins to mix spatial modes. Write
$z=(k,\ell,r)$, $w_z=(1+|k|_2^2+\ell^2)^{1/2}$,
$\langle k\rangle=(1+|k|_2^2)^{1/2}$ and $W_I=|I|$. Fix $c\ge0$,
$\tau>4$, $0<\gamma\le1$ and set
\[
 d_z(\omega)=\mu_z^2+c-(\omega\cdot k)^2,\qquad
 \delta_k=\gamma\langle k\rangle^{-\tau},\qquad L=\tau+2.
\]
Let $G$ consist of the $\omega\in\Omega$ for which
$|d_z(\omega)|\ge\delta_k$ for every $z$ and
$|\omega\cdot k|\ge\delta_k$ for every $k\ne0$.
Put $C_A=1+4B^2$ and
\[
 C_*=\frac{2048}{\pi^2}W_I B^2\left(1+\frac1{\tau-4}\right)
        +64\sqrt2 B\left(1+\frac1{\tau-1}\right).
\]

\begin{proposition}\label{prop:linear}
The set $G$ is compact and $\mes(\Omega\setminus G)\le C_*\gamma$.
For real $f\in Y_{s+L}$, $s\ge0$, the unique strong Dirichlet profile
solving $((\omega\cdot\partial_\varphi)^2+A+c)U=\eps f$ for
$\omega\in G$ has coefficients $U_z=\eps f_z/d_z(\omega)$. It obeys
\[
 \max\{C_A^{-1}\|U\|_{X_s},\|U\|_{Y_{s+2}}\}
 \le |\eps|\gamma^{-1}\|f\|_{Y_{s+L}}.
\]
If $f\in Y_{s+2L}$, the same profiles satisfy
\[
 \max\{C_A^{-1}\Lip_G(U;X_s),\Lip_G(U;Y_{s+2})\}
 \le 8B|\eps|\gamma^{-2}\|f\|_{Y_{s+2L}} .
\]
\end{proposition}
\begin{proof}
The defining inequalities are closed. For $k=0$ the spectral bound
is automatic. For $K=|k|_\infty\ge1$ a violation implies
$j_{|\ell|,r}^2<4B^2K^2$, since $|\omega\cdot k|\le2BK$,
$c\ge0$ and $\delta_k\le1$. By the comparison with the square in
Appendix~\ref{app:fact13}, at most $16B^2 K^2/\pi^2$ spatial
labels can contribute, counting both angular signs. With
$\lambda=\mu_z^2+c$ fix $\alpha$ and put
$g(\rho)=\lambda/\rho^2-(k_1+\alpha k_2)^2$.
On $[1,2]$, $g'\le-\lambda/4$, and a violation implies
$|g|<\delta_k$. Thus the bad radial section has length at most
$8\delta_k/\lambda$. Integration with Jacobian $\rho\le2$ gives area
at most $16W_I\delta_k$ per label. This argument also covers
$k_1+\alpha k_2=0$.

The strip $|\omega\cdot k|<\delta_k$ has width
$2\delta_k/|k|_2$ inside a square of diameter $4\sqrt2 B$.
There are $(2K+1)^2-(2K-1)^2=8K$ time labels on each shell.
Summing the two exclusions gives
\[
 \mes(\Omega\setminus G)\le\gamma\left(
 \frac{2048W_I B^2}{\pi^2}\sum_{K\ge1}K^{3-\tau}
 +64\sqrt2 B\sum_{K\ge1}K^{-\tau}\right).
\]
Integral comparison yields the claimed bound. In particular the
area of $G$ is positive if $C_*\gamma<A_\Omega$. Since
$A_\Omega=3W_I/2$, choosing
$\gamma\le\min\{1,3W_I/(4C_*)\}$ retains at least half of the
chart, namely $\mes(G)\ge 3W_I/4$.

On the good set, $\mu_z^2\le|d_z|+(\omega\cdot k)^2$, whence
\[
 \frac{\mu_z^2}{|d_z|}\le C_A\gamma^{-1}w_z^L,\qquad
 \frac{w_z^2}{|d_z|}\le\gamma^{-1}w_z^L .
\]
Multiplication by $|\eps| w_z^s |f_z|$ and square summation prove
both norm bounds. Thus $U$ belongs to
$L^2(\T^2;E)\cap H^2(\T^2;L^2(D))$. On this domain the two
differential terms separately lie in $L^2$ and coefficient
multiplication gives the asserted equation. Simultaneous reversal
of $k$ and $\ell$ preserves the real denominators and the conjugacy
of the coefficients. On the maximal spectral domain
$\{v\in L^2:(d_zv_z)_z\in\ell^2\}$, multiplication by the real
sequence $d$ is self-adjoint. Indeed, testing the adjoint against
each coordinate forces its value to be $(d_zv_z)_z$, and the reverse
inclusion follows by Cauchy--Schwarz. Nonvanishing of $d_z$ proves
uniqueness even on that domain.

For $\omega,\omega'\in G$, put $h=|\omega-\omega'|_\infty$.
The difference of the two squared temporal frequencies has modulus
at most $8BK^2h$. In the identity
\[
 |d_z(\omega)^{-1}-d_z(\omega')^{-1}|
 =\frac{|d_z(\omega')-d_z(\omega)|}{|d_z(\omega)d_z(\omega')|}
\]
use either previous weighted bound on the first reciprocal and
$\gamma^{-1}\langle k\rangle^\tau$ on the second. The additional
factor $K^2$ costs two derivatives. Summation now gives the stated
Lipschitz bounds, without a path in $G$ joining the points.
\end{proof}

For $s>3$ let $S_p^2=\sum_k\langle k\rangle^{-2p}$ for $p>1$.
Write
\[
 M=C_A|\eps|\gamma^{-1}\|f\|_{Y_{s+L}},\qquad
 P=8BC_A|\eps|\gamma^{-2}\|f\|_{Y_{s+2L}},
\]
using $P$ only when the second norm is finite.
For every initial phase $\varphi_0$ the response
$u_\omega(t)=U(\omega)(\varphi_0+\omega t)$ satisfies
\[
 \sup_t\|\partial_t^j u_\omega(t)\|_E
 \le (2B)^j S_{s-j}M,\qquad 0\le j\le2 .
\]
Indeed $|\omega\cdot k|^j\le(2B)^j\langle k\rangle^j$, so Fourier
Cauchy--Schwarz gives absolute uniform convergence, also for phase
derivatives through order two. The continuous residual vanishes at
all phases, as in Section~\DiskRef{sec:construction}{5}. For two frequencies
and the same initial phase split the difference into a profile
difference and a phase difference. The latter uses
$|e^{ix}-e^{iy}|\le|x-y|$ and
$|(\omega-\omega')\cdot k|\le2h\langle k\rangle$, giving
\[
 \|u_\omega(t)-u_{\omega'}(t)\|_E
 \le h\bigl(S_s P+2|t|S_{s-1}M\bigr).
\]
For $0<|\eps|\le1$, take $\gamma=|\eps|^\sigma$ with
$0<\sigma<1/2$. The excluded
area, amplitude and Lipschitz bounds decay respectively as
$|\eps|^\sigma$, $|\eps|^{1-\sigma}$ and $|\eps|^{1-2\sigma}$ for
fixed data of the indicated regularity. The amplitude bound alone
allows $0<\sigma<1$. These powers use the diagonal structure and
are not asserted for the cubic problem.

\subsection*{A direct count and a stronger radial estimate}\phantomsection\addcontentsline{toc}{subsection}{A direct count and a stronger radial estimate}
We give a second derivation of the area bound. It uses the true
Bessel spectrum and explains why a coarser count of spatial labels
can give the required constant after integration in $\rho$.

\begin{lemma}\label{lem:direct-floor}
For $m\ge0$ integral and $r\ge1$ one has
$j_{m,r}\ge 2r$. Consequently $1+j_{m,r}^2\ge5$, and
the number of signed labels $(\ell,r)$ with $j_{|\ell|,r}\le R$
is at most $3R^2/2$ for $R\ge0$.
\end{lemma}
\begin{proof}
For $0<x<2$ write $J_m(x)=(x/2)^m\sum_{q\ge0}(-1)^q b_q$,
where $b_q=(x/2)^{2q}/(q!(q+m)!)$. Then
$b_{q+1}/b_q=(x/2)^2/((q+1)(q+m+1))<1$. The alternating sum
is at least $b_0-b_1>0$. Hence $j_{m,1}\ge2$. The separation
estimate of Appendix~\ref{app:fact14} gives
$j_{m,r+1}-j_{m,r}\ge2\pi/\sqrt5>2$, proving the first assertion.
Since $|\ell|<j_{|\ell|,r}$, the admissible pairs lie in
$|\ell|\le M$, $1\le r\le\lfloor M/2\rfloor$, where
$M=\lfloor R\rfloor$. Their number is bounded by
$(2M+1)\lfloor M/2\rfloor\le3M^2/2$ for $M\ge1$,
and vanishes for $M=0$.
\end{proof}

For Proposition~\ref{prop:linear}, take $R=2BK$.
The count is at most $6B^2K^2$. For each fixed spatial label and time
mode the bad radial section has length at most $8\delta_k/5$.
With the chart Jacobian and
$8K$ time labels, this costs at most
$(768/5)W_I B^2\gamma K^{3-\tau}$ per shell.
For the homogeneous strip, slice in a coordinate where $|k_i|=K$.
The slice has length at most $2\delta_k/K$, while the other
coordinate ranges over an interval of length at most $4B$.
The homogeneous exclusion thus costs at most
$64 B\gamma K^{-\tau}$ per shell. Altogether
\[
 \mes(\Omega\setminus G)\le\gamma\left[
 \frac{768}{5}W_I B^2\left(1+\frac1{\tau-4}\right)
 +64B\left(1+\frac1{\tau-1}\right)\right]\le C_*\gamma ,
\]
where the last step uses $\pi^2<10$.

\paragraph{Extension to a moving potential.}
The same trade between counting and radial speed applies to the
projected operators of Appendices~\ref{app:fact13} and~\ref{app:fact17}.
For a shifted ray write $\theta=\rho\xi$ and keep $\xi$ fixed.
Then $a_k=\bar\omega\cdot k+\xi$ is independent of $\rho$.
For a fixed coordinate projection $\Pi_I$ and a unit form vector $v$
in its range, let
$p$ be its free spatial energy and
$V_\rho=3\|U_\rho v\|_2^2$. Assume
$\sup_\rho\|U_\rho\|_\infty\le M$,
$\|U_t-U_s\|_\infty\le M_1|t-s|$ and $\eta=6MM_1<1$.
Then $p\ge5$, $V_\rho\ge0$ and $|V_t-V_s|\le\eta(t-s)$ for
$1\le s<t\le2$. With $K[v]$ the fixed temporal quadratic form
along this ray, the scaled form $q_\rho[v]=(p+V_\rho)/\rho^2-K[v]$
satisfies
\[
 q_t[v]-q_s[v]\le
 \frac{t-s}{t^2}\left(\eta-(p+V_s)\frac{s+t}{s^2}\right)
 \le-\frac{5-\eta}{4}(t-s).
\]
Here $s^2\le 2s\le s+t$. The variational principle gives the
same decrease for ordered eigenvalues, including at crossings.
One can also work on the full space by replacing $U_\rho v$ with
$U_\rho\Pi_I v$ in the potential energy. This leaves the free
operator on the orthogonal complement. Its extra branches may
enlarge the covering set, which suffices for an upper bound.
If $|a_k|\le H$ for all $r_N$ time labels, every branch meeting
$[-\delta,\delta]$ has value at most $\delta$ at $2$.
Projection onto the coordinates with
$\mu_z^2/4-a_k^2\le\delta$ is injective on their endpoint spectral
subspace. Indeed, any nonzero vector in the kernel has free
Rayleigh quotient strictly greater than $\delta$, and the potential
is nonnegative. The lemma at $R=2\sqrt{H^2+\delta}$ bounds the
dimension by $6r_N(H^2+\delta)$. Thus the excluded length is at most
\[
 \min\left(1,\frac{48\,\delta r_N(H^2+\delta)}{5-\eta}\right)
 \le \min\left(1,\frac{128\,\delta r_N(H^2+\delta)}
                         {\pi^2(1-\eta)}\right).
\]
This recovers the polynomial measure estimate. The more precise count
by the square eigenvalues in Appendix~\ref{app:fact13} is a separate
statement about the number of intervals.

\clearpage
\section{Completeness of the disk modes}\label{app:complete}
The expansions used in Section~\DiskRef{sec:mechanism}{2} require
completeness of the Fourier--Bessel system. We give two proofs of
the identification of the eigenfunctions of the weak inverse.
The first uses the radial equation and the second uses a test
involving two frequencies. Both lead to the same compactness
argument.

\begin{proposition}\label{prop:basis}
The family $\{e_{\ell,r}:\ell\in\Z,\ r\ge1\}$ is a Hilbert basis of
$L^2(D;\C)$. For every finite set of time labels $I_0$, synthesis from
$\ell^2(I_0\times\Z\times\N)$ maps onto the entire time-restricted
space $\bigoplus_{k\in I_0}L^2(D;\C)$.
\end{proposition}
\begin{proof}
Let $R$ assign to $f\in L^2(D)$ the weak solution $v\in H_0^1(D)$ of
\[
 \int_D(\nabla v\cdot\overline{\nabla\psi}+v\bar\psi)
       =\int_D f\bar\psi\qquad(\psi\in H_0^1(D)).
\]
This is the Riesz representation in the displayed energy inner
product, with $\|v\|_{H^1}\le\|f\|_2$.
The compact embedding used here is proved below on a square,
independently of any expansion in disk modes. Testing two such
equations against each other's solutions gives self-adjointness.
Testing against $v$ gives positivity. If $Rf=0$, then $f$ annihilates
all smooth interior tests and hence vanishes. Thus $R$ is injective.

Let $H$ be the closed span of the stated orthonormal modes.
Since $Re_{\ell,r}=\mu_{\ell,r}^{-2}e_{\ell,r}$, the spaces $H$ and
$H^\perp$ are invariant under $R$. If $H^\perp\ne\{0\}$, the compact
self-adjoint restriction to $H^\perp$ has a unit eigenvector $v$ with
$Rv=\lambda v$, $\lambda>0$. Thus $v\in H_0^1(D)$ and
$-\Delta v=\kappa^2 v$ weakly, where
$\kappa^2=\lambda^{-1}-1=\|\nabla v\|_2^2>0$. Indeed a constant in
$H_0^1(D)$ must vanish.

For $m\in\Z$ set $v_m(t)=(2\pi)^{-1}\int_0^{2\pi}
v(t,\vartheta)e^{-im\vartheta}\,d\vartheta$ for almost every $0<t<1$.
On each annulus $a<t<1$ smooth compactly supported approximation of
$v$ in $H^1(D)$ gives $v_m\in H^1(a,1)$ with $v_m(1)=0$.
Cauchy--Schwarz in the angle and monotone convergence as $a\downarrow0$
give $\int_0^1|v_m'(t)|^2t\,dt<\infty$.
Testing with $\psi(t,\vartheta)=\chi(t)e^{im\vartheta}$ for
$\chi\in C_c^\infty(0,1)$ gives
\[
 -(t v_m')'+m^2 t^{-1}v_m=\kappa^2t v_m .
\]
On compact interior intervals this identity first puts $t v_m'$ in
$H^1$ and then gives the classical equation by differentiation.

Put $n=|m|$ and $y(t)=J_n(\kappa t)$. For small positive $t$,
$y(t)=c t^n(1+O(t^2))$ with $c>0$, by the series in
Appendix~\ref{app:fact14}. A second solution there is
$y(t)\int_{t_0}^t ds/(s y(s)^2)$, with $t_0$ chosen before the first
zero. Its derivative is asymptotic to $1/(ct)$ for $n=0$ and to
$t^{-n-1}/(2c)$ for $n>0$, by differentiation and the series for $y$.
Either behavior has infinite squared integral with weight $t$.
Consequently $v_m$ is a multiple of $y$ near zero and, by uniqueness
away from zero, on $(0,1)$. A nonzero multiple forces
$J_n(\kappa)=0$ by the trace at $1$, so $\kappa=j_{n,r}$ for some $r$.
The inner product with $e_{m,r}$ would then be nonzero.
This contradicts $v\in H^\perp$. All $v_m$ vanish, and completeness
of the angular Fourier series gives $v=0$, contradicting its norm.
Hence $H=L^2(D)$. Taking one copy for each $k\in I_0$ proves the
second assertion, with the norm identity obtained by summation.
\end{proof}

\clearpage
\subsection*{A second proof of eigenfunction detection by testing two frequencies}\phantomsection\addcontentsline{toc}{subsection}{A second proof of eigenfunction detection by testing two frequencies}
This argument replaces the passage to a singular radial equation. It
also identifies the step that requires compactness. Work with a unit
vector $v$ satisfying $Rv=\lambda v$, $\lambda>0$, and suppose that
$v\perp H$. Compactness is used to produce such a vector if the
orthogonal complement is nonzero. The contradiction below uses only
the weak equation and the stated orthogonality.

For $i=1,2$, integration of $\partial_i(x_i|w|^2)$ for
$w\in C_c^\infty(D)$ gives $\|w\|_2\le2\|\partial_iw\|_2$, since
$|x_i|\le1$. Pass to $H^1_0$ by density and sum the squares of both
bounds. It follows that $\langle w,Aw\rangle\ge(3/2)\|w\|_2^2$ on the
operator domain. Thus $\lambda\le 2/3$ and $s=\sqrt{\lambda^{-1}-1}>0$.

Fix $\ell\in\Z$, set $m=|\ell|$, and define
\[
 w_k(r,\theta)=J_m(kr)e^{i\ell\theta},\qquad
 C(k)=\int_D\bar v\,w_k,\qquad d(k)=\lambda(1+k^2)-1 .
\]
The Bessel series gives a smooth Cartesian function $w_k$ and
$Aw_k=(1+k^2)w_k$ as a differential identity. In general $w_k$ does
not satisfy the boundary condition. The combination
$J_m(t)w_k-J_m(k)w_t$ does, so testing against it gives
\begin{equation}\label{eq:two-test}
 J_m(t)d(k)C(k)=J_m(k)d(t)C(t).
\end{equation}
Here $C$ is continuous by dominated convergence on compact frequency
intervals. If $J_m(s)\ne0$, take $t=s$ to obtain $d(k)C(k)=0$.
Otherwise $s$ is an indexed positive zero, so $C(s)=0$. Divide
\eqref{eq:two-test} by $t-s$ and let $t\to s$. On the right,
$d(t)/(t-s)\to2\lambda s$ and $C(t)\to0$. On the left the first
factor tends to $J_m'(s)\ne0$ by simplicity. Thus again
$d(k)C(k)=0$. Continuity at $k=s$ gives $C(k)=0$ for every $k>0$.

Write $z=x_1+ix_2$ and $P_\ell(z)=z^\ell$ for $\ell\ge0$,
$P_\ell(z)=\bar z^{-\ell}$ for $\ell<0$. Substituting $k=2\sqrt t$,
$0<t\le1$, in the Bessel series yields
\[
 0=t^{-m/2}C(2\sqrt t)=
 \sum_{q=0}^\infty
 \frac{(-1)^q t^q}{q!(q+m)!}\int_D \bar v\,P_\ell(z)|z|^{2q}.
\]
The integrals of the absolute values of the summands are bounded by
$\|v\|_1/(q!(q+m)!)$. This justifies termwise integration and passage
to $t\downarrow0$. Taking this limit, removing the constant term and
dividing by $t$ repeatedly shows that every displayed moment vanishes.
Taking $\ell=a-b$ and $q=\min(a,b)$ gives the moment of
$z^a\bar z^b$ for every $a,b\ge0$. These polynomials form a unital
self-adjoint algebra separating the points of the closed disk, hence
are uniformly dense by Stone--Weierstrass. The functional
$f\mapsto\int_D\bar v f$ is continuous in the uniform norm because
$v\in L^1(D)$. It therefore vanishes on every smooth interior test,
which implies $v=0$, the desired contradiction.

\clearpage
\subsection*{Why the weak inverse is compact}\phantomsection\addcontentsline{toc}{subsection}{Why the weak inverse is compact}
The intermediate square in this proof has side four. This choice
puts the closed disk strictly inside a period cell and makes the
normalization in the Fourier estimate explicit. There is no
comparison of ordered eigenvalues in this argument.

Let $S=(-2,2]^2$ and let $T$ be the two-dimensional torus of period
one with probability measure. For $h\in L^2(D)$, extend $h$ by zero
to $S$ and set $\mathcal Jh(t)=\widetilde h(4t)$ using representatives
$t\in(-1/2,1/2]^2$. A change of variables gives
\[
  \|\mathcal Jh\|_{L^2(T)}^2=\tfrac1{16}\|h\|_2^2,\qquad
  \widehat{\mathcal Jh}(n)=\tfrac1{16}
  \int_D e^{-i\pi n\cdot x/2}h(x)\dd x,\quad n\in\Z^2.
\]
Take $u=Rf$ with $\|f\|_2\le1$. For $u\in C_c^\infty(D)$
integration by parts gives
\[
 \widehat{\mathcal J(\partial_i u)}(n)
 =\frac{i\pi n_i}{2}\widehat{\mathcal Ju}(n).
\]
Both sides pass to the limit in $H_0^1(D)$ by approximation.
The zero trace is used precisely here. Applying Bessel's inequality
on $T$ to $u$ and both derivatives yields, for every finite
$F\subset\Z^2$,
\[
 \sum_{n\in F}(1+|n|_2^2)|\widehat{\mathcal Ju}(n)|^2
 \le \tfrac1{16}(\|u\|_2^2+\|\nabla u\|_2^2)
 \le \tfrac1{16}.
\]
Consequently the squared $L^2(T)$ norm of the part with $|n|_2>M$
is at most $1/(16(1+M^2))$, uniformly in $f$. The remaining part is
bounded in a finite-dimensional space. Given a tolerance, first
make the tail smaller than half that tolerance and then cover the
finite-dimensional part by finitely many balls of half that radius.
Thus the lifted image of the unit ball is totally bounded. Since
$\|u-v\|_2=4\|\mathcal Ju-\mathcal Jv\|_{L^2(T)}$, the image itself
is totally bounded in $L^2(D)$. This proves compactness of $R$.

\paragraph{Connection with the physical operator.}
Write $u_{\ell,r}=\langle e_{\ell,r},u\rangle$. Testing the weak
equation against the modes gives
$f_{\ell,r}=\mu_{\ell,r}^2u_{\ell,r}$ if $u=Rf$. Conversely, if
$u,f\in L^2(D)$ satisfy these identities, then $u$ and $Rf$ have the
same coefficients and Proposition~\ref{prop:basis} gives $u=Rf$.
In particular the operator domain consists exactly of the $u$ with
$\sum_{\ell,r}\mu_{\ell,r}^4|u_{\ell,r}|^2<\infty$.
Indeed, if the sum is finite, synthesize the square-summable
sequence $(\mu_{\ell,r}^2u_{\ell,r})$ to obtain $f$. The converse
and the equality of the sum to $\|f\|_2^2$ follow by Parseval.
This is the squared graph norm used in \DiskEqRef{eq:X}{2.1}. The passage to any
finite family of time labels is componentwise and leaves the radial
index unrestricted.

\clearpage
\section{Quantitative estimates for the iteration}\label{app:parameters}

We give the choices of constants used in Sections~\DiskRef{sec:inverse}{4}
and~\DiskRef{sec:proof}{5}. In particular, the constants in the inverse
estimate must be chosen before the size of the initial approximation.
We first state the estimates of Appendices~\ref{app:fact01}--\ref{app:fact06}
in the notation of the proof of Theorem~\DiskRef{thm:main}{1.1}.

\subsection{Choice of exponents}
The geometric and spectral estimates have to hold at the same
integer scales. We list the choices together so that the losses
in the inverse estimate can be traced back to the size of a
resonant component. We use
\begin{equation}\label{eq:indices}
\begin{aligned}
 C_1&=2520,\quad \chi=4C_1+4,\quad \tau_c=6\chi+1,\\
 \tau'&=3\tau_c+12,\quad \kappa_{\rm BB}=\tau'+5,\\
 s_1&=3\kappa_{\rm BB}+\chi(\tau_c+3)+2C_1+1,\\
 S_{\rm mom}&=s_1+2+(\tau'+2),\quad \delta=\tfrac14,\quad
 \tau_X=\tau'+14,\\
 q&=\lceil S_{\rm mom}\rceil,\quad J=q+8,\quad Q=J,\\
 S&=1+\left\lceil\max\{20\tau_X+102,\ Q+6\tau_X+12,
                              \ 2\tau_c+4\tau_X+6\}\right\rceil,\\
 S_{\rm out}&=\max\{s_1,S-2\}.
\end{aligned}
\end{equation}

Here $C_1$ bounds the exponent of the component diameter, as shown in Section~\DiskRef{sec:inverse}{4}. The relation $\chi=4C_1+4$ separates consecutive scales.
The power $6\chi$ is the loss in the arithmetic separation of two
centers at the larger scale. We choose $\tau_c$ strictly above it.
The parameters $\tau',\kappa_{\rm BB}$ and $s_1$ satisfy the
finite-matrix inequalities of Appendix~\ref{app:fact08}.
To use these estimates we need the multiplication matrix through
order $S_{\rm mom}$. Passing to ordinary derivatives costs eight
further orders. The last maximum allows the nonlinear iteration to
pay for truncation and differences in frequency.

\subsection{Ordinary derivatives of the approximate solutions}
Set $\beta_r=1/2$ in \DiskEqRef{eq:matrix-weight}{2.5}.

\begin{proposition}[Ordinary multiplier estimate]\label{inp:ordinary-interface}
Let $s\ge0$ be an integer. If $w=\partial_\nu w=0$ on $\partial D$
and $B_{s+4,6}(w)<\infty$, then
\begin{equation}\label{eq:ordinary-multiplier}
 \abs{T(w)}_s\le C_{s,\beta_r}B_{s+4,6}(w).
\end{equation}
Let a real cutoff solution $u_N=P_Nu_N$ satisfy
\begin{equation}\label{eq:galerkin}
 Au_N+(\omega\cdot\partial_\varphi)^2u_N+P_Nu_N^3=\eps P_Nf.
\end{equation}
Set $F_a=B_{a,4}(f)$,
$L_N=\norm{u_N}_6+\abs{\eps}F_4$, and
$H_{N,s}=\norm{u_N}_{s+8}+\abs{\eps}F_{s+6}$.
If $L_N\le R$, $\abs{\omega}_2\le W$, and the high norms are finite, then
\begin{align}
 B_{a,6}(u_N)&\le C_{a,R,W}
     (\norm{u_N}_{a+4}+\abs{\eps}F_{a+2}),
                         &&2\le a\le s+4,\label{eq:ordinary-solution}\\
 \abs{T(3u_N^2)}_s&\le C_{s,\beta_r,R,W}L_NH_{N,s}.
                                                    \label{eq:moment-interface}
\end{align}
The constants are independent of $N$.

If $u_N,u_M$ satisfy their cutoff equations at the same frequency,
$M<N$, put $h=u_N-u_M$ and $Q_{N,M}=(P_N-P_M)(\eps f-u_M^3)$.
With
\[
 L=\norm{u_N}_6+\norm{u_M}_6+\abs{\eps}F_4,\quad
 H_s=\norm{u_N}_{s+8}+\norm{u_M}_{s+8}+\abs{\eps}F_{s+6},
\]
\[
 d=\norm{h}_6+B_{4,4}(Q_{N,M}),\qquad
 D_s=\norm{h}_{s+8}+B_{s+6,4}(Q_{N,M}),
\]
and $L\le R$, one has
\begin{align}
 \abs{T(3u_N^2-3u_M^2)}_s
 &\le C_{s,\beta_r,R,W}(LD_s+H_sd),\label{eq:moment-increment}\\
 B_{a,4}(Q_{N,M})&\le C_{a,p,R,W}(1+M^2)^{-p/2}
   (\abs{\eps}F_{a+p}+L^2\norm{u_M}_{a+p+2})\label{eq:source-tail}
\end{align}
for $p\ge0$, $a\ge2$, whenever the norms on the right are finite.
\end{proposition}

The complete proof is given in Appendix~\ref{app:fact06}.
The argument uses ordinary Cartesian derivatives in the spatial variables.
The trace condition concerns the multiplier. A smooth
zero-trace $u_N$ gives $3u_N^2=\partial_\nu(3u_N^2)=0$ on the boundary.
No trace requirement is imposed on $f$. The actual source $Q_{N,M}$
in the difference estimate preserves the smallness of an increment.

\subsection{Radial reduction and matrix norms}

Use $\beta=\beta_r=1/2$ throughout the paper. The radial estimate
also holds for any fixed $0\le\beta<1$.
For $z=(k,\ell,r)$ and $z'=(k',\ell',r')$ set
$\rho_b(z,z')=|k-k'|_2+|\ell-\ell'|$. For a matrix $T$ define
\begin{equation}\label{eq:matrix-moment}
 |T|_s=\max_{\sigma\in\{0,2\}}
 \max\left\{\sup_z\sum_{z'}w_{zz'}^{s,\sigma}|T_{zz'}|,
             \sup_{z'}\sum_z w_{zz'}^{s,\sigma}|T_{zz'}|\right\},
\end{equation}
where
\[
 w_{zz'}^{s,\sigma}
  =(1+\rho_b(z,z'))^s(1+|r-r'|)^\beta
                      (\mu_z/\mu_{z'})^\sigma.
\]
For rectangular compressions the suprema run over the declared
coordinate sets. Extension by zero is only a norm convention.
These norms are submultiplicative and control the corresponding
weighted $\ell^2$ operator norms.

For $0<\Theta\le1$, at a shift $\vartheta$ put
\[
 d_z=\mu_z^2-(\omega\cdot k+\vartheta)^2,\qquad
 \mathcal S=\{z:|d_z|\le\Theta\},\qquad
 \mathcal R=\mathcal S^c.
\]
The singular radial label is unique above each base point $(k,\ell)$.
More precisely, writing $c_0=2\pi/\sqrt5$, the radial estimate is
\begin{equation}\label{eq:singular-radial-metric}
 |r-r'|\le |\ell-\ell'|
       +c_0^{-1}(\sqrt2\Omega_0|k-k'|_2+2\Theta),
 \qquad z,z'\in\mathcal S,
\end{equation}
when $|\omega|_2\le\Omega_0$. At a finite time cutoff the singular set
is therefore finite even though every spatial label remains available.

\begin{proposition}[Radial Schur reduction]
\label{inp:radial-reduction}
Let $T$ be self-adjoint with $\epsilon_0=|T|_0<\Theta$, and assume each
high moment used below is finite. The regular inverse
\[
 G_{\rm r}=(\operatorname{diag}(d)_{\mathcal R}
                         +T_{\mathcal R\mathcal R})^{-1}
\]
exists on its actual diagonal domain. With $q=\epsilon_0/\Theta$,
\[
 |G_{\rm r}|_0\le(\Theta-\epsilon_0)^{-1},\qquad
 |G_{\rm r}|_s\le\Theta^{-1}
     \bigl(1+\Theta^{-1}|T|_s\Phi_s(q)\bigr),
 \quad
 \Phi_s(q)=\sum_{h\ge1}h^{\max(s,1)}q^{h-1}.
\]
We use $F$ for the Schur complement in this subsection, denoted by
$\mathcal F$ in Section~\DiskRef{sec:inverse}{4}. Thus
\begin{equation}\label{eq:own-Schur}
 F=\operatorname{diag}(d)_{\mathcal S}+W,\qquad
 W=T_{\mathcal S\mathcal S}
       -T_{\mathcal S\mathcal R}G_{\rm r}T_{\mathcal R\mathcal S}.
\end{equation}
For a matrix supported on $\mathcal S\times\mathcal S$, arbitrary finite
radial weights and spectral ratios are bounded by additional base
weights, by \eqref{eq:singular-radial-metric}. In particular, for any
$b\ge0$, $\sigma\in\R$, and $s\ge0$,
\[
 \|W\|_{s,b,\sigma;\mathcal S}
       \le C^{b+|\sigma|}\|W\|_{s+b+|\sigma|,0,0;\mathcal S}.
\]
Here the three subscripts specify the base, radial, and spectral-ratio
weights in \eqref{eq:matrix-moment}. The same bound applies to $F^{-1}$
whenever that inverse and the norm on the right exist.
\end{proposition}

The complete proof is given in Appendix~\ref{app:fact07}.

This reduction does not itself prove invertibility on the singular set.
When $F^{-1}$ exists the full inverse, in the order regular/singular, is
\begin{equation}\label{eq:block-inverse-estimate}
 \begin{pmatrix}
 G_{\rm r}+G_{\rm r}T_{\rm rs}F^{-1}T_{\rm sr}G_{\rm r}
       &-G_{\rm r}T_{\rm rs}F^{-1}\\
 -F^{-1}T_{\rm sr}G_{\rm r}&F^{-1}
 \end{pmatrix}.
\end{equation}
The formula holds on the stated graph domains. In particular,
regular elimination at a finite time cutoff acts on the full spatial
graph domain, rather than on a finite spatial matrix.

\subsection{High order estimates of the multiplication matrix}

The ordinary multiplier estimate of Proposition~\ref{inp:ordinary-interface}
provides cutoff-uniform technical moments at a fixed loss of joint
regularity. The following proposition retains the same joint index
at the cost of a fixed power of the temporal cutoff. Here an actual solution at a
time cutoff $N$ means
\begin{equation}\label{eq:old-Galerkin-estimate}
 Au+(\omega\cdot\partial_\varphi)^2u+P_N(u^3)
        =\varepsilon P_Nf,\qquad u=P_Nu.
\end{equation}

\begin{proposition}[High order estimate]
\label{inp:high-moment}
Suppose \eqref{eq:old-Galerkin-estimate} holds with $N\ge1$ and
$|\omega|_2\le W$. Put
$F_a^{(8)}=\Bnorm{a}{8}{f}$ and assume
\[
 L_u=\norm{u}_2+|\varepsilon|F_2^{(8)}\le R,
 \qquad \norm{u}_a+F_a^{(8)}<\infty.
\]
For $a\ge2$ and $m=2,4,6,8,10$,
\[
 \Bnorm{a}{m}{u}
       \le C_{a,m,R,W}N^{m-2}
                        (\norm{u}_a+|\varepsilon|F_a^{(8)}).
\]
Consequently, for each integer $s\ge0$ and $a=\max(s,2)$,
\begin{equation}\label{eq:same-index-N8}
 |T(3u^2)|_s
       \le C_{s,\beta,R,W}N^8L_u
                        (\norm{u}_a+|\varepsilon|F_a^{(8)}).
\end{equation}
These are pointwise estimates at actual Galerkin solutions. Their use
does not assert that an extension of $u$ solves the equation away from
its good frequency set.
\end{proposition}

The complete proof is given in Appendix~\ref{app:fact04}.

The factor $N^8$ is retained in the high-index inverse estimate. It
cannot replace a cutoff-uniform small low-moment bound in a multiscale
argument.

\subsection{Schur complements for a sequence of potentials}
A test made at an earlier cutoff uses the potential available at
that step. At the next cutoff both the spatial interaction and the
regular block used in the elimination have changed. We separate the
cost of this change from the error of restricting a matrix to a
smaller region. The former is controlled by a finite sum of previous
corrections, the latter by the width of a buffer.

For a finite matrix $C$ on subsets of $\Z^3$, fix the normalization
$K_{\rm norm}>0$ and set
\[
 a_C(h)=\sup_{i-j=h}|C_{ij}|,\qquad
 \mathfrak D_t(C)^2
   =K_{\rm norm}\sum_{h\in\Z^3}
       \max(1,|h|_\infty)^{2t}a_C(h)^2.
\]
Empty suprema are zero. The normalization is fixed after $S_{\rm out}$,
before choosing scale thresholds. The constants
$\tau_c,\tau',\chi,s_1,S_{\rm mom}$ and $\delta=1/4$ are those fixed
in \eqref{eq:indices}.

In this subsection the singular threshold is $\Theta=1$.
The sets of indices for the compressions have the form
\begin{equation}\label{eq:hybrid-domain}
 \mathcal A=
 [\mathcal S\cap(B_{\rm in}\times\N)]
       \cup[\mathcal R\cap(B_{\rm out}\times\N)],
\end{equation}
where $B_{\rm in}\subset B_{\rm out}\subset\Z^3$ are integer
rectangles, $B_{\rm in}$ is finite, and the two time intervals of
$B_{\rm out}$ are finite. Its angular interval may be infinite.
The operator $H_{\mathcal A}$ has domain
\[
 \left\{v\in\ell^2(\mathcal A):
                   \sum_{z\in\mathcal A}\mu_z^4|v_z|^2<\infty\right\}.
\]
Let $F_{\mathcal A}$ be its own Schur matrix, using precisely its own
regular coordinates. Write $\mathcal A(M)$ for hybrids whose inner
rectangle is contained in a maximum-norm cube of radius $M$.

\begin{proposition}[Schur estimate on nested rectangles]
\label{inp:hybrid-Schur}
Fix a moment cap $E\ge1$, a flow margin $0<\kappa_0\le1$, and
$0<\gamma,\zeta_*\le1$. There is a finite threshold $N_*$, depending
only on these fixed data, the chart, $S_{\rm out}$, and the matrix
normalization. Choose $N_b\ge N_*$ and $N_0\ge N_b$, put
\[
 N_{j+1}=N_j^2,\qquad R_j=\lceil c_\Omega N_j\rceil,
 \qquad p(q)=\min\{j:q\le R_{j+1}\},\quad
 c_\Omega=2(1+\max(|\alpha_-|,|\alpha_+|)).
\]
Fix a finite sequence of real functions on $\Omega$, denoted by
$V_0,\ldots,V_H$, independent of artificial shifts. Set
$T_j=T(3V_j^2)$. In chart coordinates suppose each background has
finite $L^\infty$ size $M_{U,j}$ and radial and angular Lipschitz
constants $M_{{\rm rad},j},M_{{\rm ang},j}$, with
\[
 1-6M_{U,j}M_{{\rm rad},j}\ge\kappa_0.
\]
Assume that the following bounds hold throughout $\Omega$.
\begin{equation}\label{eq:technical-caps}
 \max_{j\le H}\sup_\Omega|T_j|_{S_{\rm mom}}\le E,
 \qquad
 \max_{j\le H}\sup_\Omega|T_j|_0\le\tfrac14N_b^{-\chi\tau_c}.
\end{equation}
Also require the finite triangular tail bounds
\begin{equation}\label{eq:finite-triangular-tail}
 \sup_\Omega\|3V_m^2-3V_j^2\|_\infty
       \le R_{j+1}^{-\tau_c},\qquad 0\le j\le m\le H.
\end{equation}
For each integer $N_b\le q\le R_{H+1}$, construct the compact
reference set $\mathcal E_q$ at background $V_{p(q)}$, using the fixed
actual hybrid templates and widened spectral sublevel threshold
$4q^{-\tau_c}$ specified in Appendix~\ref{app:fact02}. Then
\[
 |\Omega\setminus\mathcal E_q|\le\zeta_*q^{-2}.
\]
Set
\[
 G_l=\Omega\cap\mathcal G_\gamma
          \cap\bigcap_{q=N_b}^{l}\mathcal E_q,
\]
with an empty intersection when $l<N_b$. If
$N_b\le M\le R_{H+1}$, $p(M)\le m\le H$,
$\omega\in G_{M-1}$, $\vartheta\in\R$, and
$\mathcal A\in\mathcal A(M)$, then
\begin{equation}\label{eq:hybrid-Schur-low}
 \|H_{\mathcal A}(T_m)^{-1}\|_{L^2\to L^2}<M^{\tau_c}
 \ \Longrightarrow\ 
 \mathfrak D_t(F_{\mathcal A}(T_m)^{-1})
        \le\tfrac38M^{\tau'+\delta t},
 \quad 2\le t\le s_1.
\end{equation}
Invertibility on the specified graph domain is part of the premise.
Under the same hypotheses, including the $L^2$ inverse bound, for every
$2\le t\le S_{\rm out}$ the higher-order estimate is
\begin{equation}\label{eq:hybrid-Schur-high}
 \mathfrak D_t(F_{\mathcal A}(T_m)^{-1})
   \le C_{\rm out}M^{\tau'}
          [M^{\delta t}+|T_m(\omega)|_{t+2}],
\end{equation}
whenever the displayed moment is finite. With the fixed low normalization,
$C_{\rm out}$ depends only on $S_{\rm out}$ and $K_{\rm norm}$.
It is independent of $\gamma,\zeta_*,N_b,N_0$, the background,
and the value of its high moment. No uniform high-moment cap beyond
$S_{\rm mom}$ and no
high-moment difference estimate between backgrounds is required.
The total reference loss is bounded by
\[
 |\Omega\setminus G_{R_{H+1}}|
       \le C\gamma+\frac{\zeta_*}{N_b-1}.
\]
\end{proposition}

For the proof see Appendix~\ref{app:fact02}.

In forming $\mathcal E_q$ we include the projections associated
with the lower dimensional faces of the sign cells as well as their
interiors. The outer rectangle retains all the regular radial modes.
In particular, at $q=R_j$ with $j\ge1$, the potential used to
define the set is $3V_{j-1}^2$. Adding a new potential leaves the
preceding sets unchanged.

\subsection{Reconstruction on the full graph domain}

\begin{proposition}[Reconstruction of the full graph-domain inverse]
\label{inp:root-reconstruction}
Let $N\ge1$, $|\omega|_2\le W$, and let $V$ be real and bounded. On
$P_N\Y_0$ consider
\[
 H_N=A+(\omega\cdot\partial_\varphi)^2+T_N,
 \quad T_N=3P_NM_{V^2}P_N,
 \quad\operatorname{Dom}(H_N)=P_N\X_0.
\]
Assume $|T_N|_0\le q_*<1$, $|T_N|_2\le E_2$, and
$|T_N|_S\le e_S<\infty$, with $S\ge4$. At shift zero, form its own
singular Schur matrix $F_N$ with threshold one. Suppose that
$N\le M\le cN$, the base singular set has diameter at most $2M$,
$F_N$ is invertible, and
\begin{align*}
 \mathfrak D_4(F_N^{-1})&\le C_QM^{\tau'+1},\\
 \mathfrak D_{S-2}(F_N^{-1})
      &\le C_QM^{\tau'}[M^{\delta(S-2)}+e_S].
\end{align*}
Then $\mathcal G_N=H_N^{-1}A$ is a bounded two-sided inverse of
$A^{-1}H_N$ on both $P_N\X_2$ and $P_N\X_S$. Moreover
\begin{align}
 \norm{\mathcal G_Ng}_2
   &\le CN^{\tau'+3}\norm{g}_2,\label{eq:reconstruction-low}\\
 \norm{\mathcal G_Ng}_S
   &\le C_SN^{\tau'+3}\norm{g}_S
      +C_SN^{\tau'+6}
         [N^{\delta(S-2)}+1+e_S]\norm{g}_2.
 \label{eq:reconstruction-high}
\end{align}
The constants depend on the fixed bounds and norm conventions, and
are independent of $N,M,e_S$ and the background beyond those bounds.
\end{proposition}

The complete proof is given in Appendix~\ref{app:fact03}.

For a background that is an actual solution at an older cutoff
$M_{\rm old}\le N$, \eqref{eq:same-index-N8} gives
\[
 e_S\le C N^8L_u
            (\norm{u}_S+|\varepsilon|\Bnorm{S}{8}{f}).
\]
Consequently the common tame parameters can be enlarged to
\begin{equation}\label{eq:final-tame-parameters}
 \kappa_N=C_SN^{\tau'+14},\qquad
 \Lambda_{N,S}
   =C_S[N^{\delta(S-2)}+1+\norm{u}_S
                                  +|\varepsilon|\Bnorm{S}{8}{f}].
\end{equation}
Here \eqref{eq:reconstruction-low} remains the sharper low estimate.
The reconstruction statement is pointwise and applies to the current
moving background once its own Schur estimates have been established.

\subsection{Spectral exclusion}

\begin{proposition}[Spectral exclusion]
\label{inp:spectral-selection}
Let $V:\Omega\to L^\infty(\T^2\times\D)$ be real with supremum
bound $M$ and pairwise frequency Lipschitz bound $\ell$. Put
\[
 A_c=\max(|\alpha_-|,|\alpha_+|),\quad
 B_c=\max(1,A_c),\quad W_c=1+A_c,\quad \eta=6B_cM\ell<1.
\]
For the full-spatial time-cutoff operator
\[
 H_{N,V}(\omega)=A+(\omega\cdot\partial_\varphi)^2
                            +3P_NM_{V(\omega)^2}P_N,
\]
its spectral distance $d_N(\omega)$ is continuous. For $h>0$ the set
$\{d_N\ge h\}$ is compact, and
\begin{equation}\label{eq:root-spectral-loss}
 |\{\omega\in\Omega:d_N(\omega)<h\}|
 \le\min\left\{|\Omega|,
  \frac{256}{\pi^2}|I|\,
   \frac{h(2N+1)^2(N^2W_c^2+h)}{1-\eta}\right\}.
\end{equation}
For $N\ge1$, $\tau\ge0$, and $0<h\le N^{-\tau}$, the right side is bounded by
$C_{\rm spec}N^{4-\tau}/(1-\eta)$, where
$C_{\rm spec}=(2304/\pi^2)|I|(W_c^2+1)$.
On the closed good set the actual $L^2$ inverse has norm at most
$h^{-1}$. Every spatial mode and multiplicity is retained.
\end{proposition}

The complete proof is given in Appendix~\ref{app:fact05}.

\subsection{Estimates for successive approximations}

Write $\norm{v}_s=\norm{v}_{\X_s}$ and $\abs{g}_s=\norm{g}_{\Y_s}$.
For the fixed indices in \eqref{eq:indices}, put
\begin{equation}\label{eq:construction-exponents}
 \begin{gathered}
 \alpha_s=\frac{S-s}{2}-2\tau_X-2,\qquad
 \beta_s=\frac{S-s}{2}-3\tau_X-6,\\
 B_h=2\tau_X+4,\qquad D_h=3\tau_X+10,\qquad
 \zeta=S-J-D_h.
 \end{gathered}
\end{equation}
Then $\beta_Q>0$, $\zeta>0$, $\alpha_2>\tau_c$, and
$\alpha_s=\beta_s+\tau_X+4$. Fix $C_E=22464$ and, for $d\ge2$ and
$t>0$, define
\begin{equation}\label{eq:tail-majorant}
 \mathcal T_d(t)=\frac{d^{-2t}}{1-d^{-t}}.
\end{equation}
For $N_n=N_0^{2^n}$, the elementary bound
$\sum_{n\ge1}N_n^{-t}\le\mathcal T_{N_0}(t)$ will be used repeatedly.

\begin{proposition}[Nonlinear iteration]
\label{inp:history-construction}
Fix $C_I\ge1$. There are constants $C\ge1$ and
$K=2^{16}C^{20}$, depending only on $S,W,C_I$ and the disk, for which
the following construction principle holds. Its complete proof is
given in Appendix~\ref{app:fact01}.

Let $0<\eta\le1$, let $N_0\ge N_b\ge2$ be integers, and set
\[
 N_n=N_0^{2^n},\qquad R_n=\lceil2BN_n\rceil,\qquad
 t_0=\frac{\eta}{4C_E},\qquad
 e=\abs\eps\abs f_S,\qquad
 e_4=\abs\eps\Bnorm{S-2}{4}{f}.
\]
Prescribe $e_{\rm inv}$ with $e\le e_{\rm inv}\le1$, and assume
$f\in\Y_S$ and $\Bnorm{S-2}{4}{f}<\infty$, also when $\eps=0$.
Suppose that
\begin{equation}\label{eq:iteration-initial-scale}
 K N_0^{-2(\alpha_2-\tau_X)}\le\tfrac14,\qquad
 C_EKN_0^{-4}\le\tfrac14,\qquad
 C_EK\mathcal T_{N_0}(\beta_2)\le\tfrac\eta4.
\end{equation}
Let $\mathcal D\subset\Omega$ be a compact arithmetic set, and let
$K_0\subset\mathcal D$ be compact with a uniform linear gap $g_0>0$:
\[
 \abs{\mu_{\ell,r}^2-(\omega\cdot k)^2}\ge g_0
 \quad(\omega\in K_0,\ \abs k_\infty\le N_0).
\]
Define
\[
 \kappa_{\rm init}=1+\frac{2W^2N_0^2}{g_0},\qquad
 T_0=4\sqrt2WN_0^2,
\]
and assume
\begin{equation}\label{eq:iteration-forcing-smallness}
 e\le\min\left\{1,\frac1{4\sqrt C\,\kappa_{\rm init}^{3/2}},
        \frac{t_0}{6\kappa_{\rm init}^2(1+T_0)}\right\}.
\end{equation}

For each integer $l\ge N_b$, prescribe a finite family $\mathcal F_l$
of coordinate compressions, a shift half-window $W_l>0$, constants
$D_l>0$, and $\zeta_l=\zeta_*l^{-2}$, where $\zeta_*>0$ is fixed.
The compression operators retain their original graph domains. Define
\begin{align}
 H_I[V](\omega,\theta)
 &=\diag\{\mu_z^2-(\omega\cdot k+\theta)^2\}_{z\in I}
                      +P_IM_{3V(\omega)^2}P_I,\label{eq:reference-operator}\\
 d_l[V](\omega,\theta)
 &=\min_{I\in\mathcal F_l}\dist(0,\sigma(H_I[V](\omega,\theta))),\nonumber\\
 g_l[V](\omega)
 &=\mes\{\theta\in[-W_l,W_l]:d_l[V](\omega,\theta)<4l^{-\tau_c}\},\nonumber\\
 \mathcal R_l[V]
 &=\{\omega\in\Omega:g_l[V](\omega)\le2l^{-\tau_c}D_l/\zeta_l\}.
 \label{eq:reference-rule}
\end{align}
Empty compressions have spectral distance $+\infty$, and an empty
template family has $g_l=0$.

Consider a finite sequence of nested compact sets
$K_i$, exact solutions $u_i:K_i\to P_{N_i}\X_S$, corrections
$h_0=u_0$ and $h_i=u_i-u_{i-1}|_{K_i}$, and the common extensions
\begin{equation}\label{eq:common-prefix}
 V_i=\sum_{j=0}^i \mathcal E_{K_j}h_j.
\end{equation}
Here the same extension coefficients are used in every norm. The
equations and estimates required of this finite list are
\begin{align}
 Au_i+(\omega\cdot\partial_\varphi)^2u_i+P_{N_i}(u_i^3)
    &=\eps P_{N_i}f,\label{eq:exact-old-equation}\\
 \sup\norm{V_i}_2,\ \Lip(V_i;\X_2)&\le\eta/2,\nonumber\\
 \sup\norm{V_i}_S\le N_i^{B_h},\qquad
 \Lip(V_i;\X_S)&\le N_i^{D_h},\nonumber\\
 \sup\norm{h_0}_S,\ \Lip(h_0;\X_S)&\le t_0,\nonumber\\
 \sup\norm{h_i}_s\le KN_i^{-\alpha_s},\qquad
 \Lip(h_i;\X_s)&\le KN_i^{-\beta_s}\quad(i\ge1,  2\le s\le S).
 \label{eq:increment-bounds}
\end{align}
The bounds for extensions are on $\mathbb R^2$. The equations for $u_i$
and the bounds for $h_i$ hold on their indicated good sets.

For $1\le i\le n$ define
\begin{equation}\label{eq:actual-sources}
 Q_i=(P_{N_i}-P_{N_{i-1}})(\eps f-u_{i-1}^3)
 \quad\hbox{on }K_i\quad(i\ge1).
\end{equation}
For a family on its indicated compact set, let brackets denote
supremum plus the pairwise Lipschitz seminorm. Put
\begin{align}
 A_*&=2t_0+2K\mathcal T_{N_0}(\beta_J),&
 R_*&=A_*+e_4,\nonumber\\
 B_*&=C_T(e_4+2R_*^2)\frac{N_0^{-\zeta}}{1-N_0^{-\zeta}},&
 \mathcal C&=C_O(A_*+e_4+B_*).
 \label{eq:ordinary-budgets}
\end{align}
The constants $C_T,C_O$ may be fixed uniformly for $R_*\le1$.
The corresponding estimates in ordinary Sobolev spaces are
\begin{align}
 [h_0]_{\X_J}&\le2t_0,&
 [h_i]_{\X_J}&\le2KN_i^{-\beta_J},\nonumber\\
 [Q_i]_{B_{J-2,4}}&\le C_T(e_4+2R_*^2)N_{i-1}^{-\zeta},& & i\ge1,
 \label{eq:ordinary-source-bounds}\\
 [h_0]_{B_{J-4,6}}&\le C_O(2t_0+e_4),&
 [h_i]_{B_{J-4,6}}
 &\le C_O\bigl([h_i]_{\X_J}+[Q_i]_{B_{J-2,4}}\bigr).
 \nonumber
\end{align}
Thus the common extensions have supremum at most $\mathcal C$ and
Lipschitz constant at most $C_E\mathcal C$ in $B_{q+4,6}$. With fixed
multiplier constants $D_q,D_0\ge1$, require
\begin{equation}\label{eq:ordinary-smallness}
 D_q\mathcal C^2\le1,\qquad
 D_0\mathcal C^2\le\tfrac14N_b^{-\chi\tau_c},
\end{equation}
and impose
\begin{equation}\label{eq:flow-and-triangle-smallness}
 \frac32B_cC_{\rm emb}^2\eta^2\le1-\kappa_{\min},\qquad
 6C_{\rm emb}^2\eta K(2B+1)^{\tau_c}
           N_0^{-2(\alpha_2-\tau_c)}\le1.
\end{equation}
Here $B_c=\max\{1,A_{\rm chart}\}$, $\kappa_{\min}=1/2$, and
$C_{\rm emb}$ is a fixed embedding constant for
$\X_2\subset L^\infty(\mathbb T^2\times D)$. The required finite
triangular condition is
\begin{equation}\label{eq:finite-triangle}
 \sup_\Omega\norm{3V_m^2-3V_j^2}_\infty
       \le R_{j+1}^{-\tau_c}\quad(0\le j\le m\le n).
\end{equation}

Define
\[
 p(l)=\min\{j\ge0:l\le R_{j+1}\},\qquad
 \mathcal B_0=[N_b,R_1]\cap\mathbb Z,\qquad
 \mathcal B_n=(R_n,R_{n+1}]\cap\mathbb Z\quad(n\ge1).
\]
At $n=0$ there are no preceding sets $E_l$ or $J_i$.
For $n\ge1$ we have chosen the sets
$E_l=\mathcal R_l[V_{p(l)}]$ through $R_n$, and the previous root
gap sets $J_0,\ldots,J_{n-1}$, with
\[
 K_n=K_0\cap\bigcap_{l=N_b}^{R_n}E_l
             \cap\bigcap_{i=0}^{n-1}J_i\quad(n\ge1).
\]
Each $E_l$ is compact and has complementary area at most $\zeta_l$.
We keep its original definition at all subsequent steps.

Suppose that for each such finite sequence the sets
$E_l=\mathcal R_l[V_n]$ for $l\in\mathcal B_n$ have the same
compactness and area bounds. Put
\begin{align}
 J_n&=\{\omega\in\Omega:
   \dist(0,\sigma(H_{N_{n+1},V_n}(\omega)))
                           \ge2N_{n+1}^{-\tau_c}\},\nonumber\\
 K_{n+1}&=K_n\cap J_n\cap\bigcap_{l\in\mathcal B_n}E_l.
 \label{eq:next-good-set}
\end{align}
Suppose also that on $K_{n+1}$, for $N=N_{n+1}$, the linearized
operator admits a two-sided graph-space inverse $G=H_{N,V_n}^{-1}A$ with
\begin{align}
 \norm{Gg}_2&\le\kappa_N\norm g_2,\nonumber\\
 \norm{Gg}_S&\le\kappa_N(\norm g_S+\Lambda_N\norm g_2),\label{eq:required-inverse}\\
 1\le\kappa_N&\le C_IN^{\tau_X},\qquad
 0\le\Lambda_N\le C_IN^{(S-2)/4}
       (1+\sup_\Omega\norm{V_n}_S+e_{\rm inv}).\nonumber
\end{align}
No parameter-Lipschitz inverse estimate is required. Suppose also
that the root losses obey
\[
 \mes(\Omega\setminus J_n)\le C_GN_{n+1}^{4-\tau_c},\qquad
 C_G=\frac{4608}{\pi^2}\frac{\abs I(B^2+1)}{\kappa_{\min}},
\]
and that
\begin{equation}\label{eq:construction-positive-area}
 \frac{\zeta_*}{N_b-1}+C_G\mathcal T_{N_0}(\tau_c-4)<\mes K_0.
\end{equation}
Then there exist solutions $u_n$ on nested sets $K_n$ satisfying
the preceding estimates for all $n\ge0$, with a compact intersection
$K_\infty=\bigcap_nK_n$ of positive area. The common extensions converge
in $\X_s$, $2\le s\le Q$, to $V_\infty$, with
\begin{align}
 \sup\norm{V_\infty}_s
 &\le t_0+K\mathcal T_{N_0}(\alpha_s),\nonumber\\
 \Lip(V_\infty;\X_s)
 &\le C_E\bigl(t_0+K\mathcal T_{N_0}(\beta_s)\bigr).
 \label{eq:iteration-limit-bounds}
\end{align}
Its restriction to $K_\infty$ solves the untruncated cubic equation in
$\Y_{Q-2}$, and
\[
 \mes K_\infty\ge\mes K_0-
        \frac{\zeta_*}{N_b-1}-C_G\mathcal T_{N_0}(\tau_c-4)>0.
\]
\end{proposition}

It remains to verify the hypotheses of
Proposition~\ref{inp:history-construction} for the disk problem.

\subsection{Choice of the scalar parameters}

Recall that $F=B_{S,8}(f)$. We fix the constants in the linear
and nonlinear estimates before choosing $\gamma$ and $N_b$.
Use the frequency bound $W$ and containing square radius $\Omega_0$
fixed in Section~\DiskRef{sec:mechanism}{2}.
Fix the coefficient cap $E=1$ and lower bound for the spectral flow
$\kappa_0=\kappa_{\min}=1/2$ in Proposition~\ref{inp:hybrid-Schur}.
Fix the coefficient cap $S_{\rm mom}$ and the finite regularity index
$S_{\rm out}$ in \eqref{eq:indices}. Choose the Schur normalization
$K_{\rm norm}$ allowed by Proposition~\ref{inp:hybrid-Schur} after fixing
$S_{\rm out}$. The coefficient cap is kept at $S_{\rm mom}$. It is not
raised to $S_{\rm out}+2$. Fix the radial weight at $\beta_r=1/2$.
Take $C_Q\ge\max\{1,C_{\rm out},3/8\}$, where $C_{\rm out}$ is the
coefficient-form Schur constant, and apply
Proposition~\ref{inp:root-reconstruction} with low caps $q_*=1/4$, $E_2=1$
and root ratio $c_{\rm root}=2B+1$. The high-moment estimate at order $S$
and low cap $2$ is also fixed now. These estimates give a
constant $A_I\ge1$ for the inverse estimate below, independent of
$\eta,N_b,N_0,g_0,\eps,F$ and the solution norms.

Choose $C_I\ge\max\{2,A_I\}$, and then fix $C,K$ from
Proposition~\ref{inp:history-construction}. Fix $C_T,C_O\ge1$ uniformly for
$R_*\le1$, and the multiplier constants $D_q,D_0\ge1$. The constant
$C_{\rm chain}\ge1$ in the arithmetic selection estimate is fixed before
choosing $\gamma$ and is uniform for $0<\gamma\le1$.

Given $a,b>0$, write $A_\Omega=\mes\Omega$ and set
\[
 \widehat b=\min\{b,A_\Omega/2\},\qquad
 \gamma=\min\{1,\widehat b/(16C_{\rm chain})\},\qquad
 \zeta_*=1.
\]
Use the arithmetic set $\mathcal D=\Omega\cap\mathcal G_\gamma$
given by Theorem~\DiskRef{thm:chain}{3.1}. Its excluded area is at most
$C_{\rm chain}\gamma\le\widehat b/16$. If $N_*$ is the resulting
fixed threshold, choose
\[
 N_b=\max\{2,\lceil N_*\rceil,2+\lceil16\zeta_*/\widehat b\rceil\}.
\]
Then $\zeta_*/(N_b-1)<\widehat b/16$. Put
\[
 L_{\rm low}=\tfrac14N_b^{-\chi\tau_c},\qquad
 L=\min\{1,D_q^{-1/2},(L_{\rm low}/D_0)^{1/2}\},\qquad
 \mu_*=\min\{1/4,L/(4C_O)\}.
\]
The first small parameter is
\begin{equation}\label{eq:P1}
 \eta=\min\left\{1,C_E\mu_*,\frac{C_Ea}{1+C_E},
       \left(\frac{2(1-\kappa_{\min})}
       {3B_cC_{\rm emb}^2}\right)^{1/2}\right\}.
 \tag{P1}
\end{equation}
In particular $2t_0\le\mu_*/2$ and $(1+C_E)t_0\le a/4$.

Choose $N_0$ to be the least integer at least $N_b$ satisfying
\eqref{eq:iteration-initial-scale} and
\begin{equation}\label{eq:P2}
 \begin{gathered}
 2K\mathcal T_{N_0}(\beta_J)\le\mu_*/2,\qquad
 3C_T\frac{N_0^{-\zeta}}{1-N_0^{-\zeta}}\le\mu_*,\\
 6C_{\rm emb}^2\eta K(2B+1)^{\tau_c}
            N_0^{-2(\alpha_2-\tau_c)}\le1,\\
 C_G\mathcal T_{N_0}(\tau_c-4)<\widehat b/8,\qquad
 (1+C_E)K\mathcal T_{N_0}(\beta_Q)\le a/4.
 \end{gathered}
 \tag{P2}
\end{equation}
Every exponent in these decaying expressions is positive, so this is
a finite choice. At this fixed cutoff put
\begin{equation}\label{eq:P3}
 \begin{gathered}
 C_0=\frac{256}{\pi^2}\abs I,\qquad
 g_0=\min\left\{1,
   \frac{\widehat b}{16C_0(2N_0+1)^2(N_0^2B^2+1)}\right\},\\
 L_0=C_0g_0(2N_0+1)^2(N_0^2B^2+g_0)\le\widehat b/16.
 \end{gathered}
 \tag{P3}
\end{equation}
Proposition~\ref{inp:spectral-selection}, at the zero background, gives
the compact set
\[
 K_0=\mathcal D\cap
 \{\omega\in\Omega:\dist(0,\sigma(H_{N_0,0}(\omega)))\ge g_0\}.
\]
Its full diagonal gap is at least $g_0$, and
$\mes(\Omega\setminus K_0)\le C_{\rm chain}\gamma+L_0<\widehat b/4$.
Finally set
\begin{equation}\label{eq:P4}
 \eps_0(a,b,f,I)=\frac1{1+F}
 \min\left\{\mu_*,1,
   \frac1{4\sqrt C\,\kappa_{\rm init}^{3/2}},
   \frac{t_0}{6\kappa_{\rm init}^2(1+T_0)}\right\}.
 \tag{P4}
\end{equation}
This quantity is positive also when $F=0$.

For $\abs\eps\le\eps_0$, take $e_{\rm inv}=\abs\eps F$. Decreasing
Fourier weights and ordinary derivative orders gives
$e\le e_{\rm inv}\le1$ and $e_4\le e_{\rm inv}\le\mu_*$. In
\eqref{eq:ordinary-budgets}, (P1)--(P2) give
$A_*\le\mu_*$ and $R_*\le2\mu_*\le1/2$. Hence
$e_4+2R_*^2\le3$, $B_*\le\mu_*$, and
\[
 \mathcal C\le3C_O\mu_*\le3L/4.
\]
This proves \eqref{eq:ordinary-smallness} and validates the use of
constants uniform for $R_*\le1$. The flow and triangular smallness
conditions follow from (P1)--(P2). The four area allocations satisfy
\begin{equation}\label{eq:total-area-budget}
 L_0+C_{\rm chain}\gamma+\frac{\zeta_*}{N_b-1}
       +C_G\mathcal T_{N_0}(\tau_c-4)<\widehat b/2.
\end{equation}
In particular \eqref{eq:construction-positive-area} holds. The order of
selection is fixed indices, norms and constants, then $a,b$, the
arithmetic selection, $N_b$, $\eta$, $N_0$, $g_0$, and finally $\eps$.
No unknown solution norm occurs in (P1)--(P4).

\subsection{Definition of the excluded sets}

We specify the reference data in Proposition~\ref{inp:history-construction}
using exactly the hybrid templates of Proposition~\ref{inp:hybrid-Schur}.
For each integer $l\ge N_b$, let
\[
 n_o=2l,\qquad L_l=\mathfrak R_{l^2},\qquad
 T_l^{\rm sh}=2\pi L_l+2+2Bn_o,\qquad
 S_l^{\rm sh}=T_l^{\rm sh}+1,
\]
\[
 Q_l^{\rm cov}=Bn_o+S_l^{\rm sh},\qquad
 \Lambda_l=2(2Bn_o+S_l^{\rm sh}),\qquad
 \delta_l=2l^{-\tau_c},\qquad \zeta_l=\zeta_*l^{-2}.
\]
The threshold $\mathfrak R_{l^2}$ in Theorem~\DiskRef{thm:chain}{3.1} is distinct from the
iteration radius $R_n=\lceil2BN_n\rceil$.

The finite family $\mathcal F_l$ is obtained as follows. For each
$z=(k,\ell,r)$ with $\abs k_\infty\le n_o$ and
$\mu_z^2\le(2Bn_o+T_l^{\rm sh})^2+1$, take the four affine functions
$\omega\cdot k+\theta$ minus each of
$\pm\sqrt{\mu_z^2-1}$ and $\pm\sqrt{\mu_z^2+1}$. Delete repeated
planes, include the six chart and shift boundary planes, and keep
every nonempty sign cell in
$\Omega\times[-T_l^{\rm sh},T_l^{\rm sh}]$, including equality faces.
For each cell, each integer angular center $\abs c\le L_l+n_o$, and
each nested pair of finite integer base rectangles in
$\{\abs k_\infty\le n_o\}\times[c-n_o,c+n_o]$, retain the true
singular coordinates of the inner rectangle together with the true
regular coordinates of the outer rectangle. Collect the distinct
coordinate sets. The spectral bound makes the enumeration finite.
Every regular radial tail belonging to a selected base point is retained.
Every resulting template is evaluated on the entire widened interval
$[-S_l^{\rm sh},S_l^{\rm sh}]$, also outside its defining sign cell.

Writing $f_l=\#\mathcal F_l$, take
\begin{equation}\label{eq:reference-normalization}
 W_l=S_l^{\rm sh},\qquad
 D_l=\frac{2048}{\pi^2}
   \frac{f_l\abs I S_l^{\rm sh}(2n_o+1)^2
                    ((Q_l^{\rm cov})^2+2)}{\kappa_{\min}}.
\end{equation}
With these data \eqref{eq:reference-rule} agrees with the spectral
reference definition of Proposition~\ref{inp:hybrid-Schur}: its open
sublevel threshold is $4l^{-\tau_c}$ and its defining section cutoff
is $2l^{-\tau_c}D_l/\zeta_l$. The denominator in
\eqref{eq:reference-normalization} is the fixed lower bound
$\kappa_{\min}=1/2$, regardless of a larger actual flow margin.

By definition $p(l)=n$ throughout the new block
$\mathcal B_n$, including its right endpoint. Thus the only potential
used to define a new $E_l$ is the already constructed $V_n$.
Proposition~\ref{inp:hybrid-Schur} gives compactness and
$\mes(\Omega\setminus E_l)\le\zeta_l$. Each old reference is retained
with its original templates, normalization and background.

\subsection{Application of the inverse estimate}

Fix approximations satisfying \eqref{eq:exact-old-equation}--\eqref{eq:increment-bounds} through $n$. Put
$M_{\rm old}=N_n$ and $N=N_{n+1}=M_{\rm old}^2$. The low extension
bounds imply
\[
 \sup_\Omega\norm{V_i}_\infty,\quad
 \Lip_\Omega(V_i;L^\infty)\le C_{\rm emb}\eta/2.
\]
Along a radial chart line the Lipschitz bound is at most
$B_cC_{\rm emb}\eta/2$, so the radial-flow margin is at least
\[
 1-\tfrac32B_cC_{\rm emb}^2\eta^2\ge\kappa_{\min}.
\]
By \eqref{eq:ordinary-smallness}, $\abs{T(3V_i^2)}_q\le1$ and
$\abs{T(3V_i^2)}_0\le N_b^{-\chi\tau_c}/4$, on the whole chart.
Since $q\ge S_{\rm mom}$, these are the fixed technical cap and small
low moment of Proposition~\ref{inp:hybrid-Schur}. Together with
\eqref{eq:finite-triangle}, they allow Proposition~\ref{inp:hybrid-Schur} to be applied to
the sequence $V_0,\ldots,V_n$.

Construct the new reference block as above. Independently,
Proposition~\ref{inp:spectral-selection} at the current background $V_n$
gives the compact root gap set $J_n$ in \eqref{eq:next-good-set}, with
\begin{equation}\label{eq:root-selection-estimates}
 \mes(\Omega\setminus J_n)\le C_GN^{4-\tau_c},\qquad
 \norm{H_{N,V_n}^{-1}}_{L^2\to L^2}\le\tfrac12N^{\tau_c}
 \quad\hbox{on }J_n.
\end{equation}
The area estimate uses the threshold $2N^{-\tau_c}\le1$ in the exact
spectral-selection formula, together with
$(2N+1)^2\le9N^2$ and
$N^2B^2+2N^{-\tau_c}\le N^2(B^2+1)$. Thus the factor two is included
in $C_G$. Formula \eqref{eq:total-area-budget} implies that
$K_{n+1}$ is compact and has positive area before the next correction
is constructed. Its stage loss is bounded by
\begin{equation}\label{eq:stage-loss}
 m_{n+1}=\sum_{l\in\mathcal B_n}\zeta_*l^{-2}
                           +C_GN_{n+1}^{4-\tau_c}.
\end{equation}

Since $\sup_{K_n}\|u_n\|_2+|\eps|B_{2,8}(f)
\le\eta/2+e_{\rm inv}\le3/2$, all the hypotheses of
Proposition~\DiskRef{prop:inverse}{4.3} are satisfied. At the current cutoff $N$ we may take
\[
 \kappa_N=A_I N^{\tau_X},\qquad
 \Lambda_N=2N^{(S-2)/4}(1+\sup_\Omega\|V_n\|_S+|\eps|F).
\]
Since $C_I\ge\max\{2,A_I\}$ and $e_{\rm inv}=|\eps|F$,
\DiskEqRef{eq:main-inv}{4.10} gives \eqref{eq:required-inverse}.

To verify \eqref{eq:finite-triangle}, the increment estimates give
\[
 \Delta_i:=\sup_\Omega\norm{3V_{i+1}^2-3V_i^2}_\infty
 \le3C_{\rm emb}^2\eta K N_{i+1}^{-\alpha_2}
 \le\tfrac12R_{i+1}^{-\tau_c}.
\]
The last inequality follows from (P2), $N_{i+1}\ge N_0^2$ and
$R_{i+1}\le(2B+1)N_{i+1}$. The recursion $N_{i+1}=N_i^2$ and the bound $N_0\ge2$
give $R_{i+2}\ge2R_{i+1}$. For $0\le j\le m\le n$,
\[
 \sum_{i=j}^{m-1}\Delta_i
 \le\frac{R_{j+1}^{-\tau_c}}{2(1-2^{-\tau_c})}
 \le R_{j+1}^{-\tau_c},
\]
which proves \eqref{eq:finite-triangle} for all the preceding approximations.

The disjoint blocks partition the integers $l\ge N_b$.
In summing \eqref{eq:stage-loss} each bound $\zeta_l$ therefore
occurs exactly once. The limit set obeys
\[
 \mes(\Omega\setminus K_\infty)
 \le L_0+C_{\rm chain}\gamma+\frac{\zeta_*}{N_b-1}
          +C_G\mathcal T_{N_0}(\tau_c-4)
 <\widehat b/2\le b.
\]
As an intersection of nested compact sets it is compact, with area at least $A_\Omega-\widehat b/2>0$.
Since $\alpha_Q>\beta_Q$, the limit bounds and (P1)--(P2) give
\[
 \sup\norm{V_\infty}_Q+\Lip(V_\infty;\X_Q)
 \le(1+C_E)\bigl(t_0+K\mathcal T_{N_0}(\beta_Q)\bigr)
 \le a/2\le a.
\]
Set $K_\eps=K_\infty$ and $U_\eps=V_\infty|_{K_\eps}$. Convergence
in $\X_Q$ preserves reality and the zero Dirichlet condition.

\paragraph{Passage to the limit in the projected equation.}
Fix an admissible
$\omega$ and write $U=U_\eps(\omega)$. We use only $N_n\to\infty$,
the equations \eqref{eq:galerkin}, strong convergence of $u_n$ and
$Au_n$ in $L^2(\T^2;L^2(D))$, and a common bound
$\|u_n\|_\infty\le M$. The uniform bound follows from convergence in
$X_Q$, since $Q>1$ and $E\hookrightarrow L^\infty(D)$. For the two
strong limits it suffices to bound
$\|A(u_{n+1}-u_n)\|_{L^2(\T^2\times D)}\le K r^{2^{n+1}}$ with $0<r<1$.
Indeed, $2^{n+1}\ge n+2$ bounds the sum by $Kr^2/(1-r)$,
and $A^{-1}$ is bounded.
The spatial graph is closed. To see this at almost every phase,
choose a subsequence along which both sequences converge in
$L^2(D)$ at almost every phase and use closedness of $A$ there.
The cubes are Cauchy in the same joint $L^2$ space because
\[
 \|u_n^3-u_m^3\|_{L^2(\T^2\times D)}\le 3M^2\|u_n-u_m\|_{L^2(\T^2\times D)} .
\]
An almost everywhere convergent subsequence identifies their limit
as $U^3$. Now fix $k\in\Z^2$. For all sufficiently large $n$ the
$k$th equation reads
\[
 -(\omega\cdot k)^2(u_n)_k+(Au_n)_k+(u_n^3)_k=\eps f_k .
\]
Taking a fixed coefficient is continuous on the joint $L^2$ space.
Passing to the limit gives the identity for every $k$. In particular
the acceleration coefficients are square summable, since they are
the coefficients of $\eps f-AU-U^3$. Fourier synthesis gives
\DiskEqRef{eq:profile}{1.7} without a separate estimate on a moving projection
of the cube. The stronger $Y_{Q-2}$ assertion follows from $U\in X_Q$,
\DiskEqRef{eq:product}{2.4} and the two-derivative bound in Section~\DiskRef{sec:preliminaries}{2}.

\subsection{Continuous representatives and the physical response}

The norm $\norm U_Q$ controls $H^Q(\mathbb T^2;E)$. For a torus
multi-index $\nu$ with $\abs\nu\le2$, Fourier Cauchy--Schwarz gives
\[
 \sum_{k\in\mathbb Z^2}\abs k_2^{\abs\nu}\norm{U_k}_E
 \le\left(\sum_{k\in\mathbb Z^2}
       \abs k_2^{2\abs\nu}(1+\abs k_2^2)^{-Q}\right)^{1/2}
       \norm U_Q,
\]
where the numerator is one when $\nu=0$. The series is finite for
$Q>3$, and its tails tend to zero. Consequently the Fourier series,
with derivatives through order two, converge uniformly in $E$, so
$U\in C^2(\mathbb T^2;E)$.

The ordinary $H^8(D)$ norm is rotation invariant under the chosen
Cartesian tensor convention. Integrating over the normalized
rotation variable and dropping its nonnegative Fourier weight gives
\[
 \norm f_{H^S(\mathbb T^2;H^8(D))}
       \le\Bnorm{S}{8}{f}=F.
\]
Since $S>1$, the forcing has a unique continuous
$H^8(D)$-valued representative. This is the representative evaluated
at torus phases. Similarly $\Y_{Q-2}\subset
C(\mathbb T^2;L^2(D))$. All terms in
\[
 (\omega\cdot\partial_\varphi)^2U+AU+U^3-\eps f
\]
are continuous in $L^2(D)$. Indeed $A:E\to L^2(D)$ is bounded, the
differentiated series is continuous in $E$, and the cube is
continuous because $E\subset L^\infty(D)$. This residual vanishes
almost everywhere by the profile equation, and therefore vanishes
at every phase by continuity.

For fixed $\omega\in K_\eps$ and $\varphi_0\in\T^2$, define $\Phi(t)=\varphi_0+\omega t$ and
$u(t)=U_\eps(\omega)(\Phi(t))$. The chain rule yields
\[
 u_t(t)=(\omega\cdot\partial_\varphi)U_\eps(\omega)(\Phi(t)),
 \qquad
 u_{tt}(t)=(\omega\cdot\partial_\varphi)^2U_\eps(\omega)(\Phi(t)).
\]
These maps are bounded and continuous with values in $E$. The profile
equation at every phase proves the physical equation in $L^2(D)$
for every real $t$. Continuity of the trace
$E\to H^{3/2}(\partial D)$ preserves the Dirichlet condition at every
phase and time. A fixed evaluation constant $C_{\rm eval}$ gives
\[
 \sup_{t\in\mathbb R}\norm{u(t)}_E\le C_{\rm eval}\norm{U_\eps(\omega)}_Q
                                     \le C_{\rm eval}a.
\]
The pairwise Lipschitz estimate concerns profiles in frequency space.
This argument does not give a uniform-in-time Lipschitz estimate for
the physical trajectories.

\ifdefined\DiskWithAppendices
  \expandafter 
\fi
\clearpage
\begingroup
\small
\phantomsection

\endgroup

\fi
\end{document}